\documentclass[11pt]{article}
\usepackage{amsmath,amssymb,amsthm}
\usepackage{graphics,epsfig}
\usepackage[numbers,sort&compress]{natbib}
\usepackage{color}
\usepackage{graphicx}
\usepackage{caption}
\usepackage{subcaption}
\usepackage{float}
\usepackage{mathrsfs}
\usepackage{booktabs}
\usepackage{multirow}
\usepackage{comment}
\usepackage{setspace}
\IfFileExists{bbm.sty}{\usepackage{bbm}}{}
\usepackage{bm}
\usepackage{amsfonts}
\usepackage{xcolor}
\usepackage{pslatex}
\usepackage{listings}
\usepackage{tikz}
\usetikzlibrary{arrows.meta,positioning,calc}
\usepackage[nopatch=footnote]{microtype}
\usepackage{hyperref}

\def \E {\mathbb{E}}
\def \P {\mathbb{P}}
\def \Re {\mathbb{R}}

\newtheorem{definition}{Definition}[section]
\newtheorem{proposition}{Proposition}[section]
\newtheorem{theorem}{Theorem}[section]

\newtheorem{lemma}{Lemma}[section]
\newtheorem{corollary}{Corollary}[section]
\newtheorem{assumption}{Assumption}[section]
\theoremstyle{remark}
\newtheorem{remark}{Remark}[section]

\newtheorem{example}{Example}[section]

\hypersetup{hidelinks,linktoc=all,pdfauthor={Paramahansa Pramanik},pdftitle={Critical Heat Fluctuations and Equilibrium among Surviving Firms}}
\newcommand{\ind}{\mathbf{1}}

\newcommand{\cF}{\mathcal F}
\newcommand{\cP}{\mathcal P}
\newcommand{\N}{\mathbb N}
\newcommand{\Z}{\mathbb Z}

\newcommand{\dist}{\operatorname{dist}}

\newcommand{\supp}{\operatorname{supp}}

\newcommand{\argmax}{\operatorname{arg\,max}}
\newcommand{\sgn}{\operatorname{sgn}}
\newcommand{\TV}{\mathrm{TV}}

\allowdisplaybreaks[2]
\definecolor{lake}{RGB}{0,89,110}
\definecolor{rust}{RGB}{159,64,29}
\makeatletter
\ifdefined\pdfannot
  \ifnum\pdfoutput>0
    \newcommand*\HeatHeadingPos[2]{%
      \expandafter\gdef\csname HeatY@#1\endcsname{#2}}
    \AddToHook{cmd/addcontentsline/before}{%
      \pdfsavepos
      \protected@write\@auxout{}{%
        \string\HeatHeadingPos{\@currentHref}{\noexpand\the\noexpand\pdflastypos}}}
    \newcommand*\HeatRow[2]{%
      \begingroup
        \def\HeatTop{755}%
        \ifcsname HeatY@#2\endcsname
          \edef\HeatTop{\number\numexpr\csname HeatY@#2\endcsname/65782+29\relax}%
          \ifnum\HeatTop>770 \def\HeatTop{770}\fi
        \fi
        \hbox to 0pt{\kern-2pt%
          \pdfannot width \dimexpr\linewidth+10pt\relax height 9.9pt depth 3.35pt {%
            /Subtype /Link /Border [0 0 0] /H /I /F 4
            /Dest [\pdfpageref #1 \space 0 R /XYZ 0 \HeatTop\space null]}%
          \hss}%
      \endgroup}
    \newcommand*\HeatContentsLine[4]{%
      \csname l@#1\endcsname{\HeatRow{#3}{#4}#2}{\textcolor{blue!74!black}{#3}}}
  \fi
\fi
\makeatother
\begin{document}

\title{\bfseries Critical Heat Fluctuations and Equilibrium among  Firms}
\author{Paramahansa Pramanik$^{1,2}$}
\date{\small
$^{1}$Department of Mathematics and Statistics, University of South Alabama, Mobile, AL 36688, United States.\\
$^{2}$E-mail address: \texttt{{\color{blue}ppramanik@southalabama.edu}}}
\maketitle

\begin{abstract}
	\noindent In this paper we study how spatial fluctuations in a common random field affect equilibrium among surviving firms. The field satisfies a semilinear stochastic heat equation in dimension $d\ge3$ with regularized inverse-square spatial correlations and noise intensity $L^{-1/2}$, where $L=\log(1/\rho)$. For smooth bounded observables and a noise coefficient with a sufficiently small Lipschitz constant, we establish two fluctuation limits in mean square on the probability space. The leading fluctuation of the spatial average is Gaussian. After subtracting the linear response, we identify the next term as a weighted Wick square of the same Gaussian field. Under reflection symmetry, the linear response vanishes. At criticality, an entropy representation of the stopped control problem yields a random cubic equation for equilibrium. For the finite-population potential, the transition from quartic to Gaussian conditional laws occurs at population sizes of order $L^{2/3}$ for a nonzero linear response and $L^{4/3}$ for a quadratic response.
\end{abstract}


\begingroup
\ifdefined\HeatContentsLine\let\contentsline\HeatContentsLine\fi
\tableofcontents
\endgroup
\setstretch{1.32}

\section{Introduction}

We investigate how spatial fluctuations in the returns of firms survive aggregation and how strategic complementarities transmit these fluctuations to equilibrium when a public signal is governed by a semilinear stochastic heat equation. The novelty of our approach lies in establishing a direct connection between the first two orders of spatial fluctuations of the stochastic heat equation and the asymptotic behavior of equilibrium among surviving firms. This connection is important in probability since fluctuations that vanish under spatial averaging can have a substantial influence on equilibrium when the aggregate response approaches criticality. Consider two regions $D_+$ and $D_-$ offering the same expected return to a firm. Moving toward either region incurs a cost, and a firm that exits the market receives no terminal return. As the share of active firms in a region increases, the value of locating there increases, allowing a small difference in realized returns to influence the location choices of a substantial proportion of the market. Let $m$ denote the difference between the shares of surviving firms in $D_+$ and $D_-$. Under symmetry, $m=0$ constitutes an equilibrium of the averaged problem. We show that, at criticality, changing the functional dependence of terminal returns on the same public signal alters the scale of the equilibrium imbalance from $(\log(1/\rho))^{-1/6}$ to $(\log(1/\rho))^{-1/3}$, according to whether the first- or second-order spatial fluctuation governs the aggregate return.

The spatial weights are $\varphi_\pm=k\ind_{D_\pm}$, where $k(x)\,dx$ is the reference probability of remaining active and ending near $x$. We have $\int(\varphi_+-\varphi_-)=0$ and $\int(\varphi_++\varphi_-)=1-q<1$. The first relation removes a deterministic bias. The second keeps the probability $q$ of exit in the objective. The probabilistic issue arises before the optimization. Consider a scalar field $U^\rho$ with constant initial condition $a$ and dynamics $dU_t^\rho=\frac12\Delta U_t^\rho\,dt+L^{-1/2}\sigma(U_t^\rho)\,dW_t^\rho$ on $\Re^d$, $d\ge3$, $L=\log(1/\rho)$. The time-white noise $W^\rho$ has spatial covariance $P_{2\rho}R$, where $P_t=\exp(t\Delta/2)$ and $R(x)=|x|^{-2}$. For $T>0$, the variance integral at a point is $L^{-1}\int_0^T P_{2s+2\rho}R(0)\,ds=\log(1+T/\rho)/(2(d-2)L)$. Its limit is positive. For distinct $x,y$ the corresponding integral is bounded by $C_d L^{-1}\log(1+T/|x-y|^2)$. Consequently a typical pair of locations sampled from a density sees very little common noise even though each marginal retains an order-one fluctuation. A calculation with $\sigma(a)$ in place of $\sigma(U_t^\rho)$ overlooks the order-one fluctuations at the locations where the coefficient is evaluated. Let $F_f(a)$ be the limiting expectation of $f(U_T^\rho(x))$, for a bounded smooth $f$. \citet{DHL} identify the marginal law through a forward-backward stochastic differential equation in a logarithmic scale variable. For a bounded compactly supported weight $\phi$, our object is
$S_\rho(f,\phi)=\int\phi(x)\{f(U_T^\rho(x))-\E f(U_T^\rho(x))\}\,dx$.
A one-point law does not specify the order of $S_\rho(f,\phi)$. Even asymptotic independence at every pair of distinct points leaves open the leading rate of covariance decay. Here that rate must be determined twice. A second-order estimate must retain $o(L^{-1})$ in $L^2$ after spatial integration. The first coefficient is $F_f'(a)$ and the second is $F_f''(a)/2$. They differentiate the law with respect to its initial value. For nonlinear $\sigma$ this operation also differentiates the random propagation of the initial perturbation.

\subsection{A spatial limit at two orders}

Let $\bar\sigma=F_\sigma(a)$ and $Y_T(\phi)=\bar\sigma\int_0^T\int(P_{T-s}\phi)(z)\,W(ds,dz)$, where $W^\rho=P_\rho W$ for a common noise $W$. The coefficient $\bar\sigma$ is signed. Its sign is identifiable from the coupling with $W$. With $c_{f,\rho}=\partial_a\E f(U_T^{\rho,a}(0))$ and $\mathfrak u_\rho(\phi)=\int\phi(x)(U_T^\rho(x)-a)\,dx$, the two consequences are
\begin{align*}
 \sqrt L\,S_\rho(f,\phi)&=F_f'(a)Y_T(\phi)+o_{L^2}(1),\\
 L\{S_\rho(f,\phi)-c_{f,\rho}\mathfrak u_\rho(\phi)\}
 &=\tfrac12 F_f''(a)\,{:}Y_T^2{:}(\phi)+o_{L^2}(1).
\end{align*}
Let $\mathfrak H$ denote the Gaussian Hilbert space associated with $W$ and $I_j^W$, $j\ge1$, the corresponding multiple Wiener integrals. Both limiting random variables $Z_1=F_f'(a)Y_T(\phi)=I_1^W(h_\phi)$ and $Z_2=\tfrac12F_f''(a){:}Y_T^2{:}(\phi)=I_2^W(g_\phi)$, with $h_\phi\in\mathfrak H$ and $g_\phi\in\mathfrak H^{\odot2}$, are defined on the original probability space $(\Omega,\cF,\P)$, preserving their joint dependence on any additional exposure $X\in L^2(\Omega,\sigma(W),\P)$. Orthogonality of the first two Wiener chaoses yields $\operatorname{Cov}(Z_1,Z_2)=\E[Z_1Z_2]=0$, while independence of $Z_1$ and $Z_2$ is equivalent to $g_\phi\otimes_1h_\phi=0$ in $\mathfrak H$. We retain $c_{f,\rho}$ in the second-order expansion since $L(c_{f,\rho}-F_f'(a))\mathfrak u_\rho(\phi)=\sqrt L(c_{f,\rho}-F_f'(a))[\sqrt L\,\mathfrak u_\rho(\phi)]$. For $\|Y_T(\phi)\|_2>0$, the convergence $\sqrt L\,\mathfrak u_\rho(\phi)\to Y_T(\phi)$ in $L^2(\Omega)$ requires $c_{f,\rho}-F_f'(a)=o(L^{-1/2})$ to justify this replacement. Under $a=0$, $\sigma(-v)=\sigma(v)$ and $f(-v)=f(v)$ for every $v\in\mathbb R$, the distributional identity $U_T^{\rho,-b}(0)\stackrel{d}{=}-U_T^{\rho,b}(0)$ implies $c_{f,\rho}=\left.\partial_b\E[f(U_T^{\rho,b}(0))]\right|_{b=0}=0$ for every $\rho\in(0,1)$. Consequently, the uncompensated spatial observable satisfies $LS_\rho(f,\phi)\xrightarrow{L^2(\Omega)}\tfrac12F_f''(0){:}Y_T^2{:}(\phi)$ as $\rho\downarrow0$. Write $C_T(z)=\bar\sigma^2\int_0^T P_{2s}R(z)\,ds$ for $z\ne0$. Then $C_T(0)=+\infty$ if $\bar\sigma\ne0$, yet $\int_{|z|\le1}|C_T(z)|^j\,dz<\infty$ for every finite $j\ge1$. The centered square of a smoothed field has a limit after testing, with covariance kernel $2C_T^2$. The difficult step is to recover this kernel from the nonlinear dynamics. At times close to $T$, $U_t^\rho(x)$ is not a small perturbation of $a$ in any norm that controls point evaluation uniformly in $\rho$. An expansion in powers of $U_T^\rho(x)-a$ with an absolute pointwise remainder fails even for a sinusoidal $f$ and additive noise.

A further question concerns which spatial observations are permissible. For a finite signed measure $\nu$ the first-order bound involves $\iint\log(1+T/|x-y|^2)\,|\nu|(dx)|\nu|(dy)$ in Proposition~\ref{prop:HFenergy}. A point mass violates this bound. For $\chi\in C_c^\infty$ with $|\chi|_2>0$ and $\bar\sigma\ne0$, Proposition~\ref{prop:HSthreshold} identifies the precise frequency weight for the local square $\chi{:}Y_T^2{:}$. Its Fourier energy with weight $\log^{-\eta}(e+|\xi|^2)$ is finite almost surely exactly for $\eta>2$. The square is a random distribution even in a bounded market. Our argument conditions on the field at $t_*=T-h$, $h=L^{-4}$. Averaging against $\phi$ reduces the $L^2$ size of the noise discarded by conditional expectation to $O(\sqrt{h/L})$. Over the last interval, the heat flow of the incoming perturbation $\eta=U_{t_*}^\rho-a$ satisfies a different estimate, of order $\{(1+\log L)/L\}^{1/2}$ after multiplication by a small power of $s/h$, $0<s\le h$. The smallness is a consequence of smoothing the incoming data at positive times. Differentiating the restarted equation twice retains the effect of the entire last interval on the response coefficients. At second order the product of the two incoming fields has a random quadratic variation. A bound on its mean alone would leave an uncontrolled term in the spatial fluctuation. We estimate the centered variation, localize the two spatial arguments of the second derivative and identify the remaining adapted stochastic integral.

\subsection{Inclusion of the survival component in the response}

Our starting point in stochastic games is the distinction between individual optimization, cooperative selection and market clearing in Pramanik \cite{PramanikIGTR}. In the present model the public field is revealed before the private decisions. A firm changes the law $R$ of its stopped position $X$ to $Q$ at cost $H(Q\mid R)$. It earns $\log f(U_T^\rho(X_S))$ on the event $A=\{\tau>S\}$ of remaining in the market. Here $S$ is the length of the private decision period, $\tau$ is the first exit time and $f$ is strictly positive. The sign $g$ distinguishes two halves of the market on $A$ and vanishes on $A^c$. A population law $Q$ generates two quantities $s=Q(A)$ and $n=Q(g)$. The market imbalance among active firms is $m=n/s$ for $s>0$. For $J\ge0$ the derivative of the aggregate complementarity $Jn^2/(2s)$ in the direction $(ds,dn)$ equals $Jm\,dn-Jm^2\,ds/2$. Both terms affect the control. Only the first affects the odds between the two halves conditional on survival. Let $k$ be the reference density of surviving positions, $q=1-\int k$ and $B_\pm=\int_{\{\pm x_1>0\}}k(x)f(U_T^\rho(x))\,dx$. Define $y=\lambda+\tfrac12\log(B_+/B_-)$, with $\lambda$ an external incentive. The optimal law at an announcement $m$ is a path integral with normalizer $Z(m)=q+2\sqrt{B_+B_-}\exp(-Jm^2/2)\cosh(y+Jm)$. Consistency requires $\operatorname{arctanh}m-Jm=y$. This equation separates the random relative return $y$ from the random level $2\sqrt{B_+B_-}$. The latter reappears in survival, profit and the number of effective participants in a finite market. Dropping the term $-Jm^2/2$ from the individual reward leaves the consistency equation unchanged but changes all three quantities.

At $J=1$ and $y=0$ the first two derivatives of $\operatorname{arctanh}m-Jm$ vanish at $m=0$. For $y$ of order $r$, the balances $m^3\asymp r$ and $(J-1)m\asymp r$ identify $m\asymp r^{1/3}$ and $J-1\asymp r^{2/3}$ away from exceptional signals. Taking $r=L^{-1/2}$ or $L^{-1}$ gives different critical windows. With $J=1+c r^{2/3}$, $\lambda=\ell r$ and $y/r\to H$, all rescaled roots are governed by $x^3/3-cx=H$. If $c>0$, three roots occur for $|H|<2c^{3/2}/3$. The field therefore determines a probability of multiplicity, a maximizing branch and a distribution of local sensitivity. At $c=0$ the selected root is $\sgn(H)|3H|^{1/3}$. For $c>0$ the probability of multiplicity converges to $\P(|H|<2c^{3/2}/3)$. A return with an even part $f_e$ and a small odd perturbation $\kappa_\rho f_o$ has a transition at $|\kappa_\rho|\sqrt L\asymp1$ under the nondegeneracy conditions of Proposition~\ref{prop:mixmarket}.

\subsection{Related works}

The path-integral control of dynamic profit in \cite{PP64,PP63,PP45,PramanikIGTR,PP15} motivates the choice of a reference law and an exponential terminal weight. In the present setting the coefficient of the quadratic drift cost is matched to the reference covariance. This gives an exact variational identity on path space, in the spirit of \cite{Kappen,BD,Lehec}. The position of a firm is allowed to hit the boundary. The density of its stopped path contains the paths that exit as well as those that survive. The stochastic interactions of two firms and the entry and signaling models of \cite{PP04,PP06} motivate a distinction between the information at entry and the subsequent private innovations. Distribution-dependent preferences and price complementarities \cite{PP08,PP30,PP31} suggest using the share of active firms as a state variable. Here the common shock is a spatial integral whose scale is derived from the noise law. In a model of replacement after losses \cite{PP05,PP07} a firm could resume trading. We use irreversible exit on $[0,S]$.

Mean field games and McKean-Vlasov control distinguish the response to a prescribed population from an optimization over population laws \cite{LL,CD,CL,Lacker,DPT}. With absorption, a subprobability carries both the active mass and its distribution. The control of conditioned processes \cite{AHL}, games with past absorptions \cite{CF,CGL}, common noise in bank runs \cite{BC} and singular feedback through hitting times \cite{HLS,NS} illustrate different ways in which that mass enters the dynamics. A further distinction concerns the mechanism of killing. Hard killing and mimicking \cite{CLhard}, nonlinear Feynman-Kac costs \cite{CLL}, soft killing and particle approximation \cite{CDsoft}, control with absorption \cite{CJS} and Fleming-Viot systems \cite{Jettkant,TN} give several approaches to enforcing or representing conditioning. Our private particles are stopped permanently. The public noise is exogenous and the interaction occurs through the terminal conditional law. At prescribed active mass $u$ and composition $z$, the optimal law is a mixture of the reference exit law and two tilted terminal bridges with weights $1-u,u(1+z)/2,u(1-z)/2$. Under logarithmic magnification of the last part of the private clock the likelihood on survival converges to $D_\alpha^f=\E_\beta[f(\Gamma^{a,1}(1))\mid\beta_s,\ s\le\alpha]/F_f(a)$ for $\alpha\in[0,1]$. Proposition~\ref{prop:quotaend} identifies $2u\E_\beta[D_\alpha^f\log D_\alpha^f]$ as the limiting mean cumulative squared difference of the optimal drifts with and without the spatial weight, at the same quotas.
\citet{CTZ} give a weak maximum principle for conditional McKean-Vlasov control and study both a Schr\"odinger problem with killing and potential games. We use their separation of conditional distribution and survival probability. Our potential is the perspective $Jn^2/(2s)$ added to a concave entropy term. At the critical coupling strict curvature in the composition direction is lost. Global selection then requires comparing branches. The reduction here uses finite-entropy changes of measure \cite{Follmer,Leonard12}, the geometry of information projections \cite{Csiszar} and the conditional bridge decomposition \cite{Leonard14,HT}. The potential structure is related to \cite{HS,CH}. Neither a uniqueness assumption for the global response nor differentiability of the exit time is needed.

The heat equation is interpreted using martingale measures \cite{Walsh,Dalang,Khosh}. Without logarithmic attenuation the inverse-square noise in the linear multiplicative equation leads to the singular model of Mueller and Tribe \cite{MuellerTribe}. Kuzgun and Tao \cite{KT} analyze its averages under simultaneous changes in space and time. Our observation window remains bounded and the intensity changes with the regularization. For integrable or more rapidly decaying correlations, the fluctuation results of Gu and Li \cite{GuLi} and Gerolla, Hairer and Li \cite{GHL} explain the role of the effective noise coefficient. In the long-range case a product of first moments can survive at two separated locations. A rank-two observable requires an additional cancellation and a centered product estimate even after this coefficient has been determined.
Logarithmic scalings also occur in two-dimensional disorder \cite{CSZ17,CSZ23}. The forward-backward description of  \citet{DG}, the renormalization analysis in \cite{DGR} and the fluctuation theorems in \cite{Tao,DGEW} treat spatial regularizations with a different covariance structure. In the setting of \cite{DGEW} a noise component independent of the original driver can enter the limit. Here we obtain strong convergence on the driving space. \citet{Castillo} analyze two-dimensional correlations with a logarithmically modulated inverse-square tail. In $d\ge3$ the local integrability of $|x|^{-2}$ permits the explicit bridge estimates used below. Section 1.3 of \cite{DHL} identifies spatial fluctuation results as a direction beyond its one-point theorem. We use that theorem at constant initial conditions. We impose stronger smoothness and smallness assumptions to resolve two spatial orders.

Spatial central limit theorems for the heat equation \cite{HNV,HNVZ,CKNP} and the Malliavin methods in \cite{Nualart,NP} provide useful comparisons for the covariance argument. The role of the first nonvanishing derivative recalls the Hermite rank in \cite{DobrushinMajor,BreuerMajor}. In our nonlinear model the differentiated quantity is the expectation under a family of generally non-Gaussian one-point laws. A projection onto Hermite polynomials of a single Gaussian variable does not by itself identify the response. We use the solvable additive case to distinguish the two calculations. The last step concerns finite populations. The critical quartic law for mean field spins is classical \cite{EN}. Random external fields can change fluctuation behavior \cite{Amaro}, and the size of a growing block matters even at zero external field \cite{GLS}. In the path ensemble considered here, both the effective field and the base probability of activity are functions of a single environment. The interaction is divided by the realized number of survivors. At the critical population size the conditional limiting law involves a random linear coefficient and a deterministic limiting fraction of survivors. For $Nr^{4/3}\to\gamma<\infty$ the exponent in the limiting density is $p_*(\gamma^{3/4}Hx+c\sqrt\gamma\,x^2/2-x^4/12)$, where $p_*$ is the limiting active fraction. For $Nr^{4/3}\to\infty$ the limiting conditional variance at the selected root $w$ becomes $1/[p_*(w^2-c)]$ on the scale $\sqrt N r^{1/3}$. The Gaussian count coordinate requires a random centering. This differs from drawing independent paths from the law of a maximizing firm. We quantify the distinction below.

\subsection{Main contributions}

First, we derive an $L^2$ expansion for nonlinear spatial observations of a critical semilinear stochastic heat equation. Theorems~\ref{thm:ew} and~\ref{thm:wick} identify the derivative of the limiting marginal expectation, the finite-resolution linear compensation and the second derivative multiplying the Wick square. The spatial weights can change sign and can have a jump across the interface of two regions. The same driving noise realizes both limits, so the statement also determines joint exposures. Second, we solve a conditional control and equilibrium problem for a firm with a killed position. Theorems~\ref{thm:control} and~\ref{thm:cusp} give the entire equilibrium set, the branch selected by the potential and the limiting values of the survival and profit increments. The sign of the realized heat contrast controls the selected branch. A market with a vanishing first response has a smaller equilibrium imbalance and a narrower critical interval for $J$. Finally, we derive a joint limit for the count and composition of surviving firms under an entropy-penalized empirical potential. Theorem~\ref{thm:ensemble} identifies the transition at $Nr^{4/3}\asymp1$. Path sampling for estimating the two regional integrals has a separate threshold at $nr^2\asymp1$. For $nr^2\to\infty$, Proposition~\ref{prop:samplepremium} gives errors of orders $n^{-1/2}$ and $r^{1/3}n^{-1/2}$ for two estimates of the same profit increment. In a game with independent strategies and zero interaction in the absence of active rivals, the probability that all rivals exit produces a further threshold of order $|\log r|$.

\subsection{Organization of the paper}

Section 2 specifies the noise, the stopped control problem and the five main results. Section 3 examines examples, the two response coefficients and estimation of the path integrals. Section 4 proves the spatial fluctuation results by conditional expansion and analysis of the centered product. Section 5 derives the equilibrium and its critical limit, then studies constrained allocations and clearing prices. Section 6 treats the finite population potential, its conditional laws and the independent-strategy interpretation.

\section{Preliminaries and main results}

\subsection{Notations}

We use $d\in\N$, $d\ge3$, $T,S\in(0,\infty)$, $0<\rho<e^{-1}$ and $L=\log(1/\rho)$. Limits in $\rho$ refer to $\rho\downarrow0$. The Euclidean norm is $|\cdot|$, the inner product is $x\cdot y$, $B(x,r)$ is the open ball of radius $r$ and $I_d$ is the identity on $\Re^d$. Lebesgue measure is denoted by $dx$. For $j\in\N_0$, $C_b^j(\Re)$ consists of functions with bounded continuous derivatives through order $j$, including the function itself. For $\phi\in L^1(dx)\cap L^\infty(dx)$ write $|\phi|_p=\|\phi\|_{L^p(dx)}$. We use the test class $\mathcal T$ of bounded Borel functions with compact support, identified up to Lebesgue null sets when tested against densities. Write $\langle\phi,\psi\rangle=\int\phi(x)\psi(x)\,dx$ for an integrable product. The same pairing denotes distributional evaluation if the first argument is a distribution. Spatial integrals without a domain extend over $\Re^d$. We use $(\Omega,\mathcal F,\P)$ for the public noise, $\E$ for its expectation and $\|Z\|_p=(\E|Z|^p)^{1/p}$ for $p\ge1$. Write $\mathfrak c Z=Z-\E Z$, $Z_\rho=o_{L^p}(a_\rho)$ if $\|Z_\rho\|_p/a_\rho\to0$ for deterministic $a_\rho>0$ and $Z_\rho=O_{\P}(a_\rho)$ if the ratios are tight. A probability law $Q$ acts on functions by $Q(F)=\int F\,dQ$. We distinguish averaging over the private path at given public information, denoted by $Q(F)$, from averaging the resulting random variable over the field, denoted by $\E Q(F)$. Two conditionings occur in the same problem. The signal is given when a firm chooses its control. The conditional distribution of the active population under that control is $Q(\,\cdot\mid A)$ for an event $A$ in the private path space. For probability measures $Q,R$ write $H(Q\mid R)=\int\log(dQ/dR)\,dQ$ if $Q\ll R$, and $H(Q\mid R)=+\infty$ otherwise, with $0\cdot\log0=0$. The notation $H$ without measure arguments will also stand for the limiting random incentive in the fourth theorem. For probabilities $\|Q-R\|_{\TV}=\sup_E|Q(E)-R(E)|$. A signed measure $\xi$ has variation measure $|\xi|$, so $|Q-R|(\Omega')=2\|Q-R\|_{\TV}$ on the underlying space $\Omega'$. For compact nonempty sets $E,F\subset\Re$, $d_{\rm H}(E,F)=\max\{\sup_{u\in E}\inf_{v\in F}|u-v|,\sup_{v\in F}\inf_{u\in E}|u-v|\}$. Constants denoted by $C$ may change from line to line. Their dependence on parameters held constant in the relevant limit is suppressed.

\subsection{The public field and its one-point law}

Let $G_t(x)=(2\pi t)^{-d/2}\exp(-|x|^2/(2t))$, $P_tv=G_t*v$ for $t>0$, and $P_0v=v$. For a pair of real test functions define
$\mathfrak r(\phi,\psi)=\iint\phi(x)\psi(y)R(x-y)\,dx\,dy$, $R(z)=|z|^{-2}$.
The function $R$ is locally integrable for $d>2$ and positive definite as a distribution by $R(z)=\int_0^\infty e^{-b|z|^2}\,db$. With $\widehat\phi(\xi)=\int e^{-i\xi\cdot x}\phi(x)\,dx$, its Fourier transform is $a_d|\xi|^{2-d}$, $a_d=2^{d-2}\pi^{d/2}\Gamma((d-2)/2)$. The completion of $C_c^\infty(\Re^d)$ under $\mathfrak r$ is denoted by $\mathcal H_R$. In fact,
$\mathfrak r(|\phi|,|\psi|)\le |\phi|_1\{|\psi|_1+|\psi|_\infty\int_{|x|\le1}|x|^{-2}\,dx\}$.
Approximation by truncation and convolution therefore includes the elementary spatial tests used below.

\begin{definition}
Let $W$ be isonormal over $L^2(\Re_+,\mathcal H_R)$ with the completed natural time filtration $(\mathcal F_t)_{t\ge0}$. Its action on deterministic tests satisfies $\E[W(u)W(v)]=\int_0^\infty\mathfrak r(u_s,v_s)\,ds$. For a predictable integrand $u$, $W(u)$ denotes the martingale measure integral, extended by the isometry $\E|W(u)|^2=\E\int_0^\infty\mathfrak r(u_s,u_s)\,ds$. Set $W^\rho(u)=W(P_\rho u)$, where $P_\rho$ acts in space. The covariance kernel is $R_\rho=P_{2\rho}R$ and the cross kernel for $\rho,\rho'$ is $P_{\rho+\rho'}R$. We use the notation $W(ds,dz)$ and $W^\rho(ds,dz)$ for these integrators.
\end{definition}

\begin{assumption}
The initial condition is a deterministic constant $a\in\Re$. The coefficient $\sigma$ belongs to $C_b^4(\Re)$ and satisfies $\|\sigma'\|_\infty\le\sqrt{d-2}/1000$. The observation $f$ belongs to $C_b^4(\Re)$.
\end{assumption}

\noindent For $b\in\Re$ let $U^{\rho,b}$ denote the predictable mild solution. Starting at $U_0^{\rho,b}=b$, it satisfies
$U_t^{\rho,b}(x)=b+L^{-1/2}\int_0^t\int G_{t-s}(x-y)\sigma(U_s^{\rho,b}(y))\,W^\rho(ds,dy)$.
We write $U^\rho=U^{\rho,a}$. For each $\rho>0$ the kernel $R_\rho$ is bounded and $\int_0^T(P_{2s}R_\rho)(0)\,ds<\infty$. The isometry and Picard iteration give existence and uniqueness in bounded second-moment norms on compact time intervals \cite{Walsh,Dalang}. Translation invariance gives a stationary spatial field at each $t$. All uses of $U_T^\rho(X_S)$ are with a jointly measurable version. Two versions agreeing $\P$-a.s.\ at each spatial point agree for $dx$-a.e.\ $x$, $\P$-a.s., by Fubini. The surviving reference endpoint has a density and admissible path laws are absolutely continuous, so terminal payoffs agree for these versions. The small constant in the assumption leaves room for high moment estimates of the tangent kernel. We make no assertion of optimality of this bound. We recall the scale equation in \cite[Proposition 2.1 and Theorem 1.1]{DHL}. On an auxiliary probability space with standard one-dimensional Brownian motion $\beta$ denote expectation by $\E_\beta$. The pair $(\Gamma,\mathcal J)$ solves
\begin{align*}
 \Gamma^{b,Q}(s)&=b+\int_0^s\mathcal J(Q-u,\Gamma^{b,Q}(u))\,d\beta_u,
       &&0\le s\le Q\le1,\\
 \mathcal J(v,b)&=\{2(d-2)\}^{-1/2}\E_\beta[\sigma(\Gamma^{b,v}(v))],
       &&0\le v\le1,\ b\in\Re .
\end{align*}
The letter $Q$ here is a scale horizon. In the control problem $Q$ will denote a probability measure. The decoupling function is the unique solution in the spatially Lipschitz class of \cite{DHL} under the stated smallness assumption. For $t>0$ and observables $f$ let
$F_{f,\rho,t}(b)=\E f(U_t^{\rho,b}(0))$,
$F_{f,v}(b)=\E_\beta f(\Gamma^{b,v}(v))$ and $F_f(b)=F_{f,1}(b)$.
The one-point theorem yields $F_{f,\rho,t}(b)\to F_f(b)$ at each constant $b$ and each $t>0$. With $f=\sigma$ this gives $\bar\sigma=F_\sigma(a)=\sqrt{2(d-2)}\,\mathcal J(1,a)$. The auxiliary driver $\beta$ describes a law. It introduces no additional independent noise in our spatial limits.

\subsection{Spatial fluctuations and the linear compensation}

For $\phi\in\mathcal T$ define $Y_t(\phi)=\bar\sigma W(\ind_{[0,t]}(s)P_{t-s}\phi)$, $t>0$, and $Y_0(\phi)=0$. For $s,t>0$ and $\phi,\psi\in\mathcal T$, the covariance is
$\bar\sigma^2\int_0^{s\wedge t}\mathfrak r(P_{s-u}\phi,P_{t-u}\psi)\,du$.
At equal times $T$ the spatial covariance $C_T$ has Fourier transform
$\widehat C_T(\xi)=a_d\bar\sigma^2(1-e^{-T|\xi|^2})|\xi|^{-d}$
off $\xi=0$. If $\bar\sigma\ne0$ and $\phi\ne0$ in $L^1$, this gives $\E Y_T(\phi)^2>0$. At high frequency the radial integral of $\widehat C_T$ diverges logarithmically. For $\epsilon>0$ write $(P_\epsilon Y_T)(x)=Y_T(G_\epsilon(x-\cdot))$, using the extension to $L^1\cap L^\infty$.

\begin{theorem}\label{thm:ew}
Under Assumption 2.1, $F_f$ is twice continuously differentiable. For every $\phi\in\mathcal T$, with $b_f=F_f'(a)$,
$\sqrt L\,S_\rho(f,\phi)\to b_fY_T(\phi)$ in $L^2(\P)$.
The convergence holds jointly for any finite collection of such tests and observables on the common realization of $W$. Moreover $\sqrt L\,\mathfrak u_\rho(\phi)\to Y_T(\phi)$ in $L^2(\P)$.
\end{theorem}

\noindent Here $S_\rho(f,\phi)=\langle\phi,\mathfrak c f(U_T^\rho)\rangle$ and $\mathfrak u_\rho(\phi)=\langle\phi,U_T^\rho-a\rangle$. We retain the finite-resolution centering for arbitrary $\phi$. If $\int\phi=0$, the uncentered and centered observations agree identically by stationarity. This is the cancellation used for the market contrast.

\begin{definition}
For $\phi\in\mathcal T$ let
$ {:}Y_T^2{:}(\phi)=\lim_{\epsilon\downarrow0}\int\phi(x)\{(P_\epsilon Y_T)(x)^2-\E(P_\epsilon Y_T)(x)^2\}\,dx$
in $L^2(\P)$, when the limit exists. The integrand is centered separately at each $\epsilon$. 
\end{definition}

\begin{theorem}\label{thm:wick}
Under Assumption 2.1 the tested square exists and, with $c_{f,\rho}=F'_{f,\rho,T}(a)$,
$L\{S_\rho(f,\phi)-c_{f,\rho}\mathfrak u_\rho(\phi)\}\to \tfrac12 F_f''(a)\,{:}Y_T^2{:}(\phi)$
in $L^2(\P)$ for $\phi\in\mathcal T$, jointly with Theorem~\ref{thm:ew}. If $a=0$ and $\sigma,f$ are even, then $c_{f,\rho}=0$ for all $\rho$. For $\bar\sigma\ne0$ and $\phi\in\mathcal T$ with $|\phi|_1>0$, the tested square is non-Gaussian with a smooth bounded density. Under these conditions, if $\phi$ takes both signs on sets of positive Lebesgue measure, its support in law is $\Re$.
\end{theorem}

\begin{corollary}[A covariance at the next order]
Write $D_\rho(f,\phi)=S_\rho(f,\phi)-c_{f,\rho}\mathfrak u_\rho(\phi)$. For $f_1,f_2$ as above and $\phi,\psi\in\mathcal T$,
\begin{align*}
 L^2\E[D_\rho(f_1,\phi)D_\rho(f_2,\psi)]&\longrightarrow
 \frac{F_{f_1}''(a)F_{f_2}''(a)}2\iint\phi(x)\psi(y)C_T(x-y)^2\,dx\,dy,\\
 L^{3/2}\E[S_\rho(f_1,\phi)D_\rho(f_2,\psi)]&\longrightarrow0 .
\end{align*}
\end{corollary}

\begin{remark}
The second theorem identifies a measured residual. It does not expand $\sqrt L\,\mathfrak u_\rho$ itself to one further order. In a nonlinear equation the next fluctuation of the identity observable can contribute at order $L^{-1}$ even when its limiting marginal expectation has zero second derivative. Subtraction of the actual linear observation avoids an unwarranted replacement by a limiting Gaussian variable at this precision.
\end{remark}

\subsection{An entropy control problem with an absorbing boundary}

Let $D=B(0,1)$ and let $X$ be the coordinate process of a continuous path starting at zero in $\overline D$, constant from its first hit of $\partial D$ onward. The reference law $R$ on this path space is that of standard $d$-dimensional Brownian motion stopped at $\tau=\inf\{t\ge0:X_t\notin D\}$, observed until $S$. We take $\inf\varnothing=\infty$. The symbol $R$ acting on events or paths is distinct from the covariance function $R(x)$ acting on spatial differences. The private motion under $R$ is independent of $W$. Let $A=\{\tau>S\}$, $q=R(A^c)$, $D_\pm=\{x\in D:\pm x_1>0\}$ and $g=\ind_A\sgn(X_S^1)$ with $\sgn(0)=0$. The measure $R(A,X_S\in dx)=k(x)\,dx$ has density $k(x)=p_D(S,0,x)$ on $D$, extended by zero outside, where $p_D$ is the Dirichlet heat kernel of $\Delta/2$. Then $0\le k\le G_S$, $0<q<1$, $k$ is radial and strictly positive in $D$, and $\int_{D_\pm}k=(1-q)/2$. These properties follow from the killed semigroup, positivity and rotational invariance \cite{Doob}. The hyperplane $x_1=0$ carries no surviving mass under any law absolutely continuous with respect to $R$.

\begin{assumption}
In addition to Assumption 2.1 suppose $\inf_v f(v)>0$. Before the private interval $[0,S]$ begins, the firms observe $U_T^\rho$. The field stays unchanged during this interval. The reference law, the complementarity $J\ge0$ and the external incentive $\lambda\in\Re$ are common knowledge. The parameters $J,\lambda$ can depend deterministically on $\rho$. 
\end{assumption}

\begin{definition}
For each field realization let $\mathcal Q=\{Q\ll R:H(Q\mid R)<\infty\}$, $s_Q=Q(A)$, $n_Q=Q(g)$ and $m_Q=n_Q/s_Q$ on $s_Q>0$. The profit at a prescribed market composition $m\in[-1,1]$ is
$\Pi(Q,m)=Q[\ind_A\{\log f(U_T^\rho(X_S))+(\lambda+Jm)g-Jm^2/2\}]-H(Q\mid R)$.
An equilibrium is a law $Q\in\mathcal Q$ with $s_Q>0$ maximizing $\Pi(\cdot,m_Q)$ with $m_Q$ held constant in the optimization. A maximizing equilibrium solves the population problem with potential
$\mathcal V(Q)=Q[\ind_A\{\log f(U_T^\rho(X_S))+\lambda g\}]+Jn_Q^2/(2s_Q)-H(Q\mid R)$,
where $n_Q^2/s_Q=0$ at $s_Q=0$. 
\end{definition}

\noindent The equilibrium in Definition 2.3 is a conditional mean field equilibrium. For $\mu_Q=Q(X_S\in\cdot\mid A)$, $m_Q=\int_D\sgn(x_1)\,\mu_Q(dx)$, so the distribution enters through a bounded measurable functional of the normalized surviving law. The action is a private change of path law. It does not change the law of $W$. If $Q$ carries a weak drift $\alpha$ up to $S\wedge\tau$, the canonical energy representation below identifies the entropy with $\tfrac12 Q\int_0^{S\wedge\tau}|\alpha_t|^2\,dt$ for the canonical drift.  Define $B_\pm:=\int_{D_\pm}k(x)f(U_T^\rho(x))\,dx$, $b_\rho=2\sqrt{B_+B_-}$ and $y=\lambda+\tfrac12\log(B_+/B_-)$. The deterministic bounds $(1-q)\inf f/2\le B_\pm\le(1-q)\sup f/2$ keep both logarithms finite. The letter $b_\rho$ refers to a geometric mean, while $b_f$ refers to an initial-value derivative. Write $G_m=\ind_A\{\log f(U_T^\rho(X_S))+(\lambda+Jm)g-Jm^2/2\}$ for the terminal reward.
\begin{theorem}\label{thm:control}
Let $J\ge0$, $\lambda\in\Re$. Almost surely in the public field, every announcement $m\in[-1,1]$ admits a unique optimal law $Q_m$, with density $e^{G_m}/Z(m)$ relative to $R$, profit $\log Z(m)$ and survival probability $p(m)=1-q/Z(m)$, where
$Z(m)=q+b_\rho\,e^{-Jm^2/2}\cosh(y+Jm)$.
The control on $t<S\wedge\tau$ is $\nabla\log h_m(t,X_t)$, where $h_m(t,x)$ is the expectation of $e^{G_m}$ for an uncontrolled path started at $(t,x)$ and stopped at the boundary. The entire equilibrium set consists of the $Q_m$ indexed by $m\in\mathcal M=\{z\in(-1,1)\colon \operatorname{arctanh}z-Jz=y\}$. The maximum potential is $\max_{m\in[-1,1]}\log Z(m)$. Its optimizing laws are the equilibria at $\max\mathcal M$ for $y>0$, at $\min\mathcal M$ for $y<0$ and at both extremes for $y=0$, counting coincident choices once. 
\end{theorem}

\subsection{The random critical window}

For the next theorem use $\varphi_\pm=k\ind_{D_\pm}$, $\phi_0=\varphi_+-\varphi_-$, $2B_*=(1-q)F_f(a)$ and $p_*=2B_* /(q+2B_*)$. The two fluctuation regimes are $(r,\mathcal Z(\varphi))=(L^{-1/2},b_fY_T(\varphi))$ with $b_f\bar\sigma\ne0$, and $(r,\mathcal Z(\varphi))=(L^{-1},\tfrac12 F_f''(0){:}Y_T^2{:}(\varphi))$ under the symmetry assumptions of Theorem~\ref{thm:wick} with $F_f''(0)\bar\sigma\ne0$. Write $\delta=r^{1/3}$, $H=\ell+\mathcal Z(\phi_0)/(2B_*)$, $\mathcal X_c(h)=\{x\in\Re\colon x^3/3-cx=h\}$, $V_{c,h}(x)=hx+cx^2/2-x^4/12$.

\begin{theorem}\label{thm:cusp}
For $c,\ell\in\Re$, $J=1+c\delta^2$ and $\lambda=\ell r$, $y/r\to H$ in $L^2$, and $H$ has an absolutely continuous law. The distance between $\delta^{-1}\mathcal M$ and $\mathcal X_c(H)$ tends to zero in probability for the Hausdorff metric.  Pair $m$ and $x$ by increasing rank on that event. Uniformly over the paired roots,
\begin{align*}
&\left(\frac m\delta,\frac{\log Z(m)-\log Z(0)}{\delta^4},
\frac{p(m)-p(0)}{\delta^4},\delta^2\partial_\lambda m\right)
-\left(x,p_* V_{c,H}(x),p_*(1-p_*) V_{c,H}(x),\frac1{x^2-c}\right)
\longrightarrow 0
\end{align*}
in probability, with derivatives taken along the local equilibrium branches. Any maximizing equilibrium, divided in its $m$ coordinate by $\delta$, converges in probability to the almost surely unique maximizer of $V_{c,H}$ on $\Re$. The reference $m=0$ in $Z(0),p(0)$ is an announcement in the same random environment.
\end{theorem}

\begin{corollary}
For the scaling of Theorem~\ref{thm:cusp}, the probability of three equilibria tends to $\P(|H|<2c^{3/2}/3)$ if $c>0$ and is zero if $c\le0$ for all sufficiently large $L$. At $c=0$ the unique equilibrium satisfies $m/\delta\to\sgn(H)|3H|^{1/3}$ in probability.
\end{corollary}

\begin{remark}
The comparison $Z(m)/Z(0)$ keeps the same realized signal in both terms. It removes the common change of the level $b_\rho$. A comparison with $q+2B_*$ would generally contain a larger term from the level and a deterministic error in the one-point approximation. The survival factor in the fourth theorem describes an absolute change of probability.
\end{remark}

\subsection{The empirical potential and its conditional law}

The finite population problem uses a law of $N$ paths. Conditional on $W$, the criterion for this law is the expected empirical potential summed over all participants, with the entropy of the joint law relative to the independent reference paths subtracted. Each active path contributes one terminal score. The interaction is computed from all the active paths in the sample. Below $A_i$ and $g_i$ refer to the event and the sign on path $i$, and $X^i$ denotes its coordinate. If everyone exits we assign zero interaction. The term $\ind_{A_i}\log f(U_T^\rho(X_S^i))$ is zero on exit even if the coordinate was stopped at the boundary. For $N$ paths set $K=\sum_i\ind_{A_i}$, $M=\sum_i g_i$, $m_N=M/K$ on $\{K>0\}$ and $m_N=0$ elsewhere. Let $\Pi_N$ be the probability kernel with density
$\mathcal C_N^{-1}\exp\{\sum_i\ind_{A_i}\log f(U_T^\rho(X_S^i))+\lambda M+JKm_N^2/2\}$
relative to $R^{\otimes N}$, with $\mathcal C_N$ the conditional normalizer. The public field retains its original distribution. Write $m^\star$ for the largest maximizing equilibrium index, $w=\argmax_x V_{c,H}(x)$ on its uniqueness event, $p_\rho=b_\rho/(q+b_\rho)$ and $v_*=p_*(1-p_*)$.

\begin{theorem}\label{thm:ensemble}
In either regime of Theorem~\ref{thm:cusp}, let $N\to\infty$, $\rho\downarrow0$, $N\delta^4\to\gamma\in[0,\infty]$. Under $\Pi_N$ the conditional law of
$\big(d_N(m_N-a_N),(K-Nu_N)/\sqrt N\big)$
converges weakly in probability, with all polynomial moments, to $\nu_\gamma\otimes\mathcal N(0,v_*)$.
For $\gamma<\infty$ take $(d_N,a_N,u_N)=(N^{1/4},0,p_\rho)$. Then
$\nu_\gamma(dx)=I_\gamma^{-1}\exp\{p_*V_{c\sqrt\gamma,\gamma^{3/4}H}(x)\}\,dx$,
with $I_\gamma$ the integral of the numerator, and
$\mathcal C_N/[N^{1/4}(q+b_\rho)^N]\to\sqrt{p_*/(2\pi)}\,I_\gamma$
in probability. For $\gamma=\infty$ take
$(d_N,a_N,u_N)=(\sqrt N\,\delta,m^\star,p(m^\star))$.
Then $\nu_\infty=\mathcal N(0,[p_*(w^2-c)]^{-1})$,
$\delta\mathcal C_N/Z(m^\star)^N\to(w^2-c)^{-1/2}$ in probability and $m_N/\delta\to w$ in joint probability. 
\end{theorem}

\noindent Here conditional weak convergence in probability of random laws $\mu_N$ to $\mu$ means $\mu_N(v)-\mu(v)\to0$ in probability for every bounded continuous $v$. The moment assertion is conditional convergence in probability of integrals of polynomials. It entails no assumption that inverse powers of the limiting random curvature are integrable over the public field. Stable convergence relative to $\mathcal F_T$ means $\E[B\mu_N(v)]\to\E[B\mu(v)]$ for every bounded $\mathcal F_T$-measurable $B$ and bounded continuous $v$ \cite{Aldous,JS}. In the Gaussian regime the first coordinate has a random variance. The limiting conditional count variance is constant in both regimes.

\begin{remark}
Conditional on a realized field, the empirical potential maximizer is generally a dependent law of paths. If each firm instead draws a private path independently from $Q_{m^\star}$, the signs conditional on the number of active firms are independent and their empirical mean has fluctuations of order $N^{-1/2}$ at positive limiting survival probability. The quartic limit pertains to the joint law $\Pi_N$. Section 6 treats incentives to deviate from an independent profile separately.
\end{remark}

\section{Discussion and examples}

\subsection{Two profit schedules on the same market}

Consider two markets with identical spatial allocation $k(x)\,dx$, reference path law $R$ and public information generated by $W$. In the first market, the local profit $\pi_{\rm dir}(u)$ increases with the signal $u$ in a neighborhood of $u=0$, while in the second market, $\pi_{\rm tar}(u)$ attains a local maximum at $u=0$, penalizing deviations of either sign. Let $a=0$, $d=3$, $\sigma\equiv1$ and consider the exponential weights $f_{\rm dir}(u)=2+\sin u$ and $f_{\rm tar}(u)=2+\cos u$, with corresponding profit functions $\pi_j(u)=\log f_j(u)$, $j\in\{\mathrm{dir},\mathrm{tar}\}$. Here $\pi_{\rm dir}'(0)=1/2$, $\pi_{\rm tar}'(0)=0$ and $\pi_{\rm tar}''(0)=-1/3$. For every $x\in\mathbb R^3$, $U_T^{\rho,0}(x)\sim N(0,v_\rho)$, where $v_\rho=(2L)^{-1}\log(1+T/\rho)\to1/2$ as $\rho\downarrow0$. For $Z\sim N(0,1)$ and $b\in\mathbb R$, the identity $\E[\exp\{i(b+\sqrt{v_\rho}Z)\}]=\exp\{ib-v_\rho/2\}$ yields $F_{f_{\rm dir}}(b)=2+e^{-1/4}\sin b$ and $F_{f_{\rm tar}}(b)=2+e^{-1/4}\cos b$. Consequently, $(F_{f_{\rm dir}}'(0),F_{f_{\rm dir}}''(0))=(e^{-1/4},0)$ and $(F_{f_{\rm tar}}'(0),F_{f_{\rm tar}}''(0))=(0,-e^{-1/4})$. For $\phi_0(x)=k(x)\sgn(x_1)$, the respective limiting contributions of the public field to the equilibrium equation are $H_{\rm dir}=e^{-1/4}Y_T(\phi_0)/[2(1-q)]$ and $H_{\rm tar}=-e^{-1/4}{:}Y_T^2{:}(\phi_0)/[2(1-q)(2+e^{-1/4})]$. The random variable $H_{\rm dir}$ is centered Gaussian, with $\operatorname{Var}(H_{\rm dir})=e^{-1/2}\E[Y_T(\phi_0)^2]/[4(1-q)^2]$, while $H_{\rm tar}\in\mathcal H_2(W)$, the second homogeneous Wiener chaos associated with $W$. Under the reflection $\mathcal R(x_1,x_2,x_3)=(-x_1,x_2,x_3)$, $k\circ\mathcal R=k$, $\phi_0\circ\mathcal R=-\phi_0$ and $W\circ\mathcal R\stackrel{d}{=}W$, implying $(H_{\rm dir},H_{\rm tar})\stackrel{d}{=}(-H_{\rm dir},-H_{\rm tar})$. Hence $H_{\rm tar}\stackrel{d}{=}-H_{\rm tar}$. Writing $A_\pm={:}Y_T^2{:}(k\ind_{D_\pm})$, we obtain ${:}Y_T^2{:}(\phi_0)=A_+-A_-$ and $\sgn(H_{\rm tar})=-\sgn(A_+-A_-)$. A region with greater realized quadratic exposure is consequently less attractive to firms operating near the target. Moreover, $Y_T(\phi_0\circ\mathcal R)^2=Y_T(\phi_0)^2$, while ${:}Y_T^2{:}(\phi_0\circ\mathcal R)=-{:}Y_T^2{:}(\phi_0)$, yielding $\E[H_{\rm tar}\mid Y_T(\phi_0)^2]=0$. The squared aggregate $Y_T(\phi_0)^2$ therefore fails to recover the signed quadratic contrast between $D_+$ and $D_-$.

\begin{example}
Let $C^\rho(z)=\int_0^T P_{2s+2\rho}R(z)\,ds$ and $\zeta_\rho=C^\rho/L$. For directions $x,y$ with $z=x-y$, the joint characteristic function of the centered pair $U_T^\rho(x),U_T^\rho(y)$ at $(u,v)$ is $\exp\{-v_\rho(u^2+v^2)/2-uv\zeta_\rho(z)\}$. Hence the exact covariance of the two sine observations is $e^{-v_\rho}\sinh(\zeta_\rho(z))$ and the covariance of the two cosine observations is $e^{-v_\rho}\{\cosh(\zeta_\rho(z))-1\}$. The mixed covariance vanishes. For $z\ne0$ the first covariance multiplied by $L$ tends to $e^{-1/2}C_T(z)$, and the second multiplied by $L^2$ tends to $e^{-1/2}C_T(z)^2/2$. In fact $|\zeta_\rho(z)|\le v_\rho$, $|C^\rho(z)|\le C\log(1+T/|z|^2)$, and for every $p<\infty$ the last bound is in $L^p_{\rm loc}$. Integrating the two formulas against $\phi_0(x)\phi_0(y)$ recovers the variance constants without using a stochastic Taylor expansion.
\end{example}

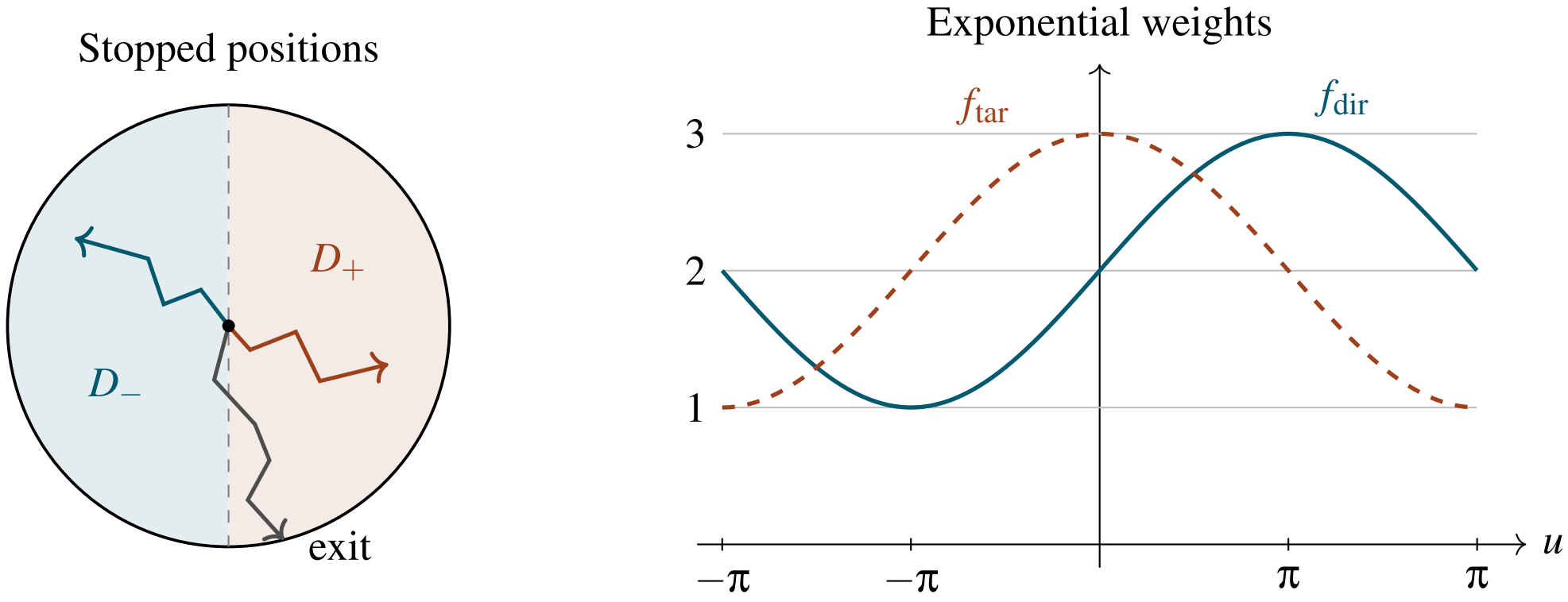
\begin{figure}[tbp]
\centering
\begin{tikzpicture}[font=\small]
\begin{scope}[xshift=-4.15cm]
\fill[lake!11] (90:1.84) arc (90:270:1.84) -- cycle;
\fill[rust!11] (-90:1.84) arc (-90:90:1.84) -- cycle;
\draw[line width=.7pt] (0,0) circle (1.84);
\draw[gray,dashed] (0,1.84)--(0,-1.84);
\draw[->,line width=.95pt,lake] (0,0) --(-.23,.3)--(-.54,.18)--(-.67,.56)--(-1.28,.73);
\draw[->,line width=.95pt,rust] (0,0)--(.18,-.2)--(.56,-.05)--(.76,-.46)--(1.33,-.32);
\draw[->,line width=.95pt,black!70] (0,0)--(-.12,-.45)--(.22,-.82)--(.34,-1.12)--(.16,-1.45)--(.46,-1.7815);
\fill (0,0) circle(1.5pt);
\node[lake] at (-.93,-.51) {$D_-$};
\node[rust] at (.92,.53) {$D_+$};
\node[anchor=west] at (.53,-1.83) {exit};
\node[above] at (0,1.99) {Stopped positions};
\end{scope}
\begin{scope}[xshift=3.1cm,x=1cm,y=1.14cm,yshift=-1.82cm]
\draw[->] (-3.35,0)--(3.55,0) node[right] {$u$};
\draw[->] (0,-.17)--(0,3.51);
\foreach \x/\l in {-3.14159/-\pi,-1.5708/-\pi/2,1.5708/\pi/2,3.14159/\pi}
 {\draw (\x,.046)--(\x,-.046) node[below] {$\l$};}
\foreach \y/\l in {1/1,2/2,3/3}
 {\draw[black!25] (-3.14,\y)--(3.14,\y);\node[left] at (-3.14,\y) {$\l$};}
\draw[domain=-3.14159:3.14159,lake,line width=1pt,samples=110] plot (\x,{2+sin(\x r)});
\draw[domain=-3.14159:3.14159,rust,line width=1pt,samples=110,dashed] plot (\x,{2+cos(\x r)});
\node[lake] at (2.02,3.26) {$f_{\rm dir}$};
\node[rust] at (-.97,3.2) {$f_{\rm tar}$};
\node at (0,3.79) {Exponential weights};
\end{scope}
\end{tikzpicture}
\caption{A planar section of the unit ball and two reward schedules. The position paths are schematic. Only paths still inside at time $S$ supply a sign. On the right the two curves give $2+\sin u$ and $2+\cos u$ on $[-\pi,\pi]$.}
\end{figure}

\subsection{A genuinely semilinear pair of examples}

The previous calculation exploits additivity. To see that both regimes persist without a Gaussian solution, let $\sigma_\eta(v)=1+\eta\cos v$ for $|\eta|\le10^{-4}$, with $d=3$. Use a superscript $[\eta]$ on the marginal expectations and public field. The variation of the stochastic propagator with the initial condition now contributes to both coefficients. A small perturbation argument at the level of the marginal laws alone could fail for their derivatives. We give a uniform comparison before passing to the marginal limit.

\begin{lemma}
For this family, $|F_{\sigma_\eta}^{[\eta]}(0)-1|\le|\eta|$ and, for $f=f_{\rm dir}$ or $f=f_{\rm tar}$,
$|(F_f^{[\eta]})'(0)-(F_f^{[0]})'(0)|\le 10|\eta|$ and
$|(F_f^{[\eta]})''(0)-(F_f^{[0]})''(0)|\le 40|\eta|$.
For $0<|\eta|\le10^{-4}$ the two market scales in Theorem~\ref{thm:cusp} occur for the same nonconstant diffusion coefficient. The first derivative for the target schedule is zero at every resolution.
\end{lemma}

\begin{proof}
Write $\mathcal I Z(t,x)=L^{-1/2}\int_0^t\int G_{t-s}(x-y)Z(s,y)\,W^\rho(ds,dy)$ and $[Z]_p=\sup_{0\le t\le T,x}\|Z(t,x)\|_p$. Work initially with $L$ large enough that $\log(1+T/\rho)\le2L$. For $p=2,4$ the moment inequality of Lemma~\ref{lem:HFweight} before time weighting gives
$[\mathcal I Z]_p^2\le(p-1)\log(1+T/\rho)[Z]_p^2/(2L)\le(p-1)[Z]_p^2$.
In fact one can use this estimate for any $p\ge2$ by applying It\^o's formula to the integral with its terminal time held constant. Denote the field from $b$ by $V^\eta=U^{\rho,b,[\eta]}$, suppressing $(t,x)$ in the products. On the common noise space $V^\eta-V^0=\eta\mathcal I[\cos(V^\eta)]$, hence $[V^\eta-V^0]_2\le|\eta|$ uniformly in $b$. The first two derivatives of the constant-initial-data map, justified by Lemma~\ref{lem:HFdiff}, are
$D^\eta=1-\eta\mathcal I[\sin(V^\eta)D^\eta]$ and
$E^\eta=-\eta\mathcal I[\sin(V^\eta)E^\eta+\cos(V^\eta)(D^\eta)^2]$.
Their norms satisfy $[D^\eta]_4\le 1+\sqrt3|\eta|[D^\eta]_4$ and $[D^\eta-1]_4\le\sqrt3|\eta|/(1-\sqrt3|\eta|)$. Moreover, $[E^\eta]_2\le|\eta|([E^\eta]_2+[D^\eta]_4^2)$ yields $[E^\eta]_2\le|\eta|/[(1-|\eta|)(1-\sqrt3|\eta|)^2]$.
Hence $[D^\eta]_4\le2$, $[D^\eta-1]_4\le 2|\eta|$ and $[E^\eta]_2\le2|\eta|$. For clarity the derivative formulas can also be checked at the difference quotient level. With $V_z$ the field from $b+z$, $(V_z-V^\eta)/z$ solves the first linear equation with $\sin(V^\eta)$ replaced by $\int_0^1\sin(V^\eta+t(V_z-V^\eta))\,dt$. Its $[\cdot]_8$ norm is bounded by $(1-\sqrt7|\eta|)^{-1}$. The difference from $D^\eta$ in $[\cdot]_4$ is at most $\sqrt3|\eta|(1-\sqrt3|\eta|)^{-1}[V_z-V^\eta]_8[D^\eta]_8$. This tends to zero uniformly in $b$. In the difference of the two tangent equations divided by $z$, the product
$z^{-1}(\sin V_z-\sin V^\eta)D^\eta$
tends in $[\cdot]_2$ to $\cos(V^\eta)(D^\eta)^2$ by the same bound and $|\sin(v+u)-\sin v-u\cos v|\le u^2/2$. The coefficient multiplying the difference quotient of $D^\eta$ converges against $E^\eta$ by H\"older's inequality and the analogous bound $[E^\eta]_4\le\sqrt3|\eta|[D^\eta]_8^2/(1-\sqrt3|\eta|)$. Absorption of the remaining term yields convergence to $E^\eta$. Write $Z=V^\eta(T,0)$, $Z_0=V^0(T,0)$, $D=D^\eta(T,0)$, $E=E^\eta(T,0)$ in this calculation only. Since $|f^{(i)}|\le1$ for $i=1,2,3$, the errors of the first and second derivatives of the finite-time expectations are bounded respectively by
$\E(|D-1|+|Z-Z_0|)$ and
$\E(|D-1||D+1|+|Z-Z_0|+|E|)$.
The latter is at most $2|\eta|(2+1)+|\eta|+2|\eta|=9|\eta|$. These inequalities also control signed linear combinations of the two schedules. For instance, the error in the derivative of $F_{f_{\rm dir}+\xi f_{\rm tar},\rho,T}^{[\eta]}$ at $b=0$ does not involve $\xi$, since the $\xi$ term is even as a function of $b$. The corresponding second derivative of the odd part vanishes by the same reflection. Passing to the derivatives of the limiting expectations by Lemma~\ref{lem:HFmass} and its constant-time version gives the asserted bounds, with room in both constants. The bound on $F_{\sigma_\eta}^{[\eta]}$ follows from $|\sigma_\eta-1|\le|\eta|$. For the target schedule, $(V^{\eta,-b},W)$ and $(-V^{\eta,b},-W)$ have the same joint distribution by uniqueness and the evenness of $\sigma_\eta$. Hence the expectation of the even observation is even in $b$, including at finite $\rho$. The inequalities $e^{-1/4}-10^{-3}>0$ and $e^{-1/4}-4\cdot10^{-3}>0$ separate the two nonzero coefficients from zero, as claimed.
\end{proof}

\begin{remark}
A first derivative of the payoff at the mean position would give $1$ for the directional schedule and a second derivative $-1$ for the target schedule. Even at $\eta=0$ these would miss the factor $e^{-1/4}$. A price quoted in units of $\log f$ has an additional normalization through $F_f(0)$.
\end{remark}

\subsection{Competition between even and odd responses}

A return that is approximately even can have a contribution from both limits. The scale at which an asymmetry becomes detectable can be computed without a rate in the one-point theorem. For $a=0$ and even $\sigma$ choose $f_e,f_o\in C_b^4$ with $f_e$ even, $\inf f_e>0$, $f_o$ odd and $F_{f_e}''(0)F_{f_o}'(0)\bar\sigma\ne0$. Consider the terminal weight $f^{(\rho)}=f_e+\kappa_\rho f_o$, where $\kappa_\rho\to0$ deterministically. For all sufficiently small $\rho$ these weights have the common lower bound $\inf f_e/2$. Their mean under the centered public field equals $\mu_\rho=\E f_e(U_T^\rho(0))$ exactly. Write $\mu=F_{f_e}(0)$, $d_o=F_{f_o}'(0)$, $d_e=F_{f_e}''(0)/2$, $a_\rho=L^{-1}+|\kappa_\rho|L^{-1/2}$ and $t_\rho=\kappa_\rho\sqrt L$. In this subsection $a_\rho$ is an amplitude and $t_\rho$ is a coefficient ratio.

\begin{proposition}\label{prop:mixmarket}
If $t_\rho\to t\in[-\infty,\infty]$, then
$a_\rho^{-1}S_\rho(f^{(\rho)},\phi)\to Z_t(\phi)=\alpha_t d_e{:}Y_T^2{:}(\phi)+\beta_t d_oY_T(\phi)$ in $L^2$, where $\alpha_t=1/(1+|t|)$, $\beta_t=t/(1+|t|)$ at finite $t$, and $(\alpha_{\pm\infty},\beta_{\pm\infty})=(0,\pm1)$. For the signed market weight $\phi_0$, $Z_t(\phi_0)$ has a symmetric, everywhere positive smooth density, and is Gaussian exactly at $|t|=\infty$. With $r=a_\rho$, $2B_*=(1-q)\mu$, $H=\ell+Z_t(\phi_0)/(2B_*)$ the conclusions of Theorems~\ref{thm:cusp} and~\ref{thm:ensemble} hold for $f^{(\rho)}$.
\end{proposition}

\begin{proof}
	By the linearity of $f\mapsto S_\rho(f,\phi)$ and the identities $a_\rho=L^{-1}(1+|t_\rho|)$ and $t_\rho=\kappa_\rho\sqrt L$, we obtain $a_\rho^{-1}S_\rho(f^{(\rho)},\phi)=(1+|t_\rho|)^{-1}LS_\rho(f_e,\phi)+t_\rho(1+|t_\rho|)^{-1}\sqrt L S_\rho(f_o,\phi)$, where $\alpha_{t_\rho}=(1+|t_\rho|)^{-1}$, $\beta_{t_\rho}=t_\rho(1+|t_\rho|)^{-1}$ and $|\alpha_{t_\rho}|+|\beta_{t_\rho}|=1$. Under $a=0$ and $\sigma(-v)=\sigma(v)$, uniqueness of the mild solution implies $U^{\rho,-b}(W)=-U^{\rho,b}(-W)$ as random fields. Since $W\stackrel{d}{=}-W$, $f_e(-v)=f_e(v)$ and $f_o(-v)=-f_o(v)$, we have $F_{f_e,\rho,T}(-b)=F_{f_e,\rho,T}(b)$ and $F_{f_o,\rho,T}(-b)=-F_{f_o,\rho,T}(b)$, whence $F_{f_e,\rho,T}'(0)=F_{f_o,\rho,T}(0)=0$ for every $\rho>0$. Theorems~\ref{thm:ew} and~\ref{thm:wick} yield $\|LS_\rho(f_e,\phi)-d_e{:}Y_T^2{:}(\phi)\|_2+\|\sqrt L S_\rho(f_o,\phi)-d_oY_T(\phi)\|_2\to0$ on the original probability space. Since $(\alpha_{t_\rho},\beta_{t_\rho})\to(\alpha_t,\beta_t)$, including $(\alpha_{\pm\infty},\beta_{\pm\infty})=(0,\pm1)$, the triangle inequality gives $\|a_\rho^{-1}S_\rho(f^{(\rho)},\phi)-Z_t(\phi)\|_2\to0$. Let $\iota(x_1,x_2,\ldots,x_d)=(-x_1,x_2,\ldots,x_d)$ and $\mathcal I g=g\circ\iota$. The rotational invariance of $R$ and $G_s$ implies $\|\mathcal I g\|_{\mathcal H_R}=\|g\|_{\mathcal H_R}$, $P_s\mathcal I=\mathcal I P_s$ and $W\circ\mathcal I\stackrel{d}{=}W$. Moreover, $k\circ\iota=k$ and $\phi_0\circ\iota=-\phi_0$, implying $(Y_T(\phi_0),{:}Y_T^2{:}(\phi_0))\stackrel{d}{=}(-Y_T(\phi_0),-{:}Y_T^2{:}(\phi_0))$ and consequently $Z_t(\phi_0)\stackrel{d}{=}-Z_t(\phi_0)$. For $|t|<\infty$, let $O$ be a ball containing $\overline D$ and consider the self-adjoint Hilbert--Schmidt operator $\mathcal K_{\alpha_t d_e\phi_0}=\alpha_t d_e\mathcal R_T^{1/2}\mathcal L_{\phi_0}\mathcal R_T^{1/2}$ on $E_O$. By Lemma~\ref{lem:HSoperator}, an orthonormal eigenbasis $(e_j)_{j\ge1}$, completed by an orthonormal basis of $\ker\mathcal K_{\alpha_t d_e\phi_0}$, gives $\mathcal K_{\alpha_t d_e\phi_0}e_j=u_je_j$, $v_j=\beta_t d_o\langle\mathcal R_T^{1/2}\phi_0,e_j\rangle_O$ and $N_j=\mathcal G_O(e_j)\stackrel{\mathrm{i.i.d.}}{\sim}\mathcal N(0,1)$. Therefore, $Z_t(\phi_0)=\sum_{j\ge1}\{u_j(N_j^2-1)+v_jN_j\}$ in $L^2(\P)$, with $\sum_{j\ge1}(2u_j^2+v_j^2)=2\|\mathcal K_{\alpha_t d_e\phi_0}\|_{\mathrm{HS}}^2+\beta_t^2d_o^2\|\mathcal R_T^{1/2}\phi_0\|_{E_O}^2<\infty$. Since $\alpha_t d_e\ne0$ and $|\{x\in O:\phi_0(x)>0\}|\,|\{x\in O:\phi_0(x)<0\}|>0$, the spectral argument of Proposition~\ref{prop:HSlaw} yields $\#\{j:u_j>0\}=\#\{j:u_j<0\}=\infty$. Let $Z^{(n)}=\sum_{j=1}^n\{u_j(N_j^2-1)+v_jN_j\}$ and $M=\sup_{j\ge1}|u_j|\in(0,\infty)$. Independence of $(N_j)_{j\ge1}$ and completion of squares yield $$\log\E e^{zZ^{(n)}}=\sum_{j\le n}\left[-zu_j-\tfrac12\log(1-2zu_j)+\frac{z^2v_j^2}{2(1-2zu_j)}\right],$$ and $$\big|\E e^{i\xi Z^{(n)}}\big|=\prod_{j\le n}\left[(1+4\xi^2u_j^2)^{-1/4}\exp\left\{-\frac{\xi^2v_j^2}{2(1+4\xi^2u_j^2)}\right\}\right].$$ For $|z|<(4M)^{-1}$, the inequalities $|2zu_j|\le1/2$ and $|1-2zu_j|^{-1}\le2$ give $\left|-zu_j-\tfrac12\log(1-2zu_j)+z^2v_j^2/[2(1-2zu_j)]\right|\le C|z|^2(u_j^2+v_j^2)$. Hence the logarithmic series converges absolutely and uniformly on $|z|<(4M)^{-1}$. For $|z|<(8M)^{-1}$, $\sup_{n\ge1}\E|e^{zZ^{(n)}}|^2=\sup_{n\ge1}\E e^{2\operatorname{Re}(z)Z^{(n)}}<\infty$, and $Z^{(n)}\to Z_t(\phi_0)$ in $L^2(\P)$ implies $\E e^{zZ^{(n)}}\to\E e^{zZ_t(\phi_0)}$ by uniform integrability. Differentiating the limiting logarithmic series at $z=0$ yields $\operatorname{cum}_4(Z_t(\phi_0))=\left.\partial_z^4\log\E e^{zZ_t(\phi_0)}\right|_{z=0}=48\sum_{j\ge1}(u_j^4+u_j^2v_j^2)>0$, excluding Gaussianity for every finite $t$. For each $k\ge1$, choose distinct indices $j_1,\ldots,j_k$ satisfying $\prod_{l=1}^k|u_{j_l}|>0$. Writing $\chi_t(\xi)=\E e^{i\xi Z_t(\phi_0)}$, passage to the limit in the characteristic function gives $|\chi_t(\xi)|\le\prod_{l=1}^k(1+4\xi^2u_{j_l}^2)^{-1/4}\le C_k(1+|\xi|)^{-k/2}$. For every $m\in\mathbb N_0$, choosing $k>2(m+1)$ yields $\int_{\mathbb R}|\xi|^m|\chi_t(\xi)|\,d\xi<\infty$. Fourier inversion gives a density $p_t\in C_b^\infty(\mathbb R)$ satisfying $p_t^{(m)}(x)=(2\pi)^{-1}\int_{\mathbb R}(-i\xi)^me^{-i\xi x}\chi_t(\xi)\,d\xi$. To establish strict positivity, select $j_+,j_-$ with $u_{j_+}>0>u_{j_-}$ and write $X_j=u_j(N_j^2-1)+v_jN_j=u_j(N_j+v_j/(2u_j))^2-b_j$, where $b_j=u_j+v_j^2/(4u_j)$ for $j\in\{j_+,j_-\}$. The respective densities $g_+$ and $g_-$ are continuous and strictly positive on $(-b_{j_+},\infty)$ and $(-\infty,-b_{j_-})$. For any compact interval $K\subset\mathbb R$, choose $M_K>\max\{-b_{j_+},\sup K+b_{j_-}\}$ and $I_K=[M_K,M_K+1]$. Then $\inf_{x\in K}(g_+*g_-)(x)\ge\inf_{u\in I_K}g_+(u)\inf_{v\in K-I_K}g_-(v)>0$. For $\mathcal U=\sum_{j\notin\{j_+,j_-\}}X_j$, independence gives $\mathcal U\perp\!\!\!\perp(X_{j_+},X_{j_-})$ and $\P(|\mathcal U|\le A)>0$ for some $A<\infty$. Consequently, $\operatorname*{ess\,inf}_{x\in K}p_t(x)\ge\P(|\mathcal U|\le A)\inf_{v\in K+[-A,A]}(g_+*g_-)(v)>0$, and continuity of $p_t$ yields $p_t(x)>0$ for every $x\in\mathbb R$. For $t=\pm\infty$, $Z_{\pm\infty}(\phi_0)=\pm d_oY_T(\phi_0)\sim\mathcal N(0,d_o^2\langle\phi_0,\mathcal R_T\phi_0\rangle_O)$, where $d_o^2\langle\phi_0,\mathcal R_T\phi_0\rangle_O>0$ by injectivity of $\mathcal R_T$ and $\|\phi_0\|_{E_O}>0$. For the market equilibrium, let $B_{0,\rho}=(1-q)\mu_\rho/2$ and $D_{\pm,\rho}=(B_\pm-B_{0,\rho})/a_\rho=a_\rho^{-1}S_\rho(f^{(\rho)},\varphi_\pm)$. The preceding joint convergence implies $(D_{+,\rho},D_{-,\rho})\to(Z_t(\varphi_+),Z_t(\varphi_-))$ in $L^2(\P;\mathbb R^2)$ and $B_\pm\to B_*=(1-q)\mu/2>0$ in $L^2(\P)$. Since $\inf f^{(\rho)}\ge\inf f_e/2$ for all sufficiently small $\rho$, there exist deterministic constants $0<b_0<b_1<\infty$ satisfying $b_0\le B_\pm\le b_1$. Writing $\Lambda_\rho=\int_0^1[uB_++(1-u)B_-]^{-1}\,du$, we obtain $b_1^{-1}\le\Lambda_\rho\le b_0^{-1}$, $\Lambda_\rho\xrightarrow{\P}B_*^{-1}$ and $\log B_+-\log B_-=a_\rho\Lambda_\rho(D_{+,\rho}-D_{-,\rho})$. For $r=a_\rho$ and $\lambda=\ell r$, uniform integrability of $|D_{+,\rho}-D_{-,\rho}|^2$ yields $y/r=\ell+\tfrac12\Lambda_\rho(D_{+,\rho}-D_{-,\rho})\xrightarrow{L^2(\P)}\ell+Z_t(\phi_0)/(2B_*)=H$. Moreover, $b_\rho=2\sqrt{B_+B_-}\xrightarrow{\P}2B_*$ and $p_\rho=b_\rho/(q+b_\rho)\xrightarrow{\P}2B_* /(q+2B_*)=p_*$, with $0<\inf_\rho p_\rho\le\sup_\rho p_\rho<1$ for sufficiently small $\rho$. Theorem~\ref{thm:control} applies conditionally on each realization of the positive weight $f^{(\rho)}(U_T^\rho(\cdot))$. For $\delta=r^{1/3}$, $J=1+c\delta^2$ and $h_\rho=y/r$, the equilibrium equation becomes $\operatorname{arctanh}m-(1+c\delta^2)m=\delta^3h_\rho$. Since $H$ admits an everywhere positive smooth density, $\P(H\in\mathcal B_c\cup\{0\})=0$. Every sequence $\rho_n\downarrow0$ admits a subsequence $(\rho_{n_j})_{j\ge1}$ along which $(h_{\rho_{n_j}},p_{\rho_{n_j}})\to(H,p_*)$ almost surely. On $\{H\notin\mathcal B_c\cup\{0\}\}$, Lemma~\ref{lem:branches} applies pathwise, yielding convergence of the ordered equilibrium branches, their normalized values, survival probabilities and sensitivities to the corresponding quantities indexed by $\mathcal X_c(H)$. For $N\delta^4\to\gamma<\infty$ and $N\delta^4\to\infty$, the deterministic estimates of Lemmas~\ref{lem:Equartic} and~\ref{lem:Elocal}, respectively, apply along the same subsequence, including their polynomially weighted integrability bounds. The subsequence criterion yields convergence in probability along the original sequence. Finally, for every bounded $\sigma(W)$-measurable random variable $V$ and every $\psi\in C_b(\mathbb R^2)$, writing $\Xi_N=(d_N(m_N-a_N),(K-Nu_N)/\sqrt N)$ and $\nu=\nu_\gamma\otimes\mathcal N(0,v_*)$, boundedness and conditional weak convergence imply $\E[V\Pi_N(\psi(\Xi_N))]\to\E[V\int_{\mathbb R^2}\psi(z)\,\nu(dz)]$, establishing the asserted stable convergence and completing the conclusions of Theorems~\ref{thm:cusp} and~\ref{thm:ensemble}.
\end{proof}

\begin{example}
For $f_e(u)=2+\cos u$, $f_o(u)=\sin u$ and $\kappa_\rho=L^{-b}$ with $b>0$, $a_\rho\sim L^{-b-1/2}$ if $b<1/2$, $a_\rho=2L^{-1}$ if $b=1/2$ and $a_\rho\sim L^{-1}$ if $b>1/2$. The change in the weight is uniformly bounded by $L^{-b}$ in every case. Nevertheless for $b<1/2$ the odd term determines the entire limiting choice. At $b=1/2$ the two orders are correlated through their squares even though the variables themselves are uncorrelated. Indeed for the weight $\phi_0$ the independence criterion in Proposition~\ref{prop:HSmixed} would require $\phi_0(C_T*\phi_0)=0$ almost everywhere, contradicting $\int\phi_0(C_T*\phi_0)>0$.
\end{example}

\subsection{Higher cancellations in the additive benchmark}

There is a difficulty with using the order of the first nonzero derivative as a classification for every observable. The finite-resolution coefficients of the lower orders matter. In the additive case their dependence on $\rho$ is explicit, and the effect can be seen even with bounded analytic rewards. We give a calculation at arbitrary finite order. It supplies an independent check on both heat theorems and specifies what a further expansion would have to control in the semilinear case. Throughout this subsection $\sigma=s_0\ne0$ is constant and $a=0$. Take $v=s_0^2/(2(d-2))$, $v_{\rho,T}=v\log(1+T/\rho)/L=v+v\log(T+\rho)/L$ and $\mathfrak d=v\log T$. Let $\mathscr P_w f(b)=\E f(b+\sqrt w\,G)$ for $w>0$, $G\sim\mathcal N(0,1)$, and $\mathscr D_j(w)=\partial_b^j\mathscr P_w f(0)$. This scalar heat semigroup acts on the signal variable. The spatial heat semigroup still acts on $\Re^d$. Write $H_j(z;u)$ for the monic Hermite polynomial specified by
$\exp(tz-ut^2/2)=\sum_{j\ge0}H_j(z;u)t^j/j!$.
For $\epsilon>0$ the variance of $Y^\epsilon(x)=(P_\epsilon Y_T)(x)$ is $c_\epsilon=v\log(1+T/\epsilon)$. The normalization gives $U_T^\rho(x)=Y^\rho(x)/\sqrt L$ on our coupling. Set $Q_j^\epsilon(\phi)=\int\phi(x)H_j(Y^\epsilon(x);c_\epsilon)\,dx$.

\begin{proposition}\label{prop:higherrank}
Let $f$ be bounded and Borel and suppose $m\ge1$ is the smallest positive integer for which $\mathscr D_m(v)\ne0$. For each $j\ge1$ the random variable $Q_j^\epsilon(\phi)$ converges in $L^2$ to $Q_j(\phi)$, where $Q_1(\phi)=Y_T(\phi)$ and $Q_2(\phi)={:}Y_T^2{:}(\phi)$. For every $\phi\in\mathcal T$,
\begin{align*}
 L^{m/2}S_\rho(f,\phi)&\longrightarrow
 \mathscr D_m(v)
 \sum_{i=0}^{\lfloor(m-1)/2\rfloor}
 \frac{(\mathfrak d/2)^i}{i!(m-2i)!}\,Q_{m-2i}(\phi)
 &&\text{in }L^2,\\
 \E[Q_j(\phi)Q_k(\psi)]&=\ind_{\{j=k\}}\,j!\iint\phi(x)\psi(y) C_T(x-y)^j\,dx\,dy .
\end{align*}
For nonzero $\phi$ the highest-order term is nondegenerate. For the same nonzero test the limiting random variable is atomless.
\end{proposition}

\begin{proof}
For centered jointly Gaussian $(X_1,X_2)$ with variances $u_1,u_2$ and covariance $v_{12}$, multiplying the generating functions and integrating gives $\exp(t_1t_2v_{12})$. Comparing coefficients gives
$\E[H_j(X_1;u_1)H_k(X_2;u_2)]=\ind_{\{j=k\}}j!v_{12}^j$.
For $X_1=Y^\epsilon(x)$, $X_2=Y^{\epsilon'}(y)$, $v_{12}=s_0^2\int_0^TP_{2r+\epsilon+\epsilon'}R(x-y)\,dr$ is bounded by $C\log(1+T/|x-y|^2)$ off the diagonal. Every positive integer power of this bound is integrable on the product of two compact sets by polar coordinates. Dominated convergence applied to the mixed covariance and to the two variances proves the Cauchy property and the covariance formula. Each $Q_j$ belongs to the $j$th homogeneous Gaussian chaos since the integrals can be approximated in $L^2$ by finite sums in the same closed subspace. For $w>0$, differentiation of the Gaussian density yields
$\E[f(\sqrt w\,G)H_j(\sqrt w\,G;w)]=w^j\mathscr D_j(w)$.
The Gaussian polynomial system is complete. Indeed if $h$ is orthogonal to every polynomial, $z\mapsto\E[h(G)e^{zG}]$ is entire by Cauchy--Schwarz on compact sets, all its derivatives vanish at zero and Fourier inversion gives $h=0$ almost everywhere. The Hermite expansion, with the zero term removed and with $\phi$ integrated by Minkowski's inequality at each $\rho$, is therefore
$S_\rho(f,\phi)=\sum_{j\ge1}\mathscr D_j(v_{\rho,T})Q_j^\rho(\phi)/(j!L^{j/2})$.
For the tail let $d_\rho(z)=s_0^2\int_0^T P_{2r+2\rho}R(z)\,dr$. Since $0\le d_\rho(z)\le L v_{\rho,T}$, orthogonality and Parseval give
\begin{align*}
 L^m\left\|\sum_{j>m}
 \frac{\mathscr D_j(v_{\rho,T})}{j!L^{j/2}}Q_j^\rho(\phi)\right\|_2^2
 &\le L^m\iint|\phi(x)\phi(y)|
 \sum_{j>m}\frac{\mathscr D_j(v_{\rho,T})^2v_{\rho,T}^j}{j!}
 \left(\frac{d_\rho(x-y)}{L v_{\rho,T}}\right)^j\,dx\,dy\\
 &\le \frac{\|f\|_\infty^2}{L v_{\rho,T}^{m+1}}
 \iint|\phi(x)\phi(y)|d_\rho(x-y)^{m+1}\,dx\,dy
 =O(L^{-1}).
\end{align*}
The estimate covers the microscopic diagonal where the correlation can be close to one. For $1\le j\le m$ the heat identity is $\partial_w^i\mathscr D_j(w)=2^{-i}\mathscr D_{j+2i}(w)$ for $w>0$, with all derivatives bounded on $[v/2,2v]$ by integrable derivatives of Gaussian densities. If $m-j=2i$ then
$L^{(m-j)/2}\mathscr D_j(v_{\rho,T})=\mathscr D_m(v)(v\log(T+\rho)/2)^i/i!+O(L^{-1})$.
If $m-j=2i+1$, all terms through $i$ vanish and the corresponding scaled quantity is $O(L^{-1/2})$. This proves the asserted expansion, including $T=1$ for which $\mathfrak d=0$. For nondegeneracy, the Fourier transform of the covariance of $Y^\epsilon$ is the positive function $p_\epsilon(\xi)=e^{-\epsilon|\xi|^2}\widehat C_T(\xi)$ off zero. For each $\epsilon>0$ this belongs to $L^1$. The variance of $Q_m^\epsilon(\phi)$ is
$m!(2\pi)^{-md}\int |\widehat\phi(\xi_1+\cdots+\xi_m)|^2\prod_{i=1}^m p_\epsilon(\xi_i)\,d\xi_1\cdots d\xi_m$.
This is strictly positive by continuity and nonvanishing of $\widehat\phi$ somewhere, and is nondecreasing as $\epsilon\downarrow0$. Finally the highest order has a nonzero symmetric tensor in the $m$th Hilbert tensor power of the noise space, under the multiple-integral isometry \cite{Nualart}. By polarization some unit vector $e$ has nonzero pairing of that tensor with $e^{\otimes m}$. In an orthonormal basis starting at $e$, group the expansion by powers of $W(e)$. The coefficients are $L^2$ limits of finite sums of products of Hermite polynomials in the orthogonal noises, by Parseval. Conditional on those noises the whole limit is a polynomial in the independent $W(e)$ of degree $m$ with deterministic nonzero leading coefficient. Each real level has at most $m$ inverse images and the conditional law gives each level zero mass. Integration proves the assertion.
\end{proof}

\begin{example}
For $u>0$ write $A_u=\exp(-u^2v/2)$. Choose $f(x)=C+\sin x-\tfrac{A_1}{2A_2}\sin(2x)$ with $C>1+A_1/(2A_2)$. Then $\mathscr D_1(v)=\mathscr D_2(v)=0$, $\mathscr D_3(v)=3A_1$. The contrast at scale $L^{3/2}$ tends to $\tfrac12A_1Q_3(\phi_0)+\tfrac32A_1v\log(T)Y_T(\phi_0)$. At $T=1$ only the cubic term remains. At $T\ne1$ it is possible to remove the linear term by replacing the ratio $A_1/A_2$ in the schedule by $\exp(3v_{\rho,T}/2)$ before centering. These weights are positive for large $L$ with the same strict choice of $C$. In that case the first derivative is zero at the actual variance for every $L$. The Hermite tail bound is uniform for this family and the surviving third derivative tends to $3A_1$.
\end{example}

\begin{corollary}
For a weight as in Proposition~\ref{prop:higherrank} bounded below by a positive constant, the equilibrium and ensemble limits hold with $r=L^{-m/2}$, $2B_*=(1-q)\mathscr P_v f(0)$ and $H$ given by $\ell$ plus the displayed limit for $\phi_0$ divided by $2B_*$. The equilibrium scale is $L^{-m/6}$ and the population scale is $L^{2m/3}$. The latter is the scale for $N$ when $N\delta^4$ stays of order one.
\end{corollary}

\subsection{An exact finite population calculation}

We next hold the two integrated regional weights constant for each $N$. This isolates the approximation of a market by a continuous density from the approximation of a heat observation by its limiting field. Use $p=b_\rho/(q+b_\rho)\in(0,1)$ as a deterministic input, $J=1+cN^{-1/2}$ and $y=hN^{-3/4}$. For $k=K$ and $i=(k+M)/2$, the unnormalized probability divided by $(q+b_\rho)^N$ is
$w_N(k,i)=\binom Nk\binom ki(1-p)^{N-k}(p/2)^k
\exp\{y(2i-k)+J(2i-k)^2/(2k)\}$.
The interaction term at $k=0$ is zero. Denote the sum over $0\le i\le k\le N$ by $A_N$. To compute the $j$th moment of $N^{1/4}m_N$ multiply each term by $(N^{1/4}(2i-k)/k)^j$ for $k>0$, take zero at $k=0$ for $j>0$ and divide the resulting sum by $A_N$. These are finite sums of positive weights before insertion of a signed moment. They also allow a direct check of an order-one correction to the expected survivor count which disappears on the central limit scale.

\begin{proposition}
Let $p$ range over a compact subinterval of $(0,1)$ and $(c,h)$ over a compact set of $\Re^2$. Let $\nu$ have density $I^{-1}e^{pV(x)}$ on $\Re$, with $V=V_{c,h}$ and $I=\int e^{pV(x)}\,dx$. Define $W_1(x)=(h+cx)^2/2-x^3(h+cx)/3+x^6/45$. For $X_N=N^{1/4}m_N$ and $\iota(x)=x$, uniformly on these parameter sets,
\begin{align*}
 \frac{A_N}{N^{1/4}}&=\sqrt{\frac p{2\pi}} I
 \{1+N^{-1/2}(c/2+p\nu(W_1))+O(N^{-1})\},\\
 \Pi_N(X_N^j)&=\nu(\iota^j)+N^{-1/2}
 \{p\operatorname{Cov}_{\nu}(\iota^j,W_1)-\ind_{\{j=2\}}/p\}+O(N^{-1}),\hspace{.6em} j=1,2,\\
 \Pi_N(K)-Np&=(1-p)\{1/2+p\nu(V)\}+O(N^{-1/2}).
\end{align*}
\end{proposition}

\begin{proof}
Set $t=N^{-1/4}$ and $g_N(z)=\log\cosh(y+Jz)-Jz^2/2$, $l_N(z)=1-p+pe^{g_N(z)}$, $p_N(z)=pe^{g_N(z)}/l_N(z)$. For $B\sim{\rm Bin}(N,u)$ write $D_N(u)=\E\sqrt{B/N}$. The Gaussian identity $\sqrt{Jk/(2\pi)}\int_{\Re}e^{-Jkz^2/2+JzM}\,dz=e^{JM^2/(2k)}$ for $k\ge1$ and summation over $i$ give
$A_N=(1-p)^N+\sqrt{NJ/(2\pi)}\int l_N(z)^N D_N(p_N(z))\,dz$.
Under this integral the conditional law of $z$ given $(k,i)$ has mean $(2i-k)/k$ and variance $1/(Jk)$. Let $U=z/t$ in the integral and take $U=0$ on $K=0$. Writing $a(x)=h+cx$ and expanding $\log\cosh(tx+t^3a(x))$ through degree six yields, for $|x|\le N^{1/40}$,
\begin{align*}
 g_N(tx)&=t^4V(x)+t^6W_1(x)+O(t^8(1+|x|^8)),\\
 l_N(tx)^N&=e^{pV(x)}
 \left\{1+t^2p W_1(x)+O\big(t^4(1+|x|^{12})\big)\right\},\\
 p_N(tx)&=p+t^4p(1-p)V(x)+O(t^6(1+|x|^8)).
\end{align*}
Indeed $N g_N(tx)^2=O(t^4(1+|x|^8))$, and $t^2(1+|x|^6)=o(1)$ there. On the complement the bounds used in Lemma~\ref{lem:Equartic} give an integrable majorant $Ce^{-b|x|^4}$ up to $|tx|=\epsilon$. For $\epsilon\le|tx|\le A$ the factor $l_N(tx)^N$ is at most $e^{-b_\epsilon N}$ by $\log\cosh z< z^2/2$ away from zero. On $|tx|>A$ use $D_N(p_N(tx))\le\sqrt{p_N(tx)}\le C e^{-b|tx|^2}$ together with $l_N(tx)^N\le e^{-bN}$. These bounds remain negligible after multiplication by any polynomial in $x,N$. For $u$ in a compact subinterval of $(0,1)$, the event $|B/N-u|>u/2$ has exponentially small probability by the binomial moment generating function. For example, writing $B=\sum_{j=1}^N I_j$ with independent indicators and $V=B/N-u$, the exponential bound $\P(|V|\ge b)\le2e^{-2Nb^2}$ follows by optimizing $\exp\{-sNb+Ns^2/8\}$ over $s>0$ for each tail. The exponent uses $(\log \E e^{s(I_j-u)})''\le1/4$ and the value and derivative zero at $s=0$. Also $N^4\E V^4=Nu(1-u)(1-3u(1-u))+3N(N-1)u^2(1-u)^2$ by independence and centering. Both estimates are uniform, and the first makes the discarded contribution $O(N^{-j})$ for every prescribed $j$ even after multiplication by a bounded power of $N$. On the central event Taylor expansion of the square root and $\E(B/N-u)^2=u(1-u)/N$ give $D_N(u)=\sqrt u+O(N^{-1})$. The count conditional on $U=x$ in the continuous part has law weighted by $\sqrt{B/N}$ at $u=p_N(tx)$. Its mean minus $Nu$ is
$N\E[(B/N-u)\sqrt{B/N}]/D_N(u)=(1-u)/2+O(N^{-1/2})$,
using $\E|B/N-u|^3=O(N^{-3/2})$ by the fourth moment. Under the same weighting the mean of $\ind_{\{B>0\}}/B$ is $1/(Nu)+O(N^{-2})$ by expansion of $(B/N)^{-1/2}$ on the central event, bounding its value on the rest by $\sqrt N$ for $B\ge1$. Integrating and using $\sqrt J=1+ct^2/2+O(t^4)$ gives the formula for $A_N$ and the count shift. Division by the expansion of $A_N$ gives $\E U^j=\nu(\iota^j)+t^2p\operatorname{Cov}_\nu(\iota^j,W_1)+O(t^4)$ for $j=1,2$. The auxiliary Gaussian adds zero to the first moment and adds $t^{-2}\Pi_N(\ind_{\{K>0\}}/(JK))=t^2/p+O(t^4)$ to the second, interpreting the quotient as zero on exit of every firm. This last subtraction accounts for the distinction between a continuous auxiliary variable and the empirical choice itself.
\end{proof}

\begin{table}[tbp]
\centering
\caption{Finite sums at $p=0.65$. Each value is rounded to four decimal places. The columns are the scaled normalizer, the first two raw moments and the shift of the expected survivor count.}
\begin{tabular}{ccrrrr}
\toprule
$(c,h)$&$N$&$N^{-1/4}A_N$&$\Pi_N(X_N)$&$\Pi_N(X_N^2)$&$\Pi_N(K)-Np$\\
\midrule
$(0,0)$&16&1.2921&0.0000&1.3743&0.0786\\
&64&1.2514&0.0000&1.4065&0.0821\\
&256&1.2303&0.0000&1.4277&0.0846\\
&1024&1.2195&0.0000&1.4395&0.0860\\
&4096&1.2141&0.0000&1.4458&0.0867\\
&$\infty$&1.2086&0.0000&1.4522&0.0875\\
\midrule
$(1,0.5)$&16&2.4601&0.6105&2.0480&0.2632\\
&64&2.5279&0.6995&2.4199&0.2912\\
&256&2.5807&0.7573&2.6633&0.3078\\
&1024&2.6136&0.7906&2.8039&0.3168\\
&4096&2.6319&0.8084&2.8797&0.3215\\
&$\infty$&2.6517&0.8272&2.9595&0.3264\\
\bottomrule
\end{tabular}
\end{table}

\noindent For the first group the change of variables $z=px^4/12$ gives $I=\tfrac12(12/p)^{1/4}\Gamma(1/4)$, $\nu(\iota^2)=(12/p)^{1/2}\Gamma(3/4)/\Gamma(1/4)$ and $p\nu(V)=-1/4$. The last column therefore tends to $(1-p)/4$. For the second group the integrals over $\Re$ can be restricted to $[-10,10]$ for the precision shown, using $pV(x)\le-p x^4/24$ for $|x|\ge10$. The sums were evaluated using log factorials for the binomial factors and numerical quadrature for the limiting integrals. The table concerns deterministic inputs to the conditional law. It contains no simulation of the heat equation.

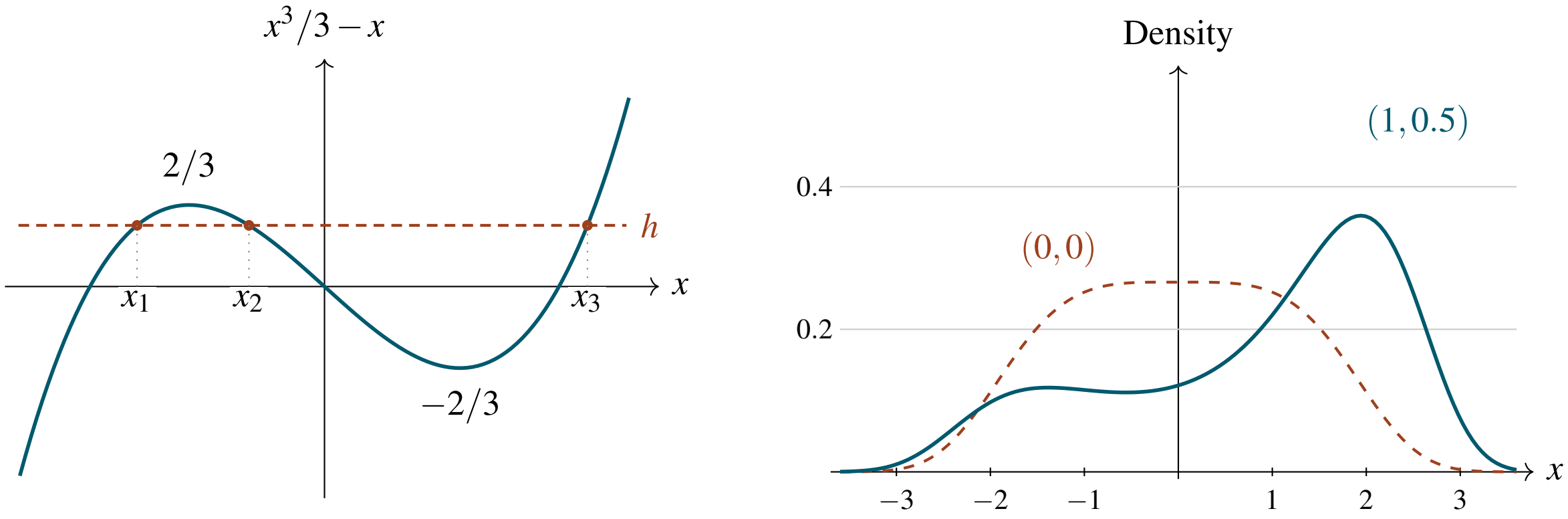
\begin{figure}[tbp]
\centering
\begin{tikzpicture}[font=\small]
\begin{scope}[xshift=-4.3cm,x=1.34cm,y=1.21cm]
\draw[->] (-2.36,0)--(2.47,0) node[right] {$x$};
\draw[->] (0,-1.73)--(0,1.86) node[above] {$x^3/3-x$};
\draw[lake,line width=1.05pt,domain=-2.25:2.25,samples=110] plot (\x,{\x*\x*\x/3-\x});
\draw[rust,densely dashed,thick] (-2.26,.5)--(2.23,.5) node[right] {$h$};
\foreach \x/\name in {-1.38437/x_1,-.55787/x_2,1.94224/x_3}{
 \fill[rust] (\x,.5) circle(1.5pt);
 \draw[gray,dotted] (\x,.5)--(\x,0);
 \node[below,fill=white,inner sep=1pt] at (\x,0) {$\name$};
}
\node[below] at (1,-.72) {$-2/3$};
\node[above] at (-1,.715) {$2/3$};
\end{scope}
\begin{scope}[xshift=4.15cm,x=.93cm,y=7.05cm]
\draw[->] (-3.7,-.26)--(3.78,-.26) node[right] {$x$};
\draw[->] (0,-.27)--(0,.31) node[above] {Density};
\foreach \x in {-3,-2,-1,1,2,3}
 {\draw (\x,-.254)--(\x,-.266) node[below] {\scriptsize $\x$};}
\foreach \y/\lab in {-.06/0.2,.14/0.4}
 {\draw[gray!40] (-3.6,\y)--(3.6,\y);\node[left] at (-3.53,\y) {\scriptsize $\lab$};}
\draw[rust,dashed,thick,domain=-3.6:3.6,samples=120] plot (\x,{-0.26+exp(-.65*\x*\x*\x*\x/12)/3.757665});
\draw[lake,line width=1.05pt,domain=-3.6:3.6,samples=140] plot (\x,{-0.26+exp(.65*(.5*\x+.5*\x*\x-\x*\x*\x*\x/12))/8.244336});
\node[lake,anchor=west] at (1.85,.23) {$(1,0.5)$};
\node[rust,anchor=east] at (-.72,.052) {$(0,0)$};
\end{scope}
\end{tikzpicture}
\caption{Equilibrium roots and the conditional population law. On the left $c=1$, $h=0.5$ gives three roots, approximately $-1.3844,-0.5579,1.9422$. On the right the local maxima of the solid density occur at the outer two roots. Only the positive one maximizes the limiting potential globally. The dashed density shows the symmetric critical case.}
\end{figure}

\subsection{Which observations enter the market statistic?}

The quantity $m$ compares two regions after conditioning on survival. Its interpretation depends on how the two weights were obtained. We discuss several alternatives to clarify the assumptions on marks, missing observations and changes in the population at risk. The applications cited here motivate distinctions in the choice of statistical unit. The probabilistic results above are statements about the specified heat equation and stopped paths. They do not rely on empirical findings from those applications.

\textit{A controlled path or a recovering stock.}
In renewable resource problems \cite{PP03,PP11} an action can alter the future size of a common stock. In spatial migration models \cite{PP62} a current can change the reference transition law. Suppose the reference killed density is replaced by a deterministic $\widetilde k$ with $u_\pm=\int_{D_\pm}\widetilde k>0$. With the external correction $\lambda_0=-\tfrac12\log(u_+/u_-)$, the deterministic contribution of the asymmetric reference masses cancels. Indeed
$y=\lambda-\lambda_0+\tfrac12\log\{(B_+/u_+)/(B_-/u_-)\}$, with $B_\pm$ now formed from $\widetilde k$. For bounded $\widetilde k$ the centered test is $\widetilde k(\ind_{D_+}/u_+-\ind_{D_-}/u_-)$. Its integral is zero, so the fluctuation results apply to the contrast. An endogenous common stock would require an additional state law, as the deviation of a firm could then change the reference distribution seen by its competitors.

\textit{A scalar interaction or a network.}
The opinion and consensus models in \cite{PP24,PP25,PP54}, a model of semicooperation in \cite{PP42} and the construction of networks in \cite{PP61} raise the issue of aggregation across links. If a firm of type $j$ faces the composition $\sum_iP_{ji}m_i$ for a stochastic matrix $P$, the map of best responses becomes $m\mapsto\tanh(y+JPm)$ componentwise. At $y=0$ its derivative at zero is $JP$. A constant vector is a critical direction at $J=1$, but a reducible $P$ can have several linearly independent eigenvectors with eigenvalue one. The scalar cubic in Theorem~\ref{thm:cusp} uses a single common composition. A scalar reduction of a network with repeated leading eigenvalue would require an additional argument.

\textit{A decision time or a sequence of adjustments.}
Performance and persistence in soccer \cite{PP32,PP33,PP34,PP51} and the choice to run in cricket \cite{PP35,PP65} distinguish the timing of an action from its terminal outcome. In epidemic intervention models \cite{PP43,PP47,PP49,PP55,PP59,PP60}, population counts can affect a running decision at each time. If the reward includes $\int_0^{S\wedge\tau}a(t,X_t)\,dt$ with a bounded exogenous $a$, exponential weighting changes the reference law to $R_a$ with density proportional to $\exp\{\int_0^{S\wedge\tau}a(t,X_t)\,dt\}$. The identity $H(Q\mid R_a)=H(Q\mid R)-Q\int_0^{S\wedge\tau}a\,dt+\log R(\exp\{\int_0^{S\wedge\tau}a\,dt\})$ preserves the terminal optimization. If $a$ depends on the full flow of conditional laws, the path integral instead depends on the candidate trajectory of those laws.

\textit{A contrast or a joint tail.}
A signed integral of two regional observations has a different invariance from a copula tail functional \cite{PP37,PP41,PP66,PP67} or a lattice comparison of multivariate distributions \cite{PP01}. A common positive rescaling of the two weights leaves $y$ invariant and changes $p_\rho$. An increasing nonlinear transformation generally changes both. Even matching the ordering of every location leaves room for different limiting variances. For example $f\mapsto f^2$ changes the response from $F_f'(a)/F_f(a)$ to $F_{f^2}'(a)/F_{f^2}(a)$. The change involves the one-point variance and its derivative. Regression with errors in a predictor \cite{PP46,PP58} and inference for fractional stochastic equations \cite{PP36} offer two further distinctions. Replacing $U$ by $U+\xi$ before applying $f$ changes the observation mechanism, and changing the temporal covariance of $W$ changes the isometry used to propagate the signal.

\textit{A zero, an exit or an unobserved outcome.}
The distinction between a structural zero and an observed zero, familiar from count models \cite{PP02,PP44}, has a direct algebraic analogue here. The factor $\ind_A$ belongs in the reward. After exponentiation an exiting path has weight $1$, giving the term $q$ in $Z(m)$. Assigning instead the weight $\ind_A e^{G_m}$ would force survival under the optimizing law. Data grouped by school or demographic category \cite{PP09,PP10,PP17} and data on reviews of an item \cite{PP21,PP22} also distinguish averaging a group statistic uniformly across groups from weighting it by group size. For a partition $D=\bigcup_i E_i$ and surviving masses $s_i=Q(A,X_S\in E_i)$, the active mean is $\sum_{i:s_i>0}s_i m_i/\sum_i s_i$ with $m_i=Q(g\mid A,X_S\in E_i)$. Uniform weighting of the $m_i$ answers a different sampling question.

\textit{A subject or a collection of measurements.}
Paired tissue and vesicle measurements \cite{PP38,PP52} and studies of molecular alterations in lung cancer \cite{PP16,PP53} illustrate why a count of marks can differ from a count of sampling units. If path $i$ yields $L_i$ recorded marks and a common sign $g_i$, pooling all marks replaces $M/K$ by $\sum_i L_i g_i/\sum_i L_i\ind_{A_i}$. Under independent paths with finite first moments its probability limit is $Q(L_i g_i)/Q(L_i\ind_{A_i})$, provided the denominator is positive. Its difference from $m_Q$ is $\operatorname{Cov}_Q(L_i,g_i\mid A_i)/Q(L_i\mid A_i)$. Stratification by demographic or clinical characteristics \cite{PP12,PP28,PP29}, marker status \cite{PP20,PP23,PP26,PP27,PP40,PP48} or associated conditions \cite{PP56} changes the mixing weights as well. Finally, an experimental intervention \cite{PP13,PP19} or an adaptive decision in a trial design \cite{PP18} changes the interpretation of an observed contrast. The private reference law here is stipulated by the model. No causal inference about those applications is implied.

The remaining examples use one stopped path per independent draw and a known reference law. The log normalizer can be viewed as the finite-horizon exponential variational functional underlying \cite{DV,DZ}. The next question is how accurately it must be measured when passing from the path law to a decision near a multiple root.

\subsection{Sampling the stopped path integrals}

The path integral representation of a firm's operating decision in \cite{PramanikIGTR} motivates an investigation of the number of simulated paths required to identify the preferred side of the market. Conditional on the observed public field $U_T^\rho$, we generate $n$ independent paths under the reference law $R$ and evaluate the corresponding returns using the same realization of $U_T^\rho$. The simulation sample is independent of the path of the firm whose optimal strategy is being estimated, conditional on the public information. Here $n$ denotes the simulation sample size, while $N$ in Theorem~\ref{thm:ensemble} represents the number of interacting firms and does not enter the conditional sampling distribution. This distinction allows us to evaluate the estimated strategy on an independent realization of the firm's path and quantify the resulting loss in expected profit relative to the optimal strategy under the true profit function. Write $\mathcal W=\sigma(W)$, $\pi_{\rm s}=1-q$, $\omega=\pi_{\rm s}/2$, $F_\rho(x)=f(U_T^\rho(x))$, $\mu=F_f(a)$, $\mu_2=F_{f^2}(a)$ and $v=\mu_2-\mu^2$. The inequalities $0<f_-\le f\le f_+<\infty$ imply $\omega f_-\le B_i\le\omega f_+$ for $i\in\{+,-\}$. Denote by $I_i$ the indicator of $A\cap\{X_S\in D_i\}$, by $B=(B_+,B_-)^\top$ and by $\mathsf E_\rho,\mathsf P_\rho$ expectation and probability for the panel conditional on $\mathcal W$. The symbol $\Rightarrow_{\mathcal W}$ will mean weak convergence of conditional laws in probability. More precisely, for a limit $Z$ on a product extension with conditional law given $\mathcal W$, $Z_{\rho,n}\Rightarrow_{\mathcal W} Z$ means that $\mathsf E_\rho u(Z_{\rho,n})-\E[u(Z)\mid\mathcal W]\to0$ in probability for every bounded Lipschitz $u$. This implies stable convergence relative to $\mathcal W$ by multiplication by a bounded $\mathcal W$-measurable variable and integration \cite{Aldous,JS}. Limits below concern arbitrary deterministic sequences $\rho\downarrow0$ and $n\to\infty$ satisfying the displayed scale conditions.

\begin{definition}
For $n$ independent copies of the stopped path under $R$ and bounded constants $\theta_i$, define
$D_i^\theta=\omega\theta_i+I_i(F_\rho(X_S)-\theta_i)$ on a single path, with the product taken as zero on $A^c$. Write $\widetilde B_i=n^{-1}\sum_{j=1}^nD_{i,j}^\theta$ and $\widehat B_i=\operatorname{proj}_{[\omega f_-/2,2\omega f_+]}\widetilde B_i$. The two coordinates for computing a decision are
$\widehat y=\lambda+\tfrac12\log(\widehat B_+/\widehat B_-)$ and $\widehat t=\log(2\sqrt{\widehat B_+\widehat B_-})$. Set $t_\rho=\log b_\rho$ and
$\widehat Z(z)=q+\exp(\widehat t-Jz^2/2)\cosh(\widehat y+Jz)$. Let $\widehat m$ be the largest root of $\operatorname{arctanh}z-Jz=\widehat y$ maximizing $\widehat Z(z)$.
\end{definition}

\noindent A control variate $\theta_i(I_i-\omega)$ requires the known mass $\omega$, obtainable from the uncontrolled killed heat kernel. At $\theta_i=0$ the two means use the raw path payoffs, including zeros from exits. For $\theta_i\ne0$ a projected value keeps the logarithms defined even on panels with no observed survivor. The projection introduces an exponentially small bias into $\widehat B_i$. A different bias of order $n^{-1}$ enters through the logarithm. Both terms can be quantified without comparing $n$ with $L$.

\begin{lemma}\label{lem:samplecov}
Define $d_i:=B_i-\omega\theta_i$, $C_i^\theta=\int_{D_i}k(x)(F_\rho(x)-\theta_i)^2\,dx$ and $\Sigma_\rho:=\operatorname{diag}(C_+^\theta,C_-^\theta)-dd^\top$, where $d=(d_+,d_-)^\top$ here denotes a two-vector. Let
$T_B=\tfrac12\left(\begin{smallmatrix}1/B_+&-1/B_-\\1/B_+&1/B_-\end{smallmatrix}\right)$,
$e=(\widehat y-y,\widehat t-t_\rho)^\top$ and $a_i^\theta=(\Sigma_\rho)_{ii}/B_i^2$.
Then $\mathsf E_\rho\widetilde B=B$ and $n\operatorname{Cov}_\rho(\widetilde B)=\Sigma_\rho$. Uniformly over the field and bounded $\theta$,
\begin{align*}
 \mathsf E_\rho e
 &=-\frac1{4n}
 \binom{a_+^\theta-a_-^\theta}{a_+^\theta+a_-^\theta}
 +O(n^{-3/2}),\\
 n\,\mathsf E_\rho[ee^\top]
 &=T_B\Sigma_\rho T_B^\top+O(n^{-1}).
\end{align*}
For deterministic $\theta_i$ the limit of $\sqrt n\,e$ under $\Rightarrow_{\mathcal W}$ is a centered Gaussian vector $(\xi,\zeta)$ independent of $\mathcal W$, with covariance obtained by replacing $B_i,C_i^\theta$ in $T_B\Sigma_\rho T_B^\top$ by $\omega\mu,\omega[v+(\mu-\theta_i)^2]$. With $l(z)=\log Z(z)$, $\widehat l(z)=\log\widehat Z(z)$ and $J\to1$, $\lambda\to0$, there is joint convergence in $C^2([-1,1])$ of $\sqrt n(\widehat l-l)$ to $p_0(z)[\tanh(z)\xi+\zeta]$, where $p_0(z)=2\omega\mu e^{-z^2/2}\cosh z/(q+2\omega\mu e^{-z^2/2}\cosh z)$. At a common $\theta_i=\theta$, $\xi$ and $\zeta$ are independent with variances
$s_y^2=[v+(\mu-\theta)^2]/(\pi_{\rm s}\mu^2)$ and $s_t^2=[v+q(\mu-\theta)^2]/(\pi_{\rm s}\mu^2)$.
\end{lemma}

\begin{proof}
Let $U_i=I_i(F_\rho(X_S)-\theta_i)$. The killed transition density identity $R(I_i u(X_S))=\int_{D_i}k(x)u(x)\,dx$ gives $\mathsf E_\rho U_i=d_i$, $\mathsf E_\rho U_i^2=C_i^\theta$ and $\mathsf E_\rho U_+U_-=0$ by $I_+I_-=0$. The diagonal terms in the product of two sums yield the required conditional covariance, all cross terms vanishing after subtracting the means. Set $D=(D_+^\theta,D_-^\theta)^\top$, $E_j=D_j-B$, $V_n=n^{-1}\sum_j E_j$ and $u_0=\omega f_-/2$. Boundedness gives $\sup_j|E_j|\le C_0$ and $\mathsf E_\rho e^{h E_{j,i}}\le \exp(C_0^2h^2/2)$ for $h\in\Re$ by convexity on $[-C_0,C_0]$ and $\cosh u\le e^{u^2/2}$. Exponential Markov bounds at $h=\pm u/C_0^2$ give $\mathsf P_\rho(\|V_n\|_\infty>u)\le4\exp(-nu^2/(2C_0^2))$. Consequently $\mathsf E_\rho |V_n|^j\le C_jn^{-j/2}$ for every $j>0$, and replacing $\widetilde B$ by $\widehat B$ changes any bounded polynomial moment by $O(e^{-c_0n})$ with $c_0>0$ depending only on $u_0,C_0$. On $\|V_n\|_\infty\le u_0$ use $\log(B_i+V_{n,i})-\log B_i=V_{n,i}/B_i-V_{n,i}^2/(2B_i^2)+R_i$, $|R_i|\le |V_{n,i}|^3/(3u_0^3)$. On the complement the same expression, with the projected logarithm on the left, has a bounded remainder. The identities $\mathsf E_\rho V_{n,i}=0$, $\mathsf E_\rho V_{n,i}^2=(\Sigma_\rho)_{ii}/n$ and $\mathsf E_\rho V_{n,i}V_{n,k}V_{n,l}=n^{-2}\mathsf E_\rho E_{1,i}E_{1,k}E_{1,l}$ follow by sorting the indices according to multiplicity. They yield the two asserted expansions since the third moments in the quadratic product expansion are $O(n^{-2})$ before taking absolute values and $\mathsf E_\rho |V_n|^4=O(n^{-2})$. For every $u\in\Re^2$,
$\mathsf E_\rho\exp(\mathrm i\sqrt n\,u^\top T_B V_n)
=(1-u^\top T_B\Sigma_\rho T_B^\top u/(2n)+O_u(n^{-3/2}))^n$
by independence, $\sup_\rho\|T_B\|\le1/(\omega f_-)$, and $|e^{\mathrm i z}-1-\mathrm i z+z^2/2|\le |z|^3/6$. The error in replacing $\sqrt n\,T_BV_n$ by $\sqrt n\,e$ has conditional $j$th absolute moment $O_j(n^{-j/2})$ for $j\ge1$. For $l=1,2$ take $g=f^l\in C_b^4$. The pointwise limit in \cite[Theorem 1.1]{DHL} gives $\E g(U_T^\rho(x))\to F_g(a)$ uniformly in $x$ by stationarity. Lemma~\ref{lem:HFmall} gives $\operatorname{Var}(\int_{D_i}k(x)g(U_T^\rho(x))\,dx)\le C L^{-1}\int_0^T\int_{D_i^2}k(x)k(z)(P_{2t+2\rho}R)(x-z)\,dx\,dz\,dt\le C'/L$. The last inequality follows from $\|k\|_\infty\le(2\pi S)^{-d/2}$, $\int_Dk=\pi_{\rm s}$ and $\int_{|x|\le1}|x|^{-2}\,dx<\infty$, by bounding $k*R$ on the unit ball and its complement and applying $P_{2t+2\rho}$. Hence $T_B,\Sigma_\rho$ converge in probability to the stated constants. Along any subsequence passing to one with almost sure convergence of these coefficients gives ordinary characteristic function convergence for almost every realization and proves the conditional limit. The exponential bound and the Lipschitz property of the projected logarithms give conditional uniform integrability of every fixed power. For common $\theta$ the limiting covariance before multiplication by $T_B$ is $\omega[v+(\mu-\theta)^2]\operatorname{Id}_2-\omega^2(\mu-\theta)^2\mathbf e\mathbf e^\top$, $\mathbf e=(1,1)^\top$. The two row directions $(1,-1)$ and $\mathbf e^\top$ are orthogonal eigenvectors with eigenvalues $\omega[v+(\mu-\theta)^2]$ and $\omega[v+q(\mu-\theta)^2]$. Their squared lengths after scaling by $(2\omega\mu)^{-1}$ equal $1/(2\omega^2\mu^2)$, giving the claimed variances. For the functional limit define $\mathscr L_J(z,h,t)=\log(q+e^{t-Jz^2/2}\cosh(h+Jz))$ and $\mathscr P_J(z,h,t)=1-q e^{-\mathscr L_J(z,h,t)}$. Its derivatives are $\partial_t\mathscr L_J=\mathscr P_J$, $\partial_h\mathscr L_J=\mathscr P_J\tanh(h+Jz)$. The triple $(z,h,t)$ at any convex interpolation between the true and estimated coordinates stays in the deterministic compact set $[-1,1]\times[-1-\log(4f_+/f_-),1+\log(4f_+/f_-)]\times[\log(\omega f_-),\log(4\omega f_+)]$ for $|\lambda|\le1$. All mixed derivatives of $\mathscr L_J$ up to order four are bounded there uniformly for $0\le J\le2$. Differentiation of the integral Taylor remainder up to twice in $z$ gives
$\|\widehat l-l-p(\cdot)[\tanh(y+J\,\cdot)e_1+e_2]\|_{C^2}\le C|e|^2$,
where $e_1=\widehat y-y$, $e_2=\widehat t-t_\rho$. In conditional mean this upper bound is $O(1/n)$. Since $(J,y,t_\rho)\to(1,0,\log(2\omega\mu))$ in probability, both coefficient functions converge in $C^2$ in probability to their limiting values, and the map from $(\sqrt n\,e_1,\sqrt n\,e_2)$ to the pair of weighted functions and their sum is continuous for uniformly convergent coefficients and derivatives. Taking conditional expectations against bounded Lipschitz functionals proves the claimed process convergence \cite{vdVW}. In this argument $C^2$ tightness follows from the two-dimensional linear image and an error tending to zero in $C^2$, without a uniform nondegeneracy requirement on the derivative with respect to $z$.
\end{proof}

\subsection{Which part of sampling risk can be removed?}

The score $I_+-I_-$ has known mean zero. Subtracting a multiple of this score removes randomness from the simulated direction of exit-free paths. It leaves the variation of $F_\rho(X_S)$ within each half-ball. The two quantities $\mu_2$ and $\mu^2$ in this comparison refer to different observations of the heat equation. A single point contributes $\mu_2$, while two points at a fixed nonzero separation contribute $\mu^2$. We record this fact for reflected endpoints, where the sampling law of a pair is singular relative to Lebesgue measure on $D^2$.

\begin{lemma}\label{lem:samplepair}
Let $\iota(x)=(-x_1,x_2,\ldots,x_d)$. For every bounded Borel density $j$ on $D_+$,
$\int_{D_+}j(x)F_\rho(x)F_\rho(\iota x)\,dx\to\mu^2\int_{D_+}j(x)\,dx$ in $L^2(\P)$. Writing $\mu_\rho=\E F_\rho(0)$, the $L^2$ error relative to $\mu_\rho^2\int_{D_+} j(x)\,dx$ is $O_j(L^{-1/2})$. For each $i$ the conditional variance
$V_{\rho,i}=\omega^{-1}\int_{D_i} k(x)F_\rho(x)^2\,dx-(B_i/\omega)^2$
converges to $v$ in $L^2(\P)$. In both regimes of Theorem~\ref{thm:cusp}, $v>0$.
\end{lemma}

\begin{proof}
For any two disjoint lists of locations $\mathbf x=(x_1,\ldots,x_j)$ and $\mathbf z=(z_1,\ldots,z_l)$ with $j+l\le4$ define $M(\mathbf x)=\prod_i F_\rho(x_i)$ and $M(\mathbf z)$ in the same way. By the product rule each summand of $\mathcal D_{u,w}M(\mathbf x)$ is a noise derivative of $U_T^\rho(x_i)$ multiplied by $f'(U_T^\rho(x_i))\prod_{h\ne i}F_\rho(x_h)$. The derivative estimate of Lemma~\ref{lem:HFmall} yields $\|\mathcal D_{u,w}M(\mathbf x)\|_2\le C L^{-1/2}\sum_i G_{T-u}(x_i-w)$ for $u<T$. Applying the covariance representation by predictable projections of both derivatives as in \cite{Nualart}, the nonnegative spatial covariance yields
$|\operatorname{Cov}(M(\mathbf x),M(\mathbf z))|\le C L^{-1}\sum_{i,h}\int_0^T(P_{2u+2\rho}R)(x_i-z_h)\,du$.
For $b\ne0$ and $w>0$, $\int_{|z|\ge|b|/2}G_w(b-z)|z|^{-2}\,dz\le4|b|^{-2}$, and the remaining integral is bounded by $C_dw^{-d/2}e^{-|b|^2/(8w)}|b|^{d-2}\le C'_d|b|^{-2}$. Each term for separated lists tends to zero. Taking $\mathbf x=(x)$, $\mathbf z=(\iota x)$ first gives convergence of the mean of the product on $D_+$. Taking the lists $(x,\iota x)$ and $(z,\iota z)$ next gives vanishing covariance for Lebesgue-a.e.\ $(x,z)\in D_+^2$. For the quantitative estimate let $B_\rho(b)=\int_0^T(P_{2u+2\rho}R)(b)\,du$. The estimate for $b\ne0$ above and $(P_w R)(b)\le[(d-2)w]^{-1}$ imply $B_\rho(b)\le C_d\int_0^T\min\{|b|^{-2},u^{-1}\}\,du\le C_{d,T}(1+\log^+(|b|^{-1}))$, with $\log^+(x)=\max(\log x,0)$. Since $|x-\iota x|=2x_1$ on $D_+$, the absolute bias about $\mu_\rho^2\int_{D_+}j$ is at most $C\|j\|_\infty L^{-1}\int_0^1(1+|\log u|)\,du$. For the variance, writing $\iota^0=\operatorname{Id}$, the sum over $a,b\in\{0,1\}$ of the four integrals $\int_{D_+^2}B_\rho(\iota^a x-\iota^b z)\,dx\,dz$ is bounded by $4|D|\int_{|u|\le2}C_{d,T}(1+\log^+(|u|^{-1}))\,du<\infty$ by volume preservation. Multiplication by $C\|j\|_\infty^2/L$ gives the required variance bound. The rate in this argument concerns the covariance error. The pointwise limit in \cite{DHL} is used only in $\mu_\rho\to\mu$. Lemma~\ref{lem:samplecov} and its two spatial moment estimates give $V_{\rho,i}\to v$ in $L^2$. To see strict positivity, denote the scalar decoupling coefficient of \cite{DHL} in this proof by $\mathcal J(t,b)=\E_\beta\sigma(\Gamma^{b,t}(t))/\sqrt{2(d-2)}$. It is bounded and uniformly Lipschitz in $b$. If $\sigma(z)=0$, then with $C$ depending on the Lipschitz constants,
$|\mathcal J(t,z)|^2\le C\E_\beta|\Gamma^{z,t}(t)-z|^2=C\int_0^t\E_\beta |\mathcal J(t-s,\Gamma^{z,t}(s))|^2\,ds$.
For $s\le t$ the isometry also gives
$\E_\beta|\Gamma^{z,t}(s)-z|^2\le C\int_0^s(\E_\beta|\Gamma^{z,t}(u)-z|^2+|\mathcal J(t-u,z)|^2)\,du$.
Gronwall's inequality first in $s$, then in $t$, yields $|\mathcal J(t,z)|^2\le C'\int_0^t|\mathcal J(u,z)|^2\,du=0$ for $t\le1$. Since $\mathcal J(1,a)=\bar\sigma/\sqrt{2(d-2)}\ne0$, let $I$ be the open component of $\{\sigma\ne0\}$ containing $a$. For $b\in I$, a finite endpoint $z$ of $I$ and $X_u=\Gamma^{b,t}(u)$, the process $X_u-z$ equals $(b-z)$ times the stochastic exponential with integrand $[\mathcal J(t-u,X_u)-\mathcal J(t-u,z)]/(X_u-z)$ extended by zero at equality. The quotient is bounded, so $X_u\in I$ for $0\le u\le t$ almost surely. The sign of $\sigma$ on $I$ gives $\mathcal J(t,b)\ne0$. To verify that $\Gamma^{a,1}(1)$ charges every open subinterval of $I$, take $b\in I$, $\gamma(u)=a+u(b-a)$ and $\epsilon>0$ so that the closed $\epsilon$-neighborhood of $\gamma([0,1])$ lies in $I$. Joint continuity of $\mathcal J$ gives a positive minimum of $|\mathcal J|$ on the corresponding compact space-time set. Up to the first departure of $\Gamma^{a,1}$ from the tube $|x-\gamma(u)|<\epsilon$, the bounded change of drift of the driving noise by $\dot\gamma(u)/\mathcal J(1-u,\Gamma^{a,1}(u))$ makes the stopped difference a continuous local martingale starting at zero under an equivalent probability. Its quadratic variation is bounded by $\|\mathcal J\|_\infty^2$. The time-change representation, extending the martingale on a product space if needed, gives probability at least $\P(\sup_{u\le\|\mathcal J\|_\infty^2}|B_u^{(1)}|<\epsilon)>0$ of remaining in the tube, with $B^{(1)}$ a standard one-dimensional Brownian motion. Equivalence then gives the desired support. If $v=0$, continuity forces $f$ to be constant on $I$. Every $\Gamma^{b,1}(1)$ with $b\in I$ remains in $I$, so $F_f$ is constant there and $F_f'(a)=F_f''(a)=0$. This contradicts the corresponding nondegeneracy condition.
\end{proof}

\noindent For the rest of this section assume either nondegenerate regime of Theorem~\ref{thm:cusp}. For a sampling law independent of the field a variance bound holds even with a control on the entire stopped path. Let $\Lambda$ be a bounded, deterministic, nonnegative likelihood with $R\Lambda=1$, $\Lambda\ge\epsilon_\Lambda>0$ on $\{\Lambda>0\}$ with $A\subseteq\{\Lambda>0\}$ up to $R$-null sets, and use $R_\Lambda=\Lambda R$. It is allowed that $\Lambda=0$ on $A^c$. Take bounded path functions $t_i$ whose $R$-means are known, independent of the field, with $t_i=0$ on $\{\Lambda=0\}$. Given $X$ sampled under $R_\Lambda$, the unbiased scores are
$D_i^{\Lambda,t}=R(t_i)+(I_iF_\rho(X_S)-t_i)/\Lambda$.
In this expression and below the ratio is zero on $\{\Lambda=0\}$. Each simulated pair is counted as one observation of the stopped path and uses at most one evaluation of $F_\rho$. These design restrictions matter if evaluating $F_\rho$ has a cost comparable to simulating $X$.

\begin{proposition}\label{prop:sampledesign}
Write $\psi=(I_+-I_-)/(2\omega\mu)$, $u=(t_+-t_-)/(2\omega\mu)$ and $h=\mu\psi-u$. Under the preceding design, $\sqrt n\,e\Rightarrow_{\mathcal W}(\xi,\zeta)$ for a Gaussian vector independent of the public field. Its first variance equals
$s_y^2=vR(\psi^2/\Lambda)+R(h^2/\Lambda)-(Rh)^2$.
Its minimum over these designs is $v/\mu^2$. Equality holds exactly when $\Lambda=\ind_A/\pi_{\rm s}$ and $h$ is a constant multiple of $\Lambda$ $R$-a.s. Under the original law $R$ the minimum over controls alone is $v/(\pi_{\rm s}\mu^2)$. It is attained to first order by using pilot estimates of the two conditional score means as coefficients of $I_i-\omega$. At finite $\rho$ and $\Lambda=1$, the two separate choices $\theta_i=B_i/\omega$ minimize the covariance matrix of the unprojected pair in the positive semidefinite order.
\end{proposition}

\begin{proof}
The two identities $R_\Lambda[(I_iF_\rho-t_i)/\Lambda]=B_i-Rt_i$ and $\operatorname{Cov}_{R_\Lambda}(D_i^{\Lambda,t},D_j^{\Lambda,t})=R[(I_iF_\rho-t_i)(I_jF_\rho-t_j)/\Lambda]-(B_i-Rt_i)(B_j-Rt_j)$ follow by direct integration on $\{\Lambda>0\}$. For $g$ a bounded deterministic path function, the signed measure $R[g\ind_A\ind_{\{X_S\in dx\}}]$ has a density $j_g$ satisfying $|j_g(x)|\le\|g\|_\infty k(x)$. The variance argument for $f$ and $f^2$ in Lemma~\ref{lem:samplecov}, with $k\ind_{D_i}$ replaced by $j_g$, gives
$R[g\ind_A F_\rho(X_S)^l]-F_{f^l}(a)R[g\ind_A]\to0$ in $L^2(\P)$ for $l=1,2$. The mixed terms here have bounded weights $I_i t_j/\Lambda$, and terms involving $F_\rho^2$ have bounded weights $I_iI_j/\Lambda$, since $1/\Lambda$ is bounded on its support. The entire score has norm bounded by $C(1+\sum_i\|t_i\|_\infty)/\epsilon_\Lambda$ for $0<\epsilon_\Lambda\le1$. The conditional Lindeberg remainder at any threshold $\epsilon\sqrt n$ vanishes for all sufficiently large $n$, uniformly in $\rho$. Along a subsequence where the conditional covariance converges almost surely, the triangular array central limit theorem and the differentiability of the two logarithms on the interior of the projection interval give the claimed convergence, by the same subsequence argument as before \cite{vdV}. More explicitly, for $z=(z_1,z_2)^\top$ take $\psi_z=[(z_1+z_2)I_++(z_2-z_1)I_-]/(2\omega\mu)$ and $u_z=[(z_1+z_2)t_++(z_2-z_1)t_-]/(2\omega\mu)$. The limiting variance along $z$ equals
$\mu_2 R(\psi_z^2/\Lambda)-2\mu R(\psi_z u_z/\Lambda)+R(u_z^2/\Lambda)-[R(\mu\psi_z-u_z)]^2$
by the preceding spatial convergence. For $z=(1,0)^\top$ completing the square gives the stated formula. Cauchy--Schwarz yields
$R(h^2/\Lambda)-(Rh)^2=R_\Lambda[(h/\Lambda-Rh)^2]\ge0$ and
$R(\psi^2/\Lambda)-(R|\psi|)^2=R_\Lambda[(|\psi|/\Lambda-R|\psi|)^2]\ge0$.
The second vanishes exactly at $\Lambda=|\psi|/(R|\psi|)=\ind_A/\pi_{\rm s}$, since $\psi=0$ on $\{\Lambda=0\}$ and $R|\psi|=1/\mu$. By Lemma~\ref{lem:samplepair}, $v>0$, so both equalities are necessary. They are attained with $t_i=\mu I_i$, for which $Rt_i=\mu\omega$. At $\Lambda=1$, $R\psi^2=1/(\pi_{\rm s}\mu^2)$ and the first square again vanishes for this control. For the finite-$\rho$ comparison, let $\mathcal I=\sigma(I_+,I_-)$ and consider unprojected scores at $\Lambda=1$ with a common underlying path. The oracle pair $D^{\rm or}$ has entries $B_i+I_i(F_\rho-B_i/\omega)$. Its centered vector has conditional expectation zero given $\mathcal I$ and the heat field. For each coefficient vector $\theta$,
$D^\theta-D^{\rm or}=\operatorname{diag}(B_i/\omega-\theta_i)(I_+-\omega,I_--\omega)^\top$.
This term is $\mathcal I$-measurable for the conditional panel experiment. Taking conditional covariances gives
$\Sigma_\rho^\theta=\operatorname{diag}(\omega V_{\rho,+},\omega V_{\rho,-})+\operatorname{diag}(B_i/\omega-\theta_i)[\omega\operatorname{Id}_2-\omega^2\mathbf e\mathbf e^\top]\operatorname{diag}(B_i/\omega-\theta_i)$ with $\mathbf e=(1,1)^\top$. The middle matrix has eigenvalues $\omega$ and $\omega q$ and $0<q<1$. Every departure of a coefficient increases the variance in its coordinate and never decreases the variance of any linear statistic. This assertion covers all linear controls generated by the class indicators applied to separate coordinates, and the orthogonality also holds for a matrix of coefficients mixing the indicators. In the latter class the increase has form $C[\omega\operatorname{Id}_2-\omega^2\mathbf e\mathbf e^\top]C^\top$, where $C$ is the change of the coefficient matrix from the oracle. To attain the bound without knowing $\mu$, use an independent pilot of $k_n$ draws from $R$ with $k_n\to\infty$, $k_n/n\to0$, and let $\theta_i^{\rm pil}$ be the mean of $F_\rho$ over the hits of class $i$, using $f_-$ if there is no hit. Given the class count $K_i=k>0$ the selected values are independent with mean $B_i/\omega$ and variance $V_{\rho,i}$. The binomial law gives $\mathsf E_\rho(1+K_i)^{-1}=[1-(1-\omega)^{k_n+1}]/[(k_n+1)\omega]$ by integration of $(1-\omega+\omega z)^{k_n}$ over $z\in[0,1]$. From $k^{-1}\le2/(1+k)$ for $k\ge1$ it follows that $\mathsf E_\rho|\theta_i^{\rm pil}-B_i/\omega|^2\le C/k_n$. For the fresh panel the difference from the oracle estimate at $B_i/\omega$, before projection and multiplied by $\sqrt n$, is $(\theta_i^{\rm pil}-B_i/\omega)n^{-1/2}\sum_{j=1}^n(\omega-I_{i,j})$. Its conditional second moment is bounded by $C\omega(1-\omega)/k_n$ by independence. Since $B_i/\omega\to\mu$ in $L^2(\P)$, the same scaled difference from the constant choice $\theta_i=\mu$ tends to zero in joint probability. The projected logarithm is uniformly Lipschitz, and $(n+k_n)/n\to1$ gives the same limit if pilot draws are included in the cost.
\end{proof}

\begin{corollary}
For $n_i$ independent draws in class $i$ under $R(\cdot\mid I_i=1)$ use $\widehat B_i=\omega n_i^{-1}\sum_{j\le n_i}F_\rho(X_S^{i,j})$, $n=n_++n_-$, $n_i/n\to\chi_i\in(0,1)$. The exact conditional covariance of the pair is $\operatorname{diag}(\omega^2 V_{\rho,i}/n_i)$. The limiting variances of $\sqrt n\,(\widehat y-y)$ and $\sqrt n\,(\widehat t-t_\rho)$ both equal $v(\chi_+^{-1}+\chi_-^{-1})/(4\mu^2)$ and their limiting covariance is $v(\chi_+^{-1}-\chi_-^{-1})/(4\mu^2)$. Balance $\chi_i=1/2$ attains the minimum in Proposition~\ref{prop:sampledesign}. The same joint Gaussian limit at balance holds with $n=2j$ evaluations of the field at $j$ independent endpoint pairs $(x,\iota x)$, $x\sim k\ind_{D_+}/\omega$.
\end{corollary}

\begin{example}
For the reflected sample let $C_{\iota}=\omega^{-1}\int_{D_+}k(x)F_\rho(x)F_\rho(\iota x)\,dx$. By $k(\iota x)=k(x)$ the off-diagonal entry of $\operatorname{Cov}_\rho(\widehat B)$ is $\omega^2 j^{-1}(C_{\iota}-B_+B_-/\omega^2)$. Lemma~\ref{lem:samplepair} gives $o_{\P}(j^{-1})$ even for a signed difference of the two integrals. The diagonal entries are $\omega^2V_{\rho,i}/j$. For a given realization the off-diagonal entry can have either effect on the variance of the difference. As $\rho\downarrow0$ the first-order gain per draw comes from evaluating the second location at no extra cost in simulated paths. At a common budget of $n$ field evaluations the independent balanced and reflected estimators have the same leading variances. Simulating the reflected pair by rejection from $R$ until the path survives and reflecting to the positive side uses on average $1/\pi_{\rm s}$ original draws per pair. Sampling directly in class $+$ by discarding the negative survivors as well would use $2/\pi_{\rm s}$ draws.
\end{example}

\subsection{Sampling at a critical equilibrium}

Let $s_y^2>0$ and write $(\xi,\zeta)$ for the limiting centered Gaussian vector of the two log coordinates, with $\xi$ of variance $s_y^2$. We use the panels above or any estimates with
$\sqrt n(\widehat y-y,\widehat t-t_\rho)\Rightarrow_{\mathcal W}(\xi,\zeta)$
independent in the limit of the public noise. For the comparisons of level errors we assume also $s_t^2=\operatorname{Var}(\zeta)>0$, as holds in each design by the same square decomposition applied to $(I_++I_-)/(2\omega\mu)$. We use $r,\delta,c,\ell,H$ as in Theorem~\ref{thm:cusp}. For $h\in\Re$ write $w_c(h)$ for the largest maximizer of $V_{c,h}$, $w=w_c(H)$, $\kappa=w^2-c$ and $\widehat{\mathcal M}$ for the entire empirical root set. The scalar normal distribution function is denoted by $\Phi$.

\begin{proposition}\label{prop:sampleresolution}
Suppose $nr^2\to\eta\in[0,\infty]$. The following limits are joint with the two log errors multiplied by $\sqrt n$ and conditional in the sense of $\Rightarrow_{\mathcal W}$. For $\eta=\infty$,
$\sqrt n\,\delta^2(\widehat m-m^\star)\Rightarrow_{\mathcal W}\xi/\kappa$
and $\delta^{-1}\widehat{\mathcal M}\to\mathcal X_c(H)$ in joint probability in Hausdorff distance. For $0<\eta<\infty$ set $h_\eta=H+\xi/\sqrt\eta$ and $w_\eta=w_c(h_\eta)$. Then
$(\widehat m/\delta,\delta^{-1}\widehat{\mathcal M})\Rightarrow_{\mathcal W}(w_\eta,\mathcal X_c(h_\eta))$.
For $\eta=0$, set $z_0=\sgn(\xi)|3\xi|^{1/3}$. Then
$(n^{1/6}\widehat m,n^{1/6}\widehat{\mathcal M})\Rightarrow_{\mathcal W}(z_0,\{z_0\})$.
 The conditional probability of a sign error satisfies
$\mathsf P_\rho(\sgn\widehat m\ne\sgn m^\star)\to\Phi(-\sqrt\eta\,|H|/s_y)$
in probability, with the right side interpreted as $0$ at $\eta=\infty$. The condition $nr^2\to\infty$ is necessary and sufficient for $(\widehat m-m^\star)/\delta\to0$ in joint probability.
\end{proposition}

\begin{proof}
	Let $d_J(m)=\operatorname{arctanh}m-Jm$, $|m|<1$, $\xi_{\rho,n}=\sqrt n(\widehat y-y)$, $\zeta_{\rho,n}=\sqrt n(\widehat t-t_\rho)$ and $\mathcal B_c=\{\pm2(c^+)^{3/2}/3\}$, where $c^+=\max\{c,0\}$. For any sequence $(\rho_k,n_k)$ satisfying $\rho_k\downarrow0$, $n_k\to\infty$ and $n_kr_k^2\to\eta\in[0,\infty]$, Theorem~\ref{thm:cusp}, Lemma~\ref{lem:samplecov} and metrizability of weak convergence on $\mathcal P(\mathbb R^2)$ yield a subsequence, indexed again by $(\rho,n)$, along which $(y/r,m^\star/\delta,b_\rho)\to(H,w,2B_*)$ and $\mathcal L((\xi_{\rho,n},\zeta_{\rho,n})\mid\mathcal W)\Rightarrow\mathcal L(\xi,\zeta)$ almost surely. Since $\mathcal L(H)\ll dx$, $\P(H\in\{0\}\cup\mathcal B_c)=0$. For every public realization outside the corresponding $\P$-null set, the Skorokhod representation theorem on $\mathbb R^2$ provides an auxiliary probability space $(\Omega',\mathcal F',\P')$ supporting random vectors with the prescribed conditional distributions and $(\xi_{\rho,n},\zeta_{\rho,n})\to(\xi,\zeta)$ $\P'$-almost surely. The empirical equilibrium set $\widehat{\mathcal M}$ and the selected equilibrium $\widehat m$ are measurable functions of the public realization and $(\xi_{\rho,n},\zeta_{\rho,n})$, preserving their joint conditional distributions under this representation. For $b\downarrow0$, write $C_b=(J-1)/b^2$, $H_b=\widehat y/b^3$ and $T_b(x)=b^{-3}d_J(bx)$, $|x|<b^{-1}$. Integrating $(1-z^2)^{-1}=1+z^2+z^4/(1-z^2)$ over $[0,bx]$ yields $\operatorname{arctanh}(bx)=bx+b^3x^3/3+b^5x^5\int_0^1u^4(1-u^2b^2x^2)^{-1}\,du$. Consequently, $m=bx\in\widehat{\mathcal M}$ if and only if $T_b(x)=x^3/3-C_bx+b^2x^5\int_0^1u^4/(1-u^2b^2x^2)\,du=H_b$. Multiplication by $\sgn(x)$ gives $|x|^3/3+b^2|x|^5\int_0^1u^4(1-u^2b^2x^2)^{-1}\,du=\sgn(x)H_b+C_b|x|\le |H_b|+|C_b||x|$, implying $|x|\le\max\{(6|H_b|)^{1/3},(6|C_b|)^{1/2}\}$. For $(C_b,H_b)\to(C,h)\in\mathbb R^2$, there exists $K<\infty$ such that $b^{-1}\widehat{\mathcal M}\cup\mathcal X_C(h)\subset(-K,K)$ for all sufficiently small $b$. Writing $T(x)=x^3/3-Cx$, we have $\sup_{|x|\le K}|T_b(x)-T(x)|\le K|C_b-C|+b^2K^5/[5(1-b^2K^2)]$ and $T_b'(x)=x^2/(1-b^2x^2)-C_b$, whence $\sup_{|x|\le K}|T_b'(x)-T'(x)|\le |C_b-C|+b^2K^4/(1-b^2K^2)$. Therefore, $\|T_b-T\|_{C^1([-K,K])}\to0$. For $h\notin\mathcal B_C$, write $\mathcal X_C(h)=\{u_1,\ldots,u_s\}$, $u_1<\cdots<u_s$, $s\in\{1,3\}$, with $\min_{1\le j\le s}|u_j^2-C|>0$. Choose pairwise disjoint intervals $I_j=[u_j-\epsilon_j,u_j+\epsilon_j]\subset(-K,K)$ satisfying $\gamma_j=\inf_{x\in I_j}|T'(x)|>0$ and $(T(u_j-\epsilon_j)-h)(T(u_j+\epsilon_j)-h)<0$. The convergence $\|T_b-T\|_{C^1([-K,K])}+|H_b-h|\to0$ implies $\inf_{x\in I_j}|T_b'(x)|\ge\gamma_j/2$ and $(T_b(u_j-\epsilon_j)-H_b)(T_b(u_j+\epsilon_j)-H_b)<0$ for sufficiently small $b$. Hence $\#(b^{-1}\widehat{\mathcal M}\cap I_j)=1$, and the corresponding root $u_{j,b}$ satisfies $|u_{j,b}-u_j|\le2\gamma_j^{-1}(|H_b-h|+\sup_{|x|\le K}|T_b(x)-T(x)|)\to0$. On $K_0=[-K,K]\setminus\bigcup_{j=1}^s\operatorname{int}(I_j)$, compactness yields $\inf_{x\in K_0}|T(x)-h|>0$, implying $\inf_{x\in K_0}|T_b(x)-H_b|>0$ eventually. Consequently, $d_{\mathrm H}(b^{-1}\widehat{\mathcal M},\mathcal X_C(h))\le\max_{1\le j\le s}|u_{j,b}-u_j|\to0$ and $\#\widehat{\mathcal M}=\#\mathcal X_C(h)$ eventually. For $h\ne0$, $\sgn(H_b)=\sgn(h)$ for sufficiently small $b$. By Theorem~\ref{thm:control} and the identity $V_{C,h}(x)-V_{C,h}(-x)=2hx$, $x>0$, the selected roots satisfy $\widehat m/b=u_{s,b}\to u_s=w_C(h)$ for $h>0$ and $\widehat m/b=u_{1,b}\to u_1=w_C(h)$ for $h<0$. For $\eta\in(0,\infty]$, take $b=\delta=r^{1/3}$, giving $C_b=(J-1)/\delta^2=c$ and $H_b=\widehat y/\delta^3=y/r+\xi_{\rho,n}/(\sqrt n r)$. For $0<\eta<\infty$, $H_b\to h_\eta=H+\xi/\sqrt\eta$ $\P'$-almost surely, with $\mathcal L(h_\eta\mid\mathcal W)=\mathcal N(H,s_y^2/\eta)$ and $\P'(h_\eta\in\{0\}\cup\mathcal B_c)=0$. The preceding root estimates yield $(\widehat m/\delta,\delta^{-1}\widehat{\mathcal M},\#\widehat{\mathcal M})\to(w_c(h_\eta),\mathcal X_c(h_\eta),\#\mathcal X_c(h_\eta))$ $\P'$-almost surely. For $\eta=0$, take $b=n^{-1/6}$, so that $C_b=c\delta^2n^{1/3}=c(nr^2)^{1/3}\to0$ and $H_b=\sqrt n\,\widehat y=\sqrt{nr^2}(y/r)+\xi_{\rho,n}\to\xi$. Since $\xi\sim\mathcal N(0,s_y^2)$ with $s_y^2>0$, $\P'(\xi=0)=0$, $\mathcal X_0(\xi)=\{z_0\}$ and $z_0=\sgn(\xi)|3\xi|^{1/3}$, with $T'(z_0)=z_0^2>0$ $\P'$-almost surely. Consequently, $(n^{1/6}\widehat m,n^{1/6}\widehat{\mathcal M},\#\widehat{\mathcal M})\to(z_0,\{z_0\},1)$ $\P'$-almost surely. For $\eta=\infty$, $(\sqrt n r)^{-1}\to0$, $H_b\to H$, $d_{\mathrm H}(\delta^{-1}\widehat{\mathcal M},\mathcal X_c(H))\to0$ and $(m^\star/\delta,\widehat m/\delta)\to(w,w)$, where $w=w_c(H)$ satisfies $w^3/3-cw=H$ and $\kappa=w^2-c=-V_{c,H}''(w)>0$. Let $u_v=m^\star+v(\widehat m-m^\star)$, $v\in[0,1]$. From $d_J(\widehat m)-d_J(m^\star)=\widehat y-y$ and $d_J'(u)=u^2/(1-u^2)-c\delta^2$, the fundamental theorem of calculus gives the exact identity $\sqrt n(\widehat y-y)=\sqrt n\,\delta^2(\widehat m-m^\star)\int_0^1[(u_v/\delta)^2/(1-u_v^2)-c]\,dv$. Since $\sup_{0\le v\le1}|u_v/\delta-w|\le|m^\star/\delta-w|+|\widehat m/\delta-w|\to0$ and $\sup_{0\le v\le1}|u_v|\to0$, we obtain $\int_0^1[(u_v/\delta)^2/(1-u_v^2)-c]\,dv\to w^2-c=\kappa$, yielding $\sqrt n\,\delta^2(\widehat m-m^\star)\to\xi/\kappa$ $\P'$-almost surely. All the preceding limits hold jointly with $(\xi_{\rho,n},\zeta_{\rho,n})\to(\xi,\zeta)$. For the corresponding random vectors $\mathcal V_{\rho,n}$ and limiting vectors $\mathcal V_\eta$, bounded convergence on $(\Omega',\mathcal F',\P')$ gives $\mathsf E_\rho[\psi(\mathcal V_{\rho,n})]\to\E[\psi(\mathcal V_\eta)\mid\mathcal W]$ almost surely along the extracted subsequence for every bounded Lipschitz function $\psi$ on the relevant product space equipped with the Euclidean, Hausdorff and discrete metrics. The subsequence criterion yields $\mathcal V_{\rho,n}\Rightarrow_{\mathcal W}\mathcal V_\eta$ along the original sequence, with convergence in joint probability for the $\mathcal W$-measurable limiting coordinates. For the sign comparison, let $A_{\rho,n}=\{\sgn(\widehat m)\ne\sgn(m^\star)\}$. Since $m^\star/\delta\to w$, $\sgn(w)=\sgn(H)$ and $\P(H=0)=0$, we have $\sgn(m^\star)=\sgn(H)$ eventually along the extracted subsequence. Moreover, $\mathsf P_\rho(\widehat y=0)\to0$ in probability by the almost sure convergence of $H_b$ to a nonzero limit in each regime. For $0\le\eta<\infty$, $\sqrt n\,\widehat y=\sqrt{nr^2}(y/r)+\xi_{\rho,n}\to\sqrt\eta H+\xi$, and $\P'(\sqrt\eta H+\xi=0)=0$. Consequently, $\mathsf P_\rho(A_{\rho,n})\xrightarrow{\P}\P(\sgn(H)\xi<-\sqrt\eta|H|\mid\mathcal W)=\Phi(-\sqrt\eta|H|/s_y)$, which equals $1/2$ for $\eta=0$. For $\eta=\infty$, $\widehat y/r\to H$ implies $\mathsf P_\rho(A_{\rho,n})\xrightarrow{\P}0$. Moreover, $\sqrt n\,\delta^3=\sqrt{nr^2}\to\infty$ and $\sqrt n\,\delta^2(\widehat m-m^\star)=O_{\P}(1)$ yield $(\widehat m-m^\star)/\delta=O_{\P}((nr^2)^{-1/2})\xrightarrow{\P}0$, establishing sufficiency. Conversely, if $nr^2\not\to\infty$, there exists a subsequence satisfying $nr^2\to\eta_0\in[0,\infty)$. Along this subsequence, bounded convergence in probability gives $\P(A_{\rho,n})=\E[\mathsf P_\rho(A_{\rho,n})]\to p_{\eta_0}=\E[\Phi(-\sqrt{\eta_0}|H|/s_y)]>0$, since $|H|<\infty$ almost surely and $s_y>0$. On $A_{\rho,n}$, $|\widehat m-m^\star|\ge|m^\star|$, implying for every $\epsilon>0$ that $\P(|\widehat m-m^\star|/\delta>\epsilon)\ge\P(A_{\rho,n})-\P(|m^\star|/\delta\le\epsilon)$. Since $|m^\star|/\delta\to|w|$ in probability and $\P(|w|=0)=0$, passage to a further almost surely convergent subsequence yields $\lim_{\epsilon\downarrow0}\liminf_{\rho\downarrow0,\,n\to\infty}\P(|\widehat m-m^\star|/\delta>\epsilon)\ge p_{\eta_0}>0$ along that subsequence. This contradicts $(\widehat m-m^\star)/\delta\xrightarrow{\P}0$ and establishes the necessity of $nr^2\to\infty$.
\end{proof}

\begin{corollary}
Let $c>0$, $b_c=2c^{3/2}/3$. The conditional probability of three distinct simulated roots tends in probability to
$\Phi(\sqrt\eta(b_c-H)/s_y)-\Phi(\sqrt\eta(-b_c-H)/s_y)$
for $0\le\eta<\infty$, and to $\ind_{\{|H|<b_c\}}$ for $\eta=\infty$. If $c\le0$ the conditional probability is zero for every panel. At $c=0$ the unique root remains a continuous function of the score at the origin, with cube-root modulus.
\end{corollary}

\subsection{Error in the implemented drift and in realized profit}

Suppose the firm computes the two regional integrals on the panel and implements $a_{\widehat m}(t,x)=\nabla\log h_{\widehat m}(t,x)$ on a fresh path. Only the announcement is estimated here. The continuation expectation defining $h_{\widehat m}$ uses the observed field. This separates error in choosing an equilibrium from any error in solving the linear Dirichlet problem at a given announcement. We compare the two controls on the \emph{same} path. Comparing them along independent controlled paths would include random variation even for identical announcements. Write $Q_*=Q_{m^\star}$, $\theta_X=\tau\wedge S$ and $\|u\|_{*,2}^2=Q_*[\int_0^{\theta_X}|u_s|^2\,ds]$. A drift indexed by a terminal announcement is evaluated at $(s,X_s)$ inside this norm. Let $\mathcal H_s$ denote the private stopped filtration. The derivative of the path log likelihood at the maximizing announcement is
$D^\star=J(g-m^\star\ind_A)$,
and $Q_*D^\star=0$ by equilibrium. Its martingale under $Q_*$ admits a representation
$Q_*[D^\star\mid\mathcal H_t]=\int_0^{t\wedge\theta_X}\beta_s^\star\cdot dB_s^\star$,
where $B^\star$ is the private Wiener process under $Q_*$ and the equality is taken on the stopped filtration. On a continuation from $(t,x)$ with $t<\theta_X$ the left side is
$J\int_D k^D_{S-t}(x,z)w_\rho(z)\exp\{(\lambda+Jm^\star)\sgn z_1-J(m^\star)^2/2\}(\sgn z_1-m^\star)\,dz/h_{m^\star}(t,x)$,
with $k^D$ the Dirichlet heat kernel and $w_\rho=F_\rho$ in the notation of Section 5. The representation identifies $\beta^\star$ by a single stopped conditional expectation even when no uniform gradient bound is available at the end of the trading period.

\begin{lemma}\label{lem:sampledrift}
For $0\le J\le2$, $|\lambda|\le1$, $z\in[-1,1]$ and $u=z-m^\star$,
\begin{align*}
\|a_z-a_{m^\star}-u\beta^\star\|_{*,2}
 &\le C|u|^2,&
\|\beta^\star\|_{*,2}^2&=J^2p(m^\star)(1-(m^\star)^2),\\
\left|H(Q_z\mid Q_*)-\tfrac12u^2\|\beta^\star\|_{*,2}^2\right|
 &\le C|u|^3,&
2H(Q_z\mid Q_*)&=Q_z\int_0^{\theta_X}|a_z-a_{m^\star}|^2\,ds .
\end{align*}
The constant is independent of $\rho$ and of the public realization. More precisely,
$H(Q_z\mid Q_*)-H(Q_*\mid Q_z)=-Jm^\star u^3\|\beta^\star\|_{*,2}^2/3+O(|u|^4)$
uniformly in the same range. The process $\beta^\star_s$ agrees with $\partial_m a_m(s,X_s)|_{m=m^\star}$ up to $ds\,dQ_*$-null sets before exit.
\end{lemma}

\begin{proof}
	Let $L_z=dQ_z/dQ_*$, $M_t^z=Q_*[L_z\mid\mathcal H_t]$, $u=z-m^\star$ and $\mathcal Y_u=uD^\star-Ju^2\ind_A/2$. By Theorem~\ref{thm:control}, $G_z-G_{m^\star}=Ju(g-m^\star\ind_A)-Ju^2\ind_A/2=\mathcal Y_u$, whence $L_z=[Z(m^\star)/Z(z)]e^{\mathcal Y_u}=e^{\mathcal Y_u}/Q_*[e^{\mathcal Y_u}]$. For $0\le J\le2$, $|\lambda|\le1$ and $z,m^\star\in[-1,1]$, we have $|u|\le2$, $\|D^\star\|_\infty\le J(1+|m^\star|)\le4$, $\|\mathcal Y_u\|_\infty\le4|u|+u^2\le12$ and $e^{-12}\le Q_*[e^{\mathcal Y_u}]\le e^{12}$. Moreover, $\partial_u\mathcal Y_u=D^\star-Ju\ind_A$, $\partial_u^2\mathcal Y_u=-J\ind_A$ and $\partial_u^j\mathcal Y_u=0$ for $j\ge3$, implying $\sup_{|u|\le2}\max_{0\le j\le4}\|\partial_u^je^{\mathcal Y_u}\|_\infty\le C$ and $\sup_{|u|\le2}\max_{0\le j\le4}|\partial_u^j(Q_*[e^{\mathcal Y_u}])^{-1}|\le C$. Since $\mathcal Y_0=0$, $Q_*D^\star=0$, $L_{m^\star}=1$ and $\left.\partial_uL_{m^\star+u}\right|_{u=0}=D^\star-Q_*D^\star=D^\star$, Taylor's formula gives $\|L_z-1\|_\infty\le C|u|$, $\|L_z-1-uD^\star\|_\infty\le Cu^2$ and $e^{-24}\le L_z\le e^{24}$. Writing $N_t^\star=Q_*[D^\star\mid\mathcal H_t]$, conditional contraction in $L^\infty(Q_*)$ yields $\sup_{0\le t\le S}|M_t^z-1|\le C|u|$, $\sup_{0\le t\le S}|M_t^z-1-uN_t^\star|\le Cu^2$ and $e^{-24}\le M_t^z\le e^{24}$, $Q_*$-almost surely. By the Markov property under $R$ and Bayes' formula, $M_t^z=R[e^{G_z}\mid\mathcal H_t]Z(m^\star)/(R[e^{G_{m^\star}}\mid\mathcal H_t]Z(z))=[Z(m^\star)/Z(z)]h_z(t,X_t)/h_{m^\star}(t,X_t)$ on $\{t<\theta_X\}$ and $M_t^z=L_z$ on $\{t\ge\theta_X\}$. Let $\mathcal L=\partial_t+\tfrac12\Delta$, $h=h_{m^\star}$, $v=h_z/h$ and $\Delta a=a_z-a_{m^\star}$. On $(0,S)\times D$, $\mathcal Lh_z=\mathcal Lh=0$, $\nabla h=ha_{m^\star}$ and $\nabla v=v(\nabla\log h_z-\nabla\log h)=v\Delta a$. Consequently, $0=\mathcal L(hv)=h\mathcal Lv+v\mathcal Lh+\nabla h\cdot\nabla v=h(\mathcal Lv+a_{m^\star}\cdot\nabla v)$, implying $(\partial_t+\tfrac12\Delta+a_{m^\star}\cdot\nabla)v=0$. Under $Q_*$, $dX_t=a_{m^\star}(t,X_t)\,dt+dB_t^\star$ on $\{t<\theta_X\}$, and It\^o's formula yields $dM_t^z=[Z(m^\star)/Z(z)]\nabla v(t,X_t)\cdot dB_t^\star=M_t^z\Delta a(t,X_t)\cdot dB_t^\star$. For sufficiently large $j\in\mathbb N$, let $\theta_j=(S-j^{-1})\wedge\inf\{t\ge0:\dist(X_t,\partial D)\le j^{-1}\}$, so that $\theta_j\uparrow\theta_X$ $Q_*$-almost surely. The stopped isometry gives $Q_*[\int_0^{\theta_j}(M_s^z)^2|\Delta a(s,X_s)|^2\,ds]=Q_*[(M_{\theta_j}^z-1)^2]\le C^2u^2$. Continuity of the stopped coordinate process implies $\sigma(\bigcup_{j\ge1}\mathcal H_{\theta_j})=\mathcal H_{\theta_X}$ up to $Q_*$-null sets. Since $L_z\in L^\infty(\mathcal H_{\theta_X},Q_*)$, the martingale convergence theorem yields $M_{\theta_j}^z=Q_*[L_z\mid\mathcal H_{\theta_j}]\xrightarrow{L^2(Q_*)}L_z$. By monotone convergence and the isometry, $\|M^z\Delta a\|_{*,2}^2=Q_*[(L_z-1)^2]\le C^2u^2$ and $L_z-1=\int_0^{\theta_X}M_s^z\Delta a(s,X_s)\cdot dB_s^\star$ in $L^2(Q_*)$. Similarly, $\partial_mG_m=J(g-m\ind_A)$ and differentiation under the Dirichlet heat kernel give $\left.\partial_mh_m(t,x)\right|_{m=m^\star}=J\int_D k^D_{S-t}(x,\upsilon)w_\rho(\upsilon)\exp\{(\lambda+Jm^\star)\sgn(\upsilon_1)-J(m^\star)^2/2\}(\sgn(\upsilon_1)-m^\star)\,d\upsilon$. Therefore, on $\{t<\theta_X\}$, $N_t^\star=Q_*[D^\star\mid\mathcal H_t]=\left.\partial_m\log h_m(t,X_t)\right|_{m=m^\star}$. For every compact cylinder $K\subset[0,S)\times D$, interior regularity of the Dirichlet heat kernel and boundedness of $e^{G_m}\partial_mG_m$ justify $\nabla\partial_m\log h_m=\partial_m\nabla\log h_m=\partial_ma_m$ on $K$. Applying It\^o's formula to $N_{t\wedge\theta_j}^\star$ and passing to the limit in $L^2(Q_*)$ yields $N_t^\star=\int_0^{t\wedge\theta_X}\beta_s^\star\cdot dB_s^\star$, where $\beta_s^\star=\left.\partial_ma_m(s,X_s)\right|_{m=m^\star}$ for $ds\,dQ_*$-almost every $(s,\omega)$ satisfying $s<\theta_X$. Since $Q_*g=m^\star p(m^\star)$, $Q_*\ind_A=p(m^\star)$, $g^2=\ind_A$ and $g\ind_A=g$ $Q_*$-almost surely, the isometry gives $\|\beta^\star\|_{*,2}^2=Q_*[(D^\star)^2]=J^2Q_*[g^2-2m^\star g+(m^\star)^2\ind_A]=J^2p(m^\star)(1-(m^\star)^2)\le4$. Subtracting the martingale representations of $L_z-1$ and $uD^\star$ yields $\|M^z\Delta a-u\beta^\star\|_{*,2}=\|L_z-1-uD^\star\|_{L^2(Q_*)}\le Cu^2$. Moreover, $\sup_{0\le t\le S}|(M_t^z)^{-1}-1|\le e^{24}\sup_{0\le t\le S}|M_t^z-1|\le C|u|$ and $\|\Delta a\|_{*,2}\le e^{24}\|M^z\Delta a\|_{*,2}\le C|u|$. The decomposition $\Delta a-u\beta^\star=(M^z)^{-1}(M^z\Delta a-u\beta^\star)+u((M^z)^{-1}-1)\beta^\star$ consequently gives $\|\Delta a-u\beta^\star\|_{*,2}\le e^{24}\|M^z\Delta a-u\beta^\star\|_{*,2}+C|u|^2\|\beta^\star\|_{*,2}\le C'|u|^2$. For $\Psi(x)=x\log x$, $\Psi'(x)=1+\log x$ and $\Psi''(x)=x^{-1}$, It\^o's formula yields $d\Psi(M_t^z)=(1+\log M_t^z)M_t^z\Delta a(t,X_t)\cdot dB_t^\star+\tfrac12M_t^z|\Delta a(t,X_t)|^2\,dt$ on $\{t<\theta_X\}$. Since $\sup_{0\le t\le S}|\log M_t^z|\le24$ and $\|M^z\Delta a\|_{*,2}<\infty$, the stochastic integral is a square-integrable martingale. Taking expectations and applying conditional expectation together with Tonelli's theorem gives $2H(Q_z\mid Q_*)=2Q_*[L_z\log L_z]=Q_*[\int_0^{\theta_X}M_t^z|\Delta a(t,X_t)|^2\,dt]=Q_*[L_z\int_0^{\theta_X}|\Delta a(t,X_t)|^2\,dt]=Q_z[\int_0^{\theta_X}|\Delta a(t,X_t)|^2\,dt]$. Accordingly, $|2H(Q_z\mid Q_*)-\|\Delta a\|_{*,2}^2|\le C|u|\|\Delta a\|_{*,2}^2\le C'|u|^3$ and $|\|\Delta a\|_{*,2}^2-u^2\|\beta^\star\|_{*,2}^2|\le(\|\Delta a\|_{*,2}+|u|\|\beta^\star\|_{*,2})\|\Delta a-u\beta^\star\|_{*,2}\le C''|u|^3$, implying $|H(Q_z\mid Q_*)-\tfrac12u^2\|\beta^\star\|_{*,2}^2|\le C|u|^3$. To determine the entropy asymmetry, write $M=Q_*[e^{\mathcal Y_u}]$, $p=p(m^\star)$ and $v_j=Q_*[(D^\star)^j]$, $j=2,3$. From $\ind_AD^\star=D^\star$, $\ind_A^2=\ind_A$ and $Q_*D^\star=0$, we obtain $Q_*\mathcal Y_u=-Ju^2p/2$, $Q_*[\mathcal Y_u^2]=u^2v_2-Ju^3Q_*[\ind_AD^\star]+J^2u^4p/4=u^2v_2+J^2u^4p/4$ and $Q_*[\mathcal Y_u^3]=u^3v_3+O(|u|^4)$. Since $\|\mathcal Y_u\|_\infty\le6|u|$ for $|u|\le2$, Taylor expansion gives $M=1+Q_*\mathcal Y_u+\tfrac12Q_*[\mathcal Y_u^2]+\tfrac16Q_*[\mathcal Y_u^3]+O(|u|^4)=1+\tfrac12u^2(v_2-Jp)+\tfrac16u^3v_3+O(|u|^4)$ and $Q_*[\mathcal Y_ue^{\mathcal Y_u}]=Q_*\mathcal Y_u+Q_*[\mathcal Y_u^2]+\tfrac12Q_*[\mathcal Y_u^3]+O(|u|^4)=u^2(v_2-Jp/2)+\tfrac12u^3v_3+O(|u|^4)$. Using $M-1=O(u^2)$ and $M^{-1}=1+O(u^2)$, we obtain $\log M=\tfrac12u^2(v_2-Jp)+\tfrac16u^3v_3+O(|u|^4)$ and $M^{-1}Q_*[\mathcal Y_ue^{\mathcal Y_u}]=u^2(v_2-Jp/2)+\tfrac12u^3v_3+O(|u|^4)$. Hence $H(Q_z\mid Q_*)=M^{-1}Q_*[\mathcal Y_ue^{\mathcal Y_u}]-\log M=\tfrac12u^2v_2+\tfrac13u^3v_3+O(|u|^4)$ and $H(Q_*\mid Q_z)=\log M-Q_*\mathcal Y_u=\tfrac12u^2v_2+\tfrac16u^3v_3+O(|u|^4)$. Under $Q_*$, $Q_*(g=\pm1\mid A)=(1\pm m^\star)/2$, implying $v_3=J^3p\,Q_*[(g-m^\star)^3\mid A]=J^3p[m^\star-3m^\star+3(m^\star)^3-(m^\star)^3]=-2J^3pm^\star(1-(m^\star)^2)=-2Jm^\star v_2$. Substitution of $v_2=\|\beta^\star\|_{*,2}^2$ yields $H(Q_z\mid Q_*)-H(Q_*\mid Q_z)=\tfrac16u^3v_3+O(|u|^4)=-\tfrac13Jm^\star u^3\|\beta^\star\|_{*,2}^2+O(|u|^4)$. 
\end{proof}

\noindent We invoke the private profit $\Pi$ and potential $\mathcal V$ of Section 2. With the panel kept constant inside the path expectations write
$\mathcal R_n=\Pi(Q_*,m^\star)-\Pi(Q_{\widehat m},m^\star)$,
$\mathcal L_n=\mathcal V(Q_*)-\mathcal V(Q_{\widehat m})$ and
$\mathcal A_n=l(m^\star)-l(\widehat m)$,
where $l(z)=\log Z(z)$. The first quantity measures a unilateral loss at the actual maximizing equilibrium. The second allows the population composition to change with the implemented law. The third compares the optimized profits at the two announcements. In the present model all three are nonnegative. The distinction between them changes the number of powers of the critical scale in a numerical error bound.

\begin{proposition}\label{prop:sampleregret}
With $\eta$ as in Proposition~\ref{prop:sampleresolution}, let $a_n>0$, $b_n>0$, $\Delta_\eta$ and $C_\eta$ be given by the following array.
\begin{center}
\begin{tabular}{@{}ccccc@{}}
\toprule
$\eta$ & $a_n$ & $b_n$ & $\Delta_\eta$ & $C_\eta$\\
\midrule
$\infty$ & $\sqrt n\,\delta^2$ & $n\delta^2$ & $\xi/\kappa$ & $\xi^2/(2\kappa)$\\
$(0,\infty)$ & $\delta^{-1}$ & $\delta^{-4}$ & $w_\eta-w$ & $V_{c,H}(w)-V_{c,H}(w_\eta)$\\
$0$ & $n^{1/6}$ & $n^{2/3}$ & $z_0$ & $z_0^4/12$\\
\bottomrule
\end{tabular}
\end{center}
Write $E_a=a_{\widehat m}-a_{m^\star}-(\widehat m-m^\star)\beta^\star$. Then $a_n\|E_a\|_{*,2}\to0$ in joint probability. The loss vector has the limit
$(a_n^2\mathcal R_n,b_n\mathcal L_n,b_n\mathcal A_n,n(\mathcal A_n-\mathcal L_n))\Rightarrow_{\mathcal W}
p_*(\Delta_\eta^2/2,C_\eta,C_\eta,\xi^2/2)$.
There is also a gain from reoptimizing after observing the induced composition. With $\widetilde m=Q_{\widehat m}(g)/Q_{\widehat m}(A)$ and
$\mathcal B_n=\Pi(Q_{\widetilde m},\widetilde m)-\Pi(Q_{\widehat m},\widetilde m)$,
$n\mathcal B_n\Rightarrow_{\mathcal W}p_*\xi^2/2$ jointly with the preceding vector. 
\end{proposition}

\begin{proof}
The entropy identity $\Pi(Q_*,m^\star)-\Pi(Q,m^\star)=H(Q\mid Q_*)$ follows from $\log(dQ_*/dR)=G_{m^\star}-l(m^\star)$. Lemma~\ref{lem:sampledrift} therefore applies with $z=\widehat m$. By Proposition~\ref{prop:sampleresolution}, $a_n(\widehat m-m^\star)\Rightarrow_{\mathcal W}\Delta_\eta$. For $\eta=0$ this uses $n^{1/6}m^\star=(nr^2)^{1/6}m^\star/\delta\to0$ in probability. All three scales $a_n$ tend to infinity. Consequently $a_n|\widehat m-m^\star|^2\to0$ and $a_n^2|\widehat m-m^\star|^3\to0$ in joint probability. Also $p(m^\star)\to p_*$, $J\to1$ and $m^\star\to0$ imply $\|\beta^\star\|_{*,2}^2\to p_*$ in probability, giving both the asserted drift approximation and the first loss limit. For the remaining coordinates set $U(z)=\tanh(y+Jz)$, the actual conditional mean of $g$ under $Q_z$. Completing the square in the population payoff yields
$\mathcal V(Q_z)=\Pi(Q_z,z)+Jp(z)(U(z)-z)^2/2=l(z)+Jp(z)(U(z)-z)^2/2$.
Since $U(m^\star)=m^\star$ and $\widehat m=\tanh(\widehat y+J\widehat m)$,
$\mathcal A_n-\mathcal L_n=\tfrac J2 p(\widehat m)(\widehat y-y)^2(\int_0^1[1-\tanh^2(y+J\widehat m+t(\widehat y-y))]\,dt)^2$.
The integral tends to one in joint probability and $p(\widehat m)\to p_*$, so multiplication by $n$ gives the last asserted coordinate. To identify the reoptimization gain, write $\widetilde m=U(\widehat m)$ and $d=\widetilde m-\widehat m$. The integral just evaluated gives $\sqrt n\,d\Rightarrow_{\mathcal W}-\xi$. The logarithm of the ratio of the two path weights is
$G_{\widetilde m}-G_{\widehat m}=d\,J(g-\widehat m\ind_A)-d^2J\ind_A/2=:V_d$.
Since the profit gap equals $H(Q_{\widehat m}\mid Q_{\widetilde m})$, we have $\mathcal B_n=\log Q_{\widehat m}(e^{V_d})-Q_{\widehat m}V_d$. For the centered variable $V_d-Q_{\widehat m}V_d$, bounded by $C|d|$, expansion of the exponential and logarithm gives
$\mathcal B_n=d^2 J^2\operatorname{Var}_{Q_{\widehat m}}(g-\widehat m\ind_A)/2+O(|d|^3)$.
Here the variance equals
$p(\widehat m)(1-2\widehat m\widetilde m+\widehat m^2)-p(\widehat m)^2d^2\to p_*$,
which proves the additional limit and $n(\mathcal A_n-\mathcal L_n-\mathcal B_n)\to0$ in joint probability. The distinct power of $n$ arises from comparing the computed strategy with a best response to its own induced composition instead of a best response to $m^\star$. In every row $b_n/n\to0$, using $n\delta^4=(nr^2)\delta^{-2}\to\infty$ in the middle row. It remains to identify the optimized profit gap. For a scale $b\downarrow0$ take $C=(J-1)/b^2$, $h=y/b^3$ and $t=t_\rho$. On $|x|,|C|,|h|\le M$ Taylor expansion with uniform sixth derivative bound on compact sets gives
$\log\cosh(y+Jbx)-\log\cosh y-Jb^2x^2/2=b^4V_{C,h}(x)+O_M(b^6)$.
In fact $y+Jbx=bx+b^3(h+Cx)$ and the quadratic term in the difference contributes $b^4(hx+Cx^2/2)+O_M(b^6)$, while the fourth power contributes $-b^4x^4/12+O_M(b^6)$. Through $l(bx)=\log(q+\exp\{t+\log\cosh(y+Jbx)-Jb^2x^2/2\})$ the difference becomes $l(bx)-l(0)=p(0)b^4V_{C,h}(x)+O_M(b^6)$ since the second derivative of $v\mapsto\log(q+e^v)$ is bounded by $1/4$. For $0<\eta<\infty$, take $b=\delta$, $h\to H$ in probability and $(m^\star/b,\widehat m/b)\Rightarrow_{\mathcal W}(w,w_\eta)$. For $\eta=0$, use $b=n^{-1/6}$, $(C,h)\to(0,0)$ in probability and $(m^\star/b,\widehat m/b)\Rightarrow_{\mathcal W}(0,z_0)$. In either case the compact bounds may first be imposed and then removed by tightness of all five variables and $p(0)\to p_*$. This proves the two finite rows. For $\eta=\infty$ a Taylor remainder of order $\delta^6$ in the value itself need not be negligible, so use the derivative at the true optimizer. The identities
$l'(z)=Jp(z)(U(z)-z)$,
$p'(z)=(1-p(z))l'(z)$ and
$l''(z)=J^2p(z)(1-p(z))(U(z)-z)^2+Jp(z)[J(1-U(z)^2)-1]$
hold on $[-1,1]$. Along the segment $u_t=m^\star+t(\widehat m-m^\star)$ we have $\sup_t|u_t/\delta-w|\to0$ in joint probability. Uniformly in $t$, $U(u_t)-u_t=O_{\P}(\delta^3)$ by $\tanh z=z+O(|z|^3)$, and $p(u_t)\to p_*$ in probability. It follows that $\sup_t|\delta^{-2}l''(u_t)+p_*\kappa|\to0$ in probability. Since $l'(m^\star)=0$,
$n\delta^2\mathcal A_n=-[\sqrt n\delta^2(\widehat m-m^\star)]^2\int_0^1(1-t)\delta^{-2}l''(u_t)\,dt\Rightarrow_{\mathcal W}p_*\xi^2/(2\kappa)$.
All uses of terms negligible in joint probability are valid conditionally by $\P(\mathsf P_\rho(|D|>\epsilon)>\epsilon)\le\P_{\rm joint}(|D|>\epsilon)/\epsilon$ for an error $D$, and the joint assertions follow by applying the same expansions to the common vector of log errors.
\end{proof}

\subsection{A common panel for the two profit calculations}

For the same firm, an absolute profit and a profit increment may require very different amounts of simulation. Let
$P_\rho=l(m^\star)-l(0)$, $\widehat P_n=\widehat l(\widehat m)-\widehat l(0)$,
$\widehat P_n^{\rm ind}=\widehat l(\widehat m)-\widehat l^{\,\prime}(0)$,
where the prime on the function in the last expression denotes an independent replica of the panel at the same public observation. Both panels have size $n$. We use $\zeta'$ for the corresponding independent copy of $\zeta$ on the limit extension. All comparisons use the population value $P_\rho$ for the realized field. The value $l(0)$ contains randomness from the geometric mean of the regional returns, which disappears to first order when both terms use the same panel.

\begin{proposition}\label{prop:samplepremium}
	For any $n\to\infty$ and $\rho\downarrow0$, $\sqrt n(\widehat l(\widehat m)-l(m^\star))\Rightarrow_{\mathcal W}p_*\zeta$ and $\sqrt n(\widehat P_n^{\rm ind}-P_\rho)\Rightarrow_{\mathcal W}p_*(\zeta-\zeta')$. For a common panel, write $E_n=\widehat P_n-P_\rho$ and $\eta=\lim nr^2$. Then
	\begin{align*}
		\sqrt n\,E_n/\delta&\Rightarrow_{\mathcal W}p_*w\xi &&(\eta=\infty),\\
		\delta^{-4}E_n&\Rightarrow_{\mathcal W}p_*[V_{c,h_\eta}(w_\eta)-V_{c,H}(w)] &&(0<\eta<\infty),\\
		n^{2/3}E_n&\Rightarrow_{\mathcal W}p_*z_0^4/4 &&(\eta=0).
	\end{align*}
	In joint probability, $E_n=o(\delta^4)$ if and only if $nr^2\to\infty$, while each of the first two errors is $o(\delta^4)$ if and only if $n\delta^8\to\infty$. Replacing each log profit $v$ by the survival probability $1-qe^{-v}$ before differencing preserves these criteria and multiplies every limiting random variable by $1-p_*$.
\end{proposition}

\begin{proof}
Retain $\mathscr L_J(z,h,t)=\log(q+e^{t-Jz^2/2}\cosh(h+Jz))$ and the corresponding $\mathscr P_J$ from Lemma~\ref{lem:samplecov}. Let $e_1=\widehat y-y$, $e_2=\widehat t-t_\rho$. For $0\le u\le1$ set $h_u=y+ue_1$, $t_u=t_\rho+ue_2$ and $p_u(z)=\mathscr P_J(z,h_u,t_u)$. Along the segment joining the two data vectors the identity
$\widehat l(z)-l(z)=e_1\int_0^1 p_u(z)\tanh(h_u+Jz)\,du+e_2\int_0^1p_u(z)\,du$
is exact. On every subsequence there is a further one with $nr^2\to\eta\in[0,\infty]$. For each of the three regimes $\widehat m\to0$, $m^\star\to0$, $\sup_u|h_u|\to0$ and $\sup_u|t_u-\log(2B_*)|\to0$ in joint probability. The same statements imply $\sup_u|p_u(\widehat m)-p_*|\to0$. With $z=\widehat m$ the first integral tends to zero and the second to $p_*$. Proposition~\ref{prop:sampleregret} gives $\sqrt n\mathcal A_n=O_{\P}(\sqrt n/b_n)=o_{\P}(1)$. Indeed $\sqrt n/b_n=1/(\sqrt n\delta^2)$ for $\eta=\infty$, $\sqrt n/b_n=(\sqrt n r)\delta$ for $0<\eta<\infty$ and $\sqrt n/b_n=n^{-1/6}$ for $\eta=0$. Subtracting $\mathcal A_n$ from the estimation error at $\widehat m$ proves the first limit. At $z=0$ the same segment formula for the independent replica gives the second limit, since conditional independence yields product convergence of the two Gaussian limits. Both laws are independent of $\eta$ and the preceding extraction applies to any initial subsequence. For the common panel let $D_n(z)=(\widehat l(z)-l(z))-(\widehat l(0)-l(0))$. Then $\widehat P_n-P_\rho=D_n(\widehat m)-\mathcal A_n$. If $\eta=\infty$, $\sup_u|h_u|=O_{\P}(\delta^3)$, $\widehat m/\delta\to w$ in probability and $J=1+c\delta^2$. Consequently
$\sup_u|\delta^{-1}[p_u(\widehat m)\tanh(h_u+J\widehat m)-p_u(0)\tanh h_u]-p_*w|\to0$ in joint probability. The level coefficient satisfies
$\sup_u|p_u(\widehat m)-p_u(0)|=O_{\P}(\delta^4)$ by the compact expansion in the preceding proof at $b=\delta$ with $h=h_u/\delta^3$ and by differentiation of $1-q\exp(-\mathscr L_J)$. It follows that $(\sqrt n/\delta)D_n(\widehat m)\Rightarrow_{\mathcal W}p_*w\xi$. Since $\sqrt n/(\delta b_n)=1/(\sqrt n r)\to0$, this proves the first common-panel limit. At $0<\eta<\infty$ the Taylor expansion applies separately to the population and empirical values with tight inputs $(y/\delta^3,\widehat y/\delta^3,m^\star/\delta,\widehat m/\delta)$. The resulting limit uses $\mathscr P_J(0,\widehat y,\widehat t)\to p_*$ and the joint convergence of the four inputs to $(H,h_\eta,w,w_\eta)$. For $\eta=0$ the scale $b=n^{-1/6}$ gives $b^{-4}P_\rho\to0$ while
$b^{-4}\widehat P_n\Rightarrow_{\mathcal W} p_*[\xi z_0-z_0^4/12]$.
Here $\xi=z_0^3/3$ yields $z_0^4/4$ inside the last expression. To transfer these statements to survival, use the increasing function $F(v)=1-qe^{-v}$ and $l_*=\log(q+2B_*)$. For a single absolute level the mean value formula applies as $\widehat l(\widehat m),l(m^\star)\to l_*$ and $F'(l_*)=1-p_*$, with the same derivative for an independent estimate of $l(0)$. A common panel calls for more precision. Let $a=l(0)$, $\widehat a=\widehat l(0)$ and define $D_F(v,z)=F(v+z)-F(v)$. Decompose the difference as
$D_F(\widehat a,\widehat P_n)-D_F(\widehat a,P_\rho)+D_F(\widehat a,P_\rho)-D_F(a,P_\rho)$.
The first difference is $(\widehat P_n-P_\rho)(1-p_*+o_{\P}(1))$ by continuity of $F'$ and vanishing increments. The second is bounded on the common compact range by $C|\widehat a-a||P_\rho|$ since $|\partial_vD_F(v,z)|\le C|z|$. Its order is $O_{\P}(n^{-1/2}\delta^4)$ by Theorem~\ref{thm:cusp}, and multiplication by the three respective factors gives $O_{\P}(\delta^3)$, $O_{\P}(n^{-1/2})$ or $O_{\P}(n^{1/6}\delta^4)$. All vanish in their respective regimes, the last by $n^{1/6}\delta=(nr^2)^{1/6}\to0$. A compact range may be imposed with arbitrarily high probability for any panel satisfying the assumed joint central limit theorem. For the necessity argument, the function $h\mapsto\max_x V_{c,h}(x)$ is even and strictly increasing on $[0,\infty)$. For $0<h<h'$ this follows by evaluating at $w_c(h)>0$, which gains $(h'-h)w_c(h)>0$. At $h=0$ use the positive maximizer if $c>0$ and otherwise use a small positive $x$ at $h'>0$. Since $\xi$ has a continuous density independent of $H$, $|h_\eta|=|H|$ has zero probability at finite positive $\eta$. The last two common-panel limits are therefore nonzero a.s., and in the last case $n^{2/3}\delta^4=(nr^2)^{2/3}\to0$. Every bounded subsequential limit of $nr^2$ excludes $o_{\P}(\delta^4)$ precision. Divergence suffices by $(\delta/\sqrt n)/\delta^4=1/(\sqrt n r)$. For the two errors involving the absolute level, $p_*>0$ and $s_t^2>0$ give nondegenerate Gaussian limits on the $\sqrt n$ scale, proving the remaining equivalence by the same subsequence argument.
\end{proof}

\begin{example}
	Let $s_y^2>0$ be the variance in Lemma~\ref{lem:samplecov} and let $Z\sim\mathcal N(0,1)$ be
	independent of the public field $(U^\rho)_{\rho>0}$. When $\sqrt n\,r\to1$, the limiting
	selected equilibrium changes from $w_c(H)$ to $w_c(H+s_yZ)$. The corresponding budgets are
	$n\sim L$ at the first spatial order and $n\sim L^2$ at the second. For $c=0$,
	$w_0(h)=\sgn(h)|3h|^{1/3}$, so the preferred side changes precisely on $\mathcal
	E=\{H(H+s_yZ)<0\}$, up to a null set. At the first spatial order, $H=\ell+\sigma_H Z'$, where
	$\sigma_H>0$ and $Z'\sim\mathcal N(0,1)$ is independent of $Z$. For $\ell=0$, the symmetric
	difference of the half-planes $Z'>0$ and $\sigma_H Z'+s_y Z>0$ consists of two sectors of angle
	$\theta=\arctan(s_y/\sigma_H)$. Rotational invariance of $(Z',Z)$ gives $\P(\mathcal
	E)=2\theta/(2\pi)=\arctan(s_y/\sigma_H)/\pi$.
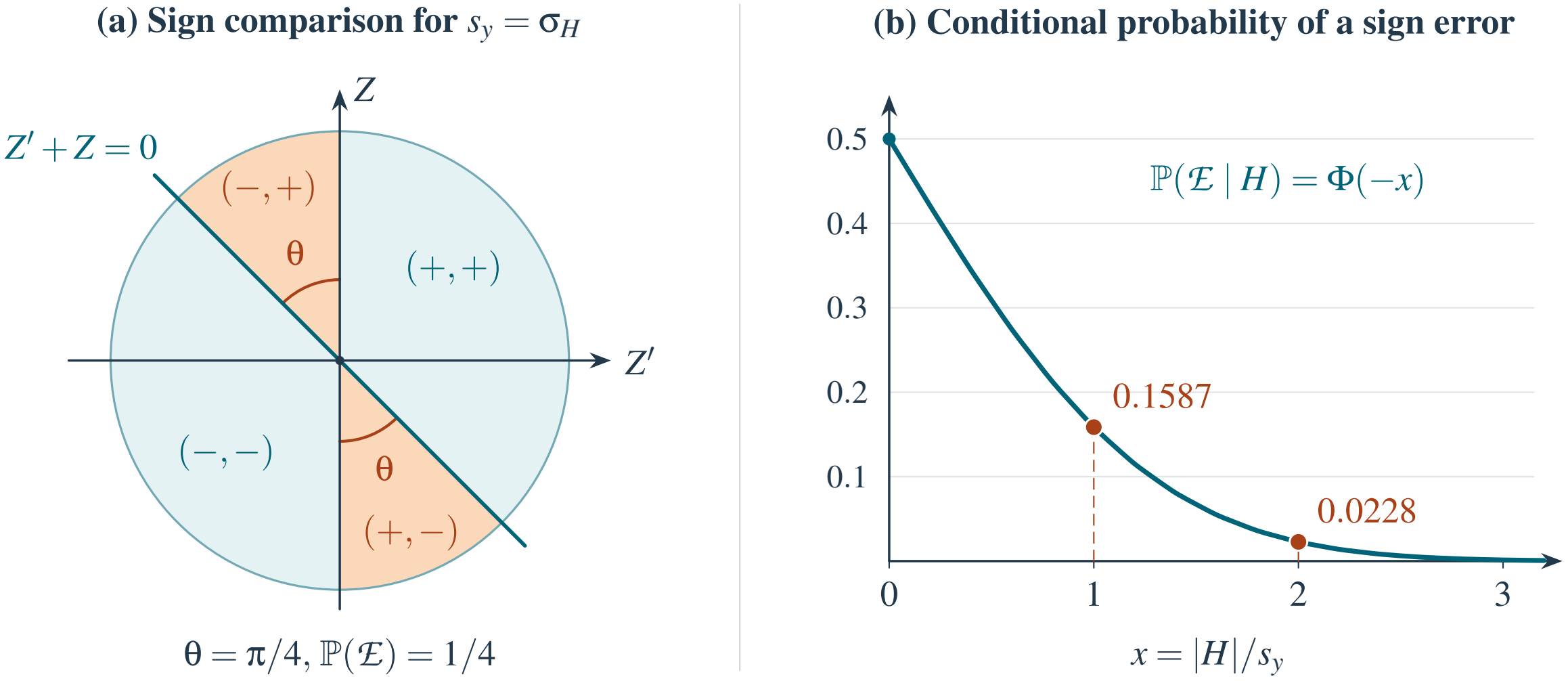
	\begin{center}
		\begin{tikzpicture}[>=Stealth,font=\small,line cap=round,line join=round]
			\definecolor{sea}{HTML}{006378}
			\definecolor{ember}{HTML}{A84018}
			\definecolor{ink}{HTML}{22384B}
			\definecolor{mist}{HTML}{E4F2F3}
			\definecolor{sand}{HTML}{FBD8BA}
			\tikzset{axis/.style={->,ink,line width=.65pt},
				head/.style={font=\small\bfseries,text=ink}}
			\node[head] at (0,3.28) {(a) Sign comparison for $s_y=\sigma_H$};
			\draw[ink!22] (3.91,-3.03)--(3.91,3.48);
			\node[head] at (8.35,3.28) {(b) Conditional probability of a sign error};
			\fill[mist] (0,0) circle (2.24);
			\foreach \ang in {90,270}{
				\fill[sand] (0,0)--(\ang:2.24) arc (\ang:\ang+45:2.24)--cycle;
				\draw[ember,line width=.8pt] (\ang:.79) arc (\ang:\ang+45:.79);
				\node[ember] at (\ang+22.5:1.14) {$\theta$};
			}
			\draw[sea!55,line width=.6pt] (0,0) circle (2.24);
			\draw[axis] (-2.65,0)--(2.65,0) node[right] {$Z'$};
			\draw[axis] (0,-2.43)--(0,2.65) node[right] {$Z$};
			\draw[sea,line width=1.05pt] (135:2.56)--(315:2.56);
			\node[sea,anchor=south east,inner sep=1pt] at (-1.74,1.90) {$Z'+Z=0$};
			\node[sea] at (39:1.43) {$(+,+)$};
			\node[sea] at (219:1.43) {$(-,-)$};
			\node[ember] at (112.5:1.82) {$(-,+)$};
			\node[ember] at (292.5:1.82) {$(+,-)$};
			\fill[ink] (0,0) circle (1.25pt);
			\node[ink] at (0,-2.89) {$\theta=\pi/4,\,\P(\mathcal E)=1/4$};
			\begin{scope}[shift={(5.37,-1.96)},x=2.00cm,y=8.25cm]
				\foreach \y in {0.1,0.2,0.3,0.4,0.5}{
					\draw[ink!14] (0,\y)--(3.15,\y);
					\node[left=2pt,ink,font=\footnotesize] at (0,\y) {$\y$};
				}
				\draw[axis] (0,0)--(3.29,0);
				\draw[axis] (0,0)--(0,.552);
				\foreach \x in {0,1,2,3}{
					\draw[ink] (\x,0)--(\x,-.008) node[below,ink] {$\x$};
				}
				\draw[sea,line width=1.35pt] plot[smooth,tension=.32] coordinates {
					(0,.500000) (.2,.420740) (.4,.344578) (.6,.274253)
					(.8,.211855) (1,.158655) (1.2,.115070) (1.4,.080757)
					(1.6,.054799) (1.8,.035930) (2,.022750) (2.2,.013903)
					(2.4,.008198) (2.6,.004661) (2.8,.002555) (3,.001350)
					(3.2,.000687)};
				\node[sea] at (1.95,.45) {$\P(\mathcal E\mid H)=\Phi(-x)$};
				\foreach \x/\y/\prob in {1/.158655/0.1587,2/.022750/0.0228}{
					\draw[ember,densely dashed] (\x,0)--(\x,\y);
					\filldraw[fill=ember,draw=white,line width=.55pt]
					(\x,\y) circle (2.45pt);
					\node[ember,above right=2pt] at (\x,\y) {$\prob$};
				}
				\fill[sea] (0,.5) circle (1.8pt);
				\node[ink] at (1.56,-.113) {$x=|H|/s_y$};
			\end{scope}
		\end{tikzpicture}
	\end{center}
	In panel~(a), each pair gives the signs of $H$ and $H+s_yZ$, respectively. The two orange
	sectors have total angle $\pi/2$, so a panel with $n\sim L$ selects the wrong side with
	limiting probability $1/4$ when $s_y=\sigma_H$. Panel~(b) applies at both spatial orders, since
	$\P(\mathcal E\mid H)=\Phi(-|H|/s_y)$ almost surely. At the second spatial order,
	$H=\ell+F_f''(0){:}Y_T^2{:}(\phi_0)/(4B_*)$. The limiting unconditional error
	$\E[\Phi(-|H|/s_y)]$ depends on the law of the tested Wick square. Replacing its centered
	contribution by a Gaussian variable of equal variance need not preserve this probability.
\end{example}

\noindent Table~\ref{tab:samplebudget} expresses the three scales in terms of $L$. A budget comparable with the table entry leaves an order-one transition in the corresponding scaled law. Negligible simulation error requires the sample size divided by the indicated entry to diverge. The first column of numbers concerns a population and the next two concern independent numerical samples.
\begin{table}[htbp]
\centering
\caption{Population size and path samples at critical resolution. The last column applies to absolute profits or a difference measured on two independent panels.}\label{tab:samplebudget}
\begin{tabular}{@{}lccc@{}}
\toprule
Signal scale & Population $N$ & Common panel $n$ & Level panel $n$\\
\midrule
$r=L^{-1/2}$ & $L^{2/3}$ & $L$ & $L^{4/3}$\\
$r=L^{-1}$ & $L^{4/3}$ & $L^2$ & $L^{8/3}$\\
\bottomrule
\end{tabular}
\end{table}

\subsection{Confidence sets through a change of branch}

The curvature factor in Proposition~\ref{prop:sampleresolution} can be close to zero. A confidence interval obtained by dividing a standard error by $d_J'(\widehat m)$ is then sensitive to sampling noise. A direct inversion of the path contrast also covers a field value at which the number of equilibria changes. It uses the same panel for all the external incentives considered in a comparative statics calculation. We use the original independent scores $D_j^\theta=(D_{+,j}^\theta,D_{-,j}^\theta)^\top$ of Lemma~\ref{lem:samplecov} with deterministic $\theta$. Define
$\widehat\Sigma=n^{-1}\sum_{j=1}^n(D_j^\theta-\widetilde B)(D_j^\theta-\widetilde B)^\top$,
$\widehat s_y^2=\max\{n^{-1},(T_{\widehat B}\widehat\Sigma T_{\widehat B}^\top)_{11}\}$,
$\widehat h=\widehat y-\lambda$, $\mathfrak h_\rho=y-\lambda$, $z_\alpha=\Phi^{-1}(1-\alpha/2)$ for $0<\alpha<1$ and $d_n=z_\alpha \widehat s_y/\sqrt n$. For any pair of market parameters $(J,\lambda)$ define
$I_n(\lambda)=[\lambda+\widehat h-d_n,\lambda+\widehat h+d_n]$,
$\mathcal C_n(J,\lambda)=\{m\in(-1,1)\colon d_J(m)\in I_n(\lambda)\}$.
Let $z_J=0$ for $J\le1$ and let $z_J$ be the positive solution to $d_J(z_J)=0$ for $J>1$. Retain $\mathcal C_n^\star(J,\lambda)=\mathcal C_n(J,\lambda)\cap\{|m|\ge z_J\}$ for maximizing equilibria. We give the sizes in the same scales as the simulated announcements, with the full root set included even when selection is not the object of inference.

\begin{proposition}
With conditional probability converging in probability to $1-\alpha$, the inclusion of the population equilibrium set in $\mathcal C_n(J,\lambda)$ and of its maximizing subset in $\mathcal C_n^\star(J,\lambda)$ holds simultaneously for all $J\ge0,\lambda\in\Re$. Under the critical scaling and $0<\eta<\infty$, let
$I_\eta=[h_\eta-z_\alpha s_y/\sqrt\eta,h_\eta+z_\alpha s_y/\sqrt\eta]$ and
$E_c(I)=\{x\in\Re\colon x^3/3-cx\in I\}$. In the product Hausdorff metric,
\begin{align*}
 \delta^{-1}(\mathcal C_n,\mathcal C_n^\star)
 &\Rightarrow_{\mathcal W}
 (E_c(I_\eta),E_c(I_\eta)\cap\{|x|\ge\sqrt{3c^+}\}),\\
 n^{1/6}(\mathcal C_n,\mathcal C_n^\star)
 &\Rightarrow_{\mathcal W}
 (E_0(I_0),E_0(I_0)) &&(\eta=0),
\end{align*}
where the first line is for $0<\eta<\infty$ and $I_0=[\xi-z_\alpha s_y,\xi+z_\alpha s_y]$. At $\eta=\infty$ the selected set is a single interval with probability tending to one and
$\sqrt n\,\delta^2(\mathcal C_n^\star-m^\star)\Rightarrow_{\mathcal W}
[(\xi-z_\alpha s_y)/\kappa,(\xi+z_\alpha s_y)/\kappa]$.
\end{proposition}

\begin{proof}
	Let $X_j=D_j^\theta-B$, $\overline X_n=n^{-1}\sum_{j=1}^nX_j=\widetilde B-B$ and $\Sigma_\rho=\mathsf E_\rho[X_jX_j^\top]$. Conditional independence of $(X_j)_{1\le j\le n}$, $\mathsf E_\rho X_j=0$ and $\sup_{1\le j\le n}\|X_j\|_\infty\le C$ imply $\mathsf E_\rho\|\overline X_n\|^2=n^{-1}\operatorname{tr}(\Sigma_\rho)\le C/n$ and $\mathsf E_\rho\|\overline X_n\|^4\le C/n^2$. From $\widehat\Sigma=n^{-1}\sum_{j=1}^nX_jX_j^\top-\overline X_n\overline X_n^\top$ and $\|\overline X_n\overline X_n^\top\|_{\rm F}^2=\|\overline X_n\|^4$, where $\|\cdot\|_{\rm F}$ denotes the Frobenius norm, we obtain $\mathsf E_\rho\|\widehat\Sigma-\Sigma_\rho\|_{\rm F}^2\le2n^{-1}\mathsf E_\rho\|X_1X_1^\top-\Sigma_\rho\|_{\rm F}^2+2\mathsf E_\rho\|\overline X_n\|^4\le C/n$. Let $\mathcal I=[\omega f_-/2,2\omega f_+]$. Since $B\in\mathcal I^2$, $\widehat B=\operatorname{proj}_{\mathcal I^2}\widetilde B$ and $\|\widehat B-B\|\le\|\widetilde B-B\|$, the Lipschitz continuity of $x\mapsto x^{-1}$ on $\mathcal I$ yields $\mathsf E_\rho\|T_{\widehat B}-T_B\|_{\rm F}^2\le C\mathsf E_\rho\|\widehat B-B\|^2\le C/n$. Moreover, $\sup_{b\in\mathcal I^2}\|T_b\|_{\rm F}+\|\Sigma_\rho\|_{\rm F}+\|\widehat\Sigma\|_{\rm F}\le C$, whence $\mathsf E_\rho\|T_{\widehat B}\widehat\Sigma T_{\widehat B}^\top-T_B\Sigma_\rho T_B^\top\|_{\rm F}^2\le C\mathsf E_\rho[\|\widehat\Sigma-\Sigma_\rho\|_{\rm F}^2+\|T_{\widehat B}-T_B\|_{\rm F}^2]\le C/n$. By Lemma~\ref{lem:samplecov}, $(T_B\Sigma_\rho T_B^\top)_{11}\xrightarrow{\P}s_y^2>0$, implying $\widehat s_y^2=\max\{n^{-1},(T_{\widehat B}\widehat\Sigma T_{\widehat B}^\top)_{11}\}\xrightarrow{\P}s_y^2$ in joint probability. Since $\widehat h-\mathfrak h_\rho=\widehat y-y$ and $\sqrt n(\widehat y-y)\Rightarrow_{\mathcal W}\xi\sim\mathcal N(0,s_y^2)$, conditional Slutsky convergence gives $\sqrt n(\widehat h-\mathfrak h_\rho)/\widehat s_y\Rightarrow_{\mathcal W}\mathcal N(0,1)$. For $|m|<1$, $d_J'(m)=(1-m^2)^{-1}-J$, $d_J''(m)=2m(1-m^2)^{-2}$ and $d_J(-m)=-d_J(m)$. For $J>1$, let $a_J=\sqrt{1-J^{-1}}$. Then $d_J'(m)<0$ on $(-a_J,a_J)$, $d_J'(m)>0$ on $(-1,-a_J)\cup(a_J,1)$, $d_J(a_J)<d_J(0)=0$ and $\lim_{m\uparrow1}d_J(m)=\infty$. Consequently, there exists a unique $z_J\in(a_J,1)$ satisfying $d_J(z_J)=0$, with $d_J([z_J,1))=[0,\infty)$ and $d_J((-1,-z_J])=(-\infty,0]$. Writing $\mathcal M_J(h)=\{m\in(-1,1):d_J(m)=h\}$, we obtain $\mathcal M_J(h)\cap\{|m|\ge z_J\}=\{\max\mathcal M_J(h)\}$ for $h>0$, $\mathcal M_J(h)\cap\{|m|\ge z_J\}=\{\min\mathcal M_J(h)\}$ for $h<0$ and $\mathcal M_J(0)\cap\{|m|\ge z_J\}=\{-z_J,z_J\}$. For $0\le J\le1$, $d_J'(m)\ge1-J\ge0$, with equality possible only at $(J,m)=(1,0)$, implying strict monotonicity of $d_J$ on $(-1,1)$ and $\#\mathcal M_J(h)=1$ for every $h\in\mathbb R$. By Theorem~\ref{thm:control}, the maximizing equilibrium set is $\mathcal M_J^\star(h)=\mathcal M_J(h)\cap\{|m|\ge z_J\}$, where $z_J=0$ for $J\le1$. Hence $\mathcal C_n(J,\lambda)=\bigcup_{h\in I_n(\lambda)}\mathcal M_J(h)$ and $\mathcal C_n^\star(J,\lambda)=\bigcup_{h\in I_n(\lambda)}\mathcal M_J^\star(h)$. For every $(J,\lambda)\in[0,\infty)\times\mathbb R$, nonemptiness of $\mathcal M_J(\lambda+\mathfrak h_\rho)$ and $\mathcal M_J^\star(\lambda+\mathfrak h_\rho)$ yields the event identities $\{\mathcal M_J(\lambda+\mathfrak h_\rho)\subseteq\mathcal C_n(J,\lambda)\}=\{\mathcal M_J^\star(\lambda+\mathfrak h_\rho)\subseteq\mathcal C_n^\star(J,\lambda)\}=\{\lambda+\mathfrak h_\rho\in I_n(\lambda)\}=\{|\widehat h-\mathfrak h_\rho|\le d_n\}$. The simultaneous intersection over $(J,\lambda)\in[0,\infty)\times\mathbb R$ consequently coincides with the measurable event $\mathcal A_n=\{|\sqrt n(\widehat h-\mathfrak h_\rho)/\widehat s_y|\le z_\alpha\}$. Continuity of $\Phi$ at $\pm z_\alpha$ gives $\mathsf P_\rho(\mathcal A_n)\xrightarrow{\P}\Phi(z_\alpha)-\Phi(-z_\alpha)=1-\alpha$. For the limiting geometry of the confidence sets, let $\xi_{\rho,n}=\sqrt n(\widehat y-y)$ and $\zeta_{\rho,n}=\sqrt n(\widehat t-t_\rho)$. Applying the conditional subsequence construction of Proposition~\ref{prop:sampleresolution} to $(\xi_{\rho,n},\zeta_{\rho,n},\widehat s_y)$, every sequence $(\rho,n)$ admits a further subsequence along which $(y/r,m^\star/\delta)\to(H,w)$ almost surely and, on an auxiliary probability space $(\Omega',\mathcal F',\P')$, $(\xi_{\rho,n},\zeta_{\rho,n},\widehat s_y)\to(\xi,\zeta,s_y)$ $\P'$-almost surely with the prescribed conditional laws. For $b>0$, define $C_b=(J-1)/b^2$, $T_b(x)=b^{-3}d_J(bx)$, $|x|<b^{-1}$, and $I_b=b^{-3}I_n(\lambda)=[L_b,U_b]$, where $L_b=b^{-3}[y+n^{-1/2}(\xi_{\rho,n}-z_\alpha\widehat s_y)]$ and $U_b=b^{-3}[y+n^{-1/2}(\xi_{\rho,n}+z_\alpha\widehat s_y)]$. For $0<\eta<\infty$, $b=\delta=r^{1/3}$ gives $C_b=c$ and $(L_b,U_b)\to(h_\eta-z_\alpha s_y/\sqrt\eta,h_\eta+z_\alpha s_y/\sqrt\eta)$, where $h_\eta=H+\xi/\sqrt\eta$. For $\eta=0$, $b=n^{-1/6}$ gives $C_b=c(nr^2)^{1/3}\to0$, $\sqrt n\,y=\sqrt{nr^2}(y/r)\to0$ and $(L_b,U_b)\to(\xi-z_\alpha s_y,\xi+z_\alpha s_y)$. Write $C=\lim C_b$, $I=[L_0,U_0]=\lim I_b$ and $T(x)=x^3/3-Cx$. The identities $T_b(x)=x^3/3-C_bx+b^2x^5\int_0^1u^4/(1-u^2b^2x^2)\,du$ and $T_b'(x)=x^2/(1-b^2x^2)-C_b$ imply $\|T_b-T\|_{C^1([-K,K])}\to0$ for every $K<\infty$. Furthermore, $|x|^3/3\le|T_b(x)|+|C_b||x|$ implies $\sup_{x\in b^{-1}\mathcal C_n}|x|\le\max\{(6\max\{|L_b|,|U_b|\})^{1/3},(6|C_b|)^{1/2}\}$, yielding a common compact interval containing $b^{-1}\mathcal C_n$, $b^{-1}\mathcal C_n^\star$ and $E_C(I)$ along each convergent realization. For $J>1$, $d_J(z_J)=0$ gives $J=\operatorname{arctanh}(z_J)/z_J=1+z_J^2/3+O(z_J^4)$ as $J\downarrow1$, since $z_J\to0$. Hence $z_J^2/b^2=3C_b+O(C_bz_J^2)$ on $\{J>1\}$, while $z_J=0$ on $\{J\le1\}$, yielding $a_b=z_J/b\to a=\sqrt{3C^+}$. Define $K_b=\{x:|x|<b^{-1},L_b\le T_b(x)\le U_b\}$, $K_b^\star=K_b\cap\{|x|\ge a_b\}$, $K=E_C(I)$ and $K^\star=K\cap\{|x|\ge a\}$. Since $s_y>0$ and both limiting endpoints have nondegenerate conditional Gaussian distributions, $\P'(\{L_0,U_0\}\cap\{0,\pm2(C^+)^{3/2}/3\}\ne\varnothing)=0$. For any sequence $x_b\in K_b$ satisfying $x_b\to x$, local uniform convergence implies $L_0\le T(x)\le U_0$, and $x_b\in K_b^\star$ additionally implies $|x|\ge a$. Compactness consequently gives $\sup_{x\in K_b}\dist(x,K)\to0$ and $\sup_{x\in K_b^\star}\dist(x,K^\star)\to0$. Conversely, let $K^\circ=\{x:L_0<T(x)<U_0\}$ and $K_{\rm s}^\circ=K^\circ\cap\{|x|>a\}$. For $T(x)\in\{L_0,U_0\}$, the exclusion of the critical values implies $T'(x)=x^2-C\ne0$, while $T(\pm a)=0\notin\{L_0,U_0\}$ excludes simultaneous equality in the band and cutoff constraints. For $|x|=a$ and $L_0<T(x)<U_0$, continuity of $T$ yields $L_0<T(x+\epsilon\sgn x)<U_0$ for sufficiently small $\epsilon>0$ when $x\ne0$, with $x+\epsilon$ admissible when $x=a=0$. Therefore, $\overline{K^\circ}=K$ and $\overline{K_{\rm s}^\circ}=K^\star$. For every $\epsilon>0$, compactness provides finite $\epsilon$-nets $F_\epsilon\subset K^\circ$ and $F_\epsilon^\star\subset K_{\rm s}^\circ$ of $K$ and $K^\star$, respectively. Since $(L_b,U_b,a_b)\to(L_0,U_0,a)$ and $T_b\to T$ locally uniformly, $F_\epsilon\subset K_b$ and $F_\epsilon^\star\subset K_b^\star$ eventually. Hence $\limsup_{b\downarrow0}\max\{\sup_{x\in K}\dist(x,K_b),\sup_{x\in K^\star}\dist(x,K_b^\star)\}\le\epsilon$. Letting $\epsilon\downarrow0$ gives $d_{\rm H}(K_b,K)+d_{\rm H}(K_b^\star,K^\star)\to0$, establishing the two finite-$\eta$ limits under the auxiliary representation. For $\eta=\infty$, $\delta^{-3}I_n(\lambda)=[y/r+(\xi_{\rho,n}-z_\alpha\widehat s_y)/(\sqrt n r),y/r+(\xi_{\rho,n}+z_\alpha\widehat s_y)/(\sqrt n r)]\to\{H\}$ almost surely. Since $\P(H=0)=0$, $\sgn(h)=\sgn(H)$ for every $h\in I_n(\lambda)$ eventually. Strict monotonicity of $d_J$ on the corresponding selected half-line implies $\mathcal C_n^\star=[m_-,m_+]$, where $d_J(m_\pm)=\widehat y\pm d_n$ and $\sgn(m_\pm)=\sgn(H)$. The compactness and simple-root estimates of Proposition~\ref{prop:sampleresolution} yield $m_\pm/\delta\to w$, $m^\star/\delta\to w$ and $\kappa=w^2-c>0$. For $u_v^\pm=m^\star+v(m_\pm-m^\star)$, $v\in[0,1]$, we have $\sup_{0\le v\le1}|u_v^\pm/\delta-w|\to0$ and $d_J(m_\pm)-d_J(m^\star)=(m_\pm-m^\star)\int_0^1[(u_v^\pm)^2/(1-(u_v^\pm)^2)-c\delta^2]\,dv$. Consequently, $\delta^{-2}\int_0^1d_J'(u_v^\pm)\,dv\to w^2-c=\kappa$ and $\sqrt n\,\delta^2(m_\pm-m^\star)=[\sqrt n(\widehat y-y)\pm z_\alpha\widehat s_y]/(\kappa+o(1))\to(\xi\pm z_\alpha s_y)/\kappa$. Since $d_{\rm H}([a_1,b_1],[a_2,b_2])=\max\{|a_1-a_2|,|b_1-b_2|\}$, the endpoint convergence yields $d_{\rm H}(\sqrt n\,\delta^2(\mathcal C_n^\star-m^\star),[(\xi-z_\alpha s_y)/\kappa,(\xi+z_\alpha s_y)/\kappa])\to0$ $\P'$-almost surely. Finally, for each of the three regimes, bounded convergence applied to bounded Lipschitz test functions on the corresponding Hausdorff metric spaces, followed by the subsequence criterion, yields the asserted conditional weak convergence $\Rightarrow_{\mathcal W}$ on the original probability space.
\end{proof}

\begin{remark}
For $J>1$ let $u_J=\sqrt{1-1/J}$ and $v_J=Ju_J-\operatorname{arctanh}u_J$. The two possible tangencies occur at incentives $-\mathfrak h_\rho\pm v_J$. Replacing $\mathfrak h_\rho$ by $\widehat h$ gives the same estimation error at both endpoints. The width $2v_J$ is known without observing a path when $J$ is given. The location of that interval is uncertain. On the simultaneous coverage event, a band $I_n(\lambda)$ strictly inside $(-v_J,v_J)$ certifies three roots. A band disjoint from $[-v_J,v_J]$ certifies uniqueness. A band lying strictly on one side of zero determines the selected sign even if it contains a tangency.
\end{remark}

\subsection{Stopping the simulation once the direction is resolved}

If only the direction of the maximizing equilibrium is needed, path costs can be allocated after seeing the initial observations. A sign decision does not require an estimate of the logarithm. For the raw independent panel define
$D_j=(e^\lambda I_{+,j}-e^{-\lambda}I_{-,j})F_\rho(X_S^j)$ and
$\Delta_\rho=\mathsf E_\rho D_j=e^\lambda B_+-e^{-\lambda}B_-=b_\rho\sinh y$.
Then $\sgn(\Delta_\rho)=\sgn y$ and $|D_j|\le M_\rho=e^{|\lambda|}f_+$. Consider cumulative samples of sizes $2^j$, $j\ge0$, and write
$\overline D_j=2^{-j}\sum_{i=1}^{2^j}D_i$,
$A_j=\log(2(j+1)(j+2)/\alpha)$,
$c_j=M_\rho\sqrt{2A_j/2^j}$.
Let $\mathcal N$ be the first of these sample sizes for which $|\overline D_j|>c_j$, with $\mathcal N=\infty$ if no such size exists. Report the sign of $\overline D_j$ at this first crossing. A false report includes a declaration of either sign at $\Delta_\rho=0$. The number of checks matters for the critical limit of the cost.

\begin{proposition}
Conditionally on the public field the probability of a false report is at most $\alpha\in(0,1)$. On $\Delta_\rho\ne0$, $\mathcal N$ is finite almost surely and for $x=M_\rho/|\Delta_\rho|$,
$\mathsf E_\rho\mathcal N\le Cx^2[\log(2/\alpha)+2\log(e+\log x)]$
with a numerical constant $C$. In the two critical regimes take $\alpha=(\log(1/r))^{-8}$ for $r$ sufficiently small,
$t_r=r^{-2}\log\log(1/r)$, $j_r=\lfloor\log_2 t_r\rfloor$ and $\nu_r=t_r/2^{j_r}$. Along any subsequence with $\nu_r\to\nu\in[1,2]$,
$\mathcal N/t_r\to 2^{K_\nu}/\nu$ in joint probability, where
$K_\nu=\min\{k\in\Z\colon 2^k/\nu>20 f_+^2/(2B_*H)^2\}$.
The limiting cost is finite a.s., yet $\E\mathsf E_\rho[\mathcal N/t_r]\to\infty$.
\end{proposition}

\begin{proof}
Under the conditional sampling distribution the log moment generating function $K(z)=\log\mathsf E_\rho\exp\{z(D_1-\Delta_\rho)\}$ has $K(0)=K'(0)=0$ and $K''(z)\le M_\rho^2$. Indeed $K''$ is the variance under an exponential tilt of a variable supported on $[-M_\rho,M_\rho]$, bounded by its second moment there. Therefore $K(z)\le z^2 M_\rho^2/2$ and
$\mathsf P_\rho(|\overline D_j-\Delta_\rho|\ge b)\le2\exp(-2^j b^2/(2M_\rho^2))$
by applying the exponential bound to both signs at $z=b/M_\rho^2$. At $b=c_j$ the sum of these probabilities is at most $\alpha\sum_{j\ge0}[(j+1)(j+2)]^{-1}=\alpha$. Outside the union, every crossing has the correct sign for nonzero $\Delta_\rho$, and none is possible for zero $\Delta_\rho$. On $\Delta_\rho\ne0$ let $V=\log(2/\alpha)+2\log(e+\log x)$, $x\ge1$, and $j_0=\lceil\log_2(2048 x^2 V)\rceil$. Then $V>2$ and $j_0+2\le 10(e+\log x)V$ by $\log V\le V$. Hence $A_{j_0}\le V+2\log10+2\log V\le 6V$, and $c_{j_0}^2\le(12/2048)\Delta_\rho^2$. Since $A_{j+1}-A_j=\log((j+3)/(j+1))\le\log3<A_j$, $c_j$ decreases. For $j\ge j_0$, a failure to stop through sample size $2^j$ implies $|\overline D_j-\Delta_\rho|\ge|\Delta_\rho|/2$. The resulting tail bound is $2\exp(-2^j/(8x^2))$, giving almost sure finiteness. By summing tails over dyadic intervals,
$\mathsf E_\rho\mathcal N\le 2^{j_0}+2\sum_{j\ge j_0}2^j\exp(-2^j/(8x^2))\le 2^{j_0}+32x^2$,
where $2^j\exp(-2^j/(8x^2))\le 2\int_{2^{j-1}}^{2^j}\exp(-u/(8x^2))\,du$. This proves the bound on the conditional mean. For the limiting distribution of the cost, set $D_r^0=\log\log(1/r)$. Theorem~\ref{thm:cusp} gives $\Delta_\rho/r\to 2B_*H$ in probability since $b_\rho\to2B_*$ and $\sinh y/y\to1$ by continuous extension. Also $M_\rho\to f_+$, $j_r\sim 2\log(1/r)/\log 2$ and $\log(j_r+k+1)/D_r^0\to1$ for each $k\in\Z$. Hence $A_{j_r+k}/D_r^0\to10$ and $c_{j_r+k}/r\to f_+\sqrt{20\nu/2^k}$. At these same indices
$\mathsf E_\rho|(\overline D_{j_r+k}-\Delta_\rho)/r|^2\le M_\rho^2\nu_r/(2^kD_r^0)\to0$.
The joint convergence for finitely many $k$ follows by a union bound, with no independence assumption between successive checks. Since $H$ is absolutely continuous, $|2B_*H|$ equals none of the countably many limiting thresholds almost surely. On each bounded integer window the crossing indicators converge in joint probability to $\ind_{\{k\ge K_\nu\}}$. To exclude earlier declarations choose $\epsilon>0$ and numbers $0<b<B$ such that $\P(b<|2B_*H|<B)>1-\epsilon$. Take $k_-$ so negative that $f_+\sqrt{20\nu/2^{k_-}}>4B$ and $k_+$ so positive that $f_+\sqrt{20\nu/2^{k_+}}<b/2$. On $|\Delta_\rho|/r<2B$ and for $r$ small, every $j\le j_r+k_-$ has $c_j>2|\Delta_\rho|$. The probability of a crossing in this range on the stated event is bounded by $\sum_{0\le j\le j_r+k_-}2e^{-A_j/4}\le 2(j_r+|k_-|+1)\alpha^{1/4}\to0$. The complement $|\Delta_\rho|/r\ge2B$ has limiting upper probability at most $\epsilon$. Failure to cross by $j_r+k_+$ has limiting upper probability at most $\epsilon$ by the single-index convergence. The bounded window argument then gives $\P_{\rm joint}(\mathcal N\ne2^{j_r+K_\nu})\to0$ after letting $\epsilon\downarrow0$. Finally $2^{j_r+K_\nu}/t_r=2^{K_\nu}/\nu_r\to2^{K_\nu}/\nu$ a.s. For the assertion on the mean, write $C_0=20f_+^2/(2B_*)^2$, $D_\nu=2^{K_\nu}/\nu$. Minimality gives $C_0 H^{-2}<D_\nu\le2C_0 H^{-2}$ almost surely. The density $p_H$ is continuous and strictly positive at zero. For the first order this follows from the nonzero Gaussian variance, and for the second it follows from Proposition~\ref{prop:HSlaw} applied to $\phi_0$, which has opposite signs on the two half-balls and a nonzero multiplier. Hence $\P(|H|\le u)=2up_H(0)+o(u)$ as $u\downarrow0$ and
$\liminf_{t\to\infty}\sqrt t\,\P(D_\nu>t)\ge 2\sqrt{C_0}\,p_H(0)>0$.
In fact the fractional moment threshold of $D_\nu$ is $1/2$ by the corresponding upper bound with $2C_0$. For every finite $M>0$, convergence of the truncated costs gives
$\liminf\E\mathsf E_\rho[\mathcal N/t_r]\ge\E[D_\nu\wedge M]\ge\E[(C_0 H^{-2})\wedge M]$
along the selected subsequence, allowing infinite expectations. The bound tends to infinity with $M$. Every sequence admits such a subsequence by compactness of $[1,2]$, proving divergence of the mean along the full limit.
\end{proof}

\begin{remark}
For a deterministic path budget the sign error at $nr^2\to\eta$ depends on $|H|$ through $\Phi(-\sqrt\eta\,|H|/s_y)$. The stopping rule instead spends more paths when the public contrast is small. The factor $\log\log(1/r)$ reflects the specified sequence of checks and error tolerances. The factor between $1$ and $2$ obtained by rounding the threshold $20 f_+^2/(2B_*H)^2$ upward reflects the dyadic sample sizes. These conclusions concern the cost of resolving the best market direction in a realized environment. They do not prescribe the number of firms needed for concentration of a population around that direction.
\end{remark}

\section{Spatial fluctuations of the critical stochastic heat equation}
\subsection{The heat kernel on a short time interval}

The field entering the terminal reward has two different scales. Indeed, with $a$ constant,
$\int_0^T(P_{2s}R_\rho)(0)\,ds/L\to[2(d-2)]^{-1}$, while
$L^{-1}\int_0^T\langle |\phi|,P_{2s}R_\rho*|\phi|\rangle\,ds=O(L^{-1})$.
The first limit concerns one terminal location. The second estimate concerns a signed spatial integral, even after the two test factors have been replaced by their absolute values. We separate these scales at $t_*=T-h$, $h=L^{-4}$, taking $L$ sufficiently large that $0<\rho<h<\min(1,T/2)$. Our argument uses three properties of $h$, namely $Lh\to0$, $\rho/h\to0$ and $\log(1/h)=O(\log L)$. All estimates for the interval $[t_*,T]$ also hold with $h=L^{-A}$ for any given $4\le A<\infty$, with constants allowed to depend on $A$. We use $A=4$ unless stated otherwise. Retaining $Lh\to0$ will allow us to use the same conditional expectation for the two fluctuation orders. With $0\le u<u+\ell\le T$ define
$N^{(\ell)}_{p,\delta}(v)=\sup_{0<s\le\ell}\sup_x(s/\ell)^\delta\|v_s(x)\|_p$ and
$J^{(u)}v(s,x)=L^{-1/2}\int_0^s\int G_{s-r}(x-y)v_r(y)\,W^\rho(u+dr,dy)$,
where $v_r$ is predictable in the filtration $\mathcal F_{u+r}$ of the driving noise. We write $N_{p,\delta}=N^{(h)}_{p,\delta}$, $J=J^{(t_*)}$ and $(P\chi)_s(x)=P_s\chi(x)$.
The operator acting on a space variable of a kernel acts on its first variable unless an argument indicates another choice. For example, $(P_vR_\rho)*g=P_{v+2\rho}(R*g)$, $R(x)=|x|^{-2}$. Constants $C$ may depend on $d,T,a,\sigma,f$ and the moment under consideration, with uniformity in $\rho$ for $L$ large. We keep the constant in the linear estimates explicit.

\begin{lemma}\label{lem:HFweight}
For $2\le p\le32$, $0\le\delta\le1/4$, $0<\ell\le T$ and $N^{(\ell)}_{p,\delta}(v)<\infty$, the predictable convolution is well defined and
$N^{(\ell)}_{p,\delta}(J^{(u)}v)\le 2\sqrt{(p-1)/(d-2)}\,N^{(\ell)}_{p,\delta}(v)$.
For predictable $w$ with $N^{(\ell)}_{p,\delta}(w)<\infty$, if $A$ is predictable with $|A|\le\|\sigma'\|_\infty$, then $v=w+J^{(u)}(Av)$ has a unique solution in this norm, with $N^{(\ell)}_{p,\delta}(v)\le2N^{(\ell)}_{p,\delta}(w)$. For $0<r<s$ the corresponding estimate before taking a supremum uses the density $(2(d-2)L(s-r+\rho))^{-1}$ in $dr$. If the driving term is restricted to $0<r<\theta s$ at each integration endpoint, $0<\theta\le1/2$, its contribution to $N^{(\ell)}_{p,\delta}(J^{(u)}v)$ is bounded by
$2\sqrt{(p-1)/(d-2)}\,L^{-1/2}\theta^{1/2-\delta}N^{(\ell)}_{p,\delta}(v)$.
\end{lemma}

\begin{proof}
For $Z\sim N(0,I_d)$ and a scalar $v>0$, radial integration gives
$\E|Z|^{-2}=2^{-1}\Gamma(d/2-1)/\Gamma(d/2)=1/(d-2)$ and
$(P_vR)(0)=1/((d-2)v)$.
The identity $|x|^{-2}=\int_0^\infty\exp(-b|x|^2)\,db$ yields
$(P_vR)(x)=\int_0^\infty(1+2bv)^{-d/2}\exp\{-b|x|^2/(1+2bv)\}\,db$,
so $0\le(P_vR)(x)\le(P_vR)(0)$. Write
$\mathfrak r_\rho(g,k)=\iint g(y)k(z)R_\rho(y-z)\,dy\,dz$.
For $b>0$, $\mathfrak r_\rho(G_b(x-\cdot),G_b(x-\cdot))=(P_{2(b+\rho)}R)(0)$.
For a continuous real local martingale $M_v$ starting at zero, with absolutely continuous bracket $d\langle M\rangle_v=B_v\,dv$, It\^o's formula and H\"older's inequality give
$\partial_v\E|M_v|^p\le p(p-1)(\E|M_v|^p)^{1-2/p}\|B_v\|_{p/2}/2$ a.e.
Integration of the derivative of $(\epsilon+\E|M_v|^p)^{2/p}$, first up to levels of $|M|+\langle M\rangle$, followed by Fatou's lemma and $\epsilon\downarrow0$, gives
$\|M_s\|_p^2\le(p-1)\int_0^s\|B_r\|_{p/2}\,dr$.
Apply this inequality with the upper endpoint of the kernel frozen at $s$, initially with bounded integrands of bounded support. The equality for $p=2$ follows from isometry. For $p\ge2$ and $v^*_r=\sup_y\|v_r(y)\|_p$, the nonnegativity of $R_\rho$ yields
\begin{align*}
\|J^{(u)}v(s,x)\|_p^2
&\le\frac{p-1}{L}\int_0^s\iint G_{s-r}(x-y)G_{s-r}(x-z)R_\rho(y-z)
               \|v_r(y)v_r(z)\|_{p/2}\,dy\,dz\,dr\\
&\le\frac{p-1}{2(d-2)L}\int_0^s\frac{(v^*_r)^2}{s-r+\rho}\,dr
\le\frac{(p-1)N^{(\ell)}_{p,\delta}(v)^2}{2(d-2)L}
       \left(\frac{\ell}{s}\right)^{2\delta}
       \int_0^s\frac{(s/r)^{2\delta}}{s-r+\rho}\,dr .
\end{align*}
The last integral over $(0,s/2)$ is bounded by
$2\int_0^{1/2}v^{-2\delta}\,dv\le 2\sqrt2$.
Over $[s/2,s)$ it is bounded by $2^{2\delta}\log(1+s/(2\rho))\le\sqrt2(L+\log(1+T))$.
For $L\ge 2+\log(1+T)$ the sum is at most $8L$. For the time restriction, write $J_{<\theta}^{(u)}$ for the same stochastic integral up to time $\theta s$, retaining the kernel $G_{s-r}$. The preceding computation gives the bound
\begin{align*}
\left(\frac{s}{\ell}\right)^{2\delta}
\|J_{<\theta}^{(u)}v(s,x)\|_p^2
&\le\frac{(p-1)N^{(\ell)}_{p,\delta}(v)^2}{2(d-2)L}
       \int_0^\theta\frac{w^{-2\delta}}{1-w+\rho/s}\,dw\\
&\le\frac{(p-1)N^{(\ell)}_{p,\delta}(v)^2}{2(d-2)L}
       \frac{\theta^{1-2\delta}}{(1-\theta)(1-2\delta)} .
\end{align*}
This isolates the integrable endpoint of the convolution in the weighted norm. For the opposite endpoint $s-r<\theta s$ the corresponding integral is at most
$(1-\theta)^{-2\delta}\log(1+\theta s/\rho)$. If $\theta s\ge\rho^b$ with $0<b<1$, its lower bound $\log(1+\theta s/\rho)\ge(1-b)L$ shows why a uniform $L^{-1/2}$ improvement cannot follow from a restriction to the latter endpoint. For $v=1$, $p=2$, $\delta=0$ the integral is exactly the one in the isometry, so this distinction already occurs before linearization. The same majorant in the isometry, used on the discarded set $\{|y|>n\}\cup\{|v_r(y)|>n\}\cup\{r<1/n\}$ separately in each space coordinate, tends to zero after integration by dominated convergence. Elementary predictable approximation of the truncated integrands in the martingale measure norm gives measurable versions of the convolutions \cite{Walsh,Dalang}. For general $v$, truncation and the displayed estimate give the limit in $L^p$ at each $(s,x)$. On every $[s_0,\ell]\times\{|x|\le n\}$, $s_0>0$, the kernels converge under translation in the isometry by first omitting $r\in(s-\eta,s)$ and then letting $\eta\downarrow0$, using $R_\rho\le R_\rho(0)<\infty$ at the given $\rho$. This gives a predictable random field version by left time approximation. Finally,
$\kappa_p=2\sqrt{(p-1)/(d-2)}\,\|\sigma'\|_\infty\le2\sqrt{31}/1000<1/2$.
Writing $\mathcal L_Av=J^{(u)}(Av)$, the series
$\sum_{j\ge0}\mathcal L_A^jw$ converges in the weighted norm, admits a predictable representative by the same truncation on $s\ge s_0$, and has norm bounded by $(1-\kappa_p)^{-1}N^{(\ell)}_{p,\delta}(w)$. Applying $N^{(\ell)}_{p,\delta}$ to $v-\widetilde v=\mathcal L_A(v-\widetilde v)$ proves uniqueness.
\end{proof}

\noindent The weight at $s=0$ is useful for a random initial condition that remains of order one at a point. An estimate based on $\sup_y\|v_0(y)\|_p$ alone would lose the decay gained by integrating that initial condition against $G_s$. In the next result a different weight is needed. A spatial perturbation concentrated near $z$ propagates with a factor $G_{s-r}(x-z)$, singular at its starting time. The coefficient of this singularity is bounded uniformly in the location of the perturbation.

\begin{lemma}\label{lem:HFbridge}
Let $A$ be predictable with $|A|\le\|\sigma'\|_\infty$. For $0\le r<s\le T$ let
$K^A_{r,s}(x,z)=G_{s-r}(x-z)+L^{-1/2}\int_r^s\int G_{s-v}(x-y)A_v(y)K^A_{r,v}(y,z)\,W^\rho(dv,dy)$.
The equation has a measurable solution, unique among kernels with
$\sup_{r<s,x,z}\|K^A_{r,s}(x,z)\|_p/G_{s-r}(x-z)<\infty$.
For $2\le p\le32$ this supremum is at most $2$ and
$\E[K^A_{r,s}(x,z)\mid\mathcal F_r]=G_{s-r}(x-z)$.
If $\chi$ is $\mathcal F_r$-measurable with $\sup_z\|\chi(z)\|_p<\infty$, the solution starting from $\chi$ is $\int K^A_{r,s}(x,z)\chi(z)\,dz$. For $r<b<s$ the kernels compose according to
$K^A_{r,s}(x,z)=\int K^A_{b,s}(x,y)K^A_{r,b}(y,z)\,dy$ in $L^p$.
\end{lemma}

\begin{proof}
	Let $0\le r<v<s\le T$, $t=s-r$, $w=v-r$, $\lambda_t(w)=w(t-w)/t$ and $\zeta_t(w)=z+w(x-z)/t$. For $2\le p\le32$, define $\mathfrak n_p(Q)=\sup_{0\le r<s\le T}\sup_{x,z\in\mathbb R^d}G_{s-r}(x-z)^{-1}\|Q_{r,s}(x,z)\|_p$. Since $t\lambda_t(w)=w(t-w)$ and $\zeta_t(w)=[wx+(t-w)z]/t$, completion of squares gives $|x-y|^2/(t-w)+|y-z|^2/w=|x-z|^2/t+|y-\zeta_t(w)|^2/\lambda_t(w)$, yielding $G_{t-w}(x-y)G_w(y-z)=G_t(x-z)G_{\lambda_t(w)}(y-\zeta_t(w))$. For a predictable kernel $Q$ satisfying $\mathfrak n_p(Q)<\infty$, define $(\mathcal B_AQ)_{r,s}(x,z)=L^{-1/2}\int_r^s\int_{\mathbb R^d}G_{s-v}(x-y)A_v(y)Q_{r,v}(y,z)\,W^\rho(dv,dy)$. By H\"older's inequality, $\|A_v(y)Q_{r,v}(y,z)A_v(y')Q_{r,v}(y',z)\|_{p/2}\le\|\sigma'\|_\infty^2\mathfrak n_p(Q)^2G_w(y-z)G_w(y'-z)$. Applying the martingale estimate of Lemma~\ref{lem:HFweight} before taking the spatial supremum, together with $R_\rho=P_{2\rho}R$, $R(x)=|x|^{-2}$ and $(P_aR)(0)=[(d-2)a]^{-1}$, gives
	\begin{align*}
		\frac{\|(\mathcal B_AQ)_{r,s}(x,z)\|_p^2}{G_t(x-z)^2}
		&\le\frac{(p-1)\|\sigma'\|_\infty^2\mathfrak n_p(Q)^2}{L}
		\int_0^t\iint_{\mathbb R^{2d}}
		G_{\lambda_t(w)}(y-\zeta_t(w))\\
		&\hspace{2em}\cdot G_{\lambda_t(w)}(y'-\zeta_t(w))
		R_\rho(y-y')\,dy\,dy'\,dw\\
		&=\frac{(p-1)\|\sigma'\|_\infty^2\mathfrak n_p(Q)^2}{L}
		\int_0^t(P_{2(\rho+\lambda_t(w))}R)(0)\,dw\\
		&=\frac{(p-1)\|\sigma'\|_\infty^2\mathfrak n_p(Q)^2}
		{2(d-2)L}\int_0^t\frac{dw}{\rho+\lambda_t(w)}\\
		&\le\frac{2(p-1)\|\sigma'\|_\infty^2\mathfrak n_p(Q)^2}
		{(d-2)L}\log\left(1+\frac{t}{4\rho}\right).
	\end{align*}
	Indeed, $\lambda_t(w)=\lambda_t(t-w)$, $\lambda_t(w)\ge\min\{w,t-w\}/2$ and $\int_0^t(\rho+\lambda_t(w))^{-1}\,dw=2\int_0^{t/2}(\rho+\lambda_t(w))^{-1}\,dw\le2\int_0^{t/2}(\rho+w/2)^{-1}\,dw=4\log(1+t/(4\rho))$, accounting for the singularities at both $w=0$ and $w=t$. For $L=\log(1/\rho)$ sufficiently large, $\log(1+T/(4\rho))=L+\log(\rho+T/4)\le2L$, whence $\mathfrak n_p(\mathcal B_AQ)^2\le4(p-1)\|\sigma'\|_\infty^2\mathfrak n_p(Q)^2/(d-2)=\kappa_p^2\mathfrak n_p(Q)^2$, where $\kappa_p=2\sqrt{(p-1)/(d-2)}\|\sigma'\|_\infty\le2\sqrt{31}/1000<1/2$. Define $Q^{[0]}_{r,s}(x,z)=G_{s-r}(x-z)$ and $Q^{[j+1]}=\mathcal B_AQ^{[j]}$ for $j\ge0$. Induction yields $\mathfrak n_p(Q^{[j]})\le\kappa_p^j\mathfrak n_p(Q^{[0]})=\kappa_p^j$ and $\sum_{j\ge0}\|Q^{[j]}_{r,s}(x,z)\|_p\le G_{s-r}(x-z)\sum_{j\ge0}\kappa_p^j\le2G_{s-r}(x-z)$. For $n\ge1$, let $\mathcal D_n=\{(r,s,x,z):0\le r<s\le T,\ s-r\ge n^{-1},\ |x|\vee|z|\le n\}$ and $\Gamma_n(t)=\{(w,y):n^{-1}<w<t-n^{-1},\ |y|<n\}$. Denote by $\mathcal B_A^{(n)}Q$ the stochastic convolution obtained by inserting $\ind_{\Gamma_n(t)}(w,y)$ into the integrand of $\mathcal B_AQ$. For $0<2/n<t$, the contribution of the omitted temporal endpoints to the preceding integral is bounded by $\int_{(0,1/n)\cup(t-1/n,t)}(\rho+\lambda_t(w))^{-1}\,dw\le2/(n\rho)\to0$ for every $\rho>0$. Moreover, $0\le R_\rho(y-y')\le R_\rho(0)=[2(d-2)\rho]^{-1}$ and $\int_{\mathbb R^d}G_{\lambda_t(w)}(y-\zeta_t(w))\,dy=1$ imply $\int_0^t\iint_{\mathbb R^{2d}}\ind_{\{|y|\vee|y'|\ge n\}}G_{\lambda_t(w)}(y-\zeta_t(w))G_{\lambda_t(w)}(y'-\zeta_t(w))R_\rho(y-y')\,dy\,dy'\,dw\to0$ by dominated convergence. Consequently, $\|(\mathcal B_A^{(n)}Q-\mathcal B_AQ)_{r,s}(x,z)\|_p\to0$ for every $(r,s,x,z)$ with $r<s$. On each $\mathcal D_m$, the uniform majorant $\|(\mathcal B_A^{(n)}Q-\mathcal B_AQ)_{r,s}(x,z)\|_p^p\le C\mathfrak n_p(Q)^pG_{s-r}(x-z)^p$ and $\int_{\mathcal D_m}G_{s-r}(x-z)^p\,dr\,ds\,dx\,dz<\infty$ yield convergence in $L^p(\mathcal D_m\times\Omega)$. Elementary predictable approximation of the truncated integrands, followed by passage to the limit in the stochastic integral norm, provides jointly measurable versions in $(r,s,x,z,\omega)$. More explicitly, $L^p$-continuity of $Q^{[0]}$ on $\{r<s\}$ and induction under the truncated integrals yield $L^p$-continuity of $Q^{[j]}$ on each $\mathcal D_m$, using the preceding endpoint and spatial estimates to remove the truncations. Left time approximation in $s$ gives predictable versions for $s>r$, and $\bigcup_{m\ge1}\mathcal D_m=\{(r,s,x,z):0\le r<s\le T,\ x,z\in\mathbb R^d\}$ gives the required parameter measurability. Since $\E[\sum_{j\ge0}|Q^{[j]}_{r,s}(x,z)|]\le\sum_{j\ge0}\|Q^{[j]}_{r,s}(x,z)\|_p<\infty$, the series $K^A_{r,s}(x,z)=\sum_{j\ge0}Q^{[j]}_{r,s}(x,z)$ converges absolutely almost surely and in $L^p(\P)$ at every parameter, with $\mathfrak n_p(K^A-\sum_{j=0}^nQ^{[j]})\le\kappa_p^{n+1}/(1-\kappa_p)\to0$. Continuity of $\mathcal B_A$ in $\mathfrak n_p$ gives $K^A=Q^{[0]}+\mathcal B_AK^A$ and $\mathfrak n_p(K^A)\le(1-\kappa_p)^{-1}\le2$. For any two solutions $K,\widetilde K$ with finite $\mathfrak n_p$-norms, $\mathfrak n_p(K-\widetilde K)=\mathfrak n_p(\mathcal B_A(K-\widetilde K))\le\kappa_p\mathfrak n_p(K-\widetilde K)$ implies $\mathfrak n_p(K-\widetilde K)=0$. Furthermore, $\E[Q^{[j]}_{r,s}(x,z)\mid\mathcal F_r]=0$ for $j\ge1$, since each term is a stochastic integral over $(r,s]$ with predictable integrand. Conditional contraction in $L^p(\P)$ therefore yields $\E[K^A_{r,s}(x,z)\mid\mathcal F_r]=\sum_{j\ge0}\E[Q^{[j]}_{r,s}(x,z)\mid\mathcal F_r]=G_{s-r}(x-z)$. For $B\in\mathcal F_r$ with $\P(B)>0$, define $\P_B(C)=\P(C\cap B)/\P(B)$ and $\E_B[\cdot]=\E[\ind_B\,\cdot]/\P(B)$. Under $\P_B$, the increments of $W^\rho$ on $(r,T]$ retain their martingale property and covariance $R_\rho(y-y')\,dv\,dy\,dy'$, while $|A_v(y)|\le\|\sigma'\|_\infty$ remains unchanged. Repeating the contraction estimate under $\P_B$ gives $\E[\ind_B|K^A_{r,s}(x,z)|^p]\le2^p\P(B)G_{s-r}(x-z)^p$ for every $B\in\mathcal F_r$, implying $\E[|K^A_{r,s}(x,z)|^p\mid\mathcal F_r]\le2^pG_{s-r}(x-z)^p$ almost surely. For an $\mathcal F_r$-measurable random field $\chi$ satisfying $\sup_z\|\chi(z)\|_p<\infty$, we obtain $\|K^A_{r,s}(x,z)\chi(z)\|_p^p=\E[|\chi(z)|^p\E(|K^A_{r,s}(x,z)|^p\mid\mathcal F_r)]\le2^pG_{s-r}(x-z)^p\|\chi(z)\|_p^p$. Minkowski's inequality yields $\|\int_{\mathbb R^d}K^A_{r,s}(x,z)\chi(z)\,dz\|_p\le2\int_{\mathbb R^d}G_{s-r}(x-z)\|\chi(z)\|_p\,dz=2P_{s-r}(\|\chi(\cdot)\|_p)(x)\le2\sup_z\|\chi(z)\|_p$. To justify stochastic Fubini, define $\Psi_v^z(y)=L^{-1/2}G_{s-v}(x-y)A_v(y)K^A_{r,v}(y,z)\chi(z)$ and $\|\Psi^z\|_{\rho,2;r,s}^2=\E\int_r^s\mathfrak r_\rho(\Psi_v^z,\Psi_v^z)\,dv$. The conditional second-moment estimate and the heat kernel identity imply $\|\Psi^z\|_{\rho,2;r,s}^2\le[2\|\sigma'\|_\infty^2G_t(x-z)^2\|\chi(z)\|_2^2/((d-2)L)]\int_0^t(\rho+\lambda_t(w))^{-1}\,dw\le CG_t(x-z)^2\|\chi(z)\|_2^2$. Consequently, $\int_{\mathbb R^d}\|\Psi^z\|_{\rho,2;r,s}\,dz\le C\int_{\mathbb R^d}G_t(x-z)\|\chi(z)\|_2\,dz<\infty$. For elementary $\mathcal F_r$-measurable $\chi$ with bounded spatial support, linearity and stochastic Fubini give $\int_{\mathbb R^d}\int_r^s\int_{\mathbb R^d}\Psi_v^z(y)\,W^\rho(dv,dy)\,dz=\int_r^s\int_{\mathbb R^d}(\int_{\mathbb R^d}\Psi_v^z(y)\,dz)\,W^\rho(dv,dy)$. The same identity extends to general $\chi$ by approximation with $\chi_n$ satisfying $\int_{\mathbb R^d}G_t(x-z)\|\chi_n(z)-\chi(z)\|_2\,dz\to0$ and the preceding stochastic-integrand estimate. Writing $V_s^\chi(x)=\int_{\mathbb R^d}K^A_{r,s}(x,z)\chi(z)\,dz$, integration of the kernel equation gives $V_s^\chi(x)=P_{s-r}\chi(x)+L^{-1/2}\int_r^s\int_{\mathbb R^d}G_{s-v}(x-y)A_v(y)V_v^\chi(y)\,W^\rho(dv,dy)$ and $\E[V_s^\chi(x)\mid\mathcal F_r]=P_{s-r}\chi(x)$. In shifted time, $\widetilde V_t^\chi=V_{r+t}^\chi$ and $\widetilde A_t=A_{r+t}$ satisfy $\widetilde V^\chi=P\chi+J^{(r)}(\widetilde A\widetilde V^\chi)$, with $N_{p,0}^{(T-r)}(\widetilde V^\chi)\le2\sup_z\|\chi(z)\|_p<\infty$. Uniqueness follows from Lemma~\ref{lem:HFweight} with $\delta=0$. Finally, for $0\le r<b<s\le T$, let $\chi_b(y)=K^A_{r,b}(y,z)$. Then $\chi_b$ is $\mathcal F_b$-measurable and $\sup_y\|\chi_b(y)\|_p\le2\sup_yG_{b-r}(y-z)=2(2\pi(b-r))^{-d/2}<\infty$. The semigroup identity $P_{s-b}G_{b-v}=G_{s-v}$, $r<v<b$, and the preceding stochastic Fubini estimate yield
	\begin{align*}
		P_{s-b}K^A_{r,b}(x,z)
		&=G_{s-r}(x-z)+\frac1{\sqrt L}
		\int_r^b\int_{\mathbb R^d}G_{s-v}(x-y)A_v(y)
		K^A_{r,v}(y,z)\,W^\rho(dv,dy),\\
		K^A_{r,s}(x,z)-P_{s-b}K^A_{r,b}(x,z)
		&=\frac1{\sqrt L}\int_b^s\int_{\mathbb R^d}
		G_{s-v}(x-y)A_v(y)K^A_{r,v}(y,z)\,W^\rho(dv,dy),\\
		\int_{\mathbb R^d}G_{s-b}(x-y)\|K^A_{r,b}(y,z)\|_p\,dy
		&\le2\int_{\mathbb R^d}G_{s-b}(x-y)G_{b-r}(y-z)\,dy\\
		&=2G_{s-r}(x-z).
	\end{align*}
	The last estimate, together with $\|(\mathcal B_AK^A)_{r,b}(y,z)\|_p\le2\kappa_pG_{b-r}(y-z)$, justifies interchanging $P_{s-b}$ with the stochastic integral over $[r,b]$. Define $\mathcal U_v(x)=K^A_{r,v}(x,z)$ and $\mathcal V_v(x)=\int_{\mathbb R^d}K^A_{b,v}(x,y)K^A_{r,b}(y,z)\,dy$ for $b<v\le s$. Both fields satisfy the same linear stochastic equation with initial condition $\chi_b$ at time $b$, and $\sup_{b<v\le s}\sup_x(\|\mathcal U_v(x)\|_p+\|\mathcal V_v(x)\|_p)\le6(2\pi(b-r))^{-d/2}<\infty$. Applying Lemma~\ref{lem:HFweight} to their difference in shifted time gives $N_{p,0}^{(s-b)}(\mathcal U_{b+\cdot}-\mathcal V_{b+\cdot})\le\kappa_pN_{p,0}^{(s-b)}(\mathcal U_{b+\cdot}-\mathcal V_{b+\cdot})$, whence $K^A_{r,s}(x,z)=\int_{\mathbb R^d}K^A_{b,s}(x,y)K^A_{r,b}(y,z)\,dy$ in $L^p(\P)$.
\end{proof}

\subsection{Projection onto the public noise before the terminal interval}

Write $\|k\|_R^2=\mathfrak r(k,k)$ and let $\mathcal H_\rho$ denote the completion of spatial tests for $\mathfrak r_\rho$. The map $P_\rho$ from $\mathcal H_\rho$ into $\mathcal H_R$ is isometric and has dense range, since a smooth function with compact Fourier support can be divided in Fourier space by $\exp(-\rho|\zeta|^2/2)$. Consequently
$W^\rho(g)=W(P_\rho g)$ generates the same completed filtration as $W$. A derivative $\mathcal D$ below is taken in the coordinates of $W^\rho$ with values in $L^2([0,T],\mathcal H_\rho)$. Its image under $P_\rho$ is the derivative in the coordinates of $W$. This convention places the entire spatial regularization in $R_\rho$ when two derivatives are paired.

\begin{lemma}\label{lem:HFmall}
Let $0<s,t\le T$, $p\in[2,32]$ and $U=U^\rho$. There is a representative of the derivative satisfying, for $r<s$,
$\mathcal D_{r,z}U_s(x)=L^{-1/2}\sigma(U_r(z))K^{\sigma'(U)}_{r,s}(x,z)$ and
$\|\mathcal D_{r,z}U_s(x)\|_p\le 2L^{-1/2}\|\sigma\|_\infty G_{s-r}(x-z)$.
For $f,g$ continuously differentiable with bounded derivatives, $x,y\in\mathbb R^d$ and $v=|x-y|^2+|s-t|+2\rho$,
\begin{align*}
|\operatorname{Cov}(f(U_s(x)),g(U_t(y)))|
&\le\frac{4\|\sigma\|_\infty^2\|f'\|_\infty\|g'\|_\infty}{L}
\int_0^{s\wedge t} (P_{s+t-2r+2\rho}R)(x-y)\,dr\\
&\le\frac{C\|f'\|_\infty\|g'\|_\infty}{L}\log\left(1+\frac{2(s\wedge t)}{v}\right).
\end{align*}
The right side of the first inequality with the time integral over $[b,s\wedge t]$, read as zero if $b\ge s\wedge t$, bounds the absolute covariance of the residuals after subtracting their respective conditional expectations given $\mathcal F_b$.
\end{lemma}

\begin{proof}
Let $U^{[0]}=a$, $U^{[n+1]}=a+J^{(0)}\sigma(U^{[n]})$ and
$e_n=\sup_{0\le v\le T,y}\|U^{[n]}_v(y)-U_v(y)\|_{32}$.
Lemma~\ref{lem:HFweight} and $\|\sigma\|_\infty<\infty$ give
$e_n\le C\kappa_{32}^n$ and
$\sup_{v,y}\|U_v(y)-a\|_{32}<\infty$.
For elementary adapted integrands $F$ the derivative of a stochastic integral is its integrand at the derivative time plus the integral of the derivative on the remaining interval. Indeed, for
$F_v=\sum_j\ind_{(t_j,t_{j+1}]}(v)F_j g_j$,
$F_j$ a smooth cylindrical $\mathcal F_{t_j}$-variable, the derivative of
$F_j W^\rho(\ind_{(t_j,t_{j+1}]}g_j)$ is
$(\mathcal D F_j)W^\rho(\ind_{(t_j,t_{j+1}]}g_j)+F_j\ind_{(t_j,t_{j+1}]}g_j$ and $\mathcal D_{r,\cdot}F_j=0$ for $r>t_j$.
The isometry, closure of $\mathcal D$ and the chain rule \cite{Nualart} extend this identity to adapted integrands with square integrable value and derivative in the respective one- and two-fold noise spaces. Applied to the iterates, it gives $Q^{[0]}=0$ and, for $r<s$,
\begin{align*}
Q^{[n+1]}_{r,s}(x,z)
&:=\sqrt L\,\mathcal D_{r,z}U^{[n+1]}_s(x)\\
&=G_{s-r}(x-z)\sigma(U^{[n]}_r(z))+
        (\mathcal B_{\sigma'(U^{[n]})}Q^{[n]})_{r,s}(x,z),\\
\mathfrak n_{32}(Q^{[n+1]})
&\le \|\sigma\|_\infty+\kappa_{32}\mathfrak n_{32}(Q^{[n]})
\le2\|\sigma\|_\infty .
\end{align*}
For $r\ge s$ a zero representative suffices. The integrability required for the induction follows directly from this kernel majorant at the preceding stage. For example,
$\E\|Q^{[n]}_{\cdot,s}(x,\cdot)\|^2_{L^2([0,s],\mathcal H_\rho)}
\le 4\|\sigma\|_\infty^2\int_0^s(P_{2(s-r)+2\rho}R)(0)\,dr<\infty$.
For the derivative of the integrand at $v<s$, Cauchy--Schwarz in $L^2(\Omega\times[0,v],\mathcal H_\rho)$ bounds the inner product at any two space points by
$C L^{-1}\log(1+v/\rho)$ after inserting $\sigma'$ and the factor $L^{-1/2}$ from $\mathcal D U^{[n]}$. Integration of the other pair against
$G_{s-v}(x-y)G_{s-v}(x-y')R_\rho(y-y')$ gives the finite bound
$C L^{-1}\int_0^s\log(1+v/\rho)(s-v+\rho)^{-1}\,dv$.
These estimates also justify approximation by elementary fields by time averaging from the left and spatial truncation. To identify the limit, let
$Q_{r,s}(x,z)=\sigma(U_r(z))K^{\sigma'(U)}_{r,s}(x,z)$, which solves the same affine equation with $U$ in place of $U^{[n]}$ since $\sigma(U_r(z))$ is $\mathcal F_r$-measurable. By H\"older's inequality,
$\|[\sigma'(U^{[n]}_v(y))-\sigma'(U_v(y))]Q_{r,v}(y,z)\|_{16}
\le2\|\sigma''\|_\infty\|\sigma\|_\infty e_n G_{v-r}(y-z)$.
The calculation of Lemma~\ref{lem:HFbridge} with this bound gives
$\mathfrak n_{16}(Q^{[n+1]}-Q)\le C e_n+\kappa_{16}\mathfrak n_{16}(Q^{[n]}-Q)\to0$.
The preceding noise-space estimate applied to the difference proves convergence of the derivatives in $L^2(\Omega\times[0,s],\mathcal H_\rho)$ for each $\rho$. Closedness identifies the derivative and Lemma~\ref{lem:HFbridge} gives all the asserted $p$ bounds. For $F=f(U_s(x))$, let
$A^F_r(z)=\E[f'(U_s(x))\mathcal D_{r,z}U_s(x)\mid\mathcal F_r]$.
The Clark--Ocone representation in the noise space \cite{Nualart} gives $F-\E[F\mid\mathcal F_b]=\int_b^s\int A^F_r(z)W^\rho(dr,dz)$ for $b<s$. The representative in this formula is admissible since $\|A^F_r(z)\|_2\le 2L^{-1/2}\|f'\|_\infty\|\sigma\|_\infty G_{s-r}(x-z)$ and the squared norm of this majorant is integrable in time. For $G=g(U_t(y))$ the joint isometry pairs $A^F_r$ and $A^G_r$ by $\mathfrak r_\rho$. Taking absolute values, using Cauchy--Schwarz in probability and integrating in $z,z'$ gives
$\mathfrak r_\rho(G_{s-r}(x-\cdot),G_{t-r}(y-\cdot))=(P_{s+t-2r+2\rho}R)(x-y)$.
This proves the first estimate and the assertion for residuals. For $w>0$ the Laplace representation in Lemma~\ref{lem:HFweight}, split at $b=1/(2w)$, gives
$(P_wR)(z)\le\int_0^{1/(2w)}e^{-b|z|^2/2}\,db+C_dw^{-1}e^{-|z|^2/(4w)}\le C_d/(w+|z|^2)$,
where $d>2$ ensures $\int_1^\infty b^{-d/2}\,db<\infty$. The time integral of $(v+2(s\wedge t-r))^{-1}$ from $0$ to $s\wedge t$ equals $\log(1+2(s\wedge t)/v)/2$, which completes the bound.
\end{proof}

\noindent The covariance estimate is a two-time form of the spatial estimate in \cite[Section 6]{DHL}. We shall also need the response of a tested solution to replacement of its random integrand by a constant. With $m_{\rho,s}=\E\sigma(U_s^\rho(0))$, define
$\mathcal M(k)=|k|_1(|k|_1+|k|_\infty)$ and
$\Delta_\rho^2=\int_0^T|m_{\rho,s}-\bar\sigma|^2\,ds$.
The one-point theorem of \cite{DHL} and bounded convergence imply $\Delta_\rho\to0$. The value at $s=0$ need not equal the right limit after $\rho\downarrow0$. Separating $\Delta_\rho$ prevents an implicit assumption on the speed of the one-point approximation.

\begin{proposition}\label{prop:HFprojection}
For $k\in L^1\cap L^\infty$, $M_s^\rho=\sigma(U_s^\rho)$ and $s\in[0,T]$,
$\E\|P_\rho((M_s^\rho-m_{\rho,s})k)\|_R^2\le C\mathcal M(k)/L$.
Write $\E_+X=\E[X\mid\mathcal F_{t_*}]$, $\eta=U_{t_*}^\rho-a$ and
$\eta(k)=\int k(x)\eta(x)\,dx$.
For $2\le p\le32$,
\begin{align*}
\left\|\int k(x)\{f(U_T^\rho(x))-\E_+ f(U_T^\rho(x))\}\,dx\right\|_p^2
&\le C_p\|f'\|_\infty^2\mathcal M(k)h/L,\\
L\|\eta(k)\|_p^2+\|Y_T(k)\|_p^2&\le C_p\mathcal M(k),\\
\|\sqrt L\,\eta(k)-Y_T(k)\|_2^2
&\le C\mathcal M(k)(L^{-1}+h+\Delta_\rho^2)
 +C\int_0^{t_*}\|(P_{t_*-s+\rho}-P_{T-s})k\|_R^2\,ds .
\end{align*}
The last integral tends to zero for each such $k$, and all three estimates allow signed $k$. It is at most $C_T\mathcal M(k)h$ for all sufficiently small $h$.
\end{proposition}

\begin{proof}
For nonnegative $K$ with $\int_{|x|\le1}K(x)\,dx+\sup_{|x|>1}K(x)\le B$, splitting the inner integral at $|y-z|=1$ gives
$\iint |k(y)k(z)|K(y-z)\,dy\,dz\le B\mathcal M(k)$.
The three kernels $R$, $\log(1+2T/|\cdot|^2)$ and $R(\cdot)\log(1+2T/|\cdot|^2)$ have this property. The only integral involving both singularities is bounded near zero by
$C\int_0^1 r^{d-3}(1+|\log r|)\,dr<\infty$.
Also $\mathcal M(P_v|k|)\le\mathcal M(k)$ for $v\ge0$, and
$\mathfrak r_\rho(|k|,|k|)=\mathfrak r(P_\rho|k|,P_\rho|k|)\le C\mathcal M(k)$.
Using spatial stationarity, the isometric embedding of the noise spaces, and Lemma~\ref{lem:HFmall}, we obtain
\begin{align*}
\E\|P_\rho((M_s^\rho-m_{\rho,s})k)\|_R^2
&=\iint k(y)k(z)R_\rho(y-z)\operatorname{Cov}(M_s^\rho(y),M_s^\rho(z))\,dy\,dz\\
&\le \frac{C}{L}\iint \frac{|k(y)k(z)|}{|y-z|^2}
          \log\left(1+\frac{2T}{|y-z|^2}\right)dy\,dz
\le\frac{C}{L}\mathcal M(k).
\end{align*}
For $F_x=f(U_T^\rho(x))$ the tested residual has the representation
$\int_{t_*}^T\int A_r^k(z)\,W^\rho(dr,dz)$,
$A_r^k(z)=\int k(x)\E[\mathcal D_{r,z}F_x\mid\mathcal F_r]dx$.
Indeed, $\int|k(x)|\,\|\mathcal D F_x\|_{L^2(\Omega\times[0,T],\mathcal H_\rho)}\,dx\le C|k|_1$ by the derivative estimate and the computation of $(P_vR)(0)$. Conditional expectation is a contraction in these noise spaces, so stochastic Fubini follows by approximation in this integrated norm. The $p$ bound on the kernel gives
$\|A_r^k(z)\|_p\le 2L^{-1/2}\|f'\|_\infty\|\sigma\|_\infty P_{T-r}|k|(z)$.
The martingale estimate from Lemma~\ref{lem:HFweight} therefore bounds the squared $L^p$ norm by
$C_p L^{-1}\|f'\|_\infty^2\int_{t_*}^T\mathfrak r_\rho(P_{T-r}|k|,P_{T-r}|k|)\,dr\le C_p L^{-1}\|f'\|_\infty^2 h\mathcal M(k)$.
The mild equation and the same stochastic Fubini argument, now with $\sigma$ bounded, give
$\sqrt L\,\eta(k)=\int_0^{t_*}\int P_\rho(M_s^\rho P_{t_*-s}k)(z)\,W(ds,dz)$.
The bound on $L\|\eta(k)\|_p^2$ follows by replacing $M_s^\rho$ by $\|\sigma\|_\infty$ and $k$ by $|k|$ in the bracket estimate. The same argument with $\rho=0$, $M_s^\rho$ replaced by $\bar\sigma$ and $t_*$ by $T$ gives the estimate for $Y_T(k)$. On $[0,t_*]$ the difference of the two noise integrands decomposes as
\begin{align*}
P_\rho(M_s^\rho P_{t_*-s}k)-\bar\sigma P_{T-s}k
&=P_\rho((M_s^\rho-m_{\rho,s})P_{t_*-s}k)
 +(m_{\rho,s}-\bar\sigma)P_{t_*-s+\rho}k\\
&+\bar\sigma(P_{t_*-s+\rho}-P_{T-s})k .
\end{align*}
The first term has time-integrated squared norm in $L^2(\Omega,\mathcal H_R)$ bounded by $CT\mathcal M(k)/L$. The second contributes at most $C\mathcal M(k)\Delta_\rho^2$. The omitted time interval contributes
$\bar\sigma^2\int_{t_*}^T\|P_{T-s}k\|_R^2\,ds\le C h\mathcal M(k)$.
Adding the three contributions, using $\|v_1+v_2+v_3\|_R^2\le3\sum_i\|v_i\|_R^2$ on $[0,t_*]$ and the isometry, gives the final estimate. If $s<T$, then eventually $s<t_*$ and
$|(P_{t_*-s+\rho}-P_{T-s})k|_1\le |G_{t_*-s+\rho}-G_{T-s}|_1|k|_1\to0$,
while $|(P_{t_*-s+\rho}-P_{T-s})k|_\infty\le 2|k|_\infty$. The bound by $C\mathcal M(k)$ on the squared noise norm supplies an integrable majorant on $[0,T]$. Dominated convergence already gives a zero limit for individual tests. For the uniform estimate let $w=t_*-s$ and $D_w=P_{w+\rho}-P_{w+h}$. Since $0<\rho<h$, the derivative $\partial_rG_r=\Delta G_r/2$ and $|\Delta G_r|_1=C_d/r$ yield
\begin{align*}
|D_w k|_j&\le |k|_j\min\left\{2,\tfrac12\int_{w+\rho}^{w+h}|\Delta G_r|_1\,dr\right\}
\le C_d |k|_j\min\{1,h/w\},\enspace j\in\{1,\infty\},\\
\int_0^{t_*}\|D_w k\|_R^2\,dw
&\le C_d\mathcal M(k)\left(\int_0^h dw+\int_h^\infty(h/w)^2\,dw\right)
\le C_d'\mathcal M(k)h.
\end{align*}
This bound remains uniform for a sequence of tests with uniformly bounded $\mathcal M$.
\end{proof}

\subsection{Spatial smoothing of the past and variations of the restarted equation}

The approximation of $\eta(k)$ in Proposition~\ref{prop:HFprojection} cannot be applied at $k=\delta_x$. At that location a last-interval perturbation enters as $P_s\eta$, $0<s\le h$. For $s$ comparable with $h$, $P_s\eta$ has moments of order $\sqrt{\log L/L}$. For $s$ near $\rho$ its moments may be of order one. Retaining the variable $s$ in the following estimates will permit differentiation in an initial condition whose pointwise moments need not vanish.

\begin{lemma}\label{lem:HFpast}
Let $e_L=((1+\log L)/L)^{1/2}$, $0<\delta\le1/4$ and $2\le p\le32$. For $s>0$ and every multi-index $\alpha$ with $j=|\alpha|\ge1$,
\begin{align*}
\sup_x\|P_s\eta(x)\|_p^2
&\le\frac{(p-1)\|\sigma\|_\infty^2}{2(d-2)L}\log\left(1+\frac{t_*}{s+\rho}\right),\\
\sup_x\|\partial^\alpha P_s\eta(x)\|_p
&\le\frac{C_{p,\alpha}}{\sqrt L}\,s^{-j/2},
\enspace
N_{p,\delta}(P\eta)\le C_{p,\delta}e_L .
\end{align*}
For $0<s\le t\le h$, $b\in\mathbb R^d$, the bound for
$\sqrt L\,\|P_s\eta(x+b)-P_t\eta(x)\|_p$ is
$C_p\{|b|/\sqrt s+\log(t/s)\}$. An estimate uniform over a larger range of translations is
$\sup_x L\|P_s\eta(x+b)-P_s\eta(x)\|_p^2\le C_p\log(1+|b|^2/s)$.
For $\chi_b=\eta(\cdot+b)-\eta$ and $0<\delta\le1/4$ it implies
$N_{p,\delta}(P\chi_b)\le C_{p,\delta} L^{-1/2}(|b|^2/h)^\delta$.
\end{lemma}

\begin{proof}
The semigroup property in the mild equation gives
$P_s\eta(x)=L^{-1/2}\int_0^{t_*}\int G_{s+t_*-r}(x-y)\sigma(U_r^\rho(y))\,W^\rho(dr,dy)$.
To justify this identity, after testing against $G_s(x-\cdot)$ the integral of the single-location integrand norms is bounded by
$C(\int_0^{t_*}(t_*-r+\rho)^{-1}dr/L)^{1/2}$.
For a derivative $\partial^\alpha G_s$, the corresponding bound has the extra factor $|\partial^\alpha G_s|_1<\infty$. The derivative for $s>0$ can be taken in $L^p$ by the convergence of heat-kernel difference quotients in $L^1$ and $\sup_x\|\eta(x)\|_p<\infty$. The martingale estimate therefore proves the first inequality by integrating
$(p-1)\|\sigma\|_\infty^2/(2(d-2)L(s+t_*-r+\rho))$.
For $s>0$ and $v=s+t_*-r$,
$|\partial^\alpha G_v(y)|\le C_{d,\alpha}v^{-j/2}G_{2v}(y)$
by scaling the polynomial times the Gaussian. Hence,
\begin{align*}
L\|\partial^\alpha P_s\eta(x)\|_p^2
&\le C_{p,\alpha}\int_s^{s+t_*}v^{-j}\mathfrak r_\rho(G_{2v},G_{2v})\,dv
\\
&\le C_{p,\alpha}\int_s^{s+t_*}\frac{dv}{v^j(2v+\rho)}
\le C_{p,\alpha}s^{-j}.
\end{align*}
The use of $s$ alone in the derivative bound avoids an assumption on spatial derivatives of $\sigma(U_r^\rho)$ on time scales $s<\rho$. For the increment in space let $b\ne0$. Integration of $b\cdot\nabla P_s\eta(x+ub)$ for $u\in[0,1]$ gives an $L^p$ bound of order $|b|/\sqrt{Ls}$. For the time increment,
$P_t\eta-P_s\eta=\tfrac12\int_s^t\Delta P_v\eta\,dv$
in $L^p$ at every $x$, so its norm is bounded by $C_p\int_s^t v^{-1}dv/\sqrt L$. For the strengthened spatial estimate, write $u=s+t_*-r$, $b\ne0$, and
$g_u(y)=G_u(x+b-y)-G_u(x-y)$. On $s\le u\le|b|^2$ use
$|g_u|\le G_u(x+b-\cdot)+G_u(x-\cdot)$.
For $u>|b|^2$ the identity
$g_u(y)=\int_0^1 b\cdot\nabla G_u(x+w b-y)\,dw$ and the derivative bound on $G_u$ apply. In the second case, Cauchy--Schwarz for $\mathfrak r_\rho$ bounds each pair of translates of $G_{2u}$ by $(P_{4u+2\rho}R)(0)$. In the first case the corresponding bound for $G_u$ is $(P_{2u+2\rho}R)(0)$. Hence
\begin{align*}
\mathfrak r_\rho(|g_u|,|g_u|)
&\le\frac{C_d}{u+\rho}\min\{1,|b|^2/u\},\\
L\|P_s\eta(x+b)-P_s\eta(x)\|_p^2
&\le C_p\int_s^{s+t_*}\min\{1,|b|^2/u\}\,\frac{du}{u}\\
&\le C_p\begin{cases}
|b|^2/s,&s\ge |b|^2,\\
1+\log(|b|^2/s),&s<|b|^2.
\end{cases}
\end{align*}
For $0\le v\le1$, $v\le2\log(1+v)$, and for $v\ge1$, $1+\log v\le(1+1/\log2)\log(1+v)$. These inequalities give the logarithmic form, also valid at $b=0$. The function $v\mapsto v^{-2\delta}\log(1+v)$ is bounded on $v>0$ since $0<2\delta<1$. Multiplying the estimate by $(s/h)^{2\delta}$ and taking the square root gives the assertion for $\chi_b$.
To obtain the weighted estimate, let $w=s/h\in(0,1]$. The two terms in
$\log(1+t_* /(s+\rho))\le\log(1+T/h)+\log(1/w)$
satisfy
$\sup_{0<w\le1}w^{2\delta}\log(1+T/h)\le\log(1+T)+A\log L$
and $\sup_{0<w\le1}w^{2\delta}\log(1/w)=1/(2\delta e)$.
This gives $N_{p,\delta}(P\eta)^2\le C_{p,\delta}e_L^2$. The dependence of the bound on the weight is relevant. At $s=0$ the same integral would yield $\log(1+t_*/\rho)/L$, which converges to one. For a direct check, in the case $\sigma\equiv c$ the exact second moment is
$\E|P_s\eta(x)|^2=c^2\log(1+t_*/(s+\rho))/(2(d-2)L)$, and the covariance of $P_s\eta(x)$ and $P_t\eta(y)$ equals
$c^2 L^{-1}\int_0^{t_*}(P_{s+t+2v+2\rho}R)(x-y)\,dv$.
At $x=y$, $s=t=h$ and $c\ne0$ the variance divided by $e_L^2$ tends to $2c^2/(d-2)$. This also shows that the order of the weighted bound for $h=L^{-4}$ cannot be reduced uniformly over the stated class of coefficients.
\end{proof}

\noindent For an $\mathcal F_{t_*}$-measurable initial field $\zeta$ write
$V^\zeta=P\zeta+J\sigma(V^\zeta)$, $V=V^a$ and $\mathcal L v=J(\sigma'(V)v)$ on $(0,h]$. Random initial fields used as directions below are jointly measurable with $\sup_x\|\zeta(x)\|_p<\infty$ at the moment specified. Their spatial suprema are outside the expectation. The identity
$V^{a+\eta}_s=U_{t_*+s}^\rho$ follows by splitting the original stochastic integral at $t_*$, applying stochastic Fubini to the earlier part, and using uniqueness on $(0,h]$. Define the first and second variations by
$D\chi=P\chi+\mathcal L D\chi$ and
$H(\chi,\xi)=\mathcal L H(\chi,\xi)+J(\sigma''(V)D\chi D\xi)$.
The notation $D_s\chi$, $H_s(\chi,\xi)$ indicates evaluation at time $s$. These variations concern the initial field, while $\mathcal D$ acts on the driving noise. The third variation is 
\begin{align*}
I(\chi,\xi,\zeta)
&=\mathcal L I(\chi,\xi,\zeta)+J\big(\sigma'''(V)D\chi D\xi D\zeta\big)+J\big(\sigma''(V)\{H(\chi,\xi)D\zeta+H(\chi,\zeta)D\xi+H(\xi,\zeta)D\chi\}\big).
\end{align*}
These formulas involve ordinary scalar products at the same $(s,x)$. Dependence of $D,H,I$ on the initial constant $a$ and the regularization parameter $\rho$ will be indicated only when they vary.

\begin{proposition}\label{prop:HFtangent}
For $2\le p\le32$, $j\in\{1,2,3\}$, $p/j\ge2$ and $0\le j\delta\le1/4$, set $d_p(\chi)=N_{p,\delta}(P\chi)$. With $D^{(1)}=D$, $D^{(2)}=H$, $D^{(3)}=I$, the unique solutions obey
$N_{p/j,j\delta}(D^{(j)}(\chi_1,\ldots,\chi_j))\le C_{p,j}\prod_{i=1}^j d_p(\chi_i)$.
For $K_s(x,z)=K^{\sigma'(V)}_{t_*,t_*+s}(x,z)$, in shifted time,
$D_s\chi(x)=\int K_s(x,z)\chi(z)\,dz$.
For $8\le p\le32$, $0\le\delta\le1/16$, and deterministic $u\in\mathbb R$,
\begin{align*}
N_{p/3,3\delta}\big(V^{a+u\chi}-V-uD\chi-u^2 H(\chi,\chi)/2\big)
&\le C_p |u|^3 d_p(\chi)^3,\\
N_{p/4,4\delta}\big(V^{a+u\chi}-V-uD\chi-u^2 H(\chi,\chi)/2-u^3 I(\chi,\chi,\chi)/6\big)
&\le C_p |u|^4 d_p(\chi)^4 .
\end{align*}
The same estimates hold about any initial condition $\zeta$ with uniformly bounded $p$th spatial moments, with the variational equations evaluated along $V^\zeta$. For two such base fields $\zeta_1,\zeta_0$ and $j=1,2$,
$N_{p/(j+1),(j+1)\delta}((D_{\zeta_1}^{(j)}-D_{\zeta_0}^{(j)})(\chi_1,\ldots,\chi_j))
\le C d_p(\zeta_1-\zeta_0)\prod_i d_p(\chi_i)$
when $2(j+1)\le p\le32$ and $(j+1)\delta\le1/4$.
\end{proposition}

\begin{proof}
For a collection of positive exponents satisfying $1/q=\sum_i1/q_i$, $q\ge2$, and nonnegative weights $\gamma_i$, H\"older's inequality at $(s,x)$ gives
$N_{q,\sum_i\gamma_i}(\prod_i W_i)\le\prod_i N_{q_i,\gamma_i}(W_i)$.
For $q\le32$, $\sum_i\gamma_i\le1/4$, Lemma~\ref{lem:HFweight} bounds
$N_{q,\sum_i\gamma_i}((1-\mathcal L)^{-1}J(A\prod_i W_i))$
by $4\sqrt{(q-1)/(d-2)}\|A\|_\infty\prod_iN_{q_i,\gamma_i}(W_i)$ for bounded predictable $A$.
For $D$ use $(1-\mathcal L)^{-1}P\chi$, giving $N_{p,\delta}(D\chi)\le2d_p(\chi)$, and apply Lemma~\ref{lem:HFbridge} after shifting the time origin to $t_*$. The bound for $H$ follows with $q_1=q_2=p$, $\gamma_1=\gamma_2=\delta$ and $A=\sigma''(V)$. For $I$, the term with $\sigma'''(V)$ uses three factors of order $(p,\delta)$, while the three terms with $\sigma''(V)$ use one factor of order $(p/2,2\delta)$ and one of order $(p,\delta)$. The estimates prove existence, uniqueness and the multilinear bounds for every $j$. To prove the expansion, abbreviate $Z=V^{a+u\chi}-V$, $A=uD\chi$, $B=u^2H(\chi,\chi)/2$, $C_3=u^3 I(\chi,\chi,\chi)/6$, $m=|u|d_p(\chi)$ and $n_i=N_{p/i,i\delta}$, $1\le i\le4$. The equation for $Z$ reads
$Z=uP\chi+J(Z\int_0^1\sigma'(V+vZ)\,dv)$, so $n_1(Z)\le2m$ by the linear estimate. Write
$\mathcal R_j=\sigma(V+Z)-\sum_{i=0}^{j-1}\sigma^{(i)}(V)Z^i/i!$.
The integral remainder gives
$|\mathcal R_j|\le\|\sigma^{(j)}\|_\infty|Z|^j/j!$,
$2\le j\le4$. Subtracting the successive variation equations gives
\begin{align*}
(1-\mathcal L)(Z-A)
&=J(\mathcal R_2),\\
(1-\mathcal L)(Z-A-B)
&=J\left(\tfrac12\sigma''(V)(Z-A)(Z+A)+\mathcal R_3\right),\\
(1-\mathcal L)(Z-A-B-C_3)
&=J\left(\tfrac12\sigma''(V)\{(Z-A)^2+2A(Z-A-B)\}\right)\\
&\phantom{=}+J\left(\tfrac16\sigma'''(V)(Z-A)(Z^2+ZA+A^2)+\mathcal R_4\right).
\end{align*}
The third identity uses $Z^2-A^2-2AB=(Z-A)^2+2A(Z-A-B)$ and the coefficient $3/6$ of $H(\chi,\chi)D\chi$ in $C_3/u^3$ for $u\ne0$. The first equation gives $n_2(Z-A)\le C n_1(Z)^2\le C m^2$.
The second gives
$n_3(Z-A-B)\le C\{n_2(Z-A)(n_1(Z)+n_1(A))+n_1(Z)^3\}\le C m^3$.
In the third equation the right-hand side after applying the inverse has $n_4$ bounded by
$C\{n_2(Z-A)^2+n_1(A)n_3(Z-A-B)+n_2(Z-A)(n_1(Z)+n_1(A))^2+n_1(Z)^4\}\le C m^4$.
Every inversion here takes place in the stated weighted space. For example, $N_{p/3,3\delta}(Z-A-B)<\infty$, since $Z,A$ have finite $n_1$, $B$ has finite $n_2$ and $s/h\le1$. The same argument places the last difference in the space of finite $n_4$. The proof used no independence between $\chi$ and $\zeta$ and only the deterministic bounds on $\sigma^{(i)}$ along the base solution. Replacing $V$ by $V^\zeta$ therefore preserves every estimate with the same constants. To compare base fields let $V_i=V^{\zeta_i}$, $D_i=D^{(1)}_{\zeta_i}$, $H_i=D^{(2)}_{\zeta_i}$, $\mathcal L_i=J(\sigma'(V_i)\,\cdot)$ and $\Delta D=D_1-D_0$ with the analogous convention for $V,H$. The same linear estimate gives $n_1(\Delta V)\le2d_p(\zeta_1-\zeta_0)$. By subtraction,
\begin{align*}
(1-\mathcal L_0)\Delta D\chi
&=J\big((\sigma'(V_1)-\sigma'(V_0))D_1\chi\big),\\
(1-\mathcal L_0)\Delta H(\chi,\xi)
&=J\big((\sigma'(V_1)-\sigma'(V_0))H_1(\chi,\xi)
       +(\sigma''(V_1)-\sigma''(V_0))D_1\chi D_1\xi\big)\\
&\phantom{=}+J\big(\sigma''(V_0)(\Delta D\chi\,D_1\xi+D_0\chi\,\Delta D\xi)\big).
\end{align*}
The first equation gives $n_2(\Delta D\chi)\le C n_1(\Delta V)n_1(D_1\chi)$. For the second, the right side after inversion is bounded in $n_3$ by $C\{n_1(\Delta V)d_p(\chi)d_p(\xi)+n_2(\Delta D\chi)d_p(\xi)+d_p(\chi)n_2(\Delta D\xi)\}$. The estimates follow with one factor for each direction, independently of any correlation between the base fields or between directions.
\end{proof}

\noindent The bound on the fourth-order remainder is expressed entirely in terms of $P\chi$. This feature also separates two questions concerning differentiation. The first is an approximation in a random initial field. The second concerns the ordinary derivatives in $a$ of the scalar functions $a\mapsto\E f(V_h^a(0))$. For the latter we give a direct differentiability argument, as a bound on a diagonal Taylor polynomial at a single point would by itself identify only its coefficients at that point.

\begin{lemma}\label{lem:HFdiff}
Let $V^b$ start from the constant $b$, and let $D^b,H^b,I^b$ be the variations based at $b$ in the constant direction $1$ in every slot. The map $b\mapsto V^b$ is three times continuously differentiable for the norm $N_{8,0}$ with derivatives $D^b,H^b,I^b$. With $F_{f,\rho,h}(b)=\E f(V_h^b(0))$,
\begin{align*}
F'_{f,\rho,h}(b)&=\E[f'(V^b)D^b]_h(0),\\
F''_{f,\rho,h}(b)&=\E[f''(V^b)(D^b)^2+f'(V^b)H^b]_h(0),\\
F'''_{f,\rho,h}(b)&=\E[f'''(V^b)(D^b)^3+3f''(V^b)D^bH^b+f'(V^b)I^b]_h(0).
\end{align*}
The derivatives through order three are bounded uniformly in $b,\rho,h$. The third derivative is uniformly Lipschitz in $b$. For $0<z\le1$, the centered second difference has error at most $Cz^2$ uniformly in all these parameters.
\end{lemma}

\begin{proof}
Write $V_i,D_i,H_i,I_i$ for $V^{b_i},D^{b_i},H^{b_i},I^{b_i}$, $b_0=b$, $b_1=b+u$, $\Delta A=A_1-A_0$, $s_i^{(j)}=\sigma^{(j)}(V_i)$ and $n_j=N_{32/j,0}$, $1\le j\le4$. Proposition~\ref{prop:HFtangent} gives
$n_1(\Delta V)\le2|u|$, $n_2(\Delta V-uD_0)\le C|u|^2$ and
$\sup_i(n_1(D_i)+n_2(H_i)+n_3(I_i))\le C$.
With $\mathcal L_iA=J(s_i^{(1)}A)$, subtracting the two equations for $D_i$ yields
$(1-\mathcal L_0)\Delta D=J((\Delta s^{(1)})D_1)$.
Since $|\Delta s^{(j)}|\le\|\sigma^{(j+1)}\|_\infty|\Delta V|$ for $1\le j\le3$, inversion gives $n_2(\Delta D)\le C|u|$. For $j=1,2$ define $Q_j=\Delta s^{(j)}-u s_0^{(j+1)}D_0$.
Taylor's formula gives
$n_2(Q_j)\le C(n_2(\Delta V-uD_0)+n_1(\Delta V)^2)\le C|u|^2$.
The identity
$(1-\mathcal L_0)(\Delta D-uH_0)=J(Q_1 D_1+u s_0^{(2)}D_0\Delta D)$
therefore gives $n_3(\Delta D-uH_0)\le C|u|^2$. For $H_i$ the two successive differences are
\begin{align*}
(1-\mathcal L_0)\Delta H
&=J\big((\Delta s^{(1)})H_1+(\Delta s^{(2)})D_1^2+s_0^{(2)}(D_1+D_0)\Delta D\big),\\
(1-\mathcal L_0)(\Delta H-uI_0)
&=J\big(Q_1 H_1+u s_0^{(2)}D_0\Delta H
         +Q_2 D_1^2+u s_0^{(3)}D_0(D_1^2-D_0^2)\big)\\
&\phantom{=}+J\big(s_0^{(2)}\{(\Delta D)^2+2D_0(\Delta D-uH_0)\}\big).
\end{align*}
The first line gives
$n_3(\Delta H)\le C(n_1(\Delta V)+n_2(\Delta D))\le C|u|$.
In the last two lines the terms carrying $Q_j$ have $n_4$ bounded by
$C(n_2(Q_1)n_2(H_1)+n_2(Q_2)n_1(D_1)^2)$.
The other terms are bounded in this norm after applying the inverse by
$C\{|u|n_3(\Delta H)+|u|n_2(\Delta D)+n_2(\Delta D)^2+n_3(\Delta D-uH_0)\}$,
so $n_4(\Delta H-uI_0)\le C|u|^2$.
Finally,
$(1-\mathcal L_0)\Delta I=J((\Delta s^{(1)}) I_1+
\Delta(s^{(3)}D^3)+3\Delta(s^{(2)}DH))$.
Expand
$\Delta(s^{(3)}D^3)=(\Delta s^{(3)})D_1^3+s_0^{(3)}(D_1^2+D_1D_0+D_0^2)\Delta D$
and
$\Delta(s^{(2)}DH)=(\Delta s^{(2)})D_1H_1+s_0^{(2)}\{(\Delta D)H_1+D_0\Delta H\}$.
The three bounds on $\Delta V,\Delta D,\Delta H$ in $n_1,n_2,n_3$ respectively give
$n_4(\Delta I)\le C|u|$. Dividing the previous difference estimates by $|u|$ and letting $u\to0$ proves the three derivative identities in $N_{8,0}$, and the last bound proves continuity of the third derivative. Evaluation at $(h,0)$ is continuous for this norm into $L^8$. For random variables in $L^8$, the map $X\mapsto\E f(X)$ has derivatives of order $j\le3$ given by
$(Z_1,\ldots,Z_j)\mapsto\E[f^{(j)}(X)\prod_iZ_i]$.
Indeed the scalar Taylor remainders are bounded after expectation by $C\|Z\|_8^2\prod_i\|Z_i\|_8$ when differentiating the preceding coefficient, since $f$ has bounded derivatives through order four. The chain rule gives the stated scalar formulas, and the moment bounds at the beginning of the proof yield their uniformity. The last Lipschitz claim includes a product of three variations in the first term of the third derivative. More explicitly, writing $f^{[j]}_i=f^{(j)}(V_i)$, the product differences satisfy
\begin{align*}
\|\Delta(f^{[3]} D^3)\|_1
&\le C\|\Delta V\|_{4}\|D_1\|_{4}^3
     +C\|\Delta D\|_2(\|D_1\|_4+\|D_0\|_4)^2,\\
\|\Delta(f^{[2]} DH)\|_1
&\le C\|\Delta V\|_2\|D_1\|_4\|H_1\|_4+
 C(\|\Delta D\|_2\|H_1\|_2+\|D_0\|_2\|\Delta H\|_2),\\
\|\Delta(f^{[1]} I)\|_1
&\le C\|\Delta V\|_2\|I_1\|_2+C\|\Delta I\|_1 .
\end{align*}
All quantities are evaluated at $(h,0)$, and each right side is $O(|u|)$. For $F=F_{f,\rho,h}$, integrating the difference of $F^{(3)}$ gives
$|F''(b+w)-F''(b)-wF^{(3)}(b)|\le C w^2/2$.
The centered second difference is
$z^{-2}(F(b+z)-2F(b)+F(b-z))=\int_{-1}^1(1-|t|)F''(b+tz)\,dt$.
The linear term vanishes by symmetry, and $\int_{-1}^1(1-|t|)t^2\,dt=1/6$, giving the uniform error $Cz^2/12$.
\end{proof}

\subsection{Identification of the response coefficients}

The time dependence of the limiting one-point law plays a role here. The time length $h$ tends to zero, while the one-point limit in \cite[Theorem 1.1]{DHL} is for a positive time independent of $\rho$. A change of scale restores unit time at the expense of a change in the coefficient. We first show that this change has a negligible effect and then identify derivatives without differentiating the limiting forward-backward system. The two operators below act on $\mathcal F_{t_*}$-measurable directions. Denote them by
$A_h\chi(x)=\E_+[(f'(V)D\chi)_h(x)]$ and
$B_h(\chi,\xi)(x)=\E_+[(f''(V)D\chi D\xi+f'(V)H(\chi,\xi))_h(x)]$.
The arguments of $\E_+$ depend on the noise before $t_*$ only through the directions. The coefficient $a$ in $V$ is deterministic. The symbol $1$ in $B_h(1,1)$ denotes the constant direction.

\begin{lemma}[Mass of the response operators]\label{lem:HFmass}
The function $F_f$ belongs to $C_b^3$ and $F_f'''$ is Lipschitz. For $j=0,1,2,3$, $F^{(j)}_{f,\rho,h}\to F_f^{(j)}$ uniformly on compact intervals. The convergence also holds for $h$ replaced by $T$. There is a deterministic signed density
$\alpha_h(v)=\E[f'(V_h(0))K_h(0,v)]$ such that
\begin{align*}
A_h\chi(x)&=\int\chi(x+v)\alpha_h(v)\,dv,
&|\alpha_h(v)|&\le2\|f'\|_\infty G_h(v),\\
\int\alpha_h(v)\,dv&=F'_{f,\rho,h}(a)=:c_h\longrightarrow b_f,
&B_h(1,1)(x)&=F''_{f,\rho,h}(a)\longrightarrow F_f''(a).
\end{align*}
These masses refer to variations in the constant initial level.
\end{lemma}

\begin{proof}
Let $\widetilde\rho=\rho/h$, $\widetilde L=\log(1/\widetilde\rho)=L-A\log L$ and $\gamma=(\widetilde L/L)^{1/2}$. For $L$ large, $1/2\le\gamma\le1$, $0\le1-\gamma\le A\log L/L$ and $\widetilde L\to\infty$.
The change $s=hu$, $x=\sqrt h\,z$ gives
$G_{hu}(\sqrt h\,z)=h^{-d/2}G_u(z)$ and
$R_\rho(\sqrt h\,z)=h^{-1}R_{\widetilde\rho}(z)$ by homogeneity of $R$. For a deterministic space-time test $g$ supported on $[0,1]\times\mathbb R^d$, the variable
$h^{-d/2}\int_{t_*}^{T}\int g((s-t_*)/h,x/\sqrt h)\,W^\rho(ds,dx)$
has variance
$h^{-d} h h^d h^{-1}\int_0^1\mathfrak r_{\widetilde\rho}(g_u,g_u)\,du$.
All cross terms are obtained by polarization. Independence of disjoint time intervals and Gaussianity give the law of $W^{\widetilde\rho}$ for the rescaled noise. The equality in law for stochastic integrals follows on elementary integrands measurable in earlier increments and extends to the successive approximations by isometry. Consequently $V^b_{hu}(\sqrt h\,z)$ has the law of $X_u^\gamma(z)$ solving
$X^\gamma=b+\widetilde J(\gamma\sigma(X^\gamma))$ on $[0,1]$, where $\widetilde J$ uses $(\widetilde\rho,\widetilde L)$ and starts at zero. On the space of this rescaled noise take $X^1=b+\widetilde J\sigma(X^1)$. In the norm $n=N^{(1)}_{2,0}$, Lemma~\ref{lem:HFweight} with time horizon one yields
\begin{align*}
n(X^\gamma-X^1)
&\le\frac{2}{\sqrt{d-2}}\Big(\gamma\|\sigma'\|_\infty n(X^\gamma-X^1)
                              +(1-\gamma)\|\sigma\|_\infty\Big),\\
\sup_b\left|F_{f,\rho,h}(b)-\E f(X^1_1(0))\right|
&\le\frac{2\|f'\|_\infty\|\sigma\|_\infty}{(1-\kappa_2)\sqrt{d-2}}(1-\gamma).
\end{align*}
The deterministic constant initial data have moments of all orders, and $\operatorname{Lip}(\sigma)\le\sqrt{d-2}/1000<\sqrt{d-2}$. The pointwise limit of \cite[Theorem 1.1]{DHL} applies to $X^1_1(0)$ at $\widetilde\rho\downarrow0$. Its expectation against $f$ tends to $F_f(b)$ by the Lipschitz bound on $f$. This proves convergence for each $b$ on the short interval. For the interval of length $T$ the same theorem applies directly. Lemma~\ref{lem:HFdiff} gives uniform bounds for $F_{f,\rho,h}^{(j)}$, $0\le j\le3$. The proof of that lemma uses only the bound on the interval length in Lemma~\ref{lem:HFweight}, so it applies also on $[0,T]$. On $[-M,M]$, $M>0$, the quadruples of derivatives of orders zero through three are uniformly bounded and uniformly Lipschitz by Lemma~\ref{lem:HFdiff}. From every sequence extract a subsequence converging uniformly to $(F_f,g_1,g_2,g_3)$. For $-M\le u<v\le M$ the identities
$F_f(v)-F_f(u)=\int_u^v g_1(b)\,db$,
$g_1(v)-g_1(u)=\int_u^v g_2(b)\,db$ and $g_2(v)-g_2(u)=\int_u^v g_3(b)\,db$
follow by uniform convergence. The limits $g_1=F_f'$, $g_2=F_f''$, $g_3=F_f'''$ are identical for every subsequence, so convergence holds for the full family. Bounds on $g_1,g_2,g_3$ and the Lipschitz constant of $g_3$ are independent of $M$. The same conclusion for the first two derivatives can be quantified without extracting subsequences. If $r_M=\sup_{|v|\le M+1}|F_{f,\rho,h}(v)-F_f(v)|$, then for $|b|\le M$, $0<z\le1$,
\begin{align*}
|F'_{f,\rho,h}(b)-F'_f(b)|&\le r_M/z+Cz^2,\\
|F''_{f,\rho,h}(b)-F''_f(b)|&\le4r_M/z^2+Cz^2.
\end{align*}
The first inequality follows by centered first differences with the bounded third derivatives, and the second by the centered second differences in Lemma~\ref{lem:HFdiff}, including the limiting Lipschitz bound. Taking $z=r_M^{1/3}$ and $z=r_M^{1/4}$ respectively when $0<r_M\le1$ gives errors $O(r_M^{2/3})$ and $O(r_M^{1/2})$. These estimates do not require a prescribed rate in the one-point theorem. For the spatial operators, $V$ and $K$ are measurable in noise increments after $t_*$ by their successive approximations with deterministic starting data. Joint translation of $x$ and $z$ leaves the distribution of $(V_h(x),K_h(x,z))$ unchanged by stationarity of the noise and translation invariance of $G$. The representation of $D_h\chi$ gives
$A_h\chi(x)=\int\chi(z)\E[f'(V_h(x))K_h(x,z)]\,dz$.
The interchange is justified by
$\int\E|\chi(z)f'(V_h(x))K_h(x,z)|\,dz\le 2\sup_z\|\chi(z)\|_2\|f'\|_\infty$
and independence of the two noise intervals. The translation $v=z-x$ gives the claimed density, bounded by Lemma~\ref{lem:HFbridge}. Applying the first two identities in Lemma~\ref{lem:HFdiff} to constant directions now identifies the two masses. No sign condition on $f'$ enters the argument.
\end{proof}

\begin{proposition}\label{prop:HFexpansion}
There is an $\mathcal F_{t_*}$-measurable field $E_\rho$ such that
$\E_+f(U_T^\rho(x))=F_{f,\rho,h}(a)+A_h\eta(x)+B_h(\eta,\eta)(x)/2+E_\rho(x)$.
The estimates
$\sup_x\|E_\rho(x)\|_8\le C e_L^3$,
$\sup_x\|B_h(\eta,\eta)(x)\|_{16}\le C e_L^2$ and
$\sup_x\|A_h\eta(x)\|_{32}\le C e_L$
are uniform in $a$. The linear term has mean zero. If $\chi$ is $\mathcal F_{t_*}$-measurable with $\sup_x\|\chi(x)\|_{32}<\infty$, the corresponding estimates for $V_h^{a+\chi}$ hold with $e_L$ replaced by $N_{32,1/32}(P\chi)$. In this case $\E A_h\chi=A_h(\E\chi)$.
\end{proposition}

\begin{proof}
The short interval uses $\delta=1/32$, with $4\delta\le1/4$. For the moment let $\chi$ be any of the stated directions, and write $d_\chi=N_{32,\delta}(P\chi)$, $n_j=N_{32/j,j\delta}$, $j\le4$, $Z=V^{a+\chi}-V$, $D_\chi=D\chi$, $H_\chi=H(\chi,\chi)$ and $I_\chi=I(\chi,\chi,\chi)$. The bound on the derivatives of $\sigma$ and the telescoping estimates in Proposition~\ref{prop:HFtangent} give
\begin{align*}
n_1(Z)+n_1(D_\chi)&\le C d_\chi,
&n_2(Z-D_\chi)+n_2(H_\chi)&\le C d_\chi^2,\\
n_3(Z-D_\chi-H_\chi/2)+n_3(I_\chi)&\le C d_\chi^3,
&n_4(Z-D_\chi-H_\chi/2-I_\chi/6)&\le C d_\chi^4.
\end{align*}
At $s=h$ all weights equal one. Abbreviate an evaluation at $(h,x)$ by its field symbol inside the following identities. With $\mathscr R_3=f(V+Z)-f(V)-f'(V)Z-f''(V)Z^2/2$, we have
$|\mathscr R_3|\le \|f'''\|_\infty |Z|^3/6$ and
\begin{align*}
f(V+Z)-f(V)-f'(V)D_\chi
-\tfrac12\{f''(V)D_\chi^2+f'(V)H_\chi\}
&=f'(V)(Z-D_\chi-H_\chi/2)\\
&\phantom{=}+\tfrac12 f''(V)(Z-D_\chi)(Z+D_\chi)+\mathscr R_3.
\end{align*}
The three terms on the right have $L^{32/3}$ norms bounded by
$C n_3(Z-D_\chi-H_\chi/2)$,
$C n_2(Z-D_\chi)(n_1(Z)+n_1(D_\chi))$ and
$C n_1(Z)^3$, respectively. The total is at most $C d_\chi^3$. In taking $\E_+$, the term $f(V)$ has expectation $F_{f,\rho,h}(a)$ independently of $x$, while the first and second variations give $A_h\chi$ and $B_h(\chi,\chi)/2$. Jensen's inequality gives the desired bound in $L^8$. The same argument bounds the $L^{16}$ norm of $B_h(\chi,\chi)(x)$ by
$\|f''\|_\infty n_1(D_\chi)^2+\|f'\|_\infty n_2(H_\chi)$
and the $L^{32}$ norm of $A_h\chi(x)$ by $\|f'\|_\infty n_1(D_\chi)$. More precisely, the part of the conditional remainder that is cubic in $\chi$ is
$\E_+[(f'''(V)D_\chi^3+3f''(V)D_\chi H_\chi+f'(V)I_\chi)_h(x)]/6$.
To verify that subtracting this term leaves a bound $C d_\chi^4$ in $L^8$, use
$|\mathscr R_3-f'''(V)Z^3/6|\le\|f^{(4)}\|_\infty |Z|^4/24$,
$Z^3-D_\chi^3=(Z-D_\chi)(Z^2+ZD_\chi+D_\chi^2)$ and
$Z^2-D_\chi^2-D_\chi H_\chi=(Z-D_\chi)^2+2D_\chi(Z-D_\chi-H_\chi/2)$.
H\"older's inequality with the three exponent pairs $(16,16)$, $(32,32/3)$ and $(8,\infty)$ bounds the resulting terms by
\begin{align*}
C\big\{n_1(Z)^4 + n_2(Z-D_\chi)(n_1(Z)+n_1(D_\chi))^2
    +n_2(Z-D_\chi)^2
    +n_1(D_\chi)n_3(Z-D_\chi-H_\chi/2)\big\}\\
{}+C n_4(Z-D_\chi-H_\chi/2-I_\chi/6)
\le C d_\chi^4.
\end{align*}
This also displays the cancellation of the mixed term with coefficient $3/6$ after conditional expectation. Returning to $\chi=\eta$, Lemma~\ref{lem:HFpast} gives $d_\eta\le C e_L$. The equality $V_h^{a+\eta}(x)=U_T^\rho(x)$ holds in $L^{32}$ for every $x$. The representation by $\alpha_h$ and its Gaussian majorant imply
$\E A_h\chi(x)=\int(\E\chi(x+v))\alpha_h(v)\,dv$ for all the directions considered. For $\eta$ the integrand vanishes at each $v$ since the original mild stochastic convolution is centered. All estimates are uniform in $a$ by the global derivative bounds and the use of $\|\sigma\|_\infty$ in the estimate of $P\eta$.
\end{proof}

\begin{remark}
The conditional expansion and the bound on the quadratic term give
$|\E f(U_T^\rho(0))-F_{f,\rho,h}(a)|\le C e_L^2$.
No estimate of order $o(L^{-1/2})$ for $F_{f,\rho,h}(a)-F_f(a)$ is needed. For a test $\phi$ with $\int\phi=0$, the three choices of scalar centering give identical observations at every $\rho$. This is the cancellation used by the contrast between the two halves of the market.
\end{remark}

\subsection{The first fluctuation and its coupling with the noise}

\begin{proof}[Proof of Theorem~\ref{thm:ew}]
	Let $k\in L^1(\mathbb R^d)\cap L^\infty(\mathbb R^d)$ be deterministic and real-valued. For any random field $B$ satisfying $\int_{\mathbb R^d}|k(x)|\|B(x)\|_p\,dx<\infty$, denote $B(k)=\int_{\mathbb R^d}B(x)k(x)\,dx$. Write $\mathscr X_\rho(x)=\sqrt L\{f(U_T^\rho(x))-\E f(U_T^\rho(x))\}$, $D_\rho(x)=f(U_T^\rho(x))-\E_+f(U_T^\rho(x))$, $Q_\rho(x)=\tfrac12B_h(\eta,\eta)(x)+E_\rho(x)$ and $\mathcal M(k)=|k|_1(|k|_1+|k|_\infty)$. By Proposition~\ref{prop:HFexpansion}, $\E_+f(U_T^\rho(x))=F_{f,\rho,h}(a)+A_h\eta(x)+Q_\rho(x)$, with $\E[A_h\eta(x)]=0$ and $\E[D_\rho(x)]=0$. Consequently, $\E f(U_T^\rho(x))=F_{f,\rho,h}(a)+\E Q_\rho(x)$ and $\mathscr X_\rho(k)=\sqrt L D_\rho(k)+\sqrt L(A_h\eta)(k)+\sqrt L\{Q_\rho(k)-\E Q_\rho(k)\}$. For $e_L=((1+\log L)/L)^{1/2}$, Propositions~\ref{prop:HFprojection} and~\ref{prop:HFexpansion}, together with Minkowski's inequality, yield
	\begin{align*}
		\|\sqrt L D_\rho(k)\|_8^2
		&\le C\|f'\|_\infty^2h\mathcal M(k),\\
		\sup_x\|Q_\rho(x)\|_8
		&\le\tfrac12\sup_x\|B_h(\eta,\eta)(x)\|_{16}
		+\sup_x\|E_\rho(x)\|_8\\
		&\le C(e_L^2+e_L^3)\le Ce_L^2,\\
		\|\sqrt L\{Q_\rho(k)-\E Q_\rho(k)\}\|_8
		&\le2\sqrt L\int_{\mathbb R^d}|k(x)|\|Q_\rho(x)\|_8\,dx\\
		&\le C\sqrt L\,|k|_1e_L^2
		\le C|k|_1\frac{1+\log L}{\sqrt L}.
	\end{align*}
	Since $h=L^{-4}$, $e_L\to0$ and $\sqrt L e_L^2=(1+\log L)/\sqrt L\to0$, it follows that $\|\mathscr X_\rho(k)-\sqrt L(A_h\eta)(k)\|_8\le C\{\sqrt{h\mathcal M(k)}+|k|_1(1+\log L)/\sqrt L\}\to0$. For the linear response, Lemma~\ref{lem:HFmass} gives $A_h\eta(x)=\int_{\mathbb R^d}\eta(x+v)\alpha_h(v)\,dv$, $|\alpha_h(v)|\le2\|f'\|_\infty G_h(v)$ and $c_h=\int_{\mathbb R^d}\alpha_h(v)\,dv=F_{f,\rho,h}'(a)$. Define $k_h(z)=(k*\alpha_h)(z)=\int_{\mathbb R^d}k(z-v)\alpha_h(v)\,dv$. Since $\sup_x\|\eta(x)\|_8\le C$, we obtain $\iint_{\mathbb R^{2d}}|k(x)\alpha_h(v)|\|\eta(x+v)\|_8\,dx\,dv\le2\|f'\|_\infty|k|_1\sup_x\|\eta(x)\|_8\le C|k|_1<\infty$. Fubini's theorem in $L^8(\P)$ and the change of variables $z=x+v$ imply $(A_h\eta)(k)=\iint_{\mathbb R^{2d}}k(x)\alpha_h(v)\eta(x+v)\,dv\,dx=\int_{\mathbb R^d}\eta(z)k_h(z)\,dz=\eta(k_h)$. For $\tau_vk(x)=k(x-v)$, write $g_h=k_h-c_hk=\int_{\mathbb R^d}\alpha_h(v)(\tau_vk-k)\,dv$. Young's inequality yields $|k_h|_j\le|\alpha_h|_1|k|_j\le2\|f'\|_\infty|k|_j$, $j\in\{1,\infty\}$, and the scaling identity $G_h(v)=h^{-d/2}G_1(v/\sqrt h)$ gives
	\begin{align*}
		|g_h|_1
		&\le\int_{\mathbb R^d}|\alpha_h(v)|\,|\tau_vk-k|_1\,dv\\
		&\le2\|f'\|_\infty\int_{\mathbb R^d}
		G_1(v)|\tau_{\sqrt h\,v}k-k|_1\,dv,\\
		|g_h|_\infty
		&\le |k_h|_\infty+|c_h||k|_\infty
		\le4\|f'\|_\infty|k|_\infty,\\
		|c_h|&\le|\alpha_h|_1\le2\|f'\|_\infty.
	\end{align*}
	For every $\epsilon>0$, choose $k_\epsilon\in C_c^\infty(\mathbb R^d)$ satisfying $|k-k_\epsilon|_1<\epsilon$. Translation invariance of Lebesgue measure yields $|\tau_{\sqrt h\,v}k-k|_1\le2|k-k_\epsilon|_1+|\tau_{\sqrt h\,v}k_\epsilon-k_\epsilon|_1\le2\epsilon+\sqrt h\,|v|\,|\nabla k_\epsilon|_1$. Hence $\limsup_{h\downarrow0}|\tau_{\sqrt h\,v}k-k|_1\le2\epsilon$ for every $v\in\mathbb R^d$, and $\epsilon\downarrow0$ implies $|\tau_{\sqrt h\,v}k-k|_1\to0$. Since $G_1(v)|\tau_{\sqrt h\,v}k-k|_1\le2|k|_1G_1(v)\in L^1(dv)$, dominated convergence gives $|g_h|_1\to0$ and $\mathcal M(g_h)=|g_h|_1(|g_h|_1+|g_h|_\infty)\le|g_h|_1(|g_h|_1+4\|f'\|_\infty|k|_\infty)\to0$. This estimate remains valid for spatial tests with a discontinuity across $\{x\in\mathbb R^d:x_1=0\}$, including the signed market weight $\phi_0$. By Proposition~\ref{prop:HFprojection}, $\sqrt L\|\eta(g_h)\|_8\le C\mathcal M(g_h)^{1/2}\to0$. Using $\eta(k_h)=c_h\eta(k)+\eta(g_h)$, $b_f=F_f'(a)$ and $Y_T(k)=\bar\sigma W(\ind_{[0,T]}(s)P_{T-s}k)$, we obtain $\mathscr X_\rho(k)-b_fY_T(k)=\sqrt L D_\rho(k)+\sqrt L\{Q_\rho(k)-\E Q_\rho(k)\}+\sqrt L\eta(g_h)+c_h\{\sqrt L\eta(k)-Y_T(k)\}+(c_h-b_f)Y_T(k)$. Consequently,
	\begin{align*}
		\|\mathscr X_\rho(k)-b_fY_T(k)\|_2
		&\le C\left\{\sqrt{h\mathcal M(k)}
		+\frac{1+\log L}{\sqrt L}|k|_1
		+\mathcal M(g_h)^{1/2}\right\}\\
		&\hspace{1em}+|c_h|\|\sqrt L\eta(k)-Y_T(k)\|_2
		+|c_h-b_f|\|Y_T(k)\|_2\\
		&\le C\left\{\sqrt{h\mathcal M(k)}
		+\frac{1+\log L}{\sqrt L}|k|_1
		+\mathcal M(g_h)^{1/2}\right\}\\
		&\hspace{1em}+C\mathcal M(k)^{1/2}
		\left(L^{-1/2}+\sqrt h+\Delta_\rho+|c_h-b_f|\right)\\
		&\hspace{1em}+C\left\{\int_0^{t_*}
		\|(P_{t_*-s+\rho}-P_{T-s})k\|_R^2\,ds\right\}^{1/2}.
	\end{align*}
	Since $t_*=T-h$, the semigroup property gives $(P_{t_*-s+\rho}-P_{T-s})k=P_{t_*-s}(P_\rho k-P_hk)$. The estimates $\|g\|_R^2\le C\mathcal M(g)$, $|P_ug|_1\le|g|_1$ and $|P_ug|_\infty\le|g|_\infty$ imply $\int_0^{t_*}\|(P_{t_*-s+\rho}-P_{T-s})k\|_R^2\,ds\le CT\mathcal M(P_\rho k-P_hk)\le2CT(|k|_1+|k|_\infty)(|P_\rho k-k|_1+|P_hk-k|_1)\to0$. Moreover, $\Delta_\rho^2=\int_0^T|m_{\rho,s}-\bar\sigma|^2\,ds\to0$, $c_h=F_{f,\rho,h}'(a)\to F_f'(a)=b_f$ and $\|Y_T(k)\|_2^2=\bar\sigma^2\int_0^T\|P_{T-s}k\|_R^2\,ds\le C\mathcal M(k)$. Lemma~\ref{lem:HFmass} yields $F_f\in C_b^3(\mathbb R)\subset C^2(\mathbb R)$, and the preceding estimates establish $\|\sqrt L S_\rho(f,k)-b_fY_T(k)\|_2\to0$. For the linear observable $\mathfrak u_\rho(k)=\int_{\mathbb R^d}k(x)(U_T^\rho(x)-a)\,dx$, let $M_s^\rho(x)=\sigma(U_s^\rho(x))$ and $m_{\rho,s}=\E M_s^\rho(0)$. The mild formulation, stochastic Fubini and $W^\rho=P_\rho W$ give $\sqrt L\,\mathfrak u_\rho(k)=\int_0^T\int_{\mathbb R^d}P_\rho(M_s^\rho P_{T-s}k)(z)\,W(ds,dz)$. Decomposing $M_s^\rho=(M_s^\rho-m_{\rho,s})+m_{\rho,s}$ and using $P_\rho P_{T-s}=P_{T-s+\rho}$, we obtain
	\begin{align*}
		\sqrt L\,\mathfrak u_\rho(k)-Y_T(k)
		&=\int_0^T\int_{\mathbb R^d}
		P_\rho((M_s^\rho-m_{\rho,s})P_{T-s}k)(z)\,W(ds,dz)\\
		&\hspace{1em}+\int_0^T\int_{\mathbb R^d}
		(m_{\rho,s}-\bar\sigma)P_{T-s+\rho}k(z)\,W(ds,dz)\\
		&\hspace{1em}+\bar\sigma\int_0^T\int_{\mathbb R^d}
		P_{T-s}(P_\rho k-k)(z)\,W(ds,dz),\\
		\|\sqrt L\,\mathfrak u_\rho(k)-Y_T(k)\|_2^2
		&\le3\int_0^T\E\|P_\rho((M_s^\rho-m_{\rho,s})P_{T-s}k)\|_R^2\,ds\\
		&\hspace{1em}+3\int_0^T|m_{\rho,s}-\bar\sigma|^2
		\|P_{T-s+\rho}k\|_R^2\,ds\\
		&\hspace{1em}+3\bar\sigma^2\int_0^T
		\|P_{T-s}(P_\rho k-k)\|_R^2\,ds\\
		&\le C\mathcal M(k)(L^{-1}+\Delta_\rho^2)
		+C(|k|_1+|k|_\infty)|P_\rho k-k|_1.
	\end{align*}
	The last inequality follows from Proposition~\ref{prop:HFprojection}, $\mathcal M(P_{T-s}k)\le\mathcal M(k)$ and $\mathcal M(P_{T-s}(P_\rho k-k))\le2(|k|_1+|k|_\infty)|P_\rho k-k|_1$. Since $|P_\rho k-k|_1\le\int_{\mathbb R^d}G_1(v)|\tau_{\sqrt\rho\,v}k-k|_1\,dv\to0$, we conclude that $\sqrt L\,\mathfrak u_\rho(k)\xrightarrow{L^2(\P)}Y_T(k)$. For any finite collection $(f_i,k_i,T_i)_{1\le i\le m}$ of admissible observables, deterministic tests and positive observation times, define $X_{\rho,i}=\sqrt L S_{\rho,T_i}(f_i,k_i)$ and $X_i=b_{f_i}Y_{T_i}(k_i)$. The common realization $W^\rho=P_\rho W$ yields $\E\|\boldsymbol X_\rho-\boldsymbol X\|_{\mathbb R^m}^2=\sum_{i=1}^m\|X_{\rho,i}-X_i\|_2^2\to0$. For every $\mathcal W$-measurable $V\in L^2(\P)$, $\E\|(\boldsymbol X_\rho,V)-(\boldsymbol X,V)\|_{\mathbb R^{m+1}}^2=\E\|\boldsymbol X_\rho-\boldsymbol X\|_{\mathbb R^m}^2\to0$, establishing joint convergence with any unchanged square-integrable exposure to the public noise. For coordinates $i,j$ with identical initial data and diffusion coefficient, the stochastic isometry, spatial convolution and Fubini's theorem yield
	\begin{align*}
		\operatorname{Cov}(X_i,X_j)
		&=b_{f_i}b_{f_j}\bar\sigma^2
		\int_0^{T_i\wedge T_j}
		\mathfrak r(P_{T_i-s}k_i,P_{T_j-s}k_j)\,ds\\
		&=b_{f_i}b_{f_j}\bar\sigma^2
		\iint_{\mathbb R^{2d}}k_i(x)k_j(y)
		\int_0^{T_i\wedge T_j}
		(P_{T_i+T_j-2s}R)(x-y)\,ds\,dx\,dy.
	\end{align*}
	Indeed, Cauchy--Schwarz in $\mathcal H_R$ gives $\int_0^{T_i\wedge T_j}\mathfrak r(P_{T_i-s}|k_i|,P_{T_j-s}|k_j|)\,ds\le\int_0^{T_i\wedge T_j}\|P_{T_i-s}|k_i|\|_R\|P_{T_j-s}|k_j|\|_R\,ds\le C(T_i\wedge T_j)\mathcal M(k_i)^{1/2}\mathcal M(k_j)^{1/2}<\infty$. Furthermore, $|\E[X_{\rho,i}X_{\rho,j}]-\E[X_iX_j]|\le\|X_{\rho,i}-X_i\|_2\|X_{\rho,j}\|_2+\|X_i\|_2\|X_{\rho,j}-X_j\|_2\to0$ by $\sup_\rho\|X_{\rho,j}\|_2<\infty$ for sufficiently small $\rho$. For $k\ne0$ in $L^1\cap L^\infty$, the Fourier representation $\|P_{T-s}k\|_R^2=a_d(2\pi)^{-d}\int_{\mathbb R^d}|\widehat k(\zeta)|^2e^{-(T-s)|\zeta|^2}|\zeta|^{2-d}\,d\zeta$ and uniqueness of the Fourier transform on $L^1(\mathbb R^d)$ imply $\|P_{T-s}k\|_R^2>0$ for every $0\le s<T$. Hence $\operatorname{Var}(b_fY_T(k))=b_f^2\bar\sigma^2\int_0^T\|P_{T-s}k\|_R^2\,ds=0$ if and only if $b_f\bar\sigma=0$. Finally, the preceding $L^8$ estimates imply $\sup_{0<\rho<\rho_0}\|\mathscr X_\rho(k)\|_8\le C(\mathcal M(k)^{1/2}+|k|_1)<\infty$ for sufficiently small $\rho_0>0$. For $2\le p<8$, let $\gamma_p=(8-p)/(3p)$, so that $1/p=\gamma_p/2+(1-\gamma_p)/8$. Interpolation yields $\|\mathscr X_\rho(k)-b_fY_T(k)\|_p\le\|\mathscr X_\rho(k)-b_fY_T(k)\|_2^{\gamma_p}\|\mathscr X_\rho(k)-b_fY_T(k)\|_8^{1-\gamma_p}\to0$. Taking $p=4$ and applying H\"older's inequality gives $\|X_{\rho,i}X_{\rho,j}-X_iX_j\|_2\le\|X_{\rho,i}-X_i\|_4\|X_{\rho,j}\|_4+\|X_i\|_4\|X_{\rho,j}-X_j\|_4\to0$, establishing the asserted convergence of products of tested spatial observations.
\end{proof}

\subsection{Singular spatial measurements and the distributional topology}

For an observation along a curve, a test function of bounded height is an inaccurate description when the width of the observation region goes to zero. There is no uniform control of $\mathcal M(k)$ for such approximations. Integrating the heat kernel in time before testing gives a different criterion. For a finite signed Borel measure $\nu$ and $v>0$ write
$\mathcal E_v(\nu)=\iint\log(1+v/|x-y|^2)\,|\nu|(dx)|\nu|(dy)$,
where the kernel on the diagonal is $+\infty$. If $\mathcal E_T(\nu)<\infty$, then $|\nu|$ is diffuse and $\mathcal E_v(\nu)<\infty$ for all $v>0$. Indeed $\log(1+u r)\le\max(1,u)\log(1+r)$ for $u,r\ge0$. In this case $\mathcal E_v(\nu)\to0$ as $v\downarrow0$ by dominated convergence. Let $P_s\nu(z)=\int G_s(z-x)\nu(dx)$ and write $\mathscr X_\rho(\nu)=\int \mathscr X_\rho(x)\nu(dx)$ using a jointly measurable representative defined at every location. The latter integral is independent in $L^2$ of the choice among representatives agreeing a.s. at each location.

\begin{proposition}\label{prop:HFenergy}
Let $\nu$ be a finite signed Borel measure with $\mathcal E_T(\nu)<\infty$.
The limit $Y_T(\nu)=\bar\sigma\int_0^T\int P_{T-s}\nu(z)\,W(ds,dz)$ is well defined and
$\mathscr X_\rho(\nu)\to b_fY_T(\nu)$ in $L^2$.
For $v\in(0,T]$,
\begin{align*}
\sup_{\rho\text{ small}}\|\mathscr X_\rho(\nu)\|_2^2+\|Y_T(\nu)\|_2^2
&\le C\mathcal E_T(\nu),\\
\sup_{\rho\text{ small}}\|\mathscr X_\rho(\nu)-\E[\mathscr X_\rho(\nu)\mid\mathcal F_{T-v}]\|_2^2
&\le C\mathcal E_v(\nu).
\end{align*}
\end{proposition}

\begin{proof}
	Let $R(x)=|x|^{-2}$, $Z\sim\mathcal N(0,I_d)$, $w>0$ and $b\in\mathbb R^d$. By convexity of $u\mapsto u^{-1}$ on $(0,\infty)$ and Jensen's inequality, $(P_wR)(b)=\E[|b+\sqrt w Z|^{-2}]\ge(\E|b+\sqrt w Z|^2)^{-1}=(|b|^2+dw)^{-1}$. Combining this estimate with $(P_wR)(b)\le C_d(w+|b|^2)^{-1}$ from Lemma~\ref{lem:HFmall}, we obtain $(|b|^2+2dr)^{-1}\le(P_{2r}R)(b)\le C_d(|b|^2+2r)^{-1}$. For $v>0$, integration over $r\in(0,v)$ yields
	\begin{align*}
		\frac1{2d}\log\left(1+\frac{2dv}{|b|^2}\right)
		&\le\int_0^v(P_{2r}R)(b)\,dr
		\le C_d\log\left(1+\frac{2v}{|b|^2}\right),\\
		\int_0^v\mathfrak r(P_r|\nu|,P_r|\nu|)\,dr
		&=\int_0^v\iint_{\mathbb R^{2d}}
		(P_{2r}R)(x-y)\,|\nu|(dx)|\nu|(dy)\,dr\\
		&=\iint_{\mathbb R^{2d}}\int_0^v(P_{2r}R)(x-y)\,dr\,
		|\nu|(dx)|\nu|(dy)\\
		&\le C_d\mathcal E_v(\nu).
	\end{align*}
	The equalities follow from Tonelli's theorem and the convolution identity $\iint_{\mathbb R^{2d}}G_r(z-x)G_r(z'-y)R(z-z')\,dz\,dz'=(P_{2r}R)(x-y)$, with both sides interpreted in $[0,\infty]$ prior to imposing $\mathcal E_v(\nu)<\infty$. For $\nu\ge0$ and $\bar\sigma\ne0$, the stochastic isometry and the lower estimate imply $\|Y_T(\nu)\|_2^2=\bar\sigma^2\int_0^T\|P_{T-s}\nu\|_R^2\,ds\ge\bar\sigma^2\mathcal E_T(\nu)/(2d)$, establishing necessity of $\mathcal E_T(\nu)<\infty$. For a finite signed Borel measure $\nu$ satisfying $\mathcal E_T(\nu)<\infty$, $|P_r\nu|\le P_r|\nu|$ and $R\ge0$ yield $\int_0^T\|P_{T-s}\nu\|_R^2\,ds\le\int_0^T\mathfrak r(P_r|\nu|,P_r|\nu|)\,dr\le C_d\mathcal E_T(\nu)<\infty$. Hence $\ind_{[0,T]}(s)P_{T-s}\nu\in L^2([0,T],\mathcal H_R)$, and completion of the deterministic stochastic integrands defines $Y_T(\nu)=\bar\sigma\int_0^T\int_{\mathbb R^d}P_{T-s}\nu(z)\,W(ds,dz)$ in $L^2(\P)$. Let $F_\rho(x)=f(U_T^\rho(x))$ and $D_{\rho,v}(x)=F_\rho(x)-\E[F_\rho(x)\mid\mathcal F_{T-v}]$ for $0<v\le T$. Since $\sup_x\|\mathscr X_\rho(x)\|_\infty\le2\sqrt L\|f\|_\infty$ and $\sup_x\|D_{\rho,v}(x)\|_\infty\le2\|f\|_\infty$, Fubini's theorem and conditional Fubini give $\mathscr X_\rho(\nu)-\E[\mathscr X_\rho(\nu)\mid\mathcal F_{T-v}]=\sqrt L\int_{\mathbb R^d}D_{\rho,v}(x)\,\nu(dx)$. By Lemma~\ref{lem:HFmall}, $L|\operatorname{Cov}(F_\rho(x),F_\rho(y))|\le C\int_0^T(P_{2r+2\rho}R)(x-y)\,dr$ and $L|\E[D_{\rho,v}(x)D_{\rho,v}(y)]|\le C\int_0^v(P_{2r+2\rho}R)(x-y)\,dr$. Since $\int_0^v(P_{2r+2\rho}R)(b)\,dr\le C_d\log(1+2v/(|b|^2+2\rho))\le2C_d\log(1+v/|b|^2)$, integration against $|\nu|^{\otimes2}$ yields
	\begin{align*}
		\|\mathscr X_\rho(\nu)\|_2^2
		&\le L\iint_{\mathbb R^{2d}}
		|\operatorname{Cov}(F_\rho(x),F_\rho(y))|\,
		|\nu|(dx)|\nu|(dy)
		\le C\mathcal E_T(\nu),\\
		\|\mathscr X_\rho(\nu)-\E[\mathscr X_\rho(\nu)\mid\mathcal F_{T-v}]\|_2^2
		&\le L\iint_{\mathbb R^{2d}}
		|\E[D_{\rho,v}(x)D_{\rho,v}(y)]|\,
		|\nu|(dx)|\nu|(dy)\\
		&\le C\mathcal E_v(\nu).
	\end{align*}
	Together with $\|Y_T(\nu)\|_2^2\le C\mathcal E_T(\nu)$, these estimates establish both uniform bounds. For $t_*=T-h$, $h=L^{-4}$, $\eta=U_{t_*}^\rho-a$ and $Q_\rho=\tfrac12B_h(\eta,\eta)+E_\rho$, Proposition~\ref{prop:HFexpansion} gives $\mathscr X_\rho(\nu)=\sqrt L D_{\rho,h}(\nu)+\sqrt L(A_h\eta)(\nu)+\sqrt L\{Q_\rho(\nu)-\E Q_\rho(\nu)\}$. Writing $|\nu|_{\rm TV}=|\nu|(\mathbb R^d)$ and $e_L=((1+\log L)/L)^{1/2}$, we obtain $\|\sqrt L D_{\rho,h}(\nu)\|_2^2\le C\mathcal E_h(\nu)$ and $\|\sqrt L\{Q_\rho(\nu)-\E Q_\rho(\nu)\}\|_2\le2\sqrt L|\nu|_{\rm TV}\sup_x\|Q_\rho(x)\|_2\le C\sqrt L e_L^2|\nu|_{\rm TV}=C(1+\log L)L^{-1/2}|\nu|_{\rm TV}\to0$. For the linear response, define $k_h(z)=\int_{\mathbb R^d}\alpha_h(z-x)\,\nu(dx)$. By Lemma~\ref{lem:HFmass}, $|\alpha_h(w)|\le2\|f'\|_\infty G_h(w)$, $c_h=\int_{\mathbb R^d}\alpha_h(w)\,dw=F_{f,\rho,h}'(a)\to b_f$ and $|k_h(z)|\le2\|f'\|_\infty P_h|\nu|(z)$. Consequently, $|k_h|_1\le2\|f'\|_\infty|\nu|_{\rm TV}$, $|k_h|_\infty\le2\|f'\|_\infty(2\pi h)^{-d/2}|\nu|_{\rm TV}$ and $k_h\in L^1(\mathbb R^d)\cap L^\infty(\mathbb R^d)$ for every $h>0$. Since $\sup_x\|\eta(x)\|_2\le C$, $\int_{\mathbb R^d}\int_{\mathbb R^d}|\alpha_h(z-x)|\|\eta(z)\|_2\,dz\,|\nu|(dx)\le C|\nu|_{\rm TV}<\infty$, and Fubini's theorem yields $(A_h\eta)(\nu)=\int_{\mathbb R^d}\int_{\mathbb R^d}\alpha_h(z-x)\eta(z)\,dz\,\nu(dx)=\int_{\mathbb R^d}k_h(z)\eta(z)\,dz=\eta(k_h)$ in $L^2(\P)$. For $0\le s<t_*$, let $M_s^\rho=\sigma(U_s^\rho)$, $m_{\rho,s}=\E M_s^\rho(0)$, $g_{\rho,s}=P_{t_*-s}k_h$ and $\Psi_{\rho,s}=P_\rho(M_s^\rho g_{\rho,s})$. The mild formulation and $W^\rho=P_\rho W$ give $\sqrt L\eta(k_h)=\int_0^{t_*}\int_{\mathbb R^d}\Psi_{\rho,s}(z)\,W(ds,dz)$. By positivity of $P_s$ and the semigroup property, $|g_{\rho,s}|\le CP_{t_*-s}P_h|\nu|=CP_{T-s}|\nu|$ and $|\Psi_{\rho,s}|\le C\|\sigma\|_\infty P_{T-s+\rho}|\nu|$. For $0<h<v\le T$, the Fourier multiplier identity $\widehat{P_\rho g}(\zeta)=e^{-\rho|\zeta|^2/2}\widehat g(\zeta)$ implies $\|P_\rho g\|_R^2=a_d(2\pi)^{-d}\int_{\mathbb R^d}e^{-\rho|\zeta|^2}|\widehat g(\zeta)|^2|\zeta|^{2-d}\,d\zeta\le\|g\|_R^2$. Therefore,
	\begin{align*}
		\int_{T-v}^{t_*}\E\|\Psi_{\rho,s}\|_R^2\,ds
		&\le C\int_{T-v}^{t_*}
		\mathfrak r(P_{T-s+\rho}|\nu|,P_{T-s+\rho}|\nu|)\,ds\\
		&=C\int_h^v\|P_\rho P_r|\nu|\|_R^2\,dr\\
		&\le C\int_0^v\mathfrak r(P_r|\nu|,P_r|\nu|)\,dr
		\le C\mathcal E_v(\nu),\\
		\int_{T-v}^T\|b_f\bar\sigma P_{T-s}\nu\|_R^2\,ds
		&\le C\int_0^v\mathfrak r(P_r|\nu|,P_r|\nu|)\,dr
		\le C\mathcal E_v(\nu).
	\end{align*}
	For $0\le s\le T-v$ and $h<v/2$, $t_*-s\ge v/2$ and $T-s\ge v$, implying $\sup_{0\le s\le T-v}(|g_{\rho,s}|_1+|g_{\rho,s}|_\infty)\le C[1+(2\pi v)^{-d/2}]|\nu|_{\rm TV}\le C_v|\nu|_{\rm TV}$. Hence $\sup_{0\le s\le T-v}\mathcal M(g_{\rho,s})\le C_v|\nu|_{\rm TV}^2$, and Proposition~\ref{prop:HFprojection} yields $\int_0^{T-v}\E\|P_\rho((M_s^\rho-m_{\rho,s})g_{\rho,s})\|_R^2\,ds\le CL^{-1}\int_0^{T-v}\mathcal M(g_{\rho,s})\,ds\le C_{v,\nu}/L$. For $u=t_*-s\ge v/2$, the identities $g_{\rho,s}=G_u*\alpha_h*\nu$, $P_{T-s}\nu=G_{u+h}*\nu$ and $\partial_rG_r=\tfrac12\Delta G_r$ imply
	\begin{align*}
		|g_{\rho,s}-c_hP_{T-s}\nu|_1
		&\le|\nu|_{\rm TV}\int_{\mathbb R^d}|\alpha_h(w)|
		|G_u(\cdot-w)-G_{u+h}|_1\,dw\\
		&\le|\nu|_{\rm TV}\int_{\mathbb R^d}|\alpha_h(w)|
		\left\{|G_u(\cdot-w)-G_u|_1+|G_u-G_{u+h}|_1\right\}dw\\
		&\le|\nu|_{\rm TV}\int_{\mathbb R^d}|\alpha_h(w)|
		\left\{|w|\,|\nabla G_u|_1+
		\frac12\int_u^{u+h}|\Delta G_r|_1\,dr\right\}dw\\
		&\le C|\nu|_{\rm TV}\left\{
		u^{-1/2}\int_{\mathbb R^d}|w||\alpha_h(w)|\,dw
		+|\alpha_h|_1\log(1+h/u)\right\}\\
		&\le C_v(\sqrt h+h)|\nu|_{\rm TV}.
	\end{align*}
	Here $|\nabla G_u|_1=u^{-1/2}|\nabla G_1|_1$, $|\Delta G_r|_1=r^{-1}|\Delta G_1|_1$, $|\alpha_h|_1\le2\|f'\|_\infty$ and $\int_{\mathbb R^d}|w||\alpha_h(w)|\,dw\le2\|f'\|_\infty\sqrt h\int_{\mathbb R^d}|w|G_1(w)\,dw\le C\sqrt h$. Similarly, $|(P_\rho-I)P_{T-s}\nu|_1\le\tfrac12|\nu|_{\rm TV}\int_{T-s}^{T-s+\rho}|\Delta G_r|_1\,dr\le C|\nu|_{\rm TV}\log(1+\rho/(T-s))\le C_v\rho|\nu|_{\rm TV}$. Define $q_{\rho,s}=P_\rho g_{\rho,s}-b_fP_{T-s}\nu$. The decomposition $q_{\rho,s}=P_\rho(g_{\rho,s}-c_hP_{T-s}\nu)+c_h(P_\rho-I)P_{T-s}\nu+(c_h-b_f)P_{T-s}\nu$ gives $\sup_{0\le s\le T-v}|q_{\rho,s}|_1\le C_v|\nu|_{\rm TV}(\sqrt h+h+\rho+|c_h-b_f|)\to0$ and $\sup_{0\le s\le T-v}|q_{\rho,s}|_\infty\le C_v|\nu|_{\rm TV}$. Consequently, $$\sup_{0\le s\le T-v}\|q_{\rho,s}\|_R^2\le C\sup_{0\le s\le T-v}\mathcal M(q_{\rho,s})\le C_{v,\nu}(\sqrt h+h+\rho+|c_h-b_f|)\to0.$$ Furthermore, $\Delta_\rho^2=\int_0^T|m_{\rho,s}-\bar\sigma|^2\,ds\to0$ and $\sup_{0\le s\le T-v}\|P_\rho g_{\rho,s}\|_R^2\le C_{v,\nu}$ imply $\int_0^{T-v}|m_{\rho,s}-\bar\sigma|^2\|P_\rho g_{\rho,s}\|_R^2\,ds\le C_{v,\nu}\Delta_\rho^2$. Writing $\Psi_{\rho,s}-b_f\bar\sigma P_{T-s}\nu=P_\rho((M_s^\rho-m_{\rho,s})g_{\rho,s})+(m_{\rho,s}-\bar\sigma)P_\rho g_{\rho,s}+\bar\sigma q_{\rho,s}$, the stochastic isometry yields
	\begin{align*}
		\left\|\int_0^{T-v}\int_{\mathbb R^d}
		\{\Psi_{\rho,s}(z)-b_f\bar\sigma P_{T-s}\nu(z)\}\,W(ds,dz)\right\|_2^2
		&=\int_0^{T-v}\E\|\Psi_{\rho,s}-b_f\bar\sigma P_{T-s}\nu\|_R^2\,ds\\
		&\hspace{1em}\le C_{v,\nu}
		\left(L^{-1}+\Delta_\rho^2+\sqrt h+h+\rho+|c_h-b_f|\right)
		\longrightarrow0.
	\end{align*}
	Combining the estimates over $[0,T-v]$, $[T-v,t_*]$ and $[t_*,T]$ gives $\limsup_{\rho\downarrow0}\|\sqrt L\eta(k_h)-b_fY_T(\nu)\|_2^2\le C\mathcal E_v(\nu)$. Accordingly, $\|\mathscr X_\rho(\nu)-b_fY_T(\nu)\|_2^2\le C\mathcal E_h(\nu)+CL e_L^4|\nu|_{\rm TV}^2+3\|\sqrt L\eta(k_h)-b_fY_T(\nu)\|_2^2$. Since $Le_L^4=(1+\log L)^2/L\to0$ and $\mathcal E_T(\nu)<\infty$ implies $(|\nu|\otimes|\nu|)(\{(x,y):x=y\})=0$, the inequalities $0\le\log(1+v/|x-y|^2)\le\log(1+T/|x-y|^2)$ for $0<v\le T$ yield $\lim_{v\downarrow0}\mathcal E_v(\nu)=0$ by dominated convergence. Therefore, $\limsup_{\rho\downarrow0}\|\mathscr X_\rho(\nu)-b_fY_T(\nu)\|_2^2\le C\lim_{v\downarrow0}\mathcal E_v(\nu)=0$, establishing $\mathscr X_\rho(\nu)\xrightarrow{L^2(\P)}b_fY_T(\nu)$.
\end{proof}

\begin{example}
Let $e_1=(1,0,\ldots,0)$ and $\nu(g)=\int_0^1 w(u)g(ue_1)\,du$ for a bounded Borel function $w$. The case $w(u)=\ind_{[0,1/2]}(u)-\ind_{(1/2,1]}(u)$ compares two adjacent segments. The energy satisfies
$\mathcal E_v(\nu)\le2\|w\|_\infty^2\int_0^1(1-r)\log(1+v/r^2)\,dr\le2\pi\|w\|_\infty^2\sqrt v$,
since $\int_0^\infty\log(1+r^{-2})\,dr=\pi$ by integration by parts.
For $w\ne0$ in $L^1([0,1])$, the observation is singular with respect to $d$-dimensional volume. Its projection error from the last interval of length $v$ has norm $O(v^{1/4})$ on the scale $\sqrt L$. More generally, $|\nu|(B(x,r))\le C r^\alpha$ for $0<r\le1$ and $\alpha>0$ implies
$\int_{|x-y|\le1}|\log|x-y||\,|\nu|(dy)\le\int_0^1 C r^{\alpha-1}\,dr=C/\alpha$.
Every finite measure with this uniform growth bound satisfies the criterion. At the opposite endpoint a single atom of nonzero mass makes $\mathcal E_T(\nu)$ infinite, in agreement with the distinct scaling of point observations.
\end{example}

\noindent For $\beta>0$ equip the Sobolev space $H^{-\beta}(\mathbb R^d)$ with the norm
$\|v\|_{H^{-\beta}}^2=(2\pi)^{-d}\int(1+|\zeta|^2)^{-\beta}|\widehat v(\zeta)|^2\,d\zeta$.
For $v\in L^2$ the identity
$\|v\|_{H^{-\beta}}^2=\Gamma(\beta)^{-1}\int_0^\infty u^{\beta-1}e^{-u}|P_u v|_2^2\,du$
follows by integrating $e^{-u|\zeta|^2}$ against the gamma density. It extends by density to $H^{-\beta}$. If $\chi$ is bounded, Borel and compactly supported, the notation $\chi Y_T$ means the linear map $g\mapsto Y_T(\chi g)$ on smooth tests. This convention permits indicators as spatial restrictions without an assumption that they act by bounded multiplication on the whole Sobolev space.

\begin{proposition}\label{prop:HFdistribution}
For every $\beta>0$ and every bounded compactly supported $\chi$,
$\chi Y_T$ has an $H^{-\beta}(\mathbb R^d)$-valued realization and
$\E\|\chi\mathscr X_\rho-b_f\chi Y_T\|_{H^{-\beta}}^2\to0$.
For $|\chi|_2>0$ and $F_{f^2}(a)-F_f(a)^2>0$, the family $\chi\mathscr X_\rho$ is not tight in $L^2(\mathbb R^d)$. In fact,
$L^{-1}|\chi\mathscr X_\rho|_2^2\to |\chi|_2^2\{F_{f^2}(a)-F_f(a)^2\}$ in $L^2(\P)$.
\end{proposition}

\begin{proof}
	For $u>0$, $z\in\mathbb R^d$ and $\chi\in L^\infty(\mathbb R^d)$ with compact support, define $q_{u,z}(x)=G_u(z-x)\chi(x)$, $J_T(b)=\log(1+2T/|b|^2)$ and $\mathfrak J_T(g)=\iint_{\mathbb R^{2d}}|g(x)g(y)|J_T(x-y)\,dx\,dy$. Since $|q_{u,z}|_1\le|\chi|_\infty$ and $|q_{u,z}|_\infty\le(2\pi u)^{-d/2}|\chi|_\infty$, we have $q_{u,z}\in L^1(\mathbb R^d)\cap L^\infty(\mathbb R^d)$ for every $(u,z)\in(0,\infty)\times\mathbb R^d$. By Lemma~\ref{lem:HFmall} and the deterministic covariance representation of $Y_T$, $\sup_{\rho\text{ small}}\|\mathscr X_\rho(q_{u,z})\|_2^2+\|Y_T(q_{u,z})\|_2^2\le C\mathfrak J_T(q_{u,z})$. Joint measurability of $(u,z,\omega)\mapsto\mathscr X_\rho(q_{u,z})(\omega)$ follows from the measurable representative of $\mathscr X_\rho$ and Fubini's theorem. For $(u_n,z_n)\to(u,z)$ with $u>0$, continuity of Gaussian translations and dilations gives $|q_{u_n,z_n}-q_{u,z}|_1+|q_{u_n,z_n}-q_{u,z}|_\infty\to0$, whence $\|Y_T(q_{u_n,z_n})-Y_T(q_{u,z})\|_2^2\le C\mathcal M(q_{u_n,z_n}-q_{u,z})\to0$. The stochastic isometry consequently provides a jointly measurable representative of $(u,z)\mapsto Y_T(q_{u,z})$. Using $\int_{\mathbb R^d}G_u(z-x)G_u(z-y)\,dz=G_{2u}(x-y)$, Tonelli's theorem and the change of variables $b=x-y$, we obtain
	\begin{align*}
		\int_{\mathbb R^d}\mathfrak J_T(q_{u,z})\,dz
		&=\iint_{\mathbb R^{2d}}|\chi(x)\chi(y)|
		G_{2u}(x-y)J_T(x-y)\,dx\,dy\\
		&=\int_{\mathbb R^d}G_{2u}(b)J_T(b)
		\int_{\mathbb R^d}|\chi(x)\chi(x-b)|\,dx\,db\\
		&\le|\chi|_2^2\int_{\mathbb R^d}G_{2u}(b)J_T(b)\,db\\
		&=|\chi|_2^2\int_{\mathbb R^d}G_1(b)
		\log\left(1+\frac{T}{u|b|^2}\right)\,db\\
		&\le|\chi|_2^2\left\{\log(1+T/u)
		+\int_{\mathbb R^d}G_1(b)\log(1+|b|^{-2})\,db\right\},
	\end{align*}
	where $\int_{\mathbb R^d}|\chi(x)\chi(x-b)|\,dx\le|\chi|_2|\chi(\cdot-b)|_2=|\chi|_2^2$ and $1+T/(u|b|^2)\le(1+T/u)(1+|b|^{-2})$. For $d\ge1$, radial integration gives $\int_{|b|\le1}G_1(b)\log(1+|b|^{-2})\,db\le C_d\int_0^1r^{d-1}(1+|\log r|)\,dr=C_d(d^{-1}+d^{-2})<\infty$, while $\int_{|b|>1}G_1(b)\log(1+|b|^{-2})\,db\le\log2$. Let $\Lambda_T(u)=1+\log(1+T/u)$ and $\omega_\beta(u)=u^{\beta-1}e^{-u}/\Gamma(\beta)$ for $\beta>0$. Since $\int_0^1u^{\beta-1}|\log u|\,du=\beta^{-2}$ and $\sup_{u\ge1}\Lambda_T(u)\le1+\log(1+T)$, we have $\int_0^\infty\omega_\beta(u)\Lambda_T(u)\,du<\infty$ and $\int_0^\infty\omega_\beta(u)\int_{\mathbb R^d}\mathfrak J_T(q_{u,z})\,dz\,du\le C_{\beta,T}|\chi|_2^2$. To construct the limiting random distribution, define $Y^{\chi,\epsilon}(z)=Y_T(q_{\epsilon,z})$ for $\epsilon>0$. The preceding estimate yields $\E|Y^{\chi,\epsilon}|_2^2=\int_{\mathbb R^d}\E|Y_T(q_{\epsilon,z})|^2\,dz\le C|\chi|_2^2\Lambda_T(\epsilon)<\infty$, implying $Y^{\chi,\epsilon}\in L^2(\Omega\times\mathbb R^d)$. For every $u>0$, Cauchy-Schwarz inequality gives $\int_{\mathbb R^d}G_u(z-w)\|Y_T(q_{\epsilon,w})\|_2\,dw\le|G_u|_2(\E|Y^{\chi,\epsilon}|_2^2)^{1/2}<\infty$. Moreover, $\int_{\mathbb R^d}G_u(z-w)q_{\epsilon,w}(x)\,dw=\chi(x)\int_{\mathbb R^d}G_u(z-w)G_\epsilon(w-x)\,dw=G_{u+\epsilon}(z-x)\chi(x)=q_{u+\epsilon,z}(x)$. Continuity and linearity of the isometry from the deterministic noise space into $L^2(\P)$ permit interchange with the Bochner integral, yielding $P_uY^{\chi,\epsilon}(z)=\int_{\mathbb R^d}G_u(z-w)Y_T(q_{\epsilon,w})\,dw=Y_T(q_{u+\epsilon,z})$ in $L^2(\P)$. For $D_{u,\epsilon}=G_{u+\epsilon}-G_u$, let $\mathcal D_\epsilon(u)=\int_{\mathbb R^d}\E|Y_T(q_{u+\epsilon,z})-Y_T(q_{u,z})|^2\,dz$. Since $q_{u+\epsilon,z}(x)-q_{u,z}(x)=D_{u,\epsilon}(z-x)\chi(x)$, the covariance estimate and Cauchy--Schwarz yield
	\begin{align*}
		\mathcal D_\epsilon(u)
		&\le C\iint_{\mathbb R^{2d}}|\chi(x)\chi(y)|J_T(x-y)\\
		&\hspace{1em}\cdot\int_{\mathbb R^d}
		|D_{u,\epsilon}(z-x)D_{u,\epsilon}(z-y)|\,dz\,dx\,dy\\
		&\le C|D_{u,\epsilon}|_2^2
		\iint_{\mathbb R^{2d}}|\chi(x)\chi(y)|J_T(x-y)\,dx\,dy\\
		&=C|D_{u,\epsilon}|_2^2\mathfrak J_T(\chi).
	\end{align*}
	For $\supp\chi\subseteq B(0,R_0)$, $\mathfrak J_T(\chi)\le|\chi|_1|\chi|_\infty\int_{|b|\le2R_0}J_T(b)\,db<\infty$ by local integrability of $J_T$. Furthermore, Plancherel's identity gives $|D_{u,\epsilon}|_2^2=(2\pi)^{-d}\int_{\mathbb R^d}e^{-u|\zeta|^2}|e^{-\epsilon|\zeta|^2/2}-1|^2\,d\zeta\to0$ for every $u>0$. Hence $\mathcal D_\epsilon(u)\to0$ as $\epsilon\downarrow0$, while $\mathcal D_\epsilon(u)\le C|\chi|_2^2\{\Lambda_T(u+\epsilon)+\Lambda_T(u)\}\le2C|\chi|_2^2\Lambda_T(u)$. For $\epsilon,\epsilon'>0$, the gamma representation of the negative Sobolev norm gives
	\begin{align*}
		\E\|Y^{\chi,\epsilon}-Y^{\chi,\epsilon'}\|_{H^{-\beta}}^2
		&=\int_0^\infty\omega_\beta(u)
		\E|P_uY^{\chi,\epsilon}-P_uY^{\chi,\epsilon'}|_2^2\,du\\
		&=\int_0^\infty\omega_\beta(u)\int_{\mathbb R^d}
		\E|Y_T(q_{u+\epsilon,z})-Y_T(q_{u+\epsilon',z})|^2\,dz\,du\\
		&\le2\int_0^\infty\omega_\beta(u)
		\{\mathcal D_\epsilon(u)+\mathcal D_{\epsilon'}(u)\}\,du
		\longrightarrow0
	\end{align*}
	as $\epsilon,\epsilon'\downarrow0$ by dominated convergence. Completeness of $L^2(\Omega,H^{-\beta}(\mathbb R^d))$ yields a random element $V$ satisfying $\E\|Y^{\chi,\epsilon}-V\|_{H^{-\beta}}^2\to0$ and $\E\|V\|_{H^{-\beta}}^2\le C_{\beta,T}|\chi|_2^2$. For $g\in C_c^\infty(\mathbb R^d)$, stochastic Fubini implies $\langle Y^{\chi,\epsilon},g\rangle=\int_{\mathbb R^d}g(z)Y_T(q_{\epsilon,z})\,dz=Y_T(\chi P_\epsilon g)$. Since $|P_\epsilon g-g|_\infty\to0$, $\mathcal M(\chi(P_\epsilon g-g))\le|\chi|_1(|\chi|_1+|\chi|_\infty)|P_\epsilon g-g|_\infty^2\to0$, whence $\|Y_T(\chi P_\epsilon g)-Y_T(\chi g)\|_2^2\le C\mathcal M(\chi(P_\epsilon g-g))\to0$. On the other hand, Sobolev duality gives $\|\langle Y^{\chi,\epsilon}-V,g\rangle\|_2^2\le\|g\|_{H^\beta}^2\E\|Y^{\chi,\epsilon}-V\|_{H^{-\beta}}^2\to0$, implying $\langle V,g\rangle=Y_T(\chi g)$ in $L^2(\P)$ for every $g\in C_c^\infty(\mathbb R^d)$. Hence $V$ is an $H^{-\beta}(\mathbb R^d)$-valued realization of $\chi Y_T$. For $u>0$, define $C_{\beta,u}=\sup_{\zeta\in\mathbb R^d}e^{-u|\zeta|^2/2}(1+|\zeta|^2)^{\beta/2}<\infty$. The Fourier multiplier representation of $P_u$ gives $|P_uv|_2^2=(2\pi)^{-d}\int_{\mathbb R^d}e^{-u|\zeta|^2}|\widehat v(\zeta)|^2\,d\zeta\le C_{\beta,u}^2\|v\|_{H^{-\beta}}^2$ for $v\in H^{-\beta}(\mathbb R^d)$. Therefore, $\E|P_uY^{\chi,\epsilon}-P_uV|_2^2\le C_{\beta,u}^2\E\|Y^{\chi,\epsilon}-V\|_{H^{-\beta}}^2\to0$, and $\mathcal D_\epsilon(u)\to0$ yields $P_uV(z)=Y_T(q_{u,z})$ in $L^2(\Omega\times\mathbb R^d)$. For the prelimit field, $P_u(\chi\mathscr X_\rho)(z)=\int_{\mathbb R^d}G_u(z-x)\chi(x)\mathscr X_\rho(x)\,dx=\mathscr X_\rho(q_{u,z})$. By Theorem~\ref{thm:ew}, $\|\mathscr X_\rho(q_{u,z})-b_fY_T(q_{u,z})\|_2^2\to0$ for every $(u,z)\in(0,\infty)\times\mathbb R^d$. Moreover, $\|\mathscr X_\rho(q_{u,z})-b_fY_T(q_{u,z})\|_2^2\le2\|\mathscr X_\rho(q_{u,z})\|_2^2+2b_f^2\|Y_T(q_{u,z})\|_2^2\le C\mathfrak J_T(q_{u,z})$, with $\int_{\mathbb R^d}\mathfrak J_T(q_{u,z})\,dz\le C|\chi|_2^2\Lambda_T(u)$. Two applications of dominated convergence, first with respect to $dz$ and subsequently with respect to $\omega_\beta(u)\,du$, yield
	\begin{align*}
		\E\|\chi\mathscr X_\rho-b_f\chi Y_T\|_{H^{-\beta}}^2
		&=\int_0^\infty\omega_\beta(u)
		\E|P_u(\chi\mathscr X_\rho)-b_fP_uV|_2^2\,du\\
		&=\frac1{\Gamma(\beta)}
		\int_0^\infty u^{\beta-1}e^{-u}\int_{\mathbb R^d}
		\|\mathscr X_\rho(q_{u,z})-b_fY_T(q_{u,z})\|_2^2\,dz\,du
		\longrightarrow0.
	\end{align*}
	For $\beta=0$, write $m_\rho=\E f(U_T^\rho(0))=F_{f,\rho,T}(a)$, $g_{m_\rho}(x)=(f(x)-m_\rho)^2$ and $\mathcal Q_\rho=L^{-1}|\chi\mathscr X_\rho|_2^2=\int_{\mathbb R^d}|\chi(x)|^2g_{m_\rho}(U_T^\rho(x))\,dx$. Since $|m_\rho|\le\|f\|_\infty$, $\|g_{m_\rho}\|_\infty\le4\|f\|_\infty^2$ and $\|g_{m_\rho}'\|_\infty=2\|(f-m_\rho)f'\|_\infty\le4\|f\|_\infty\|f'\|_\infty$, spatial stationarity, the one-point convergence and Lemma~\ref{lem:HFmall} give
	\begin{align*}
		\E\mathcal Q_\rho
		&=\int_{\mathbb R^d}|\chi(x)|^2
		\E[(f(U_T^\rho(x))-m_\rho)^2]\,dx\\
		&=|\chi|_2^2\{F_{f^2,\rho,T}(a)-F_{f,\rho,T}(a)^2\}\\
		&\longrightarrow|\chi|_2^2\{F_{f^2}(a)-F_f(a)^2\}
		=:\mathcal Q_*,\\
		\operatorname{Var}(\mathcal Q_\rho)
		&=\iint_{\mathbb R^{2d}}|\chi(x)\chi(y)|^2
		\operatorname{Cov}\big(g_{m_\rho}(U_T^\rho(x)),
		g_{m_\rho}(U_T^\rho(y))\big)\,dx\,dy\\
		&\le\frac{C}{L}\iint_{\mathbb R^{2d}}
		|\chi(x)\chi(y)|^2J_T(x-y)\,dx\,dy\\
		&=\frac{C}{L}\mathfrak J_T(|\chi|^2)\longrightarrow0.
	\end{align*}
	Consequently, $\E|\mathcal Q_\rho-\mathcal Q_*|^2=\operatorname{Var}(\mathcal Q_\rho)+|\E\mathcal Q_\rho-\mathcal Q_*|^2\to0$, establishing $L^{-1}|\chi\mathscr X_\rho|_2^2\xrightarrow{L^2(\P)}|\chi|_2^2\{F_{f^2}(a)-F_f(a)^2\}$. For $|\chi|_2>0$ and $F_{f^2}(a)-F_f(a)^2>0$, we have $\mathcal Q_*>0$. Given $M>0$, choose $L>2M^2/\mathcal Q_*$. Then $\P(|\chi\mathscr X_\rho|_2\le M)=\P(\mathcal Q_\rho\le M^2/L)\le\P(|\mathcal Q_\rho-\mathcal Q_*|\ge\mathcal Q_*/2)\le4\mathcal Q_*^{-2}\E|\mathcal Q_\rho-\mathcal Q_*|^2\to0$. For every compact set $\mathcal K\subset L^2(\mathbb R^d)$, $M_{\mathcal K}=\sup_{g\in\mathcal K}|g|_2<\infty$, implying $\P(\chi\mathscr X_\rho\in\mathcal K)\le\P(|\chi\mathscr X_\rho|_2\le M_{\mathcal K})\to0$. Hence $(\chi\mathscr X_\rho)_{\rho>0}$ fails to be tight in $L^2(\mathbb R^d)$.
\end{proof}

\subsection{A quadratic observable of the limiting field}

For $s<T$ let $Z_s(x)=\bar\sigma\int_0^s\int G_{T-r}(x-z)W(dr,dz)$, where $\bar\sigma=F_\sigma(a)$. The index $s$ records the portion of the noise revealed to the observer. The heat kernel in $Z_s$ always propagates to $T$. In the notation $Y_s$ for the additive heat field, $Z_s=P_{T-s}Y_s$. Write $C_{T,\epsilon}(x)=\bar\sigma^2\int_0^T(P_{2r+\epsilon}R)(x)\,dr$ and $C_T=C_{T,0}$ off the origin. At $\epsilon>0$ the value $C_{T,2\epsilon}(0)=\bar\sigma^2\log(1+T/\epsilon)/(2(d-2))$ already precludes multiplication by taking pointwise limits when $\bar\sigma\ne0$. Spatial pairing permits a subtraction before taking the limit. The same subtraction will appear for products of two copies of the solution evaluated at distinct spatial displacements.

\begin{lemma}\label{lem:HSchaos}
For bounded, compactly supported $\phi,\psi$, the random variable ${:}Y_T^2{:}(\phi)$ exists in $L^2$, belongs to the second homogeneous Gaussian chaos of $W$ and satisfies
\begin{align*}
 {:}Y_T^2{:}(\phi)
 &=\lim_{\epsilon\downarrow0}\int\phi(x)\mathfrak c\big[(P_\epsilon Y_T)(x)^2\big]\,dx
 =2\bar\sigma\int_0^T\int P_{T-s}(\phi Z_s)(z)\,W(ds,dz),\\
 \E\big[{:}Y_T^2{:}(\phi)\,{{:}Y_T^2{:}(\psi)}\big]
 &=2\iint\phi(x)\psi(y)C_T(x-y)^2\,dx\,dy .
\end{align*}
Replacing $P_\epsilon Y_T$ by $Z_{T-\epsilon}$ in the limit gives the same random variable.
\end{lemma}
\begin{proof}
For $r>0$ and $b\ne0$ Lemma~\ref{lem:HFmall} gives $P_rR(b)\le C_d/(r+|b|^2)$. Consequently $\sup_{\epsilon\ge0}|C_{T,\epsilon}(b)|\le C\int_0^T(r+|b|^2)^{-1}\,dr=C\log(1+T/|b|^2)$. Denote by $Z^{\epsilon}_s(x)$ the stochastic convolution with integrand $\bar\sigma G_{T-r+\epsilon}(x-\cdot)\ind_{\{r<s\}}$ and by $C_{s,t}^{\epsilon,\delta}(b)$ its covariance with $Z_t^\delta(x-b)$. The isometry gives $C_{s,t}^{\epsilon,\delta}(b)=\bar\sigma^2\int_0^{s\wedge t}P_{2(T-r)+\epsilon+\delta}R(b)\,dr$, so $C_{s,t}^{\epsilon,\delta}(b)\to C_T(b)$ as $(s,t,\epsilon,\delta)\to(T,T,0,0)$ for $b\ne0$. For real centered jointly Gaussian $(A,B)$, differentiation of $\E e^{uA+vB}=\exp\{(u^2\E A^2+2uv\E AB+v^2\E B^2)/2\}$ yields $\E[\mathfrak c(A^2)\mathfrak c(B^2)]=2(\E AB)^2$. For $s<T$ or $\epsilon>0$, define $Q_s^\epsilon(\phi)=\int\phi(x)\mathfrak c[Z_s^\epsilon(x)^2]\,dx$. For two such indices,
\begin{align*}
 \E[Q_s^\epsilon(\phi)Q_t^\delta(\psi)]
 &=2\iint\phi(x)\psi(y)\big(C_{s,t}^{\epsilon,\delta}(x-y)\big)^2\,dx\,dy,\\
 \int |\phi(x)|\int |\psi(x-b)|\log^2(1+T/|b|^2)\,db\,dx
 &\le C_T'|\phi|_1\left(|\psi|_1+
 |\psi|_\infty\int_0^1 r^{d-1}(1+|\log r|^2)\,dr\right)<\infty .
\end{align*}
The three terms in $\|Q_s^\epsilon(\phi)-Q_t^\delta(\phi)\|_2^2$ converge to the same covariance with coefficients $1,-2,1$. To locate the limit in the chaos decomposition, let $g_{s,x}^\epsilon(r,y)=\bar\sigma\ind_{\{r<s\}}G_{T-r+\epsilon}(x-y)$ and use the Hilbert space $\mathcal H=L^2([0,T],\mathcal H_R)$. For $s<T$ or $\epsilon>0$ the kernel $K^\epsilon_{s,\phi}=\int\phi(x)(g_{s,x}^\epsilon)^{\otimes2}\,dx$ belongs to $\mathcal H^{\otimes2}$ since $|\phi|_1\sup_x\|g^\epsilon_{s,x}\|_{\mathcal H}^2<\infty$. The map $g^{\otimes2}\mapsto W(g)^2-\|g\|_{\mathcal H}^2$ extends linearly from finite sums to the symmetric tensor square, with squared norm multiplied by two by the Gaussian pairing identity. The image of $K^\epsilon_{s,\phi}$ is $Q_s^\epsilon(\phi)$ by integration of this bounded linear operator. The limiting kernels are Cauchy in the tensor norm and the common image belongs to the second homogeneous chaos. The mixed covariance follows by polarization. For $0<b<T$ and $0\le s\le b$, $dZ_s(x)=\bar\sigma\int G_{T-s}(x-z)W(ds,dz)$ and $d\langle Z(x)\rangle_s=\bar\sigma^2(2(d-2)(T-s))^{-1}\,ds$. The product rule gives $Q_b^0(\phi)=2\bar\sigma\int_0^b\int P_{T-s}(\phi Z_s)(z)\,W(ds,dz)$. To verify the exchange of integration use $\mathfrak r(P_u|g|,P_u|g|)\le C_d\mathcal M(g)$ for $u\ge0$ from Proposition~\ref{prop:HFprojection}. For $s<b$ the single-point stochastic integrands have $L^2$ norm bounded after time integration by $C_b|\phi(x)|$, which is integrable over $x$. For $b\uparrow T$ the integrated integrand satisfies
\begin{align*}
 \E\mathfrak r\big(P_{T-s}(\phi Z_s),P_{T-s}(\phi Z_s)\big)
 &\le \sup_x\E|Z_s(x)|^2\,
 \mathfrak r(P_{T-s}|\phi|,P_{T-s}|\phi|)\\
 &\le C\mathcal M(\phi)\log\!\left(\frac{T}{T-s}\right),\\
 \int_b^T\log\!\left(\frac{T}{T-s}\right)ds
 &=(T-b)\left(1+\log\!\left(\frac{T}{T-b}\right)\right).
\end{align*}
\end{proof}

\noindent The approximation of this integral by the original solution involves two different uses of spatial averaging. At $s<T$, averaging acts directly on $\sigma(U_s^\rho)$, even in the presence of the factor $Z_s$. At $s$ close to $T$ the rescaled pointwise variance may be large. Integrating first over spatial positions leaves a logarithm integrable in $s$. The following two estimates separate these operations.

\begin{lemma}\label{lem:HSrandom}
Let $s\in(0,T)$, $u_\rho\to u>0$ and $M^\rho_s(z)=\sigma(U^\rho_s(z))$. For a jointly measurable field $B(x)$ on the same probability space with $\sup_x\|B(x)\|_2<\infty$, set $g_\rho=P_{u_\rho}(\phi B)$ and $g=P_u(\phi B)$. With $\|k\|_R^2=\mathfrak r(k,k)$,
\begin{align*}
 \E\big\|P_\rho(M^\rho_s g_\rho)-\bar\sigma g\big\|_R^2&\longrightarrow0,\\
 \E\big\|P_\rho\big(M^\rho_s P_{u_\rho}(\phi B)\big)\big\|_R^2
 &\le C\mathcal M(\phi)\sup_x\|B(x)\|_2^2 .
\end{align*}
The second bound also holds for $u_\rho\ge0$ and for $B$ depending on $\rho$.
\end{lemma}
\begin{proof}
For a jointly measurable $k(\omega,z)$ let $k^\sharp(z)=(\E|k(z)|^2)^{1/2}$. The spatial norms of this deterministic function can be used even for products correlated with $M_s^\rho$. Indeed, the isometric embedding of $\mathcal H_\rho$ and Cauchy--Schwarz give
\begin{align*}
 \E\|P_\rho(M_s^\rho k)\|_R^2
 &\le \iint R_\rho(z-z')\,\|M_s^\rho(z)k(z)\|_2\,\|M_s^\rho(z')k(z')\|_2\,dz\,dz'\\
 &\le \|\sigma\|_\infty^2\mathfrak r(P_\rho k^\sharp,P_\rho k^\sharp)
 \le C\mathcal M(k^\sharp).
\end{align*}
If $k=P_v(\phi B)$, then $k^\sharp\le P_v(|\phi| B^\sharp)$ and $\mathcal M(k^\sharp)\le\mathcal M(\phi)\sup_x\E|B(x)|^2$. This proves the uniform estimate. When $v=u_\rho\to u>0$, the same argument gives $(g_\rho-g)^\sharp\le (|G_{u_\rho}-G_u|*|\phi|)\sup_x\|B(x)\|_2$. Its $L^1$ and $L^\infty$ norms converge to zero by $|G_{u_\rho}-G_u|_1\to0$. For deterministic $k\in L^1\cap L^\infty$, let $m_{\rho,s}=\E M_s^\rho(0)$, which tends to $\bar\sigma$ by the pointwise limit of \cite{DHL}. Proposition~\ref{prop:HFprojection} gives the following estimate, with the error at time $s$ retained.
\begin{align*}
 \big(\E\|P_\rho(M_s^\rho k)-\bar\sigma k\|_R^2\big)^{1/2}
 &\le C\mathcal M(k)^{1/2}\big(L^{-1/2}+|m_{\rho,s}-\bar\sigma|\big)
 +|\bar\sigma|\|P_\rho k-k\|_R ,\\
 \|P_\rho k-k\|_R^2
 &\le C\mathcal M(P_\rho k-k)
 \le 2C|P_\rho k-k|_1(|k|_1+|k|_\infty).
\end{align*}
The second bound tends to zero by translation continuity in $L^1$ and convolution with $G_\rho$. The first bound then gives convergence in $L^2(\Omega,\mathcal H_R)$. For $B_n(x)=\sum_{j=1}^{n}\xi_j b_j(x)$ with bounded random variables $\xi_j$ and bounded deterministic $b_j$, the error for $P_u(\phi B_n)$ is at most $\sum_{j=1}^{n}\|\xi_j\|_\infty(\E\|P_\rho(M_s^\rho k_j)-\bar\sigma k_j\|_R^2)^{1/2}$ in the same norm, where $k_j=P_u(\phi b_j)$. This sum tends to zero for every $n$. Select these finite sums with $r_n^2=\E\int|\phi(x)|\,|B_n(x)-B(x)|^2\,dx\to0$ by density of rectangular simple functions in the finite product measure $\P(d\omega)|\phi(x)|\,dx$. For $k=P_u(\phi(B_n-B))$, Minkowski's inequality and $\int |\phi|(B_n-B)^\sharp\le|\phi|_1^{1/2}r_n$ imply $|k^\sharp|_1\le|\phi|_1^{1/2}r_n$ and $|k^\sharp|_\infty\le(2\pi u)^{-d/2}|\phi|_1^{1/2}r_n$. The uniform estimate for $P_\rho(M_s^\rho k)$ and the corresponding estimate for $\bar\sigma k$ give a total error bounded by $C_{u,\phi}r_n$ in norm, independently of $\rho$. For clarity, let $B_n$ be constant on disjoint measurable spatial cells $E_j$, with $|\xi_j|\le M_n$ and $M_n<\infty$. With $k_j=P_u(\phi\ind_{E_j})$, direct convolution gives
\begin{align*}
 |k_j|_1&\le\int_{E_j}|\phi|,\,
 |k_j|_\infty\le(2\pi u)^{-d/2}\int_{E_j}|\phi|,\\
 |P_\rho k_j-k_j|_1
 &\le |G_{u+\rho}-G_u|_1\int_{E_j}|\phi|
 \le C_d\min(1,\rho/u)\int_{E_j}|\phi|.
\end{align*}
For the last estimate use the bound by $2$ for $\rho\ge u$ and integrate $|\partial_vG_v|_1\le C_d/v$ over $[u,u+\rho]$ for $\rho<u$. The total error in norm for $P_u(\phi B_n)$ is at most $C_{u,\phi}M_n(L^{-1/2}+|m_{\rho,s}-\bar\sigma|+\sqrt{\rho/u})$, independently of the number of cells. A finite rectangular sum admits such a disjoint refinement by taking intersections of each set or its complement. Truncation of $B$ before approximation controls $M_n$ without requiring a moment above order two. Taking the limits in the order $\rho\downarrow0$, $n\to\infty$ proves the first assertion, including the case in which $B$ is a function of the entire path of $W$.
\end{proof}

\subsection{Products at displaced points before the last time interval}

Let $t_*=T-h$ as above. The integral
$\mathcal C_\rho(v,w)=L\int\phi(x)\mathfrak c[\eta(x+v)\eta(x+w)]\,dx$,
where $\eta=U_{t_*}^\rho-a$, is centered at the covariance for the actual displacement $v-w$. This distinction matters at distances near $\sqrt\rho$. Define the continuous martingales
$M_s(x)=\int_0^s\int G_{t_*-r}(x-z)M_r^\rho(z)\,W^\rho(dr,dz)$, $0\le s\le t_*$.
Then $M_{t_*}(x)=\sqrt L\,\eta(x)$ and
$M_s(x)=\sqrt L\,[P_{t_*-s}U_s^\rho(x)-a]$.
The predictable covariation and one of the two ordered stochastic integrals in the product formula are denoted by
\begin{align*}
 \mathcal B_\rho(v,w)
 &=\int\phi(x)\mathfrak c\!\left[\langle M(x+v),M(x+w)\rangle_{t_*}\right]dx,\\
 \mathcal I_\rho(v,w)
 &=\int\phi(x)\int_0^{t_*}M_s(x+v)\,dM_s(x+w)\,dx .
\end{align*}
At every $\rho>0$ the terminal covariations are integrable since $\|\sigma\|_\infty^2\int_0^{t_*}(P_{2r}R_\rho)(0)\,dr<\infty$. The fourth moments of the two terminal martingales are bounded by $C(1+L)^2$. The product identity in $L^2$ is $\mathcal C_\rho(v,w)=\mathcal I_\rho(v,w)+\mathcal I_\rho(w,v)+\mathcal B_\rho(v,w)$.

\begin{lemma}\label{lem:HSito}
For $a_\rho\downarrow0$,
the convergence $\mathcal I_\rho(v,w)\to{{:}Y_T^2{:}(\phi)}/2$ in $L^2$ is uniform over $|v|+|w|\le a_\rho$.
Moreover, $\sup_{\rho,v,w}\|\mathcal I_\rho(v,w)\|_2\le C\mathcal M(\phi)^{1/2}$ for $L$ sufficiently large.
\end{lemma}
\begin{proof}
For $0\le s<t_*$, the isometry and translation invariance give $\sup_x\|M_s(x)\|_2^2\le \|\sigma\|_\infty^2\log((t_*+\rho)/(t_*-s+\rho))/(2(d-2))$. For an arbitrary choice $v=v_\rho\to0$ and $s<T$ independent of $\rho$, we first show $\sup_x\|M_s(x+v)-Z_s(x)\|_2\to0$. Indeed, $t_*-s\ge(T-s)/2$ for $L$ large, and
\begin{align*}
 &\E|M_s(x+v)-Z_s(x)|^2=\int_0^s\E\left\|
 P_\rho\big(M_r^\rho G_{t_*-r}(x+v-\cdot)\big)
 -\bar\sigma G_{T-r}(x-\cdot)\right\|_R^2\,dr .
\end{align*}
For $0<r<s$, replacing $G_{t_*-r}(x+v-\cdot)$ by $G_{T-r}(x-\cdot)$ costs at most $C\mathcal M(G_{t_*-r}(\cdot+v)-G_{T-r})$ in mean square. This bound tends to zero and is bounded by $C(1+(T-s)^{-d/2})$ uniformly in $r\le s$. The remaining integrand tends to zero by the deterministic test estimate in the proof of Lemma~\ref{lem:HSrandom}. Its value is independent of $x$ by homogeneity of $(U^\rho,W)$ and is dominated by $C\mathcal M(G_{T-r})$. Integration over $[0,s]$ proves the claim. Next let $\tau_w k(z)=k(z-w)$. Stochastic Fubini at $\rho>0$ yields
\begin{align*}
 \mathcal I_\rho(v,w)
 &=\int_0^{t_*}\int P_\rho\big(M_s^\rho\,A^\rho_s\big)(z)\,W(ds,dz),\\
 A^\rho_s&=\tau_wP_{t_*-s}\big(\phi M_s(\cdot+v)\big),\\
 \E\big\|P_\rho(M_s^\rho A^\rho_s)\big\|_R^2
 &\le C\mathcal M(\phi)\log\!\left(\frac{t_*+\rho}{t_*-s+\rho}\right).
\end{align*}
For the exchange, the integral in $x$ of the individual stochastic norms is bounded by $C|\phi|_1(\int_0^{t_*}(t_*-s+\rho)^{-1}\log((t_*+\rho)/(t_*-s+\rho))\,ds)^{1/2}<\infty$ for each $\rho$. The last displayed inequality follows from Lemma~\ref{lem:HSrandom}, with the translation preserving both spatial norms. The bound integrated over $[0,t_*]$ is at most $C\mathcal M(\phi)t_*$, as $\int_0^{t_*}\log((t_*+\rho)/(r+\rho))\,dr=t_*-\rho\log(1+t_*/\rho)$. For $b<T$ and $s\le b$, replacing $M_s(\cdot+v)$ by $Z_s$ costs at most $C\mathcal M(\phi)\sup_x\|M_s(x+v)-Z_s(x)\|_2^2$. Removing $\tau_w$ costs at most $C\mathcal M(\phi)\sup_x\|Z_s(x)\|_2^2|\tau_wG_{t_*-s}-G_{t_*-s}|_1^2$, which tends to zero since $t_*-s\ge(T-b)/2$ and $w\to0$. Apply Lemma~\ref{lem:HSrandom} to $B=Z_s$, $u_\rho=t_*-s$, $u=T-s$. The isometry, followed by dominated convergence on $[0,b]$, gives convergence there to the stochastic integral of $\bar\sigma P_{T-s}(\phi Z_s)$. For $b<t_*$, $t_*-b\le T-b$ and $\rho<1$ give
\begin{align*}
 \int_b^{t_*}\log\!\left(\frac{t_*+\rho}{t_*-s+\rho}\right)ds
 &\le\int_0^{T-b}\log\!\left(\frac{T+1}{r}\right)dr\\
 &=(T-b)\left(1+\log\!\left(\frac{T+1}{T-b}\right)\right)\longrightarrow0
 \,\text{as }b\uparrow T .
\end{align*}
The limiting integral over $[b,T]$ satisfies the same estimate by Lemma~\ref{lem:HSchaos}. Both tails vanish in $L^2$ uniformly over displacements. The resulting limit $\bar\sigma\int_0^T\int P_{T-s}(\phi Z_s)(z)W(ds,dz)={{:}Y_T^2{:}(\phi)}/2$ holds for every pair of sequences $v_\rho,w_\rho\to0$. If the supremum failed to converge, a subsequence with displacements of size at most $a_\rho$ and error bounded away from zero would contradict this sequential conclusion.
\end{proof}

\begin{lemma}\label{lem:HSbracket}
There is a constant independent of the displacements such that
$\|\mathcal B_\rho(v,w)\|_2\le C\mathcal M(\phi)^{1/2}L^{-1/2}
\log(1+T/(\rho+|v-w|^2))$.
Consequently $\sup_{v,w}\|\mathcal C_\rho(v,w)\|_2\le C\mathcal M(\phi)^{1/2}(1+\sqrt L)$, and for any $a_\rho\downarrow0$ and $\delta_\rho>0$ with $\log^+(1/\delta_\rho)=o(\sqrt L)$,
\begin{align*}
 \sup_{\substack{|v|+|w|\le a_\rho\\ |v-w|\ge\delta_\rho}}
 \|\mathcal C_\rho(v,w)-{{:}Y_T^2{:}(\phi)}\|_2&\longrightarrow0
\end{align*}
with the supremum over an empty set interpreted as zero.
\end{lemma}
\begin{proof}
For $z=(z_1,z_2)$ let $\mathcal S_s(z)=M_s^\rho(z_1)M_s^\rho(z_2)$. The Malliavin derivative with respect to the noise $W^\rho$ is
$\mathcal D_{r,b}\mathcal S_s(z)=\sum_{i=1}^2M_s^\rho(z_{3-i})\sigma'(U_s^\rho(z_i))\mathcal D_{r,b}U_s^\rho(z_i)$.
Lemma~\ref{lem:HFmall} gives $\|\mathcal D_{r,b}\mathcal S_s(z)\|_2\le CL^{-1/2}\ind_{\{0<r<s\}}\sum_{i=1}^2G_{s-r}(z_i-b)$, uniformly even for $z_1=z_2$. Taking the scalar product of the predictable projections of these derivatives as in the covariance estimate of that lemma yields
\begin{align*}
 \big|\operatorname{Cov}(\mathcal S_s(z),\mathcal S_s(z'))\big|
 &\le \frac{C}{L}\sum_{i,j=1}^2
 \int_0^s\iint G_{s-r}(z_i-b)R_\rho(b-b')G_{s-r}(z'_j-b')\,db\,db'\,dr\\
 &\le\frac{C}{L}\sum_{i,j=1}^2 \log(1+T/|z_i-z'_j|^2).
\end{align*}
The function $\ell_T(y)=\log(1+T/|y|^2)$ is integrable on $\{|y|\le1\}$ and bounded outside this ball. For every $b\in\mathbb R^d$, $\iint|\phi(x)\phi(x')|\ell_T(x-x'+b)\,dx\,dx'\le |\phi|_1(|\phi|_\infty\int_{|y|\le1}\ell_T(y)\,dy+|\phi|_1\log(1+T))$. With $u=(u_1,u_2)$ and $x+u=(x+u_1,x+u_2)$, it follows that
\begin{align*}
 \E\left|\int \phi(x)\mathfrak c[\mathcal S_s(x+u)]\,dx\right|^2
 &=\iint\phi(x)\phi(x')\operatorname{Cov}\big(\mathcal S_s(x+u),\mathcal S_s(x'+u)\big)\,dx\,dx'\\
 &\le C L^{-1}\mathcal M(\phi),
\end{align*}
uniformly over $u$, including arbitrarily large or small $|u_1-u_2|$. The predictable covariation formula, followed by the common spatial translation $z_i=x+u_i$, reads
\begin{align*}
 \mathcal B_\rho(v,w)
 &=\int_0^{t_*}\iint G_{t_*-s}(v-u_1)G_{t_*-s}(w-u_2)R_\rho(u_1-u_2)\\
 &\cdot\left(\int\phi(x)\mathfrak c[\mathcal S_s(x+u)]\,dx\right)du_1\,du_2\,ds .
\end{align*}
All integrals are absolutely integrable in expectation at $\rho>0$ since $|M_s^\rho|\le\|\sigma\|_\infty$ and $R_\rho\le(2(d-2)\rho)^{-1}$. Taking the $L^2$ norm inside the outer integrals bounds it by $C L^{-1/2}\mathcal M(\phi)^{1/2}\int_0^{t_*}P_{2(t_*-s+\rho)}R(v-w)\,ds$. At any displacement $z$, $P_{2r}R(z)\le C/(r+|z|^2)$ for $r>0$. Hence the integral is at most $C\int_0^T(r+\rho+|v-w|^2)^{-1}\,dr=C\log(1+T/(\rho+|v-w|^2))$. At $v=w$ this grows at most as $C(1+L)$, and at $|v-w|\ge\delta_\rho$ it is bounded by $C(1+\log^+(1/\delta_\rho))$. Applying Lemma~\ref{lem:HSito} to each ordering in $\mathcal C_\rho$ proves both the global and the restricted estimates. This argument bounds the fluctuation of the bracket after centering. Its expectation can have order $L$ at displacement zero and cannot be discarded in the product identity.
\end{proof}

\begin{remark}
The order of spatial integration in the preceding proof is essential. For instance $R_\rho(0)=1/(2(d-2)\rho)$, while $\int_0^{t_*}P_{2(t_*-s)}R_\rho(0)\,ds=\log(1+t_*/\rho)/(2(d-2))$. Even the latter quantity diverges faster than $\sqrt L$. A direct substitution of $v=w=0$ into the last estimate would lose the second order limit. The short time flow supplies a distribution of displacements, and the estimate needed for the diagonal is a bound on its mass under that distribution.
\end{remark}

\subsection{Spatial concentration of the second variation}

We next study $B_h$ in Lemma~\ref{lem:HFmass}. For this purpose, use the same realization of the noise after $t_*$ for all the displacements and evaluate the output at the origin. The coefficient $V$ is the solution started from $a$ on this interval. The kernel $K_s(y,v)$ represents the tangent from $v$ to $y$ over time $s$. For a deterministic bounded Borel function $A(v,w)$ on $\mathbb R^{2d}$ define
\begin{align*}
 \mathcal T_s A(y)&=\iint K_s(y,v)K_s(y,w)A(v,w)\,dv\,dw,\\
 \mathcal U_s A(y)&=J\big(\sigma'(V)\mathcal U A+\sigma''(V)\mathcal T A\big)(s,y),\\
 \Lambda_h(A)&=\E\big[f''(V_h(0))\mathcal T_h A(0)+f'(V_h(0))\mathcal U_h A(0)\big].
\end{align*}
Here $\mathcal U_s A$ denotes the solution of the displayed linear equation. Both factors $K_s$ use the same $V$ and the same noise. This is relevant for the signed measure below, even though an upper bound will involve a product of deterministic Gaussian densities. Write $\omega_h(y)=1+|y|/\sqrt{dh}$, $0\le\theta\le1/4$, and
\begin{align*}
 \mathfrak t_{\theta,h}(A)
 &=\sup_{0<s\le h,y}\frac{(s/h)^\theta}{\omega_h(y)}
 \iint G_s(y-v)G_s(y-w)|A(v,w)|\,dv\,dw,\\
 \mathfrak n_{\theta,h}(V')&=\sup_{0<s\le h,y}
 \frac{(s/h)^\theta}{\omega_h(y)}\|V'_s(y)\|_2 .
\end{align*}

\begin{lemma}\label{lem:HStensor}
There is a symmetric signed Borel measure $\nu_h$ on $\mathbb R^{2d}$ such that $\Lambda_h(A)=\int A\,d\nu_h$ for every bounded Borel $A$. With $|\nu_h|$ its total variation measure, $\int |A|\,d|\nu_h|\le C\mathfrak t_{\theta,h}(A)$, $\nu_h(\mathbb R^{2d})=F''_{f,\rho,h}(a)$ and $B_h(\chi,\xi)(x)=\iint\chi(x+v)\xi(x+w)\,\nu_h(dv,dw)$.
The last equality holds in $L^2$ for $\mathcal F_{t_*}$-measurable jointly measurable fields $\chi,\xi$ with bounded fourth moments uniformly over space.
\end{lemma}
\begin{proof}
	By Lemma~\ref{lem:HFbridge} and H\"older's inequality, $\|K_s(y,v)K_s(y,w)\|_2\le\|K_s(y,v)\|_4\|K_s(y,w)\|_4\le4G_s(y-v)G_s(y-w)$ for every $0<s\le h$ and $y,v,w\in\mathbb R^d$. Consequently, $\|\mathcal T_sA(y)\|_2\le4\iint_{\mathbb R^{2d}}G_s(y-v)G_s(y-w)|A(v,w)|\,dv\,dw$, yielding $\mathfrak n_{\theta,h}(\mathcal T A)\le4\mathfrak t_{\theta,h}(A)$ and $N_{2,0}(\mathcal T A)\le4\|A\|_\infty$. For bounded Borel functions $A$, choose measurable simple functions $A_n$ supported on $[-n,n]^{2d}$ satisfying $A_n\to A$ pointwise and $\sup_n\|A_n\|_\infty\le\|A\|_\infty$. The preceding product estimate gives $\|\mathcal T_s(A_n-A)(y)\|_2\le4\iint_{\mathbb R^{2d}}G_s(y-v)G_s(y-w)|A_n(v,w)-A(v,w)|\,dv\,dw\to0$ by dominated convergence, providing a predictable representative of $\mathcal T A$ through predictable approximation. For $0<u\le h$, let $D_1,D_2\stackrel{\mathrm{i.i.d.}}{\sim}\mathcal N(0,uI_d)$ and define $E_u[\Psi(D_1,D_2)]=\E[\Psi(D_1,D_2)R_\rho(D_1-D_2)]/\E[R_\rho(D_1-D_2)]$. Writing $S_u=D_1+D_2$ and $B_u=D_1-D_2$, we have $S_u,B_u\sim\mathcal N(0,2uI_d)$ and $\E[S_uB_u^\top]=0$. Since the Radon--Nikodym derivative of the tilted law depends exclusively on $B_u$, $S_u$ and $B_u$ remain independent under $E_u$, with $E_uS_u=E_uB_u=0$ and $E_u|S_u|^2=2du$. Let $X=|B_u|^2$, $g(x)=R_\rho(\sqrt{x}e_1)$ and $X'\stackrel{d}{=}X$ independent of $X$. Radial monotonicity of $R_\rho$ yields $2\operatorname{Cov}(X,g(X))=\E[(X-X')(g(X)-g(X'))]\le0$, implying $E_u|B_u|^2=\E[Xg(X)]/\E[g(X)]\le\E X=2du$. From $D_1=(S_u+B_u)/2$, $D_2=(S_u-B_u)/2$ and $E_u[S_u\cdot B_u]=0$, we obtain $E_u|D_i|^2=\tfrac14(E_u|S_u|^2+E_u|B_u|^2)\le du$ for $i\in\{1,2\}$. Since $\omega_h(y)=1+|y|/\sqrt{dh}$, $\omega_h(y+D_i)\le\omega_h(y)+|D_i|/\sqrt{dh}$ and $u/h\le1$, Cauchy--Schwarz and Minkowski's inequalities give
	\begin{align*}
		E_u[\omega_h(y+D_1)\omega_h(y+D_2)]
		&\le\prod_{i=1}^2\left(E_u[\omega_h(y+D_i)^2]\right)^{1/2}\\
		&\le\prod_{i=1}^2\left\{\omega_h(y)
		+\left(\frac{E_u|D_i|^2}{dh}\right)^{1/2}\right\}\\
		&\le\left(\omega_h(y)+\sqrt{u/h}\right)^2
		\le4\omega_h(y)^2.
	\end{align*}
	For a predictable field $V'$ satisfying $\mathfrak n_{\theta,h}(V')<\infty$, we have $\|V'_r(b)\|_2\le(h/r)^\theta\omega_h(b)\mathfrak n_{\theta,h}(V')$. With $u=s-r$ and $\E R_\rho(D_1-D_2)=(P_{2(u+\rho)}R)(0)=[2(d-2)(u+\rho)]^{-1}$, the stochastic isometry yields
	\begin{align*}
		\|JV'(s,y)\|_2^2
		&\le\frac1L\int_0^s\iint_{\mathbb R^{2d}}
		G_{s-r}(y-b)G_{s-r}(y-b')R_\rho(b-b')\\
		&\hspace{1em}\cdot\|V'_r(b)\|_2\|V'_r(b')\|_2\,db\,db'\,dr\\
		&\le\frac{\mathfrak n_{\theta,h}(V')^2}{2(d-2)L}
		\int_0^s\left(\frac hr\right)^{2\theta}
		\frac{E_{s-r}[\omega_h(y+D_1)\omega_h(y+D_2)]}
		{s-r+\rho}\,dr\\
		&\le\frac{4\omega_h(y)^2\mathfrak n_{\theta,h}(V')^2}
		{2(d-2)L}
		\int_0^s\frac{(h/r)^{2\theta}}{s-r+\rho}\,dr.
	\end{align*}
	For $0\le\theta\le1/4$, Lemma~\ref{lem:HFweight} gives $\sup_{0<s\le h}\int_0^s(s/r)^{2\theta}(s-r+\rho)^{-1}\,dr\le8L$. Multiplication by $(s/h)^{2\theta}\omega_h(y)^{-2}$ and passage to the supremum over $(s,y)\in(0,h]\times\mathbb R^d$ yield $\mathfrak n_{\theta,h}(JV')^2\le16\mathfrak n_{\theta,h}(V')^2/(d-2)$. Define $\mathcal LV'=J(\sigma'(V)V')$ and $\mathcal SA=J(\sigma''(V)\mathcal T A)$. Under $\|\sigma'\|_\infty\le\sqrt{d-2}/1000$, we obtain $\mathfrak n_{\theta,h}(\mathcal LV')\le4\|\sigma'\|_\infty\mathfrak n_{\theta,h}(V')/\sqrt{d-2}\le\kappa\mathfrak n_{\theta,h}(V')$, where $\kappa=4/1000<1$, and $\mathfrak n_{\theta,h}(\mathcal SA)\le16\|\sigma''\|_\infty\mathfrak t_{\theta,h}(A)/\sqrt{d-2}$. Consequently, $\mathcal U A=(I-\mathcal L)^{-1}\mathcal SA=\sum_{j\ge0}\mathcal L^j\mathcal SA$ converges in $\mathfrak n_{\theta,h}$, with $\mathfrak n_{\theta,h}(\mathcal U A)\le(1-\kappa)^{-1}\mathfrak n_{\theta,h}(\mathcal SA)\le C\mathfrak t_{\theta,h}(A)$. Since $\omega_h(0)=1$ and $(h/h)^\theta=1$, $|\Lambda_h(A)|\le\|f''\|_\infty\|\mathcal T_hA(0)\|_2+\|f'\|_\infty\|\mathcal U_hA(0)\|_2\le C\mathfrak t_{\theta,h}(A)$. The corresponding construction in $N_{2,0}$ gives $N_{2,0}(\mathcal T A)+N_{2,0}(\mathcal U A)\le C\|A\|_\infty$ and $\|\Lambda_h\|\le C$ as a linear functional on bounded Borel functions equipped with the supremum norm. Let $(A_n)_{n\ge1}$ satisfy $A_n(v,w)\to0$ for every $(v,w)\in\mathbb R^{2d}$ and $M_A=\sup_n\|A_n\|_\infty<\infty$. The product kernel estimate implies $\|\mathcal T_sA_n(y)\|_2\le4\iint_{\mathbb R^{2d}}G_s(y-v)G_s(y-w)|A_n(v,w)|\,dv\,dw\to0$ for every $s>0$ and $y\in\mathbb R^d$. For $0<r<s$, define the measure $\mu_{s,y}^\rho(dr,db,db')=G_{s-r}(y-b)G_{s-r}(y-b')R_\rho(b-b')\,db\,db'\,dr$. Its total mass satisfies $\mu_{s,y}^\rho((0,s)\times\mathbb R^{2d})=\int_0^s[2(d-2)(s-r+\rho)]^{-1}\,dr=\log(1+s/\rho)/[2(d-2)]<\infty$ for every $\rho>0$. For any sequence $(V_n')_{n\ge1}$ with $\sup_nN_{2,0}(V_n')<\infty$ and $\|V'_{n,r}(b)\|_2\to0$ pointwise, the isometry gives $\|JV_n'(s,y)\|_2^2\le L^{-1}\int\|V'_{n,r}(b)\|_2\|V'_{n,r}(b')\|_2\,\mu_{s,y}^\rho(dr,db,db')\to0$ by dominated convergence. Applying this estimate inductively yields $\|(\mathcal L^j\mathcal SA_n)_s(y)\|_2\to0$ for every $j\ge0$, while $\sup_nN_{2,0}(\sum_{j\ge m}\mathcal L^j\mathcal SA_n)\le CM_A\sum_{j\ge m}\kappa^j=CM_A\kappa^m/(1-\kappa)$. Hence $\limsup_{n\to\infty}\|\mathcal U_sA_n(y)\|_2\le CM_A\kappa^m/(1-\kappa)$ for every $m\ge1$, and $m\to\infty$ implies $\|\mathcal U_sA_n(y)\|_2\to0$. Consequently, $|\Lambda_h(A_n)|\le\|f''\|_\infty\|\mathcal T_hA_n(0)\|_2+\|f'\|_\infty\|\mathcal U_hA_n(0)\|_2\to0$. Define $\nu_h(E)=\Lambda_h(\ind_E)$ for $E\in\mathcal B(\mathbb R^{2d})$. Linearity of $\Lambda_h$ gives $\nu_h(\bigcup_{i=1}^mE_i)=\sum_{i=1}^m\nu_h(E_i)$ for pairwise disjoint Borel sets $(E_i)_{i=1}^m$, while $E_n\downarrow\varnothing$ implies $\ind_{E_n}\downarrow0$ and $\nu_h(E_n)\to0$. Finite additivity and continuity at $\varnothing$ establish countable additivity of $\nu_h$. For any finite Borel partition $\{E_i\}_{i=1}^m$ of $\mathbb R^{2d}$, define $A_\pi=\sum_{i=1}^m\sgn(\nu_h(E_i))\ind_{E_i}$. Since $\|A_\pi\|_\infty\le1$, we obtain $\sum_{i=1}^m|\nu_h(E_i)|=\Lambda_h(A_\pi)\le C\mathfrak t_{\theta,h}(A_\pi)\le C$, implying $|\nu_h|(\mathbb R^{2d})<\infty$. For bounded simple functions $A=\sum_{i=1}^ma_i\ind_{E_i}$, $\Lambda_h(A)=\sum_{i=1}^ma_i\nu_h(E_i)=\int A\,d\nu_h$. Uniform approximation by bounded simple functions extends this identity to every bounded Borel $A$. Writing $\gamma_h=d\nu_h/d|\nu_h|$, with $|\gamma_h|=1$ $|\nu_h|$-almost everywhere and a Borel version satisfying $|\gamma_h|\le1$ everywhere, we obtain $\int|A|\,d|\nu_h|=\int|A|\gamma_h\,d\nu_h=\Lambda_h(|A|\gamma_h)\le C\mathfrak t_{\theta,h}(|A|\gamma_h)\le C\mathfrak t_{\theta,h}(A)$. For every Lebesgue-null Borel set $E\subset\mathbb R^{2d}$, $\mathfrak t_{\theta,h}(\ind_E)=0$ implies $|\nu_h|(E)=0$, establishing $\nu_h\ll dv\,dw$. Under the permutation $\pi(v,w)=(w,v)$, symmetry of $K_s(y,v)K_s(y,w)$ gives $\mathcal T_s(A\circ\pi)=\mathcal T_sA$, $\mathcal U_s(A\circ\pi)=\mathcal U_sA$ and $\Lambda_h(A\circ\pi)=\Lambda_h(A)$, whence $\nu_h\circ\pi^{-1}=\nu_h$. For deterministic bounded Borel functions $\chi,\xi$, let $A=\chi\otimes\xi$, $A(v,w)=\chi(v)\xi(w)$. By Proposition~\ref{prop:HFtangent} and Fubini's theorem, $\mathcal T_s(\chi\otimes\xi)(y)=(\int K_s(y,v)\chi(v)\,dv)(\int K_s(y,w)\xi(w)\,dw)=D_s\chi(y)D_s\xi(y)$. Therefore, $\mathcal U(\chi\otimes\xi)=\mathcal L\mathcal U(\chi\otimes\xi)+J(\sigma''(V)D\chi D\xi)$, and uniqueness of the second variational equation gives $\mathcal U_s(\chi\otimes\xi)(y)=H_s(\chi,\xi)(y)$. Evaluating at $(h,0)$ yields $\Lambda_h(\chi\otimes\xi)=\E[f''(V_h(0))D_h\chi(0)D_h\xi(0)+f'(V_h(0))H_h(\chi,\xi)(0)]=B_h(\chi,\xi)(0)$. For $\tau_x\chi(v)=\chi(x+v)$, spatial translation invariance gives $B_h(\chi,\xi)(x)=B_h(\tau_x\chi,\tau_x\xi)(0)=\Lambda_h(\tau_x\chi\otimes\tau_x\xi)=\iint_{\mathbb R^{2d}}\chi(x+v)\xi(x+w)\,\nu_h(dv,dw)$. Taking $\chi=\xi=1$ and applying Lemma~\ref{lem:HFmass} yields $\nu_h(\mathbb R^{2d})=\Lambda_h(1)=B_h(1,1)(0)=F''_{f,\rho,h}(a)$. For bounded $\mathcal F_{t_*}\otimes\mathcal B(\mathbb R^d)$-measurable random directions, consider initially $\chi=\sum_{i=1}^m\ind_{E_i}\chi_i$ and $\xi=\sum_{j=1}^n\ind_{F_j}\xi_j$, where $E_i,F_j\in\mathcal F_{t_*}$ and $\chi_i,\xi_j$ are deterministic bounded Borel functions. Linearity of the stochastic convolution over bounded $\mathcal F_{t_*}$-measurable factors and bilinearity of the second variation imply $B_h(\chi,\xi)(x)=\sum_{i=1}^m\sum_{j=1}^n\ind_{E_i\cap F_j}B_h(\chi_i,\xi_j)(x)=\iint\chi(x+v)\xi(x+w)\,\nu_h(dv,dw)$. For uniformly bounded sequences $\chi_n\to\chi$ and $\xi_n\to\xi$ pointwise, the conditional kernel estimate of Lemma~\ref{lem:HFbridge} gives $\|D_s(\chi_n-\chi)(y)\|_4\le2\int_{\mathbb R^d}G_s(y-v)\|\chi_n(v)-\chi(v)\|_4\,dv\to0$, with the analogous estimate for $\xi_n-\xi$. Hence $\|D_s\chi_n(y)D_s\xi_n(y)-D_s\chi(y)D_s\xi(y)\|_2\le\|D_s(\chi_n-\chi)(y)\|_4\|D_s\xi_n(y)\|_4+\|D_s\chi(y)\|_4\|D_s(\xi_n-\xi)(y)\|_4\to0$. The preceding iterative convergence argument in $N_{2,0}$ yields $\|H_s(\chi_n,\xi_n)(y)-H_s(\chi,\xi)(y)\|_2\to0$. Conditional contraction in $L^2(\P)$ and boundedness of $f'$ and $f''$ imply $\|B_h(\chi_n,\xi_n)(x)-B_h(\chi,\xi)(x)\|_2\to0$. The monotone class theorem applied separately to $\chi$ and $\xi$ extends the representation to all bounded product-measurable directions. Finally, suppose $M_\chi=\sup_v\|\chi(v)\|_4<\infty$ and $M_\xi=\sup_w\|\xi(w)\|_4<\infty$. Define $\chi_n=(-n)\vee(\chi\wedge n)$ and $\xi_n=(-n)\vee(\xi\wedge n)$. Then $\|\chi_n(v)-\chi(v)\|_4+\|\xi_n(w)-\xi(w)\|_4\to0$, $\sup_{n,v}\|\chi_n(v)\|_4\le M_\chi$ and $\sup_{n,w}\|\xi_n(w)\|_4\le M_\xi$. Minkowski's and H\"older's inequalities yield
	\begin{align*}
		&\left\|\iint_{\mathbb R^{2d}}
		\{\chi_n(x+v)\xi_n(x+w)-\chi(x+v)\xi(x+w)\}
		\,\nu_h(dv,dw)\right\|_2\\
		&\hspace{1em}\le\iint_{\mathbb R^{2d}}
		\left\{M_\xi\|\chi_n(x+v)-\chi(x+v)\|_4
		+M_\chi\|\xi_n(x+w)-\xi(x+w)\|_4\right\}
		\,|\nu_h|(dv,dw)\longrightarrow0,
	\end{align*}
	since $|\nu_h|(\mathbb R^{2d})<\infty$. Independence of the noise increments after $t_*$ from $\mathcal F_{t_*}$ and the conditional kernel estimate similarly give $\|D_s(\chi_n-\chi)(y)\|_4+\|D_s(\xi_n-\xi)(y)\|_4\to0$, with $\sup_{n,s,y}\|D_s\chi_n(y)D_s\xi_n(y)\|_2\le4M_\chi M_\xi$. Applying the preceding series argument to $J(\sigma''(V)D\chi_nD\xi_n)$ in $N_{2,0}$ yields pointwise $L^2(\P)$ convergence of the second variations. Finally, $\|\E_+[X]\|_2\le\|X\|_2$ implies $B_h(\chi_n,\xi_n)(x)\xrightarrow{L^2(\P)}B_h(\chi,\xi)(x)$, establishing $B_h(\chi,\xi)(x)=\iint_{\mathbb R^{2d}}\chi(x+v)\xi(x+w)\,\nu_h(dv,dw)$ in $L^2(\P)$ for all stated random directions.
\end{proof}

\begin{proposition}\label{prop:HShessian}
For $0<\delta\le\sqrt h\le b$,
\begin{align*}
 |\nu_h|\{(v,w): |v-w|\le\delta\}
 &\le C(\delta^2/h)^{1/4},\ 
 |\nu_h|\{(v,w): |v|+|w|\ge b\}
 \le C\sqrt h/b .
\end{align*}
Consequently $L\int\phi(x)\mathfrak c[B_h(\eta,\eta)(x)]\,dx\to F_f''(a){{:}Y_T^2{:}(\phi)}$ in $L^2$.
\end{proposition}
\begin{proof}
	Let $D_1,D_2\stackrel{\mathrm{i.i.d.}}{\sim}\mathcal N(0,sI_d)$ under the unweighted product law, $0<s\le h$, and define $\mathcal D_\delta=\{(v,w)\in\mathbb R^{2d}:|v-w|\le\delta\}$, $\mathcal A_b=\{(v,w)\in\mathbb R^{2d}:|v|+|w|\ge b\}$, $A_\delta=\ind_{\mathcal D_\delta}$ and $A^b=\ind_{\mathcal A_b}$. Since $y+D_i$ has density $G_s(y-\cdot)$ and $D_1-D_2\sim\mathcal N(0,2sI_d)$, we obtain $\iint_{\mathbb R^{2d}}G_s(y-v)G_s(y-w)A_\delta(v,w)\,dv\,dw=\P(|D_1-D_2|\le\delta)=\int_{|z|\le\delta}G_{2s}(z)\,dz\le\min\{1,C_d(\delta^2/s)^{d/2}\}$, where $C_d=|B(0,1)|(4\pi)^{-d/2}$. For $0<\delta\le\sqrt h$ and $0\le\theta\le1/4$, $\omega_h(y)\ge1$ implies
	\begin{align*}
		\sup_{0<s\le\delta^2,y}
		\frac{(s/h)^\theta}{\omega_h(y)}
		\P(|D_1-D_2|\le\delta)
		&\le\left(\frac{\delta^2}{h}\right)^\theta,\\
		\sup_{\delta^2<s\le h,y}
		\frac{(s/h)^\theta}{\omega_h(y)}
		\P(|D_1-D_2|\le\delta)
		&\le C_d\left(\frac{\delta^2}{h}\right)^\theta
		\sup_{\delta^2<s\le h}
		\left(\frac{\delta^2}{s}\right)^{d/2-\theta}\le C_d\left(\frac{\delta^2}{h}\right)^\theta.
	\end{align*}
	Consequently, $\mathfrak t_{\theta,h}(A_\delta)\le C_d'(\delta^2/h)^\theta$, and Lemma~\ref{lem:HStensor} with $\theta=1/4$ yields $|\nu_h|(\mathcal D_\delta)=\int A_\delta\,d|\nu_h|\le C\mathfrak t_{1/4,h}(A_\delta)\le C(\delta^2/h)^{1/4}$. For $b\ge\sqrt h$, Markov's inequality and $\E|D_i|\le(\E|D_i|^2)^{1/2}=\sqrt{ds}$ give $\P(|y+D_1|+|y+D_2|\ge b)\le b^{-1}(2|y|+\E|D_1|+\E|D_2|)\le2b^{-1}(|y|+\sqrt{ds})\le2\sqrt{dh}\,\omega_h(y)/b$. Hence $\mathfrak t_{0,h}(A^b)\le2\sqrt{dh}/b$ and $|\nu_h|(\mathcal A_b)\le C\mathfrak t_{0,h}(A^b)\le C\sqrt h/b$. Taking $A\equiv1$ in Lemma~\ref{lem:HStensor} yields $|\nu_h|(\mathbb R^{2d})\le C\mathfrak t_{0,h}(1)=C$. Moreover, for $A_n(v,w)=(|v|+|w|)\wedge n$, $\mathfrak t_{0,h}(A_n)\le\sup_{0<s\le h,y}\omega_h(y)^{-1}\E[|y+D_1|+|y+D_2|]\le2\sqrt{dh}$. Monotone convergence implies $\iint_{\mathbb R^{2d}}(|v|+|w|)\,|\nu_h|(dv,dw)=\lim_{n\to\infty}\int A_n\,d|\nu_h|\le C\sqrt h$. Writing $\mathcal D_0=\{(v,w)\in\mathbb R^{2d}:v=w\}$, continuity from above gives $|\nu_h|(\mathcal D_0)=\lim_{\delta\downarrow0}|\nu_h|(\mathcal D_\delta)\le C\lim_{\delta\downarrow0}(\delta^2/h)^{1/4}=0$ for every $h>0$. Let $\mathcal Y_T(\phi)={:}Y_T^2{:}(\phi)$ and $\mathcal C_\rho(v,w)=L\int_{\mathbb R^d}\phi(x)\mathfrak c[\eta(x+v)\eta(x+w)]\,dx$. By H\"older's inequality and $\sup_x\E|\eta(x)|^4\le C$, $\sup_{x,v,w}\|\mathfrak c[\eta(x+v)\eta(x+w)]\|_2\le2\sup_{x,v,w}\|\eta(x+v)\|_4\|\eta(x+w)\|_4\le C$. Consequently, $L\int_{\mathbb R^d}|\phi(x)|\iint_{\mathbb R^{2d}}\|\mathfrak c[\eta(x+v)\eta(x+w)]\|_2\,|\nu_h|(dv,dw)\,dx\le CL|\phi|_1|\nu_h|(\mathbb R^{2d})<\infty$ for every $\rho>0$. The kernel representation of Lemma~\ref{lem:HStensor}, Fubini's theorem in $L^2(\P)$ and $\nu_h(\mathbb R^{2d})=F_{f,\rho,h}''(a)$ yield
	\begin{align*}
		L\int_{\mathbb R^d}\phi(x)\mathfrak c[B_h(\eta,\eta)(x)]\,dx
		&=\iint_{\mathbb R^{2d}}\mathcal C_\rho(v,w)\,\nu_h(dv,dw),\\
		\iint_{\mathbb R^{2d}}\mathcal C_\rho(v,w)\,\nu_h(dv,dw)
		-F_{f,\rho,h}''(a)\mathcal Y_T(\phi)
		&=\iint_{\mathbb R^{2d}}
		\{\mathcal C_\rho(v,w)-\mathcal Y_T(\phi)\}\,\nu_h(dv,dw).
	\end{align*}
	For $h=L^{-4}$, choose $\delta_\rho=\sqrt h\,L^{-4}=L^{-6}$ and $b_\rho=\sqrt h\,L=L^{-1}$. Let $\mathcal N_\rho=\mathcal D_{\delta_\rho}\cup\mathcal A_{b_\rho}$ and $\mathcal G_\rho=\mathbb R^{2d}\setminus\mathcal N_\rho$. The preceding estimates give $|\nu_h|(\mathcal N_\rho)\le C\{(\delta_\rho^2/h)^{1/4}+\sqrt h/b_\rho\}=C(L^{-2}+L^{-1})$. By Lemmas~\ref{lem:HSchaos} and~\ref{lem:HSbracket}, $\|\mathcal Y_T(\phi)\|_2^2=2\iint_{\mathbb R^{2d}}\phi(x)\phi(y)C_T(x-y)^2\,dx\,dy\le C\mathcal M(\phi)$ and $\sup_{v,w}\|\mathcal C_\rho(v,w)\|_2\le C\mathcal M(\phi)^{1/2}(1+\sqrt L)$. Hence Minkowski's inequality yields
	\begin{align*}
		\left\|\iint_{\mathcal N_\rho}
		\{\mathcal C_\rho(v,w)-\mathcal Y_T(\phi)\}\,\nu_h(dv,dw)\right\|_2
		&\hspace{1em}\le\iint_{\mathcal N_\rho}
		\|\mathcal C_\rho(v,w)-\mathcal Y_T(\phi)\|_2\,|\nu_h|(dv,dw)\\
		&\hspace{1em}\le\left\{\sup_{v,w}\|\mathcal C_\rho(v,w)\|_2
		+\|\mathcal Y_T(\phi)\|_2\right\}|\nu_h|(\mathcal N_\rho)\\
		&\hspace{1em}\le C\mathcal M(\phi)^{1/2}
		(1+\sqrt L)(L^{-2}+L^{-1})
		=O(L^{-1/2})\longrightarrow0.
	\end{align*}
	On $\mathcal G_\rho$, $|v-w|>\delta_\rho$, $|v|+|w|<b_\rho$, $b_\rho\downarrow0$ and $\log^+(1/\delta_\rho)=6\log L=o(\sqrt L)$. Lemma~\ref{lem:HSbracket} therefore implies $\epsilon_\rho=\sup_{(v,w)\in\mathcal G_\rho}\|\mathcal C_\rho(v,w)-\mathcal Y_T(\phi)\|_2\to0$, whence $\|\iint_{\mathcal G_\rho}\{\mathcal C_\rho(v,w)-\mathcal Y_T(\phi)\}\,\nu_h(dv,dw)\|_2\le\epsilon_\rho|\nu_h|(\mathcal G_\rho)\le C\epsilon_\rho\to0$. Combining the estimates over $\mathcal N_\rho$ and $\mathcal G_\rho$ with Lemma~\ref{lem:HFmass} gives
	\begin{align*}
		&\left\|L\int_{\mathbb R^d}\phi(x)\mathfrak c[B_h(\eta,\eta)(x)]\,dx
		-F_f''(a)\mathcal Y_T(\phi)\right\|_2\\
		&\hspace{1em}\le C\mathcal M(\phi)^{1/2}(1+\sqrt L)(L^{-2}+L^{-1})
		+C\epsilon_\rho+|F_{f,\rho,h}''(a)-F_f''(a)|\,\|\mathcal Y_T(\phi)\|_2
		\longrightarrow0.
	\end{align*}
	A direct integrated estimate for the predictable covariation follows by defining $D(v,w)=|v-w|/\sqrt h$ and $\ell_h(v,w)=\log(1\vee D(v,w)^{-1})$. For $r\ge0$, $\{\ell_h>r\}=\{D<e^{-r}\}\subseteq\mathcal D_{\sqrt h e^{-r}}$, implying $|\nu_h|\{\ell_h>r\}\le C((\sqrt h e^{-r})^2/h)^{1/4}=Ce^{-r/2}$. Since $|\nu_h|(\mathcal D_0)=0$, the layer-cake representation and Tonelli's theorem yield, for every $p\ge1$,
	\begin{align*}
		\iint_{\mathbb R^{2d}}\ell_h(v,w)^p\,|\nu_h|(dv,dw)
		&=\int_0^\infty pr^{p-1}|\nu_h|\{D<e^{-r}\}\,dr\\
		&\le C\int_0^\infty pr^{p-1}e^{-r/2}\,dr=C2^p p\Gamma(p)
		=C2^p\Gamma(1+p).
	\end{align*}
	For $(v,w)\notin\mathcal D_0$, $1+T/(\rho+|v-w|^2)\le1+T/(hD^2)\le(1+T/h)(1\vee D^{-2})$, whence $\log(1+T/(\rho+|v-w|^2))\le\log(1+T/h)+2\ell_h(v,w)$. Using $(a+b)^p\le2^{p-1}(a^p+b^p)$ for $a,b\ge0$, we obtain $\iint_{\mathbb R^{2d}}\log^p(1+T/(\rho+|v-w|^2))\,|\nu_h|(dv,dw)\le2^{p-1}|\nu_h|(\mathbb R^{2d})\log^p(1+T/h)+2^{2p-1}\int\ell_h^p\,d|\nu_h|\le C_p\{1+\log^p(1+T/h)\}$. Taking $p=1$ and applying Lemma~\ref{lem:HSbracket} gives
	\begin{align*}
		\iint_{\mathbb R^{2d}}\|\mathcal B_\rho(v,w)\|_2\,|\nu_h|(dv,dw)
		&\le\frac{C\mathcal M(\phi)^{1/2}}{\sqrt L}
		\iint_{\mathbb R^{2d}}
		\log\left(1+\frac{T}{\rho+|v-w|^2}\right)\,|\nu_h|(dv,dw)\\
		&\le\frac{C\mathcal M(\phi)^{1/2}}{\sqrt L}
		\{1+\log(1+T/h)\}\\
		&\le C\mathcal M(\phi)^{1/2}
		\frac{1+\log L}{\sqrt L}\longrightarrow0.
	\end{align*}
	This estimate is uniform with respect to the regularization scale $\sqrt\rho$ and requires no sign restriction on $d\nu_h/dv\,dw$ near $\mathcal D_0$. For $F_f''(a)=0$, $\nu_h(\mathbb R^{2d})=F_{f,\rho,h}''(a)\to0$ need not imply $|\nu_h|(\mathbb R^{2d})\to0$. The identity $\int\mathcal C_\rho\,d\nu_h=\int(\mathcal C_\rho-\mathcal Y_T(\phi))\,d\nu_h+\nu_h(\mathbb R^{2d})\mathcal Y_T(\phi)$ retains the cancellation of the signed mass without requiring normalization by $F_{f,\rho,h}''(a)$. Finally, the decomposition $\mathcal C_\rho(v,w)=\mathcal I_\rho(v,w)+\mathcal I_\rho(w,v)+\mathcal B_\rho(v,w)$ distinguishes the roles of $\delta_\rho$ and $b_\rho$: the condition $\log(1/\delta_\rho)=o(\sqrt L)$ controls the predictable covariation, while $b_\rho\downarrow0$ ensures that both ordered stochastic integrals converge uniformly to $\tfrac12\mathcal Y_T(\phi)$ over $|v|+|w|\le b_\rho$. Together with $|\nu_h|(\mathcal N_\rho)=O(L^{-1})$, these estimates establish $L\int_{\mathbb R^d}\phi(x)\mathfrak c[B_h(\eta,\eta)(x)]\,dx\xrightarrow{L^2(\P)}F_f''(a){:}Y_T^2{:}(\phi)$.
\end{proof}

\subsection{Removing the linear response at the observation time}

The expansion in the short interval identifies its own linear coefficient $F'_{f,\rho,h}(a)$. A coefficient computed at $T$ has an interpretation directly in terms of the observed field. For a shift of the common initial level by $b$, the change in the population mean of $f$ is $F_{f,\rho,T}(a+b)-F_{f,\rho,T}(a)$, and the change in the mean of the raw observation is exactly $b$. The derivative $c_{f,\rho}=F'_{f,\rho,T}(a)$ neutralizes this response at $b=0$. The next result quantifies why these two choices have identical quadratic limits. Only a qualitative limit of $F'_{f,\rho,T}$ would be insufficient after multiplication by $\sqrt L$.

\begin{lemma}\label{lem:HSslope}
Let $c_h=F'_{f,\rho,h}(a)$ and $e_L=((1+\log L)/L)^{1/2}$. For $L$ sufficiently large, $ |c_{f,\rho}-c_h|\le C e_L^{4/3},$
\begin{align*}
 \left\|\int\phi(x)\big(A_h\eta(x)-c_h(U_T^\rho(x)-a)\big)\,dx\right\|_2^2
 &\le C\mathcal M(\phi)h/L .
\end{align*}
These bounds also hold with $h=L^{-A}$ for any constant $A\ge4$, allowing $C$ to depend on $A$.
\end{lemma}
\begin{proof}
For $|b-a|\le1$ write $\eta_b=U_{t_*}^{\rho,b}-b$, with the superscript $b$ indicating the initial level. Proposition~\ref{prop:HFexpansion} in expectation yields $F_{f,\rho,T}(b)-F_{f,\rho,h}(b)=\E[A_{h,b}\eta_b(0)]+\E[B_{h,b}(\eta_b,\eta_b)(0)]/2+O(e_L^3)$. All constants are uniform on this interval by boundedness of $\sigma,f$ and their derivatives, the moment estimate of Lemma~\ref{lem:HFpast} and the convolution estimates of Proposition~\ref{prop:HFtangent}. The first term is zero since $\E\eta_b(x)=0$ at every $x$, and the second has modulus at most $C e_L^2$ by $N_{16,1/32}(D\eta_b)\le C e_L$ and $N_{8,1/16}(H(\eta_b,\eta_b))\le C e_L^2$. For $g=F_{f,\rho,T}-F_{f,\rho,h}$, the scalar derivative estimates of Lemma~\ref{lem:HFdiff} at lengths $T,h$ imply $\sup_{|b-a|\le1}|g'''(b)|\le C$. The centered difference formula at $0<z<1$ gives
\begin{align*}
 |g'(a)|&\le\frac{|g(a+z)|+|g(a-z)|}{2z}
 +\frac{1}{4z}\int_0^z(z-r)^2\big(|g'''(a+r)|+|g'''(a-r)|\big)\,dr\\
 &\le C(e_L^2/z+z^2).
\end{align*}
Taking $z=e_L^{2/3}$ proves the slope estimate. For the spatial estimate recall $\alpha_h(v)=\E[f'(V_h(0))K_h(0,v)]$ from Lemma~\ref{lem:HFmass}. Then $A_h\eta(x)=\int\alpha_h(v)\eta(x+v)\,dv$, $|\alpha_h(v)|\le 2\|f'\|_\infty G_h(v)$ and $\int\alpha_h=c_h$. The map $y\mapsto-y$ preserves the law of the noise and the constant initial condition. Applying this change of variables in the Picard iterations for $V$ and $K$ gives $\alpha_h(v)=\alpha_h(-v)$ almost everywhere. Write $d_h=\alpha_h-c_hG_h$. Both $\int d_h(v)\,dv=0$ and $\int v d_h(v)\,dv=0$. For $u>0$, $|P_ud_h|_1\le C$ and
\begin{align*}
 P_ud_h(y)&=\int d_h(v)\int_0^1(1-r)\,
 v^\top(\nabla^2G_u)(y-rv)v\,dr\,dv,\\
 |P_ud_h|_1&\le C_d u^{-1}\int |v|^2|d_h(v)|\,dv\le C h/u .
\end{align*}
The conditional mean of $U_T^\rho-a$ at $t_*$ is $P_h\eta$. The centered increment $U_T^\rho-a-P_h\eta$ integrated against $\phi$ has variance bounded by $C h\mathcal M(\phi)/L$ by the stochastic isometry, $|M_s^\rho|\le\|\sigma\|_\infty$ and $\mathfrak r_\rho(P_{T-s}|\phi|,P_{T-s}|\phi|)\le C\mathcal M(\phi)$. For the remaining difference $(d_h*\eta)(\phi)$, use evenness of $d_h$, the isometry over $[0,t_*]$ and Young's inequality at exponents $1,\infty$ to obtain
\begin{align*}
 L\,\E|(d_h*\eta)(\phi)|^2
 &\le \|\sigma\|_\infty^2\int_0^{t_*}\mathfrak r_\rho\big(|(P_ud_h)*\phi|,|(P_ud_h)*\phi|\big)\,du\\
 &\le C\mathcal M(\phi)\int_0^{t_*}\min(1,h^2/u^2)\,du
 \le 2C\mathcal M(\phi)h .
\end{align*}
This term is $\mathcal F_{t_*}$-measurable and orthogonal to the increment just estimated. Summing the bounds and using $\sup_\rho|c_h|<\infty$ proves the result. The estimates for $e_L$ use $\log(1/h)=A\log L$, and the derivative bounds use $\log(1+h/\rho)/L\le C$ for $h\le T$. The constants remain finite for every specified $A$.
\end{proof}

\begin{proof}[Proof of Theorem~\ref{thm:wick}]
	For $\phi\in\mathcal T$, let $\mathscr Q_\rho(x)=L\{\mathfrak c[f(U_T^\rho(x))]-c_{f,\rho}(U_T^\rho(x)-a)\}$, $d_f=\tfrac12F_f''(a)$, $\mathcal Y_T(\phi)={:}Y_T^2{:}(\phi)$ and $g(\phi)=\int_{\mathbb R^d}\phi(x)g(x)\,dx$ for any admissible random field $g$. Write $D_\rho(x)=f(U_T^\rho(x))-\E_+[f(U_T^\rho(x))]$, $\eta=U_{t_*}^\rho-a$, $t_*=T-h$, $h=L^{-4}$ and $e_L=((1+\log L)/L)^{1/2}$. By Proposition~\ref{prop:HFexpansion}, $\E_+[f(U_T^\rho(x))]=F_{f,\rho,h}(a)+A_h\eta(x)+\tfrac12B_h(\eta,\eta)(x)+E_\rho(x)$, where $\sup_x\|E_\rho(x)\|_8\le Ce_L^3$. Since $\E D_\rho(x)=0$, $\E\eta(x)=0$ and $A_h\eta(x)=\int_{\mathbb R^d}\alpha_h(v)\eta(x+v)\,dv$, Lemma~\ref{lem:HFmass} and Fubini's theorem imply $\E[A_h\eta(x)]=\int_{\mathbb R^d}\alpha_h(v)\E[\eta(x+v)]\,dv=0$. Consequently, $\E f(U_T^\rho(x))=F_{f,\rho,h}(a)+\tfrac12\E[B_h(\eta,\eta)(x)]+\E E_\rho(x)$. Using $c_h=F_{f,\rho,h}'(a)$, $c_{f,\rho}=F_{f,\rho,T}'(a)$ and $\mathfrak u_\rho(\phi)=(U_T^\rho-a)(\phi)$, centering yields the exact decomposition
	\begin{align*}
		\mathscr Q_\rho(\phi)-d_f\mathcal Y_T(\phi)
		&=LD_\rho(\phi)+L\mathfrak c[E_\rho(\phi)]+L\big(A_h\eta-c_h(U_T^\rho-a)\big)(\phi)
		+L(c_h-c_{f,\rho})\mathfrak u_\rho(\phi)\\
		&\hspace{1em}+\tfrac12\left\{
		L\mathfrak c[B_h(\eta,\eta)(\phi)]
		-F_f''(a)\mathcal Y_T(\phi)\right\}=:\sum_{j=1}^5\mathcal R_{\rho,j}(\phi).
	\end{align*}
	For $\mathcal M(\phi)=|\phi|_1(|\phi|_1+|\phi|_\infty)$, Propositions~\ref{prop:HFprojection} and~\ref{prop:HFexpansion} give $\|\mathcal R_{\rho,1}(\phi)\|_2^2=L^2\|D_\rho(\phi)\|_2^2\le CLh\|f'\|_\infty^2\mathcal M(\phi)$ and $\|\mathcal R_{\rho,2}(\phi)\|_2\le L\|E_\rho(\phi)\|_2\le L\int_{\mathbb R^d}|\phi(x)|\|E_\rho(x)\|_2\,dx\le C|\phi|_1Le_L^3$. Moreover, Lemma~\ref{lem:HSslope} yields $\|\mathcal R_{\rho,3}(\phi)\|_2^2=L^2\|(A_h\eta-c_h(U_T^\rho-a))(\phi)\|_2^2\le CLh\mathcal M(\phi)$ and $|c_h-c_{f,\rho}|\le Ce_L^{4/3}$. By the stochastic isometry and boundedness of $\sigma$, $L\|\mathfrak u_\rho(\phi)\|_2^2\le\|\sigma\|_\infty^2\int_0^T\mathfrak r_\rho(P_{T-s}|\phi|,P_{T-s}|\phi|)\,ds\le C\mathcal M(\phi)$. Hence $\|\mathcal R_{\rho,4}(\phi)\|_2^2=L^2|c_h-c_{f,\rho}|^2\|\mathfrak u_\rho(\phi)\|_2^2\le CLe_L^{8/3}\mathcal M(\phi)$. Combining these estimates gives
	\begin{align*}
		\sum_{j=1}^4\|\mathcal R_{\rho,j}(\phi)\|_2
		&\le C\left\{
		\sqrt{Lh}\,\mathcal M(\phi)^{1/2}
		+Le_L^3|\phi|_1
		+\sqrt L\,e_L^{4/3}\mathcal M(\phi)^{1/2}
		\right\}\\
		&\le C\mathcal M(\phi)^{1/2}
		\left\{L^{-3/2}+\frac{(1+\log L)^{2/3}}{L^{1/6}}\right\}
		+C|\phi|_1\frac{(1+\log L)^{3/2}}{\sqrt L}\longrightarrow0.
	\end{align*}
	By Proposition~\ref{prop:HShessian}, $\|\mathcal R_{\rho,5}(\phi)\|_2=\tfrac12\|L\mathfrak c[B_h(\eta,\eta)(\phi)]-F_f''(a)\mathcal Y_T(\phi)\|_2\to0$. Therefore, $\|\mathscr Q_\rho(\phi)-d_f\mathcal Y_T(\phi)\|_2\le\sum_{j=1}^5\|\mathcal R_{\rho,j}(\phi)\|_2\to0$, establishing $L\{S_\rho(f,\phi)-c_{f,\rho}\mathfrak u_\rho(\phi)\}\xrightarrow{L^2(\P)}\tfrac12F_f''(a){:}Y_T^2{:}(\phi)$. Furthermore, $\|L\{S_\rho(f,\phi)-c_h\mathfrak u_\rho(\phi)\}-d_f\mathcal Y_T(\phi)\|_2\le\sum_{j\in\{1,2,3,5\}}\|\mathcal R_{\rho,j}(\phi)\|_2\to0$, proving the corresponding assertion with $c_h$ replacing $c_{f,\rho}$. For $a=0$, $\sigma(-v)=\sigma(v)$ and $f(-v)=f(v)$ for every $v\in\mathbb R$, uniqueness of the mild solution implies $U_s^{\rho,-b}(x;W)=-U_s^{\rho,b}(x;-W)$ for $b\in\mathbb R$, $s\in[0,T]$ and $x\in\mathbb R^d$. Since $W\stackrel{d}{=}-W$, we obtain $F_{f,\rho,T}(-b)=\E[f(U_T^{\rho,-b}(0))]=\E[f(-U_T^{\rho,b}(0))]=F_{f,\rho,T}(b)$, whence $c_{f,\rho}=\left.\partial_bF_{f,\rho,T}(b)\right|_{b=0}=0$ for every $\rho>0$. Similarly, $F_f(-b)=\lim_{\rho\downarrow0}F_{f,\rho,T}(-b)=\lim_{\rho\downarrow0}F_{f,\rho,T}(b)=F_f(b)$, implying $b_f=F_f'(0)=0$ and $LS_\rho(f,\phi)\xrightarrow{L^2(\P)}\tfrac12F_f''(0)\mathcal Y_T(\phi)$. For a finite collection $(f_i,\phi_i,g_i)_{1\le i\le m}$ of admissible observables and spatial tests, define $d_i=\tfrac12F_{f_i}''(a)$, $b_i=F_{f_i}'(a)$, $\mathscr Q_{\rho,i}(\phi_i)=L\{S_\rho(f_i,\phi_i)-c_{f_i,\rho}\mathfrak u_\rho(\phi_i)\}$ and $\mathscr X_{\rho,i}(\phi_i)=\sqrt L S_\rho(f_i,\phi_i)$. Let $\boldsymbol V_\rho=(\mathscr Q_{\rho,i}(\phi_i),\mathscr X_{\rho,i}(\phi_i),\sqrt L\,\mathfrak u_\rho(g_i))_{i=1}^m$ and $\boldsymbol V=(d_i\mathcal Y_T(\phi_i),b_iY_T(\phi_i),Y_T(g_i))_{i=1}^m$. The common realization $W^\rho=P_\rho W$, together with Theorem~\ref{thm:ew}, yields
	\begin{align*}
		\E\|\boldsymbol V_\rho-\boldsymbol V\|_{\mathbb R^{3m}}^2
		&=\sum_{i=1}^m\|\mathscr Q_{\rho,i}(\phi_i)
		-d_i\mathcal Y_T(\phi_i)\|_2^2+\sum_{i=1}^m\|\mathscr X_{\rho,i}(\phi_i)
		-b_iY_T(\phi_i)\|_2^2+\sum_{i=1}^m\|\sqrt L\,\mathfrak u_\rho(g_i)
		-Y_T(g_i)\|_2^2
		\longrightarrow0.
	\end{align*}
	For $A_\rho\to A$ and $B_\rho\to B$ in $L^2(\P)$, Cauchy--Schwarz gives $\|A_\rho B_\rho-AB\|_1\le\|A_\rho-A\|_2\|B_\rho\|_2+\|A\|_2\|B_\rho-B\|_2\to0$, since $\sup_{\rho\text{ small}}\|B_\rho\|_2<\infty$. For $\epsilon>0$, write $Y_{T,\epsilon}(x)=(P_\epsilon Y_T)(x)$ and $\mathcal Y_{T,\epsilon}(\phi)=\int_{\mathbb R^d}\phi(x)\mathfrak c[Y_{T,\epsilon}(x)^2]\,dx$. Joint Gaussianity and centering imply $\E[Y_{T,\epsilon}(x)^2Y_T(g)]=0$ and $\E[\mathcal Y_{T,\epsilon}(\phi)Y_T(g)]=0$. By Lemma~\ref{lem:HSchaos}, $\mathcal Y_{T,\epsilon}(\phi)\xrightarrow{L^2(\P)}\mathcal Y_T(\phi)$ and $\E[\mathcal Y_T(\phi_1)\mathcal Y_T(\phi_2)]=2\iint_{\mathbb R^{2d}}\phi_1(x)\phi_2(y)C_T(x-y)^2\,dx\,dy$. Consequently, for $\phi_1,\phi_2,g\in\mathcal T$,
	\begin{align*}
		\lim_{\rho\downarrow0}
		\E[\mathscr Q_{\rho,1}(\phi_1)\mathscr Q_{\rho,2}(\phi_2)]
		&=d_1d_2\E[\mathcal Y_T(\phi_1)\mathcal Y_T(\phi_2)]\\
		&=2d_1d_2\iint_{\mathbb R^{2d}}
		\phi_1(x)\phi_2(y)C_T(x-y)^2\,dx\,dy,\\
		\lim_{\rho\downarrow0}
		\E[\mathscr Q_{\rho,1}(\phi_1)\sqrt L\,\mathfrak u_\rho(g)]
		&=d_1\E[\mathcal Y_T(\phi_1)Y_T(g)]\\
		&=d_1\lim_{\epsilon\downarrow0}
		\E[\mathcal Y_{T,\epsilon}(\phi_1)Y_T(g)]=0.
	\end{align*}
	For the joint moment involving two linear observations, let $Z_\rho(g)=\sqrt L\,\mathfrak u_\rho(g)$. The moment estimate of Proposition~\ref{prop:HFprojection} at the terminal time $T$ gives $\|Z_\rho(g)\|_8^2\le7\|\sigma\|_\infty^2\int_0^T\mathfrak r_\rho(P_{T-s}|g|,P_{T-s}|g|)\,ds\le C\mathcal M(g)$. Since $\|Y_T(g)\|_8^2\le C\mathcal M(g)$ and $\|Z_\rho(g)-Y_T(g)\|_2\to0$, interpolation yields $\|Z_\rho(g)-Y_T(g)\|_4\le\|Z_\rho(g)-Y_T(g)\|_2^{1/3}\|Z_\rho(g)-Y_T(g)\|_8^{2/3}\to0$. For $g_1,g_2\in\mathcal T$, H\"older's inequality implies $\|Z_\rho(g_1)Z_\rho(g_2)-Y_T(g_1)Y_T(g_2)\|_2\le\|Z_\rho(g_1)-Y_T(g_1)\|_4\|Z_\rho(g_2)\|_4+\|Y_T(g_1)\|_4\|Z_\rho(g_2)-Y_T(g_2)\|_4\to0$. Moreover, $\E[Y_{T,\epsilon}(x)Y_T(g_j)]=(P_\epsilon C_T*g_j)(x)$ for $j=1,2$, and the Gaussian fourth-moment identity gives $\E[\mathfrak c[Y_{T,\epsilon}(x)^2]Y_T(g_1)Y_T(g_2)]=2(P_\epsilon C_T*g_1)(x)(P_\epsilon C_T*g_2)(x)$. Since $C_T\ind_{\{|\cdot|\le1\}}\in L^1(\mathbb R^d)$ and $C_T\ind_{\{|\cdot|>1\}}\in L^\infty(\mathbb R^d)$, $\sup_{\epsilon>0}|P_\epsilon(C_T*g_j)|_\infty\le|C_T*g_j|_\infty\le C(|g_j|_1+|g_j|_\infty)<\infty$. Dominated convergence and $\mathcal Y_{T,\epsilon}(\phi_1)\to\mathcal Y_T(\phi_1)$ in $L^2(\P)$ therefore yield
	\begin{align*}
		\lim_{\rho\downarrow0}
		\E[\mathscr Q_{\rho,1}(\phi_1)Z_\rho(g_1)Z_\rho(g_2)]&=d_1\E[\mathcal Y_T(\phi_1)Y_T(g_1)Y_T(g_2)]\\
		&\hspace{1em}=2d_1\lim_{\epsilon\downarrow0}
		\int_{\mathbb R^d}\phi_1(x)
		(P_\epsilon C_T*g_1)(x)(P_\epsilon C_T*g_2)(x)\,dx\\
		&\hspace{1em}=2d_1\int_{\mathbb R^d}
		\phi_1(x)(C_T*g_1)(x)(C_T*g_2)(x)\,dx.
	\end{align*}
	The vanishing mixed covariance $\E[\mathcal Y_T(\phi_1)Y_T(g)]=0$ reflects orthogonality of the first and second homogeneous Wiener chaoses, while the preceding mixed third moment characterizes their dependence through the common noise $W$. Finally, for $\bar\sigma\ne0$ and $|\phi|_1>0$, Proposition~\ref{prop:HSlaw} yields $\operatorname{Var}(\mathcal Y_T(\phi))=2\iint_{\mathbb R^{2d}}\phi(x)\phi(y)C_T(x-y)^2\,dx\,dy>0$ and a non-Gaussian law admitting a density $p_\phi\in C_b^\infty(\mathbb R)$. If $|\{x:\phi(x)>0\}|\,|\{x:\phi(x)<0\}|>0$, then $p_\phi(z)>0$ for every $z\in\mathbb R$, implying $\supp\mathcal L(\mathcal Y_T(\phi))=\mathbb R$.
\end{proof}

\begin{corollary}
Suppose $d_\rho$ is deterministic and $\sqrt L(c_{f,\rho}-d_\rho)\to\gamma\in\mathbb R$. Then
$L\int\phi(x)(\mathfrak c[f(U_T^\rho(x))]-d_\rho(U_T^\rho(x)-a))\,dx
\to \gamma Y_T(\phi)+F_f''(a){{:}Y_T^2{:}(\phi)}/2$ in $L^2$. If $\bar\sigma\ne0$, $|\phi|_1>0$ and $\sqrt L|c_{f,\rho}-d_\rho|\to\infty$, the same family fails to be tight.
\end{corollary}

\begin{remark}
For the choice $d_\rho=F_f'(a)$ the interpolation argument estimates the difference between two finite resolutions in time, $T$ and $h$. The additional estimate $\sqrt L(F'_{f,\rho,T}(a)-F'_f(a))\to0$ would require quantitative information on convergence to the limiting response. Reflection symmetry supplies the equality of these slopes at $a=0$ for all $\rho$, which explains the role of the two even functions in the market example.
\end{remark}

\subsection{The law of a quadratic contrast and its coupling to linear data}

The Gaussian limit and the quadratic limit are functions of the same noise. Their covariance alone does not characterize their joint law. For a bounded open set $O$ outside which the tests vanish almost everywhere, use $E_O=L^2(O,dx)$ with real inner product $\langle\cdot,\cdot\rangle_O$. Extend elements of $E_O$ by zero in integrals over $\mathbb R^d$. Define $\mathcal R_T g(x)=\int_O C_T(x-y)g(y)\,dy$ on $O$, $\mathcal L_\phi g=\phi g$ and $\mathcal K_\phi=\mathcal R_T^{1/2}\mathcal L_\phi\mathcal R_T^{1/2}$. The integral operator is local to the chosen observation set in the sense that its two variables belong to $O$. The covariance $C_T$ inside the integral still comes from the full heat equation on $\mathbb R^d$.

\begin{lemma}\label{lem:HSoperator}
For $\bar\sigma\ne0$, $\mathcal R_T$ is a positive injective Hilbert--Schmidt operator with dense range. There is an isonormal Gaussian process $\mathcal G_O$ on $E_O$ with $Y_T(g)=\mathcal G_O(\mathcal R_T^{1/2}g)$ and
\begin{align*}
 {:}Y_T^2{:}(\phi)
 &=\sum_{j,k\ge1}\langle e_j,\mathcal K_\phi e_k\rangle_O
 \big(\mathcal G_O(e_j)\mathcal G_O(e_k)-\ind_{\{j=k\}}\big),\\
 \langle \mathcal K_\phi,\mathcal K_\psi\rangle_{\mathrm{HS}}
 &=\iint_{O^2}\phi(x)\psi(y)C_T(x-y)^2\,dx\,dy .
\end{align*}
The series converges in $L^2$ over increasing square truncations for every orthonormal basis $(e_j)$ of $E_O$.
\end{lemma}
\begin{proof}
The local integrability estimate in Lemma~\ref{lem:HSchaos} gives $\iint_{O^2}C_T(x-y)^2\,dx\,dy<\infty$. Symmetry of $C_T$ gives self-adjointness. For bounded $g$, positivity follows from $\langle g,\mathcal R_T g\rangle_O=\E|Y_T(g)|^2$. Since $\mathcal R_T$ is bounded, $Y_T$ extends continuously from the dense subspace of bounded elements of $E_O$ into $L^2(\Omega)$. Write $\widehat R(\zeta)=a_d|\zeta|^{2-d}$ for the Fourier transform used above. For $g\in E_O$, $|\widehat g|_\infty\le |O|^{1/2}|g|_2$ and $|\widehat g|_2=(2\pi)^{d/2}|g|_2$, so
\begin{align*}
 \langle g,\mathcal R_T g\rangle_O
 &=\frac{a_d\bar\sigma^2}{(2\pi)^d}
 \int_{\mathbb R^d}|\widehat g(\zeta)|^2|\zeta|^{-d}(1-e^{-T|\zeta|^2})\,d\zeta,\\
 \int_{|\zeta|<1}|\widehat g(\zeta)|^2|\zeta|^{-d}(1-e^{-T|\zeta|^2})\,d\zeta
 &\le T|O||g|_2^2\int_{|\zeta|<1}|\zeta|^{2-d}\,d\zeta<\infty .
\end{align*}
The formula follows first by the noise isometry on smooth tests and then by $L^2(O)$ approximation using the two bounds. Its multiplier is positive almost everywhere, which proves injectivity. The orthogonal complements of the ranges of $\mathcal R_T$ and $\mathcal R_T^{1/2}$ are their null spaces. Hence $\mathcal G_O(\mathcal R_T^{1/2}g)=Y_T(g)$ defines an isometry from a dense linear subspace, and the continuous extension is jointly Gaussian on every finite set by convergence of the characteristic functions. To identify the quadratic form, choose an eigenbasis $(v_j)$ of $\mathcal R_T$ with eigenvalues $\lambda_j>0$. Then
\begin{align*}
 \sum_{j,k}\lambda_j\lambda_k|\langle v_j,\mathcal L_\phi v_k\rangle_O|^2
 &\le\frac12\sum_{j,k}(\lambda_j^2+\lambda_k^2)
 |\langle v_j,\mathcal L_\phi v_k\rangle_O|^2
 \le|\phi|_\infty^2\sum_j\lambda_j^2,\\
 \sum_{j,k\le n}\lambda_j\lambda_k\langle v_j,\mathcal L_\phi v_k\rangle_O
 \langle v_j,\mathcal L_\psi v_k\rangle_O
 &=\iint_{O^2}\phi(x)\psi(y)
 \left(\sum_{j\le n}\lambda_jv_j(x)v_j(y)\right)^2 dx\,dy .
\end{align*}
The truncated kernels converge in $L^2(O^2)$ to $C_T(x-y)$, so their squares converge in $L^1(O^2)$. This proves the Hilbert--Schmidt formula. For a finite symmetric matrix $(a_{jk})$ the centered Gaussian quadratic form has variance $2\sum_{j,k}a_{jk}^2$ by Gaussian pairing. The series in the statement, denoted for the moment by $I_O(\mathcal K_\phi)$, therefore converges in $L^2$ and has variance $2\|\mathcal K_\phi\|_{\mathrm{HS}}^2$. To compare it on the same probability space with ${:}Y_T^2{:}(\phi)$, for $g,k\in E_O$ the identity
\begin{align*}
 \E\big[{{:}Y_T^2{:}(\phi)}Y_T(g)Y_T(k)\big]
 &=2\int_O\phi(x)(\mathcal R_Tg)(x)(\mathcal R_T k)(x)\,dx\\
 &=2\langle\mathcal R_T^{1/2}g,\mathcal K_\phi\mathcal R_T^{1/2}k\rangle_O
\end{align*}
follows from Gaussian pairing with $P_\epsilon Y_T$, then from convergence of the cross kernels $C_{T,\epsilon}(x-y)$ in $L^2(O^2)$. Density of the range of $\mathcal R_T^{1/2}$ and $\|\mathcal G_O(e)\|_4=3^{1/4}|e|_2$ extend this identity to $\mathcal G_O(e_j)\mathcal G_O(e_k)$, with right side $2\langle e_j,\mathcal K_\phi e_k\rangle_O$. Summing over the truncations gives $\E[{{:}Y_T^2{:}(\phi)}I_O(\mathcal K_\phi)]=2\|\mathcal K_\phi\|_{\mathrm{HS}}^2$. The two variances equal the same number by Lemma~\ref{lem:HSchaos}. The difference has zero second moment, establishing the asserted representation for the given basis.
\end{proof}

\begin{proposition}\label{prop:HSlaw}
Assume $\bar\sigma\ne0$ and $\phi\in L^\infty(O)$ is extended by zero with $|\phi|_1>0$. The variable ${:}Y_T^2{:}(\phi)$ is non-Gaussian with a bounded $C^\infty$ density having bounded derivatives of every order. If $\phi$ takes both signs on sets of positive measure, this density is positive on $\mathbb R$. If $\phi\circ\iota=-\phi$ almost everywhere for a Euclidean reflection $\iota$, the law is symmetric. More generally, linearly independent $\phi_1,\ldots,\phi_m$ in $E_O\cap L^\infty(O)$ give a vector $({{:}Y_T^2{:}(\phi_j)})_{1\le j\le m}$ with a bounded smooth density on $\mathbb R^m$ and bounded derivatives of all orders.
\end{proposition}
\begin{proof}
	Suppose $|\{x\in O:\phi(x)>0\}|>0$. Since $\{x\in O:\phi(x)>0\}=\bigcup_{k\ge1}\{x\in O:\phi(x)\ge k^{-1}\}$, there exists $a_+>0$ such that $E_+=\{x\in O:\phi(x)\ge a_+\}$ satisfies $|E_+|>0$. For every $n\in\mathbb N$, nonatomicity of Lebesgue measure gives a measurable partition $E_+=\bigcup_{j=1}^nE_j$, with $E_i\cap E_j=\varnothing$ for $i\ne j$ and $0<|E_j|<\infty$. Define $u_j=|E_j|^{-1/2}\ind_{E_j}$, $1\le j\le n$, so that $\langle u_i,u_j\rangle_O=\ind_{\{i=j\}}$. For $b=(b_1,\ldots,b_n)^\top\in\mathbb R^n$ and $u_b=\sum_{j=1}^nb_ju_j$, we have $|u_b|_2^2=\sum_{j=1}^nb_j^2=|b|^2$ and $\langle u_b,\mathcal L_\phi u_b\rangle_O=\sum_{j=1}^nb_j^2|E_j|^{-1}\int_{E_j}\phi(x)\,dx\ge a_+|b|^2$. By Lemma~\ref{lem:HSoperator}, $\ker\mathcal R_T^{1/2}=\{0\}$ and $\overline{\operatorname{Ran}(\mathcal R_T^{1/2})}=E_O$. For every $\epsilon>0$, choose $w_j\in E_O$ satisfying $|\mathcal R_T^{1/2}w_j-u_j|_2<\epsilon/\sqrt n$, $1\le j\le n$. Writing $w_b=\sum_{j=1}^nb_jw_j$ and $r_b=\mathcal R_T^{1/2}w_b-u_b$, Cauchy--Schwarz gives $|r_b|_2\le|b|(\sum_{j=1}^n|\mathcal R_T^{1/2}w_j-u_j|_2^2)^{1/2}\le\epsilon|b|$. Since $\mathcal K_\phi=\mathcal R_T^{1/2}\mathcal L_\phi\mathcal R_T^{1/2}$ and $\|\mathcal L_\phi\|_{\mathrm{op}}=|\phi|_\infty$, the expansion $\langle w_b,\mathcal K_\phi w_b\rangle_O=\langle u_b,\mathcal L_\phi u_b\rangle_O+2\langle r_b,\mathcal L_\phi u_b\rangle_O+\langle r_b,\mathcal L_\phi r_b\rangle_O$ yields
	\begin{align*}
		|\mathcal R_T^{1/2}w_b-u_b|_2&\le\epsilon|b|,\ \
		\langle w_b,\mathcal K_\phi w_b\rangle_O
		\ge \big(a_+-|\phi|_\infty\epsilon(2+\epsilon)\big)|b|^2 .
	\end{align*}
	Choose $\epsilon\in(0,1)$ satisfying $\gamma_+=a_+-|\phi|_\infty\epsilon(2+\epsilon)>0$. Then $\langle w_b,\mathcal K_\phi w_b\rangle_O\ge\gamma_+|b|^2>0$ for every $b\ne0$, implying $\dim\operatorname{span}\{w_1,\ldots,w_n\}=n$. Let $E_\phi^+=\operatorname{Ran}(\ind_{(0,\infty)}(\mathcal K_\phi))$ denote the positive spectral subspace of the compact self-adjoint operator $\mathcal K_\phi$. If $\dim E_\phi^+<n$, then $\operatorname{span}\{w_1,\ldots,w_n\}\cap(E_\phi^+)^\perp\ne\{0\}$, yielding some $b\ne0$ with $\langle w_b,\mathcal K_\phi w_b\rangle_O\le0$, contradicting $\gamma_+|b|^2>0$. Since $n\in\mathbb N$ is arbitrary, $\dim E_\phi^+=\infty$. Applying the same argument to $-\phi$ and using $\mathcal K_{-\phi}=-\mathcal K_\phi$ gives $\dim\operatorname{Ran}(\ind_{(-\infty,0)}(\mathcal K_\phi))=\infty$ for $|\{x\in O:\phi(x)<0\}|>0$. Consequently, $\operatorname{rank}(\mathcal K_\phi)=\infty$ for every $\phi\in L^\infty(O)$ satisfying $|\phi|_1>0$. Let $(\theta_j)_{j\ge1}$ denote the nonzero eigenvalues of $\mathcal K_\phi$, counted with multiplicities, and $(e_j)_{j\ge1}$ the corresponding orthonormal eigenvectors. Since $N_j=\mathcal G_O(e_j)$ and $\E[N_iN_j]=\langle e_i,e_j\rangle_O=\ind_{\{i=j\}}$, we have $N_j\stackrel{\mathrm{i.i.d.}}{\sim}\mathcal N(0,1)$. Completing $(e_j)_{j\ge1}$ by an orthonormal basis of $\ker\mathcal K_\phi$, Lemma~\ref{lem:HSoperator} yields $\mathcal Y_\phi:={:}Y_T^2{:}(\phi)=\sum_{j\ge1}\theta_j(N_j^2-1)$ in $L^2(\P)$, with $\sum_{j\ge1}\theta_j^2=\|\mathcal K_\phi\|_{\mathrm{HS}}^2<\infty$ and $\E[\mathcal Y_\phi^2]=2\sum_{j\ge1}\theta_j^2>0$. For $1\le k\le n$, write $S_{k,n}=\sum_{j=k}^n\theta_j(N_j^2-1)$. Independence, $\E[(N_j^2-1)^2]=2$ and $\E[(N_j^2-1)^4]=60$ imply $\E[S_{k,n}^4]=60\sum_{j=k}^n\theta_j^4+24\sum_{k\le i<j\le n}\theta_i^2\theta_j^2=12(\sum_{j=k}^n\theta_j^2)^2+48\sum_{j=k}^n\theta_j^4$. Hence $\sup_{n\ge k}\|S_{k,n}\|_4^4\le60(\sum_{j\ge k}\theta_j^2)^2\to0$ as $k\to\infty$, establishing convergence of the series in $L^4(\P)$. The fourth cumulant satisfies $\operatorname{cum}_4(\mathcal Y_\phi)=\E[\mathcal Y_\phi^4]-3(\E[\mathcal Y_\phi^2])^2=48\sum_{j\ge1}\theta_j^4>0$, excluding Gaussianity of $\mathcal Y_\phi$. For linearly independent $\phi_1,\ldots,\phi_m\in E_O\cap L^\infty(O)$, define $\boldsymbol{\mathcal Y}=(\mathcal Y_{\phi_1},\ldots,\mathcal Y_{\phi_m})^\top$, $\Phi(\xi)=\E[\exp(i\langle\xi,\boldsymbol{\mathcal Y}\rangle)]$, $\xi\in\mathbb R^m$, and $\phi_u=\sum_{j=1}^mu_j\phi_j$ for $u\in\mathbb S^{m-1}$. By linearity, $\langle u,\boldsymbol{\mathcal Y}\rangle=\mathcal Y_{\phi_u}$ and $\mathcal K_{\phi_u}=\sum_{j=1}^mu_j\mathcal K_{\phi_j}$. Let $s_1(u)\ge s_2(u)\ge\cdots>0$ denote the singular values of $\mathcal K_{\phi_u}$, counted with multiplicities. For $N\sim\mathcal N(0,1)$ and $\theta,t\in\mathbb R$, direct Gaussian integration gives $\E[e^{it\theta(N^2-1)}]=e^{-it\theta}(1-2it\theta)^{-1/2}$ and $|\E[e^{it\theta(N^2-1)}]|=(1+4t^2\theta^2)^{-1/4}$. Applying this identity to the finite spectral sums and passing to the limit in $L^2(\P)$ yields, for $t\ge0$ and $u,v\in\mathbb S^{m-1}$,
	\begin{align*}
		|\Phi(tu)|
		&=\prod_{j\ge1}(1+4t^2s_j(u)^2)^{-1/4}
		\le(1+4t^2s_n(u)^2)^{-n/4},\\
		|s_n(u)-s_n(v)|
		&\le\|\mathcal K_{\phi_u}-\mathcal K_{\phi_v}\|_{\mathrm{op}}
		\le |u-v|\left(\sum_{j=1}^m\|\mathcal K_{\phi_j}\|_{\mathrm{HS}}^2\right)^{1/2}.
	\end{align*}
	The second inequality follows from $s_n(u)=\inf_{\operatorname{rank}(A)<n}\|\mathcal K_{\phi_u}-A\|_{\mathrm{op}}$, $\|\mathcal K_{\phi_u}-\mathcal K_{\phi_v}\|_{\mathrm{op}}\le\|\mathcal K_{\phi_u}-\mathcal K_{\phi_v}\|_{\mathrm{HS}}$ and Cauchy--Schwarz. Linear independence of $(\phi_j)_{j=1}^m$ implies $\phi_u\ne0$ for every $u\in\mathbb S^{m-1}$, whence $\operatorname{rank}(\mathcal K_{\phi_u})=\infty$ and $s_n(u)>0$ for every $n\ge1$. Continuity of $u\mapsto s_n(u)$ and compactness of $\mathbb S^{m-1}$ give $\gamma_n=\inf_{u\in\mathbb S^{m-1}}s_n(u)>0$. Consequently, $|\Phi(\xi)|\le(1+4\gamma_n^2|\xi|^2)^{-n/4}$ for every $\xi\in\mathbb R^m$. For $k\ge0$ and $n>2(m+k)$, polar integration yields $\int_{\mathbb R^m}(1+|\xi|^k)|\Phi(\xi)|\,d\xi\le|\mathbb S^{m-1}|\int_0^\infty(1+r^k)r^{m-1}(1+4\gamma_n^2r^2)^{-n/4}\,dr<\infty$. Fourier inversion gives $p_{\boldsymbol{\mathcal Y}}(x)=(2\pi)^{-m}\int_{\mathbb R^m}e^{-i\langle\xi,x\rangle}\Phi(\xi)\,d\xi$, and for every multi-index $\alpha\in\mathbb N_0^m$, $\partial^\alpha p_{\boldsymbol{\mathcal Y}}(x)=(2\pi)^{-m}\int_{\mathbb R^m}(-i\xi)^\alpha e^{-i\langle\xi,x\rangle}\Phi(\xi)\,d\xi$, with $\|\partial^\alpha p_{\boldsymbol{\mathcal Y}}\|_\infty\le(2\pi)^{-m}\int_{\mathbb R^m}|\xi|^{|\alpha|}|\Phi(\xi)|\,d\xi<\infty$. Hence $p_{\boldsymbol{\mathcal Y}}\in C_b^\infty(\mathbb R^m)$, including the scalar case $m=1$. Suppose now that $|\{\phi>0\}|\,|\{\phi<0\}|>0$. Choose six distinct indices $j_1^+,j_2^+,j_3^+,j_1^-,j_2^-,j_3^-$ satisfying $\theta_{j_l^+}>0>\theta_{j_l^-}$ for $1\le l\le3$. Define $\lambda_l^\pm=|\theta_{j_l^\pm}|$, $X_\pm=\sum_{l=1}^3\lambda_l^\pm N_{j_l^\pm}^2$ and $a_\pm=\sum_{l=1}^3\lambda_l^\pm$. For $\lambda>0$, the density of $\lambda N^2$ is $g_\lambda(x)=\ind_{\{x>0\}}(2\pi\lambda x)^{-1/2}\exp\{-x/(2\lambda)\}$. Independence gives $p_\pm=g_{\lambda_1^\pm}*g_{\lambda_2^\pm}*g_{\lambda_3^\pm}$, with $p_\pm(x)>0$ for every $x>0$ and $p_\pm(x)=0$ for $x\le0$. Taking $c_\pm=(2\max_{1\le l\le3}\lambda_l^\pm)^{-1}$ and $\mathcal S_x=\{(u,v)\in(0,\infty)^2:u+v<x\}$, we obtain $p_\pm(x)\le C_\pm e^{-c_\pm x}\iint_{\mathcal S_x}[uv(x-u-v)]^{-1/2}\,du\,dv=C_\pm e^{-c_\pm x}x^{1/2}\Gamma(1/2)^3/\Gamma(3/2)$ for $x>0$. The substitution $(u,v)=(xr,xs)$ and dominated convergence on $\mathcal S_1$ yield $p_\pm\in C_b(\mathbb R)$, with $p_\pm(x)=O(x^{1/2})$ as $x\downarrow0$ and $p_\pm(x)=O(x^{1/2}e^{-c_\pm x})$ as $x\to\infty$. For $X=X_+-X_--a_++a_-$, the density $p_X(x)=\int_{\mathbb R}p_+(x+a_+-a_-+y)p_-(y)\,dy$ satisfies $0<p_X(x)\le\|p_+\|_\infty$ for every $x\in\mathbb R$, since the integrand is strictly positive on $\{y>\max(0,-x-a_++a_-)\}$. Writing $\mathcal V=\mathcal Y_\phi-X$, independence of the Gaussian coordinates gives $X\perp\!\!\!\perp\mathcal V$ and $p_{\mathcal Y_\phi}(x)=\int_{\mathbb R}p_X(x-y)\,\mathcal L(\mathcal V)(dy)>0$ for every $x\in\mathbb R$. Continuity of the convolution and uniqueness of the continuous density obtained by Fourier inversion imply $\supp\mathcal L(\mathcal Y_\phi)=\mathbb R$. Finally, let $\iota:\mathbb R^d\to\mathbb R^d$ be a Euclidean reflection satisfying $\phi\circ\iota=-\phi$ almost everywhere. Since $|\iota(x)-\iota(y)|=|x-y|$, rotational invariance and spatial stationarity yield $C_T(\iota(x)-\iota(y))=C_T(x-y)$ and $((P_\epsilon Y_T)(\iota(x)))_{x\in\mathbb R^d}\stackrel{d}{=}((P_\epsilon Y_T)(x))_{x\in\mathbb R^d}$ for every $\epsilon>0$. Defining $\mathcal Y_{\phi,\epsilon}=\int_{\mathbb R^d}\phi(x)\mathfrak c[(P_\epsilon Y_T)(x)^2]\,dx$, the change of variables $y=\iota(x)$, $|\det D\iota|=1$ and $\iota^{-1}=\iota$ give $\mathcal Y_{\phi,\epsilon}\stackrel{d}{=}\int_{\mathbb R^d}\phi(\iota(y))\mathfrak c[(P_\epsilon Y_T)(y)^2]\,dy=-\mathcal Y_{\phi,\epsilon}$. By Lemma~\ref{lem:HSchaos}, $\mathcal Y_{\phi,\epsilon}\xrightarrow{L^2(\P)}\mathcal Y_\phi$ as $\epsilon\downarrow0$, establishing $\mathcal Y_\phi\stackrel{d}{=}-\mathcal Y_\phi$ and $p_{\mathcal Y_\phi}(x)=p_{\mathcal Y_\phi}(-x)$ for every $x\in\mathbb R$.
\end{proof}

\begin{corollary}
Suppose $\bar\sigma\ne0$ and $O$ is a ball centered at the origin. For a bounded radial weight $k>0$ almost everywhere in $O$ and $\phi(x)=k(x)\sgn(x_1)\ind_O(x)$, the function $b\mapsto\P({{:}Y_T^2{:}(\phi)}\le b)$ is smooth, strictly increasing and equal to $1/2$ at $b=0$. For every $r>0$,
$\sup_b\P(|{{:}Y_T^2{:}(\phi)}-b|\le r)\le 2r\sup_x p_\phi(x)$, where $p_\phi$ is its density.
\end{corollary}

\begin{proposition}\label{prop:HSmixed}
For $\bar\sigma\ne0$, let $g_1,\ldots,g_m\in E_O$ and let $\phi$ be bounded and zero almost everywhere outside $O$. The vector $(Y_T(g_i))_{1\le i\le m}$ is independent of ${:}Y_T^2{:}(\phi)$ exactly when $\phi\,\mathcal R_T g_i=0$ almost everywhere for each $i$. In all cases $\E[Y_T(g_i){{:}Y_T^2{:}(\phi)}]=0$. If $h_g=\mathcal R_T^{1/2}g$ for $g\in E_O$, the mixed fourth moment satisfies
\begin{align*}
 \operatorname{Cov}\big(Y_T(g)^2,({{:}Y_T^2{:}(\phi)})^2\big)
 &=8|\mathcal K_\phi h_g|_2^2\\
 &=8\int_{O^2}\phi(x)(\mathcal R_Tg)(x)C_T(x-y)\phi(y)(\mathcal R_Tg)(y)\,dx\,dy .
\end{align*}
\end{proposition}
\begin{proof}
	Let $(e_j)_{j\ge1}$ be an orthonormal eigenbasis of the compact self-adjoint operator $\mathcal K_\phi=\mathcal R_T^{1/2}\mathcal L_\phi\mathcal R_T^{1/2}$ on $E_O=L^2(O)$, including an orthonormal basis of $\ker\mathcal K_\phi$. Define $h_g=\mathcal R_T^{1/2}g$, $a_j=\langle h_g,e_j\rangle_O$, $\theta_j=\langle e_j,\mathcal K_\phi e_j\rangle_O$ and $N_j=\mathcal G_O(e_j)$. Since $\E[N_jN_k]=\langle e_j,e_k\rangle_O=\ind_{\{j=k\}}$, the sequence $(N_j)_{j\ge1}$ consists of independent $\mathcal N(0,1)$ random variables. By Parseval's identity, $\sum_{j\ge1}a_j^2=|h_g|_2^2=\langle g,\mathcal R_Tg\rangle_O<\infty$ and $\sum_{j\ge1}\theta_j^2=\|\mathcal K_\phi\|_{\mathrm{HS}}^2<\infty$. For $n\ge1$, write $A_n=\sum_{j=1}^na_jN_j$, $B_n=\sum_{j=1}^n\theta_j(N_j^2-1)$, $A=Y_T(g)$ and $B={:}Y_T^2{:}(\phi)$. Lemma~\ref{lem:HSoperator} and Proposition~\ref{prop:HSlaw} yield $A_n\xrightarrow{L^4(\P)}A$ and $B_n\xrightarrow{L^4(\P)}B$. Indeed, $\|A-A_n\|_4^4=3(\sum_{j>n}a_j^2)^2\to0$ and $\|B-B_n\|_4^4=12(\sum_{j>n}\theta_j^2)^2+48\sum_{j>n}\theta_j^4\to0$. For $j\ne k$, invariance of the joint Gaussian law under $N_j\mapsto-N_j$ and $B_n(N_1,\ldots,-N_j,\ldots,N_n)=B_n(N_1,\ldots,N_j,\ldots,N_n)$ imply $\E[N_jN_kB_n^2]=-\E[N_jN_kB_n^2]=0$ and $\E[N_jB_n]=-\E[N_jB_n]=0$. Consequently, $\E[A_nB_n]=\sum_{j=1}^na_j\E[N_jB_n]=0$ and $\operatorname{Cov}(A,B)=\lim_{n\to\infty}\E[A_nB_n]=0$. Moreover, $A_n^2-\E A_n^2=\sum_{j=1}^na_j^2(N_j^2-1)+2\sum_{1\le j<k\le n}a_ja_kN_jN_k$, whence $\operatorname{Cov}(A_n^2,B_n^2)=\sum_{j=1}^na_j^2\E[(N_j^2-1)B_n^2]$. For $1\le j\le n$, define $B_{n,j}=B_n-\theta_j(N_j^2-1)=\sum_{1\le k\le n,k\ne j}\theta_k(N_k^2-1)$. Then $B_{n,j}$ and $N_j$ are independent, $\E B_{n,j}=0$, $\E B_{n,j}^2=2\sum_{1\le k\le n,k\ne j}\theta_k^2$ and $\E(N_j^2-1)=0$. Using $\E N_j^2=1$, $\E N_j^4=3$, $\E N_j^6=15$ and $\E(N_j^2-1)^3=\E N_j^6-3\E N_j^4+3\E N_j^2-1=15-9+3-1=8$, we obtain
	\begin{align*}
		\E[(N_j^2-1)B_n^2]
		&=\theta_j^2\E(N_j^2-1)^3
		+2\theta_j\E(N_j^2-1)^2\E B_{n,j}
		+\E(N_j^2-1)\E B_{n,j}^2=8\theta_j^2,\\
		\operatorname{Cov}(A_n^2,B_n^2)
		&=8\sum_{j\le n}\theta_j^2a_j^2 .
	\end{align*}
	Since $\|A_n^2-A^2\|_2\le\|A_n-A\|_4(\|A_n\|_4+\|A\|_4)\to0$ and $\|B_n^2-B^2\|_2\le\|B_n-B\|_4(\|B_n\|_4+\|B\|_4)\to0$, Cauchy-Schwarz yields $|\E[A_n^2B_n^2]-\E[A^2B^2]|\le\|A_n^2-A^2\|_2\|B_n\|_4^2+\|A\|_4^2\|B_n^2-B^2\|_2\to0$. Therefore, $\operatorname{Cov}(A^2,B^2)=8\sum_{j\ge1}\theta_j^2a_j^2=8|\mathcal K_\phi h_g|_2^2$. The identities $\mathcal R_T^{1/2}h_g=\mathcal R_Tg$ and $\mathcal K_\phi h_g=\mathcal R_T^{1/2}(\phi\,\mathcal R_Tg)$ imply $$\operatorname{Cov}(A^2,B^2)=8|\mathcal R_T^{1/2}(\phi\,\mathcal R_Tg)|_2^2=8\langle\phi\,\mathcal R_Tg,\mathcal R_T(\phi\,\mathcal R_Tg)\rangle_O=8\iint_{O^2}\phi(x)\phi(y)(\mathcal R_Tg)(x)(\mathcal R_Tg)(y)C_T(x-y)\,dx\,dy.$$ By injectivity of $\mathcal R_T^{1/2}$, $\operatorname{Cov}(A^2,B^2)=0$ if and only if $\mathcal K_\phi h_g=0$, equivalently $\phi\,\mathcal R_Tg=0$ almost everywhere on $O$. For $\boldsymbol Y=(Y_T(g_1),\ldots,Y_T(g_m))^\top$, independence of $\boldsymbol Y$ and $B$ implies $\operatorname{Cov}(Y_T(g_i)^2,B^2)=8|\mathcal K_\phi h_{g_i}|_2^2=0$ for every $1\le i\le m$, yielding $\phi\,\mathcal R_Tg_i=0$ almost everywhere. Conversely, suppose $\phi\,\mathcal R_Tg_i=0$ for all $1\le i\le m$. Then $h_{g_i}\in\ker\mathcal K_\phi$ and $\theta_j\langle h_{g_i},e_j\rangle_O=\langle\mathcal K_\phi h_{g_i},e_j\rangle_O=0$ for every $j\ge1$. Define $\mathcal J_0=\{j\ge1:\theta_j=0\}$, $\mathcal J_1=\{j\ge1:\theta_j\ne0\}$ and $\mathcal F_l=\sigma(N_j:j\in\mathcal J_l)$ for $l\in\{0,1\}$. The representations $Y_T(g_i)=\sum_{j\in\mathcal J_0}\langle h_{g_i},e_j\rangle_ON_j$ and $B=\sum_{j\in\mathcal J_1}\theta_j(N_j^2-1)$ in $L^2(\P)$ imply $\sigma(\boldsymbol Y)\subseteq\mathcal F_0$ and $\sigma(B)\subseteq\mathcal F_1$ up to completion. Since $\mathcal J_0\cap\mathcal J_1=\varnothing$ and $(N_j)_{j\ge1}$ are independent, $\mathcal F_0$ and $\mathcal F_1$ are independent, establishing independence of $\boldsymbol Y$ and $B$. For an explicit characterization of the joint law, let $b=(b_1,\ldots,b_m)^\top\in\mathbb R^m$, $g=\sum_{i=1}^mb_ig_i$, $h_g=\sum_{i=1}^mb_ih_{g_i}$ and $a_j=\sum_{i=1}^mb_i\langle h_{g_i},e_j\rangle_O$. For $t\in\mathbb R$, completion of squares gives $\E[\exp\{ia_jN_j+it\theta_j(N_j^2-1)\}]=(2\pi)^{-1/2}e^{-it\theta_j}\int_{\mathbb R}\exp\{-\tfrac12(1-2it\theta_j)x^2+ia_jx\}\,dx=e^{-it\theta_j}(1-2it\theta_j)^{-1/2}\exp\{-a_j^2/[2(1-2it\theta_j)]\}$. Independence of $(N_j)_{1\le j\le n}$ and $L^2$ convergence of $(A_n,B_n)$ give
	\begin{align*}
		&\E\exp\big(iY_T(g)+it{{:}Y_T^2{:}(\phi)}\big)=\exp\!\left(-\frac12\sum_j\frac{a_j^2}{1-2it\theta_j}\right)
		\prod_j\frac{\exp(-it\theta_j)}{\sqrt{1-2it\theta_j}} .
	\end{align*}
	The branch of $(1-2it\theta_j)^{1/2}$ is chosen continuously in $t\in\mathbb R$ with value $1$ at $t=0$. Since $|1-2it\theta_j|=(1+4t^2\theta_j^2)^{1/2}\ge1$, $\sum_{j\ge1}|a_j^2/(1-2it\theta_j)|\le\sum_{j\ge1}a_j^2=|h_g|_2^2<\infty$. Furthermore, $\theta_j\to0$ implies the existence of $j_0(t)\in\mathbb N$ satisfying $|2t\theta_j|\le1/2$ for $j\ge j_0(t)$. The logarithmic expansion $-it\theta_j-\tfrac12\log(1-2it\theta_j)=\tfrac12\sum_{k\ge2}(2it\theta_j)^k/k$ gives $|-it\theta_j-\tfrac12\log(1-2it\theta_j)|\le Ct^2\theta_j^2$ for $j\ge j_0(t)$. Hence $\sum_{j\ge j_0(t)}|-it\theta_j-\tfrac12\log(1-2it\theta_j)|\le Ct^2\|\mathcal K_\phi\|_{\mathrm{HS}}^2<\infty$, establishing convergence of the infinite product independently of the ordering of the eigenvalues. For $|h_g|_2>0$, define $e=h_g/|h_g|_2$ and choose an orthonormal basis $(\widetilde e_j)_{j\ge1}$ of $E_O$ satisfying $\widetilde e_1=e$. Writing $\widetilde N_j=\mathcal G_O(\widetilde e_j)$ and $K_{jk}=\langle\widetilde e_j,\mathcal K_\phi\widetilde e_k\rangle_O$, Lemma~\ref{lem:HSoperator} yields $Y_T(g)=|h_g|_2\widetilde N_1$ and $B=\lim_{n\to\infty}\sum_{j,k\le n}K_{jk}(\widetilde N_j\widetilde N_k-\ind_{\{j=k\}})$ in $L^2(\P)$. Independence of the Gaussian coordinates implies $\E[\widetilde N_j\widetilde N_k-\ind_{\{j=k\}}\mid\widetilde N_1]=\ind_{\{j=k=1\}}(\widetilde N_1^2-1)$. Since $\sigma(Y_T(g))=\sigma(\widetilde N_1)$ and $\|\E[X\mid\widetilde N_1]\|_2\le\|X\|_2$, passage to the limit under conditional expectation gives
	\begin{align*}
		\E[{{:}Y_T^2{:}(\phi)}\mid Y_T(g)]
		&=\langle e,\mathcal K_\phi e\rangle_O
		\left(\frac{Y_T(g)^2}{|h_g|_2^2}-1\right),\\
		\langle e,\mathcal K_\phi e\rangle_O
		&=|h_g|_2^{-2}\int_O\phi(x)(\mathcal R_T g)(x)^2\,dx .
	\end{align*}
	The conditional mean depends on the scalar quadratic form $\langle e,\mathcal K_\phi e\rangle_O=\sum_{j\ge1}\theta_j|\langle e,e_j\rangle_O|^2$, while $|\mathcal K_\phi e|_2^2=\sum_{j\ge1}\theta_j^2|\langle e,e_j\rangle_O|^2$. For a sign-changing spectrum, cancellation among the terms of the first series permits $\langle e,\mathcal K_\phi e\rangle_O=0$ with $|\mathcal K_\phi e|_2^2>0$. Consequently, $\E[B\mid Y_T(g)]=0$ may coexist with $\operatorname{Cov}(Y_T(g)^2,B^2)=8|h_g|_2^2|\mathcal K_\phi e|_2^2>0$. Finally, if $h_{g_i}\in\ker\mathcal K_\phi$ for every $1\le i\le m$, then $h_g\in\ker\mathcal K_\phi$ for every $b\in\mathbb R^m$, giving $\sum_{j\ge1}a_j^2/(1-2it\theta_j)=\sum_{j\in\mathcal J_0}a_j^2=|h_g|_2^2$. The joint characteristic function consequently factorizes as $\E[e^{i\langle b,\boldsymbol Y\rangle+itB}]=e^{-|h_g|_2^2/2}\E[e^{itB}]=\E[e^{i\langle b,\boldsymbol Y\rangle}]\E[e^{itB}]$ for every $(b,t)\in\mathbb R^m\times\mathbb R$, completing the characterization of independence.
\end{proof}

\begin{example}
	Take $g=k\ind_O$ and $\phi(x)=g(x)\sgn(x_1)$ in the preceding corollary. The kernel $C_T$ is strictly positive away from zero and radial. Hence $\mathcal R_Tg$ is positive and radial on $O$. Reflection gives $\int_O \phi(\mathcal R_Tg)^2=0$, so $\E[Y_T(g)^2{{:}Y_T^2{:}(\phi)}]=0$. Still $\phi\,\mathcal R_Tg$ is nonzero on a set of positive measure, and the covariance of the squares in Proposition~\ref{prop:HSmixed} is strictly positive. Data on total output and a difference of two regional responses can therefore have vanishing moments of orders two and three across these two measurements without being independent. Write $R_0$ for the radius of $O$, $A=Y_T(g)$ for total output and $B={:}Y_T^2{:}(\phi)$ for the regional contrast. Spatial reflection and the change $W\mapsto-W$ give $(A,B)\overset{d}{=}(A,-B)\overset{d}{=}(-A,B)$, so $\E[AB]=\E[A^2B]=\E[AB^2]=0$.
	
	\begingroup
	\interlinepenalty=10000
	To obtain the curve in Figure~\ref{fig:regional-reflection}(b), let $\sigma_A=|h_g|_2>0$, $e=h_g/\sigma_A$ and $X=A/\sigma_A=\mathcal G_O(e)$. Since $\langle e,\mathcal K_\phi e\rangle_O=\sigma_A^{-2}\int_O\phi(\mathcal R_Tg)^2\,dx=0$, Lemma~\ref{lem:HSoperator} applied in an orthonormal basis beginning with $e$ gives $B=2X\,\mathcal G_O(\mathcal K_\phi e)+B_\perp$, where $B_\perp$ is the centered quadratic term on $e^\perp$. The pair $(\mathcal G_O(\mathcal K_\phi e),B_\perp)$ is independent of $X$ and its components are orthogonal in $L^2(\P)$. Hence $\E[B\mid X]=0$ and, for $\gamma=4|\mathcal K_\phi e|_2^2>0$, $\operatorname{Var}(B\mid X=t)=\operatorname{Var}(B)+\gamma(t^2-1)$. Since $X\sim\mathcal N(0,1)$, $\operatorname{Cov}(A^2,B^2)=\sigma_A^2\gamma\operatorname{Var}(X^2)=2\sigma_A^2\gamma>0$.
	\par\endgroup
	\begin{figure}[H]
		\centering
		\begin{tikzpicture}[>=Stealth,font=\small,line cap=round,line join=round]
			\definecolor{regionInk}{HTML}{21394B}
			\definecolor{regionSea}{HTML}{006378}
			\definecolor{regionRust}{HTML}{A84018}
			\definecolor{regionMist}{HTML}{DCEFF0}
			\definecolor{regionSand}{HTML}{FBE3D0}
			\tikzset{region axis/.style={->,regionInk,line width=.65pt},
				region head/.style={font=\small\bfseries,text=regionInk},
				region tick/.style={font=\footnotesize,text=regionInk,inner sep=2pt}}
			% (a) Normalized section through the centre of O.
			\node[region head] at (0,3.26) {(a) Reflection across $x_1=0$};
			\draw[regionInk!23] (3.72,-2.86)--(3.72,3.43);
			\fill[regionSand] (0,2.18) arc (90:270:2.18)--cycle;
			\fill[regionMist] (0,-2.18) arc (-90:90:2.18)--cycle;
			\draw[regionInk,line width=.85pt] (0,0) circle (2.18);
			\draw[region axis] (-2.62,0)--(2.75,0)
			node[above left,inner sep=1.8pt,xshift=15pt,yshift=6pt] {$x_1/R_0$};
			\draw[region axis] (0,-2.57)--(0,2.69)
			node[right,inner sep=5pt] {$x_2/R_0$};
			\foreach \sg in {-1,1}{
				\draw[regionInk] (2.18*\sg,-.065)--(2.18*\sg,.065);
				\draw[regionInk] (-.065,2.18*\sg)--(.065,2.18*\sg);
			}
			\node[region tick,below left] at (-2.18,0) {$-1$};
			\node[region tick,below right] at (2.18,0) {$1$};
			\node[region tick,above left] at (0,2.18) {$1$};
			\node[region tick,below left] at (0,-2.18) {$-1$};
			\node[region tick,below left] at (0,0) {$0$};
			\draw[regionInk,<->,dashed,line width=.65pt] (-1.07,.84)--(1.07,.84);
			\fill[regionRust] (-1.22,.84) circle (2.4pt)
			node[above=3pt,text=regionRust] {$\iota x$};
			\fill[regionSea] (1.22,.84) circle (2.4pt)
			node[above=3pt,text=regionSea] {$x$};
			\node[regionRust] at (-.99,-.79) {$\phi<0$};
			\node[regionSea] at (.99,-.79) {$\phi>0$};
			% (b) Exact conditional variance shift, in units of gamma.
			\node[region head] at (8.26,3.26) {(b) Change in conditional variance};
			\begin{scope}[shift={(8.26,-.60)},x=1.52cm,y=.94cm]
				\foreach \level in {-1,1,2,3}
				\draw[regionInk!14,line width=.4pt] (-2.24,\level)--(2.18,\level);
				\foreach \abscissa in {-2,-1,0,1,2}
				\draw[regionInk!13,line width=.4pt] (\abscissa,-1.40)--(\abscissa,3);
				\fill[regionMist] (-2,0)-- plot[domain=-2:-1,samples=41]
				(\x,{\x*\x-1})--cycle;
				\fill[regionMist] (2,0)-- plot[domain=2:1,samples=41]
				(\x,{\x*\x-1})--cycle;
				\fill[regionSand] plot[domain=-1:1,samples=81] (\x,{\x*\x-1})--cycle;
				\draw[regionInk!78,densely dashed,line width=.65pt] (-2.24,0)--(2.18,0);
				\draw[region axis] (-2.24,-1.40)--(2.34,-1.40);
				\draw[region axis] (-2.24,-1.40)--(-2.24,3.39)
				node[above right,inner sep=1pt] {$v(t)$};
				\foreach \level in {-1,0,1,2,3}
				\draw[regionInk] (-2.24,\level)--(-2.29,\level)
				node[left,region tick] {$\level$};
				\foreach \abscissa in {-2,-1,0,1,2}
				\draw[regionInk] (\abscissa,-1.40)--(\abscissa,-1.48)
				node[below,region tick] {$\abscissa$};
				\node[regionInk] at (0,-2.16) {$t=A/\sigma_A$};
				\draw[regionSea,line width=1.3pt] plot[domain=-2:-1,samples=41] (\x,{\x*\x-1});
				\draw[regionRust,line width=1.3pt] plot[domain=-1:1,samples=81] (\x,{\x*\x-1});
				\draw[regionSea,line width=1.3pt] plot[domain=1:2,samples=41] (\x,{\x*\x-1});
				\foreach \abscissa in {-1,1}
				\filldraw[fill=white,draw=regionInk,line width=1pt] (\abscissa,0) circle[radius=2.15pt];
				\fill[regionRust] (0,-1) circle[radius=2.2pt];
				\node[regionInk,fill=white,inner sep=3pt] at (0,1.60) {$v(t)=t^2-1$};
			\end{scope}
		\end{tikzpicture}
		\caption[Reflection and the conditional variance of the regional contrast]{%
			\textbf{Reflection and conditional variance.}
			In (a), the horizontal and vertical axes give $x_1/R_0$ and $x_2/R_0$ on the slice $x_3=\cdots=x_d=0$. The integrand $\phi(\mathcal R_Tg)^2$ takes opposite values at $x$ and $\iota x=(-x_1,x_2,\ldots,x_d)$. In (b), the horizontal axis gives standardized output $t=A/\sigma_A$ and the vertical axis gives $v(t)=[\operatorname{Var}(B\mid X=t)-\operatorname{Var}(B)]/\gamma$. Above the dashed line, $|t|>1$ and the conditional variance exceeds the unconditional variance.}
		\label{fig:regional-reflection}
	\end{figure}
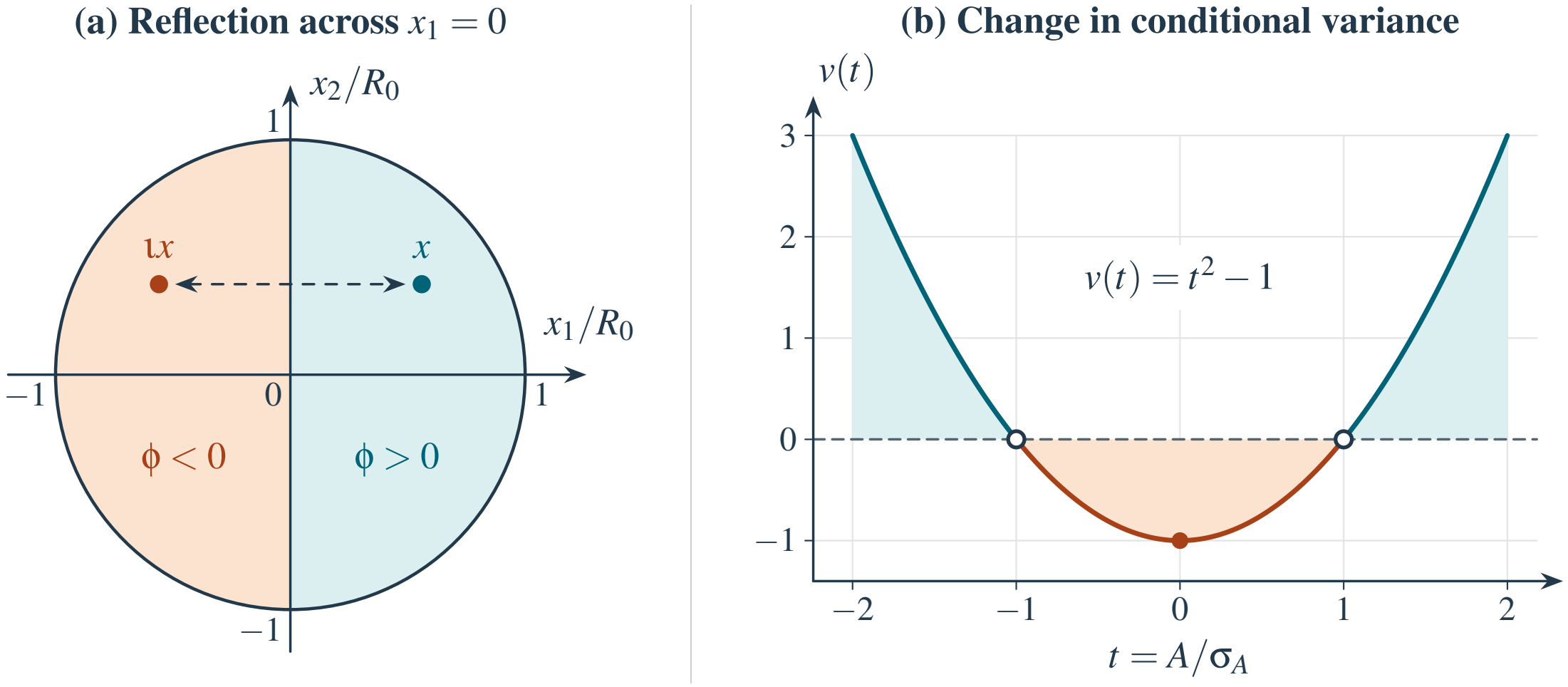
\end{example}

\subsection{Measurements supported on sets of zero volume}

A signed measure can describe an average along an interface between trading regions. A bound in terms of $|\phi|_\infty$ deteriorates under concentration near that interface. We give a version of the quadratic limit with estimates on pairwise distances between measurement points. For a finite signed measure $\mu$ of compact support, let $|\mu|$ be its variation, $\|\mu\|=|\mu|(\mathbb R^d)$ and $g(\mu)=\int g\,d\mu$. For $j=1,2$, $0<\alpha<2$, define
\begin{align*}
 \mathfrak L_j(\mu)
 &=\iint\big(1+\ell_T(x-y)^j\big)\,|\mu|(dx)|\mu|(dy),
 &\ell_T(z)&=\log(1+T/|z|^2),\\
 \mathfrak E_\alpha(\mu)
 &=\iint\big(1+|x-y|^{-\alpha}\big)\,|\mu|(dx)|\mu|(dy).
\end{align*}
All kernels at the origin are assigned value $+\infty$. We have $\mathfrak L_1(\mu)\le 2\mathfrak L_2(\mu)\le C_{\alpha,T}\mathfrak E_\alpha(\mu)$. For $\mathfrak L_2(\mu)<\infty$, define ${:}Y_T^2{:}(\mu)$ by the $L^2$ limit of the regularized integrals in Lemma~\ref{lem:HSchaos}. Its covariance formula follows by dominated convergence against $|\mu|\otimes|\mu|$. For two such measures the mixed integral is finite by Cauchy-Schwarz for the positive definite kernels $\ell_T$ and $\ell_T^2$ established below.

\begin{lemma}\label{lem:HSlog}
Assume $\mathfrak L_2(\mu)<\infty$. In $\mathcal I_\rho,\mathcal B_\rho,\mathcal C_\rho$ replace $\phi(x)\,dx$ by $\mu(dx)$ and denote the resulting quantities by adding $\mu$ as a subscript. Uniformly over $v,w$,
\begin{align*}
 \|\mathcal I_{\rho,\mu}(v,w)\|_2^2
 &\le C\mathfrak L_2(\mu),\\
 \|\mathcal B_{\rho,\mu}(v,w)\|_2^2
 &\le CL^{-1}\log^2\!\big(1+T/(\rho+|v-w|^2)\big)\,\mathfrak L_1(\mu),\\
 L^2\left\|\int\mathfrak c[B_h(\eta,\eta)(x)]\,\mu(dx)\right\|_2^2
 &\le C\mathfrak L_2(\mu).
\end{align*}
In the last bound $h=L^{-A}$ with $A\ge4$ constant.
\end{lemma}
\begin{proof}
For $u>0$, $(u+|z|^2)^{-1}=\int_0^\infty e^{-u r}e^{-r|z|^2}\,dr$. Integration in $u$ gives $\ell_T(z)=\int_0^\infty (1-e^{-Tr})e^{-r|z|^2}\,dr/r$. Truncating $r$ to $[1/n,n]$ gives continuous bounded positive definite kernels $\ell_{T,n}$ by the Fourier transform of a Gaussian. The same property holds for their squares by the product $e^{-r|z|^2}e^{-s|z|^2}=e^{-(r+s)|z|^2}$. For finite positive $\lambda,\xi$ and $j=1,2$, Cauchy--Schwarz in the quadratic form for $1+\ell_{T,n}^j$ gives, by monotone convergence,
$\sup_b\iint(1+\ell_T(x-y+b)^j)\,\lambda(dx)\xi(dy)  \le\mathfrak L_j(\lambda)^{1/2}\mathfrak L_j(\xi)^{1/2}$.
Here translation leaves both quadratic forms on the right unchanged. More explicitly let $K_n=1+\ell_{T,n}^j$ and $I_n(\lambda,\xi)=\iint K_n(x-y)\,\lambda(dx)\xi(dy)$. For every $c\in\mathbb R$,
$0\le I_n(\lambda-c\,\tau_b\xi,\lambda-c\,\tau_b\xi)  = I_n(\lambda,\lambda)-2c I_n(\lambda,\tau_b\xi)+c^2 I_n(\xi,\xi)$.
Minimization in $c$ gives the estimate even when the marginals are singular with respect to Lebesgue measure. If $I_n(\xi,\xi)=0$, then $\xi=0$ by $\xi\ge0$, $K_n\ge1$ and the result holds directly. The same computation for $\ell_{T,n}^j$ without the constant gives the mixed bound needed for the covariance of the tested squares. In the covariance calculation of Lemma~\ref{lem:HSbracket}, the four differences $u_i-u_j$ can therefore be kept arbitrary. The squared norm of $\int\mathfrak c[\mathcal S_s(x+u)]\,\mu(dx)$ is bounded by $C\mathfrak L_1(\mu)/L$. More precisely, for the displaced coefficient pair with shifts $u_1,u_2$ the absolute covariance integral is at most $CL^{-1}\sum_{i,j=1}^2\iint(1+\ell_T(x-y+u_i-u_j))\,|\mu|(dx)|\mu|(dy)$. Each term is finite by taking $\lambda=\xi=|\mu|$ in the translated inequality. This also shows that the apparent infinite values on the translated diagonals lie on sets of zero $|\mu|\otimes|\mu|$ mass. Minkowski's inequality against the same nonnegative kernel in $s,u_1,u_2$ proves the bound on $\mathcal B_{\rho,\mu}$. For the ordered integral use the isometry directly, preserving the common shift $w$ on both outer heat kernels. Since $\sup_x\|M_{t_*-r}(x+v)\|_2^2\le C\log((t_*+\rho)/(r+\rho))$, the resulting estimate is
\begin{align*}
 \|\mathcal I_{\rho,\mu}(v,w)\|_2^2
 &\le C\iint|\mu|(dx)|\mu|(dy)
 \int_0^{t_*}\log\!\left(\frac{t_*+\rho}{r+\rho}\right)P_{2(r+\rho)}R(x-y)\,dr,\\
 \int_0^{t_*}\log\!\left(\frac{t_*+\rho}{r+\rho}\right)P_{2(r+\rho)}R(z)\,dr
 &\le C\int_0^T\frac{\log(T/r)}{r+|z|^2}\,dr
 \le C(1+\ell_T(z)^2).
\end{align*}
For the last inequality, if $a=|z|^2<T$, integration over $(0,a)$ contributes at most $a^{-1}\int_0^a\log(T/r)\,dr=1+\log(T/a)$, and integration over $(a,T)$ contributes at most $\log^2(T/a)/2$. If $a\ge T$ the integral is bounded by $T/a\le1$. This proves the first bound. For the last estimate, integrate both ordered integrals against $|\nu_h|$ using its bounded mass. On $|v-w|\ge \sqrt h\,L^{-4}$ the norm of the bracket is bounded by $C(1+\log L)L^{-1/2}\mathfrak L_1(\mu)^{1/2}$, with $C$ depending on $A$. On the remaining strip its norm is at most $C\sqrt L\,\mathfrak L_1(\mu)^{1/2}$ and the strip has variation at most $C L^{-2}$ by Proposition~\ref{prop:HShessian}. The integral of the bracket against $|\nu_h|$ tends to zero in the norm estimate. Combining the bounds using $L\mathfrak c[B_h(\eta,\eta)(\mu)]=\int\mathcal C_{\rho,\mu}\,d\nu_h$ proves the assertion. This identity follows from Lemma~\ref{lem:HStensor} at each location and Fubini against $|\mu|$, with the bound $C L\|\mu\|\sup_x\|\eta(x)\|_4^2$ sufficient for the exchange at each $\rho>0$.
\end{proof}

\begin{lemma}\label{lem:HSmeasure}
Suppose $\mathfrak E_\alpha(\mu)<\infty$, $0<\alpha<2$, and $A\ge4$. For $h=L^{-A}$ and the centered field $\mathscr Q_\rho$ of the proof of Theorem~\ref{thm:wick},
\begin{align*}
 &\left\|\mathscr Q_\rho(\mu)-\tfrac12 L\mathfrak c[B_h(\eta,\eta)(\mu)]\right\|_2\le C\left\{(Lh^{\alpha/2})^{1/2}\mathfrak E_\alpha(\mu)^{1/2}
 +Le_L^3\|\mu\|+\sqrt L e_L^{4/3}\mathfrak L_1(\mu)^{1/2}\right\}.
\end{align*}
The factor $Lh^{\alpha/2}$ tends to zero if $A>2/\alpha$.
\end{lemma}
\begin{proof}
For $0<r\le T$, $P_{2(r+\rho)}R(z)\le C(r+|z|^2)^{-1}\le C r^{\alpha/2-1}|z|^{-\alpha}$ by $(r+|z|^2)\ge r^{1-\alpha/2}|z|^\alpha$. Lemma~\ref{lem:HFmall}, applied to the final interval in the martingale representation, gives for $D_\rho=f(U_T^\rho)-\E_+f(U_T^\rho)$,
\begin{align*}
 \|D_\rho(\mu)\|_2^2
 &\le CL^{-1}\iint|\mu|(dx)|\mu|(dy)
 \int_0^hP_{2(r+\rho)}R(x-y)\,dr\le C_\alpha L^{-1}h^{\alpha/2}\mathfrak E_\alpha(\mu).
\end{align*}
The same estimate follows for $(U_T^\rho-a-P_h\eta)(\mu)$ by the isometry with $|\sigma|\le\|\sigma\|_\infty$. Integration over $(0,T)$ instead of $(0,h)$ gives $\|(U_T^\rho-a)(\mu)\|_2^2\le CL^{-1}\mathfrak L_1(\mu)$ since $\int_0^T(r+|z|^2)^{-1}\,dr=\ell_T(z)$. The slope error is therefore bounded by the last term in the statement via Lemma~\ref{lem:HSslope}. For the displacement error, retain $d_h$ from that lemma. We claim $|P_u d_h(z)|\le C\min(1,h/u)G_{4(u+h)}(z)$ for $0<u\le T$. Indeed, $|d_h(v)|\le C G_h(v)$ and convolution gives $C G_{u+h}(z)$ for $u\le h$. If $u\ge h$, the vanishing moments of $d_h$ and $|\nabla^2G_u(z)|\le C u^{-1}G_{2u}(z)$ give
\begin{align*}
 |P_u d_h(z)|
 &\le C u^{-1}\int_0^1\int |v|^2G_h(v)G_{2u}(z-rv)\,dv\,dr\\
 &\le C(h/u)\int_0^1 G_{2u+2hr^2}(z)\,dr
 \le C(h/u)G_{4(u+h)}(z).
\end{align*}
The second line uses $|v|^2G_h(v)\le C hG_{2h}(v)$ and $2u\le2u+2hr^2\le 4(u+h)\le8u$. By evenness and the isometry the earlier part of the displacement error satisfies
\begin{align*}
 L\|(d_h*\eta)(\mu)\|_2^2
 &\le C\!\int_0^{t_*}\!\!\min(1,h^2/u^2)\!
 \iint (P_{8(u+h)+2\rho}R)(x-y)\,|\mu|(dx)|\mu|(dy)\,du\\
 &\le C\mathfrak E_\alpha(\mu)
 \left(\int_0^h u^{\alpha/2-1}\,du+h^2\int_h^\infty u^{\alpha/2-3}\,du\right).
\end{align*}
Each use of stochastic Fubini here follows at $\rho>0$ from $\|\mu\|<\infty$ and $R_\rho\le C/\rho$. The pointwise Taylor error contributes at most $CL e_L^3\|\mu\|$ by Proposition~\ref{prop:HFexpansion}. Inserting these estimates in the decomposition of Theorem~\ref{thm:wick} with $\phi(x)\,dx$ replaced by $\mu(dx)$ proves the bound, including uniformity over signed measures of bounded energy. Only the estimate of the final interval and the spatial displacement of the linear term use a positive power of the separation. More explicitly, the two time factors are bounded by
\begin{align*}
 \int_0^h r^{\alpha/2-1}\,dr&=(2/\alpha)h^{\alpha/2},\ 
 \int_h^\infty h^2 r^{\alpha/2-3}\,dr=(2-\alpha/2)^{-1}h^{\alpha/2}.
\end{align*}
The first coefficient diverges as $\alpha\downarrow0$, so this argument does not justify replacing $\mathfrak E_\alpha$ by the logarithmic energy in the full estimate. The Hessian estimate itself uses the smaller weight $1+\ell_T^2$.
\end{proof}

\begin{proposition}\label{prop:HSmoving}
Let $\mu_\rho$ be deterministic signed measures supported on a common compact set $K$, converging weakly against continuous functions on $K$ to $\mu$. Assume $\sup_\rho\mathfrak E_\alpha(\mu_\rho)<\infty$ for some $0<\alpha<2$. Then $\mathscr Q_\rho(\mu_\rho)\to F_f''(a){{:}Y_T^2{:}(\mu)}/2$ in $L^2$. For all compactly supported signed measures and all sufficiently small $\rho$,
$\|\mathscr Q_\rho(\mu)\|_2^2\le C_{\alpha}\mathfrak E_\alpha(\mu)$
with a constant independent of the compact set.
\end{proposition}
\begin{proof}
	Let $0<\alpha<2$, $A>\max\{4,2/\alpha\}$, $h=L^{-A}$, $t_*=T-h$ and $\mathcal E_*=\sup_\rho\mathfrak E_\alpha(\mu_\rho)<\infty$. Since $\|\mu_\rho\|^2\le\mathfrak E_\alpha(\mu_\rho)$ and $\mathfrak L_1(\mu_\rho)\le2\mathfrak L_2(\mu_\rho)\le C_{\alpha,T}\mathfrak E_\alpha(\mu_\rho)$, Lemmas~\ref{lem:HSlog} and~\ref{lem:HSmeasure} yield $\|\mathscr Q_\rho(\mu_\rho)\|_2^2\le C_\alpha\mathfrak E_\alpha(\mu_\rho)$ and $\|\mathscr Q_\rho(\mu_\rho)-\tfrac12L\mathfrak c[B_h(\eta,\eta)(\mu_\rho)]\|_2\le C_{\alpha,T}\mathcal E_*^{1/2}\{L^{1/2-A\alpha/4}+Le_L^3+\sqrt L e_L^{4/3}\}=o(1)$, with $C_\alpha$ independent of $K$. It remains to establish $L\mathfrak c[B_h(\eta,\eta)(\mu_\rho)]\xrightarrow{L^2(\P)}F_f''(a){:}Y_T^2{:}(\mu)$. Since $\sup_\rho|\mu_\rho|(K)\le\mathcal E_*^{1/2}$ and $K$ is compact, every sequence $\rho_n\downarrow0$ admits a subsequence $(\rho_{n_j})_{j\ge1}$ satisfying $|\mu_{\rho_{n_j}}|\Rightarrow\lambda$ for some finite positive measure $\lambda$ on $K$. For every $g\in C(K)$, $|\int_Kg\,d\mu|=\lim_{j\to\infty}|\int_Kg\,d\mu_{\rho_{n_j}}|\le\lim_{j\to\infty}\int_K|g|\,d|\mu_{\rho_{n_j}}|=\int_K|g|\,d\lambda$, implying $|\mu|\le\lambda$. For $m\ge1$, let $K_{\alpha,m}(x,y)=\min\{m,1+|x-y|^{-\alpha}\}\in C(K^2)$. The convergence $|\mu_{\rho_{n_j}}|^{\otimes2}\Rightarrow\lambda^{\otimes2}$ gives $\iint K_{\alpha,m}(x,y)\,\lambda(dx)\lambda(dy)=\lim_{j\to\infty}\iint K_{\alpha,m}(x,y)\,|\mu_{\rho_{n_j}}|(dx)|\mu_{\rho_{n_j}}|(dy)\le\liminf_{j\to\infty}\mathfrak E_\alpha(\mu_{\rho_{n_j}})$. Monotone convergence as $m\to\infty$ yields $\mathfrak E_\alpha(\mu)\le\mathfrak E_\alpha(\lambda)\le\liminf_{j\to\infty}\mathfrak E_\alpha(\mu_{\rho_{n_j}})\le\mathcal E_*$. For arbitrary deterministic sequences $v_\rho,w_\rho\in\mathbb R^d$ satisfying $|v_\rho|+|w_\rho|\to0$, stochastic Fubini gives $\mathcal I_{\rho,\mu_\rho}(v_\rho,w_\rho)=\int_0^{t_*}\int P_\rho(M_s^\rho A_s^\rho)(z)\,W(ds,dz)$, where
	\begin{align*}
		A_s^\rho(z)
		&=\int_K G_{t_*-s}(z-x-w_\rho)M_s(x+v_\rho)\,\mu_\rho(dx),\\
		A_s(z)
		&=\int_K G_{T-s}(z-x)Z_s(x)\,\mu(dx).
	\end{align*}
	For $0<s<T$, the proof of Lemma~\ref{lem:HSito} yields $\Delta_{\rho,s}=\sup_{x\in\mathbb R^d}\|M_s(x+v_\rho)-Z_s(x)\|_2\to0$. Moreover, $\E|Z_s(x)-Z_s(y)|^2=2\bar\sigma^2\int_0^s\{(P_{2(T-r)}R)(0)-(P_{2(T-r)}R)(x-y)\}\,dr\to0$ as $|x-y|\to0$, since $\inf_{0\le r\le s}(T-r)=T-s>0$. Consequently, $F_{s,z}(x)=G_{T-s}(z-x)Z_s(x)\in C(K;L^2(\Omega))$. For $\epsilon>0$, compactness of $K$ yields $x_1,\ldots,x_m\in K$ and a continuous partition of unity $\{\psi_j\}_{j=1}^m\subset C(K)$ satisfying $0\le\psi_j\le1$, $\sum_{j=1}^m\psi_j=1$ and $\sup_{x\in K}\|F_{s,z}(x)-\sum_{j=1}^m\psi_j(x)F_{s,z}(x_j)\|_2\le\epsilon$. Hence $\|\int_KF_{s,z}\,d(\mu_\rho-\mu)\|_2\le\epsilon(\|\mu_\rho\|+\|\mu\|)+\sum_{j=1}^m\|F_{s,z}(x_j)\|_2|\int_K\psi_j\,d(\mu_\rho-\mu)|$, so $\limsup_{\rho\downarrow0}\|\int_KF_{s,z}\,d(\mu_\rho-\mu)\|_2\le2\epsilon\mathcal E_*^{1/2}$. Letting $\epsilon\downarrow0$, using $\Delta_{\rho,s}\to0$ and $\sup_{x\in K}|G_{t_*-s}(z-x-w_\rho)-G_{T-s}(z-x)|\to0$, we obtain
	\begin{align*}
		\|A_s^\rho(z)-A_s(z)\|_2
		&\le\|\mu_\rho\||G_{t_*-s}|_\infty\Delta_{\rho,s}
		+\left\|\int_K F_{s,z}\,d(\mu_\rho-\mu)\right\|_2\\
		&\phantom{\le}+\|\mu_\rho\|\sup_x\|Z_s(x)\|_2
		\sup_{x\in K}|G_{t_*-s}(z-x-w_\rho)-G_{T-s}(z-x)|
		\longrightarrow0 .
	\end{align*}
	For $L\ge L_0(s)$, $t_*-s\ge(T-s)/2$, $|w_\rho|\le1$ and $\sup_x\|M_s(x)\|_2^2\le C\log((t_*+\rho)/(t_*-s+\rho))\le C_{s,T}$. Compactness of $K$ and the Gaussian kernel estimate imply $\|A_s^\rho(z)\|_2+\|A_s(z)\|_2\le C_{s,K}\mathcal E_*^{1/2}\exp(-c_{s,T}|z|^2)$. Writing $D_s^\rho(z)=\|A_s^\rho(z)-A_s(z)\|_2$, the bounds $R_\rho(z-z')\le C R(z-z')$ and $|M_s^\rho|\le\|\sigma\|_\infty$ give $\E\|P_\rho(M_s^\rho(A_s^\rho-A_s))\|_R^2\le C\|\sigma\|_\infty^2\iint R(z-z')D_s^\rho(z)D_s^\rho(z')\,dz\,dz'\to0$ by dominated convergence, since $\iint|z-z'|^{-2}\exp\{-c_{s,T}(|z|^2+|z'|^2)\}\,dz\,dz'<\infty$ for $d>2$. To establish $\E\|P_\rho(M_s^\rho A_s)-\bar\sigma A_s\|_R^2\to0$, let $\epsilon>0$ and approximate $Z_s$ on $K$ by $Z_s^{(\epsilon)}(x)=\sum_{j=1}^{m_\epsilon}\psi_j^{(\epsilon)}(x)\xi_j^{(\epsilon)}$, where $\psi_j^{(\epsilon)}\in C(K)$, $\xi_j^{(\epsilon)}\in L^\infty(\Omega)$ and $\sup_{x\in K}\|Z_s(x)-Z_s^{(\epsilon)}(x)\|_2\le\epsilon$. Such an approximation follows from $Z_s\in C(K;L^2(\Omega))$, a finite continuous partition of unity and $\|\xi-\xi\ind_{\{|\xi|\le n\}}\|_2\to0$ for $\xi\in L^2(\Omega)$. Define $k_{j,s}^{(\epsilon)}(z)=\int_KG_{T-s}(z-x)\psi_j^{(\epsilon)}(x)\,\mu(dx)$ and $A_s^{(\epsilon)}(z)=\sum_{j=1}^{m_\epsilon}\xi_j^{(\epsilon)}k_{j,s}^{(\epsilon)}(z)$. Then $|k_{j,s}^{(\epsilon)}|_1+|k_{j,s}^{(\epsilon)}|_\infty\le(1+|G_{T-s}|_\infty)\|\mu\||\psi_j^{(\epsilon)}|_\infty<\infty$ and $\|A_s(z)-A_s^{(\epsilon)}(z)\|_2\le\epsilon P_{T-s}|\mu|(z)\le C_{s,K}\epsilon\exp(-c_{s,T}|z|^2)$. The deterministic estimate in the proof of Lemma~\ref{lem:HSrandom} yields
	\begin{align*}
		&\left(\E\|P_\rho(M_s^\rho A_s^{(\epsilon)})
		-\bar\sigma A_s^{(\epsilon)}\|_R^2\right)^{1/2}\\
		&\le\sum_{j=1}^{m_\epsilon}\|\xi_j^{(\epsilon)}\|_\infty
		\left(\E\|P_\rho(M_s^\rho k_{j,s}^{(\epsilon)})
		-\bar\sigma k_{j,s}^{(\epsilon)}\|_R^2\right)^{1/2}
		\longrightarrow0 .
	\end{align*}
	The preceding Gaussian majorant gives $\sup_\rho\E\|P_\rho(M_s^\rho(A_s-A_s^{(\epsilon)}))\|_R^2+\bar\sigma^2\E\|A_s-A_s^{(\epsilon)}\|_R^2\le C_{s,K}\epsilon^2$. Consequently, $\limsup_{\rho\downarrow0}\E\|P_\rho(M_s^\rho A_s)-\bar\sigma A_s\|_R^2\le C_{s,K}\epsilon^2$, and $\epsilon\downarrow0$ yields $\E\|P_\rho(M_s^\rho A_s^\rho)-\bar\sigma A_s\|_R^2\to0$. For $0<b<T$ and $L\ge L_0(b)$, $\inf_{0\le s\le b}(t_*-s)\ge(T-b)/2$ and $\sup_{0\le s\le b}\sup_x\{\|M_s(x)\|_2^2+\|Z_s(x)\|_2^2\}\le C_{b,T}$. Hence $\sup_{0\le s\le b}\{\E\|P_\rho(M_s^\rho A_s^\rho)\|_R^2+\bar\sigma^2\E\|A_s\|_R^2\}\le C_{b,T}\mathcal E_*$, and dominated convergence gives $\int_0^b\E\|P_\rho(M_s^\rho A_s^\rho)-\bar\sigma A_s\|_R^2\,ds\to0$. For $b<s<t_*$, write $r=t_*-s$. The estimates $\log((t_*+\rho)/(r+\rho))\le\log(T/r)$ and $(P_{2(r+\rho)}R)(x-y)\le C(r+|x-y|^2)^{-1}\le Cr^{\alpha/2-1}|x-y|^{-\alpha}$, together with Lemmas~\ref{lem:HSlog} and~\ref{lem:HSmeasure}, yield
	\begin{align*}
		\int_b^{t_*}\E\|P_\rho(M_s^\rho A_s^\rho)\|_R^2\,ds
		&\le C\mathfrak E_\alpha(\mu_\rho)\int_0^{T-b}r^{\alpha/2-1}\log(T/r)\,dr\\
		&\le C_{\alpha,T}\mathfrak E_\alpha(\mu_\rho)(T-b)^{\alpha/2}
		\big(1+\log(T/(T-b))\big).
	\end{align*}
	Indeed, $\int_0^a r^{\alpha/2-1}\log(T/r)\,dr=(2/\alpha)a^{\alpha/2}\{\log(T/a)+2/\alpha\}$ for $0<a\le T$. Similarly, $\bar\sigma^2\int_b^T\E\|A_s\|_R^2\,ds\le C_{\alpha,T}\mathfrak E_\alpha(\mu)(T-b)^{\alpha/2}\{1+\log(T/(T-b))\}\to0$ as $b\uparrow T$. For $b<T$, It\^o's formula and stochastic Fubini give $\int_K\mathfrak c[Z_b(x)^2]\,\mu(dx)=2\bar\sigma\int_0^b\int A_s(z)\,W(ds,dz)$. Since $\E[Z_b(x)Z_{b'}(y)]=\bar\sigma^2\int_0^{b\wedge b'}(P_{2(T-r)}R)(x-y)\,dr\to C_T(x-y)$ as $b,b'\uparrow T$ for $x\ne y$, Gaussian pairing and $\iint\ell_T(x-y)^2\,|\mu|(dx)|\mu|(dy)\le C_{\alpha,T}\mathfrak E_\alpha(\mu)<\infty$ extend the covariance calculation of Lemma~\ref{lem:HSchaos} to $\mu$. Therefore $\int_K\mathfrak c[Z_b(x)^2]\,\mu(dx)\xrightarrow{L^2(\P)}{:}Y_T^2{:}(\mu)=2\bar\sigma\int_0^T\int A_s(z)\,W(ds,dz)$. Writing $\mathcal Y_\mu={:}Y_T^2{:}(\mu)$, the stochastic isometry and the preceding tail estimates imply $\limsup_{\rho\downarrow0}\|\mathcal I_{\rho,\mu_\rho}(v_\rho,w_\rho)-\mathcal Y_\mu/2\|_2^2\le C_{\alpha,T}\mathcal E_*(T-b)^{\alpha/2}\{1+\log(T/(T-b))\}$, which vanishes as $b\uparrow T$. Since $a_\rho=\sqrt h\,L=L^{1-A/2}\downarrow0$, the sequential criterion of Lemma~\ref{lem:HSito} gives $\Delta_\rho=\sup_{|v|+|w|\le a_\rho}\|\mathcal I_{\rho,\mu_\rho}(v,w)-\mathcal Y_\mu/2\|_2\to0$. Let $\mathcal D_\rho=\{(v,w)\in\mathbb R^{2d}:|v|+|w|\le a_\rho\}$. Proposition~\ref{prop:HShessian} yields $|\nu_h|(\mathcal D_\rho^c)\le C\sqrt h/a_\rho=C/L$ and $\sup_h|\nu_h|(\mathbb R^{2d})\le C$. Lemma~\ref{lem:HSlog} gives $\sup_{\rho,v,w}\|\mathcal I_{\rho,\mu_\rho}(v,w)\|_2\le C_{\alpha,T}\mathcal E_*^{1/2}$ and $\int\|\mathcal B_{\rho,\mu_\rho}(v,w)\|_2\,|\nu_h|(dv,dw)\le C_{\alpha,T,A}\mathcal E_*^{1/2}(1+\log L)/\sqrt L=o(1)$. Using $\mathcal C_{\rho,\mu_\rho}(v,w)=\mathcal I_{\rho,\mu_\rho}(v,w)+\mathcal I_{\rho,\mu_\rho}(w,v)+\mathcal B_{\rho,\mu_\rho}(v,w)$ and $L\mathfrak c[B_h(\eta,\eta)(\mu_\rho)]=\iint\mathcal C_{\rho,\mu_\rho}(v,w)\,\nu_h(dv,dw)$, we conclude that
	\begin{align*}
		&\left\|L\mathfrak c[B_h(\eta,\eta)(\mu_\rho)]
		-F_f''(a)\mathcal Y_\mu\right\|_2\\
		&\le2|\nu_h|(\mathcal D_\rho)\Delta_\rho
		+C_{\alpha,T}\mathcal E_*^{1/2}|\nu_h|(\mathcal D_\rho^c)
		+\iint\|\mathcal B_{\rho,\mu_\rho}(v,w)\|_2\,|\nu_h|(dv,dw)\\
		&\phantom{\le}+|\nu_h(\mathbb R^{2d})-F_f''(a)|\,\|\mathcal Y_\mu\|_2
		\longrightarrow0 ,
	\end{align*}
	since $\nu_h(\mathbb R^{2d})=F''_{f,\rho,h}(a)\to F_f''(a)$ by Lemma~\ref{lem:HFmass}. Combining this convergence with the initial compensation estimate yields $\|\mathscr Q_\rho(\mu_\rho)-\tfrac12F_f''(a){:}Y_T^2{:}(\mu)\|_2\to0$. The extraction $|\mu_{\rho_{n_j}}|\Rightarrow\lambda$ establishes only $\mathfrak E_\alpha(\mu)\le\mathcal E_*<\infty$, and every subsequent estimate holds along the original sequence $\rho\downarrow0$.
\end{proof}

\begin{example}
Let $k_0$ be bounded and compactly supported on $\mathbb R^{d-1}$. Define $\mu_\epsilon(g)=\int g(\epsilon,z)k_0(z)\,dz$ for continuous $g$, and $\nu_\epsilon=(\mu_\epsilon+\mu_{-\epsilon})/2$. For $0<\alpha<\min(2,d-1)$,
$\iint |(\epsilon,z)-(\epsilon',z')|^{-\alpha}|k_0(z)k_0(z')|\,dz\,dz'
\le |k_0|_1(|k_0|_1+|k_0|_\infty\int_{|y|\le1}|y|^{-\alpha}\,dy)$,
with the last integral taken in $\mathbb R^{d-1}$. For every $\epsilon_\rho\to0$, Proposition~\ref{prop:HSmoving} identifies the same limit for $\mathscr Q_\rho(\nu_{\epsilon_\rho})$ and $\mathscr Q_\rho(\mu_{\epsilon_\rho})$, and gives $\mathscr Q_\rho(\mu_{\epsilon_\rho}-\mu_{-\epsilon_\rho})\to0$. There is no restriction relating $\epsilon_\rho$ to the noise length $\sqrt\rho$. A point mass has infinite logarithmic energy and is excluded from this conclusion.
\end{example}

\subsection{Spatial resolution of the quadratic response}

We use the norm and the cutoffs of Proposition~\ref{prop:HFdistribution}. For $\chi$ bounded with compact support let $\mathscr V^\chi(g)={{:}Y_T^2{:}(\chi g)}$ on smooth compactly supported tests $g$. The construction below identifies a version on the space of distributions. For $u>0$ write $q_{u,z}(x)=G_u(z-x)\chi(x)$ and $\mathscr V^\chi_u(z)={{:}Y_T^2{:}(q_{u,z})}$. Smoothing is applied after forming the centered product. This order differs from squaring the smoothed field, whose centering depends on $u$.

\begin{proposition}\label{prop:HSdistribution}
For every $\beta>0$, $\mathscr V^\chi$ has an $H^{-\beta}(\mathbb R^d)$-valued realization. On the common noise space
\begin{align*}
 &\E\|\chi\mathscr X_\rho-b_f\chi Y_T\|_{H^{-\beta}}^2
 +\E\|\chi\mathscr Q_\rho-\tfrac12 F_f''(a)\mathscr V^\chi\|_{H^{-\beta}}^2
 \longrightarrow0,\\
 &\sup_{\rho\text{ small}}\E\|\chi\mathscr Q_\rho\|_{H^{-\beta}}^2
 +\E\|\mathscr V^\chi\|_{H^{-\beta}}^2\le C_\beta|\chi|_2^2 .
\end{align*}
\end{proposition}
\begin{proof}
	Let $\beta>0$, $0<\alpha<\min\{2,2\beta\}$, $u>0$, $z\in\mathbb R^d$ and $\mu_{u,z}(dx)=q_{u,z}(x)\,dx=G_u(z-x)\chi(x)\,dx$. Proposition~\ref{prop:HSmoving}, Lemma~\ref{lem:HSchaos} and $\mathfrak L_2(\mu_{u,z})\le C_\alpha\mathfrak E_\alpha(\mu_{u,z})$ yield $\sup_{0<\rho<\rho_0}\E|\mathscr Q_\rho(q_{u,z})|^2+\E|\mathscr V^\chi_u(z)|^2\le C_\alpha\mathfrak E_\alpha(\mu_{u,z})$. Since $\int_{\mathbb R^d}G_u(z-x)G_u(z-y)\,dz=G_{2u}(x-y)$, $\int_{\mathbb R^d}|\chi(x)\chi(x-b)|\,dx\le|\chi|_2|\chi(\cdot-b)|_2=|\chi|_2^2$ and $G_{2u}(b)=(2u)^{-d/2}G_1(b/\sqrt{2u})$, Tonelli's theorem gives
	\begin{align*}
		\int\mathfrak E_\alpha(\mu_{u,z})\,dz
		&=\iint|\chi(x)\chi(y)|G_{2u}(x-y)(1+|x-y|^{-\alpha})\,dx\,dy\le|\chi|_2^2\left(1+(2u)^{-\alpha/2}\int G_1(b)|b|^{-\alpha}\,db\right),\\
		&\int_0^\infty u^{\beta-1}e^{-u}(1+u^{-\alpha/2})\,du
		=\Gamma(\beta)+\Gamma(\beta-\alpha/2)<\infty .
	\end{align*}
	Moreover, $\int_{\mathbb R^d}G_1(b)|b|^{-\alpha}\,db=2^{-\alpha/2}\Gamma((d-\alpha)/2)/\Gamma(d/2)<\infty$ for $\alpha<2<d$. Writing $\lambda_\beta(du)=\Gamma(\beta)^{-1}u^{\beta-1}e^{-u}\,du$, we obtain $\int_0^\infty\int_{\mathbb R^d}\mathfrak E_\alpha(\mu_{u,z})\,dz\,\lambda_\beta(du)\le C_{\alpha,\beta}|\chi|_2^2<\infty$. For $\epsilon>0$, define $R^\chi_\epsilon(x)=\chi(x)\mathfrak c[(P_\epsilon Y_T)(x)^2]$. Gaussian pairing yields $\E[R^\chi_\epsilon(x)R^\chi_\delta(y)]=2\chi(x)\chi(y)C_{T,\epsilon+\delta}(x-y)^2$ for $\epsilon,\delta>0$, whence $\|R^\chi_\epsilon\|_{L^2(\Omega\times\mathbb R^d)}^2=2|\chi|_2^2C_{T,2\epsilon}(0)^2<\infty$. For every $(u,z)\in(0,\infty)\times\mathbb R^d$, Lemma~\ref{lem:HSchaos} gives $P_uR^\chi_\epsilon(z)=\int q_{u,z}(x)\mathfrak c[(P_\epsilon Y_T)(x)^2]\,dx\xrightarrow{L^2(\P)}{:}Y_T^2{:}(q_{u,z})=\mathscr V^\chi_u(z)$ as $\epsilon\downarrow0$. Since $\sup_{\epsilon>0}|C_{T,2\epsilon}(b)|\le C\ell_T(b)$ for $b\ne0$, $\E|P_uR^\chi_\epsilon(z)|^2=2\iint q_{u,z}(x)q_{u,z}(y)C_{T,2\epsilon}(x-y)^2\,dx\,dy\le C\mathfrak L_2(\mu_{u,z})\le C_\alpha\mathfrak E_\alpha(\mu_{u,z})$, uniformly in $\epsilon>0$. Consequently, $\E|P_u(R^\chi_\epsilon-R^\chi_\delta)(z)|^2\le C_\alpha\mathfrak E_\alpha(\mu_{u,z})$ and $\lim_{\epsilon,\delta\downarrow0}\E|P_u(R^\chi_\epsilon-R^\chi_\delta)(z)|^2=0$. The integral representation of $\|\cdot\|_{H^{-\beta}}$ and dominated convergence imply
	\begin{align*}
		\E\|R^\chi_\epsilon-R^\chi_\delta\|_{H^{-\beta}}^2
		&=\frac1{\Gamma(\beta)}
		\int_0^\infty u^{\beta-1}e^{-u}
		\int\E|P_uR^\chi_\epsilon(z)-P_uR^\chi_\delta(z)|^2\,dz\,du
		\longrightarrow0
	\end{align*}
	as $\epsilon,\delta\downarrow0$. Completeness of $L^2(\Omega,H^{-\beta}(\mathbb R^d))$ yields $R^\chi\in L^2(\Omega,H^{-\beta}(\mathbb R^d))$ satisfying $\E\|R^\chi_\epsilon-R^\chi\|_{H^{-\beta}}^2\to0$. For $g\in C_c^\infty(\mathbb R^d)\subset H^\beta(\mathbb R^d)$, Sobolev duality gives $\E|\langle R^\chi_\epsilon-R^\chi,g\rangle|^2\le\|g\|_{H^\beta}^2\E\|R^\chi_\epsilon-R^\chi\|_{H^{-\beta}}^2\to0$, while Lemma~\ref{lem:HSchaos} yields $\langle R^\chi_\epsilon,g\rangle\xrightarrow{L^2(\P)}{:}Y_T^2{:}(\chi g)=\mathscr V^\chi(g)$. Uniqueness of the $L^2(\P)$ limit identifies $\langle R^\chi,g\rangle=\mathscr V^\chi(g)$, so $R^\chi$ realizes $\mathscr V^\chi$ in $H^{-\beta}(\mathbb R^d)$. For $u>0$, $\|P_u\|_{H^{-\beta}\to L^2}\le\sup_{\zeta\in\mathbb R^d}e^{-u|\zeta|^2/2}(1+|\zeta|^2)^{\beta/2}<\infty$, implying $\E|P_u(R^\chi_\epsilon-\mathscr V^\chi)|_2^2\to0$. Simultaneously, $\int\E|P_uR^\chi_\epsilon(z)-\mathscr V^\chi_u(z)|^2\,dz\to0$ by dominated convergence, whence $P_u\mathscr V^\chi=\mathscr V^\chi_u$ in $L^2(\Omega\times\mathbb R^d)$. For $0<u_0<u_1<\infty$, $\sup_{u\in[u_0,u_1]}\|P_u\|_{H^{-\beta}\to L^2}<\infty$, and approximation by $(P_uR^\chi_\epsilon)_{\epsilon>0}$ in $L^2(\Omega\times[u_0,u_1]\times\mathbb R^d)$ provides jointly measurable versions on $(0,\infty)\times\mathbb R^d$. Let $d_f=F_f''(a)/2$ and $\mathscr D_{\rho,u}^\chi(z)=P_u(\chi\mathscr Q_\rho)(z)-d_fP_u\mathscr V^\chi(z)=\mathscr Q_\rho(q_{u,z})-d_f\mathscr V^\chi_u(z)$. Theorem~\ref{thm:wick} gives $\lim_{\rho\downarrow0}\E|\mathscr D_{\rho,u}^\chi(z)|^2=0$ for every $u>0$, $z\in\mathbb R^d$, with $\sup_{0<\rho<\rho_0}\E|\mathscr D_{\rho,u}^\chi(z)|^2\le C_\alpha(1+d_f^2)\mathfrak E_\alpha(\mu_{u,z})$. Hence $\E\|\chi\mathscr Q_\rho-d_f\mathscr V^\chi\|_{H^{-\beta}}^2=\int_0^\infty\int_{\mathbb R^d}\E|\mathscr D_{\rho,u}^\chi(z)|^2\,dz\,\lambda_\beta(du)\to0$. Taking $\alpha=\min\{1,\beta\}$ in the preceding estimates yields $\sup_{0<\rho<\rho_0}\E\|\chi\mathscr Q_\rho\|_{H^{-\beta}}^2+\E\|\mathscr V^\chi\|_{H^{-\beta}}^2\le C_\beta|\chi|_2^2$. For bounded compactly supported $\chi_1,\chi_2$, linearity gives $R_\epsilon^{\chi_1}-R_\epsilon^{\chi_2}=R_\epsilon^{\chi_1-\chi_2}$ and, upon passage to the $L^2(\Omega,H^{-\beta})$ limit, $\mathscr V^{\chi_1}-\mathscr V^{\chi_2}=\mathscr V^{\chi_1-\chi_2}$. Applying the uniform estimates with $\chi=\chi_1-\chi_2$ gives
	\begin{align*}
		\sup_{\rho\text{ small}}\E\|(\chi_1-\chi_2)\mathscr Q_\rho\|_{H^{-\beta}}^2
		&\le C_\beta|\chi_1-\chi_2|_2^2,\\
		\E\|\mathscr V^{\chi_1}-\mathscr V^{\chi_2}\|_{H^{-\beta}}^2
		&\le C_\beta|\chi_1-\chi_2|_2^2 .
	\end{align*}
	Accordingly, for deterministic bounded compactly supported cutoffs $(\chi_n)_{n\ge1}$ satisfying $|\chi_n-\chi|_2\to0$, $\sup_{0<\rho<\rho_0}\E\|(\chi_n-\chi)\mathscr Q_\rho\|_{H^{-\beta}}^2+\E\|\mathscr V^{\chi_n}-\mathscr V^\chi\|_{H^{-\beta}}^2\to0$, with both maps extended by continuity to $\chi\in L^2(\mathbb R^d)$ and no restriction on $\sup_{n\ge1}|\chi_n|_\infty$. Proposition~\ref{prop:HFdistribution} yields $\E\|\chi\mathscr X_\rho-b_f\chi Y_T\|_{H^{-\beta}}^2\to0$ for the original bounded compactly supported $\chi$, completing the joint convergence. Finally, for $\beta_1,\beta_2>0$, write $\beta_*=\max\{\beta_1,\beta_2\}$ and denote the respective realizations by $\mathscr V^\chi_{(\beta_1)}$ and $\mathscr V^\chi_{(\beta_2)}$. The continuous embeddings $H^{-\beta_i}\hookrightarrow H^{-\beta_*}$, $i=1,2$, imply $\E\|\mathscr V^\chi_{(\beta_1)}-\mathscr V^\chi_{(\beta_2)}\|_{H^{-\beta_*}}^2\le2\sum_{i=1}^2\E\|\mathscr V^\chi_{(\beta_i)}-R^\chi_\epsilon\|_{H^{-\beta_i}}^2\to0$ as $\epsilon\downarrow0$. Hence $\mathscr V^\chi_{(\beta_1)}=\mathscr V^\chi_{(\beta_2)}$ in $\mathcal D'(\mathbb R^d)$ almost surely. For any sequence $\beta_n\downarrow0$, countable intersection of the corresponding probability-one events yields a common realization $\mathscr V^\chi\in\bigcap_{n\ge1}H^{-\beta_n}(\mathbb R^d)=\bigcap_{\beta>0}H^{-\beta}(\mathbb R^d)$ almost surely. For any countable family $\{\chi_j:j\ge1\}$, a further countable intersection over $j\ge1$ furnishes compatible distribution-valued realizations on a common event of probability one.
\end{proof}

\noindent To differentiate this conclusion from spatial square integrability we examine the quantity $D_u=|P_u\mathscr V^\chi|_2^2$. The expected size is determined by a pair of heat kernels with common output. A concentration estimate involves four arguments. Two of their differences have scale $\sqrt u$, while the four remaining differences range across the support of $\chi$. The following estimates separate those contributions.

\begin{lemma}\label{lem:HSresolution}
For $\gamma_T=\bar\sigma^2/(2(d-2))$ and $0<u\le e^{-1}$,
\begin{align*}
 \lim_{u\downarrow0}\frac{\E D_u}{\log^2(1/u)}
 &=2\gamma_T^2|\chi|_2^2,\
 \operatorname{Var}(D_u)\le C_\chi(1+\log^2(1/u)).
\end{align*}
\end{lemma}
\begin{proof}
Scaling of $R$ gives $P_{2r}R(b)=(2r)^{-1}(P_1R)(b/\sqrt{2r})$. Write $p=P_1R$. The radial function $p$ is smooth near zero by convolution, $p(0)=1/(d-2)$ and $\nabla p(0)=0$. In fact for $|x|\le1$, differentiation twice under the integral is justified by $\int R(y)\sup_{|x|\le1}|\nabla^2G_1(x-y)|\,dy<\infty$. For $0<|b|^2<T$, the integral of $P_{2r}R(b)$ from $0$ to $|b|^2$ is bounded by $C$ using $C/(r+|b|^2)$. From $|b|^2$ to $T$ the error made by replacing $p(b/\sqrt{2r})$ by $p(0)$ is bounded after integration by $C|b|^2\int_{|b|^2}^T r^{-2}\,dr\le C$. Hence $C_T(b)=\gamma_T\log(T/|b|^2)+O(1)$ as $|b|\downarrow0$. By the covariance identity and a change of variables,
$\E D_u=2\int G_1(z)C_T(\sqrt{2u}z)^2  \left(\int\chi(y+\sqrt{2u}z)\chi(y)\,dy\right)dz$.
The inner integral converges to $|\chi|_2^2$ by $L^2$ continuity of translations and is bounded by that number. For each $z\ne0$ the ratio $C_T(\sqrt{2u}z)/\log(1/u)$ tends to $\gamma_T$ and is bounded in absolute value by $C(1+\log^+(1/|z|))$. Its square is integrable against $G_1$ uniformly, proving the mean estimate. In more detail, for $|z|\le1$ and $u\le e^{-1}$,
$\log(1+T/(2u|z|^2))\le\log(1+T/2)+\log(1/u)+2\log(1/|z|)$.
For $|z|>1$ the last term is replaced by zero, so the majorant also belongs to $L^4(G_1(z)\,dz)$ after normalization by $\log(1/u)$. For the variance, first replace the distribution by $R^\chi_\epsilon$ from the preceding proof. Let $x_1,\ldots,x_4$ be spatial arguments, $C_{ij}=C_{T,2\epsilon}(x_i-x_j)$ and $V_i=\mathfrak c[(P_\epsilon Y_T)(x_i)^2]$. Pairing the eight centered Gaussian factors in the four centered squares removes all self-pairings. The product $\E[V_1V_2]\E[V_3V_4]$ then removes the pairing with two edges each on $12$ and $34$. The rest give
\begin{align*}
 \operatorname{Cov}(V_1V_2,V_3V_4)
 &=4(C_{13}^2C_{24}^2+C_{14}^2C_{23}^2)
 +16 C_{12}C_{34}(C_{13}C_{24}+C_{14}C_{23})+16C_{13}C_{23}C_{24}C_{14}.
\end{align*}
There are $2^2$ matchings for each pair of doubled edges and $2^4$ assignments of the two factors at each vertex of a four-cycle. The variance of $|P_uR^\chi_\epsilon|_2^2$ is the integral of the displayed expression against $G_{2u}(x_1-x_2)G_{2u}(x_3-x_4)\prod_{i=1}^4\chi(x_i)\,dx_i$. Use the positive measure obtained by replacing the four $\chi$ factors by their absolute values and denote it by $\omega_u$. If $i\le2<j$, integrating out the other two points bounds $\int |C_{ij}|^4\,d\omega_u$ by $C|\chi|_\infty^2\iint|\chi(x)\chi(y)|\ell_T(x-y)^4\,dx\,dy<\infty$. For $ij=12,34$, the fourth moment is bounded by $C|\chi|_2^4\int G_{2u}(b)\ell_T(b)^4\,db\le C_\chi(1+\log^4(1/u))$. For example, in the four-cycle $12,24,43,31$ the two factors $C_{24}$ and $C_{31}$ join the two pairs of observations. The integrations in the variables absent from each fourth power are bounded by $(G_{2u}*|\chi|)(x)\le|\chi|_\infty$. Their contribution to the H\"older bound is uniform in $u$. The within-pair factors contribute at most $C_\chi(1+\log(1/u))$ each for $u<1$. Each product of four covariances in the variance contains at most two factors from $\{C_{12},C_{34}\}$. H\"older's inequality with exponents $(4,4,4,4)$ gives the stated bound uniformly in $\epsilon$. For $u>0$, $P_uR^\chi_\epsilon$ converges in $L^2(\Omega\times\mathbb R^d)$ to $P_u\mathscr V^\chi$. Its squared spatial norm converges in $L^1(\Omega)$ and along a subsequence almost surely. Fatou's lemma for the squares of the centered energies transfers the bound to $D_u$.
\end{proof}

\begin{proposition}\label{prop:HSthreshold}
Let $\bar\sigma\ne0$ and $|\chi|_2>0$. Almost surely and in $L^2(\P)$,
$D_u/\log^2(1/u)\to2\gamma_T^2|\chi|_2^2$ as $u\downarrow0$.
On a single event of probability one, for every $\nu>0$,
$\int_{\mathbb R^d}  \frac{|\widehat{\mathscr V^\chi}(\zeta)|^2}{\{\log(e+|\zeta|^2)\}^{\nu}}\,d\zeta  <\infty  \,\Longleftrightarrow\, \nu>2$.
If $F_f''(a)\ne0$, the measures induced by $\chi\mathscr Q_\rho$ on $L^2(\mathbb R^d)$ are not tight.
\end{proposition}
\begin{proof}
Work with the realization in $H^{-1}$ from Proposition~\ref{prop:HSdistribution}. Its Fourier transform is a measurable function square integrable with weight $(1+|\zeta|^2)^{-1}$. The expression
$D_u=(2\pi)^{-d}\int e^{-u|\zeta|^2}|\widehat{\mathscr V^\chi}(\zeta)|^2\,d\zeta$
is finite for $u>0$, continuous in $u$ on $(0,\infty)$ and nonincreasing. The two estimates of Lemma~\ref{lem:HSresolution} give the asserted $L^2$ convergence and, for $u_n=e^{-n}$ and $\epsilon>0$,
\begin{align*}
 \sum_{n\ge1}\P\left(\left|D_{u_n}-\E D_{u_n}\right|>\epsilon n^2\right)
 &\le\frac{C_\chi}{\epsilon^2}\sum_{n\ge1}\frac{1+n^2}{n^4}<\infty,\\
 \frac{D_{u_n}}{(n+1)^2}
 &\le\frac{D_u}{\log^2(1/u)}\le\frac{D_{u_{n+1}}}{n^2},
 \, u_{n+1}\le u\le u_n .
\end{align*}
Borel-Cantelli lemma for $\epsilon=1/k$, $k\ge1$, followed by the second line proves convergence over the whole interval. On that event, the limit is strictly positive, so $\int_0^{e^{-1}} D_u\,du/(u\log^{1+\nu}(1/u))$ is finite exactly when $\int_1^\infty r^{1-\nu}\,dr<\infty$, by the change of variables $u=e^{-r}$. By Tonelli's theorem the former integral equals $(2\pi)^{-d}\int m_\nu(|\zeta|^2)|\widehat{\mathscr V^\chi}(\zeta)|^2\,d\zeta$, where $m_\nu(z)=\int_1^\infty e^{-z e^{-r}}r^{-1-\nu}\,dr$. For $z\ge e^2$, separating $r\ge\log z$ for the lower bound and $r\le(\log z)/2$ for the upper bound yields
$\frac{e^{-1}}{\nu}(\log z)^{-\nu}  \le m_\nu(z)\le \frac1\nu\big(e^{-\sqrt z}+2^\nu(\log z)^{-\nu}\big)$.
On $[0,e^2]$ the function is continuous, strictly positive and bounded by $1/\nu$. The comparison with $\{\log(e+z)\}^{-\nu}$ proves the equivalence. For example the borderline exponent $\nu=2$ gives the precise divergence of the smoothed energy integral. On the event above and with $\Lambda>1$,
\begin{align*}
 \frac1{\log\Lambda}\int_{e^{-\Lambda}}^{e^{-1}}
 \frac{D_u}{u\log^3(1/u)}\,du
 &=\frac1{\log\Lambda}\int_1^\Lambda
 \frac{D_{e^{-r}}}{r^2}\,\frac{dr}{r}
 \\ &\longrightarrow 2\gamma_T^2|\chi|_2^2.
\end{align*}
Indeed, on $[1,M]$ the numerator of the average is bounded by $D_{e^{-M}}\int_1^M r^{-3}\,dr$ for every $M<\infty$, and on $[M,\Lambda]$ the normalized error is bounded by $\sup_{r\ge M}|r^{-2}D_{e^{-r}}-2\gamma_T^2|\chi|_2^2|$. Sending $M\to\infty$ proves the limit. The argument for all $\nu$ is deterministic on the same event of energy convergence. Hence $\mathscr V^\chi$ fails to belong to $L^2$ there. If a sequence $\rho_n\downarrow0$ had tight laws in spatial $L^2$, separability and completeness would give a subsequence with a weak limit there. Under the continuous inclusion into $H^{-1}$ the limit law would coincide with that of $F_f''(a)\mathscr V^\chi/2$ by Proposition~\ref{prop:HSdistribution}. Every element $v$ in the image of spatial $L^2$ satisfies $\sup_n|P_{u_n}v|_2\le |v|_2$. This event is Borel in $H^{-1}$ since it is a countable union of countable intersections of closed balls pulled back under the continuous maps $P_{u_n}$. Its limiting probability is zero for $F_f''(a)\ne0$, contradicting the existence of that subsequence.
\end{proof}

\section{Optimal stopped laws and critical equilibrium selection}

The field is observed at heat time $T$ before the private clock starts at $0$. Throughout the path optimization we condition on this observation. Write $w_\rho(x)=f(U_T^\rho(x))$, $0<w_{\min}=\inf f\le w_\rho\le\sup f=w_{\max}<\infty$, $A_\pm=A\cap\{X_S\in D_\pm\}$ and $A_0=A^c$. Then $R(A_\pm)=(1-q)/2$ and $R(A\setminus(A_+\cup A_-))=0$. For a law $Q$ of finite entropy relative to $R$, write $s_Q=Q(A)$, $n_Q=Q(g)$ and $m_Q=n_Q/s_Q$ on $\{s_Q>0\}$. At $s_Q=0$ define $s_Qm_Q=s_Qm_Q^2=0$. The two objectives used below are
$\Pi(Q,m)=Q(G_m)-H(Q|R)$ and
$\mathcal V(Q)=Q[\ind_A(\log w_\rho(X_S)+\lambda g)]+Js_Qm_Q^2/2-H(Q|R)$.
The perspective $n^2/s$ is continuous at $(0,0)$ on $\{0\le s\le1,\,|n|\le s\}$ and is smooth for $s>0$. We keep both variables in the optimization. Doing so retains the price of survival in the feedback, even though that price cancels from the conditional odds.

\subsection{Entropy and the weak drift up to exit}

The weak formulation of \cite{CTZ} motivates an optimization over laws with a common coordinate exit time. We give the change of law on the stopped filtration explicitly. This also identifies the private control cost with the relative entropy used in the path integral, as in \cite{Follmer,Leonard12,Lehec}. Write $\theta=S\wedge\tau$ and $\mathcal H_t=\sigma(X_v\colon 0\le v\le t)$ with the usual completion under $R$. All path functionals can be lifted to a Wiener space by $X_t=B_{t\wedge\theta}$ for a $d$-dimensional Wiener process $B$ started at $0$. The symbol $B$ without a subscript $+$ or $-$ is used here only for this private noise.

\begin{lemma}
For $H(Q|R)<\infty$ there is an $\mathcal H_t$-predictable $u^Q$ unique $dt\,dQ$-almost everywhere up to $\theta$ such that, on an extension, $X_t=B^Q_{t\wedge\theta}+\int_0^{t\wedge\theta}u^Q_v\,dv$ for a Wiener process $B^Q$ under $Q$. Moreover $2H(Q|R)=Q[\int_0^\theta |u^Q_v|^2\,dv]$. For a weak stopped solution with an arbitrary progressively measurable drift $u$ on a larger space, of law $Q$ and finite expected energy, $2H(Q|R)\le\mathbb E^u\int_0^\theta |u_v|^2\,dv$. Furthermore, for $\xi\le\eta\le\theta$ stopping times and $Q_\xi,Q_\eta$ the restrictions to the corresponding stopped $\sigma$-fields, $2H(Q_\eta|R_\eta)-2H(Q_\xi|R_\xi)=Q\int_\xi^\eta|u^Q_s|^2ds$. Equality in the energy inequality holds precisely when $u$ has a version given by $u^Q$ along the stopped path up to $dt\,d\mathbb P^u$-null sets before exit.
\end{lemma}
\begin{proof}
On Wiener space let $D=dQ/dR$, $D_t=\mathbb E_R[D(X)\mid\mathcal H_t]$, $D_0=1$ and $D_S=D(X)$. In the full filtration $\mathcal B_t$ of $B$, $D_t=\mathbb E_R[D(X)\mid\mathcal B_t]$ since the conditional law of the remaining stopped segment depends on the past through $X_{\cdot\wedge t}$ and independent increments after $t$. Martingale representation after localization gives $D_t=1+\int_0^{t\wedge\theta}v_s\cdot dB_s$, with $v$ predictable in the stopped filtration, first for bounded $D$ and then for $D\ge0$ by stopping the continuous martingale at its upper levels. Indeed $D_t=D_\theta$ for $t\ge\theta$, and predictable step approximations restricted to $s\le\theta$ depend only on $X_{\cdot\wedge s}$ there. Set $u^Q_s=\ind_{\{D_s>0\}}v_s/D_s$ with the quotient interpreted as $0$ at zero, and $\theta_j=\theta\wedge\inf\{s\colon D_s\notin(j^{-1},j)\}$ for $j\ge2$. On $[0,\theta_j]$, $D$ is the stochastic exponential of $\int u^Q\cdot dB$, and $B_{t\wedge\theta_j}-\int_0^{t\wedge\theta_j}u^Q_s\,ds$ is a stopped Wiener process under the lift with density $D_S$. The function $d(z)=z\log z-z+1$, $d(0)=1$, has $d''(z)=1/z$ on $(0,\infty)$. It\^o's formula and the square integrability of the stopped $D$ give
$2\mathbb E_R d(D_{\theta_j})=\mathbb E_R\int_0^{\theta_j}|v_s|^2/D_s\,ds=\mathbb E_Q\int_0^{\theta_j}|u^Q_s|^2\,ds$.
More generally for a stopping time $\eta\le\theta$, optional sampling at $\eta\wedge\theta_j$ yields the same equality with this upper endpoint. The entropy side is the restriction of the original law, since $\int_F D_S\,dR=\int_F D_{\eta\wedge\theta_j}\,dR$ for $F\in\mathcal H_{\eta\wedge\theta_j}$. No implicit equivalence assumption is needed to remove the lower cutoff. Indeed, if $\iota=\inf\{s\colon D_s=0\}\wedge S$, then $\mathbb E_R[\ind_{\{D_\iota=0\}}D_S]=\mathbb E_R[\ind_{\{D_\iota=0\}}D_\iota]=0$. For $s\in\mathbb Q\cap[0,S]$, $\ind_{\{\iota\le s,\,D_\iota=0\}}D_s=0$ by the same calculation and nonnegativity. The continuous version therefore vanishes after a zero and the zero event is $Q$-null. The family $d(D_{\theta_j})\le\mathbb E_R[d(D_S)\mid\mathcal H_{\theta_j}]$ is uniformly integrable, $D_{\theta_j}\to D_S$ $R$-almost surely by continuity and absorption at zero, and $Q(\inf_{s\le\theta}D_s=0)=0$ by $Q(D_S=0)=0$. The identical argument for $\eta\wedge\theta_j$ gives $2H(Q_\eta|R_\eta)=Q\int_0^\eta|u^Q_s|^2ds$ for every $\eta\le\theta$. Subtraction gives the increment formula at $\xi\le\eta$ and $\eta=\theta$ gives the full equality. For a regular conditional law of the path segment, viewed on the canonical space of stopped paths, the same difference is the $Q_\xi$-average of the entropy of the continuation from $\xi$ to $\eta$ relative to its reference continuation. To check this, use the ratio $D_\eta/D_\xi$ on $\{D_\xi>0\}$ as conditional density and integrate $\log D_\eta-\log D_\xi$ against $Q_\eta$. The negative parts are integrable by $z(\log z)^-\le e^{-1}$, and both positive parts are integrable by conditional Jensen applied to $d$. Under the lift, the compensated stopped process is a continuous local martingale of bracket $(t\wedge\theta)I_d$, and adjoining an independent Wiener continuation gives $B^Q$ by the martingale characterization. Uniqueness in the natural filtration follows by subtracting two decompositions, as the difference is a continuous local martingale with zero bracket. Conversely let $\widetilde X$ solve the stopped equation with drift $u$ on a space carrying $\widetilde B$ and let $\kappa_j=\theta\wedge\inf\{t\colon\int_0^t|u_s|^2ds\ge j\}$. Continue $\widetilde X$ after $\kappa_j$ by driftless increments of $\widetilde B$ until exit, keeping it stopped if $\kappa_j=\theta$, to obtain $\widetilde X^j$. Under the measure with density
$D^j=\exp\{-\int_0^{\kappa_j}u_s\cdot d\widetilde B_s-\tfrac12\int_0^{\kappa_j}|u_s|^2ds\}$
relative to $\mathbb P^u$, Girsanov's theorem applies by the deterministic energy bound and $\widetilde X^j$ has law $R$. For any bounded function $v$ of the stopped path,
$\mathbb E^u[v(\widetilde X^j)]-\log R(e^v)=\mathbb E^u[v(\widetilde X^j)]-\log\mathbb E^u[D^j e^{v(\widetilde X^j)}]\le-\mathbb E^u\log D^j$.
Taking the supremum over $v$ gives the entropy by truncating the log density above and below. Indeed the truncated exponential is bounded by $1+d\mathcal L^u(\widetilde X^j)/dR$ and the truncated negative part is bounded in the target mean by $e^{-1}$. Entropy contraction under $\widetilde X^j$ therefore yields
$2H(\mathcal L^u(\widetilde X^j)|R)\le-2\mathbb E^u\log D^j=\mathbb E^u\int_0^{\kappa_j}|u_s|^2ds$.
As $\mathbb P^u(\kappa_j<\theta)\le j^{-1}\mathbb E^u\int_0^\theta |u|^2ds$, the path laws converge in total variation. Lower semicontinuity gives $H(Q|R)<\infty$ and the inequality. For $\mathcal H_t^{\widetilde X}$ the natural filtration of $\widetilde X$, the predictable $L^2(dt\,d\mathbb P^u)$ projection $\widehat u$ of $\ind_{[0,\theta]}u$ onto its predictable subspace satisfies
$\mathbb E^u[Z\cdot(\widetilde X_t-\widetilde X_s-\int_s^t\widehat u_v\,dv)]=0$
for bounded $\mathcal H_s^{\widetilde X}$-measurable $Z$ and $s<t$. Its martingale part has bracket $(t\wedge\theta)I_d$, so $\widehat u=\ind_{[0,\theta]}u^Q(\widetilde X)$ by uniqueness. Orthogonality now gives
$\mathbb E^u\int_0^\theta |u|^2ds-2H(Q|R)=\mathbb E^u\int_0^\theta |u-\widehat u|^2ds$,
including the equality criterion.
\end{proof}

\subsection{The path integral and the value of a deviation}

For $0\le t<S$ let $K^D_{S-t}$ denote the Dirichlet heat operator of $\tfrac12\Delta$ in $D$ and $k^D_{S-t}(x,z)=p_D(S-t,x,z)$ its kernel. With $g(z)=\sgn(z_1)$ for $z\in D$ and $g(X_S)=g$ on $A$, define
$W_m(z)=w_\rho(z)\exp\{(\lambda+Jm)g(z)-Jm^2/2\}$
and
$h_m(t,x)=1+K^D_{S-t}(W_m-1)(x)$.
The additive $1$ supplies the payoff factor on the exit event. The formula gives the probabilistic path integral for the firm in the quadratic drift model, relating the strategic comparison in \cite{PramanikIGTR} to the exponential transform of \cite{Kappen} and to the Wiener variational formula of \cite{BD}. We will also use it for two different announcements evaluated on a common path.

\begin{proposition}
Let $C=\|\log w_\rho\|_\infty+|\lambda|+3J/2$. For $t<S$, $x\in D$, $e^{-C}\le h_m(t,x)\le e^C$ and $a_m(t,x)=\nabla\log h_m(t,x)$ is smooth in $(t,x)$ in the interior. For every stopping time $\zeta\le\theta$,
$\mathbb E_R[\int_\zeta^\theta |a_m(s,X_s)|^2ds\mid\mathcal H_\zeta]\le4C$ and the same bound holds under $Q_m$. For every $H(Q|R)<\infty$,
$\log h_m(0,0)-\Pi(Q,m)=H(Q|Q_m)=\tfrac12 Q[\int_0^\theta |u^Q_t-a_m(t,X_t)|^2dt]$.
The drift $a_m$ implements $Q_m$ in the weak formulation. Its transition kernel on survival between $s<t<S$ is the subprobability density $k^D_{t-s}(x,z)h_m(t,z)/h_m(s,x)$ for a firm alive at $s$ at $x$.
\end{proposition}
\begin{proof}
Let $N_t=\mathbb E_R[e^{G_m}\mid\mathcal H_t]$. The killed Markov property gives
$N_t=\ind_{\{t<\tau\}}h_m(t,X_t)+\ind_{\{\tau\le t\}}$
for $t<S$, $N_S=e^{G_m}$, and $N_0=h_m(0,0)=q+B_+e^{\lambda+Jm-Jm^2/2}+B_-e^{-\lambda-Jm-Jm^2/2}=Z(m)$. Boundedness follows from $|G_m|\le C$. For every $\eta>0$, $K^D_{S-t}(W_m-1)$ on $t\le S-\eta$ has a smooth interior version with zero lateral boundary data. For example, the spectral expansion of the Dirichlet Laplacian gains arbitrarily many powers of its generator after time $\eta/2$ by $\sup_{u\ge0}u^j e^{-\eta u/2}<\infty$. Elliptic regularity on the ball and Sobolev embedding then yield continuous derivatives on each such strip and
$(\partial_t+\tfrac12\Delta)h_m=0$. This argument uses only $W_m\in L^2(D)$ and applies at the interface $x_1=0$ for $t<S$. It\^o's formula up to $S-\eta$ gives
$dN_t=\ind_{\{t<\tau\}}N_t a_m(t,X_t)\cdot dB_t$.
By bounded martingale convergence $N_{S-\eta}\to e^{G_m}$ in $L^2(R)$ and almost surely, since $\mathcal H_{S-}=\mathcal H_S$ on continuous paths. The isometry and $N\ge e^{-C}$ yield
$\mathbb E_R\int_0^\theta |a_m(t,X_t)|^2dt\le e^{2C}\mathbb E_R|N_S-N_0|^2$.
Consequently $N/N_0$ is a strictly positive true density martingale. The preceding lemma gives the drift of $Q_m=e^{G_m}R/N_0$, namely $a_m$ up to exit. For $L_t=\log N_t$ the two representations are
\begin{align*}
 L_\theta-L_\zeta
 &=\int_\zeta^\theta a_m(t,X_t)\cdot dB_t
       -\tfrac12\int_\zeta^\theta |a_m(t,X_t)|^2dt
       &&\text{under }R,\\
 &=\int_\zeta^\theta a_m(t,X_t)\cdot dB_t^{Q_m}
       +\tfrac12\int_\zeta^\theta |a_m(t,X_t)|^2dt
       &&\text{under }Q_m .
\end{align*}
The stochastic terms have conditional mean zero by the $L^2$ estimate and $dQ_m/dR\le e^{2C}$. The conditional bounds follow from $|L_t|\le C$. To change this identity to an arbitrary $Q$ of finite entropy, let $I_t=\int_0^{t\wedge\theta}|a_m(v,X_v)|^2dv$. For $j\ge1$, the recursion
$(I_\theta-I_t)^j=j\int_{t\wedge\theta}^\theta (I_\theta-I_s)^{j-1}dI_s$
and conditioning at $s$ imply $\mathbb E_R[(I_\theta-I_t)^j\mid\mathcal H_t]\le j!(4C)^j$ by induction. For $0<b<(1+4C)^{-1}$ this yields $R(e^{bI_\theta})\le(1-4Cb)^{-1}$ and
$bQ(I_\theta)\le H(Q|R)+\log R(e^{b I_\theta})<\infty$ by the entropy inequality. Applying It\^o's formula directly to $\log h_m$ under $Q$ on $t\le S-\eta$, taking expectations, and passing to $\eta\downarrow0$ by bounded convergence and
$Q\int_0^\theta |u^Q\cdot a_m|dt\le(2H(Q|R)Q(I_\theta))^{1/2}$
gives
$Q(G_m)-\log N_0=Q\int_0^\theta(u^Q\cdot a_m-|a_m|^2/2)dt$.
Subtracting the energy of $u^Q$ proves the square identity. The density relation $dQ/dQ_m=N_0e^{-G_m}dQ/dR$ gives its entropy form, including $Q\not\sim R$. Finally, for bounded $v$, $0\le s<t<S$, Bayes' rule gives on $\{s<\tau\}$
$\mathbb E_{Q_m}[\ind_{\{t<\tau\}}v(X_t)\mid\mathcal H_s]=K^D_{t-s}(v h_m(t,\cdot))(X_s)/h_m(s,X_s)$.
Iterating this identity, for $s=t_0<\cdots<t_n<S$, the product of transition densities on survival to $t_n$ is
$[h_m(t_n,z_n)/h_m(t_0,z_0)]\prod_{i=1}^n k^D_{t_i-t_{i-1}}(z_{i-1},z_i)$.
With $t_n=S$ the last factor in the numerator is $W_m(z_n)$ by conditional expectation against the last killed transition. A bounded functional $v=v(X_{\cdot\wedge\tau})$ of a segment exiting during $(s,t]$ instead satisfies
$\mathbb E_{Q_m}[v\ind_{\{s<\tau\le t\}}\mid\mathcal H_s]=\ind_{\{s<\tau\}}\mathbb E_R[v\ind_{\{\tau\le t\}}\mid\mathcal H_s]/h_m(s,X_s)$,
since $e^{G_m}=1$ there. The missing mass is $R_{s,X_s}(\tau\le t)/h_m(s,X_s)$, consistent with $N_t=1$ on the stopped paths. The formulas also identify the weak law uniquely for this feedback. In fact on each $[0,S-\eta]$ the bound $h_m\ge e^{-C}$ and the derivative bound on the closed ball imply $\|a_m\|_\infty<\infty$ on the strip. For any weak solution on that strip, the inverse exponential with integrand $-a_m$ before exit is a true martingale. Under its change of measure the coordinate path solves the uncontrolled stopped equation, whose law is unique. Applying It\^o's formula to $\log h_m$ under the resulting reference measure gives the reciprocal density $N_{S-\eta}/N_0$ as a path functional. The solution therefore has the restriction of $Q_m$ to each strip. The union of these $\sigma$-fields generates the terminal path $\sigma$-field by continuity, proving uniqueness up to $S$ even if the bounds on $a_m$ diverge as $\eta\downarrow0$.
\end{proof}

\begin{remark}
The drift equality is an equality of predictable processes on $[0,\theta)$ in the relevant energy norm. A discontinuous $W_m$ can force large gradients as $t\uparrow S$, even though the conditional energies are bounded uniformly over stopping times. The weak law retains the entire stopped trajectory, including the location and time of exit. Only the terminal reward assigns all exits the same factor.
\end{remark}

\subsection{The conditional potential and its contraction}

The relevant marginal for the firm comprises the three cells $A_0,A_+,A_-$. The within-cell law, however, affects both the path cost and the optimal feedback. Define probability measures
$R_0=\ind_{A_0}R/q$,
$R_\pm^\rho=\ind_{A_\pm}w_\rho(X_S)R/B_\pm$,
and write $R_0^\rho=R_0$. For $s\in[0,1]$ and $z\in[-1,1]$ let
$\pi_0=1-s$, $\pi_\pm=s(1\pm z)/2$ and
$Q^{s,z}=\sum_{j\in\{0,+,-\}}\pi_j R_j^\rho$.
Use the conventions $0\log 0=0$ and $0H(\cdot|\cdot)=0$ for a cell of zero mass. For $v\in(0,1)$ write
$d_2(s,v)=s\log(s/v)+(1-s)\log((1-s)/(1-v))$,
and let
$I(z)=\tfrac12[(1+z)\log(1+z)+(1-z)\log(1-z)]$,
$D_{J,y}(z)=yz+Jz^2/2-I(z)$,
$C_\rho(z)=b_\rho\exp D_{J,y}(z)$ and
$\widehat p(z)=C_\rho(z)/(q+C_\rho(z))$.
The coordinate $z$ specifies the realized conditional composition. It need not agree with an announcement unless consistency is imposed.

\begin{proposition}\label{prop:contractQ}
For $s=s_Q$, $z=m_Q$ and $Q_j=Q(\cdot\mid A_j)$ on the cells of positive mass, the following identities hold, allowing arbitrary $z$ if $s=0$,
\begin{align*}
 \mathcal V(Q)
 &=\log(q+C_\rho(z))-d_2(s,\widehat p(z))
               -\sum_{j\in\{0,+,-\}}\pi_j H(Q_j|R_j^\rho),\\
 \Pi(Q,m)
 &=\mathcal V(Q)-Js(z-m)^2/2 .
\end{align*}
For $s>0$, $Q^{s,z}$ is the unique constrained optimum at $(s,z)$, and $Q^{\widehat p(z),z}$ uniquely optimizes at prescribed composition $z$. If $z\in\mathcal M$, then $\widehat p(z)=p(z)$, $Q^{\widehat p(z),z}=Q_z$. For any $m\in\mathcal M$, the exact difference is
$\mathcal V(Q_m)-\mathcal V(Q)=H(Q|Q_m)-Js_Q(m_Q-m)^2/2$.
\end{proposition}
\begin{proof}
For $\pi_j>0$ the density of the restriction of $Q$ to $A_j$ relative to $R$ equals $\pi_j(dQ_j/dR_j^\rho)(dR_j^\rho/dR)$. Its logarithm on $A_0$ is $\log((1-s)/q)+\log(dQ_0/dR_0)$ and on $A_\pm$ it is $\log(\pi_\pm/B_\pm)+\log w_\rho(X_S)+\log(dQ_\pm/dR_\pm^\rho)$. Integrating under $Q$ gives
\begin{align*}
 H(Q|R)-Q(\ind_A\log w_\rho(X_S))
 &=(1-s)\log\frac{1-s}{q}
   +\pi_+\log\frac{\pi_+}{B_+}+\pi_-\log\frac{\pi_-}{B_-}
   +\sum_j\pi_jH(Q_j|R_j^\rho),\\
 \pi_+\log\frac{\pi_+}{B_+}+\pi_-\log\frac{\pi_-}{B_-}
 &=s\log\frac{s}{2\sqrt{B_+B_-}}+sI(z)
       -\frac{sz}{2}\log\frac{B_+}{B_-}.
\end{align*}
All individual finite-entropy terms are well defined, since $w_\rho$ and $w_\rho^{-1}$ are bounded and the negative part of each entropy integrand is integrable relative to its reference measure. For $s=0$ the second equality extends by continuity uniformly in $|z|\le1$, using $0\le I(z)\le\log2$ and $s\log s\to0$. Adding $s\lambda z+Js z^2/2$ to the negative of the first equality gives
$\mathcal V(Q)=-(1-s)\log((1-s)/q)-s\log(s/C_\rho(z))-\sum_j\pi_j H(Q_j|R_j^\rho)$.
Expanding $d_2(s,\widehat p(z))$ gives
$d_2=(1-s)\log((1-s)/q)+s\log(s/C_\rho(z))+\log(q+C_\rho(z))$.
For $G_m$, $Q[\ind_A(Jmg-Jm^2/2)]=Js(mz-m^2/2)$, yielding the second identity by completing the square. At prescribed $(s,z)$, $Q^{s,z}$ is admissible since
$dQ^{s,z}/dR=(1-s)\ind_{A_0}/q+\sum_{j=+,-}\pi_j\ind_{A_j}w_\rho(X_S)/B_j$
is bounded. Nonnegativity of entropy on each cell gives equality precisely when $Q_j=R_j^\rho$ for every $\pi_j>0$. In fact
$\sum_j\pi_j H(Q_j|R_j^\rho)=H(Q|Q^{s,z})$
by canceling the cell masses, so the lost potential at prescribed $(s,z)$ is exactly the entropy cost of changing the within-cell conditional paths. At prescribed $z$ the additional cost $d_2$ vanishes only for $s=\widehat p(z)\in(0,1)$. For $s=0$ the objective is bounded by $\log q$ and $\log q<\log(q+C_\rho(z))$ for every $z$, ruling out an optimum supported entirely on exits. At an interior $z$ the identities
$I'(z)=\operatorname{arctanh}z$,
$I(z)=z\operatorname{arctanh}z+\tfrac12\log(1-z^2)$ and
$-\tfrac12\log(1-z^2)=\log\cosh(\operatorname{arctanh}z)$
give $D_{J,y}(z)=-Jz^2/2+\log\cosh(y+Jz)$ for $z\in\mathcal M$. Hence $q+C_\rho(z)=Z(z)$. On $A_0$, $Q_z$ has mass $q/Z(z)$, and
$Q_z(A_+)/Q_z(A_-)=e^{2(y+Jz)}=(1+z)/(1-z)$.
Conditional on any one cell, the constant factor multiplying $w_\rho$ on survival or $1$ on exit cancels after normalization. The three conditional laws of $Q_z$ are therefore $R_j^\rho$, identifying $Q_z=Q^{\widehat p(z),z}$. For $m\in\mathcal M$ the profit and the potential coincide at $Q_m$, and the preceding proposition gives $\Pi(Q_m,m)-\Pi(Q,m)=H(Q|Q_m)$. Substitution proves the difference formula, including the case $s_Q=0$ by the specified convention. Its local interpretation follows from the same square identity. For $Q_\epsilon=(1-\epsilon)Q_m+\epsilon Q$, $0\le\epsilon<1$,
$s_{Q_\epsilon}(m_{Q_\epsilon}-m)^2=\epsilon^2(n_Q-ms_Q)^2/[(1-\epsilon)p(m)+\epsilon s_Q]$.
More explicitly, the quotient of the nonlinear remainder by $\epsilon$ is bounded by $4\epsilon/((1-\epsilon)p(m))$ since $|n_Q-ms_Q|\le2s_Q$. At a positive distance from zero survival the bound is uniform in all deviation laws, including laws singular on one of the two active cells. The derivative of this term at zero vanishes even for $Q$ charging only exits, which identifies $G_m$ as the first variation of the non-entropic part on every feasible line through $Q_m$.
\end{proof}

\noindent The correction $-Jm^2/2$ on $A$ accounts for the movement of $s_Q$. For $\Psi(s,n)=Jn^2/(2s)$ and $s>0$, $d\Psi=J(n/s)\,dn-J(n/s)^2\,ds/2$. Omitting the second term leaves the composition equation unchanged at a given announcement, but replaces $p(m)/(1-p(m))$ by $e^{Jm^2/2}p(m)/(1-p(m))$. At a critical equilibrium $m$ of order $\delta$ this changes the log odds by order $\delta^2$. Theorem~\ref{thm:cusp} detects the variation of the original survival probability at order $\delta^4$.

\subsection{Existence, multiplicity and the maximizing branch}

Write $d_J(z)=\operatorname{arctanh}z-Jz$ and $d'_J(z)=(1-z^2)^{-1}-J$ for its derivative. For $J>1$ let $u_J=(1-J^{-1})^{1/2}$ and $v_J=Ju_J-\operatorname{arctanh}u_J>0$. Both $u_J$ and $v_J$ go to zero as $J\downarrow1$.

\begin{proof}[Proof of Theorem~\ref{thm:control}]
	Let $\theta=S\wedge\tau$, $w_\rho(x)=f(U_T^\rho(x))$, $m\in[-1,1]$ and $C=\|\log f\|_\infty+|\lambda|+3J/2<\infty$. Since $|g|\le\ind_A$, $|G_m|\le C$ and $e^{-C}\le Z(m)=R(e^{G_m})\le e^C$, the probability measure $Q_m$ defined by $dQ_m/dR=e^{G_m}/Z(m)$ satisfies $e^{-2C}\le dQ_m/dR\le e^{2C}$ and $H(Q_m\mid R)\le2C<\infty$. For every $Q\in\mathcal Q$, the identity $\log(dQ/dQ_m)=\log(dQ/dR)-G_m+\log Z(m)$, $Q$-almost surely, yields $H(Q\mid Q_m)=H(Q\mid R)-Q(G_m)+\log Z(m)=\log Z(m)-\Pi(Q,m)\ge0$, with equality precisely when $Q=Q_m$. For $Q\not\ll R$ or $H(Q\mid R)=\infty$, boundedness of $G_m$ implies $\Pi(Q,m)=-\infty$. Consequently, $\sup_{Q\ll R}\Pi(Q,m)=\Pi(Q_m,m)=\log Z(m)$ and $\operatorname*{arg\,max}_{Q\in\mathcal Q}\Pi(Q,m)=\{Q_m\}$. On the Wiener space carrying $B$, $1-q=R(A)=\P(\sup_{0\le t\le S}|B_t|<1)>0$ and $q=\P(\sup_{0\le t\le S}|B_t|\ge1)\ge\P(|B_S|>1)>0$, whence $0<q<1$. Radial symmetry of $k$ gives $\int_{D_\pm}k(x)\,dx=(1-q)/2$ and $0<(1-q)\inf f/2\le B_\pm\le(1-q)\sup f/2<\infty$. Since $G_m=0$ on $A^c$ and $G_m=\log w_\rho(X_S)\pm(\lambda+Jm)-Jm^2/2$ on $A_\pm$, we obtain $Z(m)=q+e^{-Jm^2/2}(B_+e^{\lambda+Jm}+B_-e^{-\lambda-Jm})=q+b_\rho e^{-Jm^2/2}\cosh(y+Jm)$, where $b_\rho=2\sqrt{B_+B_-}$ and $y=\lambda+\tfrac12\log(B_+/B_-)$. Accordingly, $Q_m(A^c)=q/Z(m)$, $Q_m(A_\pm)=B_\pm e^{\pm(\lambda+Jm)-Jm^2/2}/Z(m)$ and $0<p(m)=Q_m(A)=1-q/Z(m)<1$. Moreover, $e^{-2C}(1-q)\le p(m)\le1-e^{-2C}q$, uniformly over $|m|\le1$ and $(J,\lambda)$ in compact subsets of $[0,\infty)\times\mathbb R$. The conditional composition satisfies $m_{Q_m}=n_{Q_m}/s_{Q_m}=[Q_m(A_+)-Q_m(A_-)]/[Q_m(A_+)+Q_m(A_-)]=[B_+e^{\lambda+Jm}-B_-e^{-\lambda-Jm}]/[B_+e^{\lambda+Jm}+B_-e^{-\lambda-Jm}]=\tanh(y+Jm)$. Since $|\tanh(y+Jm)|<1$, the consistency condition $m=m_{Q_m}$ is equivalent to $m\in(-1,1)$ and $d_J(m)=y$, where $d_J(z)=\operatorname{arctanh}z-Jz$. Uniqueness of the individual optimizer consequently gives $\{Q\in\mathcal Q:s_Q>0,\ \Pi(Q,m_Q)=\sup_{\widetilde Q\in\mathcal Q}\Pi(\widetilde Q,m_Q)\}=\{Q_m:m\in\mathcal M\}$, with $\mathcal M=d_J^{-1}(\{y\})$. For $|z|<1$, $d_J(-z)=-d_J(z)$, $d'_J(z)=(1-z^2)^{-1}-J$, $d''_J(z)=2z(1-z^2)^{-2}$ and $\lim_{z\to\pm1}d_J(z)=\pm\infty$. If $0\le J\le1$, then $d'_J(z)\ge1-J\ge0$, with $d'_J(z)=0$ precisely at $(J,z)=(1,0)$. For $-1<z_1<z_2<1$, $d_J(z_2)-d_J(z_1)=\int_{z_1}^{z_2}\{(1-v^2)^{-1}-J\}\,dv>0$, implying $d_J((-1,1))=\mathbb R$ and $|\mathcal M|=1$. At $(J,y)=(1,0)$, $d_1(z)=\sum_{k\ge1}z^{2k+1}/(2k+1)=z^3/3+O(z^5)$ as $z\to0$, so $d_1(0)=d'_1(0)=d''_1(0)=0$ and $d'''_1(0)=2$, giving a root of multiplicity three. For $J>1$, let $u_J=(1-J^{-1})^{1/2}\in(0,1)$ and $v_J=Ju_J-\operatorname{arctanh}u_J=\int_0^{u_J}\{J-(1-z^2)^{-1}\}\,dz>0$. The identity $d'_J(z)=J(z^2-u_J^2)/(1-z^2)$ gives $d'_J(z)>0$ on $(-1,-u_J)\cup(u_J,1)$, $d'_J(z)<0$ on $(-u_J,u_J)$ and $d'_J(\pm u_J)=0$. Furthermore, $d_J(-u_J)=v_J$, $d_J(u_J)=-v_J$ and $d''_J(\pm u_J)=\pm2J^2u_J\ne0$. Hence $d_J((-1,-u_J])=(-\infty,v_J]$, $d_J([-u_J,u_J])=[-v_J,v_J]$ and $d_J([u_J,1))=[-v_J,\infty)$. It follows that $|\mathcal M|=3$ for $|y|<v_J$, with three simple roots, $|\mathcal M|=2$ for $|y|=v_J$, with a double root at $-\sgn(y)u_J$ and one simple root, and $|\mathcal M|=1$ for $|y|>v_J$, with a simple root. For every $m\in\mathcal M$, the path-integral representation gives $h_m(t,x)=1+\int_Dp_D(S-t,x,z)\{W_m(z)-1\}\,dz$, where $W_m(z)=w_\rho(z)\exp\{(\lambda+Jm)\sgn(z_1)-Jm^2/2\}$, $h_m(0,0)=Z(m)$ and $a_m(t,x)=\nabla_x\log h_m(t,x)$ for $(t,x)\in[0,S)\times D$. The corresponding weak dynamics satisfy $X_t=B^{Q_m}_{t\wedge\theta}+\int_0^{t\wedge\theta}a_m(s,X_s)\,ds$ and $\tfrac12Q_m[\int_0^\theta|a_m(t,X_t)|^2\,dt]=H(Q_m\mid R)$. Conversely, for any admissible weak drift $u$ inducing the stopped law $Q$ with $\mathbb E^u\int_0^\theta|u_t|^2\,dt<\infty$, the energy projection and the entropy identity yield
	\begin{align*}
		\log Z(m)-\mathbb E^u\left[G_m-\frac12\int_0^\theta|u_t|^2\,dt\right]
		&=H(Q\mid Q_m)
		+\frac12\mathbb E^u\int_0^\theta|u_t|^2\,dt-H(Q\mid R)\\
		&=H(Q\mid Q_m)
		+\frac12\mathbb E^u\int_0^\theta|u_t-u_t^Q|^2\,dt
		\ge0 .
	\end{align*}
	Equality holds precisely when $H(Q\mid Q_m)=0$ and $\mathbb E^u\int_0^\theta|u_t-u_t^Q|^2\,dt=0$, equivalently $Q=Q_m$ and $u_t=u_t^{Q_m}=a_m(t,X_t)$, $dt\,d\mathbb P^u$-almost everywhere on $\{t<\theta\}$. This establishes uniqueness of the optimal weak law and of its implementing drift up to predictable null sets before exit. For the population problem, Proposition~\ref{prop:contractQ} gives $\Pi(Q,m)=\mathcal V(Q)-Js_Q(m_Q-m)^2/2$ for $s_Q>0$, with $\Pi(Q,m)=\mathcal V(Q)$ for $s_Q=0$. Hence $\max_{|m|\le1}\Pi(Q,m)=\mathcal V(Q)$ for every $Q\in\mathcal Q$. For $z\in[-1,1]$, write $I(z)=\tfrac12[(1+z)\log(1+z)+(1-z)\log(1-z)]$, $D_{J,y}(z)=yz+Jz^2/2-I(z)$, $C_\rho(z)=b_\rho e^{D_{J,y}(z)}$ and $\widehat p(z)=C_\rho(z)/(q+C_\rho(z))$. The contraction identity $\mathcal V(Q)=\log(q+C_\rho(z))-d_2(s_Q,\widehat p(z))-\sum_{j\in\{0,+,-\}}\pi_jH(Q_j\mid R_j^\rho)$, together with $d_2(s_Q,\widehat p(z))\ge0$ and $H(Q_j\mid R_j^\rho)\ge0$, yields the two variational representations
	\begin{align*}
		\sup_Q\mathcal V(Q)
		&=\max_{|z|\le1}\log(q+b_\rho e^{D_{J,y}(z)}),\\
		\sup_Q\mathcal V(Q)
		&=\sup_Q\max_{|m|\le1}\Pi(Q,m)
		=\max_{|m|\le1}\sup_Q\Pi(Q,m)
		=\max_{|m|\le1}\log Z(m).
	\end{align*}
	Indeed, $\sup_{Q\in\mathcal Q}\sup_{|m|\le1}\Pi(Q,m)=\sup_{(Q,m)\in\mathcal Q\times[-1,1]}\Pi(Q,m)=\sup_{|m|\le1}\sup_{Q\in\mathcal Q}\Pi(Q,m)$. Continuity of $m\mapsto Z(m)>0$ and $z\mapsto D_{J,y}(z)$ on $[-1,1]$, compactness of $[-1,1]$ and the explicit laws $Q_m$ and $Q^{\widehat p(z),z}$ imply attainment of both extrema. For $J=0$, $G_m=G_0$, $Z(m)=Z(0)$ and $Q_m=Q_0$ for every $m\in[-1,1]$, with unique consistent composition $m=\tanh y$. Since $b_\rho>0$ and $\partial_v\log(q+b_\rho e^v)=b_\rho e^v/(q+b_\rho e^v)>0$, the maximizing compositions coincide with $\operatorname*{arg\,max}_{|z|\le1}D_{J,y}(z)$. For $|z|<1$, $I'(z)=\operatorname{arctanh}z$, $D'_{J,y}(z)=y-d_J(z)$ and $D''_{J,y}(z)=J-(1-z^2)^{-1}=-d'_J(z)$. The endpoint limits $\lim_{z\downarrow-1}D'_{J,y}(z)=+\infty$ and $\lim_{z\uparrow1}D'_{J,y}(z)=-\infty$ imply $\operatorname*{arg\,max}_{|z|\le1}D_{J,y}(z)\subseteq\mathcal M\subset(-1,1)$. For every $z\in\mathcal M$, $\operatorname{arctanh}z=y+Jz$ and $I(z)=z\operatorname{arctanh}z+\tfrac12\log(1-z^2)$ yield $D_{J,y}(z)=-Jz^2/2+\log\cosh(y+Jz)$, whence $q+C_\rho(z)=Z(z)$, $\widehat p(z)=p(z)$ and $Q^{\widehat p(z),z}=Q_z$ by Proposition~\ref{prop:contractQ}. For $y>0$, $D_{J,y}(z)-D_{J,y}(-z)=2yz>0$ for $z\in(0,1]$ and $D'_{J,y}(0)=y>0$, implying $\operatorname*{arg\,max}_{|z|\le1}D_{J,y}(z)\subset(0,1)$. If $0\le J\le1$, strict monotonicity of $d_J$ and $d_J(0)=0$ give a unique positive root. If $J>1$, $\sup_{0\le z\le u_J}d_J(z)=0<y$, $d_J(u_J)=-v_J<0$ and $d'_J(z)>0$ for $z\in(u_J,1)$, giving a unique positive root $m_+\in(u_J,1)$. Consequently, $\operatorname*{arg\,max}_{|z|\le1}D_{J,y}(z)=\{\max\mathcal M\}$ for $y>0$. The identities $D_{J,-y}(-z)=D_{J,y}(z)$ and $d_J(-z)=-d_J(z)$ imply $\operatorname*{arg\,max}_{|z|\le1}D_{J,y}(z)=\{\min\mathcal M\}$ for $y<0$. For $y=0$ and $0\le J\le1$, $\mathcal M=\{0\}$ and $D_{J,0}(z)<D_{J,0}(0)=0$ for $z\ne0$. For $y=0$ and $J>1$, $\mathcal M=\{-z_J,0,z_J\}$, where $z_J\in(u_J,1)$ satisfies $\operatorname{arctanh}z_J=Jz_J$. Since $D''_{J,0}(0)=J-1>0$, $D''_{J,0}(\pm z_J)=J-(1-z_J^2)^{-1}<0$ and $D_{J,0}(-z_J)=D_{J,0}(z_J)$, the stationary composition $0$ is a strict local minimum and $\operatorname*{arg\,max}_{|z|\le1}D_{J,0}(z)=\{-z_J,z_J\}$. Therefore the maximizing laws are $Q_{\max\mathcal M}$ for $y>0$, $Q_{\min\mathcal M}$ for $y<0$ and $\{Q_{\min\mathcal M},Q_{\max\mathcal M}\}$ for $y=0$, with coincident laws counted once. For measurability, let $\mathcal U_\rho=\sigma(U_T^\rho)$ and take a jointly $\mathcal U_\rho\otimes\mathcal B(D)$-measurable version of $(\omega,x)\mapsto w_\rho(\omega,x)=f(U_T^\rho(\omega,x))$. Integration gives $B_\pm\in L^\infty(\mathcal U_\rho)$ with $B_\pm\in[(1-q)\inf f/2,(1-q)\sup f/2]\subset(0,\infty)$, implying $\mathcal U_\rho$-measurability of $b_\rho$ and $y$. The maps $J\mapsto u_J$, $J\mapsto v_J$ are continuous on $(1,\infty)$, and the regions $\{0\le J\le1\}$, $\{J>1,|y|<v_J\}$, $\{J>1,|y|=v_J\}$ and $\{J>1,|y|>v_J\}$ are Borel subsets of $[0,\infty)\times\mathbb R$. On each admissible monotonicity interval $[l_0,r_0]\in\{[-1,1],[-1,-u_J],[-u_J,u_J],[u_J,1]\}$, extend $d_J$ by $d_J(\pm1)=\pm\infty$ and let $\varepsilon_J=1$ on increasing branches and $\varepsilon_J=-1$ on the decreasing branch. For $c_n=(l_n+r_n)/2$, define $(l_{n+1},r_{n+1})=(c_n,r_n)$ if $\varepsilon_J(d_J(c_n)-y)<0$ and $(l_{n+1},r_{n+1})=(l_n,c_n)$ otherwise. Each $(J,y)\mapsto(l_n,r_n,c_n)$ is Borel, $r_n-l_n=2^{-n}(r_0-l_0)$ and $\lim_{n\to\infty}l_n=\lim_{n\to\infty}r_n$ equals the corresponding root, with coincident endpoint roots identified at $y=\pm v_J$. Hence all ordered equilibrium branches, including $m_-=\min\mathcal M$ and $m_+=\max\mathcal M$, admit Borel selections. For every bounded measurable path functional $v$, $(\omega,m)\mapsto Q_m^\omega(v)=R(ve^{G_m(\omega,\cdot)})/Z(m,\omega)$ is jointly $\mathcal U_\rho\otimes\mathcal B([-1,1])$-measurable. Likewise, the Dirichlet kernel representation of $h_m(t,x)$ and its interior spatial difference quotients yield joint measurability of $(\omega,m,t,x)\mapsto(h_m(t,x),\nabla_xh_m(t,x))$ on $\Omega\times[-1,1]\times[0,S)\times D$. Since $h_m(t,x)\ge e^{-C}>0$, every measurable equilibrium selection $m^\star$ induces the feedback $u_t^\star=\ind_{\{t<\theta\}}\nabla_xh_{m^\star}(t,X_t)/h_{m^\star}(t,X_t)$, extended by zero on $\{t\ge\theta\}$. Adaptedness and continuity of $X$, together with $\mathcal U_\rho$-measurability of $m^\star$, give progressivity with respect to $(\mathcal U_\rho\vee\mathcal H_t)_{0\le t\le S}$ and a predictable version up to $dt\,dQ_{m^\star}$-null sets. The resulting control depends exclusively on $(U_T^\rho,X_{\cdot\wedge t})$ at time $t$, completing the proof.
\end{proof}

\begin{corollary}
For $J>1$ the equilibrium is unique precisely when $|y|>v_J$. Among distinct equilibria the ordering by $\mathcal V(Q_m)$, by $\Pi(Q_m,m)$ and by $p(m)$ agrees, including ties. Along a simple root with $J$ and $B_\pm$ held constant,
$\partial_\lambda m=1/d'_J(m)$,
$\partial_\lambda\log Z(m)=p(m)m$,
$\partial_\lambda p(m)=p(m)(1-p(m))m$ and
$\partial_\lambda^2\log Z(m)=p(m)/d'_J(m)+p(m)(1-p(m))m^2$.
\end{corollary}

\begin{remark}
Only an equilibrium law can be a maximizing law, even when all announcements give the same price for $J=0$. At $J>1,y=0$, equal optimizing values need not imply equal path laws. Their conditional terminal means have opposite signs, and the exit laws conditional on exit coincide. For $|y|<v_J$ the middle equilibrium has $d'_J(m)<0$ and a negative conditional response to the tilt. Such a response cannot persist on a smooth globally maximizing branch, since $\sup_Q\mathcal V(Q)$ is convex in $\lambda$ and the middle root is a strict local minimum of the composition profile.
\end{remark}

\subsection{A sharp loss bound for near-optimal path laws}

The curvature at an equilibrium governs the comparison between a unilateral loss and a loss of aggregate potential. For $m\in\mathcal M$ define the loss $\mathfrak L_m(Q)=\mathcal V(Q_m)-\mathcal V(Q)$ and the unilateral regret $\mathfrak R_m(Q)=\Pi(Q_m,m)-\Pi(Q,m)$. The latter equals $H(Q|Q_m)$ and is always nonnegative. For $m\in(-1,1)$ and $z\in[-1,1]$ let
$K_m(z)=I(z)-I(m)-(z-m)\operatorname{arctanh}m$.
On the two-point space this is relative entropy between the probabilities $(1+z)/2$ and $(1+m)/2$ of the positive sign. Use $\|Q-P\|_{\TV}=\sup_F|Q(F)-P(F)|$ for the distance between probabilities in this subsection.

\begin{proposition}
Let $m\in\mathcal M$, $s=s_Q$, $z=m_Q$. Then
$\mathfrak L_m(Q)=d_2(s,p(m))+s[K_m(z)-J(z-m)^2/2]+\sum_j\pi_j H(Q_j|R_j^\rho)$.
If $d'_J(m)>0$, then $\mathfrak L_m(Q)\ge c_m\mathfrak R_m(Q)$ on a total variation neighborhood of $Q_m$ for some $c_m>0$. If $d'_J(m)<0$ or $d'_J(m)=0$ with $m\ne0$, $Q_m$ is a saddle in every such neighborhood. At $J=1,y=0$ there is a numerical $c_0>0$ such that globally
$\mathfrak L_0(Q)\ge c_0\min\{\mathfrak R_0(Q),\mathfrak R_0(Q)^2\}$.
In this last bound the quadratic power of the regret for small regret and the resulting fourth power of total variation are sharp.
\end{proposition}
\begin{proof}
Write $p=p(m)$, $T_Q=\sum_j\pi_jH(Q_j|R_j^\rho)$ and $U_Q=d_2(s,p)+T_Q$. The cell distribution of $Q_m$ is $(1-p,p(1+m)/2,p(1-m)/2)$. Factoring the likelihood of $Q$ relative to $Q_m$ into its cell ratio and the normalized conditional densities gives
$H(Q|Q_m)=U_Q+sK_m(z)$,
since
$K_m(z)=\sum_{e=\pm1}(1+ez)\log((1+ez)/(1+em))/2$.
Proposition~\ref{prop:contractQ} gives
$\mathfrak L_m(Q)=U_Q+s[K_m(z)-J(z-m)^2/2]$.
In the interior, Taylor's formula integrated along $m+t(z-m)$ yields
$K_m(z)=(z-m)^2\int_0^1 (1-t)[1-(m+t(z-m))^2]^{-1}dt$.
When $d'_J(m)>0$, choose $0<\eta<1-|m|$ so that
$a_m^-:=\inf_{|v-m|\le\eta}(1-v^2)^{-1}>J$
and
$a_m^+:=\sup_{|v-m|\le\eta}(1-v^2)^{-1}<\infty$.
For $|z-m|\le\eta$ the bounds
$K_m(z)-J(z-m)^2/2\ge(a_m^--J)(z-m)^2/2$
and $K_m(z)\le a_m^+(z-m)^2/2$ give the assertion with $c_m=\min\{1,(a_m^--J)/a_m^+\}$. To see the size of the neighborhood directly, write $t_Q=\|Q-Q_m\|_{\TV}$. Then $|s-p|\le t_Q$, $|n_Q-pm|\le2t_Q$ and $|z-m|\le3t_Q/(p-t_Q)$ when $t_Q<p$. The condition $t_Q<p\eta/(3+\eta)$ therefore suffices. For the converse cases take $Q=Q^{p,m+v}$ with $|v|<1-|m|$, so $U_Q=0$, $t_Q=p|v|/2$. The expansion
\begin{align*}
 p^{-1}\mathfrak L_m(Q^{p,m+v})
 &=\frac{d'_J(m)}2v^2+
   \frac{m}{3(1-m^2)^2}v^3+
   \frac{1+3m^2}{12(1-m^2)^3}v^4+O_m(|v|^5),\\
 p^{-1}\mathfrak R_m(Q^{p,m+v})
 &=\frac{v^2}{2(1-m^2)}+O_m(|v|^3)
\end{align*}
follows by differentiating $I''(m)=(1-m^2)^{-1}$ twice. If $d'_J(m)<0$ both signs of small $v\ne0$ increase the potential. If $d'_J(m)=0$, $m\ne0$, choose $mv<0$ to obtain an increase. The family $Q^{p+v,m}$ has $\mathfrak L_m=d_2(p+v,p)>0$ for $0<|v|<\min(p,1-p)$ and converges in total variation to $Q_m$. This proves the saddle statements. At $J=1,m=0$, the series
$I(z)=\sum_{k\ge1}z^{2k}/[(2k)(2k-1)]$
converges on $[-1,1]$ by comparison with $\sum k^{-2}$ and follows by integrating the series for $\operatorname{arctanh}$ in the interior. Hence $K_0(z)=I(z)\le(\log2)z^2$ and $I(z)-z^2/2\ge z^4/12$. If $a=\mathfrak R_0(Q)=U_Q+sI(z)$ and $U_Q\ge a/2$, then $\mathfrak L_0\ge a/2$. If $U_Q<a/2$, $sI(z)>a/2$ and
$\mathfrak L_0\ge sz^4/12\ge(sI(z))^2/[12(\log2)^2]\ge a^2/[48(\log2)^2]$
using $s\le1$. This includes $s=0$ in the first case and proves the claimed global bound. Pinsker's inequality $\mathfrak R_0(Q)\ge2t_Q^2$ and $t_Q\le1$ yield $\mathfrak L_0(Q)\ge 2c_0 t_Q^4$. Along $Q^{p,v}$ we have $\mathfrak L_0=pv^4/12+O(pv^6)$,
$\mathfrak R_0=pv^2/2+O(pv^4)$ and $t_Q=p|v|/2$. Their ratios $\mathfrak L_0/\mathfrak R_0^2\to1/(3p)$ and $\mathfrak L_0/t_Q^4\to4/(3p^3)$ exclude every smaller exponent at zero. For the reverse implication on powers, suppose an estimate $\mathfrak L_0\ge C\mathfrak R_0^\gamma$ held on a whole neighborhood with $\gamma<2$ and $C>0$. Then $\mathfrak L_0(Q^{p,v})/\mathfrak R_0(Q^{p,v})^\gamma=O(|v|^{4-2\gamma})\to0$, a contradiction. Replacing $\mathfrak R_0$ by the distance gives the exponent $4-\gamma$ by the same path. The same family at $d'_J(m)>0$ gives $\mathfrak L_m/\mathfrak R_m\to1-J(1-m^2)$, identifying the loss of the quadratic curvature as $J(1-m^2)\uparrow1$. All comparison laws used here have finite entropy by boundedness of $dQ^{s,z}/dR$, so these variations are feasible stopped controls.
\end{proof}

\begin{corollary}
At $J=1,y=0$ a potential loss at most $\epsilon<c_0$ gives
$Q\int_0^\theta |u_t^Q-a_0(t,X_t)|^2dt\le2(\epsilon/c_0)^{1/2}$.
The order $\epsilon^{1/2}$ cannot be improved for the squared drift distance. At a locally maximizing simple root the analogous local estimate is $2\epsilon/c_m$.
\end{corollary}

\subsection{The tilt induced by a single public sample}

The price at zero announcement and the signed conditional odds average the same field against different functions. Define $\mu_\rho=\E f(U_T^\rho(0))$, $\mu=F_f(a)$, $\beta_\rho=(1-q)\mu_\rho/2$ and $\bar p_\rho=2\beta_\rho/(q+2\beta_\rho)$. By stationarity $\E B_+=\E B_-=\beta_\rho$. The distinction between $\bar p_\rho$ and $p_*$ will avoid a rate assumption on the local one-point law. We use $\mathcal Z$ and $r$ as in Theorem~\ref{thm:cusp} and write $\phi_1=\varphi_++\varphi_-=k$.

\begin{lemma}\label{lem:odds}
Suppose $\lambda=\ell r$. Then in $L^2$ jointly,
\begin{align*}
 \left(\frac{y}{r},\frac{b_\rho-2\beta_\rho}{r},
                  \frac{p(0)-\bar p_\rho}{r}\right)
 &\longrightarrow \left(H,\mathcal Z(\phi_1),
                  \frac{q\mathcal Z(\phi_1)}{(q+2B_*)^2}\right),\\
 \frac{\log Z(0)-\log(q+2\beta_\rho)}{r}
 &\longrightarrow \frac{\mathcal Z(\phi_1)}{q+2B_*}.
\end{align*}
The variable $H-\ell$ has a symmetric absolutely continuous distribution with nonzero variance. 
\end{lemma}
\begin{proof}
For $e\in\{+,-\}$, write $\Delta_e=(B_e-\beta_\rho)/r$. Theorems~\ref{thm:ew} and \ref{thm:wick} apply to $\varphi_e$ since the killed density satisfies $0\le k(z)\le G_S(z)$ on $D$ and is extended by zero. Hence $(\Delta_+,\Delta_-)\to(\mathcal Z(\varphi_+),\mathcal Z(\varphi_-))$ in $L^2$. Also $\mu_\rho\to\mu$ by the one-point convergence of \cite{DHL}, and $B_e,\beta_\rho$ belong to the deterministic interval $[(1-q)w_{\min}/2,(1-q)w_{\max}/2]$. For any $C^1$ function $F$ on a neighborhood of this square and of $\lambda=0$, set $b=(B_+,B_-,\ell r)$, $b^0=(\beta_\rho,\beta_\rho,0)$, $b^*=(B_*,B_*,0)$ and $v=(\Delta_+,\Delta_-,\ell)$. Then
$[F(b)-F(b^0)]/r-\nabla F(b^*)\cdot v=\int_0^1[\nabla F(b^0+trv)-\nabla F(b^*)]\cdot v\,dt$.
The supremum of the bracket over $t\in[0,1]$ tends to zero in probability and is bounded. Since $|v|^2$ is uniformly integrable along every sequence $\rho\downarrow0$ by strong $L^2$ convergence, the right side tends to zero in $L^2$. The functions $\lambda+\log(B_+/B_-)/2$, $2\sqrt{B_+B_-}$, $1-q/(q+B_+e^\lambda+B_-e^{-\lambda})$ and $\log(q+B_+e^\lambda+B_-e^{-\lambda})$ have respective gradients at $b^*$ equal to
$(1/(2B_*),-1/(2B_*),1)$, $(1,1,0)$, $q(1,1,0)/(q+2B_*)^2$ and $(1,1,0)/(q+2B_*)$. This proves the convergence and also gives $(p_\rho-\bar p_\rho)/r\to q\mathcal Z(\phi_1)/(q+2B_*)^2$ in $L^2$. Let $\mathscr S$ be reflection in the first axis coordinate, $\mathscr S(x_1,x')=(-x_1,x')$. The covariance of $W$ is invariant under $\mathscr S$, and $\phi_0\circ\mathscr S=-\phi_0$, $\phi_1\circ\mathscr S=\phi_1$. Consequently the joint law of $(\mathcal Z(\phi_0),\mathcal Z(\phi_1))$ is invariant under sign reversal of the first component, giving zero covariance. In the first regime the vector is Gaussian, and the variance of $\mathcal Z(\phi_0)$ is a strictly positive constant times
$\int_{\Re^d}|\widehat\phi_0(\xi)|^2|\xi|^{2-d}\int_0^T e^{-s|\xi|^2}ds\,d\xi$.
Finiteness follows from integrability at zero and Plancherel off the unit ball, and positivity follows since $k>0$ in $D$ and $b_f\bar\sigma\ne0$. This proves independence and the Gaussian assertion. In the second regime the law and nondegeneracy of the first component follow from Proposition~\ref{prop:HSlaw}. To check dependence without a distributional approximation, let $C(x-z)$ denote the covariance kernel of $Y_T$ and use the convention $C(u)=\bar\sigma^2\int_0^T(P_{2s}R)(u)\,ds$ for $u\ne0$. For compactly supported bounded $v$ write $J_v={:}Y_T^2{:}(v)$. Pairing the six Gaussian factors at three distinct locations, with self-pairings removed, gives
\begin{align*}
 \E[J_{\phi_0}^2J_{\phi_1}]
 &=8\int_{D^3}\phi_0(x)\phi_0(z)\phi_1(t)
              C(x-z)C(x-t)C(z-t)\,dx\,dz\,dt\\
 &=8\int_D k(t)\int_{D^2}v_t(x)C(x-z)v_t(z)\,dx\,dz\,dt,
 \hspace{1em} v_t(x)=\phi_0(x)C(x-t).
\end{align*}
Indeed Gaussian smoothing first gives this identity with a bounded $C_\epsilon$ and the smoothed Wick squares. The bound $C_\epsilon(u)\le C_1(1+\log^+(1/|u|))$ on $D-D$ uniformly for $0<\epsilon\le1$ follows by integrating $C_2/(|u|^2+s+\epsilon)$, and H\"older's inequality with exponents $(3,3,3)$ bounds the product by integrable logarithmic powers. The left side converges by second-chaos $L^3$ convergence from the $L^2$ construction and Gaussian hypercontractivity. For every $t\in D$, $v_t\in L^1\cap L^2$ is nonzero, since $C(u)>0$ off zero. The same Fourier formula, now with $v_t$ in place of $\phi_0$, gives a strictly positive quadratic form. Hence $\E[J_{\phi_0}^2J_{\phi_1}]>0$ and the two centered variables cannot be independent. Multiplication by the nonzero constants $F_f''(0)/2$ and $1/(2B_*)$ preserves this conclusion.
\end{proof}

\subsection{The random cubic and the marked equilibrium set}

The composition and the price must be expanded at different orders. The event at which a cubic has a double root is irrelevant for convergence of a selected branch almost surely, yet the distance from that event controls the response to small monetary shocks. We first keep the actual tilt $h=y/r$ in the deterministic expansions. For $c\in\Re$ let $\mathcal B_c=\varnothing$ if $c<0$, $\mathcal B_0=\{0\}$ and $\mathcal B_c=\{-2c^{3/2}/3,2c^{3/2}/3\}$ if $c>0$. These are exactly the values of $h$ for which $\mathcal X_c(h)$ contains a multiple root.

\begin{lemma}\label{lem:branches}
Let $J=1+c\delta^2$, $y=\delta^3 h$. Every $m\in\mathcal M$ satisfies
$|m|/\delta\le C(\sqrt{|c|}+|h|^{1/3})$ with an absolute $C$. Uniformly for $h$ in a compact subset of $\Re\setminus\mathcal B_c$, the roots are simple for small $\delta$ and admit an increasing bijection $x\in\mathcal X_c(h)\mapsto m(x)$ with
\begin{align*}
 \frac{m(x)}{\delta}
 &=x-\delta^2\frac{x^5}{5(x^2-c)}+O(\delta^4),\\
 \delta^2\partial_\lambda m(x)
 &=\frac1{x^2-c}
    -\delta^2\frac{x^4-2x^6/[5(x^2-c)]}{(x^2-c)^2}+O(\delta^4).
\end{align*}
On bounded $x,h$ sets the value at the announcement $\delta x$ satisfies, with $p_\rho=b_\rho/(q+b_\rho)$,
\begin{align*}
 \log Z(\delta x)-\log Z(0)
 &=p_\rho\big[\delta^4 V_{c,h}(x)+\delta^6 W_{c,h}(x)\big]+O(\delta^8),\\
 W_{c,h}(x)
 &=\frac{(h+cx)^2-h^2}{2}-\frac{x^3(h+cx)}3+\frac{x^6}{45}.
\end{align*}
At the paired roots $m(x)$ the same expansion has $W_{c,h}(x)=-x^6/30-h^2/2$. All the constants in the value estimates are uniform over $B_\pm$ in the deterministic compact interval of Lemma~\ref{lem:odds}.
\end{lemma}
\begin{proof}
For $0\le z<1$, $\operatorname{arctanh}z-z=\sum_{j\ge1}z^{2j+1}/(2j+1)\ge z^3/3$. For negative $z$ use oddness and absolute values. Since $\operatorname{arctanh}m-m=\delta^3 h+c\delta^2m$, $t=|m|/\delta$ satisfies $t^3/3\le |h|+|c|t$. If $t^2\ge6|c|$ this gives $t^3\le6|h|$ and otherwise $t<\sqrt{6|c|}$. The same bound applies to the roots of $P_c(x)=x^3/3-cx=h$. On a closed bounded interval containing the ranges in its interior, let $P_{c,\delta}(v)=\delta^{-3}d_J(\delta v)$. Whenever $\delta |v|\le1/2$, differentiation of the convergent series gives
$P_{c,\delta}(v)=P_c(v)+\delta^2v^5/5+O(\delta^4)$,
$P'_{c,\delta}(v)=v^2-c+\delta^2v^4+O(\delta^4)$ and
$P''_{c,\delta}(v)=2v+4\delta^2v^3+O(\delta^4)$,
uniformly on the interval. If $K$ is a compact subset disjoint from $\mathcal B_c$, then $\{(h,x)\colon h\in K,\,P_c(x)=h\}$ is compact and $\inf |x^2-c|=a_K>0$ on it. The distance between distinct roots at the same $h$ has a positive lower bound, since two coalescing roots would give a zero of $P'_c$ at a root by Rolle's theorem. Choose $\epsilon>0$ sufficiently small for the intervals $[x-\epsilon,x+\epsilon]$ to be disjoint at each $h$ and $|P'_c(v)|\ge a_K/2$ there. Then $P_c(v)-h$ has opposite signs at their endpoints with absolute values at least $a_K\epsilon/2$, so $P_{c,\delta}-h$ has a unique root in each for small $\delta$. If a sequence of additional roots existed at $h_j\to h\in K$, a convergent subsequence would limit to a root at $h$ and the implicit function theorem would give a nearby root of $P_c(v)=h_j$. This contradicts the extra root lying outside the chosen intervals. Writing $v=m(x)/\delta$ gives $|v-x|\le2|P_c(v)-h|/a_K=O(\delta^2)$ and then
$0=(x^2-c)(v-x)+\delta^2x^5/5+O(\delta^4)$.
At constant $J,\rho,B_\pm$, $\partial_\lambda y=1$ and
$\delta^2\partial_\lambda m=1/P'_{c,\delta}(v)$.
The expansion of $v$ gives
$P'_{c,\delta}(v)=x^2-c+\delta^2[x^4-2x^6/(5(x^2-c))]+O(\delta^4)$,
and inversion is uniform by $a_K>0$. For the value let
$A_\delta(x)=\log\cosh(\delta x+\delta^3(h+cx))-(1+c\delta^2)\delta^2 x^2/2$.
Taylor's formula $\log\cosh u=u^2/2-u^4/12+u^6/45+O(u^8)$ gives
\begin{align*}
 A_\delta(x)
 &=\delta^4\left[x(h+cx)-\frac{cx^2}2-\frac{x^4}{12}\right]+\delta^6\left[\frac{(h+cx)^2}2-\frac{x^3(h+cx)}3+\frac{x^6}{45}\right]
    +O(\delta^8).
\end{align*}
The function $a\mapsto\log(q+b_\rho e^a)$ has derivative $p_\rho$ at zero and second derivative in $[0,1/4]$. Subtracting its values at $A_\delta(x)$ and $A_\delta(0)$ proves the expression with $W_{c,h}$. For a paired root $v=x+O(\delta^2)$, $V'_{c,h}(x)=0$ and $V_{c,h}(v)=V_{c,h}(x)+O(\delta^4)$, while $W_{c,h}(v)=W_{c,h}(x)+O(\delta^2)$. The relation $h+cx=x^3/3$ gives $W_{c,h}(x)=(1/18-1/9+1/45)x^6-h^2/2=-x^6/30-h^2/2$. As a consistency check, for the constrained profile $D_{J,y}(\delta v)$ the expansion $I(\delta v)=\delta^2v^2/2+\delta^4v^4/12+\delta^6v^6/30+O(\delta^8)$ gives $D_{J,y}(\delta v)=\delta^4 V_{c,h}(v)-\delta^6v^6/30+O(\delta^8)$. Its value at a paired root coincides exactly with $A_\delta(v)$ by Proposition~\ref{prop:contractQ}, but $D_{J,y}(0)=0$ while $A_\delta(0)=\delta^6h^2/2+O(\delta^{12})$. The subtraction at $x=0$ is essential for the last term. The deterministic estimates use $h$ itself in every coefficient, so no rate of convergence for the environmental fluctuation enters.
\end{proof}

\begin{proof}[Proof of Theorem~\ref{thm:cusp}]
	Let $h_\rho=y/r$, $r=\delta^3$, $J=1+c\delta^2$, $\lambda=\ell r$ and $\mathcal E_c=\mathcal B_c\cup\{0\}$. Lemma~\ref{lem:odds} yields $\|h_\rho-H\|_2\to0$, $B_\pm\xrightarrow{\P}B_*$, $b_\rho=2\sqrt{B_+B_-}\xrightarrow{\P}2B_*$ and $p_\rho=b_\rho/(q+b_\rho)\xrightarrow{\P}p_*=2B_* /(q+2B_*)$. Since $\mathcal L(H)\ll\operatorname{Leb}$ and $|\mathcal E_c|\le3$, $\P(H\in\mathcal E_c)=0$. For every $\eta>0$, there exist $M>1$ and $b\in(0,1)$ satisfying $\P(|H|>M)+\P(\dist(H,\mathcal E_c)\le2b)<\eta$. Define $E_\rho=\{|H|\le M,\ \dist(H,\mathcal E_c)>2b,\ |h_\rho-H|<b\}$ and $K=\{u\in\mathbb R:|u|\le M+1,\ \dist(u,\mathcal E_c)\ge b\}$. Chebyshev's inequality gives $\P(E_\rho^c)\le\eta+b^{-2}\|h_\rho-H\|_2^2$, whence $\limsup_{\rho\downarrow0}\P(E_\rho^c)\le\eta$. On $E_\rho$, for $u_t=H+t(h_\rho-H)$, $t\in[0,1]$, we have $|u_t|\le|H|+|h_\rho-H|\le M+1$ and $\dist(u_t,\mathcal E_c)\ge\dist(H,\mathcal E_c)-|h_\rho-H|>b$, implying $\{u_t:0\le t\le1\}\subseteq K$. Let $P_c(x)=x^3/3-cx$, $\mathcal X_c(u)=\{x\in\mathbb R:P_c(x)=u\}$ and $a_K=\inf\{|x^2-c|:u\in K,\ x\in\mathcal X_c(u)\}>0$. By Lemma~\ref{lem:branches}, $\sup_{u\in K}\max_{x\in\mathcal X_c(u)}|x|\le C_K<\infty$. Since $K\cap\mathcal B_c=\varnothing$, the number $k=|\mathcal X_c(H)|=|\mathcal X_c(u_t)|\in\{1,3\}$ is constant over $t\in[0,1]$. For the increasingly ordered roots $x_1(u)<\cdots<x_k(u)$, implicit differentiation of $P_c(x_i(u))=u$ yields $x_i'(u)=(x_i(u)^2-c)^{-1}$ and $x_i''(u)=-2x_i(u)(x_i(u)^2-c)^{-3}$. Consequently, $\sup_{0\le t\le1}\max_{1\le i\le k}|x_i'(u_t)|\le a_K^{-1}$ and $\sup_{0\le t\le1}\max_{1\le i\le k}|x_i''(u_t)|\le2C_Ka_K^{-3}$. Integration along $u_t$ gives $\max_{1\le i\le k}|x_i(h_\rho)-x_i(H)|\le a_K^{-1}|h_\rho-H|$ and $\max_{1\le i\le k}|(x_i(h_\rho)^2-c)^{-1}-(x_i(H)^2-c)^{-1}|\le2C_Ka_K^{-3}|h_\rho-H|$. For $\rho<\rho_0(K)$, Lemma~\ref{lem:branches} supplies an increasing bijection $\mathcal X_c(h_\rho)\ni x_i(h_\rho)\mapsto m_i\in\mathcal M$, with $d'_J(m_i)\ne0$, $m_i/\delta=x_i(h_\rho)+O_K(\delta^2)$ and $\delta^2\partial_\lambda m_i=(x_i(h_\rho)^2-c)^{-1}+O_K(\delta^2)$. Hence, uniformly on $E_\rho$,
	\begin{align*}
		&\max_{1\le i\le k}
		\left\{\left|\frac{m_i}{\delta}-x_i(H)\right|
		+\left|\delta^2\partial_\lambda m_i
		-\frac1{x_i(H)^2-c}\right|\right\}\le C_K\big(\delta^2+|h_\rho-H|\big).
	\end{align*}
	Writing $d_{\rm H}$ for the Hausdorff metric, $d_{\rm H}(\delta^{-1}\mathcal M,\mathcal X_c(H))\le\max_{1\le i\le k}|m_i/\delta-x_i(H)|$ on $E_\rho$. Therefore, for every $\epsilon>0$, $\limsup_{\rho\downarrow0}\P(|\mathcal M|\ne|\mathcal X_c(H)|)\le\eta$ and $\limsup_{\rho\downarrow0}\P(d_{\rm H}(\delta^{-1}\mathcal M,\mathcal X_c(H))>\epsilon)\le\eta+\limsup_{\rho\downarrow0}\P(C_K(\delta^2+|h_\rho-H|)>\epsilon)=\eta$. Letting $\eta\downarrow0$ establishes $\P(|\mathcal M|=|\mathcal X_c(H)|)\to1$ and $d_{\rm H}(\delta^{-1}\mathcal M,\mathcal X_c(H))\xrightarrow{\P}0$, including $c=0$, for which $P_0'(x)=x^2$ vanishes only at $x=0$ and $\P(H=0)=0$. On $E_\rho$, let $a_i=\log Z(m_i)-\log Z(0)$ and $V_{c,u}(x)=ux+cx^2/2-x^4/12$. Lemma~\ref{lem:branches} gives $\delta^{-4}a_i=p_\rho V_{c,h_\rho}(x_i(h_\rho))-\delta^2p_\rho\{x_i(h_\rho)^6/30+h_\rho^2/2\}+O_K(\delta^4)$. Since $\partial_xV_{c,u}(x_i(u))=u+cx_i(u)-x_i(u)^3/3=0$, differentiation along each branch yields $\frac{d}{du}V_{c,u}(x_i(u))=x_i(u)+\partial_xV_{c,u}(x_i(u))x_i'(u)=x_i(u)$. Consequently, $|V_{c,h_\rho}(x_i(h_\rho))-V_{c,H}(x_i(H))|=|\int_H^{h_\rho}x_i(u)\,du|\le C_K|h_\rho-H|$ and $\max_{1\le i\le k}|a_i|\le C_K\delta^4$. Using $1-p(m_i)=q/Z(m_i)=(1-p(0))e^{-a_i}$ and $|1-e^{-v}-v|\le v^2e^{|v|}/2$, we obtain, uniformly over $1\le i\le k$,
	\begin{align*}
		\left|\delta^{-4}a_i-p_*V_{c,H}(x_i(H))\right|
		&\le C_K\big(\delta^2+|p_\rho-p_*|+|h_\rho-H|\big),\\
		p(m_i)-p(0)
		&=(1-p(0))(1-e^{-a_i})
		=(1-p(0))a_i+O_K(\delta^8).
	\end{align*}
	Moreover, $Z(0)=q+b_\rho\cosh(y)$, $p(0)=b_\rho\cosh(y)/(q+b_\rho\cosh(y))$ and $p(0)-p_\rho=qb_\rho(\cosh(y)-1)/[(q+b_\rho\cosh(y))(q+b_\rho)]$. Since $y=\delta^3h_\rho$ and $\sup_{E_\rho}|h_\rho|\le M+1$, $|p(0)-p_\rho|\le C_K\delta^6$ on $E_\rho$, while Lemma~\ref{lem:odds} gives $p(0)\xrightarrow{\P}p_*$. It follows that $\max_{1\le i\le k}|\delta^{-4}(p(m_i)-p(0))-p_*(1-p_*)V_{c,H}(x_i(H))|\le C_K\{\delta^2+|p_\rho-p_*|+|h_\rho-H|\}$ on $E_\rho$. Define $\mathcal A_\rho(m)=(m/\delta,\delta^{-4}[\log Z(m)-\log Z(0)],\delta^{-4}[p(m)-p(0)],\delta^2\partial_\lambda m)$ and $\mathcal A(x)=(x,p_*V_{c,H}(x),p_*(1-p_*)V_{c,H}(x),(x^2-c)^{-1})$. The preceding estimates imply $\max_{1\le i\le k}|\mathcal A_\rho(m_i)-\mathcal A(x_i(H))|\le C_K(\delta^2+|h_\rho-H|+|p_\rho-p_*|)$ on $E_\rho$. Since $\limsup_{\rho\downarrow0}\P(E_\rho^c)\le\eta$ for arbitrary $\eta>0$, $\max_{1\le i\le k}|\mathcal A_\rho(m_i)-\mathcal A(x_i(H))|\xrightarrow{\P}0$, with arbitrary finite extensions on the event of unsuccessful matching or nonsimple roots, whose probability tends to zero. For $u>0$ and $x>0$, $V_{c,u}(x)-V_{c,u}(-x)=2ux>0$, $\partial_xV_{c,u}(0)=u>0$ and $\lim_{|x|\to\infty}V_{c,u}(x)=-\infty$, implying $\operatorname*{arg\,max}_{x\in\mathbb R}V_{c,u}(x)\subseteq(0,\infty)$. If $c>0$, then $P_c(x)=x(x^2-3c)/3\le0$ for $0\le x\le\sqrt{3c}$ and $P_c'(x)=x^2-c>0$ for $x>\sqrt{3c}$. If $c\le0$, $P_c$ is strictly increasing on $[0,\infty)$. Hence $|\mathcal X_c(u)\cap(0,\infty)|=1$ for $u>0$ and $\operatorname*{arg\,max}_{x\in\mathbb R}V_{c,u}(x)=\{\max\mathcal X_c(u)\}$. The identities $V_{c,-u}(-x)=V_{c,u}(x)$ and $P_c(-x)=-P_c(x)$ give $\operatorname*{arg\,max}_{x\in\mathbb R}V_{c,u}(x)=\{\min\mathcal X_c(u)\}$ for $u<0$. Since $\P(H=0)=0$, the random maximizer $w=\operatorname*{arg\,max}_{x\in\mathbb R}V_{c,H}(x)$ is almost surely unique and satisfies $w=\max\mathcal X_c(H)$ on $\{H>0\}$ and $w=\min\mathcal X_c(H)$ on $\{H<0\}$. On $E_\rho$, $\sgn(y)=\sgn(h_\rho)=\sgn(H)$, so Theorem~\ref{thm:control} gives $m^\star=m_k$ on $E_\rho\cap\{H>0\}$ and $m^\star=m_1$ on $E_\rho\cap\{H<0\}$. Consequently, $|m^\star/\delta-w|\le C_K(\delta^2+|h_\rho-H|)$ on $E_\rho$, yielding $m^\star/\delta\xrightarrow{\P}w$ for every measurable choice of maximizing equilibrium. All convergences hold on the original noise space. Furthermore, for $M_\rho=\max_{m\in\mathcal M}|m|/\delta$, the global estimate of Lemma~\ref{lem:branches} gives $M_\rho^6\le C(\sqrt{|c|}+|h_\rho|^{1/3})^6\le C'(|c|^3+|h_\rho|^2)$. Since $\E||h_\rho|^2-|H|^2|\le\|h_\rho-H\|_2(\|h_\rho\|_2+\|H\|_2)\to0$, the family $\{|h_{\rho_n}|^2:n\ge1\}$ is uniformly integrable along every sequence $\rho_n\downarrow0$. Similarly, $|w|^6\le C(|c|^3+|H|^2)\in L^1(\P)$ and $|m^\star/\delta-w|^6\le2^5(M_\rho^6+|w|^6)$. Vitali's convergence theorem therefore yields $\E|m^\star/\delta-w|^6\to0$. Finally, Lemma~\ref{lem:odds} gives $\delta^{-3}\{\log Z(0)-\log(q+2\beta_\rho)\}\xrightarrow{L^2(\P)}\mathcal Z(\phi_1)/(q+2B_*)$, while $\max_{m\in\mathcal M}|\log Z(m)-\log Z(0)|=O_{\P}(\delta^4)$. The common level fluctuation is consequently of order $O_{\P}(\delta^3)$, exceeding the branch-dependent scale $\delta^4$ whenever the limiting level fluctuation is nondegenerate. Centering by $\log Z(0)$ and $p(0)$ under the same realization of $U_T^\rho$ removes this common contribution and identifies the asserted fourth-order equilibrium fluctuations.
\end{proof}

\begin{corollary}
Let $m^\star$ be the largest maximizing root. Then $m^\star/\delta\to w$ in $L^6$. For $c>0$, the law of $w$ is supported on $\{|x|\ge\sqrt{3c}\}$, although the full limiting equilibrium set can also intersect $(-\sqrt c,\sqrt c)$.
\end{corollary}

\subsection{Coalescing roots and the value lost at a fold}

There are two distinct failures of a linear response formula. At $c>0$ the root with negative local slope meets a root with positive local slope at a double root. At $c=0$ all three algebraic roots meet at the origin for zero tilt. An expansion at the moving double root, including its displacement from the critical cubic, distinguishes these events. In this subsection a deterministic change of $y$ is implemented by varying $\lambda$ with $B_\pm$ unchanged.

\begin{proposition}
Let $c>0$, $J=1+c\delta^2$, $a_\delta=u_J/\delta$, $b_\delta=v_J/\delta^3$ and $A_\delta=a_\delta J^2$. Then
$a_\delta=\sqrt c-c^{3/2}\delta^2/2+O_c(\delta^4)$,
$b_\delta=2c^{3/2}/3-c^{5/2}\delta^2/5+O_c(\delta^4)$.
For $h=-b_\delta+t$, $0<t<t_0(c)$, the two positive roots $m_-<m_+$ satisfy
\begin{align*}
 \frac{m_\pm}{\delta}
 &=a_\delta\pm\sqrt{t/A_\delta}
    -\frac{(1+3u_J^2)J^3}{6A_\delta^2}\,t+O_c(t^{3/2}),\\
 \delta^2\partial_\lambda m_\pm
 &=\pm\frac1{2\sqrt{A_\delta t}}+O_c(1),\\
 \log Z(m_+)-\log Z(m_-)
 &=\frac{4\delta^4}{3\sqrt{A_\delta}}\,
     \widehat p_t(u_J)t^{3/2}+O_c(\delta^4t^{5/2}),
\end{align*}
where $\widehat p_t$ is $\widehat p$ at $y=\delta^3(-b_\delta+t)$. The errors are uniform for $0<\delta<\delta_0(c)$, $B_\pm$ in their deterministic bounds. At $h=b_\delta-t$ the negative roots are their reflections, with the same loss between the outer and the middle equilibrium.
\end{proposition}
\begin{proof}
Recall $P_{c,\delta}(x)=\delta^{-3}d_J(\delta x)$ and
$P'_{c,\delta}(x)=x^2/(1-\delta^2 x^2)-c$.
The positive stationary point is $a_\delta=\sqrt{c/(1+c\delta^2)}$. Since $P_{c,\delta}(a_\delta)=-b_\delta$ and $P'_c(\sqrt c)=0$, the uniform expansion of Lemma~\ref{lem:branches} yields
$-b_\delta=P_c(\sqrt c)+\delta^2 c^{5/2}/5+O_c(\delta^4)$.
The derivatives at $a_\delta$ are
$P''_{c,\delta}(a_\delta)=2a_\delta/(1-\delta^2a_\delta^2)^2=2A_\delta$ and
$P'''_{c,\delta}(a_\delta)=2(1+3u_J^2)J^3$.
For $|v|\le r_0(c)$ with $r_0$ small and $\delta\le\delta_0(c)$ the next three derivatives are bounded uniformly, since $1-\delta^2(a_\delta+v)^2\ge1/2$ after decreasing $\delta_0$. Let
$B_\delta^{\rm f}=(1+3u_J^2)J^3/3$ and
$L_\delta(v)=\int_0^1(1-s)P''_{c,\delta}(a_\delta+sv)\,ds$.
Then $P_{c,\delta}(a_\delta+v)+b_\delta=v^2 L_\delta(v)$, $L_\delta(0)=A_\delta$, $L'_\delta(0)=B_\delta^{\rm f}$ and $0<k_c\le L_\delta(v)\le K_c$ uniformly. The signed function $l_\delta(v)=v\sqrt{L_\delta(v)}$ is increasing after decreasing $r_0$, with $l'_\delta\ge\sqrt{k_c}/2$. Its inverse $j_\delta$ exists on a common interval $[-s_0,s_0]$ with uniformly bounded derivatives through order three by the inverse derivative formulas. Differentiating $l_\delta(j_\delta(u))=u$ at zero gives
$j'_\delta(0)=A_\delta^{-1/2}$ and $j''_\delta(0)=-B_\delta^{\rm f}/A_\delta^2$.
For $0<t<\min(s_0^2,b_\delta)$, the two solutions are $x_\pm=m_\pm/\delta=a_\delta+j_\delta(\pm\sqrt t)$ and both lie in $(0,\infty)$ if $r_0<\inf a_\delta$. Taylor's formula gives the first expansion. As $\partial_\lambda t=\delta^{-3}$,
$\delta^2\partial_\lambda m_\pm=\pm j'_\delta(\pm\sqrt t)/(2\sqrt t)$, which gives the second. To obtain the price loss, use $q+C_\rho(m)=Z(m)$ only at roots and differentiate the constrained profile throughout the intervening composition interval. For $z=\delta x$ the derivative in $x$ of $\log(q+C_\rho(\delta x))$ is
$\delta^4\widehat p_t(\delta x)(h-P_{c,\delta}(x))$.
On $[x_-,x_+]$ the second factor is nonnegative and at most $t$. The derivative of $\widehat p_t(\delta x)$ in $x$ equals
$\delta^4\widehat p_t(\delta x)(1-\widehat p_t(\delta x))(h-P_{c,\delta}(x))$,
so $|\widehat p_t(\delta x)-\widehat p_t(u_J)|\le C_c\delta^4 t^{3/2}$. The substitution $x=a_\delta+j_\delta(u)$ therefore yields
\begin{align*}
 \log Z(m_+)-\log Z(m_-)
 &=\delta^4\widehat p_t(u_J)
     \int_{-\sqrt t}^{\sqrt t}(t-u^2)j'_\delta(u)\,du+O_c(\delta^8t^3),\\
 \int_{-\sqrt t}^{\sqrt t}(t-u^2)j'_\delta(u)\,du
 &=A_\delta^{-1/2}\frac43t^{3/2}
   +j''_\delta(0)\int_{-\sqrt t}^{\sqrt t}(t-u^2)u\,du+O_c(t^{5/2}).
\end{align*}
For the uniform error one uses $\sup_{|u|\le s_0}|j_\delta'''(u)|\le C_c$ and $\int_{-\sqrt t}^{\sqrt t}(t-u^2)u^2\,du=4t^{5/2}/15$. The error from the replacement of the survival factor is smaller by at least a factor of order $\delta^4\sqrt t$ for $t\le t_0(c)$. The odd integral vanishes, giving the stated remainder uniformly down to $t=0$. Finally $d_J(-z)=-d_J(z)$ and $D_{J,-y}(-z)=D_{J,y}(z)$ imply the reflection formulas at the other critical value. The price loss also has a direct interpretation in terms of private deviations from the disappearing equilibrium. At the two roots, Proposition~\ref{prop:contractQ} gives
$H(Q_{m_-}|Q_{m_+})=\log Z(m_+)-\log Z(m_-)+Jp(m_-)(m_+-m_-)^2/2$.
The expansion of $j_\delta$ yields $(m_+-m_-)^2=4\delta^2t/A_\delta+O_c(\delta^2t^2)$. The previous bound on the derivative of $\widehat p_t$ therefore gives
$H(Q_{m_-}|Q_{m_+})=2J\widehat p_t(u_J)\delta^2t/A_\delta+O_c(\delta^2t^2+\delta^4t^{3/2})$.
Dividing the price loss by this entropy, using the positive lower bounds on $\widehat p_t(u_J)$ and $A_\delta$, gives $(2\sqrt{A_\delta}/(3J))\delta^2\sqrt{t}(1+O_c(t+\delta^2\sqrt{t}))$. Hence the potential difference vanishes at a strictly faster rate than the cost of a unilateral change between these two laws. The center of the fold in the actual tilt coordinate is $-b_\delta$, which differs from $-2c^{3/2}/3$ by an amount of the same order as $t$ if $t$ is of order $\delta^2$.
\end{proof}

\begin{remark}
At $h=-2c^{3/2}/3$ and $\delta>0$ small, the positive pair is absent, since $-2c^{3/2}/3<-b_\delta$. The cubic alone has a positive double root in this case. This observation explains the exceptional set in the Hausdorff convergence argument and the role of absolute continuity at a deterministic shift of the public shock.
\end{remark}

\subsection{The distribution of equilibrium sensitivity}

Let $g_H$ be the density of $H$ and
$\mathscr R_c=\max_{x\in\mathcal X_c(H)}|x^2-c|^{-1}$,
$\mathscr R_c^\star=(w^2-c)^{-1}$.
On null events with a multiple root the variables can be assigned the value zero. For a simple root the response used here is a derivative of the root along its own branch. The jump of a global maximizer at a tie will be considered separately.

\begin{proposition}
The pair of largest absolute and selected responses
$(\delta^2\max_{m\in\mathcal M}|\partial_\lambda m|,\delta^2\partial_\lambda m^\star)$
converges in probability to $(\mathscr R_c,\mathscr R_c^\star)$, with a zero convention at exceptional parameter values. If $c<0$ both limits are bounded by $1/|c|$. If $c=0$ the limits coincide and $u^{3/2}\P(\mathscr R_0>u)\to 2g_H(0)/3$. If $c>0$ then $\mathscr R_c^\star\le1/(2c)$ and, writing $b_c=2c^{3/2}/3$,
$u^2\P(\mathscr R_c>u)\to[g_H(-b_c)+g_H(b_c)]/(4\sqrt c)$.
The constants in both tail limits are positive. For $c=0$ and $c>0$ the positive moment thresholds of $\mathscr R_c$ are $3/2$ and $2$, respectively, with divergence at the threshold.
\end{proposition}
\begin{proof}
On the events $E_\rho$ in the proof of Theorem~\ref{thm:cusp}, the maximum over the paired branches of the difference in response marks tends to zero in probability and the selected ranks agree. The inequality $|\max_i|a_i|-\max_i|b_i||\le\max_i|a_i-b_i|$ gives joint convergence on these events, and their complement has arbitrarily small limiting probability. In the Gaussian case $g_H$ is a translated normal density of positive variance by Lemma~\ref{lem:odds}. In the other case $\phi_0$ has positive and negative sets of positive measure, so Proposition~\ref{prop:HSlaw} gives a continuous positive density after translation and nonzero dilation. If $c<0$, $x^2-c\ge|c|$ for every $x$. If $c=0$, $\mathcal X_0(H)=\{\sgn(H)(3|H|)^{1/3}\}$ and
$\mathscr R_0=(3|H|)^{-2/3}$ almost surely. Therefore
$\P(\mathscr R_0>u)=\int_{-1/(3u^{3/2})}^{1/(3u^{3/2})}g_H(v)\,dv$,
and continuity at zero gives the asserted constant. For $c>0$, $|w|>\sqrt{3c}$ when $H\ne0$ and $w^2-c>2c$. To compute the maximum over all roots, let $a=\sqrt c$, $P_c(x)=x^3/3-cx$, $\epsilon=u^{-1}<c$ and $a_-=\sqrt{c-\epsilon}$, $a_+=\sqrt{c+\epsilon}$. The response event is, up to null endpoints,
$\{H\in P_c((a_-,a_+))\cup P_c((-a_+,-a_-))\}$.
The first image starts at $-b_c=P_c(a)$ and extends to the larger of $P_c(a_-),P_c(a_+)$. The second is the reflection of that interval, and they are disjoint for sufficiently small $\epsilon$. Taylor expansion is exact to order three,
\begin{align*}
 P_c(a+v)+b_c&=av^2+v^3/3,\\
 a_\pm-a&=\pm\frac\epsilon{2a}-\frac{\epsilon^2}{8a^3}+O_c(\epsilon^3),\\
 P_c(a_\pm)+b_c&=\frac{\epsilon^2}{4a}\mp\frac{\epsilon^3}{12a^3}+O_c(\epsilon^4).
\end{align*}
Both intervals have length $d_\epsilon=\epsilon^2/(4a)+O_c(\epsilon^3)$, and only one interval at each fold contributes, even though two susceptibilities diverge there. Counting the two roots separately would double the leading probability. Integration gives
$\P(\mathscr R_c>u)=\int_0^{d_\epsilon}[g_H(-b_c+v)+g_H(b_c-v)]dv$,
which proves the second constant. A more detailed distinction follows by letting $N_u$ count the roots with response exceeding $u$. On the two-fold image near $-b_c$, both positive roots meet the bound when
$0<H+b_c<\min\{P_c(a_-)+b_c,P_c(a_+)+b_c\}$.
Exactly one meets it on the remaining interval of length $\epsilon^3/(6a^3)+O_c(\epsilon^4)$. The same calculation applies at $b_c$, so
$\P(N_u=1)=O_c(u^{-3})$ and
$\P(N_u=2\mid N_u\ge1)\to1$.
Finally, for $p>0$ the layer integral
$\E\mathscr R_c^p=p\int_0^\infty u^{p-1}\P(\mathscr R_c>u)du$
is finite at the origin. At infinity comparison with $u^{p-1-\alpha}$, $\alpha=3/2$ or $2$, gives the claimed moment thresholds. In the borderline case the truncated moment divided by $\log u$ has a positive finite limit, since
$\E[\mathscr R_c^\alpha\ind_{\{\mathscr R_c\le u\}}]=\alpha\int_0^u t^{\alpha-1}\P(\mathscr R_c>t)dt-u^\alpha\P(\mathscr R_c>u)$
and the last term is bounded. For $c>0$ the distinction from the selected response is also visible in its distribution on the bounded range. If $0<v<1/(2c)$, then $\mathscr R_c^\star>v$ is equivalent to $\sqrt{3c}<|w|<\sqrt{c+1/v}$ up to a null event. Monotonicity of $P_c$ on the positive outer branch identifies its probability as $\P(|H|<P_c(\sqrt{c+1/v}))$. This vanishes continuously as $v\uparrow1/(2c)$ by the density bound, excluding a mass at the upper endpoint. No uniform integrability of the untruncated prelimit responses is required for the distributional conclusions.
\end{proof}

\begin{corollary}
For $c=0$, $p\ge3/2$ or $c>0$, $p\ge2$,
$\liminf_{\rho\downarrow0}\E[(\delta^2\max_{m\in\mathcal M}|\partial_\lambda m|)^p]=\infty$.
For $c<0$ all positive moments of the scaled maximum converge, since $d'_J(m)\ge |c|\delta^2$ throughout $(-1,1)$.
\end{corollary}

\subsection{A continuum of monetary shocks in the same field}

A single draw of the public field permits comparison of a continuum of interventions. Let $\lambda=rt$ for $t\in\Re$ and write $\eta_\rho=\log(B_+/B_-)/(2r)$, $\eta=\mathcal Z(\phi_0)/(2B_*)$, so $h_\rho(t)=t+\eta_\rho$. Keep $J=1+c\delta^2$ and write $Z_t,p_t,m^\star(t)$ for the normalizer, survival probability and largest maximizing root. Define the random functions
$P_\rho(t)=\delta^{-4}[\log Z_t(m^\star(t))-\log(q+b_\rho)]$,
$L_\rho(t)=\delta^{-1}p_t(m^\star(t))m^\star(t)$.
The reference level here is independent of $t$. Let $w_c(u)$ be the largest maximizer of $V_{c,u}$ and $P(t)=p_*\max_x V_{c,t+\eta}(x)$, $L(t)=p_*w_c(t+\eta)$.

\begin{proposition}
On every compact interval $[a_0,b_0]$ with deterministic endpoints $a_0<b_0$, $P_\rho\to P$ uniformly in probability. The right derivatives $P'_{\rho,+}=L_\rho$ converge in probability to $P'_+=L$ in the Skorokhod $J_1$ metric. Convergence of derivatives is uniform in probability for $c\le0$. Their associated Stieltjes measures converge vaguely in probability on $\Re$ to
$\displaystyle dL(t)=\frac{p_*\,dt}{w_c(t+\eta)^2-c}
+2p_*\sqrt{3c^+}\,\delta_{-\eta}(dt)$,
with $c^+=\max(c,0)$ and the density evaluated almost everywhere. For every continuous compactly supported $v$, $\E\int v\,dL_\rho\to\E\int v\,dL$. The mean contribution of the jump has density $2p_*\sqrt{3c^+}\,g_\eta(-t)$, with $g_\eta$ the density of $\eta$.
\end{proposition}
\begin{proof}
	Let $\lambda=rt$, $r=\delta^3$, $J=1+c\delta^2$, $\eta_\rho=(2r)^{-1}\log(B_+/B_-)$ and $h_\rho(t)=t+\eta_\rho$. For $Q\in\mathcal Q$ and $m\in[-1,1]$, write $\Pi_t(Q,m)=\Pi_0(Q,m)+rt\,n_Q$, where $n_Q=Q(g)$ and $|n_Q|\le s_Q\le1$. By Theorem~\ref{thm:control}, $P_\rho(t)=\delta^{-4}\{\sup_{Q\in\mathcal Q,\,|m|\le1}[\Pi_0(Q,m)+rt\,n_Q]-\log(q+b_\rho)\}$ is finite and convex on $\mathbb R$, with $|P_\rho(t)-P_\rho(s)|\le\delta^{-1}|t-s|$. At every unique simple maximizing root $m^\star(t)$, the identities $\partial_m\log Z_t(m)=Jp_t(m)\{\tanh(rh_\rho(t)+Jm)-m\}$ and $\partial_t\log Z_t(m)=rp_t(m)\tanh(rh_\rho(t)+Jm)$, together with $m^\star(t)=\tanh(rh_\rho(t)+Jm^\star(t))$, yield $\partial_m\log Z_t(m^\star(t))=0$ and $P_\rho'(t)=\delta^{-4}r p_t(m^\star(t))m^\star(t)=\delta^{-1}p_t(m^\star(t))m^\star(t)=L_\rho(t)$. For $c>0$ and $t_\rho=-\eta_\rho$, the two maximizing roots $\pm z_J$ satisfy $\operatorname{arctanh}z_J=Jz_J$, $z_J>\sqrt{1-J^{-1}}$ and $d'_J(\pm z_J)>0$. Theorem~\ref{thm:control} and continuity of the two simple branches give $\lim_{t\uparrow t_\rho}m^\star(t)=-z_J$, $\lim_{t\downarrow t_\rho}m^\star(t)=m^\star(t_\rho)=z_J$ and $P'_{\rho,+}(t_\rho)=\delta^{-1}p_{t_\rho}(z_J)z_J=L_\rho(t_\rho)$. For $c=0$, $d_1^{-1}(0)=0$ and $\lim_{t\to t_\rho}m^\star(t)=\lim_{t\to t_\rho}d_1^{-1}(r(t+\eta_\rho))=0$. The mean value theorem on $(t_\rho,t_\rho+\epsilon)$ and $(t_\rho-\epsilon,t_\rho)$ gives $P'_{\rho,+}(t_\rho)=P'_{\rho,-}(t_\rho)=0=L_\rho(t_\rho)$. Consequently, $P'_{\rho,+}=L_\rho$ on $\mathbb R$. Similarly, writing $F_c(u)=\max_{x\in\mathbb R}V_{c,u}(x)$ and $w_c(u)=\max\operatorname*{arg\,max}_{x\in\mathbb R}V_{c,u}(x)$, the identities $\partial_uV_{c,u}(x)=x$ and $\partial_xV_{c,u}(w_c(u))=u+cw_c(u)-w_c(u)^3/3=0$ yield $F'_{c,+}(u)=w_c(u)$ and $P'_+(t)=p_*w_c(t+\eta)=L(t)$. For $|x|<\delta^{-1}$, define $P_{c,\delta}(x)=\delta^{-3}\{\operatorname{arctanh}(\delta x)-(1+c\delta^2)\delta x\}$, $P_c(x)=x^3/3-cx$ and $v_\delta(u)=\delta^{-1}m^\star(u-\eta_\rho)$. Then $P_{c,\delta}(v_\delta(u))=u$, $P_c(w_c(u))=u$ and $P'_{c,\delta}(x)=x^2/(1-\delta^2x^2)-c$. Lemma~\ref{lem:branches} gives $|v_\delta(u)|+|w_c(u)|\le C(\sqrt{|c|}+|u|^{1/3})$ and $\sup_{|x|\le R}|P_{c,\delta}(x)-P_c(x)|\le C_R\delta^2$ for every $R<\infty$ and sufficiently small $\delta$. For $c\le0$, $P_{c,\delta}:(-\delta^{-1},\delta^{-1})\to\mathbb R$ and $P_c:\mathbb R\to\mathbb R$ are strictly increasing bijections. Since $|P_c(x)-P_c(y)|=|x-y|\{(x^2+xy+y^2)/3+|c|\}\ge|x-y|\{(x-y)^2/12+|c|\}$, for every $M<\infty$ we obtain $\sup_{|u|\le M}|v_\delta(u)-w_c(u)|^3\le12\sup_{|u|\le M}|P_c(v_\delta(u))-P_{c,\delta}(v_\delta(u))|\le C_M\delta^2$. This includes $(c,u)=(0,0)$, where $P'_0(0)=0$. For $c>0$, let $a_\delta=\sqrt{c/(1+c\delta^2)}$. The selected root satisfies $v_\delta(u)\ge v_\delta(0)>a_\delta$ for $u\ge0$ and $v_\delta(u)=-v_\delta(-u)$ for $u<0$. Since $\sup_{\delta\text{ small}}|v_\delta(0)|<\infty$, $P_{c,\delta}(v_\delta(0))=0$ and $a_\delta\to\sqrt c$, every subsequential limit $v$ satisfies $v^3/3-cv=0$ and $v\ge\sqrt c$, implying $v_\delta(0)\to\sqrt{3c}=w_c(0)$. Moreover, $\inf_{u\ge0}P'_{c,\delta}(v_\delta(u))=v_\delta(0)^2/(1-\delta^2v_\delta(0)^2)-c\to2c>0$. For $u\in[0,M]$, $w_c(u)\ge\sqrt{3c}$ and $\inf_{x\ge\min\{v_\delta(0),\sqrt{3c}\},\,x<\delta^{-1}}P'_{c,\delta}(x)\ge c$ for sufficiently small $\delta$. The mean value theorem therefore yields $\sup_{0\le u\le M}|v_\delta(u)-w_c(u)|\le c^{-1}\sup_{0\le u\le M}|P_{c,\delta}(w_c(u))-P_c(w_c(u))|\le C_{c,M}\delta^2$. Reflection on $[-M,0)$ gives the corresponding estimate for negative $u$, with $v_\delta(0-)=-v_\delta(0)$ and $w_c(0-)=-\sqrt{3c}$. Consequently, for every $c\in\mathbb R$ and $M<\infty$, $\Delta_\delta(M)=\sup_{|u|\le M}|v_\delta(u)-w_c(u)|\to0$, including $c>0$ where both functions have their jump at $u=0$. For $|h_\rho(t)|\le M$, $\log Z_t(0)-\log(q+b_\rho)=\log\{1+p_\rho[\cosh(\delta^3h_\rho(t))-1]\}=O_M(\delta^6)$ and $p_t(m^\star(t))-p_\rho=(1-p_\rho)\{1-\exp(-\delta^4P_\rho(t))\}$. Lemma~\ref{lem:branches}, applied at $x=v_\delta(h_\rho(t))$, gives uniformly over $|t+\eta_\rho|\le M$,
	\begin{align*}
		P_\rho(t)&=p_\rho V_{c,t+\eta_\rho}(v_\delta(t+\eta_\rho))+O_M(\delta^2),\\
		L_\rho(t)&=p_\rho v_\delta(t+\eta_\rho)+O_M(\delta^4).
	\end{align*}
	By Lemma~\ref{lem:odds}, $\|\eta_\rho-\eta\|_2\to0$ and $p_\rho\xrightarrow{\P}p_*$. Every sequence $\rho_n\downarrow0$ consequently admits a subsequence along which $(p_\rho,\eta_\rho)\to(p_*,\eta)$ almost surely. On this subsequence, for $I=[a_0,b_0]$, $a_0<b_0$, there exists an almost surely finite $M$ satisfying $\sup_{t\in I}\max\{|t+\eta_\rho|,|t+\eta|\}\le M$ for all sufficiently small $\rho$. For $u,v\in[-M,M]$, optimality of $w_c(u)$ and $w_c(v)$ yields $|F_c(u)-F_c(v)|\le|u-v|\max\{|w_c(u)|,|w_c(v)|\}\le C_M|u-v|$. Furthermore, $\sup_{|u|\le M}|V_{c,u}(v_\delta(u))-V_{c,u}(w_c(u))|\le C_M\Delta_\delta(M)$. Hence $\sup_{t\in I}|P_\rho(t)-P(t)|\le C_M\{\delta^2+\Delta_\delta(M)+|p_\rho-p_*|+|\eta_\rho-\eta|\}\to0$ almost surely along the subsequence. For $c\le0$, $w_c=P_c^{-1}\in C(\mathbb R)$, and its modulus of continuity $\omega_{c,M}(a)=\sup\{|w_c(u)-w_c(v)|:|u|,|v|\le M,\ |u-v|\le a\}$ satisfies $\omega_{c,M}(a)\to0$ as $a\downarrow0$. Consequently, $\sup_{t\in I}|L_\rho(t)-L(t)|\le C_M\{\delta^4+\Delta_\delta(M)+|p_\rho-p_*|+\omega_{c,M}(|\eta_\rho-\eta|)\}\to0$. For $c>0$, write $t_0=-\eta$ and $t_\rho=-\eta_\rho$. Absolute continuity of $\mathcal L(\eta)$ gives $\P(t_0\in\{a_0,b_0\})=0$. On $\{a_0<t_0<b_0\}$, $a_0<t_\rho<b_0$ eventually, and the increasing piecewise affine homeomorphism $\gamma_\rho:I\to I$ is defined by $\gamma_\rho(t)=a_0+(t-a_0)(t_\rho-a_0)/(t_0-a_0)$ for $a_0\le t\le t_0$ and $\gamma_\rho(t)=b_0-(b_0-t)(b_0-t_\rho)/(b_0-t_0)$ for $t_0<t\le b_0$. On $\{t_0\notin I\}$, take $\gamma_\rho(t)=t$ for sufficiently small $\rho$. Then $\gamma_\rho(a_0)=a_0$, $\gamma_\rho(b_0)=b_0$, $\|\gamma_\rho-\operatorname{id}\|_{\infty,I}\le|\eta_\rho-\eta|$ and $\sup_{t\in I}|\gamma_\rho(t)+\eta_\rho-(t+\eta)|\le2|\eta_\rho-\eta|$. Moreover, $\sgn(\gamma_\rho(t)+\eta_\rho)=\sgn(t+\eta)$ for every $t\in I$, including $\gamma_\rho(t_0)+\eta_\rho=t_0+\eta=0$ on $\{t_0\in I\}$. Uniform continuity of the positive and negative one-sided extensions of $w_c$, with $w_c(0)=\sqrt{3c}$ and $w_c(0-)=-\sqrt{3c}$, yields $\sup_{t\in I}|w_c(\gamma_\rho(t)+\eta_\rho)-w_c(t+\eta)|\to0$. Therefore $\|L_\rho\circ\gamma_\rho-L\|_{\infty,I}\to0$ and $d_{J_1,I}(L_\rho,L)\le\max\{\|\gamma_\rho-\operatorname{id}\|_{\infty,I},\|L_\rho\circ\gamma_\rho-L\|_{\infty,I}\}\to0$. The subsequence criterion gives $\|P_\rho-P\|_{\infty,I}\xrightarrow{\P}0$, $d_{J_1,I}(L_\rho,L)\xrightarrow{\P}0$ and, for $c\le0$, $\|L_\rho-L\|_{\infty,I}\xrightarrow{\P}0$. For $t\ne-\eta$, implicit differentiation of $w_c(t+\eta)^3/3-cw_c(t+\eta)=t+\eta$ yields $L'(t)=p_*[w_c(t+\eta)^2-c]^{-1}$. At $c=0$, $w_0(u)=\sgn(u)|3u|^{1/3}$ and $L'(t)=p_*(3|t+\eta|)^{-2/3}\in L_{\rm loc}^1(\mathbb R)$. For $c>0$, $L(-\eta)-L(-\eta-)=p_*[w_c(0)-w_c(0-)]=2p_*\sqrt{3c}$, while for $c\le0$ the jump vanishes. Integration over $(-\infty,-\eta)$ and $(-\eta,\infty)$ therefore gives $dL(t)=p_*[w_c(t+\eta)^2-c]^{-1}\,dt+2p_*\sqrt{3c^+}\,\delta_{-\eta}(dt)$, where $c^+=\max\{c,0\}$. For $v\in C_c^1(\mathbb R)$ with $\supp(v)\subset(a_0,b_0)$, integration by parts and bounded convergence along the preceding subsequence yield $\int_{\mathbb R}v\,dL_\rho=-\int_{a_0}^{b_0}v'(t)L_\rho(t)\,dt\to-\int_{a_0}^{b_0}v'(t)L(t)\,dt=\int_{\mathbb R}v\,dL$, since $L_\rho(t)\to L(t)$ for every $t\ne-\eta$. Convexity of $P_\rho$ implies monotonicity of $L_\rho$, and Lemma~\ref{lem:branches} gives $dL_\rho(I)=L_\rho(b_0)-L_\rho(a_0-)\le C_{c,I}(1+|\eta_\rho|^{1/3})$. Since $\sup_{\rho\text{ small}}\E|\eta_\rho|^2<\infty$, $\sup_{\rho\text{ small}}\E[dL_\rho(I)^6]\le C_{c,I}(1+\sup_{\rho\text{ small}}\E|\eta_\rho|^2)<\infty$, implying uniform integrability of $\{dL_\rho(I)\}_\rho$. For $v\in C_c(\mathbb R)$, let $v_n\in C_c^1(\mathbb R)$ satisfy $\supp(v_n)\cup\supp(v)\subset I$ and $\|v_n-v\|_\infty\to0$. The inequality $|\int(v-v_n)\,dL_\rho|+|\int(v-v_n)\,dL|\le\|v-v_n\|_\infty\{dL_\rho(I)+dL(I)\}$ extends the convergence to every $v\in C_c(\mathbb R)$, giving $dL_\rho\xrightarrow{\P}dL$ in the vague topology and $\E\int v\,dL_\rho\to\E\int v\,dL$ by uniform integrability. Finally, $\E[\int_{\mathbb R}v(t)\,2p_*\sqrt{3c^+}\,\delta_{-\eta}(dt)]=2p_*\sqrt{3c^+}\,\E v(-\eta)=2p_*\sqrt{3c^+}\int_{\mathbb R}v(t)g_\eta(-t)\,dt$, identifying the mean contribution of the jump.
\end{proof}

\begin{remark}
At $c>0$ the selected response at a deterministic shock has a bounded scaling limit, but the derivative measure contains a nonzero singular part for each realized field. Computing the mean by averaging the ordinary derivative at regular points omits a term of mass $2p_*\sqrt{3c}$. The terms correspond to changes along a branch and to a change of the maximizing branch.
\end{remark}

\subsection{Matching the regimes outside the critical window}

The condition $|J-1|\asymp r^{2/3}$ balances the linear and cubic terms in the composition equation when $y$ is of order $r$. We next give the asymptotics when this balance fails. The parameter $J$ can still tend to one, so an expansion at a single nondegenerate value of $J$ does not suffice. In the upper regime let $z_J>0$ denote the positive solution of $d_J(z)=0$, defined for $J>1$, and let $a_J=d'_J(z_J)$.

\begin{proposition}
Assume $\lambda=\ell r$, $0\le J\le J_0<\infty$, $e=|J-1|>0$, $e/r^{2/3}\to\infty$. For $J<1$ the unique root satisfies $em/r\to H$ in $L^2$. For $J>1$ the three roots $m_-<m_0<m_+$ exist with probability tending to one and
\begin{align*}
 \left(\frac{a_J(m_+-z_J)}r,\frac{a_J(m_-+z_J)}r,\frac{e m_0}r\right)
 &\longrightarrow(H,H,-H),\\
 \frac{\log Z(m_+)-\log Z(m_-)}{2r z_J p_{J,\rho}^{\rm s}}
 &\longrightarrow H
\end{align*}
in probability, with $p_{J,\rho}^{\rm s}=b_\rho\exp(D_{J,0}(z_J))/(q+b_\rho\exp(D_{J,0}(z_J)))$. Moreover $m^\star/z_J\to\sgn(H)$ in probability on the upper side. For $J\downarrow1$ from above, $z_J/\sqrt e\to\sqrt3$, $a_J/e\to2$ and $[\log Z(m^\star)-\log Z(0)]/e^2\to3p_*/4$ in probability.
\end{proposition}
\begin{proof}
For $J<1$, $d_J(m)=em+\operatorname{arctanh}m-m$ and the last two terms grouped together have the same sign as $m$. Hence $|m|\le |y|/e$. On $|h_\rho|\le M$, $h_\rho=y/r$, the hypotheses give $|m|\le Mr/e=o(1)$ and
$|em/r-h_\rho|\le C|m|^3/r\le C_M r^2/e^3\to0$.
The bound $|em/r|\le|h_\rho|$ and $L^2$ convergence of $h_\rho$ give the $L^2$ conclusion by uniform integrability. For $J>1$ first consider the deterministic quantities. Integrating $d'_J$ or using the series at zero gives
$e=\sum_{j\ge1}z_J^{2j}/(2j+1)$,
$a_J=z_J^2/(1-z_J^2)-e=\sum_{j\ge1}2j z_J^{2j}/(2j+1)$.
Since $z_J\le z_{J_0}<1$ and $z_J\to0$ as $e\downarrow0$, it follows that
$k\sqrt e\le z_J\le K\sqrt e$,
$ke\le a_J\le Ke$,
$z_J^2=3e+O(e^2)$,
$a_J=2e+O(e^2)$
for constants depending on $J_0$. Likewise
$v_J=Ju_J-\operatorname{arctanh}u_J=2e^{3/2}/3+O(e^{5/2})$
near one and $v_J/e^{3/2}$ is bounded below away from zero for $1<J\le J_0$. The event $|y|<v_J$ therefore has probability tending to one, since $r/e^{3/2}\to0$. For $|v|\le\epsilon\sqrt e$, uniformly over this range of $J$, Taylor's formula gives $d_J(\pm z_J+v)=a_Jv+O(\sqrt e\,v^2)$, $d'_J(\pm z_J+v)=a_J+O(\sqrt e\,|v|)$,
$d_J(v)=-ev+O(v^3)$ and $d'_J(v)=-e+O(v^2)$.
Here $\epsilon$ is chosen small enough that the three intervals are disjoint, stay in a common compact subset of $(-1,1)$, and the absolute derivatives are bounded below by $k'e$. The bounds for the outer expansions use $d''_J(v)=2v/(1-v^2)^2$ on the translated intervals. Each branch therefore covers all $|y|\le k'\epsilon e^{3/2}$. On $|h_\rho|\le M$ this contains the segment between zero and $y$ for small $\rho$. The inverse bounds
$|m_\pm\mp z_J|+|m_0|\le C|y|/e$
give
$|a_J(m_\pm\mp z_J)-y|/r\le C_M r/e^{3/2}$ and
$|em_0+y|/r\le C_M r^2/e^3$.
Together with Lemma~\ref{lem:odds} these estimates give the first vector limit and $m^\star/z_J\to\sgn(H)$, since the sign of $h_\rho$ converges in probability to that of $H$. For the value difference write $m_\pm(u)$ for the root at intermediate tilt $u$ and
$L_\pm(u)=\log(q+b_\rho e^{D_{J,u}(m_\pm(u))})$ with $b_\rho$ constant. Then $L_+(0)=L_-(0)$,
$L'_\pm(0)=\pm p_{J,\rho}^{\rm s}z_J$,
$|L''_\pm(u)|\le1+1/(k'e)\le C/e$ on the segment by the simple-root identities. Taylor expansion and $\inf p_{J,\rho}^{\rm s}>0$ give
$|(L_+(y)-L_-(y))/(2r z_Jp_{J,\rho}^{\rm s})-h_\rho|\le C_M r/e^{3/2}$.
At $J\downarrow1$ the constrained profile at zero tilt satisfies
$D_{J,0}(z_J)=e z_J^2/2-z_J^4/12+O(z_J^6)=3e^2/4+O(e^3)$.
Hence $L_\pm(0)-\log(q+b_\rho)=3p_\rho e^2/4+O(e^3)$. The perturbation $|L_\pm(y)-L_\pm(0)|\le C_M(r\sqrt e+r^2/e)=o(e^2)$ and $\log Z(0)-\log(q+b_\rho)=O_M(r^2)=o(e^2)$. To see that the same comparison separates the central root from either outer branch, define $L_0(u)=\log(q+b_\rho e^{D_{J,u}(m_0(u))})$. Then $L'_0(0)=0$, $L_0(0)=\log(q+b_\rho)$ and $|L''_0(u)|\le C/e$. Hence $|L_0(y)-\log Z(0)|\le C_Mr^2/e=o(e^2)$ on this event, and either outer branch exceeds the central one by $3p_\rho e^2/4+o(e^2)$. In contrast, the difference between the two outer values is $O_M(r\sqrt e)=o(e^2)$, so the choice of the maximizing sign takes place at a smaller scale. Equivalently, the ratio between the two scales is $r/e^{3/2}$, the very quantity controlling the inverse expansions. Letting $M\to\infty$ and using $p_\rho\to p_*$ proves the last assertion.
\end{proof}

\subsection{Weak limits and entropy of equilibrium paths}

The conditional composition records only one statistic of the optimizing law. We now keep the path as an observation. Define $R_\pm=R(\cdot\mid A_\pm)$,
$Q^{\rm flat}=(1-p_*)R_0+p_*(R_++R_-)/2$ and
$V=f(\Gamma^{a,1}(1))$, $\E_\beta V=\mu$.
For a bounded Borel functional $v$ on the continuous path space, let
$v_0=R_0(v)$, $v_\pm=R_\pm(v)$, $\bar v=(v_++v_-)/2$, $\check v=(v_+-v_-)/2$.
A regular conditional expectation $j_v(z)=\mathbb E_R[v\mid A,X_S=z]$ is defined up to $k(z)dz$-null sets. All the following assertions concern the scaling of Theorem~\ref{thm:cusp}. In expressions with paired roots, convergence is uniform over matching pairs on the event of that theorem, extended by zero for errors on the exceptional event.

\begin{proposition}\label{prop:pathlaws}
For each bounded Borel $v$,
$\sup_{m\in\mathcal M}|Q_m(v)-Q^{\rm flat}(v)|\to0$ in probability. The laws converge weakly in probability uniformly over the equilibria. Nevertheless, writing $Z_*=q+2B_*$, the limits below hold in probability uniformly over $m\in\mathcal M$,
\begin{align*}
 \|Q_m-Q^{\rm flat}\|_{\TV}
 &\longrightarrow \frac{p_*}2\E_\beta|V/\mu-1|,\\
 H(Q_m|Q^{\rm flat})
 &\longrightarrow p_*\E_\beta[(V/\mu)\log(V/\mu)],\\
 H(Q^{\rm flat}|Q_m)
 &\longrightarrow -p_*\E_\beta\log(V/\mu).
\end{align*}
Each of the three limits is positive if $\operatorname{Var}_\beta V>0$. The same limits hold in $L^p(\P)$ for every finite $p\ge1$.
\end{proposition}
\begin{proof}
For all sufficiently small $\rho$ the random densities $dQ_m/dR$ and the density $dQ^{\rm flat}/dR$ lie in a common deterministic interval $[a_1,a_2]\subset(0,\infty)$. This follows from $|m|\le1$, boundedness of $J,\lambda$, and the two bounds on $w_\rho$. The latter density equals $[\ind_{A_0}+\mu\ind_A]/Z_*$. Let $D_\rho=[\ind_{A_0}+\ind_A w_\rho(X_S)]/Z_*$, which need not integrate to one. Since $\sup_{m\in\mathcal M}|m|=O_{\P}(\delta)$ by Lemma~\ref{lem:branches}, the bound
$|e^{(\lambda+Jm)g-Jm^2/2}-1|\le C(|\lambda|+|m|)$
gives $\sup_{m\in\mathcal M}|Z(m)-Z_*|\le |B_++B_--2B_*|+O_{\P}(\delta)\to0$. Consequently
$\sup_{m\in\mathcal M}\|dQ_m/dR-D_\rho\|_{L^\infty(R)}\to0$ in probability. The same estimates hold in every finite moment by deterministic boundedness. For a deterministic bounded Borel $v$ the signed discrepancy of the two integrals against $D_\rho$ and $dQ^{\rm flat}/dR$ is
$Z_*^{-1}\int_Dk(z)j_v(z)[w_\rho(z)-\mu]dz$.
The expectation vanishes in the limit by $\mu_\rho\to\mu$ and the centered integral is $O_{L^2}(r)$ by Theorems~\ref{thm:ew} and \ref{thm:wick}. To obtain the weak assertion choose a compact set $K$ of the full space $C([0,S],\overline D)$ with $R(K^c)<\epsilon$. Regard all laws as measures on this Polish space. The restrictions of its bounded Lipschitz unit ball to $K$ admit a finite uniform $\epsilon$-net of restrictions from the ball by equicontinuity and uniform boundedness. For any such $v$ and its representative $v_j$,
$|Q_m(v-v_j)|+|Q^{\rm flat}(v-v_j)|\le 2\epsilon+4a_2\epsilon$.
The maximum discrepancy over the finite net converges to zero in probability, and letting $\epsilon\downarrow0$ proves convergence in bounded Lipschitz distance uniformly in $m$. For the three distances in the statement define $\ell_1(u,v)=|u-v|/2$, $\ell_2(u,v)=u\log(u/v)$ and $\ell_3(u,v)=v\log(v/u)$. All are Lipschitz on a common compact positive rectangle containing $D_\rho$, $dQ_m/dR$ and $dQ^{\rm flat}/dR$. Hence their integrals under $R$ differ from $R[\ell_i(D_\rho,dQ^{\rm flat}/dR)]$ by $o_{\P}(1)$ uniformly in the root. The exit contribution is identically zero and direct substitution gives
\begin{align*}
 R[\ell_1(D_\rho,dQ^{\rm flat}/dR)]&=\frac1{2Z_*}\int_D k(z)|w_\rho(z)-\mu|\,dz,\\
 R[\ell_2(D_\rho,dQ^{\rm flat}/dR)]&=\frac1{Z_*}\int_D k(z)w_\rho(z)\log(w_\rho(z)/\mu)\,dz,\\
 R[\ell_3(D_\rho,dQ^{\rm flat}/dR)]&=-\frac\mu{Z_*}\int_D k(z)\log(w_\rho(z)/\mu)\,dz .
\end{align*}
For each continuous $b$ on $[w_{\min},w_{\max}]$ approximate $b$ uniformly by polynomials $b_n$. For each $n$, $b_n\circ f\in C_b^4$ and its tested spatial average converges to $(1-q)\E_\beta b_n(V)$ by Theorem~\ref{thm:ew} and the one-point limit. The uniform approximation bounds the sum of the two discrepancies by $2(1-q)\sup|b-b_n|$. Taking $n\to\infty$ gives the asserted limits using $\mu(1-q)/Z_*=p_*$. For a nonconstant $V$, $\E_\beta|V/\mu-1|>0$ and strict convexity of $x\log x$ and $-\log x$ on $(0,\infty)$ gives strict positivity of the other two limits. Deterministic bounds on each distance, together with convergence in probability of the supremum error, imply the $L^p$ statements. The distinction between a prescribed $v$ and a test chosen after observing the field is essential here. The sign of $dQ_m/dR-dQ^{\rm flat}/dR$ is a bounded random test that realizes twice the total variation discrepancy.
\end{proof}

\noindent For the next result write
$E_{\rho,\pm}(v)=r^{-1}(R_\pm^\rho(v)-v_\pm)$ and
$E_\pm(v)=B_*^{-1}\mathcal Z(\varphi_\pm(j_v-v_\pm))$.
The symbols $\overline E_\rho,\check E_\rho,\overline E,\check E$ denote half-sums and half-differences, in the same order as $\bar v,\check v$. These are scalar random variables for each prescribed path test. No total variation limit is asserted for the signed differences divided by $r$.

\begin{proposition}
Jointly for any finite list of bounded Borel path tests, $E_{\rho,\pm}(v)\to E_\pm(v)$ in $L^2$. For paired roots $m,x$,
\begin{align*}
 \frac{Q_m(v)-(1-\bar p_\rho)v_0-\bar p_\rho\bar v}{\delta}
 &\longrightarrow p_*x\check v,\\
 \frac{Q_m(v)-(1-p(0))v_0-p(0)(\bar v+m\check v)}r
 &\longrightarrow p_*\overline E(v),\\
 \frac{Q_m(v)-(1-p(0))v_0-p(0)(\bar v+m\check v+r\overline E_\rho(v))}{\delta^4}
 &\longrightarrow p_*x\check E(v)+p_*(1-p_*) V_{c,H}(x)(\bar v-v_0)
\end{align*}
in probability. The third limit separates a contribution from changes of conditional law within the two classes and a contribution from the change of survival mass.
\end{proposition}
\begin{proof}
	Let $\mathcal V_0=\{v_1,\ldots,v_N\}$ be a finite collection of bounded Borel path functionals and write $j_v(z)=\mathbb E_R[v\mid A,X_S=z]$, $v_0=R_0(v)$, $v_\pm=R_\pm(v)$, $\bar v=(v_++v_-)/2$ and $\check v=(v_+-v_-)/2$. Disintegration of $R$ with respect to $(A,X_S)$ gives $R_\pm^\rho(v)=B_\pm^{-1}\int_D\varphi_\pm(z)j_v(z)w_\rho(z)\,dz$ and $v_\pm=2(1-q)^{-1}\int_D\varphi_\pm(z)j_v(z)\,dz$. Since $\int_D\varphi_\pm(z)\,dz=(1-q)/2$, the deterministic tests $\psi_{\pm,v}=\varphi_\pm(j_v-v_\pm)$ satisfy $\int_D\psi_{\pm,v}(z)\,dz=0$, $|\psi_{\pm,v}|_\infty\le2|\varphi_\pm|_\infty\|v\|_\infty$, $|\psi_{\pm,v}|_1\le(1-q)\|v\|_\infty$ and $\supp(\psi_{\pm,v})\subseteq\overline D$ after extension by zero outside $D$. Consequently, $E_{\rho,\pm}(v)=r^{-1}(R_\pm^\rho(v)-v_\pm)=B_\pm^{-1}N_{\rho,\pm}(v)$, where $N_{\rho,\pm}(v)=r^{-1}\int_D\psi_{\pm,v}(z)[w_\rho(z)-\mu_\rho]\,dz$. Writing $N_\pm(v)=\mathcal Z(\psi_{\pm,v})$, Theorems~\ref{thm:ew} and~\ref{thm:wick}, together with Lemma~\ref{lem:odds}, yield $\sum_{v\in\mathcal V_0}\sum_{\varepsilon\in\{+,-\}}\|N_{\rho,\varepsilon}(v)-N_\varepsilon(v)\|_2^2+\sum_{\varepsilon\in\{+,-\}}\|r^{-1}(B_\varepsilon-\beta_\rho)-\mathcal Z(\varphi_\varepsilon)\|_2^2\to0$ on the common Gaussian noise space. Since $0<(1-q)w_{\min}/2\le B_\pm\le(1-q)w_{\max}/2$ and $B_\pm\xrightarrow{\P}B_*>0$, we have $\sup_\rho B_\pm^{-1}\le C_0=2/[(1-q)w_{\min}]$ and $B_\pm^{-1}\xrightarrow{\P}B_*^{-1}$. For $E_\pm(v)=B_*^{-1}N_\pm(v)$, the decomposition $E_{\rho,\pm}(v)-E_\pm(v)=B_\pm^{-1}[N_{\rho,\pm}(v)-N_\pm(v)]+(B_\pm^{-1}-B_*^{-1})N_\pm(v)$ gives $\|E_{\rho,\pm}(v)-E_\pm(v)\|_2\le C_0\|N_{\rho,\pm}(v)-N_\pm(v)\|_2+\|(B_\pm^{-1}-B_*^{-1})N_\pm(v)\|_2$. For each $K>0$, $\|(B_\pm^{-1}-B_*^{-1})N_\pm(v)\|_2^2\le K^2\E|B_\pm^{-1}-B_*^{-1}|^2+4C_0^2\E[|N_\pm(v)|^2\ind_{\{|N_\pm(v)|>K\}}]$. Boundedness and convergence in probability imply $\E|B_\pm^{-1}-B_*^{-1}|^2\to0$, while $N_\pm(v)\in L^2(\P)$ gives $\lim_{K\to\infty}\E[|N_\pm(v)|^2\ind_{\{|N_\pm(v)|>K\}}]=0$. Taking $\rho\downarrow0$ followed by $K\to\infty$ yields $\sum_{v\in\mathcal V_0}\sum_{\varepsilon\in\{+,-\}}\|E_{\rho,\varepsilon}(v)-E_\varepsilon(v)\|_2^2\to0$, without an independence assumption on $(N_{\rho,\pm}(v),B_\pm)$. Consequently, $\max_{v\in\mathcal V_0}\{|\overline E_\rho(v)-\overline E(v)|+|\check E_\rho(v)-\check E(v)|\}\xrightarrow{L^2(\P)}0$ and $\max_{v\in\mathcal V_0}\{|\overline E_\rho(v)|+|\check E_\rho(v)|\}=O_{\P}(1)$. For $m\in\mathcal M$, Theorem~\ref{thm:control} and Proposition~\ref{prop:contractQ} give $Q_m(A_0)=1-p(m)$, $Q_m(A_\pm)=p(m)(1\pm m)/2$, $Q_m(\cdot\mid A_0)=R_0$ and $Q_m(\cdot\mid A_\pm)=R_\pm^\rho$. Since $e^{G_m}=1$ on $A_0$, the exit contribution equals $(1-p(m))v_0$ for every $m\in\mathcal M$. Substitution of $R_\pm^\rho(v)=v_\pm+rE_{\rho,\pm}(v)$ into the conditional decomposition of $Q_m(v)$ yields
	\begin{align*}
		Q_m(v)
		&=(1-p(m))v_0+p(m)(\bar v+m\check v)
		+r p(m)(\overline E_\rho(v)+m\check E_\rho(v)),\\
		&\hspace{-1em}Q_m(v)-(1-p(0))v_0
		-p(0)(\bar v+m\check v+r\overline E_\rho(v))\\
		&=r p(m)m\check E_\rho(v)
		+[p(m)-p(0)](\bar v-v_0+m\check v+r\overline E_\rho(v)).
	\end{align*}
	Let $\Delta_\rho(m)=p(m)-p(0)$ and $\Delta_{\rho,0}=p(0)-\bar p_\rho$. By Theorem~\ref{thm:cusp} and Lemma~\ref{lem:odds}, $\sup_{m\in\mathcal M}|m|/\delta=O_{\P}(1)$, $\sup_{m\in\mathcal M}|\Delta_\rho(m)|/\delta^4=O_{\P}(1)$, $\Delta_{\rho,0}=O_{\P}(r)$ and $\sup_{m\in\mathcal M}|p(m)-p_*|=o_{\P}(1)$. For increasingly paired roots $(m,x)\in\mathcal M\times\mathcal X_c(H)$, $m/\delta=x+o_{\P}(1)$ and $\delta^{-4}\Delta_\rho(m)=p_*(1-p_*)V_{c,H}(x)+o_{\P}(1)$ uniformly over the matching pairs. Since $r=\delta^3$, the first centering gives $\delta^{-1}\{Q_m(v)-(1-\bar p_\rho)v_0-\bar p_\rho\bar v\}=p(m)(m/\delta)\check v+\mathcal R_{\rho,1}(m,v)$, where $\mathcal R_{\rho,1}(m,v)=\delta^{-1}[\Delta_\rho(m)+\Delta_{\rho,0}](\bar v-v_0)+\delta^2p(m)[\overline E_\rho(v)+m\check E_\rho(v)]$. Therefore $\sup_{m\in\mathcal M}\max_{v\in\mathcal V_0}|\mathcal R_{\rho,1}(m,v)|\le\delta^{-1}(\sup_{m\in\mathcal M}|\Delta_\rho(m)|+|\Delta_{\rho,0}|)\max_{v\in\mathcal V_0}|\bar v-v_0|+\delta^2\max_{v\in\mathcal V_0}(|\overline E_\rho(v)|+|\check E_\rho(v)|)=O_{\P}(\delta^2)=o_{\P}(1)$, yielding $\delta^{-1}\{Q_m(v)-(1-\bar p_\rho)v_0-\bar p_\rho\bar v\}=p_*x\check v+o_{\P}(1)$. For the second centering, $r^{-1}\{Q_m(v)-(1-p(0))v_0-p(0)(\bar v+m\check v)\}=p(m)\overline E_\rho(v)+\mathcal R_{\rho,2}(m,v)$, with $\mathcal R_{\rho,2}(m,v)=p(m)m\check E_\rho(v)+r^{-1}\Delta_\rho(m)(\bar v-v_0+m\check v)$. Using $0<p(m)<1$, $|m|\le1$ and $\delta^4/r=\delta$, we obtain $\sup_{m\in\mathcal M}\max_{v\in\mathcal V_0}|\mathcal R_{\rho,2}(m,v)|\le\sup_{m\in\mathcal M}|m|\max_{v\in\mathcal V_0}|\check E_\rho(v)|+r^{-1}\sup_{m\in\mathcal M}|\Delta_\rho(m)|\max_{v\in\mathcal V_0}(|\bar v-v_0|+|\check v|)=O_{\P}(\delta)=o_{\P}(1)$. Consequently, $p(m)\overline E_\rho(v)=p_*\overline E(v)+o_{\P}(1)$ uniformly over the paired roots and $\mathcal V_0$, proving the second convergence. For the third centering, $rm/\delta^4=m/\delta$ and $\sup_{m\in\mathcal M}\max_{v\in\mathcal V_0}|m\check v+r\overline E_\rho(v)|=O_{\P}(\delta)$. The second identity above therefore gives
	\begin{align*}
		&\frac{Q_m(v)-(1-p(0))v_0
			-p(0)(\bar v+m\check v+r\overline E_\rho(v))}{\delta^4}\\
		&=p(m)\frac m\delta\check E_\rho(v)
		+\frac{\Delta_\rho(m)}{\delta^4}
		(\bar v-v_0+m\check v+r\overline E_\rho(v))\\
		&=p_*x\check E(v)
		+p_*(1-p_*)V_{c,H}(x)(\bar v-v_0)+o_{\P}(1),
	\end{align*}
	uniformly over all matching pairs $(m,x)$ and $v\in\mathcal V_0$. For $v_+=v_-$, $\check v=0$ and $p_*x\check v=0$, so the leading branch-dependent contribution vanishes, while $p_*x\check E(v)$ may remain nonzero at order $\delta^4$. For $v=g$, $v_\pm=\pm1$, $\bar v=v_0=0$, $\check v=1$, $E_{\rho,\pm}(g)=0$ and $Q_m(g)=p(m)m$. The three centered quantities consequently equal $p(m)m/\delta$, $m\Delta_\rho(m)/r$ and $m\Delta_\rho(m)/\delta^4$, respectively, with joint limit $(p_*x,0,0)$. For $v=\ind_A$, $v_+=v_-=1$, $v_0=0$, $\bar v=1$, $\check v=0$, $E_{\rho,\pm}(\ind_A)=0$ and $Q_m(\ind_A)=p(m)$. Hence $\delta^{-1}[p(m)-\bar p_\rho]=O_{\P}(\delta^2)$, $r^{-1}[p(m)-p(0)]=O_{\P}(\delta)$ and $\delta^{-4}[p(m)-p(0)]=p_*(1-p_*)V_{c,H}(x)+o_{\P}(1)$, recovering the survival mark and its coefficient $\bar v-v_0=1$. Finally, replacing $r\overline E_\rho(v)$ by $r\overline E(v)$ in the third centering introduces the additional term $\delta^{-4}rp(0)[\overline E_\rho(v)-\overline E(v)]=\delta^{-1}p(0)[\overline E_\rho(v)-\overline E(v)]$. Since $p(0)\xrightarrow{\P}p_*>0$, convergence of this term to zero requires $\overline E_\rho(v)-\overline E(v)=o_{\P}(\delta)$, a rate not implied by $\|\overline E_\rho(v)-\overline E(v)\|_2\to0$ alone.
\end{proof}

\begin{remark}
The first line measures a displacement of the path law toward a particular half of the market. The second line uses a test centered separately within each half and retains the variation induced by the public field at the scale $r$. The third line compares this variation with the smaller movement of the survival probability. The comparison applies to path-dependent tests, for example $v=\ind_A\int_0^S b(t,X_t)dt$ with bounded $b$, through the deterministic conditional expectation $j_v$.
\end{remark}

\subsection{Interior feedback and terminal energy}

The path-law result leaves open where the drifts separate. For a deterministic mean $v>0$ define
$h^v(t,x)=1+(v-1)K^D_{S-t}1(x)$,
$a^v=\nabla\log h^v$ and
$G^D(t,x)=K^D_{S-t}g(x)$.
The law $Q^{\rm flat}$ has density proportional to $\ind_{A_0}+\mu\ind_A$ and drift $a^\mu$. Let $\mathcal I_\epsilon=[0,S-\epsilon]\times\overline D$ for $0<\epsilon<S$. We use the $C^j$ norm with all derivatives in $(t,x)$ through order $j$, taking the continuous extensions from the interior at the boundary.

\begin{proposition}\label{prop:interior}
Let $j\in\N_0$, $0<\epsilon<S$. In $C^j(\mathcal I_\epsilon)$ the difference $\delta^{-1}(a_m-a^{\mu_\rho})-x\nabla(\mu G^D/h^\mu)$ tends to zero in probability uniformly over paired roots $m,x$ of Theorem~\ref{thm:cusp}. More precisely, the two functions
$F_{\rho,\pm}(t,z)=r^{-1}K^D_{S-t}(\ind_{D_\pm}(w_\rho-\mu_\rho))(z)$
converge jointly in $L^2(\P,C^j(\mathcal I_\epsilon))$ to smooth versions there of
$F_\pm(t,z)=\mathcal Z(\ind_{D_\pm}(\cdot)k^D_{S-t}(z,\cdot))$.
Consequently the leading response on every such strip depends on the chosen root, and the next fluctuations before taking the logarithmic derivative can be expressed by the same two random functions for all roots.
\end{proposition}
\begin{proof}
The uniform estimate needed for the parameter-dependent tests follows from a boundedness argument. For each $\rho$ define the linear operator
$\mathscr T_\rho\psi=r^{-1}\int_D\psi(v)(w_\rho(v)-\mu_\rho)dv$
from $L^\infty(D)$ into $L^2(\P)$, of operator norm at most $2|D|w_{\max}/r$. For every single $\psi$ the norm of $\mathscr T_\rho\psi$ is bounded for all sufficiently small $\rho$ by its strong convergence to $\mathcal Z(\psi)$, with zero extension understood. Away from zero it is bounded by the displayed norm estimate on, say, $0<\rho\le e^{-1}$. The uniform boundedness theorem gives $\sup_{0<\rho\le e^{-1}}\|\mathscr T_\rho\|<\infty$ and the limit operator has the same bound. Let $\alpha$ be a space-time multi-index and
$\psi_{t,z,\pm}^{\alpha}(v)=\ind_{D_\pm}(v)\partial_{t,z}^\alpha k^D_{S-t}(z,v)$.
On $\mathcal I_\epsilon$ these tests are uniformly bounded in $L^\infty(D)$ and depend smoothly on $(t,z)$ in that space. To verify the assertion, factor $K_{S-t}^D=K_{\epsilon/3}^D K_{S-t-2\epsilon/3}^D K_{\epsilon/3}^D$. The outer factors map $L^2(D)$ boundedly to $C^l(\overline D)$ for arbitrary finite $l$ by the Dirichlet spectral estimate and elliptic regularity. Their evaluation and derivative functionals therefore have $L^2(D)$ representatives with uniformly bounded norms and continuous dependence in $L^2$ by the estimates one derivative higher. The middle factor has bounded operator derivatives of all orders in $t$ on the strip. Pairing the two representatives through this factor proves the uniform kernel bounds, including at the lateral boundary. Differentiation passes through $\mathscr T_\rho$ and the limit operator by their continuity. For any integer $l>j+(d+1)/2$ the strong convergence for each deterministic test and bounded convergence give
\begin{align*}
 &\sum_{|\alpha|\le l}\int_{\mathcal I_\epsilon}
   \E\left|(\mathscr T_\rho-\mathcal Z)\psi_{t,z,\pm}^\alpha\right|^2dt\,dz
   \longrightarrow0,\\
 &\E\|F_{\rho,\pm}-F_\pm\|_{C^j(\mathcal I_\epsilon)}^2
 \le C_{l,j,\epsilon}\sum_{|\alpha|\le l}\int_{\mathcal I_\epsilon}
   \E\left|(\mathscr T_\rho-\mathcal Z)\psi_{t,z,\pm}^\alpha\right|^2dt\,dz .
\end{align*}
For the second inequality the weak derivatives of the limit are identified by integrating against smooth compactly supported tests in the open strip and applying Fubini in $L^2(\P)$. The Sobolev embedding on the product of an interval and the ball gives the indicated versions, consistent on overlaps by continuity. Apply this argument for all integer $l$ and a countable sequence of strips exhausting $t<S$. Next let $c_\pm(m)=\exp(\pm(\lambda+Jm)-Jm^2/2)$. The identity
$h_m=h^{\mu_\rho}+\mu_\rho\sum_{e=\pm}(c_e(m)-1)K^D_{S-t}\ind_{D_e}
+r\sum_{e=\pm}c_e(m)F_{\rho,e}$
holds on the entire strip. The global root bound and tightness of $h_\rho$ give
$\sup_m |c_\pm(m)-1\mp m|=O_{\P}(\delta^2)$ over $m\in\mathcal M$. The time and space derivative estimates now imply
$\sup_m\|h_m-h^{\mu_\rho}-m\mu_\rho G^D\|_{C^{j+1}}=O_{\P}(\delta^2)$.
On this strip $h_m,h^{\mu_\rho}$ are uniformly positive with deterministic $C^{j+1}$ bounds by the kernel estimates. The integral Taylor remainder for the logarithm gives
$\|\log h_m-\log h^{\mu_\rho}-(h_m-h^{\mu_\rho})/h^{\mu_\rho}\|_{C^{j+1}}\le C\|h_m-h^{\mu_\rho}\|_{C^{j+1}}^2$,
since derivatives through order $j+1$ of each reciprocal along their segment are uniformly bounded by the chain rule. Taking a gradient, dividing by $\delta$, using $\mu_\rho\to\mu$ and the convergence of paired roots proves the claim. The mean $\mu_\rho$ in the centering absorbs any deterministic change of the coarse survival profile before the random branch response is measured.
\end{proof}

\noindent For a Borel subset $I\subset[0,S]$ write
$\mathcal A_m(I)=Q_m[\int_0^\theta\ind_I(t)|a_m(t,X_t)|^2dt]$,
$\mathcal A^{\rm flat}(I)=Q^{\rm flat}[\int_0^\theta\ind_I(t)|a^\mu(t,X_t)|^2dt]$ and
$\mathcal B_m(I)=Q_m[\int_0^\theta\ind_I(t)|a_m(t,X_t)-a^\mu(t,X_t)|^2dt]$.
The measures are computed conditional on the public observation. Let $D_f=\E_\beta[(V/\mu)\log(V/\mu)]$.

\begin{proposition}
Uniformly over the random equilibrium set, weakly in probability as finite measures on $[0,S]$,
$\mathcal B_m\to2p_*D_f\delta_S$ and
$\mathcal A_m\to\mathcal A^{\rm flat}+2p_*D_f\delta_S$.
More generally, for every continuous $u$ on $[0,S]\times\overline D$,
\begin{align*}
 &Q_m\!\left[\int_0^\theta u(t,X_t)|a_m(t,X_t)-a^\mu(t,X_t)|^2dt\right]\longrightarrow
      \frac{2p_*D_f}{1-q}\int_D u(S,z)k(z)dz
\end{align*}
in probability uniformly over the equilibria. Hence, the terminal mass is carried by the spatial distribution of survivors under the reference law, with no contribution from the boundary.
\end{proposition}
\begin{proof}
Use the deviation identity with the payoff $\ind_A\log\mu$ and the competing law $Q_m$. This payoff gives exactly the density of $Q^{\rm flat}$ after normalization and the drift $a^\mu$. Therefore
$\mathcal B_m([0,S])=2H(Q_m|Q^{\rm flat})\to2p_*D_f$
by Proposition~\ref{prop:pathlaws}. The total masses are bounded deterministically by the uniform density bounds. For $s<S$, Proposition~\ref{prop:interior} gives $\sup_m\mathcal B_m([0,s])\to0$ in probability using $a^{\mu_\rho}\to a^\mu$ uniformly on that strip. Testing against a continuous temporal function and then taking $s\uparrow S$ proves the first measure limit. For the spatial assertion let $M_t^m=dQ_m|_{\mathcal H_t}/dQ^{\rm flat}|_{\mathcal H_t}$ and $b_t^m=\ind_{\{t<\theta\}}(a_m-a^\mu)(t,X_t)$. The density ratios are bounded between deterministic positive constants. Under $Q_m$,
$d\log M_t^m=b_t^m\cdot dB_t^{Q_m}+|b_t^m|^2dt/2$,
as follows by subtracting the logarithmic equations for the two martingale densities under $R$. The stochastic term has finite second moment by the bound on $\mathcal B_m([0,S])$. Consequently for $s<S$ and bounded $\mathcal H_s$-measurable $Z$,
$Q_m[Z\int_s^S|b_t^m|^2dt]=2Q_m[Z(\log M_S^m-\log M_s^m)]$.
Conditional expectation at any $s$ bounds the mean remaining integral by a deterministic constant $C$, and integrating the identity
$(\int_0^S|b_t^m|^2dt)^2=2\int_0^S|b_t^m|^2\int_t^S|b_v^m|^2dv\,dt$
gives a uniform second moment at most $2C^2$. Take $Z=u(s,X_s)$. For $t\in[s,S]$ the cost of replacing $u(t,X_t)$ by $Z$ inside the tested energy is at most
$C'\{R[\sup_{s\le t\le S}|u(t,X_t)-u(s,X_s)|^2]\}^{1/2}$
by Cauchy--Schwarz and the density upper bound. This tends to zero as $s\uparrow S$ by continuity of the stopped paths. For $s<S$, $M_s^m$ equals $(Z_*/Z(m))h_m(s,X_s)/h^\mu(s,X_s)$ on $s<\tau$ and $Z_*/Z(m)$ on $\tau\le s$. Proposition~\ref{prop:interior} and its proof give $\sup_m\|\log M_s^m\|_{L^\infty(R)}\to0$ in probability. To evaluate the terminal logarithm with $Z$, use the density comparison with $D_\rho$ from Proposition~\ref{prop:pathlaws}. With $j_Z$ defined by the same conditional expectation as $j_v$ there,
\begin{align*}
 Q_m[Z\log M_S^m]
 &=\frac1{Z_*}\int_D k(z)j_Z(z) w_\rho(z)
             \log(w_\rho(z)/\mu)dz+o_{\P}(1)\longrightarrow \frac{\mu D_f}{Z_*}R[\ind_A u(s,X_s)] .
\end{align*}
The first line uses Lipschitz continuity on the common positive density range, uniformly in $m$. The second uses the first heat limit for $f\log(f/\mu)\in C_b^4$, with bounded test $kj_Z$, and one-point convergence. Sending $s\uparrow S$ gives the asserted expression since $R[\ind_Au(S,X_S)]=\int_D k(z)u(S,z)dz$. Finally expand $|a_m|^2=|a_m-a^\mu|^2+|a^\mu|^2+2(a_m-a^\mu)\cdot a^\mu$. The contribution of $|a^\mu|^2$ against a continuous time test converges under $Q_m$ to its expectation under $Q^{\rm flat}$ by truncation, since $R\int_0^\theta|a^\mu|^2dt<\infty$, the densities are bounded and Proposition~\ref{prop:pathlaws} applies to each truncated path functional. On $[0,s]$ the cross term tends to zero in probability by Cauchy--Schwarz and the vanishing interior mass of $\mathcal B_m$. On $[s,S]$ its absolute contribution is bounded by a constant times $(R\int_{s\wedge\theta}^\theta|a^\mu|^2dt)^{1/2}$, which tends to zero as $s\uparrow S$. This proves the last measure limit.
\end{proof}

\begin{remark}
The terminal atom equals twice the entropy retained by a field-biased endpoint inside a surviving cell. The interior convergence uses derivatives of the killed heat kernel only at strictly positive remaining times. Extending that convergence to a uniform estimate up to $S$ would contradict the positive terminal mass for $\operatorname{Var}_\beta V>0$.
\end{remark}

\subsection{The terminal distribution of surviving firms}

Consider an authority with a supply $u\in(0,1)$ of permits per initial firm. A firm needs one permit on $A$ and none on $A_0$. The allocation can be specified at three levels of detail, by $Q(A)=u$, by $(Q(A),Q(g))=(u,uz)$ with $|z|\le1$, or by the measure $Q(A,X_S\in dx)=u\eta(dx)$ on $D$. We first consider the most detailed specification. It is the deterministic initial state case of the terminal constraint in \cite[Section 2.5]{CTZ}. A single observation of the terminal point certifies survival and determines the region of the permit. This feature permits a direct description of the path projection even when the target density vanishes on a set of positive volume. Let $\partial$ be a cemetery state distinct from the points of $\overline D$, $E=D\cup\{\partial\}$, $Y=X_S$ on $A$ and $Y=\partial$ on $A_0$. The probability of $Y$ under $R$ is
$\xi=q\delta_\partial+(1-q)\eta_0$, $\eta_0(dx)=k(x)\,dx/(1-q)$.
We use $R^x=R(\cdot\mid Y=x)$ for $x\in E$, with $R^\partial=R_0$. For $x\in D$, $R^x$ is a killed Brownian bridge, namely the bridge from $0$ to $x$ in time $S$ conditioned to remain in $D$. In formulas involving $R^x$ the subscript $0$ on $R_0$ always refers to the event $A_0$.

\begin{lemma}
Let $\xi_{u,\eta}=(1-u)\delta_\partial+u\eta$, $0\le u\le1$, $\eta\in\cP(D)$. The least entropy among $Q$ with $Q\circ Y^{-1}=\xi_{u,\eta}$ is
$\mathcal E(u,\eta)=d_2(u,1-q)+uH(\eta|\eta_0)$.
If this quantity is finite, the optimizer $P^{u,\eta}$ is unique and satisfies
$P^{u,\eta}=\int_E R^x\,\xi_{u,\eta}(dx)$,
$H(Q|R)=\mathcal E(u,\eta)+H(Q|P^{u,\eta})$
on the constraint. Its drift on $t<\theta$ is $\nabla\log h(t,X_t)$, where
$h(t,v)=(1-u)R_{t,v}(\tau\le S)/q+\frac{u}{1-q}K^D_{S-t}(d\eta/d\eta_0)(v)$.
At $u=0$ the second summand is zero. For all targets,
$\mathcal E(u,\eta)=\sup_{\psi\in B_b(D)}\{u\eta(\psi)-\log(q+\int_D e^{\psi(x)}k(x)\,dx)\}$,
where $B_b$ denotes bounded Borel functions.
\end{lemma}
\begin{proof}
The killed transition densities give, for $0<t_1<\cdots<t_l<S$ and $\eta_0$-almost every $x$,
$R^x(X_{t_i}\in dx_i,1\le i\le l)=k^D_{S-t_l}(x_l,x)\prod_{i=1}^l[k^D_{t_i-t_{i-1}}(x_{i-1},x_i)\,dx_i]/k(x)$,
where $(t_0,x_0)=(0,0)$. Integration over the last $x_l$ gives the formula at $l-1$ by the semigroup law. These conditional probabilities agree with the unrestricted bridge conditioned on $\tau>S$, since $\P_B(\tau>S\mid B_S=x)=k(x)/G_S(x)>0$ for almost every $x\in D$ under the law $\P_B$ of the Wiener lift. For $Q\ll R$, let $d_Q=dQ/dR$, $b(Y)=R(d_Q\mid Y)$ and $Q^x=Q(\cdot\mid Y=x)$. For a bounded path functional $\Psi$ and Borel $C\subset E$,
$Q(\Psi\ind_{\{Y\in C\}})=\int_C R^x(d_Q\,\Psi)\,\xi(dx)$, so $b=d\xi_{u,\eta}/d\xi$ and $dQ^x/dR^x=d_Q/b(x)$ on $\{b(x)>0\}$ for $\xi_{u,\eta}$-almost every $x$. Here $R^x(d_Q\,\Psi)$ denotes the conditional mean of the product of $d_Q$ and $\Psi$. For $u>0$, $b(x)=u(d\eta/d\eta_0)(x)/(1-q)$ in $D$ and $b(\partial)=(1-u)/q$. The negative parts of the logarithms of the conditional densities integrated against $Q^x$ are bounded by $1/e$, and the same bound applies to $\xi_{u,\eta}((\log b)^-)$. Integration of $\log d_Q=\log b(Y)+\log(d_Q/b(Y))$ under $Q$ yields
\begin{align*}
 H(Q|R)
 &=\int_E b\log b\,d\xi+\int_E H(Q^x|R^x)\,\xi_{u,\eta}(dx)\\
 &=(1-u)\log\frac{1-u}{q}+u\log\frac{u}{1-q}
   +uH(\eta|\eta_0)+H(Q|b(Y)R).
\end{align*}
If $\xi_{u,\eta}\not\ll\xi$, no $Q\ll R$ satisfies the constraint. For $u=0$ the marginal is $\delta_\partial$ irrespective of $\eta$ and $b(Y)R=R_0$. For every marginal of finite entropy, the last term vanishes only at $P^{u,\eta}=b(Y)R$, whose conditional law given $Y=x$ is $R^x$ for $\xi_{u,\eta}$-almost every $x$. To identify the drift when $b$ is unbounded, let $N_t=R(b(Y)\mid\mathcal H_t)$, the uniformly integrable martingale with terminal value $b(Y)$. The stopped Markov property gives $N_t=h(t,X_t)$ on $\{t<\theta\}$. For a verification of interior regularity choose a compact $K\subset D$ and $0<\epsilon<S$. Smoothness of the Dirichlet kernel for $\epsilon\le v\le S$, its zero trace in the second spatial variable and the mean value bound give
$|\partial_v^j\partial_y^\beta k^D_v(y,x)|\le C_{K,\epsilon,j,\beta}\dist(x,\partial D)$ for $y\in K$ and $x\in D$. Positivity in the interior and the parabolic boundary point lemma at time $S>0$ give $k(x)\ge c_S\dist(x,\partial D)$, using compactness of the sphere and continuity of the inward normal derivative. The majorant $C k(x)b(x)$ is integrable. Differentiation of the convolution on $[0,S-\epsilon]\times K$ gives $(\partial_t+\Delta/2)h=0$, with $h>0$ there by positivity of the killed kernel or of the exit probability. It\^o's formula up to exit from compact subdomains and $S-\epsilon$ identifies the density coefficient as $N_t\nabla\log h(t,X_t)$ on $t<\theta$. An exhaustion by such strips and the stopped drift representation give $P^{u,\eta}\int_0^\theta|\nabla\log h(t,X_t)|^2dt=2\mathcal E(u,\eta)$, also for $u=1$ where the density on exits is zero. Finally, for any bounded $v$ on $E$ the replacement $v\mapsto v-v(\partial)$ preserves $\xi_{u,\eta}(v)-\log\xi(e^v)$. The entropy inequality for this expression is an equality in the supremum by taking $v_j=\log((b\vee j^{-1})\wedge j)$, since $\xi(e^{v_j})\to1$ by domination by $1+b$, $\xi_{u,\eta}(v_j^-)\to\xi_{u,\eta}((\log b)^-)$ and $\xi_{u,\eta}(v_j^+)\uparrow\xi_{u,\eta}((\log b)^+)$. If a set $C$ satisfies $\xi(C)=0<\xi_{u,\eta}(C)$, the functions $v_j=j\ind_C$ give divergence. Restricting $v_j-v_j(\partial)$ to $D$ proves the asserted dual expression.
\end{proof}

\noindent For $0<u<1$ and $d\eta/d\eta_0$ bounded above and bounded away from zero, the maximizing terminal potential is
$\psi(x)=\log\{u q(d\eta/d\eta_0)(x)/[(1-u)(1-q)]\}$.
The normalization $\psi(\partial)=0$ removes the additive constant. More generally a partition of the endpoint space can be used to impose finitely many prices. The geometry of relative entropy in \cite{Csiszar,Leonard14} enters through the conditional measures $R^x$. For example, writing $\eta^\rho_z(dx)=\sum_{i=\pm1}\frac{1+iz}{2B_i}\varphi_i(x)w_\rho(x)\,dx$ with $B_1=B_+$, $B_{-1}=B_-$ and the same convention for the regions and tests, we obtain $P^{u,\eta^\rho_z}=Q^{u,z}$. At the prescribed marginal $\xi_{u,\eta}$, $\mathcal V(P^{u,\eta})=u\eta(\log w_\rho)+u\lambda\eta(g)+uJ\eta(g)^2/2-\mathcal E(u,\eta)$. For $\eta(g)=z$ and finite $\mathcal E(u,\eta)$ the loss relative to $\eta^\rho_z$ is exactly $uH(\eta|\eta^\rho_z)$. This identity separates a change in the locations of surviving firms from a reallocation between the two regions.

\subsection{Clearing a market for survival}

The price-taking condition in \cite[Definition 3]{PramanikIGTR} equates aggregate demand with an endowment. Here the traded good is contingent on survival. The capacity constraint is imposed on the conditional population law after the field has been revealed. At fee $\pi\in\Re$ a firm maximizes $\Pi(Q,m)-\pi Q(A)$, taking $(\pi,m)$ as given. A subsidy corresponds to $\pi<0$. Write
$\mathfrak B_\rho(u)=-(1-u)\log((1-u)/q)-u\log(u/b_\rho)$,
$D^\star_{J,y}=\max_{|z|\le1}D_{J,y}(z)$ and $\mathfrak V_\rho(u)=\sup_{s_Q=u}\mathcal V(Q)$. The symbol $\pi$ without a subscript denotes a fee throughout the following market comparisons.

\begin{proposition}
For $0<u<1$, clearing equilibria are in bijection with $m\in\mathcal M$. At $m$ the law is $Q^{u,m}$, the fee is
$\pi_\rho(u,m)=\log((1-u)b_\rho/(uq))+D_{J,y}(m)$
and the net optimal profit is $\log(q/(1-u))$. The potential value satisfies
$\mathfrak V_\rho(u)=\mathfrak B_\rho(u)+uD^\star_{J,y}$,
$\mathfrak V_\rho'(u)=\pi^\star_\rho(u)=\max_{m\in\mathcal M}\pi_\rho(u,m)$.
For $v\in[0,1]$,
$\mathfrak V_\rho(v)=\mathfrak V_\rho(u)+(v-u)\pi^\star_\rho(u)-d_2(v,u)$.
More precisely, with $\mathfrak P_\rho(\pi)=\sup_Q\{\mathcal V(Q)-\pi s_Q\}$ and $u(\pi)=(1+q e^{\pi-D^\star_{J,y}}/b_\rho)^{-1}$,
$\mathfrak P_\rho(\pi)+\pi u-\mathfrak V_\rho(u)=d_2(u,u(\pi))$.
For a capacity $Q(A)\le u$, the maximizing mass is $\min\{u,u(0)\}$ and the supporting nonnegative price is $(\pi^\star_\rho(u))^+$.
\end{proposition}
\begin{proof}
Write $E_\rho(m)=b_\rho e^{-Jm^2/2}\cosh(y+Jm)$. Under the terminal factor $e^{G_m-\pi\ind_A}$ the normalizing constant is $q+e^{-\pi}E_\rho(m)$ and the probabilities of the three cells are the three numbers
$q$, $e^{-\pi}e^{\lambda+Jm-Jm^2/2}B_+$ and $e^{-\pi}e^{-\lambda-Jm-Jm^2/2}B_-$
divided by that constant. The difference between the logarithm of the constant and the net profit at any feasible law equals its entropy relative to the normalized law. Strict positivity and finiteness of the three numbers give uniqueness of the best response, a positive survival probability and the conditional imbalance
$(e^{y+Jm}-e^{-y-Jm})/(e^{y+Jm}+e^{-y-Jm})=\tanh(y+Jm)$.
The ratio is independent of $\pi$. At consistency, $m\in\mathcal M$ and $E_\rho(m)=C_\rho(m)$ by Proposition~\ref{prop:contractQ}. The demand
$s(\pi,m)=e^{-\pi}E_\rho(m)/(q+e^{-\pi}E_\rho(m))$ satisfies
$\partial_\pi s=-s(1-s)$, $s(-\infty,m)=1$, $s(+\infty,m)=0$, giving precisely the stated fee. Substitution yields $q+e^{-\pi}E_\rho(m)=q/(1-u)$, the same value for all clearing equilibria at the given supply. The allocation depends on $m$ through $\pi_\pm=u(1\pm m)/2$, since the law conditional on $A_i$ remains $R_i^\rho$. For a comparison along a branch with the same $m$ but with two supplies $u,v\in(0,1)$, the density ratio is
$\ind_A v/u+\ind_{A_0}(1-v)/(1-u)$.
Consequently the entropy $H(Q^{v,m}|Q^{u,m})=d_2(v,u)$, which equals half the expected integrated squared drift difference under $Q^{v,m}$ by the path identity with the price included in $G_m$. The equality extends to $v=0,1$ by the same identity with finite $u$ and bounded reference terminal factor. On the other hand, for every $Q$ of mass $v$ and composition $z$,
\begin{align*}
 \mathcal V(Q)-\pi v
 &=\mathfrak B_\rho(v)+v(D_{J,y}(z)-\pi)-H(Q|Q^{v,z})\\
 &=\log(q+b_\rho e^{D^\star_{J,y}-\pi})-d_2(v,u(\pi))
    -v[D^\star_{J,y}-D_{J,y}(z)]-H(Q|Q^{v,z}).
\end{align*}
The assignment of $z$ at $v=0$ does not affect this formula. The last three costs are nonnegative. The second vanishes at a maximizing root since $D'_{J,y}(z)=y+Jz-\operatorname{arctanh}z$ and its limits at $-1,1$ are $+\infty,-\infty$, respectively. The law $Q^{u(\pi),m^\star}$ attains equality, with $m^\star$ any maximizing root, and $\mathfrak P_\rho(\pi)=\log(q+b_\rho e^{D^\star_{J,y}-\pi})$. At prescribed $v$, the two final costs can still be made zero, giving the dual remainder for every $\pi$. Differentiation of $\mathfrak B_\rho$ on $(0,1)$ yields $\mathfrak B_\rho'(u)=\log((1-u)b_\rho/(uq))$ and $\mathfrak B_\rho''(u)=-1/[u(1-u)]$. Since $D^\star_{J,y}$ is independent of $u$, $\mathfrak V_\rho$ is strictly concave in supply even when its maximizing compositions are multiple. Expanding
$\mathfrak B_\rho(v)-\mathfrak B_\rho(u)-(v-u)\mathfrak B_\rho'(u)$ cancels all terms involving $b_\rho,q$ and leaves $-d_2(v,u)$, including the two endpoints by continuity. The price maximizing the potential at the announced quota is the one solving $u(\pi)=u$. For $\pi\ge0$, $\partial_\pi(\mathfrak P_\rho(\pi)+u\pi)=u-u(\pi)$ and the second derivative is $u(\pi)(1-u(\pi))>0$. Its minimum over this half-line lies at zero if $u\ge u(0)$ and at $\pi^\star_\rho(u)$ otherwise. Complementary slackness at $s=\min\{u,u(0)\}$ gives the same value for the inequality-constrained primal problem, and strict concavity in $s$ proves uniqueness of that mass.
\end{proof}

\begin{corollary}
For $0<u<1$ the payment per initial firm on the maximizing branch is $\mathfrak R_\rho(u)=u\pi^\star_\rho(u)$. Its derivatives are
$\mathfrak R_\rho'(u)=\pi^\star_\rho(u)-(1-u)^{-1}$ and
$\mathfrak R_\rho''(u)=-1/[u(1-u)^2]$. The revenue-maximizing supply lies strictly between $0$ and $u(0)$ and satisfies
$\frac{u}{1-u}\exp\{\frac{u}{1-u}\}=b_\rho e^{D^\star_{J,y}-1}/q$.
The marginal fee at that supply equals the inverse exit probability.
\end{corollary}

\begin{remark}
A zero fee supports exactly the unconstrained survival mass on the corresponding branch. The schedules $u\mapsto\pi_\rho(u,m)$ for distinct roots are parallel on the log-odds scale. At $u\downarrow0$ each diverges like $-\log u$, and at $u\uparrow1$ each diverges like $\log(1-u)$. The two limits of $Q^{u,m}$ exist in total variation, with the surviving marginal at $u=1$ still having finite relative entropy. Infinite prices at the boundary therefore coexist with finite control costs.
\end{remark}

\subsection{Two regional prices and the Maxwell construction}

Suppose the authority allocates $u(1+z)/2$ permits to $D_+$ and $u(1-z)/2$ to $D_-$. The two fees $\pi+\chi$ and $\pi-\chi$ are equivalent to a payment $\pi\ind_A+\chi g$. There are two questions about these prices. Can each firm choose the required distribution when it takes the composition as given? Can the same prices enforce that distribution at a global maximum of the potential? We answer both on $0<u<1$, $|z|<1$. Write $\Psi_J(z)=Jz^2/2-I(z)$,
$\mathfrak C_\rho(u,n)=\sup\{\mathcal V(Q)\colon (s_Q,n_Q)=(u,n)\}$ for $|n|\le u$ and
$\mathfrak P_\rho(\pi,\chi)=\sup_Q\{\mathcal V(Q)-\pi s_Q-\chi n_Q\}$.
The specialization $\chi=0$ agrees with the previous one-variable function. We use the unrestricted dual
$\mathfrak D_\rho(u,n)=\inf_{\pi,\chi\in\Re}\{\mathfrak P_\rho(\pi,\chi)+\pi u+\chi n\}$. For $J>1$, let $a_J\in(0,1)$ solve $\operatorname{arctanh}a_J=Ja_J$, and let $a_J=0$ if $J\le1$. Define
$\Psi_J^{\mathrm{cav}}(v)=\Psi_J(\max\{|v|,a_J\})$.
The constant part on $[-a_J,a_J]$ is the Maxwell construction for the composition variable. Its endpoints will also characterize the random allocations that realize the dual value.

\begin{proposition}
The unique pair of fees clearing at the announcement $z$ is
$\chi^{\mathrm{eq}}_\rho(z)=y+Jz-\operatorname{arctanh}z$ and
$\pi^{\mathrm{eq}}_\rho(u,z)=\mathfrak B_\rho'(u)-Jz^2/2-\log(1-z^2)/2$.
The equilibrium law is $Q^{u,z}$. For these interior quotas,
\begin{align*}
 \mathfrak C_\rho(u,uz)&=\mathfrak B_\rho(u)+uyz+u\Psi_J(z),\\
 \mathfrak D_\rho(u,uz)&=\mathfrak B_\rho(u)+uyz+u\Psi_J^{\mathrm{cav}}(z),\\
 \mathfrak D_\rho(u,uz)-\mathfrak C_\rho(u,uz)
 &= u\ind_{\{|z|<a_J\}}\big[\Psi_J(a_J)-\Psi_J(z)\big].
\end{align*}
For $\chi=\chi^{\mathrm{eq}}_\rho(z)$ and $\pi=\pi^{\mathrm{eq}}_\rho(u,z)$, the gap from the global priced optimum is
$\mathfrak P_\rho(\pi,\chi)-\mathcal V(Q^{u,z})+\pi u+\chi uz=\log(1-u+ue^{E_z})$,
where $E_z=\max_v\{\Psi_J(v)-\Psi_J(z)-\Psi'_J(z)(v-z)\}$ over $|v|\le1$.
The equilibrium fees attain the dual minimum if $|z|\ge a_J$. If $|z|<a_J$, the unique dual minimizer is
$(\mathfrak B_\rho'(u)+\Psi_J(a_J),y)$. The dual value then equals the largest expected potential attainable by a public lottery of laws with mean quotas $(u,uz)$. That lottery is unique in distribution, assigning probabilities $(1\pm z/a_J)/2$ to $Q^{u,\pm a_J}$.
\end{proposition}
\begin{proof}
At the announcement $z$, the two survival weights of the optimal law are proportional to
$B_i\exp\{i(\lambda+Jz-\chi)-Jz^2/2-\pi\}$, $i=\pm1$, with exit weight $q$. Their ratio prescribes $2(y+Jz-\chi)=\log((1+z)/(1-z))$. Their sum divided by $q$ prescribes
$u/(1-u)=b_\rho e^{-\pi-Jz^2/2}\cosh(\operatorname{arctanh}z)/q$.
The two equations are triangular with nonzero coefficients in the unknown fees after taking logarithms, and $\cosh(\operatorname{arctanh}z)=(1-z^2)^{-1/2}$ gives the stated solution. The conditional laws on the three cells equal $R_i^\rho$. Alternatively, differentiating the value in Proposition~\ref{prop:contractQ} in the coordinates $(u,n)$ at $n=uz$ gives
$\partial_n\mathfrak C_\rho=y+\Psi_J'(z)$ and
$\partial_u\mathfrak C_\rho=\mathfrak B_\rho'(u)+\Psi_J(z)-z\Psi_J'(z)$.
These are $\chi^{\mathrm{eq}}_\rho$ and $\pi^{\mathrm{eq}}_\rho$, since
$I(z)-zI'(z)=\tfrac12\log(1-z^2)$. At these fees a competitor of mass $s$ and composition $v$ has net potential relative to the clearing law equal to
$s\{\Psi_J(v)-\Psi_J(z)-\Psi'_J(z)(v-z)\}-d_2(s,u)-H(Q|Q^{s,v})$,
by cancellation of the two terms linear in $(s-u,sv-uz)$. Taking the supremum first on each cell, then in $v$, and finally in $s$ gives $\max_s\{sE_z-d_2(s,u)\}$. The derivative in $s$ vanishes at $s=ue^{E_z}/(1-u+ue^{E_z})$. Strict concavity and substitution there give the claimed logarithmic loss. The potential with the two linear charges has the same contraction with $y$ replaced by $y-\chi$ and $b_\rho$ by $b_\rho e^{-\pi}$. Set $A_J(h)=\max_{|v|\le1}(\Psi_J(v)+hv)$. We obtain
$\mathfrak P_\rho(\pi,\chi)=\log(q+b_\rho e^{A_J(y-\chi)-\pi})$. Minimization first in $\pi$ gives
$\pi=\mathfrak B_\rho'(u)+A_J(y-\chi)$ by the strictly positive second derivative of the logarithm. With $h=y-\chi$ the remaining term, after subtracting $\mathfrak B_\rho(u)+uyz$, is $u\inf_h\{A_J(h)-hz\}$. For $0<v<1$ the function $l(v)=\operatorname{arctanh}(v)/v=\int_0^1(1-t^2v^2)^{-1}dt$ increases strictly from $1$ to $+\infty$. Hence $\Psi_J'(v)=v(J-l(v))$ is positive on $(0,a_J)$ and negative on $(a_J,1)$. For $J>1$, $l(a_J)<(1-a_J^2)^{-1}$, giving $\Psi_J''(v)=J-(1-v^2)^{-1}<0$ when $a_J\le v<1$. For $J\le1$ the same strict inequality holds on $0<v<1$. Evenness, continuity at $\pm1$ and $\Psi_J'(\pm a_J)=0$ show that $\Psi_J^{\mathrm{cav}}$ is concave, differentiable on $(-1,1)$ and dominates $\Psi_J$. Every concave majorant dominates the chord between the two values at $\pm a_J$, so this is the least concave majorant. For $|z|\ge a_J$, the tangent with slope $\Psi_J'(z)$ gives
$\Psi_J(v)\le\Psi_J(z)+\Psi_J'(z)(v-z)$ for every $v$. Accordingly $h=-\Psi_J'(z)$ yields $A_J(h)-hz=\Psi_J(z)$, attaining the lower bound given by the competitor $v=z$. Any equality forces $\Psi_J'(z)+h=0$ since $z$ is interior. For $|z|<a_J$ the two competitors $\pm a_J$ yield
$A_J(h)-hz\ge\Psi_J(a_J)+|h|a_J-hz\ge\Psi_J(a_J)+|h|(a_J-|z|)$.
Equality in the minimum requires $h=0$, which attains the bound by the sign of $\Psi_J'$. This proves both the dual formula and uniqueness of the fees in the interior, including the contact points. For any distribution $\Lambda$ on laws of finite entropy with $\int(s_Q,n_Q)\,\Lambda(dQ)=(u,uz)$, integration of the defining inequality for $\mathfrak P_\rho$ gives
$\int\mathcal V(Q)\,\Lambda(dQ)\le\mathfrak D_\rho(u,uz)$. On $|z|<a_J$ equality forces $\mathfrak P_\rho(\pi,y)=\mathcal V(Q)-\pi s_Q-y n_Q$ almost surely under $\Lambda$ at $\pi=\mathfrak B_\rho'(u)+\Psi_J(a_J)$. The exact nonnegative costs in the preceding proof force $s_Q=u$, $\Psi_J(m_Q)=\Psi_J(a_J)$ and $H(Q|Q^{u,m_Q})=0$. The first equality excludes $s_Q=0$, the second requires $m_Q=\pm a_J$ and the third identifies the two path laws. The expectation of $m_Q$ determines the two probabilities uniquely, and substitution proves attainment. Their unobserved mixture as a single law is $Q^{u,z}$ by the linearity of the three cell masses. Its potential falls short by the displayed positive gap, since the conditional composition is then computed after averaging over the lottery.
\end{proof}

\begin{remark}
The second derivative in a direction $(\dot u,\dot n)$ at $(u,uz)$ is
$-\dot u^2/[u(1-u)]+(J-(1-z^2)^{-1})(\dot n-z\dot u)^2/u$.
For $J>1$ and $\sqrt{1-1/J}<|z|<a_J$ it is strictly negative for every nonzero direction, despite failure of global support by linear prices. A local test of the clearing equations consequently misses a range of quotas. The dual gap is independent of the observed heat field at deterministic $(u,z)$, although both the prices and the unconstrained maximizing composition depend on that field.
\end{remark}

\subsection{Price fluctuations and the cost of quoting an average fee}

The fee contains a random term from the total weight of both regions and a term from the choice of a maximizing composition. The latter is smaller near criticality. Let $\pi_\rho^0(u)=\mathfrak B_\rho'(u)$,
$\bar\pi_\rho(u)=\log((1-u)2\beta_\rho/(uq))$ and
$G=\mathcal Z(\phi_1)/(2B_*)$. These two reference prices have different interpretations. The first is the exact marginal value of a survival quota with balanced composition. The second uses the unconditional expectations of the two weights. For any policy quoting $\pi$ the loss in the bound on the potential is
$\mathfrak L_\rho(u,\pi)=\mathfrak P_\rho(\pi)+\pi u-\mathfrak V_\rho(u)$.

\begin{proposition}
Under Theorem~\ref{thm:cusp}, write $V^\star=V_{c,H}(w)$, $A_c=\sqrt{3\max(c,0)}$. For $0<u<1$ and $x\in\Re$ the following limits hold jointly in probability, locally uniformly in $(u,x)$,
\begin{align*}
 \left(\frac{\pi^\star_\rho(u)-\bar\pi_\rho(u)}r,
       \frac{\pi^\star_\rho(u)-\pi_\rho^0(u)}{\delta^4}\right)
 &\longrightarrow (G,V^\star),\\
 \left(\frac{\chi^{\mathrm{eq}}_\rho(\delta x)}r,
 \frac{\pi^{\mathrm{eq}}_\rho(u,\delta x)-\pi_\rho^0(u)}{\delta^4}\right)
 &\longrightarrow (H+cx-x^3/3,x^4/4-cx^2/2),\\
 \frac{\mathfrak D_\rho(u,u\delta x)-\mathfrak C_\rho(u,u\delta x)}{\delta^4}
 &\longrightarrow \frac{u}{12}\big[(A_c^2-x^2)^+\big]^2,\\
 \left(\frac{\mathfrak L_\rho(u,\bar\pi_\rho(u))}{r^2},
       \frac{\mathfrak L_\rho(u,\pi_\rho^0(u))}{\delta^8}\right)
 &\longrightarrow \tfrac12 u(1-u)\big(G^2,(V^\star)^2\big).
\end{align*}
The first price limit, centered by $\bar\pi_\rho$, also holds in $L^2(\P)$, and the first scaled loss converges in $L^1(\P)$.
For $c>0$, the minimizing dual fees evaluated at $(u,u\delta x)$ have the limits in the second line with $cx-x^3/3$ replaced by zero and $x^4/4-cx^2/2$ replaced by $3c^2/4$ on $|x|<A_c$.
\end{proposition}
\begin{proof}
Let $h_\rho=y/r$, and abbreviate $J=1+c\delta^2$. On $|z|<1$ the expansion
$I(z)=\sum_{j\ge1}z^{2j}/[(2j)(2j-1)]$
follows by integrating the power series for $\operatorname{arctanh}z$. For $|x|\le K$ and $\delta K\le1/2$, geometric summation bounds
\begin{align*}
 \left|\delta^{-4}D_{J,y}(\delta x)-V_{c,h_\rho}(x)\right|
 &+\left|\delta^{-3}D'_{J,y}(\delta x)-(h_\rho+cx-x^3/3)\right|\\
 &+\left|\delta^{-4}\{\Psi_J(\delta x)-\delta x\Psi_J'(\delta x)\}
                         -(x^4/4-cx^2/2)\right|\le C_K\delta^2.
\end{align*}
For the second bound the leading omitted term is $-\delta^2x^5/5$ in the derivative expansion. For the third, cancellation of the external field is exact. Therefore the statement about the clearing fees follows from $h_\rho\to H$. A maximizing root $m^\star$ has $m^\star/\delta\to w$ in probability. Applying the first bound on $\{|m^\star|\le K\delta\}$, then letting $K\uparrow\infty$, gives $\delta^{-4}D^\star_{J,y}\to V^\star$. By Lemma~\ref{lem:odds},
$(b_\rho-2\beta_\rho)/r\to\mathcal Z(\phi_1)$ in $L^2$.
Since $2\beta_\rho,b_\rho$ stay in a deterministic compact subinterval of $(0,\infty)$ and tend to $2B_*$ in probability, the identity
$r^{-1}(\pi_\rho^0(u)-\bar\pi_\rho(u))=r^{-1}(b_\rho-2\beta_\rho)\int_0^1(2\beta_\rho+t(b_\rho-2\beta_\rho))^{-1}\,dt$
gives the limit $G$. The differences are independent of $u$. Adding $D^\star_{J,y}=O_{\P}(\delta^4)=o_{\P}(r)$ proves the first pair of limits. If $c\le0$, $\Psi_J^{\mathrm{cav}}=\Psi_J$ and $A_c=0$. For $c>0$, the equality
$c\delta^2=a_J^2/3+\sum_{j\ge2}a_J^{2j}/(2j+1)$ gives $a_J\le\sqrt{3c}\,\delta$ and $a_J^2/\delta^2=3c+O_c(\delta^2)$. In the scaled variable $x$ the majorant is evaluated at $\max\{|x|,a_J/\delta\}$, which converges uniformly to $\max\{|x|,A_c\}$ by the Lipschitz property of the maximum. With $U_c(x)=cx^2/2-x^4/12$, the difference
$U_c(\max\{|x|,A_c\})-U_c(x)$ equals $(3c-x^2)^2/12$ inside and zero outside $[-A_c,A_c]$. The uniform bound for $D_{J,y}$ with $y=0$ proves convergence of the scaled gap. On the interior of the flat part the common price correction is $\Psi_J(a_J)/\delta^4\to U_c(A_c)=3c^2/4$ and the signed fee is $y$. At both endpoints the limiting outer functions equal the respective inner limits since $cA_c-A_c^3/3=0$ and $A_c^4/4-cA_c^2/2=3c^2/4$. Continuity on compact sets therefore controls the difference on the intervals between the true and limiting endpoints. Finally write $\pi=\pi_\rho^\star(u)+e$. The exact dual remainder gives
$\mathfrak L_\rho(u,\pi)=\log(1-u+ue^{-e})+ue$.
Its first derivative with respect to $e$ is $u-v_e$ with $v_e=ue^{-e}/(1-u+ue^{-e})$, its second derivative is $v_e(1-v_e)$, and its third derivative is $-v_e(1-v_e)(1-2v_e)$ of absolute value at most $1/4$. Subtracting $u(1-u)e^2/2$ leaves an error bounded by $|e|^3/24$. At the two quoted fees $e/r\to-G$ and $e/\delta^4\to-V^\star$, respectively. Applying the remainder bound to each proves the final joint limit without any estimate on the rate of $\beta_\rho\to B_*$. To pass to the first two indicated moments, note that the maximizing index tends to zero in probability and
$0\le D^\star_{J,y}/r\le |h_\rho||m^\star|+\Psi_J(a_J)/r$,
where the last summand is $O(\delta)$ for $c>0$ and zero otherwise. The variables $h_\rho^2$ and $|(b_\rho-2\beta_\rho)/r|^2$ are uniformly integrable along every limiting sequence by Lemma~\ref{lem:odds}. Boundedness of $m^\star$ and of the reciprocal interpolation factor gives the $L^2$ limit of the centered fee. The bound $\mathfrak L_\rho(u,\pi)\le e^2/8$ follows by integrating the upper bound $1/4$ on the second derivative. It transfers uniform integrability to the loss divided by $r^2$ at $\bar\pi_\rho$, proving the $L^1$ claim.
\end{proof}

\begin{example}
Take $c=1$, $u=1/2$, $x=3/2$. The constrained Hessian is negative definite for small $\rho$, since $J-(1-\delta^2 x^2)^{-1}=-(5/4)\delta^2+O(\delta^4)$. The limiting gap after division by $\delta^4$ is $3/128$. The signed fee divided by $r$ approaches $H+3/8$ at individual clearing and $H$ at the dual minimum. The difference in the two fees is deterministic at this order, even in the regime with a second-chaos public shock.
\end{example}

\subsection{Spatial averaging on the approach to the terminal time}

The price calculation uses a pair of spatial averages. The implementing drift depends on a conditional average over the locations that can still be reached by a single path. At a private time $S-\epsilon$ its spatial radius is of order $\sqrt\epsilon$. In the public realization, the ratio of this radius to $\sqrt\rho$ changes by powers of $\rho$ as the private path approaches $S$. We now compute the integrated squared difference between the optimal drifts for the observed and constant weights at identical quotas on each part of this logarithmic scale. The entire field is available to the firm from time zero. It is the private path that reveals which part of the field determines the terminal reward. For $0\le\alpha\le1$, write $e_\alpha=T\rho^\alpha$ and
$M^\rho_\alpha(x)=P_{e_\alpha}U^\rho_{T-e_\alpha}(x)$.
This is a martingale in $\alpha$ for $\mathcal F_{T-e_\alpha}$ with $M^\rho_0=a$. The letter $M^\rho_\alpha$ in this subsection refers to the smoothed solution, distinct from the signed number $M$ of firms. The Gaussian heat kernel in this definition runs to public time $T$, independently of $\alpha$. We need two types of averages, those of $\sigma$ at $T-e_\alpha$ for the quadratic variation, and those of $f$ at $T$ for the likelihood. We treat both with the same estimate.

\begin{lemma}[Averages on shrinking balls]\label{lem:quotaaver}
Let $0<\alpha<1$, $e=e_\alpha$, $t\in\{T-e,T\}$ and $g_0\in C_b^1(\Re)$. For deterministic measurable $j_\rho$ with $|j_\rho(v)|\le C G_b(v)$ for some $C,b>0$,
$\sup_x\bigg\|\int j_\rho(v)g_0(U_t^\rho(x+\sqrt e\,v))\,dv   -F_{g_0,1-\alpha}(M^\rho_\alpha(x))\int j_\rho(v)\,dv\bigg\|_2  \longrightarrow0 .$
The convergence is uniform among the indicated tests with common $C,b$. For $g_0$ bounded and Lipschitz the same conclusion follows by uniform approximation.
\end{lemma}
\begin{proof}
For small $\rho$ we have $T>2e$. The second moment of the centered test after subtracting its conditional mean given $\mathcal F_{t-e}$ is at most
$C' L^{-1}\int_0^e(P_{2be+2s+2\rho}R)(0)\,ds\le C''/L$
by Lemma~\ref{lem:HFmall} and the convolution rule for two copies of $G_{be}$. This estimate alone gives no identification of the conditional mean. Let $d_0=t-e$, $A_e=P_e U^\rho_{d_0}(x)$ and let $V$ evolve on $[d_0,t]$ with the same noise, starting everywhere at the scalar $A_e$. We first compare the smoothed initial conditions. For $0<s\le e$, $y\in\Re^d$, the mild equation and the isometry give
\begin{align*}
 L\|P_sU^\rho_{d_0}(y)-A_e\|_2^2
 &\le \|\sigma\|_\infty^2\int_0^{d_0}\mathfrak r_\rho(|D_v|,|D_v|)\,dv,\\
 D_v(\zeta)&=G_{v+s}(y-\zeta)-G_{v+e}(x-\zeta),\\
 \int_0^{d_0}\mathfrak r_\rho(|D_v|,|D_v|)\,dv
 &\le C_d\{1+\log(e/s)+|y-x|^2/e\}.
\end{align*}
Indeed, on $0<v<e$, the sum of the two positive kernels bounds $|D_v|$. Its squared norm is at most $C_d/(v+s+\rho)$, whose integral up to $e$ is bounded by $C_d\log(1+e/s)$. For $v\ge e$ separate the shift of the center at variance $v+s$ from the change in variance at center $x$. The estimates
$|\nabla G_l|\le C_d l^{-1/2}G_{2l}$ and $|\partial_l G_l|\le C_d l^{-1}G_{2l}$,
integrated along the line of centers and over $v+s\le l\le v+e$, yield
$\mathfrak r_\rho(|D_v|,|D_v|)^{1/2}\le C_d v^{-1/2}(|y-x|/\sqrt v+e/v)$
by the triangle inequality. Squaring and integrating gives the last line. To propagate this bound define
$W_e(y)=1+|y-x|/\sqrt{de}$ and
$\mathfrak n(Z)=\sup_{0<s\le e,y}(s/e)^{1/8}\|Z_s(y)\|_2/W_e(y)$.
The initial difference after heat propagation has $\mathfrak n$ bounded by $C_{d,\sigma}/\sqrt L$. For $0<l\le e$ we claim
\begin{align*}
 &\iint G_l(y-z)G_l(y-z')R_\rho(z-z')W_e(z)W_e(z')\,dz\,dz'\\
 &\hspace{3em}\le4 W_e(y)^2 (P_{2l+2\rho}R)(0).
\end{align*}
To verify this divide the product of the first three factors by its integral and use
$R_\rho(h)=\int_0^\infty(1+4\rho b')^{-d/2}\exp(-b'|h|^2/(1+4\rho b'))\,db'$.
The resulting probability is a mixture of centered Gaussian laws in $(z-y,z'-y)$ with covariance bounded above by $lI_{2d}$, since each precision matrix is $l^{-1}I_{2d}$ plus a positive semidefinite matrix. The $L^2$ norm of either weight under each law is at most $W_e(y)+\sqrt{l/e}\le2W_e(y)$. Cauchy--Schwarz gives the claim. For $Z_s(y)=U^\rho_{d_0+s}(y)-V_s(y)$, using elapsed time for $V$, the noise difference is $J^{(d_0)}(A Z)$, where $|A|\le\|\sigma'\|_\infty$ by interpolation between the two solutions. The preceding claim and the temporal integration of Lemma~\ref{lem:HFweight} give
$\mathfrak n(Z)\le C_{d,\sigma}/\sqrt L+4\|\sigma'\|_\infty\,\mathfrak n(Z)/\sqrt{d-2}$.
The norm is finite by boundedness of $\sigma$ and the initial moment bound, so $\|Z_e(x+\sqrt e\,v)\|_2\le C_{d,\sigma}(1+|v|)/\sqrt L$. Conditional on $\mathcal F_{d_0}$, homogeneity and independence of the later noise give
$\E[g_0(V_e(y))\mid\mathcal F_{d_0}]=F_{g_0,\rho,e}(A_e)$, first for simple initial values and then by Lipschitz continuity in the initial state from Lemma~\ref{lem:HFweight}. The integrated error after conditioning is bounded by
$C_{d,\sigma}\|g_0'\|_\infty L^{-1/2}\int|j_\rho(v)|(1+|v|)\,dv$. For $t=T$ we have $A_e=M^\rho_\alpha(x)$. For $t=T-e$ compare $P_e U^\rho_{T-2e}(x)$ with $P_{2e}U^\rho_{T-2e}(x)$ by the preceding kernel difference estimate at the same past time $T-2e$, with smoothing variances $e$ and $2e$, and then include the increment
$L^{-1/2}\int_{T-2e}^{T-e}\int G_{T-v}(x-z)\sigma(U_v^\rho(z))W^\rho(dv,dz)$
of squared norm at most $\|\sigma\|_\infty^2\log 2/[2(d-2)L]$. In both cases $\|A_e-M^\rho_\alpha(x)\|_2=O(L^{-1/2})$. It remains to justify replacing $F_{g_0,\rho,e}$ by its limit at this random argument. Rescale space by $\sqrt e$ and time by $e$ in the mild equation from a constant $b_0$. The covariance identity $eR_\rho(\sqrt e\,v)=R_{\rho/e}(v)$ gives the unit-time model with resolution $\rho/e$ and coefficient $\lambda_\rho\sigma$, where
$\lambda_\rho^2=\log(e/\rho)/L=1-\alpha+\log(T)/L$.
Writing $\lambda_0=\sqrt{1-\alpha}$, coupling those unit-time equations shows their solution difference has uniform $L^2$ norm bounded by $C|\lambda_\rho-\lambda_0|$. Indeed the additive coefficient error contributes at most $2|\lambda_\rho-\lambda_0|\|\sigma\|_\infty/\sqrt{d-2}$ and the remaining term is absorbed by the contraction bound with $|\lambda_\rho|\le2$. For the constant coefficient multiplier $\lambda_0$ the decoupling function is $\lambda_0\mathcal J(\lambda_0^2 v,b_0)$ by time change and uniqueness in the scale equation. The one-point result of \cite[Theorem 1.1]{DHL} at unit time yields $F_{g_0,\rho,e}(b_0)\to F_{g_0,1-\alpha}(b_0)$ for each $b_0$. The uniform Lipschitz bounds give uniform convergence on compact intervals, and $\sup_{\rho,x}\E|M^\rho_\alpha(x)|^2<\infty$ together with $|F_{g_0,\rho,e}|\le\|g_0\|_\infty$ allows evaluation at $M^\rho_\alpha(x)$ in $L^2$ by truncation. Combining the conditional variance, propagation and rescaling bounds proves the limit. Convolution in the scalar argument approximates any bounded Lipschitz $g_0$ uniformly with no increase in its Lipschitz constant, and the error on both sides is bounded by the uniform approximation error times $C$.
\end{proof}

\noindent For $\alpha$ near $1$, the horizon $1-\alpha$ in the terminal test is short. At $\alpha=1$ the surviving endpoint is tested directly. We shall use the process
$D_\alpha^f=F_{f,1-\alpha}(\Gamma^{a,1}(\alpha))/\mu$,
$0\le\alpha\le1$, with $\mu=F_f(a)$ as above. The scale Markov property gives $D_\alpha^f=\E_\beta[f(\Gamma^{a,1}(1))\mid\beta_s,\,s\le\alpha]/\mu$.
For $v\in[0,1]$, $b,b'\in\Re$, coupling the scale equations with the same $\beta$ gives
$|F_{f,v}(b)-F_{f,v}(b')|\le C|b-b'|$
by Gronwall's inequality. For $0\le v'\le v$, the scale Markov property gives
$F_{f,v}(b)=\E_\beta F_{f,v'}(\Gamma^{b,v}(v-v'))$, hence
$|F_{f,v}(b)-F_{f,v'}(b)|\le C\sqrt{v-v'}$.
The same estimates hold with $\sigma$ in place of $f$. Consequently $D^f$ has continuous paths, $D_0^f=1$ and
$\E_\beta|D^f_\alpha-D^f_{\alpha'}|^4\le C|\alpha-\alpha'|^2$ by the fourth moment inequality for the bounded coefficient in the scale equation.

\begin{lemma}\label{lem:quotamulti}
For deterministic, pairwise distinct $x_1,\ldots,x_l$ the law under $\P$ of $(M^\rho_\cdot(x_i))_{i=1}^l$ converges on $C([0,1],\Re^l)$ to the law of independent copies of $\Gamma^{a,1}$. Let $0<\alpha_1<\cdots<\alpha_m\le1$ and let $\epsilon_{j,\rho}/e_{\alpha_j}\to b_j\in(0,\infty)$ if $\alpha_j<1$, $\epsilon_{j,\rho}=0$ if $\alpha_j=1$. For bounded Lipschitz $\Phi\colon\Re^m\to\Re$ and $\zeta\in L^1(dx)$,
$\int \zeta(x)\Phi\left(\left(\frac{P_{\epsilon_{j,\rho}} w_\rho(x)}{\mu}\right)_{j=1}^m\right)dx  \longrightarrow  \left(\int\zeta(x)\,dx\right)\E_\beta\Phi\big((D^f_{\alpha_j})_{j=1}^m\big)$
in $L^2(\P)$, with $w_\rho=f(U_T^\rho)$ on the whole space.
\end{lemma}
\begin{proof}
The mild equation with the outer convolution yields
$M^\rho_\alpha(x)=a+L^{-1/2}\int_0^{T-e_\alpha}\int G_{T-v}(x-y)\sigma(U_v^\rho(y))\,W^\rho(dv,dy)$.
For the interchange with martingale integration, the stochastic integrand at each initial center has squared norm in the isometry bounded by
$\|\sigma\|_\infty^2\log(1+T/\rho)/(2(d-2)L)$.
This bound is independent of the center. It is integrable after taking its square root against $G_{e_\alpha}(x-\cdot)$, so the identity follows by stochastic Fubini and the heat semigroup property. For $e=e_\alpha$, $A_\alpha^\rho(y)=\sigma(U^\rho_{T-e}(y))$, differentiation of the upper time bound gives
\begin{align*}
 B_\alpha^\rho(x,x')&=\frac{d\langle M^\rho(x),M^\rho(x')\rangle_\alpha}{d\alpha}=e\iint G_e(x-y)G_e(x'-y')R_\rho(y-y')
              A^\rho_\alpha(y)A^\rho_\alpha(y')\,dy\,dy',\\
 |B_\alpha^\rho(x,x')|&\le e\,\|\sigma\|_\infty^2(P_{2e+2\rho}R)(x-x')
 \le C\,\frac e{e+\rho+|x-x'|^2}.
\end{align*}
The bound with $x=x'$ is uniform in $\alpha,\rho$. For $x\ne x'$ its integral tends to zero by dominated convergence. To identify the diagonal at $0<\alpha<1$, change variables to $y=x+\sqrt e\,v$, $y'=x+\sqrt e\,v'$. Write $\nu(dv)=G_1(v)\,dv$. The kernel relative to $\nu\otimes\nu$ is $R_{\rho/e}(v-v')$. It converges in $L^1(\nu\otimes\nu)$ to $R(v-v')$ since $\rho/e\to0$, $R_{\rho/e}(h)\le C|h|^{-2}$ for $h\ne0$ and $\int R(v-v')\,\nu(dv)\nu(dv')=1/[2(d-2)]$. For $\eta>0$ choose finitely many bounded functions $d_j,d'_j$ with
$\|R(v-v')-\sum_j d_j(v)d'_j(v')\|_{L^1(\nu\otimes\nu)}<\eta$.
For instance one can first restrict to a compact box, replace $R$ by $R\wedge n$, then approximate this continuous bounded kernel there by its values on rectangular cells. Each error in the bracket is bounded by $\|\sigma\|_\infty^2$ times the kernel error. Lemma~\ref{lem:quotaaver} at $t=T-e$ with $g_0=\sigma$ replaces
$\int d_j(v)A_\alpha^\rho(x+\sqrt e\,v)\,\nu(dv)$
by $\nu(d_j) F_{\sigma,1-\alpha}(M^\rho_\alpha(x))$ in $L^2$. The same assertion for $d'_j$ and boundedness of the factors give convergence of each product difference in $L^1$. Taking the upper limit and then $\eta\downarrow0$ proves
$\E|B_\alpha^\rho(x,x)-\mathcal J(1-\alpha,M^\rho_\alpha(x))^2|\to0$.
Integrating over $\alpha$ is legitimate by the uniform bracket bound. To deduce process convergence let $\mathbf M^\rho=(M^\rho(x_1),\ldots,M^\rho(x_l))$. Fourth moments of increments satisfy
$\E|\mathbf M^\rho_\alpha-\mathbf M^\rho_{\alpha'}|^4\le C_l|\alpha-\alpha'|^2$
by the bracket bound and the martingale moment inequality. Tightness follows in continuous paths. For $\psi\in C_c^2(\Re^l)$ the difference
$\psi(\mathbf M^\rho_\alpha)-\psi(\mathbf M^\rho_0)  -\frac12\sum_{i=1}^l\int_0^\alpha  \partial_{ii}\psi(\mathbf M^\rho_v)\mathcal J(1-v,M^\rho_v(x_i))^2\,dv$
is the sum of a martingale and an error whose expected supremum tends to zero, by It\^o's formula and the integrated bracket estimates. Along any weakly convergent subsequence the expectation of each increment multiplied by a bounded continuous function of finitely many past values tends to zero. The bounded continuous coefficients permit passage to the limit in the time integrals, giving the martingale problem for the diagonal diffusion matrix with entries $\mathcal J(1-v,\cdot)^2$. This identifies the law even if some entries vanish. In fact, localizing linear and quadratic coordinate tests to balls identifies the coordinate martingales $M_i$ and their brackets. On an enlargement with independent Brownian motions $\widetilde\beta_i$, writing $d_i(v)=\mathcal J(1-v,M_i(v))$, the processes
$\int_0^\cdot\ind_{\{d_i\ne0\}}d_i^{-1}\,dM_i+\int_0^\cdot\ind_{\{d_i=0\}}\,d\widetilde\beta_i$
have identity bracket matrix times elapsed time and form a Brownian vector. The first integrands are square integrable against the brackets, with quotient zero on the zero sets. Integrating $d_i$ back against these drivers recovers $M_i-a$ since the omitted bracket vanishes. Spatial Lipschitz continuity gives pathwise uniqueness and construction by Picard iteration separately for each driver. This proves the product law and convergence of the whole family. At $\alpha_j<1$, the kernel $j_\rho=G_{\epsilon_{j,\rho}/e_{\alpha_j}}$ satisfies Lemma~\ref{lem:quotaaver}, hence the heat average divided by $\mu$ at $x_i$ equals
$F_{f,1-\alpha_j}(M^\rho_{\alpha_j}(x_i))/\mu+o_{L^2}(1)$.
For $\alpha_j=1$ the remaining increment in $U_T^\rho(x_i)-M^\rho_1(x_i)$ has variance at most
$\|\sigma\|_\infty^2\log(1+T)/[2(d-2)L]$
by the isometry on $[T-T\rho,T]$. Lipschitz continuity of $f$ proves the same relation with $F_{f,0}=f$. The finite test vector at one spatial point consequently converges in distribution to $(D^f_{\alpha_j})_j$, and vectors at two distinct points converge jointly to independent copies. Boundedness of $\Phi$ gives convergence of the mean after integration against $\zeta$. The variance is an integral against $\zeta(x)\zeta(x')$ of the covariance of the two bounded tests. The covariance tends to zero off the diagonal and the integrable majorant $4\|\Phi\|_\infty^2|\zeta(x)\zeta(x')|$ proves convergence of the variance to zero. This proves the asserted $L^2$ convergence for signed as well as positive $\zeta$.
\end{proof}

\subsection{The likelihood process under regional constraints}

For interior $(u,z)$ define
$R_i^{\mathrm b}=\ind_{A_i}R/R(A_i)$, $i=\pm1$,
$\widetilde Q^{u,z}=(1-u)R_0+\sum_{i=\pm1}u(1+iz)R_i^{\mathrm b}/2$.
This is the optimum with constant weight at the same quotas. Let
$c_0=(1-u)/q$, $c_i=u(1+iz)/(1-q)$ for $i=\pm1$, and
$\mu_i^\rho=B_i/R(A_i)$.
The terminal likelihood of $Q^{u,z}$ relative to $\widetilde Q^{u,z}$ is
$\ind_{A_0}+\sum_{i=\pm1}\ind_{A_i}w_\rho(X_S)/\mu_i^\rho$.
For the private clock and its likelihood write
$s_\rho(\alpha)=S(1-\rho^\alpha)/(1-\rho)$,
$\epsilon_\rho(\alpha)=S-s_\rho(\alpha)$ and
$N^\rho_\alpha  =\frac{dQ^{u,z}|_{\mathcal H_{s_\rho(\alpha)}}}          {d\widetilde Q^{u,z}|_{\mathcal H_{s_\rho(\alpha)}}}  =\frac{R(dQ^{u,z}/dR\mid\mathcal H_{s_\rho(\alpha)})}         {R(d\widetilde Q^{u,z}/dR\mid\mathcal H_{s_\rho(\alpha)})}.$
The notation suppresses $(u,z)$. For $0<\alpha<1$,
$\epsilon_\rho(\alpha)/e_\alpha\to S/T$, and the endpoints of the private clock are exactly $0$ and $S$. Under $\widetilde Q^{u,z}$ the continuous martingale $N^\rho$ takes values in $[w_{\min}/w_{\max},w_{\max}/w_{\min}]$. It starts at $1$. This bound holds even when the logarithmic gradients of the two density martingales grow without bound near $S$.

\begin{proposition}\label{prop:quotapath}
Let $0<u<1$ and $|z|<1$. Given the public field, the joint law under $\widetilde Q^{u,z}$ of $(X,\ind_A,N^\rho)$ converges weakly in probability on
$C([0,S],\Re^d)\times\{0,1\}\times C([0,1],\Re)$
to the law of $(X,\ind_A,\mathcal N)$, where $X$ has law $\widetilde Q^{u,z}$, $\beta$ is independent of $X$, and
$\mathcal N_\alpha=\ind_{A_0}+\ind_A D^f_\alpha$.
Under $Q^{u,z}$ the limit is tilted by $\mathcal N_1$. For each bounded Borel path functional $\Xi$ and bounded continuous $\Phi$ on $C([0,1],\Re)$, convergence of the corresponding expectations of $\Xi(X)\Phi(N^\rho)$ holds in $L^2(\P)$. 
\end{proposition}
\begin{proof}
First restrict the quotas to a deterministic compact subrectangle of $(0,1)\times(-1,1)$. All three $c_i$ then lie between two strictly positive constants, independently of the field. On $\{\tau\le s\}$, $s=s_\rho(\alpha)$, the likelihood is one. On $\{\tau>s\}$ and $s<S$, writing $\epsilon=S-s$, its numerator and denominator relative to $R$ are
\begin{align*}
 H^\rho(s,X_s)&=c_0(1-K^D_\epsilon 1(X_s))+
       \sum_{i=\pm1}\frac{c_i}{\mu_i^\rho}K^D_\epsilon(\ind_{D_i}w_\rho)(X_s),\\
 H^0(s,X_s)&=c_0(1-K^D_\epsilon 1(X_s))+
       \sum_{i=\pm1}c_i K^D_\epsilon\ind_{D_i}(X_s).
\end{align*}
On $A_i$, for $0<\alpha<1$, $X_s\to X_S$ and $\dist(X_S,D_i^c)>0$ almost surely under $R$. For $v\in D_i$ and $b$ bounded, the difference between $K^D_\epsilon(\ind_{D_i} b)(v)$ and $P_\epsilon b(v)$ is bounded in absolute value by
$\|b\|_\infty\,\P_B(\sup_{0\le t\le\epsilon}|B_t|\ge\dist(v,D_i^c))$
for a free Brownian motion with law $\P_B$ started at zero and $b$ defined on the whole space. Indeed the two contributions agree if the path stays in the indicated ball. This bound also applies to the total probability of the other two cells. It tends to zero along $v=X_s$ on $A_i$. Since $\mu_i^\rho\to\mu$ in probability by Lemma~\ref{lem:odds}, or directly by the variance estimate in Lemma~\ref{lem:HFmall} and the one-point limit, boundedness above and below yields
$\E R[\ind_{A_i}|N^\rho_\alpha-P_\epsilon w_\rho(X_s)/\mu|^2]\to0$
uniformly over the compact rectangle. On $A_0$ the event $\tau>s$ decreases to an $R$-null set as $\rho\downarrow0$, since $R(\tau=S)\le\P_B(B_S\in\partial D)=0$. We next justify evaluation at $X_S$ in place of $X_s$. For $e=e_\alpha$ the representation in Lemma~\ref{lem:quotamulti}, differentiation of the Gaussian kernel and the isometry give
$\|M^\rho_\alpha(v)-M^\rho_\alpha(v')\|_2^2  \le \frac{C|v-v'|^2}{L}\int_e^T\frac{dl}{l(l+\rho)}  \le \frac{C|v-v'|^2}{Le}.$
Here the bound on $|\nabla G_l|$ is integrated between the two centers before taking the squared spatial norm. At deterministic $v$,
$P_\epsilon w_\rho(v)=F_{f,1-\alpha}(M^\rho_\alpha(v))+o_{L^2}(1)$ uniformly in $v$, by Lemma~\ref{lem:quotaaver}. Under $\P\otimes R$, independence permits both evaluations at $X_s$ and $X_S$ and gives
$\E R|P_\epsilon w_\rho(X_s)-P_\epsilon w_\rho(X_S)|^2
 \le o(1)+C R(|X_S-X_s|^2)/(Le)=o(1)$
since $R(|X_S-X_s|^2)\le d\epsilon$. The use of the derivative estimate after averaging is essential here. The free kernel alone varies at the scale of a private displacement. At $\alpha=1$ the replacement is immediate from the terminal density and $\mu_i^\rho\to\mu$. Consequently for each $0<\alpha\le1$,
$\E R|N^\rho_\alpha-\ind_{A_0}-\ind_A P_{\epsilon_\rho(\alpha)}w_\rho(X_S)/\mu|^2\to0$.
For a bounded Lipschitz function $\Phi_m$ of finitely many such coordinates, conditional integration against $\widetilde Q^{u,z}$ with the multiplier $\Xi(X)$ therefore reduces, up to $o_{L^2}(1)$, to an exit term $c_0R(\ind_{A_0}\Xi)\Phi_m(1,\ldots,1)$ and two integrals as in Lemma~\ref{lem:quotamulti} with tests $c_i\varphi_i(x)R^x(\Xi)$. Each test lies in $L^1(dx)$. For random quotas take the factors $c_i$ outside these integrals. They converge in probability to the limiting constants, and all remaining terms are bounded. This proves finite-dimensional convergence of the expectations in $L^2(\P)$, with the time $0$ adjoined deterministically. To pass to paths, take the grid $v_j=j/n$, $0\le j\le n$, and let $L_n b$ denote linear interpolation of a path $b$ along it. For a continuous martingale $N^\rho$ the maximum deviation from interpolation on each cell is at most twice the supremum of its increment from the left endpoint. Doob's inequality conditionally on the field implies
\begin{align*}
 \E\widetilde Q^{u,z}\!\left(\|N^\rho-L_nN^\rho\|_\infty^4\right)
 &\le 16(4/3)^4\sum_{j=1}^n
    \E\widetilde Q^{u,z}\!\left(|N^\rho_{v_j}-N^\rho_{v_{j-1}}|^4\right),\\
 \limsup_{\rho\downarrow0}
 \E\widetilde Q^{u,z}\!\left(\|N^\rho-L_nN^\rho\|_\infty^4\right)
 &\le C\sum_{j=1}^n \E_\beta|D^f_{v_j}-D^f_{v_{j-1}}|^4\le C'/n .
\end{align*}
The finite-dimensional test in the first inequality is bounded and Lipschitz on the common range. For $\Phi$ bounded Lipschitz on path space this proves the assertion by interpolation, first with $n$ constant and then $n\to\infty$. The limiting interpolants converge uniformly almost surely by continuity. The same inequalities give tightness of the integrated laws along every sequence $\rho\downarrow0$, by approximation with the compact sets of interpolants for each $n$ and a diagonal choice of grids. The private path marginals are tight by domination by $C R$. Approximation on compact sets by bounded Lipschitz functions now covers bounded continuous $\Phi$, using Jensen's inequality and boundedness to control the $L^2$ error on the tails. On compact products finite sums of functions of $X,\ind_A$ times functions of the interpolated likelihood approximate all continuous functions uniformly, with bounded extensions obtained by truncation. Equivalently, applying the finite-net criterion to restrictions of the unit bounded Lipschitz ball on these compact products and using Markov's inequality for the conditional masses of their complements yields weak convergence in probability of the joint laws. If the quotas can leave the rectangle, replace them there by $(u,z)$ on an event of probability tending to zero. Boundedness of the tested expectations removes that replacement. Finally $Q^{u,z}(\Xi\Phi(N^\rho))=\widetilde Q^{u,z}(\Xi N^\rho_1\Phi(N^\rho))$, and the continuous evaluation at $1$ is bounded on the common range. This gives the second assertion for the tilted law, whose limiting mass is one since $\E_\beta D^f_1=1$.
\end{proof}

\subsection{A time profile for the difference of optimal controls}

Let $a^{u,z}_\rho$ and $\widetilde a^{u,z}$ denote the logarithmic gradients of $H^\rho$ and $H^0$, respectively, on $t<S$, $x\in D$. They are the drifts of the two quota laws in the preceding proposition. Define the cumulative squared distance
$\mathcal A^\rho_\alpha=\int_0^{\theta\wedge s_\rho(\alpha)}|a^{u,z}_\rho(t,X_t)-\widetilde a^{u,z}(t,X_t)|^2\,dt$.
The integrand is the square of the difference between two controls evaluated on the same path. Subtracting two energy costs calculated on different paths would introduce a cross term with no such interpretation. We use the functions
$\mathfrak a_f(v,b)=\mathcal J(1-v,b)\partial_b F_{f,1-v}(b)/F_{f,1-v}(b)$ and
$\mathcal A^f_\alpha=\int_0^\alpha \mathfrak a_f(v,\Gamma^{a,1}(v))^2\,dv$.
Here $F_{f,1-v}$ contains the nonlinear response to the unrevealed scales. Evaluating $f$ directly at $\Gamma^{a,1}(v)$ would only give the terminal likelihood at $v=1$.

\begin{lemma}\label{lem:quotascale}
The function $\mathfrak a_f$ is continuous and bounded on $[0,1]\times\Re$. On the space of $\beta$,
$dD^f_\alpha=D^f_\alpha\mathfrak a_f(\alpha,\Gamma^{a,1}(\alpha))\,d\beta_\alpha$.
In the first regime of Theorem~\ref{thm:cusp}, as $\alpha\downarrow0$,
$\E_\beta\mathcal A^f_\alpha\sim\E_\beta[D^f_1\mathcal A^f_\alpha]\sim
 \alpha \mathcal J(1,a)^2 b_f^2/\mu^2$.
In the second regime these two means are both asymptotic to
$\alpha^2\mathcal J(1,0)^4 F_f''(0)^2/(2\mu^2)$.
\end{lemma}
\begin{proof}
For $0\le v\le1$ the map $b\mapsto F_{f,v}(b)$ is the unit horizon map corresponding to the coefficient $\sqrt v\,\sigma$. Indeed the decoupling function for that equation at horizon $r_0$ is $\sqrt v\,\mathcal J(vr_0,b)$, by the time change used in Lemma~\ref{lem:quotaaver}. At $v=0$ the map is $f$. Applying Lemma~\ref{lem:HFmass} with these coefficients gives
$\sup_{0\le v\le1}\{\|F_{f,v}'\|_\infty+\|F_{f,v}''\|_\infty+\operatorname{Lip}(F_{f,v}'')\}<\infty$.
The constants are uniform since all the coefficient norms decrease and the contraction constants have the same strict upper bounds. The functions $F_{f,v}$ are uniformly continuous in $v$ in the supremum norm by the scale Markov estimate. For $h>0$, the centered first difference approximates $F'_{f,v}$ uniformly to order $h$ by the bound on the second derivative, and the centered second difference divided by $h^2$ approximates $F''_{f,v}$ to order $h$ by its Lipschitz bound. Taking $h$ small and then $|v-v'|$ small proves joint continuity of both derivatives. The denominator of $\mathfrak a_f$ is bounded below by $w_{\min}$, and $\mathcal J$ is bounded and jointly continuous by its representation in terms of $\sigma$. For $0<s\le v$, let $\Delta=\Gamma^{b,v}(s)-b$. Then $\E_\beta\Delta=0$, $\E_\beta|\Delta|^p\le C_p s^{p/2}$ for $p\ge2$, and
$\E_\beta\Delta^2=\int_0^s\E_\beta\mathcal J(v-r_0,\Gamma^{b,v}(r_0))^2dr_0=s\mathcal J(v,b)^2+O(s^{3/2})$.
The remainder follows from the joint space Lipschitz and time $1/2$-H\"older bounds. Taylor expansion of the Markov identity gives
\begin{align*}
 F_{f,v}(b)-F_{f,v-s}(b)
 &=\E_\beta[F_{f,v-s}(b+\Delta)-F_{f,v-s}(b)]=\tfrac12 F''_{f,v-s}(b)\E_\beta\Delta^2+O(\E_\beta|\Delta|^3).
\end{align*}
Division by $s$ gives the left derivative $\mathcal J(v,b)^2 F''_{f,v}(b)/2$. The formula with $v+s$ in place of $v$ gives the same right derivative, with the appropriate one-sided limits at the endpoints. It\^o's formula on $F_{f,1-\alpha}(\Gamma^{a,1}(\alpha))/\mu$ cancels the two drift terms and yields the stochastic differential. The identities
\begin{align*}
 \E_\beta\mathcal A^f_\alpha
 &=\int_0^\alpha \E_\beta\,\mathfrak a_f(v,\Gamma^{a,1}(v))^2\,dv,\\
 \E_\beta[D^f_1\mathcal A^f_\alpha]
 &=\int_0^\alpha \E_\beta[D^f_v\mathfrak a_f(v,\Gamma^{a,1}(v))^2]\,dv
\end{align*}
follow by conditioning the terminal likelihood at time $v$. At $v=0$, both integrands equal $\mathcal J(1,a)^2 b_f^2/\mu^2$. This value is positive in the first regime and the claimed equivalence follows from bounded convergence. In the symmetric regime $a=0$ and $f,\sigma$ are even. The solution with initial value $-b$ driven by $-\beta$ is the negative of that from $b$ driven by $\beta$, with the reflected decoupling function $\mathcal J(v,-b)$. Uniqueness makes this function equal to $\mathcal J(v,b)$ since $\sigma$ is even. Hence $F_{f,v}'(0)=0$ for all $v$. For $Z_v=\Gamma^{0,1}(v)$ write
$\mathfrak a_f(v,Z_v)=Z_v L_v$,
$L_v=\mathcal J(1-v,Z_v)\int_0^1F''_{f,1-v}(r_0 Z_v)\,dr_0/F_{f,1-v}(Z_v)$.
The random factors $L_v$ are uniformly bounded and converge in every finite $L^p$ to $\mathcal J(1,0)F_f''(0)/\mu$. Moreover
$\E_\beta Z_v^2/v\to\mathcal J(1,0)^2$ by the variance computation and $\sup_{0<v\le1}\E_\beta Z_v^4/v^2<\infty$. Since $D^f_v\to1$ in $L^2$, Cauchy--Schwarz shows that either integrand divided by $v$ tends to $\mathcal J(1,0)^4 F_f''(0)^2/\mu^2$. Integration against $v\,dv$ gives the factor $1/2$ and completes the proof.
\end{proof}

The next result gives the entire trajectory of the integrated squared difference between the two drifts. Quadratic variation is not a continuous functional of a path in the uniform topology. We approximate the stochastic logarithm by sums at deterministic observation times and estimate the error uniformly after passing to the limit in the grid increments.

\begin{proposition}\label{prop:quotaend}
Under the conditions of Proposition~\ref{prop:quotapath} its two joint convergences hold with $\mathcal A^\rho$ adjoined, with the uniform topology and with limiting path $\ind_A\mathcal A^f$. They hold also for continuous tests of polynomial growth in the supremum norm of this additional coordinate and bounded in the others. Uniformly for $0\le\alpha\le1$, in probability,
\begin{align*}
 \widetilde Q^{u,z}(\mathcal A^\rho_\alpha)
 &\longrightarrow u\E_\beta\mathcal A^f_\alpha=-2u\E_\beta\log D^f_\alpha,\\
 Q^{u,z}(\mathcal A^\rho_\alpha)
 &\longrightarrow u\E_\beta[D^f_1\mathcal A^f_\alpha]
 =2u\E_\beta[D^f_\alpha\log D^f_\alpha].
\end{align*}
At random prelimit quotas the same statements use the corresponding drifts and laws on the left. On survival, the limiting law of the cumulative squared drift difference is independent of the quota and of the chosen region.
\end{proposition}
\begin{proof}
	Conditionally on the public field, write $\widetilde Q=\widetilde Q^{u,z}$, $Q=Q^{u,z}$, $\theta=S\wedge\tau$ and $\Delta a_t=a_\rho^{u,z}(t,X_t)-\widetilde a^{u,z}(t,X_t)$. Under $\widetilde Q$, the stopped coordinate admits the representation $X_t=\widetilde B_{t\wedge\theta}+\int_0^{t\wedge\theta}\widetilde a^{u,z}(s,X_s)\,ds$, where $\widetilde B$ is a standard $d$-dimensional Wiener process. For $\kappa\in\{\rho,0\}$, $H^\kappa>0$, $(\partial_t+\tfrac12\Delta)H^\kappa=0$ on $[0,S)\times D$, $H^\kappa(t,x)=c_0$ on $[0,S)\times\partial D$ and $(\partial_t+\tfrac12\Delta)\log H^\kappa=-\tfrac12|\nabla\log H^\kappa|^2$. Since $\nabla\log H^\rho=a_\rho^{u,z}$ and $\nabla\log H^0=\widetilde a^{u,z}$, It\^o's formula for $\log(H^\rho/H^0)(t,X_t)$ on compact interior cylinders gives the martingale coefficient $\Delta a_t$ and the drift $\widetilde a^{u,z}(t,X_t)\cdot\Delta a_t-\tfrac12\{|a_\rho^{u,z}(t,X_t)|^2-|\widetilde a^{u,z}(t,X_t)|^2\}=-\tfrac12|\Delta a_t|^2$. For $s_\rho(\alpha)=S(1-\rho^\alpha)/(1-\rho)$, $\alpha\in[0,1]$, the identities $s_\rho(0)=0$, $s_\rho(1)=S$, $N^\rho_0=1$ and $N^\rho_\alpha=H^\rho(s_\rho(\alpha),X_{s_\rho(\alpha)})/H^0(s_\rho(\alpha),X_{s_\rho(\alpha)})$ before exit yield
	\begin{align*}
		\log N^\rho_\alpha
		&=\int_0^{s_\rho(\alpha)\wedge\theta}
		\Delta a_t\cdot d\widetilde B_t-\tfrac12\mathcal A^\rho_\alpha,\\
		\mathcal A^\rho_\alpha
		&=\int_0^\alpha(N^\rho_v)^{-2}\,d\langle N^\rho\rangle_v
		=2\int_0^\alpha(N^\rho_v)^{-1}\,dN^\rho_v-2\log N^\rho_\alpha .
	\end{align*}
	Indeed, $d\langle N^\rho\rangle_\alpha=(N^\rho_\alpha)^2\,d\mathcal A^\rho_\alpha$ and $d\log N^\rho_\alpha=(N^\rho_\alpha)^{-1}dN^\rho_\alpha-\tfrac12(N^\rho_\alpha)^{-2}d\langle N^\rho\rangle_\alpha$. For $j$ sufficiently large, let $\theta_j=(S-j^{-1})\wedge\inf\{t\ge0:\dist(X_t,\partial D)\le j^{-1}\}$, so $\theta_j\uparrow\theta$ almost surely. Since $N^\rho_1=\ind_{A_0}+\sum_{i=\pm1}\ind_{A_i}w_\rho(X_S)/\mu_i^\rho$, $w_{\min}\le\mu_i^\rho\le w_{\max}$ and $N^\rho_\alpha=\widetilde Q[N^\rho_1\mid\mathcal H_{s_\rho(\alpha)}]$, we have $0<l=w_{\min}/w_{\max}\le N^\rho_\alpha\le l^{-1}$ uniformly over $\alpha\in[0,1]$, $\rho$, the public field and $(u,z)\in(0,1)\times(-1,1)$. The Burkholder--Davis--Gundy inequalities imply, for every $p\ge1$, $\widetilde Q[\langle N^\rho\rangle_1^p]\le C_p\widetilde Q[\sup_{0\le v\le1}|N^\rho_v-1|^{2p}]\le C_p(l^{-1}-1)^{2p}=C_{p,l}$. Consequently, $\mathcal A^\rho_1\le l^{-2}\langle N^\rho\rangle_1$ and $\widetilde Q[\|\mathcal A^\rho\|_\infty^p]=\widetilde Q[(\mathcal A^\rho_1)^p]\le l^{-2p}C_{p,l}$. The stochastic isometry, monotone convergence of the stopped brackets and continuity of $N^\rho$ extend both identities to $\theta$ as $j\to\infty$. Moreover, $dQ/d\widetilde Q=N^\rho_1\le l^{-1}$ yields $Q[\|\mathcal A^\rho\|_\infty^p]=\widetilde Q[N^\rho_1\|\mathcal A^\rho\|_\infty^p]\le l^{-2p-1}C_{p,l}$, uniformly even as $\min\{1-u,u(1+z)/2,u(1-z)/2\}\downarrow0$. For $n\in\mathbb N$, let $\mathcal C_l=\{b\in C([0,1],\mathbb R):b(0)=1,\ l\le b(v)\le l^{-1},\ 0\le v\le1\}$ and define the continuous map $\mathcal I_n:\mathcal C_l\to C([0,1],\mathbb R)$ by $(\mathcal I_n b)(\alpha)=2\sum_{j=0}^{n-1}[b(((j+1)/n)\wedge\alpha)-b((j/n)\wedge\alpha)]/b(j/n)-2\log b(\alpha)$. For $\alpha\le j/n$, the corresponding summand vanishes. Since $|x^{-1}-y^{-1}|\le l^{-2}|x-y|$ and $|\log x-\log y|\le l^{-1}|x-y|$ for $x,y\in[l,l^{-1}]$, $\|\mathcal I_nb-\mathcal I_n\widetilde b\|_\infty\le C_{n,l}\|b-\widetilde b\|_\infty$ for $b,\widetilde b\in\mathcal C_l$. Writing $v_n=\lfloor nv\rfloor/n$ for $0\le v<1$, the stochastic step approximation gives $\mathcal A^\rho_\alpha-(\mathcal I_nN^\rho)(\alpha)=2\int_0^\alpha[(N^\rho_v)^{-1}-(N^\rho_{v_n})^{-1}]\,dN^\rho_v$. Doob's maximal inequality, the stochastic isometry and Cauchy--Schwarz yield
	\begin{align*}
		\widetilde Q\!\left[\|\mathcal A^\rho-\mathcal I_nN^\rho\|_\infty^2\right]
		&\le16l^{-4}\widetilde Q\!\left[
		\int_0^1|N^\rho_v-N^\rho_{v_n}|^2\,d\langle N^\rho\rangle_v\right]\\
		&\le16l^{-4}
		\left(\widetilde Q\!\left[\langle N^\rho\rangle_1^2\right]\right)^{1/2}
		\left(\widetilde Q\!\left[\sup_{0\le v<1}
		|N^\rho_v-N^\rho_{v_n}|^4\right]\right)^{1/2}\\
		&\le C_l\left(\sum_{j=0}^{n-1}
		\widetilde Q\!\left[|N^\rho_{(j+1)/n}-N^\rho_{j/n}|^4\right]\right)^{1/2}.
	\end{align*}
	The last inequality follows from $\widetilde Q[\sup_{j/n\le v\le(j+1)/n}|N^\rho_v-N^\rho_{j/n}|^4]\le(4/3)^4\widetilde Q[|N^\rho_{(j+1)/n}-N^\rho_{j/n}|^4]$. Taking expectations with respect to $\P$, Jensen's inequality and the finite-dimensional convergence in Proposition~\ref{prop:quotapath} give $\limsup_{\rho\downarrow0}\E\widetilde Q[\|\mathcal A^\rho-\mathcal I_nN^\rho\|_\infty^2]\le C_l\{u\sum_{j=0}^{n-1}\E_\beta|D^f_{(j+1)/n}-D^f_{j/n}|^4\}^{1/2}\le Cn^{-1/2}$, since $\E_\beta|D^f_t-D^f_s|^4\le C|t-s|^2$ for $0\le s\le t\le1$. Under $\widetilde Q\otimes\P_\beta$, consider the filtration $\mathcal G_\alpha=\sigma(X_t:0\le t\le S)\vee\sigma(\beta_v:0\le v\le\alpha)$ and write $\mathcal N_\alpha=\ind_{A_0}+\ind_A D^f_\alpha$, $\mathfrak a_v=\mathfrak a_f(v,\Gamma^{a,1}(v))$. Independence of $X$ and $\beta$ and Lemma~\ref{lem:quotascale} imply $\E_\beta D^f_\alpha=1$, $l\le\mathcal N_\alpha\le l^{-1}$, $d\mathcal N_\alpha=\ind_A D^f_\alpha\mathfrak a_\alpha\,d\beta_\alpha$ and $d\langle\mathcal N\rangle_\alpha=\ind_A(D^f_\alpha)^2\mathfrak a_\alpha^2\,d\alpha$. Consequently, $\int_0^\alpha\mathcal N_v^{-2}\,d\langle\mathcal N\rangle_v=\ind_A\int_0^\alpha\mathfrak a_v^2\,dv=\ind_A\mathcal A^f_\alpha$. Applying the preceding approximation estimate to $\mathcal N$ gives $(\widetilde Q\otimes\P_\beta)[\|\mathcal I_n\mathcal N-\ind_A\mathcal A^f\|_\infty^2]\le Cn^{-1/2}\to0$. Let $\mathscr Y_\rho=(X,\ind_A,N^\rho,\mathcal A^\rho)$, $\mathscr Y_{\rho,n}=(X,\ind_A,N^\rho,\mathcal I_nN^\rho)$, $\mathscr Y=(X,\ind_A,\mathcal N,\ind_A\mathcal A^f)$ and $\mathscr Y_n=(X,\ind_A,\mathcal N,\mathcal I_n\mathcal N)$. For every bounded Lipschitz functional $\Phi$ on the corresponding product space, the triangle inequality gives
	\begin{align*}
		&\left|\widetilde Q[\Phi(\mathscr Y_\rho)]
		-(\widetilde Q\otimes\P_\beta)[\Phi(\mathscr Y)]\right|\le\operatorname{Lip}(\Phi)
		\left(\widetilde Q[\|\mathcal A^\rho-\mathcal I_nN^\rho\|_\infty^2]\right)^{1/2}\\
		&\phantom{\le}+
		\left|\widetilde Q[\Phi(\mathscr Y_{\rho,n})]
		-(\widetilde Q\otimes\P_\beta)[\Phi(\mathscr Y_n)]\right|+\operatorname{Lip}(\Phi)
		\left((\widetilde Q\otimes\P_\beta)
		[\|\mathcal I_n\mathcal N-\ind_A\mathcal A^f\|_\infty^2]\right)^{1/2}.
	\end{align*}
	For each $n\ge1$, continuity of $b\mapsto(b,\mathcal I_nb)$ and Proposition~\ref{prop:quotapath} imply convergence of the middle term to zero in probability. For every $\epsilon>0$, Markov's inequality gives $\limsup_{\rho\downarrow0}\P(\widetilde Q[\|\mathcal A^\rho-\mathcal I_nN^\rho\|_\infty^2]>\epsilon^2)\le C/(\epsilon^2\sqrt n)$. Taking $\rho\downarrow0$ followed by $n\to\infty$ proves the joint conditional convergence under $\widetilde Q$ in the uniform topology. Since $Q[\Phi(\mathscr Y_\rho)]=\widetilde Q[N^\rho_1\Phi(\mathscr Y_\rho)]$ and $b\mapsto b(1)$ is continuous and bounded on $\mathcal C_l$, the corresponding limit under $Q$ equals $(\widetilde Q\otimes\P_\beta)[\mathcal N_1\Phi(\mathscr Y)]$, with $(\widetilde Q\otimes\P_\beta)[\mathcal N_1]=1$. For a continuous functional satisfying $|\Phi(x,i,b,a)|\le C(1+\|a\|_\infty^k)$, $k\ge0$, let $\chi_K\in C([0,\infty),[0,1])$ satisfy $\chi_K=1$ on $[0,K]$ and $\chi_K=0$ on $[2K,\infty)$, and define $\Phi_K(x,i,b,a)=\Phi(x,i,b,a)\chi_K(\|a\|_\infty)$. For $p>k$ and $K\ge1$, $\sup_\rho\max_{\mathbb Q\in\{\widetilde Q,Q\}}\mathbb Q[|\Phi(\mathscr Y_\rho)-\Phi_K(\mathscr Y_\rho)|]\le C_{p,k,l}K^{k-p}\to0$, while $\|\mathcal A^f\|_\infty\le\|\mathfrak a_f\|_\infty^2$ gives the corresponding limiting estimate. The same approximation with $p>2k$, together with Jensen's inequality, extends the $L^2(\P)$ convergence of tested expectations in Proposition~\ref{prop:quotapath} to bounded Borel path functionals multiplied by continuous tests of the enlarged coordinates with the prescribed polynomial growth. For public-field-measurable quotas $(u_\rho,z_\rho)\xrightarrow{\P}(u,z)\in(0,1)\times(-1,1)$, the uniform moment bounds and the finite-dimensional convergence of Proposition~\ref{prop:quotapath} give the identical conclusions with $(\widetilde Q^{u_\rho,z_\rho},Q^{u_\rho,z_\rho})$ in the prelimit. For $\alpha\in[0,1]$, define $F_\rho^0(\alpha)=\widetilde Q[\mathcal A^\rho_\alpha]$, $F_\rho^1(\alpha)=Q[\mathcal A^\rho_\alpha]$, $F^0(\alpha)=u\E_\beta\mathcal A^f_\alpha$ and $F^1(\alpha)=u\E_\beta[D^f_1\mathcal A^f_\alpha]$. Continuity of the evaluation map $a\mapsto a(\alpha)$ gives $F_\rho^i(\alpha)\xrightarrow{\P}F^i(\alpha)$, $i\in\{0,1\}$. Since $0\le F^i(t)-F^i(s)\le u\|\mathfrak a_f\|_\infty^2(t-s)$ for $0\le s\le t\le1$, every $\eta>0$ admits a partition $0=\alpha_0<\cdots<\alpha_m=1$ satisfying $\max_{i,j}|F^i(\alpha_{j+1})-F^i(\alpha_j)|\le\eta$. Monotonicity of $F_\rho^i$ and $F^i$ yields $\max_{i=0,1}\|F_\rho^i-F^i\|_\infty\le\max_{i=0,1}\max_{0\le j\le m}|F_\rho^i(\alpha_j)-F^i(\alpha_j)|+\eta$, establishing uniform convergence in probability as $\rho\downarrow0$ and $\eta\downarrow0$. Finally, $D^f_0=1$ and $dD^f_v=D^f_v\mathfrak a_v\,d\beta_v$ imply, by It\^o's formula,
	\begin{align*}
		\log D^f_\alpha
		&=\int_0^\alpha\mathfrak a_v\,d\beta_v
		-\frac12\int_0^\alpha\mathfrak a_v^2\,dv,\\
		D^f_\alpha\log D^f_\alpha
		&=\int_0^\alpha D^f_v(1+\log D^f_v)\mathfrak a_v\,d\beta_v
		+\frac12\int_0^\alpha D^f_v\mathfrak a_v^2\,dv .
	\end{align*}
	Since $l\le D^f_v\le l^{-1}$ and $\sup_{0\le v\le1}|\mathfrak a_v|\le\|\mathfrak a_f\|_\infty<\infty$, both stochastic integrals are square-integrable martingales of mean zero. Writing $\mathcal F_v^\beta=\sigma(\beta_s:0\le s\le v)$, the martingale identity $\E_\beta[D^f_1\mid\mathcal F_v^\beta]=D^f_v$ and Tonelli's theorem yield $\E_\beta\mathcal A^f_\alpha=-2\E_\beta\log D^f_\alpha$ and $\E_\beta[D^f_1\mathcal A^f_\alpha]=\int_0^\alpha\E_\beta[D^f_1\mathfrak a_v^2]\,dv=\int_0^\alpha\E_\beta[D^f_v\mathfrak a_v^2]\,dv=2\E_\beta[D^f_\alpha\log D^f_\alpha]$. Under the limiting tilted law $d\mathbb Q_\infty=\mathcal N_1\,d(\widetilde Q\otimes\P_\beta)$, for every bounded Borel functional $\Psi$ on $C([0,1],\mathbb R)$ and $i\in\{+1,-1\}$, $\mathbb Q_\infty[\Psi(\ind_A\mathcal A^f)\mid A_i]=\E_\beta[D^f_1\Psi(\mathcal A^f)]$, while $\mathbb Q_\infty[\Psi(\ind_A\mathcal A^f)\mid A_0]=\Psi(0)$. Under $\widetilde Q\otimes\P_\beta$, the corresponding conditional expectation on $A_i$ equals $\E_\beta[\Psi(\mathcal A^f)]$. Both conditional distributions on survival are independent of $(u,z)$ and of the regional index $i$, completing the proof.
\end{proof}

\begin{corollary}
For the maximizing root in Theorem~\ref{thm:cusp}, take $u_\rho=p(m^\star)$ and $z_\rho=m^\star$. Then $Q^{u_\rho,z_\rho}=Q_{m^\star}$, $u_\rho\to p_*$ and $z_\rho\to0$ in probability. Under $Q_{m^\star}$, the mean of the integrated squared drift difference relative to the constant-weight law at the same quotas, up to private time $s_\rho(\alpha)$, converges in probability to $2p_*\E_\beta[D^f_\alpha\log D^f_\alpha]$. At $\alpha=1$ the limit equals
$2p_*\{F_{f\log f}(a)/F_f(a)-\log F_f(a)\}$.
Its initial growth in $\alpha$ is linear for the first fluctuation and quadratic for the symmetric second fluctuation, with the respective constants of Lemma~\ref{lem:quotascale} multiplied by $p_*$.
\end{corollary}

\section{Finite populations and conditional fluctuations}

\subsection{Sampling a population of stopped paths}

Two uses of an equilibrium law lead to distinct sampling questions. A common decision maker can pay relative entropy for a joint change of path measure and receive the potential evaluated at the empirical measure. A collection of firms can also change their own laws independently, with each facing the conditional empirical distribution of its rivals. In the former problem the number of active firms enters the denominator of the potential. In the latter problem the event that every rival has left the market affects the best response. We first treat the joint problem and return to individual deviations at the end of the section. Write $F_i=f(U_T^\rho(X_S^i))$ on $A_i$, $F_i=1$ off $A_i$, and $\mathcal G_N=\sum_{i=1}^N\log F_i+\lambda M+JKm_N^2/2$. For a change of law $P$ of the $N$ stopped paths let
$\mathcal L_N(P)=P(\mathcal G_N)-H(P\mid R^{\otimes N})$. The convention at $K=0$ makes $\mathcal G_N$ bounded in absolute value by $N(\|\log f\|_\infty+|\lambda|+J/2)$. All laws of the firms in this section are conditional on the public noise. We use $\Pi_N(B)$ for the conditional probability of $B$, $\Pi_N(\xi)$ for a conditional expectation and $\Pi_N^{[j]}$ for the first $j$ marginals taken jointly. In an expectation $Q_z^{\otimes N}$ the symbol $z$ is allowed to range over $\Re$ by the same expression $dQ_z/dR=e^{G_z}/Z(z)$ as on $[-1,1]$. We write $\mu(z)=\tanh(y+Jz)$ and use the same continuation for $p(z)$.

\begin{proposition}\label{prop:Erep}
The law $\Pi_N$ uniquely maximizes $\mathcal L_N$ and the maximal value equals $\log\mathcal C_N$. For $J>0$ there is an extension $\widehat\Pi_N$ supporting a real random variable $Z_N$ whose conditional law given the paths is $\mathcal N(m_N,(JK)^{-1})$ on $\{K>0\}$ and the mass at zero on $\{K=0\}$. For every bounded Borel function $B$ of the paths and of a real argument, 
\begin{align*}
\mathcal C_N\widehat\Pi_N(B)
&=q^N R(\cdot\mid A^c)^{\otimes N}(B(\cdot,0))+\sqrt{J/(2\pi)}\int_{\Re}Z(z)^N Q_z^{\otimes N}\big(\sqrt K\,B(\cdot,z)\big)\,dz .
\end{align*}
For $z$ in any bounded interval, $|y|\le C$, $1/2\le J\le2$, the law of all paths given $Z_N=z$, $K>0$ differs from $Q_z^{\otimes N}$ by $O(N^{-1/2})$ in total variation uniformly in the environment. For $j=o(N)$, conditional on $Z_N=z$ and $K>0$ the first $j$ paths have total variation error $O(\sqrt j/N)$ relative to $Q_z^{\otimes j}$. Given $K$ and $M$, path sampling within the three classes $A^c$, $A\cap\{g=1\}$, $A\cap\{g=-1\}$ is independent after a uniform assignment of the class labels with the given counts.
\end{proposition}

\begin{proof}
For $P\ll R^{\otimes N}$ with $H(P\mid R^{\otimes N})<\infty$, the relation $\log(dP/d\Pi_N)=\log(dP/dR^{\otimes N})-\mathcal G_N+\log\mathcal C_N$, $P$-almost surely, gives $\mathcal L_N(P)=\log\mathcal C_N-H(P\mid\Pi_N)$. The equality case $H(P\mid\Pi_N)=0$ is $P=\Pi_N$, and $\mathcal L_N(P)=-\infty$ outside this class of finite entropy laws. For integers $k\ge1$, $|m|\le k$ the equality $-Jk(z-m/k)^2/2=-Jkz^2/2+Jzm-Jm^2/(2k)$ gives
$\exp\{Jm^2/(2k)\}=\sqrt{Jk/(2\pi)}\int_{\Re}\exp\{Jzm-Jkz^2/2\}\,dz$.
Multiplication by $(\prod_i F_i)e^{\lambda M}$ on $\{K=k,M=m\}$ changes the integrand into $\prod_i e^{G_z(X^i)}$. Integration with $R^{\otimes N}$ and summation over $m=-k,-k+2,\ldots,k$ and $1\le k\le N$ yield the continuous part of the asserted identity, first for $B\ge0$ by Tonelli and then by $|\widehat\Pi_N(B)|\le\|B\|_\infty$. On $\{K=0\}$, $e^{\mathcal G_N}=1$, giving the mass $q^N/\mathcal C_N$. For $e\in\{-1,1\}$, $Q_z(A,g=e)=B_e\exp\{e(\lambda+Jz)-Jz^2/2\}/Z(z)=p(z)(1+e\mu(z))/2$, with $B_1=B_+$, $B_{-1}=B_-$. Hence the class laws are
$R_0^\rho=R(\cdot\mid A^c)$ and $R_e^\rho(dX)=\ind_{\{A,g=e\}}f(U_T^\rho(X_S))R(dX)/B_e$, independent of $z$. Here and below $\{A,g=e\}$ denotes $A\cap\{g=e\}$. The conditional numbers are $n_0=N-k$, $n_1=(k+m)/2$, $n_{-1}=(k-m)/2$, and each of $N!/(n_0!n_1!n_{-1}!)$ allocations has the same weight, including after integration in $z$. With $B_{N,p}$ a binomial variable of parameters $(N,p)$, define $D_N(p)=\E\sqrt{B_{N,p}/N}$, the expectation here taken just over this binomial law. The marginal on $K>0$ has density $\mathcal C_N^{-1}\sqrt{JN/(2\pi)}\,Z(z)^N D_N(p(z))$ in $z$, and the conditional path density relative to $Q_z^{\otimes N}$ is $\sqrt{K/N}/D_N(p(z))$. For $0<p\le1$, $|\sqrt u-\sqrt p|\le|u-p|/\sqrt p$ gives
$\E|\sqrt{B_{N,p}/N}-\sqrt p|^2\le(1-p)/N$ and
$0\le\sqrt p-D_N(p)=\E|\sqrt{B_{N,p}/N}-\sqrt p|^2/(2\sqrt p)\le(1-p)/(2N\sqrt p)$.
On $|z|\le C'$, $\inf p(z)\ge b_{\min}e^{-(C')^2}/(q+b_{\min}e^{-(C')^2})>0$ for $b_{\min}=(1-q)\inf f$, by the symmetry of $R$ and the two lower bounds on $B_\pm$. The $L^2(Q_z^{\otimes N})$ error of the density from $1$ is bounded by $\sqrt{(1-p(z))/N}/D_N(p(z))$, and the total variation error by half this quantity. Finally, for any bounded test $\Psi$ of the class indicators $I_i=\ind_{A_i}$, the same conditional density gives
$\widehat\Pi_N(\Psi(I)\mid Z_N=z,K>0)=\sum_{k=1}^N\sqrt{k/N}\,\P(B_{N,p(z)}=k)\,\overline\Psi_k/D_N(p(z))$, where $\overline\Psi_k$ averages uniformly over vectors with sum $k$. For a block of $j\le N/2$ paths write $k'=\sum_{i\le j}I_i$, $p=p(z)$, $\vartheta(l)=\E\sqrt{(l+B_{N-j,p})/N}$ for $0\le l\le j$. Integration over the final $N-j$ paths gives the conditional block density $\vartheta(k')/D_N(p)$ relative to $Q_z^{\otimes j}$. On $B_{N-j,p}\ge (N-j)p/2$, the identity $\sqrt u-\sqrt v=(u-v)/(\sqrt u+\sqrt v)$ yields $|\sqrt{(l+1+B_{N-j,p})/N}-\sqrt{(l+B_{N-j,p})/N}|\le C/N$ for $0\le l<j$. On the complement the bound $N^{-1/2}$ suffices, since the exponential moment $\E e^{-sB_{N-j,p}}=(1-p+pe^{-s})^{N-j}$ at $s=\log 2$ gives $\P(B_{N-j,p}<(N-j)p/2)\le e^{-(1-\log 2)(N-j)p/2}$. Hence $|\vartheta(l+1)-\vartheta(l)|\le C'/N$. For two independent copies $K'_1,K'_2$ of $B_{j,p}$,
$\E(\vartheta(K'_1)-D_N(p))^2=\E(\vartheta(K'_1)-\vartheta(K'_2))^2/2\le (C'/N)^2 jp(1-p)$,
using $\E\vartheta(K'_1)=D_N(p)$. Division by $D_N(p)^2$ and Cauchy--Schwarz prove the asserted bound even in $L^2$ for the density difference. In fact $\log u\le u-1$ also gives entropy at most $Cj/N^2$ for the conditional block relative to $Q_z^{\otimes j}$. The bounds are uniform in $|z|\le C'$ by the lower bound on $p(z)$, and the disintegration of the marks above is valid for every $1\le k\le N$ and every admissible $m$. The same computation gives the conditional generating function
$\widehat\Pi_N(v^K\mid Z_N=z,K>0)=(1-p+pv)^N D_N(pv/(1-p+pv))/D_N(p)$ for $v>0$, by replacing $p^k(1-p)^{N-k}v^k$ by its normalized binomial counterpart. This identity also recovers the conditional count law without reference to the signs. At $K=0$ the density of $Z_N$ drops out, and the atom in the statement completes the probability kernel.
\end{proof}

\begin{remark}
The denominator $K$ in $M^2/K$ produces the factor $\sqrt K$ under the auxiliary integral. The difference between $D_N(p)$ and $\sqrt p$ has order $N^{-1}$ on a compact subset of $(0,1)$, yet the factor $\sqrt p$ contributes to the asymptotic constant of the partition function. The convention at $K=0$ requires separate attention since $Z(z)\to q$ as $|z|\to\infty$ and the integral of $Z(z)^N$ alone is infinite.
\end{remark}

\subsection{The random potential on the fluctuation scale}

We develop estimates along deterministic sequences with $b_\rho\to2B_*$, $h_\rho=y/r\to h_0\in\Re$ and $N\to\infty$. The case $N\delta^4\to\infty$ will use $h_0\ne0$. This choice of sequences avoids a uniform lower bound on the distance of the public signal to a tie. Define
$t(z)=\log\cosh(y+Jz)-Jz^2/2$,
$\Lambda_p(s)=\log(1-p+pe^s)$,
$\psi(z)=\log[Z(z)/(q+b_\rho)]=\Lambda_{p_\rho}(t(z))$.
Then $p(z)=\Lambda_{p_\rho}'(t(z))=1-(1-p_\rho)e^{-\psi(z)}$. Use the quantities $a_N,d_N,u_N$ of Theorem~\ref{thm:ensemble}, and define
$\psi_N^0=0$ if $\gamma<\infty$, $\psi_N^0=\psi(m^\star)$ if $\gamma=\infty$. In both cases $u_N=1-(1-p_\rho)e^{-\psi_N^0}$. Write $z_N(x)=a_N+x/d_N$,
$D_N^0(x)=N[\psi(z_N(x))-\psi_N^0]$.
The superscript in $D_N^0$ distinguishes a logarithm from the binomial expectation $D_N$.

\begin{lemma}\label{lem:Equartic}
Let $N\delta^4\to\gamma<\infty$. Then $D_N^0(x)\to p_*V_{c\sqrt\gamma,\gamma^{3/4}h_0}(x)$ uniformly on bounded sets. For constants $\eta,b,C>0$ along the sequence, 
$-C(1+x^4)\le D_N^0(x)\le C-bx^4$ for $|z_N(x)|\le\eta$,
$\sup_{|z|\ge\eta}[\psi(z)-\psi_N^0]\le-b$ and
$D_N(p(z))\le Ce^{-bz^2}$ for $z\in\Re$.
The bound $\sqrt N|p(z_N(x))-u_N|\le C(1+x^4)/\sqrt N$ holds on $|z_N(x)|\le\eta$. For $s_N=N^{1/4}\delta$, $a=c s_N^2$, $b'=h_\rho s_N^3$, let
$W_N(x)=(b'+ax)^2/2-x^3(b'+ax)/3+x^6/45$. For each $l\ge0$, in $L^1((1+|x|^l)\,dx)$,
$
 e^{D_N^0(x)}D_N(p(z_N(x)))
 =\sqrt{p_\rho}\,e^{p_\rho V_{a,b'}(x)}
   \big(1+N^{-1/2}p_\rho W_N(x)\big)+O_l(N^{-1}).
$
\end{lemma}

\begin{proof}
Write $s_N=N^{1/4}\delta$, $h_N=h_\rho$, $v_N=N^{-3/4}h_Ns_N^3$ and $j_N=cN^{-1/2}s_N^2$. Then $y=v_N$, $J=1+j_N$, $z_N(x)=N^{-1/4}x$, $|s_N|+|h_N|\le C_0$ for all sufficiently large $N$. Taylor expansion of $\log\cosh v$ at $v=0$ gives
$\log\cosh v=v^2/2-v^4/12+\mathfrak r(v)$ with $|\partial_v^i\mathfrak r(v)|\le C|v|^{6-i}$ for $0\le i\le4$, $|v|\le1$. For $|z|\le\eta\le1/4$, $|v_N|+J\eta\le1$ eventually and
$t(z)=v_N^2/2+Jv_Nz+Jj_Nz^2/2-(Jz+v_N)^4/12+\mathfrak r(Jz+v_N)$.
On $|x|\le A$ this gives $Nt(z_N(x))=h_Ns_N^3x+cs_N^2x^2/2-x^4/12+O_A(N^{-1/2})$, since $Nv_N^2\le C N^{-1/2}$, $N|j_N|^2|z_N(x)|^2\le C_A N^{-1/2}$ and $N|Jz_N(x)+v_N|^6\le C_A N^{-1/2}$. For each $p\in[0,1]$, $\Lambda_p(0)=0$, $\Lambda_p'(0)=p$, $0\le\Lambda_p''(s)=\Lambda_p'(s)(1-\Lambda_p'(s))\le1/4$. Consequently $|N\Lambda_{p_\rho}(t)-Np_\rho t|\le Nt^2/8$, which is $O_A(N^{-1})$ at these arguments. For larger $x$, use $|v_N+Jz|^4\ge J^4|z|^4/8-|v_N|^4$, $|\mathfrak r(v_N+Jz)|\le C(|v_N|^6+|z|^6)$ and $J\ge1/2$. By decreasing $\eta$ so that the sixth degree term is at most half the resulting negative quartic in absolute value, we obtain
$N t(z_N(x))\le C_1(1+|x|+x^2)-b_1x^4\le C_2-b_2x^4$ and $N|t(z_N(x))|\le C_3(1+x^4)$ on the full interval. For $|t|\le1$, $p_\rho\in[p_{\min},p_{\max}]\subset(0,1)$, $\Lambda_{p_\rho}'(t)$ is bounded above by $1$ and below by $p_{\min}e^{-1}/(1+e)$. Integration of this derivative on the two sides of zero proves the two quartic bounds for $D_N^0$, and $|\Lambda_{p_\rho}'(t)-p_\rho|\le|t|/4$ yields the probability estimate. For $|z|\ge\eta$ on any compact interval, $t(z)\to\log\cosh z-z^2/2$ uniformly. The limit is strictly negative there by $\tanh z<z$ for $z>0$ and evenness. For $|z|$ sufficiently large, $t(z)\le |y|+J|z|-Jz^2/2\le-z^2/8$ uniformly. These estimates give $\sup_{|z|\ge\eta}\psi(z)\le-b$ for some $b>0$ and, from $D_N(p(z))\le\sqrt{p(z)}\le\sqrt{b_\rho/q}\exp\{t(z)/2\}$, the integrable bound with $b$ decreased if needed. To evaluate the first correction write $u=N^{-1/4}x+N^{-3/4}(b'+ax)$, so $u=y+Jz_N(x)$ and $NJz_N(x)^2/2=\sqrt N x^2/2+ax^2/2$. With $|x|\le N^{1/32}$ the terms of $N(u^2/2-u^4/12+u^6/45)$ of orders $\sqrt N,1,N^{-1/2}$ yield $\sqrt N x^2/2+ax^2/2+V_{a,b'}(x)+N^{-1/2}W_N(x)$. The contribution from the remaining monomials and the error $O(N|u|^8)$ is bounded by $C(1+|x|^8)/N$. On this range $Nt^2\le C(1+|x|^8)/N$, giving
$D_N^0(x)-p_\rho V_{a,b'}(x)=N^{-1/2}p_\rho W_N(x)+O((1+|x|^8)/N)$,
with the full difference of magnitude $O(N^{-1/2+6/32})$. The inequality $|e^u-1-u|\le u^2e^{|u|}/2$ bounds the exponential remainder by $C(1+|x|^{16})/N$ relative to $e^{p_\rho V_{a,b'}(x)}$. The binomial estimate above and $|p(z_N(x))-p_\rho|\le C(1+x^4)/N$ imply $|D_N(p(z_N(x)))-\sqrt{p_\rho}|\le C(1+x^4)/N$ here. Integration against $(1+|x|^l)e^{C-bx^4}$ costs $O_l(N^{-1})$. On $|x|>N^{1/32}$, $|z_N(x)|\le\eta$, the two quartic bounds for the exact and comparison weights yield $O_l(e^{-b_3N^{1/8}/2})$ for some positive constant in the exponent. On $|z_N(x)|>\eta$ the exact integral is at most $C_lN^{(l+1)/4}e^{-bN}\int_{\Re}(1+|z|^l)e^{-b z^2}dz$, which gives the stated weighted error. For later comparison of the count with its center, one can estimate its displacement at the same time. With $a=c s_N^2$ and $b'=h_\rho s_N^3$ as above,
\begin{align*}
 N[p(z_N(x))-p_\rho]
 &=N\{\Lambda'_{p_\rho}(t(z_N(x)))-\Lambda'_{p_\rho}(0)\}=p_\rho(1-p_\rho)V_{a,b'}(x)
   +O((1+|x|^8)/\sqrt N)
\end{align*}
on $|x|\le N^{1/32}$, by $\sup|\Lambda^{(3)}_{p_\rho}|\le1/4$ and the expansion of $Nt$. On $N^{1/32}<|x|\le\eta N^{1/4}$, both the left hand side and the leading term are bounded by $C(1+|x|^4)$. Outside the latter interval the left hand side is at most $N$ in absolute value. With the preceding estimates, this gives an error of order $N^{-1/2}$ after multiplication by $e^{D_N^0(x)}D_N(p(z_N(x)))$ and integration against any polynomial weight. This refinement identifies the effect of the random auxiliary variable on the count to one order beyond the $\sqrt N$ scale.
\end{proof}

\begin{lemma}\label{lem:Elocal}
Suppose $N\delta^4\to\infty$ and $h_0\ne0$. With $w_0=\argmax V_{c,h_0}$, $A_*=p_*(w_0^2-c)>0$, we have $m^\star/\delta\to w_0$ and $D_N^0(x)\to-A_*x^2/2$ locally uniformly in $x$. There exist $\eta,b,C>0$ such that, eventually on $|z_N(x)|\le\eta$,
\begin{align*}
 -C\big(x^2+x^4/(N\delta^4)\big)&\le D_N^0(x)
 \le-b\big(x^2+x^4/(N\delta^4)\big),\\
 \sqrt N|p(z_N(x))-u_N|&\le C\big(x^2+x^4/(N\delta^4)\big)/\sqrt N .
\end{align*}
The bounds outside $[-\eta,\eta]$ of Lemma~\ref{lem:Equartic} continue to hold. More precisely, let $D=N\delta^4$, $A_N=-\psi''(m^\star)/\delta^2$, $B_N^{(3)}=\psi'''(m^\star)/\delta$. For $l\ge0$ the $L^1((1+|x|^l)dx)$ difference of $e^{D_N^0(x)}D_N(p(z_N(x)))$ from
$\sqrt{u_N}\,e^{-A_Nx^2/2}(1+B_N^{(3)}x^3/(6\sqrt D))$
has order $O_l(D^{-1})$.
\end{lemma}

\begin{proof}
Write $\Psi_\delta(v)=\delta^{-4}\psi(\delta v)$, $d_\delta=m^\star/\delta$. For $j\le4$ and $R'>0$, the expansion
$\delta^{-4}t(\delta v)=h_\rho v+cv^2/2-v^4/12+O_{R'}(\delta^2)$
holds in $C^j([-R',R'])$. Indeed, the terms $\delta^{-4}y^2/2$, $\delta^{-4}(J-1)y\delta v$, $[(J-1)^2/(2\delta^2)]v^2$ and $\delta^{-4}[(y+J\delta v)^4-(\delta v)^4]$ have derivatives of these orders bounded by $C_{R'}\delta^2$, and $\delta^{j-4}J^j|\partial^j\mathfrak r(y+J\delta v)|\le C_{R'}\delta^2$. In $\Lambda_{p_\rho}(t)-p_\rho t=t^2\int_0^1(1-s)\Lambda_{p_\rho}''(st)\,ds$, $t=t(\delta v)$ and its derivatives in $v$ through order four are $O_{R'}(\delta^4)$, while the derivatives of $\Lambda$ through order six are uniformly bounded on bounded sets. Consequently $\Psi_\delta\to p_*V_{c,h_0}$ in $C^4$ on each compact set. The estimates on $t$ in the preceding proof give
$\Psi_\delta(v)\le C(1+|v|+v^2)-b_1 v^4$ and $|\Psi_\delta(v)|\le C(1+v^4)$
for $|\delta v|\le\eta$, with $\eta$ sufficiently small, by using $\delta^{-4}$ in place of $N$ in those estimates. On $|\delta v|>\eta$ the strict bound $\psi(\delta v)\le-b_2$ follows from $J\to1$, $y\to0$, $\log\cosh z-z^2/2<0$ for $z\ne0$ and the large $|z|$ bound on $t$. Since $\psi(0)=\Lambda_{p_\rho}(\log\cosh y)\ge0$, these inequalities bound $|d_\delta|$ uniformly. The stationary equation of the limiting quartic is $v^3/3-cv=h_0$. For $h_0>0$ a nonpositive $v$ cannot maximize since $V_{c,h_0}(v)-V_{c,h_0}(-v)=2h_0v$ and $V_{c,h_0}'(0)>0$. The unique positive root lies in $(\sqrt{3\max(c,0)},\infty)$, on which $v^2-c>0$. For $h_0<0$ the change $(v,h_0)\mapsto(-v,-h_0)$ gives the negative root with the same strict second derivative inequality. All limit points of $d_\delta$ maximize $V_{c,h_0}$ by compact convergence, so $d_\delta\to w_0$, $A_N=-\Psi_\delta''(d_\delta)\to A_*$, $B_N^{(3)}=\Psi_\delta'''(d_\delta)\to-2p_*w_0$. For some $\xi>0$, $-C\le\Psi_\delta''(v)\le-A_*/2$ whenever $|v-d_\delta|\le2\xi$. Integration from $d_\delta$ twice, using $\Psi_\delta'(d_\delta)=0$, gives two-sided bounds by negative multiples of $(v-d_\delta)^2$ in this neighborhood. For $|v|\le R'$, $|v-d_\delta|\ge\xi$, the limiting strict inequality
$V_{c,h_0}(w_0)>\max\{V_{c,h_0}(v)\colon |v|\le R', |v-w_0|\ge\xi/2\}$
gives a uniform negative upper bound on the difference $\Psi_\delta(v)-\Psi_\delta(d_\delta)$. On $R'<|v|\le\eta/\delta$, increasing $R'$ beyond $2\sup |d_\delta|+1$ and beyond the last positive zero of $C(1+x+x^2)-b_1 x^4/2$ bounds the same difference by $-b_1v^4/2$. The absolute bounds on each region give constants $0<b<C$ with
$b[(v-d_\delta)^2+(v-d_\delta)^4]\le\Psi_\delta(d_\delta)-\Psi_\delta(v)\le C[(v-d_\delta)^2+(v-d_\delta)^4]$ for $|\delta v|\le\eta$. Taking $v=d_\delta+x/\sqrt D$ gives the desired exponent bounds, and $p(z)-u_N=(1-u_N)(1-e^{-(\psi(z)-\psi_N^0)})$ gives the probability estimate. For $|x|\le D^{1/16}$ the $C^4$ estimate yields
$D_N^0(x)=-A_Nx^2/2+B_N^{(3)}x^3/(6\sqrt D)+O(x^4/D)$.
Here $|x|^3/\sqrt D\le D^{-5/16}$, $|D_N(p(z_N(x)))-\sqrt{u_N}|\le C(1+x^2+x^4/D)/N$ and $A_N\ge A_*/2$. The absolute error of the density approximation on this range is bounded by $C(1+|x|^8)e^{-A_*x^2/4}/D$, integrable against the polynomial weight. For $|x|>D^{1/16}$ and $|z_N(x)|\le\eta$ the integral of both terms is at most $C_l\exp(-b_3D^{1/8})$ by the global quadratic bound, and the remaining integral of the exact weight is at most $C_l N^{(1+l)/2}e^{-b_2 N}\int(1+|z|^l)e^{-b_4z^2}dz$ since $d_N\le\sqrt N$ and $\psi_N^0\ge0$. The latter is $o(D^{-1})$ even for arbitrarily slow divergence of $D$. Similarly, for $|x|\le D^{1/16}$,
$N[p(z_N(x))-u_N]=(1-u_N)D_N^0(x)+O((D_N^0(x))^2/N)$.
It follows that $N[p(z_N(x))-u_N]+(1-u_N)A_Nx^2/2$ tends to zero in every $L^j$, $1\le j<\infty$, with respect to the unnormalized measure $e^{D_N^0(x)}D_N(p(z_N(x)))dx$. Indeed, on compact sets this is the Taylor estimate, on $|z_N(x)|\le\eta$ the $j$-th power is bounded by $C_j(1+|x|^{4j})$ with a Gaussian weight, and outside this region the cost $C_j(N^j+|x|^{2j})$ is absorbed by the exponential tail. This estimate treats the displacement without imposing a rate on $A_N-A_*$.
\end{proof}

\begin{corollary}
On deterministic sequences of Lemma~\ref{lem:Elocal},
$N\delta^3(\Pi_N(m_N)-m^\star)\to-w_0/[p_*(w_0^2-c)^2]$.
Indeed, the centered auxiliary variable has the same conditional mean as the centered sample mean, and the term $B_N^{(3)}x^3/(6\sqrt D)$ integrates against $x$ to $B_N^{(3)}/(2A_N^2\sqrt D)$ after Gaussian normalization. On the corresponding random sequences the convergence is in probability.
\end{corollary}

\subsection{The joint limit and its interpretation}

The marginal variables at different $N$ need no joint construction given the public noise. The common object in the convergence of the conditional laws is the public field. Along each deterministic sequence the auxiliary density will be estimated on the entire real line. For $x\in\Re$ let $W_\gamma(x)=p_*V_{c\sqrt\gamma,\gamma^{3/4}h_0}(x)$ if $\gamma<\infty$ and $W_\infty(x)=-p_*(w_0^2-c)x^2/2$ otherwise.

\begin{proof}[Proof of Theorem~\ref{thm:ensemble}]
Consider first the deterministic sequences of Lemmas~\ref{lem:Equartic} and \ref{lem:Elocal}. Write $L_N^0=(q+b_\rho)e^{\psi_N^0}$ and $J_N^0=\int_{\Re}e^{D_N^0(x)}D_N(p(z_N(x)))\,dx$. Proposition~\ref{prop:Erep} and the substitution $z=z_N(x)$ give
\begin{align*}
 \frac{d_N\mathcal C_N}{\sqrt N(L_N^0)^N}
 &=\frac{d_N}{\sqrt N}\left(\frac{q}{L_N^0}\right)^N+
 \sqrt{\frac{J}{2\pi}}\,J_N^0
 \longrightarrow \sqrt{\frac{p_*}{2\pi}}\int_\Re e^{W_\gamma(x)}dx,\\
 \widehat\Pi_N(d_N(Z_N-a_N)\in dx\mid K>0)
 &= (J_N^0)^{-1}e^{D_N^0(x)}D_N(p(z_N(x)))\,dx .
\end{align*}
Here $q/L_N^0\le q/(q+b_{\min})<1$, $D_N(p(z_N(x)))\to\sqrt{p_*}$ locally uniformly, and the two lemmas yield convergence of these densities in $L^1((1+|x|^l)dx)$ for every $l\ge0$. If $\gamma=\infty$ the integral equals $\sqrt{2\pi/[p_*(w_0^2-c)]}$. The limit for $\mathcal C_N$ follows in both cases, and $\widehat\Pi_N(K=0)$ decreases exponentially. Let $X_N=d_N(Z_N-a_N)$, $Y_N=(K-Nu_N)/\sqrt N$, $p_x=p(z_N(x))$, $Y_{N,x}=(B_{N,p_x}-Np_x)/\sqrt N$, $\Delta_{N,x}=\sqrt N(p_x-u_N)$. For $\xi\in\Re$, conditional on $X_N=x$, $K>0$, the characteristic function of $Y_N$ is
$e^{i\xi\Delta_{N,x}}\E[\sqrt{B_{N,p_x}/N}\,e^{i\xi Y_{N,x}}]/D_N(p_x)$.
For $|x|\le A$ the square root and denominator change this expression by $O_A(N^{-1/2})$ from $e^{i\xi\Delta_{N,x}}\E e^{i\xi Y_{N,x}}$, and $\sup_{|x|\le A}|\Delta_{N,x}|=O_A(N^{-1/2})$. Since
$N\log(1+p_x(e^{i\xi/\sqrt N}-1))-i\xi\sqrt Np_x=-\xi^2p_x(1-p_x)/2+O_\xi(N^{-1/2})$
uniformly in $0\le p_x\le1$, the limit $e^{-\xi^2v_*/2}$ is uniform on each bounded set of $x$. Multiplication by $e^{i\zeta x}$ and integration against the preceding densities prove joint convergence of $(X_N,Y_N)$ with independent limiting coordinates for each deterministic sequence. For moments, $\log\E e^{sY_{N,x}}\le s^2/8$ for real $s$ follows by differentiating the logarithm twice, using $\Lambda_{p_x}''\le1/4$. For $|z_N(x)|\le\eta$, $D_N(p_x)$ is bounded below, the density of the biased binomial relative to the binomial is bounded above, and $\widehat\Pi_N(|Y_N|^l\mid X_N=x,K>0)\le C_l(1+|\Delta_{N,x}|^l)\le C_l'(1+|x|^{4l})$ for $l\ge1$. For $|z_N(x)|>\eta$ the bound $|Y_N|\le\sqrt N$ costs at most $C_l N^{l/2}$ in the integral against a measure of mass $O(\sqrt N e^{-bN})$ with an extra polynomial in $x$ allowed. The mass $K=0$ costs at most $C_lN^l$ times its exponentially small probability. Hence $\sup_N\widehat\Pi_N[(1+|X_N|+|Y_N|)^l]<\infty$ for every $l$, giving uniform integrability of all polynomials. To pass from $Z_N$ to $m_N$, choose $\kappa>0$ with $p(z)\ge2\kappa$ for $|z|\le\eta$. The same binomial exponential bound as above gives $\widehat\Pi_N(0<K<\kappa N)\le C e^{-b'N}$ after splitting at $\eta$, for some $b'>0$. By conditional Gaussianity,
$\widehat\Pi_N(|d_N(Z_N-m_N)|^l)=\E|\mathcal N(0,1)|^l\,d_N^l J^{-l/2}\Pi_N(\ind_{\{K>0\}}K^{-l/2})\le C_l((d_N/\sqrt N)^l+d_N^le^{-b'N})\to0$
for $l>0$, where the expectation denotes the absolute moment of a standard normal variable. This gives both weak and moment convergence for $m_N$. If $N\delta^4\to\infty$, then $d_N\delta=\sqrt N\delta^2\to\infty$, yielding convergence of $m_N/\delta$ to $w_0$ in conditional probability. Finally, for every subsequence of the random environments Theorem~\ref{thm:cusp} and $b_\rho\to2B_*$ in probability give a further subsequence on which $(h_\rho,b_\rho)\to(H,2B_*)$ almost surely. The event $H=0$ has probability zero. Along almost every resulting sequence the preceding argument applies with $h_0=H$, including the convergence of the integrals and each polynomial moment. The subsequence criterion gives all assertions in probability and, by boundedness of conditional probabilities, the joint probability claim. For every bounded public $Y$ and bounded continuous $v$,
$\E[Y\Pi_N(v(d_N(m_N-a_N),Y_N))]\to\E[Y\int v\,d(\nu_\gamma\otimes\mathcal N(0,v_*))]$
by bounded convergence in probability. This is the stable convergence asserted in the theorem.
\end{proof}

\begin{remark}
The first marginal has a Gaussian limit in the large population regime conditional on $H$. Its variance is itself random. The deterministic-sequence argument permits constants that diverge as $h_0\to0$. For example, when $c=0$, $w^2=|3H|^{2/3}$ and the variance is $p_*^{-1}|3H|^{-2/3}$. Polynomial moments in probability of the conditional laws need no uniform integrability after averaging over $H$.
\end{remark}

\begin{corollary}
Let $N\delta^4\to\infty$ and $\sqrt N\delta^4\to\beta\in[0,\infty)$. With centering $Np_\rho$ in place of $Np(m^\star)$, the second limit in Theorem~\ref{thm:ensemble} has law $\mathcal N(\beta v_*V_{c,H}(w),v_*)$ given the public noise. If $\sqrt N\delta^4\to\infty$, $(K/N-p_\rho)/\delta^4\to v_*V_{c,H}(w)$ in joint probability. These statements use $p(0)-p_\rho=O_{\P}(y^2)=O_{\P}(\delta^6)$ and the survival expansion in Theorem~\ref{thm:cusp}.
\end{corollary}

\subsection{Point probabilities on the survivor lattice}

The normal variable added to $m_N$ in Proposition~\ref{prop:Erep} has standard deviation of order $N^{-1/2}$ on typical survival events. At a given $K=k$ the spacing of the underlying variable is $2/k$. The coupling estimate in Theorem~\ref{thm:ensemble} controls weak convergence on the scale $d_N^{-1}$, leaving open probabilities of individual market compositions. We obtain them by a separate change of binomial parameters. Denote by $\varpi_\gamma$ the conditional density of $\nu_\gamma$, and write $\mathfrak g_v(t)=(2\pi v)^{-1/2}e^{-t^2/(2v)}$.

\begin{proposition}
In the setting of Theorem~\ref{thm:ensemble}, for $1\le k\le N$, $m=-k,-k+2,\ldots,k$, write $x_{k,m}=d_N(m/k-a_N)$ and $t_k=(k-Nu_N)/\sqrt N$. For every $j\ge0$,
$A_{k,m}=k\sqrt N\,\Pi_N(K=k,M=m)/(2d_N)$ satisfies
$\max_{k,m}(1+|x_{k,m}|+|t_k|)^j
 |A_{k,m}-\varpi_\gamma(x_{k,m})\mathfrak g_{v_*}(t_k)|\to0$
in probability. For any interval $I$ of positive length, conditional on $x_{K,M}\in I$ and $K>0$, the count law has the same Gaussian local limit in the sense that
$\sup_{1\le k\le N}|\sqrt N\Pi_N(K=k\mid x_{K,M}\in I,K>0)-\mathfrak g_{v_*}(t_k)|\to0$ in probability.
\end{proposition}

\begin{proof}
Work along the deterministic sequences of the preceding proof and abbreviate $z=m/k$, $x=x_{k,m}$, $t'=t_k$. Use $I(z)$, $D_{J,y}(z)=yz+Jz^2/2-I(z)$ and $\widehat p(z)$ from Proposition~\ref{prop:contractQ}. Write $\psi_1(z)=\Lambda_{p_\rho}(D_{J,y}(z))$, so $\widehat p(z)=\Lambda_{p_\rho}'(D_{J,y}(z))$. For $\beta_{n,p}(l)=\binom nl p^l(1-p)^{n-l}$ the exact probability is
\begin{align*}
 \mathcal C_N\Pi_N(K=k,M=m)
 &=(q+b_\rho)^N\beta_{N,p_\rho}(k)
         \beta_{k,1/2}((k+m)/2)e^{k(yz+Jz^2/2)}\\
 &=(q+b_\rho)^N e^{N\psi_1(z)}\beta_{N,\widehat p(z)}(k)
      e^{kI(z)}\beta_{k,1/2}((k+m)/2).
\end{align*}
For $|z|<1$ the difference $t(z)-D_{J,y}(z)$ equals the relative entropy of the Bernoulli law with parameter $(1+z)/2$ with respect to that with parameter $(1+\mu(z))/2$. Indeed $\log[(1\pm\mu(z))/2]=\pm(y+Jz)-\log(2\cosh(y+Jz))$. The identity extends to the endpoints by continuity. It implies $0\le\psi(z)-\psi_1(z)\le t(z)-D_{J,y}(z)$, with the upper bound at most $C|z-\mu(z)|^2$ for $|z|\le\eta<1$ by Taylor expansion on an interior interval containing both parameters. For bounded $x$ in the case $\gamma<\infty$, $\mu(z)-z=y+(J-1)z+O(|y+Jz|^3)=O(N^{-3/4})$. For $\gamma=\infty$ use $\mu(m^\star)=m^\star$, $\mu'(m^\star)-1=J(1-(m^\star)^2)-1=O(\delta^2)$, and $\sup_{|v-m^\star|\le C/d_N}|\mu''(v)|=O(\delta)$, since $1/d_N=o(\delta)$. These give $\mu(z)-z=O(\delta^2/d_N+\delta/d_N^2)=O(\delta/\sqrt N)$. In both cases $N|\psi(z)-\psi_1(z)|=o(1)$ and $\sqrt N|\widehat p(z)-u_N|=o(1)$ uniformly on bounded $x$ by $\widehat p(z)=1-(1-p_\rho)e^{-\psi_1(z)}$. For bounded $x,t'$, $k/N\to p_*$ uniformly, $z\to0$, and Stirling's formula yields
$\sqrt N\beta_{N,\widehat p(z)}(k)=\mathfrak g_{v_*}(t')+o(1)$ and
$\sqrt k\,e^{kI(z)}\beta_{k,1/2}((k+m)/2)=\sqrt{2/(\pi(1-z^2))}+O(1/k)$.
For the former identity write $v=k/N$, $p=\widehat p(z)$, and expand
$v\log(v/p)+(1-v)\log((1-v)/(1-p))=(v-p)^2/[2p(1-p)]+O(|v-p|^3)$
uniformly on a compact subinterval of $(0,1)$ containing $v,p$. Combining these formulas with $d_N\mathcal C_N/[\sqrt N (L_N^0)^N]\to\sqrt{p_* /(2\pi)}\int e^{W_\gamma}$ gives the asserted density on bounded $x,t'$. For the tails, $\widehat p(z)$ remains between $\epsilon$ and $1-\epsilon$ for $|z|\le1$ and some $\epsilon>0$, since $|D_{J,y}(z)|\le |y|+J/2+\log2$. For all $p\in[\epsilon,1-\epsilon]$,
$\sqrt N\beta_{N,p}(k)\le C\exp(-b N(v-p)^2)$. On $v\in[\epsilon/2,1-\epsilon/2]$ this follows from Stirling and the entropy lower bound $2(v-p)^2$, obtained from second derivative $1/(v(1-v))\ge4$. Outside that interval the elementary exponential bound $\beta_{N,p}(k)\le e^{-2N(v-p)^2}$ absorbs $\sqrt N$ after decreasing $b$. Also $e^{kI(z)}\beta_{k,1/2}((k+m)/2)=\beta_{k,(1+z)/2}((k+m)/2)\le1$ and this is at most $C/\sqrt k$ for $|z|\le\eta$. With $E_1=N(\psi_1(z)-\psi_N^0)\le D_N^0(x)$, the scaled probability on $|z|\le\eta$ is consequently bounded by $C\sqrt{k/N}\, e^{E_1-b N(v-\widehat p(z))^2}$. The relation $|t'|\le\sqrt N|v-\widehat p(z)|+C|E_1|/\sqrt N$, valid since $\psi_1,\psi_N^0$ are bounded, absorbs the factor $(1+|t'|)^j$ into half of each exponent, up to a constant. On this region $E_1\le C-b'x^2$ for both regimes, giving uniform decay after any polynomial weight and leaving an integrable majorant of the form $C_l(1+|t'|+|x|)^{-l}$ for arbitrary $l$. On $|z|>\eta$ the full weighted upper bound is $C_j N^{(j+1)/2}e^{-b''N}$ by $\psi_1\le\psi$. This proves the first conclusion. To sum over $m$ with $x\in I$ on $|t'|\le A$, the mesh $2d_N/k\le C_A d_N/N\to0$ gives convergence of the Riemann sums uniformly, since $\varpi_\gamma$ is continuous and the preceding bound controls both tails. For $|t'|>A$ and $k\ge\epsilon N/2$ the summation of $(2d_N/k) C_l(1+|t'|+|x|)^{-l}$ is at most $C_l'(1+|t'|)^{1-l}$ for $l>2$. For $k<\epsilon N/2$ the binomial bound at $\widehat p(z)$ is exponentially small uniformly and the sum has at most $N+1$ terms. The denominator converges to $\nu_\gamma(I)>0$ by Theorem~\ref{thm:ensemble} along each such sequence. Division and the same almost sure subsequence argument as in that proof give the conditional local limit.
\end{proof}

\begin{example}[An exactly balanced market]
For $J=1+c\delta^2$ with $N\delta^4\to\gamma<\infty$, the event $K>0$, $M=0$ is possible only at even $K$. Its probability satisfies
$N^{3/4}\Pi_N(M=0,K>0)\to\varpi_\gamma(0)/p_*$
in probability. Indeed, the lattice estimate at $x=0$ contains the factor $2N^{1/4}/k$, and the sum over $k$ now has spacing $2/\sqrt N$ in $t_k$. The factor $2$ cancels the restriction to even $k$. When $\gamma=0$ the density at zero is $2(p_*/12)^{1/4}/\Gamma(1/4)$, where $\Gamma$ denotes the Euler gamma function. This calculation concerns an equality event of vanishing probability, even if the aggregate has a centered limiting law.
\end{example}

\subsection{What an observed set of firms reveals}

Consider the joint distribution of $j$ labeled stopped trajectories, without revealing their common auxiliary variable. A criterion for approximating these paths by independent optimizers is the total variation distance
$\mathcal T_N(j)=\|\Pi_N^{[j]}-Q_{m^\star}^{\otimes j}\|_{\TV}$
with convention $\|\mu-\nu\|_{\TV}=\sup_B|\mu(B)-\nu(B)|$. At the critical point of the zero-field Curie--Weiss model the corresponding boundary for the number of spins is $\sqrt N$ \cite{GLS}. Here a path can exit, and the size of the public perturbation relative to $N^{-3/4}$ determines a second possible boundary. At the boundary the coefficient of the local statistical experiment can be expressed using the equilibrium survival probability.

\begin{definition}
Let $G$ have the standard normal law, independently of the public noise. For $0\le\theta<\infty$ let $\mathcal R_{\gamma,\theta}$ be the conditional density ratio relative to that law given by
$\mathcal R_{\gamma,\theta}(s)=\int\exp\{\sqrt{\theta p_*}(x-\omega_\gamma)s-\theta p_*(x-\omega_\gamma)^2/2\}\,\nu_\gamma(dx)$,
where $\omega_\gamma=\gamma^{1/4}w$ for $\gamma<\infty$ and $\omega_\infty=0$. Its integral is $1$ since the exponential has mean $1$ for every $x$ at $s=G$. Write $\mathfrak T_{\gamma,\theta}=\tfrac12\int|\mathcal R_{\gamma,\theta}(s)-1|\mathfrak g_1(s)\,ds$ and $\mathfrak T_{\gamma,\infty}=1$.
\end{definition}

\begin{proposition}
If $1\le j_N\le N$ and $j_N/d_N^2\to\theta\in[0,\infty]$, then $\mathcal T_N(j_N)\to\mathfrak T_{\gamma,\theta}$ in probability. The limit vanishes at $\theta=0$ and belongs to $(0,1)$ almost surely at $0<\theta<\infty$. For $\gamma=\infty$ and $\theta<\infty$ it is the total variation distance between $\mathcal N(0,1)$ and $\mathcal N(0,1+\theta/(w^2-c))$.
\end{proposition}

\begin{proof}
Use a deterministic sequence as in Theorem~\ref{thm:ensemble} with $h_0\ne0$, so $d_N(m^\star-a_N)\to\omega_\gamma$ evaluated with $w_0$ in place of $w$, and denote $m^\star$ by $m_*$ in this proof. Let $\eta_N$ be the law of $X_N$ given $K>0$ in the auxiliary representation. Then
$\|\Pi_N^{[j]}-\int Q_{z_N(x)}^{\otimes j}\eta_N(dx)\|_{\TV}=o(1)$
uniformly for $j\le N$, by the full path estimate of Proposition~\ref{prop:Erep} on $|z|\le\eta$ and the exponentially small residual probability on $|z|>\eta$ and $K=0$. Also $\|\eta_N-\nu_\gamma\|_{\TV}\to0$ along this sequence by the integrated density bounds. For $|x|\le A$, set $\alpha_x=z_N(x)-m_*=(x-d_N(m_*-a_N))/d_N$. Taylor expansion of the individual log likelihood yields for a block of $j$ paths
\begin{align*}
 L_{N,j}(x)&=\log\frac{dQ_{z_N(x)}^{\otimes j}}{dQ_{m_*}^{\otimes j}}=J\alpha_x\sum_{i=1}^j(g_i-m_*\ind_{A_i})
 -\frac{\alpha_x^2}{2}\left(J\sum_{i=1}^j\ind_{A_i}+j\psi''(m_*)\right)
 +O_A(j/d_N^3).
\end{align*}
The first derivative of $\psi$ is zero at $m_*$, the third derivative is bounded on $[-2,2]$, and
$\psi''(m_*)=p(m_*)J[J(1-m_*^2)-1]$. Under $Q_{m_*}^{\otimes j}$, the summands $J(g_i-m_*\ind_{A_i})$ are bounded, centered, of variance $I_N=J^2p(m_*)(1-m_*^2)\to p_*>0$. The expectation of the parenthesis is $j I_N$ and its deviation has $L^2$ norm at most $C\sqrt j$. For $0<\theta<\infty$, $j=j_N\to\infty$, $\sqrt j/d_N^2\to0$, $j/d_N^3\to0$, and
$\mathcal S_j=J(jI_N)^{-1/2}\sum_{i\le j}(g_i-m_*\ind_{A_i})\Rightarrow G$.
The expansion implies convergence in $C([-A,A])$ of $L_{N,j}$ in distribution to the function $x\mapsto\sqrt{\theta p_*}(x-\omega_\gamma)G-\theta p_*(x-\omega_\gamma)^2/2$. If $\theta=0$, the first term has supremum bounded in $L^2$ by $C_A\sqrt j/d_N\to0$, and the remaining terms by $C_Aj/d_N^2\to0$, giving the zero function even for bounded $j$. The likelihood ratios of the mixtures on $[-A,A]$ are uniformly integrable. Indeed, for a single factor $l_x=dQ_{z_N(x)}/dQ_{m_*}$ we have $|l_x-1|\le C_A/d_N$ by boundedness of the derivative of $G_z-\log Z(z)$ on $[-2,2]$. Then $Q_{m_*}(l_x^2)=1+Q_{m_*}((l_x-1)^2)\le1+C_A^2/d_N^2$, and
$Q_{m_*}^{\otimes j}[(\int_{[-A,A]}e^{L_{N,j}(x)}\nu_\gamma(dx))^2]\le e^{j C_A^2/d_N^2}$.
The integral is a continuous function of the log likelihood in the uniform norm. Hence half the expectation of its absolute difference from $1$ converges to the same quantity for the truncated limiting likelihood. For $|x|>A$, Tonelli and $Q_{m_*}^{\otimes j}(e^{L_{N,j}(x)})=1$ give an $L^1$ error exactly $\nu_\gamma(|x|>A)$, also for the limiting likelihood. Sending $A\to\infty$ proves the formula for finite $\theta$. It is the distance of the law of $G+\sqrt{\theta p_*}(X-\omega_\gamma)$ from the standard normal law for independent $G$ and $X\sim\nu_\gamma$. At $\theta>0$ the variances differ by $\theta p_*\operatorname{Var}_{\nu_\gamma}X>0$, and both densities are positive everywhere. When $\gamma=\infty$, Gaussian convolution gives the stated variance. If $j/d_N^2\to\infty$, use instead the test statistic $T_j=d_Nj^{-1}\sum_{i\le j}(g_i-m_*\ind_{A_i})$. Under $Q_{m_*}^{\otimes j}$ its mean is zero and variance bounded by $C d_N^2/j\to0$. Under $Q_{z_N(x)}^{\otimes j}$ the same variance bound holds, and its expectation
$d_N p(z_N(x))[\mu(z_N(x))-\mu(m_*)]\to p_*(x-\omega_\gamma)$
uniformly on compact sets by $\mu'(z)=J(1-\mu(z)^2)$. Hence under $\Pi_N^{[j]}$ its distribution converges to that of $p_*(X-\omega_\gamma)$ by first restricting $x$ to $[-A,A]$ and then integrating its tails. The events $\{|T_j|\le\epsilon\}$ have limiting probabilities $1$ and $\nu_\gamma(|x-\omega_\gamma|\le\epsilon/p_*)$, respectively. Letting $\epsilon\downarrow0$ gives distance $1$ by absolute continuity of $\nu_\gamma$. The deterministic arguments on further almost surely convergent subsequences yield the asserted limits in probability.
\end{proof}

\begin{remark}
If the limit is in the range $0<\theta<\infty$ and $\gamma=\infty$, write $s^2=1+\theta/(w^2-c)>1$. The crossing points of the two centered densities are $\pm\sqrt{2s^2\log(s)/(s^2-1)}$. For their positive crossing $u$, the limit equals $2[\Phi(u)-\Phi(u/s)]$ with $\Phi$ the standard normal distribution function. In this range $j_N$ is of order $N\delta^2$, larger than $\sqrt N$ by a divergent factor. The disappearance of $p_*$ from this last expression results from the product of the variance $[p_*(w^2-c)]^{-1}$ and the information $p_*$ of one observed stopped path.
\end{remark}

\subsection{Empirical observables of the stopped paths}

The market variables $(K,M)$ describe a partition of the trajectories. A path statistic can vary within each class. For example, $B(X)=\int_0^{S\wedge\tau}v(s,X_s)\,ds$ with bounded $v$ describes accumulated exposure. A statistic whose averages in the two halves coincide may also acquire a public fluctuation from the spatial weighting within a half. This fluctuation is visible on a different scale from the one for $m_N$. Let $B$ be a bounded Borel map from stopped trajectories into $\Re^l$ and $\overline B_N=N^{-1}\sum_i B(X^i)$. Write $R_e=R(\cdot\mid A,g=e)$ for $e=\pm1$, identifying $1,-1$ with the $+,-$ of Section 5. Define $\beta_e=R_e^\rho(B)$, $\beta_e^\circ=R_e(B)$, $\Sigma_e^\circ=R_e((B-\beta_e^\circ)(B-\beta_e^\circ)^\top)$ for $e=0,\pm1$. Use the conventions
$\beta_s=(\beta_1+\beta_{-1})/2$, $\beta_d=(\beta_1-\beta_{-1})/2$ and their counterparts with superscript $\circ$. With the indices $0,s,d$ denoting the exit, average and difference terms, respectively, set
$\mathcal B_N^0=\beta_0+u_N(\beta_s-\beta_0+a_N\beta_d)$,
$\mathcal B_N^\circ=\beta_0+u_N(\beta_s^\circ-\beta_0+a_N\beta_d^\circ)$,
$\Sigma^\circ=(1-p_*)\Sigma_0^\circ+p_*(\Sigma_1^\circ+\Sigma_{-1}^\circ)/2$.
The last covariance may be singular. For $e=\pm1$ use the deterministic spatial functions
$b_e(x)=k(x)\ind_{D_e}(x)R(B-\beta_e^\circ\mid A,X_S=x)$, where the conditional expectation is taken for a path under $R$ restricted to survival. For vector arguments $\mathcal Z$ acts componentwise.

\begin{proposition}
Under the assumptions of Theorem~\ref{thm:ensemble},
$r^{-1}(\beta_e-\beta_e^\circ)\to\mathcal Z(b_e)/B_*$ in probability for $e=\pm1$. Jointly with the two coordinates of that theorem, the conditional law of
$\sqrt N\{\overline B_N-\mathcal B_N^0-u_N\beta_d(m_N-a_N)\}$
converges weakly in probability to the conditional law of $(\beta_s^\circ-\beta_0)Y+G_B$, where $Y$ is the limiting survivor count coordinate and $G_B\sim\mathcal N(0,\Sigma^\circ)$ is independent of both limiting coordinates and of the public field. The convergence includes conditional polynomial moments. For $\beta_d^\circ=0$, $\sqrt N r\to\zeta<\infty$, the limit of $\sqrt N(\overline B_N-\mathcal B_N^\circ)$ is
$(\beta_s^\circ-\beta_0)Y+G_B+\zeta p_*\mathcal Z(b_1+b_{-1})/(2B_*)$
in the same sense.
\end{proposition}

\begin{proof}
Apply the path test convergence of Section 5 to the components of $B$ and $BB^\top$. In its notation $b_e=\varphi_e(j_B-\beta_e^\circ)$ and $r^{-1}(\beta_e-\beta_e^\circ)=E_{\rho,e}(B)\to E_e(B)=\mathcal Z(b_e)/B_*$ in $L^2$ for $e=\pm1$. With $\Sigma_e=R_e^\rho(BB^\top)-\beta_e\beta_e^\top$ it follows that $\Sigma_e\to\Sigma_e^\circ$ in probability. The corresponding exit identities are exact. Along a further subsequence where these limits and the environment limits of Theorem~\ref{thm:ensemble} hold almost surely, work with the realized laws. Given $K,M$, let $n_e$ be the class counts of Proposition~\ref{prop:Erep} and
$G_{N,B}=N^{-1/2}(\sum_i B(X^i)-\sum_{e=0,\pm1}n_e\beta_e)$.
Its characteristic function conditional on the counts is
$\prod_{e=0,\pm1}R_e^\rho[\exp(iu^\top(B-\beta_e)/\sqrt N)]^{n_e}$,
since the permutation of labels leaves the sum unchanged. For every $u\in\Re^l$ and sufficiently large $N$ the logarithm of each factor before the power has expansion
$-u^\top\Sigma_e u/(2N)+O(\|u\|^3\|B\|_\infty^3 N^{-3/2}+\|u\|^4\|B\|_\infty^4N^{-2})$
uniformly in the environment, by $|e^{it}-1-it+t^2/2|\le|t|^3/6$ and the Taylor expansion of the logarithm on the disk of radius $1/2$ around $1$. Summation yields
$\Pi_N(e^{iu^\top G_{N,B}}\mid K,M)=\exp\{-\sum_e n_e u^\top\Sigma_e u/(2N)\}+O_{u,B}(N^{-1/2})$.
Theorem~\ref{thm:ensemble} gives $K/N\to p_*$ and $m_N\to0$ in conditional probability as $a_N\to0$, $d_N\to\infty$, $u_N\to p_*$. Hence $(n_0,n_1,n_{-1})/N\to(1-p_*,p_*/2,p_*/2)$ and the conditional characteristic function tends to $\exp\{-u^\top\Sigma^\circ u/2\}$ in conditional $L^1$. More explicitly, if $\kappa_N(u)$ denotes this characteristic function given $K,M$, then
\begin{align*}
 \Pi_N|\kappa_N(u)-e^{-u^\top\Sigma^\circ u/2}|
 &\le C_{u,B}\left(N^{-1/2}+\sum_e\|\Sigma_e-\Sigma_e^\circ\|\right)+C_{u,B}\left(\Pi_N|K/N-p_*|+\Pi_N|m_N|\right).
\end{align*}
This follows from $|e^{-v}-e^{-w}|\le|v-w|$ for $v,w\ge0$ and $|n_{\pm1}/N-p_*/2|\le (|K/N-p_*|+|m_N|)/2$. It controls the difference uniformly against all measurable weights of the counts bounded by $1$, including indicators of events depending on $N$. Multiplying by the joint characteristic function integrand for $(d_N(m_N-a_N),Y_N)$ and then taking expectations proves joint convergence with the stated independent normal vector. For a unit vector $\theta$ and real $s$, the second derivative of $\log R_e^\rho[e^{s\theta^\top(B-\beta_e)}]$ is a variance under a tilted law, bounded by $4\|B\|_\infty^2$. Integration twice gives $\Pi_N(e^{s\theta^\top G_{N,B}}\mid K,M)\le\exp(2s^2\|B\|_\infty^2)$ uniformly, which gives bounded moments of all orders by the coordinate directions. The exact count identity
$\sum_en_e\beta_e=N\beta_0+K(\beta_s-\beta_0)+M\beta_d$
now gives
\begin{align*}
 \sqrt N(\overline B_N-\mathcal B_N^0)
 &=G_{N,B}+(\beta_s-\beta_0+\beta_dm_N)Y_N+
        \sqrt N u_N\beta_d(m_N-a_N),\\
 \mathcal B_N^0-\mathcal B_N^\circ
 &=u_N(\beta_s-\beta_s^\circ)+u_Na_N(\beta_d-\beta_d^\circ).
\end{align*}
The product $\beta_d m_NY_N$ tends to zero in every conditional $L^p$, $p\ge1$, by Hölder, the uniform bound on $\beta_d$ and convergence of every conditional moment of $m_N$ to zero. If $\beta_d^\circ=0$, $\sqrt N r\to\zeta$, then $\sqrt N\beta_d$ is bounded on the chosen sequence and $\sqrt N u_N\beta_d(m_N-a_N)$ tends to zero in every conditional $L^p$. The last equality gives $\sqrt N(\mathcal B_N^0-\mathcal B_N^\circ)\to\zeta p_*\mathcal Z(b_1+b_{-1})/(2B_*)$, using $a_N\to0$. Polynomial moments of products converge by uniform integrability from the preceding moment bounds and Theorem~\ref{thm:ensemble}. The subsequence criterion concludes the proof in probability.
\end{proof}

\begin{example}
Let $B(X)=\ind_A X_S^{(2)}$, where $X_S^{(2)}$ denotes the second coordinate. Symmetry in that coordinate gives $\beta_s^\circ=\beta_d^\circ=\beta_0=0$, $b_1(x)+b_{-1}(x)=k(x)x^{(2)}$ with $x^{(2)}$ the second coordinate, and $\Sigma^\circ=p_*\int k(x)(x^{(2)})^2dx/(1-q)$. For $N\sim\zeta^2 r^{-2}$, $\zeta>0$, $\sqrt N\overline B_N$ has a limiting public shift $\zeta p_*\mathcal Z(x\mapsto k(x)x^{(2)})/(2B_*)$. The survivor odds depend on $\mathcal Z(\phi_0)$ instead. In the first fluctuation regime reflection of the second coordinate makes the covariance of the two Gaussian variables zero. In the second regime reflection still gives zero covariance. Independence there requires examining the operators representing the two second Wiener integrals.
\end{example}

\begin{corollary}
If $\beta_d^\circ\ne0$ and $d_Nr\to\eta_0<\infty$, the conditional limit of $d_N(\overline B_N-\mathcal B_N^\circ)$ is
$p_*\beta_d^\circ X+\eta_0 p_*\mathcal Z(b_1+b_{-1})/(2B_*)$, where $X$ has law $\nu_\gamma$ given the field. Indeed $d_N/\sqrt N\to0$, and the shift uses $a_N\to0$. In the regime $\gamma=\infty$ the condition $d_N r\asymp1$ coincides with $\sqrt N\delta^4\asymp1$, the scale at which the change in survival probability is detectable.
\end{corollary}

\subsection{The entropy cost of imposing independence}

Total variation of a large block detects the presence of an interaction. A different question asks how much of the joint value is lost if the common decision maker is restricted to independent path laws, allowing a distinct law for every firm. Define
$\mathcal L_N^{\rm ind}=\sup_{Q_1,\ldots,Q_N}\mathcal L_N(Q_1\otimes\cdots\otimes Q_N)$
over finite entropy laws. Recall the potential of a single law $Q$,
$\mathcal V(Q)=Q(\log F_1+\lambda g)+JQ(g)^2/(2Q(A))-H(Q\mid R)$
with a zero ratio when $Q(A)=0$. For a product $P=\bigotimes_i Q_i$ let $\bar Q=N^{-1}\sum_iQ_i$ and $\mathcal D(P)=\sum_i H(Q_i\mid\bar Q)$.

\begin{lemma}\label{lem:Edisp}
Write $\pi_i=Q_i(A)$, $n_i=Q_i(g)$, $\pi=N^{-1}\sum_i\pi_i$ and $m=(\sum_i n_i)/(N\pi)$ when $\pi>0$, with $m=0$ otherwise. Then
$\mathcal L_N(P)=N\mathcal V(\bar Q)-\mathcal D(P)+J P[K(m_N-m)^2]/2$.
Uniformly on $\pi\ge\epsilon>0$,
\begin{align*}
 P[K(m_N-m)^2]
 &=1-m^2-\frac1{N\pi}\sum_i(n_i-\pi_i m)^2+O_\epsilon(N^{-1}),\\
 \sum_i(n_i-\pi_i m)^2&\le2\mathcal D(P).
\end{align*}
If all $Q_i=Q$, the expectation equals $(1-m^2)[1-(1-\pi)^N]$ exactly.
\end{lemma}

\begin{proof}
For $L_i=dQ_i/dR$ and $\bar L=N^{-1}\sum_iL_i$, the identity $\sum_i\int L_i\log L_i\,dR=\sum_i\int L_i\log(L_i/\bar L)\,dR+N\int\bar L\log\bar L\,dR$ holds on $\{\bar L>0\}$ with zero extensions elsewhere. All terms are finite by convexity of $z\mapsto z\log z$ and $0\le L_i/\bar L\le N$ on the positive set. Since $Km_N=M$, $P(K)=N\pi$ and $P(M)=N\pi m$, the equality
$Km_N^2=K(m_N-m)^2+2mM-m^2K$
gives the first formula after expectation. If $\pi=0$, $K=0$ almost surely and this identity remains valid. For positive $\pi$, write $I_i=\ind_{A_i}$, $V_i=g_i-mI_i$, $v_i=n_i-\pi_i m$, $T_i=V_i-v_i$, $W_i=I_i-\pi_i$, $U=\sum_iT_i=M-mK$, $W=\sum_iW_i=K-N\pi$. The independent pairs $(T_i,W_i)$ have zero means, $|T_i|\le4$, $|W_i|\le1$, and
$P(U^2)=\sum_i [\pi_i-2m n_i+m^2\pi_i-v_i^2]=N\pi(1-m^2)-\sum_i v_i^2$.
The fourth moments satisfy $P(U^4)=\sum_iP(T_i^4)+6\sum_{i<j}P(T_i^2)P(T_j^2)\le C N^2$, $P(W^4)\le C N^2$ by the same expansion. Moreover $P(U^2W)=\sum_iP(T_i^2 W_i)$, since every term with a singly occurring index has a zero factor. Consequently $|P(U^2 W)|\le16 N$, a sharper estimate than the bound obtained by absolute values inside the expectation. For $K>0$, expand
$1/K=(N\pi)^{-1}-W/(N\pi)^2+W^2/[(N\pi)^2K]$.
At $K=0$, $U=0$ so the first two terms multiplied by $U^2$ vanish and the last takes value zero by convention. The last expectation on $\{K\ge N\pi/2\}$ is bounded by
$2(P(U^4)P(W^4))^{1/2}/(N\pi)^3\le C_\epsilon/N$.
On $\{0<K<N\pi/2\}$, $|U|\le2K$, $|W|\le N\pi$ and hence $U^2W^2/[(N\pi)^2K]\le4N$. The product formula $P(e^{-sK})=\prod_i(1-\pi_i+\pi_i e^{-s})\le\exp\{-N\pi(1-e^{-s})\}$ at $s=\log 2$ gives $P(K<N\pi/2)\le\exp\{-N\pi(1-\log 2)/2\}$. Combining the three terms yields the expansion with a constant independent of all $Q_i$. To control the deterministic dispersion, note $v_i=(Q_i-\bar Q)(g-m\ind_A)$ and the range of $g-m\ind_A$ has diameter $2$, since $-1-m\le0\le1-m$. Total variation and Pinsker's inequality give $|v_i|\le2\|Q_i-\bar Q\|_{\TV}\le\sqrt{2H(Q_i\mid\bar Q)}$. In the identical case $P(M\mid K)=Km$ and $\operatorname{Var}_P(M\mid K)=K(1-m^2)$ by the independence of the surviving signs given their labels and the binomial count law. Conditional expectation of $U^2/K$ on $K>0$ followed by multiplication by $P(K>0)$ proves the final identity. In fact for general $Q_i$, $P(T_i^2W_i)=Q_i(V_i^2)(1-\pi_i)-2v_i^2(1-\pi_i)$ since $I_iV_i=V_i$ and $I_iV_i^2=V_i^2$. This also identifies the explicit covariance term in the inverse denominator expansion. To see how the order $N^{-1}$ term depends on heterogeneity, use one further expansion of $1/K$ in the last term. With $\gamma_i=P(T_iW_i)$, $s_i=P(T_i^2)$ and $t_i=P(W_i^2)$ this gives
\begin{align*}
 P[K(m_N-m)^2]&=\frac{\sum_i s_i}{N\pi}
 -\frac{\sum_iP(T_i^2 W_i)}{(N\pi)^2}+
 \frac{(\sum_i s_i)(\sum_i t_i)+2(\sum_i\gamma_i)^2}{(N\pi)^3}
 +O_\epsilon(N^{-3/2}).
\end{align*}
Indeed, expanding $P(U^2 W^2)$ leaves the terms with two distinct pairs of equal indices or all four indices equal. The contribution from the latter and the error in including equal indices in the two pairing sums are at most $CN$ by boundedness. The exact inverse remainder on $K>0$ is $-U^2 W^3/[(N\pi)^3 K]$. On $K\ge N\pi/2$ its absolute expectation is at most $2P(U^4)^{1/2}P(W^6)^{1/2}/(N\pi)^4=O_\epsilon(N^{-3/2})$, since the sixth moment contains only terms with at most three distinct indices and is at most $C N^3$. On $0<K<N\pi/2$ the bound $4N$ times the exponentially small probability applies again. In the identical case $\gamma_i=0$, $s_i=\pi(1-m^2)$, $t_i=\pi(1-\pi)$ and $P(T_i^2 W_i)=s_i(1-\pi)$, so the two corrections cancel, consistently with the exact formula.
\end{proof}

\begin{proposition}
In the setting of Theorem~\ref{thm:ensemble},
$\mathcal L_N^{\rm ind}=N\log Z(m^\star)+1/2+o_\P(1)$.
Define $\mathfrak a_\gamma=\sqrt{p_*/(2\pi)}I_\gamma\exp\{-\gamma p_*V_{c,H}(w)\}$ if $\gamma<\infty$ and $\mathfrak a_\infty=(w^2-c)^{-1/2}$. Then
\begin{align*}
 \log\mathcal C_N-\mathcal L_N^{\rm ind}-\log(\sqrt N/d_N)
 &\longrightarrow\log\mathfrak a_\gamma-1/2,\\
 \frac{d_N^2}{N} H(\Pi_N\mid Q_{m^\star}^{\otimes N})
 &\longrightarrow\frac{p_*}{2}\int(x-\omega_\gamma)^2\nu_\gamma(dx)
\end{align*}
in probability. The first limit also holds with $\log\mathcal C_N-\mathcal L_N^{\rm ind}$ replaced by $H(Q_{m^\star}^{\otimes N}\mid\Pi_N)$.
\end{proposition}

\begin{proof}
The supremum in $\mathcal L_N^{\rm ind}$ can be taken over the three class probabilities separately for each firm, using $R_e^\rho$, $e=0,\pm1$, within classes. Indeed, for a class vector $\alpha=(\alpha_0,\alpha_1,\alpha_{-1})$ and conditional laws $Q^e$, decomposition of the density on that partition gives
$Q(\log F_1)-H(Q\mid R)=-\sum_e\alpha_e\log(\alpha_e/b_e')-\sum_e\alpha_e H(Q^e\mid R_e^\rho)$,
with $b_0'=q$, $b_{\pm1}'=B_\pm$ and vanishing contributions for $\alpha_e=0$. The remaining terms depend on class probabilities alone. The value is attained as a continuous maximum on a product of closed simplexes and is measurable by taking the supremum over rational vectors. For $Q=Q_{m^\star}$, $\pi=p(m^\star)$, $m=m^\star$, Lemma~\ref{lem:Edisp} and Theorem~\ref{thm:control} give
$\mathcal L_N(Q^{\otimes N})=N\log Z(m^\star)+J(1-(m^\star)^2)[1-(1-p(m^\star))^N]/2$.
The last summand tends to $1/2$ on the deterministic sequences considered above with $h_0\ne0$. To bound the supremum, a product with $\bar Q(A)$ small is separated from this lower bound by order $N$. For $h(t)=-t\log t-(1-t)\log(1-t)$ on $[0,1]$ with its continuous endpoint values, coarsening entropy to the partition $A,A^c$ and using $M^2/K\le K$ gives
$\mathcal L_N(P)/N\le\pi(\|\log f\|_\infty+|\lambda|+J/2)+h(\pi)+\pi\log(1-q)+(1-\pi)\log q$.
As $\pi\downarrow0$ this tends to $\log q$ uniformly for $|\lambda|\le1$, $1/2\le J\le2$. The lower bound $\log Z(m^\star)\ge\log(q+b_{\min})>\log q$ gives $\epsilon>0$ with $\pi\ge\epsilon$ for every maximizing product eventually. On this set Lemma~\ref{lem:Edisp}, $\mathcal D(P)\ge0$ and $\mathcal V(\bar Q)\le\log Z(m^\star)$ give
$\mathcal L_N(P)\le N\log Z(m^\star)+J/2+C_\epsilon/N$.
The upper and lower bounds show the claimed approximation to the unrestricted product optimum, and the estimates show that any product within $o(1)$ of that optimum satisfies 
$N[\log Z(m^\star)-\mathcal V(\bar Q)]+\mathcal D(P)=o(1)$. This condition also suffices on these sequences. To check it, the entropy bound on the two-set partition shows $\pi\ge\epsilon$ eventually. Let $m=\bar Q(g)/\pi$. Applying the single-firm entropy identity at this announcement gives
$\log Z(m^\star)-\mathcal V(\bar Q)=\log Z(m^\star)-\log Z(m)+H(\bar Q\mid Q_m)$.
The two terms are nonnegative. On each set $\epsilon'\le|m|\le1$, the difference of logarithms is bounded below by a positive constant eventually, since $Z(m)\to q+2B_*e^{-m^2/2}\cosh m$ uniformly there and $e^{-m^2/2}\cosh m<1$ for $m\ne0$. Hence $m\to0$. Also $\sum_i(n_i-\pi_i m)^2=o(1)$ by the dispersion bound. Insertion in the exact product identity gives $\mathcal L_N(P)=N\log Z(m^\star)+1/2+o(1)$. In this characterization the entropy distance from $\bar Q$ to the optimizing response at its own announcement is $o(N^{-1})$ even if the optimizer of the limiting cubic is approached slowly.
Next, if $\gamma<\infty$, the local expansion in Lemma~\ref{lem:Equartic} at $x=N^{1/4}m^\star\to\gamma^{1/4}w_0$ gives
$N\log[Z(m^\star)/(q+b_\rho)]\to p_*\gamma V_{c,h_0}(w_0)$,
also when $\gamma=0$. For $\gamma=\infty$, the denominator $Z(m^\star)^N$ is already the one in the normalization. The two partition limits in Theorem~\ref{thm:ensemble} therefore give $d_N\mathcal C_N/[\sqrt N Z(m^\star)^N]\to\mathfrak a_\gamma$ along the deterministic sequence, using $h_0$ for $H$. Taking logarithms of these positive quantities, subtracting the product optimum and applying the identity for $\mathcal L_N(Q^{\otimes N})$ give the first and last assertions. In the reverse direction the exact log likelihood is
$\log(d\Pi_N/dQ_{m^\star}^{\otimes N})=JK(m_N-m^\star)^2/2-\log[\mathcal C_N/Z(m^\star)^N]$.
After multiplying by $d_N^2/N$, the constant term vanishes since $d_N/\sqrt N\to0$ and $u^2|\log u|\to0$ at $u=0$. The random term has expectation
$\tfrac J2\Pi_N[(u_N+Y_N/\sqrt N)(d_N(m_N-a_N)-d_N(m^\star-a_N))^2]$.
The moment convergence in Theorem~\ref{thm:ensemble} gives the second limit since $J\to1$, $u_N\to p_*$, $d_N(m^\star-a_N)\to\omega_\gamma$ and the term containing $Y_N/\sqrt N$ vanishes by Cauchy-Schwarz inequality. The deterministic estimates pass to convergence in probability by the almost sure subsequence argument.
\end{proof}

\begin{remark}
The ratio $N/d_N^2$ diverges and so does its logarithm. The loss of value per firm tends to zero even though the total entropy cost of approximating the joint optimizer by independent firms diverges. In the range $\gamma=\infty$ the scaled reverse relative entropy equals $1/[2(w^2-c)]$ in the limit. The same curvature occurs in the limiting block experiment.
\end{remark}

\subsection{Independent strategies and the incentive to deviate}

Consider now $N=n+1$ individually optimizing firms. Conditional on the public field, a profile is a product $P=\bigotimes_{i=1}^{n+1}Q_i$ of finite entropy path laws. No private path of a rival is observed before choosing a law. Let $K_{-i}=\sum_{j\ne i}\ind_{A_j}$, $M_{-i}=\sum_{j\ne i}g_j$ and $m_{-i}=M_{-i}/K_{-i}$ when $K_{-i}>0$, zero otherwise. The profit of firm $i$ is
$P[\log F_i+\lambda g_i+Jg_im_{-i}-J\ind_{A_i}m_{-i}^2/2]-H(Q_i\mid R)$.
A Nash equilibrium permits no positive gain from any individual change of law. As the optimization is conditional on the public field, the maximal gain, called the regret, is itself a public random variable. The mean and second moment of the rivals' imbalance both enter this criterion. Even under identical independent strategies the second moment changes with the size of the market. For $0\le p\le1$ write $e_n(p)=(1-p)^n$ and
$h_n(p)=\sum_{k=1}^n k^{-1}\beta_{n,p}(k)$.
For $p>0$, $m\in[-1,1]$, define $a_n(p,m)=(1-e_n(p))m$ and
$b_n(p,m)=(1-e_n(p))m^2+(1-m^2)h_n(p)$.
When all rivals use the same $Q$ with $Q(A)=p$, $Q(g)=pm$, these are $P(m_{-i})$ and $P(m_{-i}^2)$, respectively. When all rivals have $p=0$ use $a_n=b_n=0$. Define for $|a'|\le1$, $0\le b'\le1$, the law
$Q[a',b'](dX)=F_1\exp\{(\lambda+Ja')g-Jb'\ind_A/2\}R(dX)/Z_{\rm br}(a',b')$
with $Z_{\rm br}(a',b')=q+b_\rho e^{-Jb'/2}\cosh(y+Ja')$. In this notation $Q[m,m^2]=Q_m$.

\begin{lemma}\label{lem:Ebest}
For any $\epsilon>0$ the expansion
$h_n(p)=1/(np)+(1-p)/(n^2p^2)+O_\epsilon(n^{-3})$
holds uniformly on $[\epsilon,1]$, and $\sup_{p\in[\epsilon,1]}|\partial_p^j h_n(p)|\le C_{\epsilon,j}/n$ for each integer $j\ge1$. For $J$ and $|\lambda|$ bounded, there exists $\epsilon_0>0$ independent of $\rho,n$ such that each best response has survival probability in $[\epsilon_0,1-\epsilon_0]$. For all sufficiently large $n$ every Nash equilibrium is symmetric. Its common law is $Q[a_n(p,m),b_n(p,m)]$ with
\begin{align*}
 p&=1-q/Z_{\rm br}(a_n(p,m),b_n(p,m)),\\
 \operatorname{arctanh}m&=y+J(1-e_n(p))m .
\end{align*}
Conversely, each solution gives an equilibrium.
\end{lemma}

\begin{proof}
For $B=B_{n,p}$, define $g_0(0)=0$, $g_0(k)=1/k$ for $k\ge1$. For $k\ge1$ the equality $1/k=1/(k+1)+1/[(k+1)(k+2)]+2/[k(k+1)(k+2)]$ follows by a common denominator. The first two terms have respective expectations
$\int_0^1(1-pu)^n du=[1-(1-p)^{n+1}]/[(n+1)p]$
and $\int_0^1u(1-pu)^n du=[1-(1-p)^{n+1}(1+(n+1)p)]/[(n+1)(n+2)p^2]$,
using $1/(k+1)=\int_0^1(1-u)^kdu$ and $1/[(k+1)(k+2)]=\int_0^1u(1-u)^kdu$. Their sum at $k=0$ must be subtracted with weight $(1-p)^n$, giving an exponentially small correction. On $B\ge np/2$ the third term is bounded by $16/(np)^3$, and on $0<B<np/2$ its expectation is at most $\exp\{-(1-\log 2)np/2\}$ by the exponential estimate for binomials. Expansion of the two rational coefficients gives the stated terms $1/(np)-1/(n^2p)+1/(n^2p^2)$. For $\Delta v(k)=v(k+1)-v(k)$, differentiating the Bernstein polynomial for $h_n$ gives
$\partial_p^j h_n(p)=n(n-1)\cdots(n-j+1)\E[\Delta^j g_0(B_{n-j,p})]$
for $1\le j\le n$. For $k\ge1$,
$\Delta^j g_0(k)=(-1)^j\int_0^1 u^{k-1}(1-u)^j du=(-1)^j j!/[k(k+1)\cdots(k+j)]$,
and $|\Delta^j g_0(0)|\le2^j$. Restriction to $B_{n-j,p}\ge(n-j)p/2$ gives a bound $C_{\epsilon,j}/n$ for $n\ge2j$, and the complement costs $C_jn^je^{-c_\epsilon n}$, as needed. For arbitrary independent rivals, entropy optimization yields the unique best response $Q[a',b']$ with $a'=P(m_{-i})$, $b'=P(m_{-i}^2)$. Indeed for a new private law $Q'$ the profit is exactly $\log Z_{\rm br}(a',b')-H(Q'\mid Q[a',b'])$. The exponential weight on $A$ is bounded between two positive constants depending only on $\|\log f\|_\infty$, an upper bound on $J,|\lambda|$, and the mass on $A^c$ remains $q$ before normalization. This proves the asserted survival bounds. For symmetry consider an equilibrium and two indices $i,j$. Couple the $n-1$ firms distinct from $i,j$ identically when computing the two best responses, and denote their counts by $(K',M')$. The remaining rival has law $Q_j$ for response $i$ and $Q_i$ for response $j$. For a given pair of counts, the possible imbalances after adding one rival have diameter at most $2/(K'+1)$. For $K'>0$ the three values are $M'/K'$, $(M'+1)/(K'+1)$ and $(M'-1)/(K'+1)$, the first lying between the last two. At $K'=0$ the values are $0,1,-1$. The squares have diameter at most $4/(K'+1)$ by $|u^2-v^2|\le2|u-v|$ on $[-1,1]$. The differences in the two rival moments are therefore bounded in sum by
$6\|Q_i-Q_j\|_{\TV} P((K'+1)^{-1})\le 6\|Q_i-Q_j\|_{\TV}/(n\epsilon_0)$,
since $P((K'+1)^{-1})=\int_0^1\prod_{\ell\ne i,j}(1-u Q_\ell(A_\ell))\,du\le\int_0^1(1-u\epsilon_0)^{n-1}du$. Along any line between two moment pairs, the derivative of a probability of an event under $Q[a',b']$ equals its covariance with $Jg\,da'-J\ind_A\,db'/2$, bounded by $2J(|da'|+|db'|)$. Optimality gives
$\|Q_i-Q_j\|_{\TV}\le12J\|Q_i-Q_j\|_{\TV}/(n\epsilon_0)$.
For large $n$ the factor is strictly below $1$, so all laws coincide. For identical laws the conditional rival signs given $K_{-i}=k>0$ have mean $m$ and variance $1-m^2$, giving $P(m_{-i}^2\mid K_{-i}=k)=m^2+(1-m^2)/k$ and the stated moment formulas. The common law then has survival probability $1-q/Z_{\rm br}$ and conditional mean $\tanh(y+Ja_n)$, yielding the two equations. If they hold, the moments of the common law are consistent with the ones used to compute its best response, proving the converse. The same argument gives a quantitative restriction on asymmetric approximate equilibria. If the largest gain is at most $\varepsilon$ then each private law is within $\sqrt{\varepsilon/2}$ of its best response in total variation by the entropy identity. For $\sqrt{\varepsilon/2}\le\epsilon_0/2$ all survival probabilities exceed $\epsilon_0/2$ or equal it. Substitution in the two-response comparison and the triangle inequality yield
$\max_{i,j}\|Q_i-Q_j\|_{\TV}\le\sqrt{2\varepsilon}/(1-24J/(n\epsilon_0))$ for $n>24J/\epsilon_0$.
\end{proof}

\begin{proposition}
At any equilibrium index $m\in\mathcal M$ of the continuum game, write $p=p(m)$ and $C_m=J(1-m^2)/2$. Let $R_n^{(0)}$ denote a firm's regret at the independent profile with law $Q_m$. Let $R_n^{(1)}$ be the regret at the profile obtained by replacing every $Q_m$ by
$Q_m^{(1)}(dX)=\exp\{-C_m\ind_A/(np)\}Q_m(dX)/(1-p+p e^{-C_m/(np)})$.
Uniformly for bounded $J,|\lambda|$,
\begin{align*}
 R_n^{(0)}&=\frac{C_m^2(1-p)}{2p n^2}+O(n^{-3}),\\
 R_n^{(1)}&=\frac{C_m^2(1+C_m)^2(1-p)^3}{2p^3 n^4}+O(n^{-5}).
\end{align*}
In either critical regime these coefficients tend in probability to $(1-p_*)/(8p_*)$ and $9(1-p_*)^3/(32p_*^3)$, respectively, uniformly over the continuum equilibria.
\end{proposition}

\begin{proof}
Consider a common private law $Q^u$ obtained from $Q_m$ by the likelihood ratio $e^{-u\ind_A}/(1-p+p e^{-u})$, with $|u|\le C/n$. Its conditional sign mean remains $m$, and the survival probability is $p_u=p e^{-u}/(1-p+p e^{-u})$. Since $p$ is bounded away from $0$ and $1$ uniformly, $p_u\in[\epsilon,1-\epsilon]$ for some $\epsilon>0$ for all large $n$. The best response to $n$ such rivals differs from $Q^u$ by the normalized exponential of
\begin{align*}
 D_u&=J(a_n(p_u,m)-m)g+
       \left(u-\frac J2(b_n(p_u,m)-m^2)\right)\ind_A\\
 &=(u-C_m h_n(p_u))\ind_A+
       J e_n(p_u)(m^2\ind_A/2-mg).
\end{align*}
By the entropy identity of Lemma~\ref{lem:Ebest} the regret equals
$H(Q^u\mid Q[a_n(p_u,m),b_n(p_u,m)])=\log Q^u(e^{D_u})-Q^u(D_u)$.
The last term in $D_u$ has absolute value at most $(3J/2)(1-\epsilon)^n$. For bounded $U,V$, $|\log Q^u(e^U)-\log Q^u(e^V)|\le\|U-V\|_\infty$ follows by comparing $e^U$ to $e^{V\pm\|U-V\|_\infty}$. The regret consequently differs by at most $3J(1-\epsilon)^n$ from
$\Lambda_{p_u}(\Delta_u)-p_u\Delta_u$ with $\Delta_u=u-C_mh_n(p_u)$. For $p'\in[0,1]$, the third derivative $\Lambda_{p'}'''(s)=\Lambda_{p'}'(s)(1-\Lambda_{p'}'(s))(1-2\Lambda_{p'}'(s))$ has absolute value at most $1/4$ for all real $s$. Hence
$|\Lambda_{p'}(t)-p't-p'(1-p')t^2/2|\le|t|^3/24$. At $u=0$, Lemma~\ref{lem:Ebest} gives $\Delta_0=-C_m/(np)-C_m(1-p)/(n^2p^2)+O(n^{-3})$. Substitution gives the claimed leading coefficient and uniform error. At $u=C_m/(np)$, the identity $p_u^{-1}=1+(1-p)e^{u}/p$ yields
$p_u^{-1}=p^{-1}+C_m(1-p)/(np^2)+O(n^{-2})$ and $(1-p_u)/p_u^2=(1-p)/p^2+O(n^{-1})$.
It follows that
$h_n(p_u)=1/(np)+(1+C_m)(1-p)/(n^2p^2)+O(n^{-3})$,
$\Delta_u=-C_m(1+C_m)(1-p)/(n^2p^2)+O(n^{-3})$ and
$p_u(1-p_u)=p(1-p)+O(n^{-1})$.
The cubic remainder is $O(n^{-6})$, while the error in the quadratic term is $O(n^{-5})$. This gives the second formula. For clarity, the first correction can also be expressed at the level of the optimizing survival probability. For the rival profile $Q^u$ the exact optimal survival probability is
$p_uQ^u(e^{D_u}\mid A)/(1-p_u+p_uQ^u(e^{D_u}\mid A))$. Its difference from $p_u$ equals $p_u(1-p_u)\Delta_u+O(\Delta_u^2+(1-\epsilon)^n)$ since $Q^u(e^{D_u}\mid A)=e^{\Delta_u}(1+O((1-\epsilon)^n))$. At $u=0$ this is $-C_m(1-p)/n+O(n^{-2})$, and the proposed $p_u$ differs from $p$ by precisely that quantity to first order. The change in the best conditional sign is bounded by $J|m|e_n(p_u)$ through the Lipschitz property of $\tanh$ and $m=\tanh(y+Jm)$. For a second correction let
$u_2=C_m/(np)+C_m(1+C_m)(1-p)/(n^2p^2)$. The map $u\mapsto C_m h_n(p_u)$ has derivative bounded by $C/n$ on $|u|\le C'/n$, by Lemma~\ref{lem:Ebest} and $p_u'=-p_u(1-p_u)$. Its displacement between $u=C_m/(np)$ and $u=u_2$ is $O(n^{-3})$. Hence $|\Delta_{u_2}|=O(n^{-3})$ and the regret for this tilt is $O(n^{-6})$ uniformly. Iteration of $u\mapsto C_m h_n(p_u)$ on $[0,C'/n]$ for $C'$ sufficiently large converges to a unique point of that interval. At that tilt the discrepancy in the exponent is $J e_n(p_u)(m^2\ind_A/2-mg)$ and has oscillation $O((1-\epsilon)^n)$. Its log moment generating function minus its mean is bounded by half the square of that oscillation, by integrating the tilted variance twice. The algebraic leading loss arises from an error in survival even along a branch where the derivative of the equilibrium index with respect to the public signal diverges. By Theorem~\ref{thm:cusp}, $\sup_{m\in\mathcal M}|m|=O_\P(\delta)$ and $\sup_{m\in\mathcal M}|p(m)-p_*|\to0$ in probability, yielding the limiting coefficients by $C_m\to1/2$ uniformly in this sense.
\end{proof}

\begin{remark}
The two nonnegative regrets compare exact payoffs under independent strategies. Conditional on the public field they allow deviations to all finite entropy private laws, including changes in the law of the exit time. An upper bound obtained by controlling only the conditional sign would miss the first term of $R_n^{(0)}$. The common survival correction has an elementary implementation through the stopped feedback formula of Theorem~\ref{thm:control}, with the terminal weight on $A$ multiplied by $e^{-C_m/(np)}$.
\end{remark}

\subsection{The probability that every rival has left}

The best response of a firm to independent rivals contains $e_n(p)$, the probability of finding no active rival at the terminal date. For a positive limiting survival fraction this probability vanishes exponentially. The scale $\delta^2$ on which the response loses its strict slope also vanishes. Their ratio is relevant when $n$ is of logarithmic order in $1/r$. To keep deterministic errors from the one-point law out of this comparison, use
$\overline b_\rho=2\beta_\rho=(1-q)\E f(U_T^\rho(0))$,
$\bar p_\rho=\overline b_\rho/(q+\overline b_\rho)$ and
$\Theta_n=(1-\bar p_\rho)^n/\delta^2$.
In contrast to $p_\rho$, the number $\bar p_\rho$ is deterministic, and $\bar p_\rho\to p_*$. Denote by $\mathcal M_n^{\rm ind}$ the set of conditional sign means at symmetric equilibria with $n$ rivals.

\begin{lemma}\label{lem:Efixed}
For all sufficiently large $n$ and every $m\in[-1,1]$ the first equation of Lemma~\ref{lem:Ebest} has a unique solution $p_n(m)\in[\epsilon_0,1-\epsilon_0]$. The functions $p_n$ are smooth in $m$, with derivatives of any prescribed order bounded uniformly for all sufficiently large $n$ at bounded $J,|\lambda|$. Uniformly on $[-1,1]$,
$p_n(m)=p(m)-J(1-m^2)(1-p(m))/(2n)+O(n^{-2})$.
There is a common choice of positive constants $b,C$ such that
\begin{align*}
 \sup_{|m|\le1}|\partial_m^j(e_n(p_n(m)))|&\le C_j n^j e^{-bn}
                 &&(j\ge0),\\
 |p_n(m)-p_n(0)|&\le C\big(|ym|+m^2\big),\\
 p_n(0)&=p_\rho-J(1-p_\rho)/(2n)+O(n^{-2}+y^2).
\end{align*}
The set $\mathcal M_n^{\rm ind}$ is nonempty and consists of all interior zeros of
$\mathcal J_n(m)=\operatorname{arctanh}m-Jm+Jm e_n(p_n(m))-y$.
\end{lemma}

\begin{proof}
	For $(p,m)\in[0,1]\times[-1,1]$, let $e_n(p)=(1-p)^n$, $a_n(p,m)=(1-e_n(p))m$, $b_n(p,m)=(1-e_n(p))m^2+(1-m^2)h_n(p)$, $s_n(p,m)=-Jb_n(p,m)/2+\log\cosh(y+Ja_n(p,m))$ and $T_n(p,m)=\Lambda_{p_\rho}'(s_n(p,m))$, where $\Lambda_p(s)=\log(1-p+pe^s)$. Writing $t(m)=-Jm^2/2+\log\cosh(y+Jm)$, we have $p(m)=\Lambda_{p_\rho}'(t(m))$. Since $(a_n(p,m),b_n(p,m))\in[-1,1]\times[0,1]$, Lemma~\ref{lem:Ebest} yields $T_n([0,1]\times[-1,1])\subseteq I_{\epsilon_0}=[\epsilon_0,1-\epsilon_0]$ for some $\epsilon_0\in(0,1/2)$ independent of $\rho,n$ and the public realization. Decreasing $\epsilon_0$ if necessary gives $p_\rho,p(m)\in I_{\epsilon_0}$ uniformly over $|m|\le1$. For every integer $j\ge1$ and $n\ge j$, $\partial_p^je_n(p)=(-1)^jn! (1-p)^{n-j}/(n-j)!$, whence $\sup_{p\in I_{\epsilon_0}}|\partial_p^je_n(p)|\le n^j(1-\epsilon_0)^{n-j}$ and, by Lemma~\ref{lem:Ebest}, $\sup_{p\in I_{\epsilon_0}}|\partial_p^jh_n(p)|\le C_j/n$. Furthermore, $\sup_{p\in I_{\epsilon_0}}h_n(p)=O(n^{-1})$, $\sup_{s\in\mathbb R}|\partial_s^j\log\cosh s|\le C_j$ for $j\ge1$ and $\sup_{p\in I_{\epsilon_0},\,s\in\mathbb R}|\partial_s^j\Lambda_p'(s)|\le C_j$ for $j\ge0$. The exact difference $s_n(p,m)-t(m)=-J(1-m^2)h_n(p)/2+Jm^2e_n(p)/2+\log\cosh(y+Jm-Jme_n(p))-\log\cosh(y+Jm)$ admits the representation $s_n(p,m)-t(m)=-J(1-m^2)h_n(p)/2+Jm^2e_n(p)/2-Jme_n(p)\int_0^1\tanh(y+Jm-vJme_n(p))\,dv$. Consequently, $\sup_{p\in I_{\epsilon_0},\,|m|\le1}|\partial_m^j(s_n(p,m)-t(m))|\le C_j/n$ for every $j\ge0$. For $i\ge1$, each term in $\partial_p^i\partial_m^js_n(p,m)$ contains at least one factor $\partial_p^kh_n(p)$ or $\partial_p^ke_n(p)$ with $1\le k\le i$. Hence $\sup_{p\in I_{\epsilon_0},\,|m|\le1}|\partial_p^i\partial_m^j(s_n(p,m)-t(m))|\le C_{i,j}/n$ for $i,j\ge0$. Applying the chain rule to $T_n(p,m)-p(m)=[s_n(p,m)-t(m)]\int_0^1\Lambda_{p_\rho}''(t(m)+v[s_n(p,m)-t(m)])\,dv$ gives $\sup_{p\in I_{\epsilon_0},\,|m|\le1}|\partial_p^i\partial_m^j(T_n(p,m)-p(m))|\le C_{i,j}/n$ for all $i,j\ge0$. In particular, for $n\ge n_0$ sufficiently large, $\sup_{p\in I_{\epsilon_0},\,|m|\le1}|\partial_pT_n(p,m)|\le C_{1,0}/n\le1/2$. For $p^{(0)}\in I_{\epsilon_0}$ and $p^{(k+1)}(m)=T_n(p^{(k)}(m),m)$, the contraction estimate $\sup_{|m|\le1}|p^{(k+1)}(m)-p^{(k)}(m)|\le2^{-k}\sup_{|m|\le1}|p^{(1)}(m)-p^{(0)}|$ implies uniform geometric convergence to $p_n(m)\in I_{\epsilon_0}$ satisfying $p_n(m)=T_n(p_n(m),m)$. For any other solution $\widetilde p_n(m)$, $|p_n(m)-\widetilde p_n(m)|\le\tfrac12|p_n(m)-\widetilde p_n(m)|$, proving uniqueness. Since $T_n$ is jointly measurable in the public field and $(p,m)$, iteration from a deterministic $p^{(0)}$ yields joint measurability of $p_n$. Moreover, $\inf_{|m|\le1}\{1-\partial_pT_n(p_n(m),m)\}\ge1/2$, so the implicit function theorem gives $p_n\in C^\infty([-1,1])$, with one-sided derivatives at $m=\pm1$. Differentiating $p_n(m)=T_n(p_n(m),m)$ yields $p_n'(m)=\partial_mT_n(p_n(m),m)/[1-\partial_pT_n(p_n(m),m)]$ and $p_n''(m)=[\partial_{mm}T_n+2p_n'\partial_{pm}T_n+(p_n')^2\partial_{pp}T_n]/(1-\partial_pT_n)$, with all partial derivatives evaluated at $(p_n(m),m)$. More generally, $(1-\partial_pT_n)p_n^{(j)}=\mathcal P_j((\partial_p^k\partial_m^\ell T_n)_{k+\ell\le j},(p_n^{(i)})_{1\le i<j})$, where $\mathcal P_j$ is a polynomial independent of $n$. Induction gives $\sup_{n\ge n_0}\sup_{|m|\le1}|p_n^{(j)}(m)|\le C_j$ for every prescribed $j\ge1$. Consequently, for $b=-\tfrac12\log(1-\epsilon_0)>0$, the chain rule yields $\sup_{|m|\le1}|\partial_m^j(e_n(p_n(m)))|\le C_jn^j(1-\epsilon_0)^{n-j}\le C_j'n^je^{-bn}$ for $n\ge j$, including $j=0$. The estimate $\sup_{|m|\le1}|p_n(m)-p(m)|\le\sup_{p\in I_{\epsilon_0},\,|m|\le1}|T_n(p,m)-p(m)|\le C/n$, together with $\partial_mT_n(p,m)=p'(m)+O(n^{-1})$ and $\partial_pT_n(p,m)=O(n^{-1})$, implies $\sup_{|m|\le1}|p_n'(m)-p'(m)|=O(n^{-1})$. To identify the first-order coefficient in $C^1([-1,1])$, let $B_{n-1,p}\sim\operatorname{Bin}(n-1,p)$, $g_0(0)=0$, $g_0(k)=1/k$ for $k\ge1$ and $\Delta g_0(k)=g_0(k+1)-g_0(k)$. Differentiation of the Bernstein polynomial in Lemma~\ref{lem:Ebest} gives $h_n'(p)=n\E[\Delta g_0(B_{n-1,p})]$, where $\Delta g_0(0)=1$ and $\Delta g_0(k)=-1/[k(k+1)]$ for $k\ge1$. Since $1/[k(k+1)]-1/[(k+1)(k+2)]=2/[k(k+1)(k+2)]$ and $\P(B_{n-1,p}<(n-1)p/2)\le Ce^{-cn}$ uniformly over $p\in I_{\epsilon_0}$, we obtain $\E[\Delta g_0(B_{n-1,p})]=-\E[((B_{n-1,p}+1)(B_{n-1,p}+2))^{-1}]+O(n^{-3})$. The integral identity $\E[((B_{n-1,p}+1)(B_{n-1,p}+2))^{-1}]=\int_0^1u(1-pu)^{n-1}\,du=[1-(1-p)^n(1+np)]/[n(n+1)p^2]$ therefore gives $h_n'(p)=-1/(np^2)+O(n^{-2})$ uniformly on $I_{\epsilon_0}$. Combining this estimate with $h_n(p)=1/(np)+O(n^{-2})$, $\sup_m|p_n'(m)|\le C$ and $\|p_n-p\|_{C^1([-1,1])}=O(n^{-1})$ yields $h_n(p_n(m))=1/(np_n(m))+O_{C^1}(n^{-2})$. Writing $\Delta_n(m)=s_n(p_n(m),m)-t(m)$, the exponential estimates for $e_n\circ p_n$ imply $\Delta_n(m)=-J(1-m^2)/(2np_n(m))+O_{C^1}(n^{-2})$ and $\|\Delta_n\|_{C^1([-1,1])}=O(n^{-1})$. Taylor's formula gives $p_n(m)-p(m)=\Lambda_{p_\rho}''(t(m))\Delta_n(m)+\Delta_n(m)^2\int_0^1(1-v)\Lambda_{p_\rho}'''(t(m)+v\Delta_n(m))\,dv$. Since $\Lambda_{p_\rho}''(t(m))=p(m)(1-p(m))$ and the quadratic remainder is $O_{C^1}(n^{-2})$, we obtain $p_n(m)-p(m)=-J(1-m^2)p(m)(1-p(m))/(2np_n(m))+O_{C^1}(n^{-2})$. The estimate $p(m)/p_n(m)=1+O_{C^1}(n^{-1})$ consequently yields $p_n(m)=p(m)-J(1-m^2)(1-p(m))/(2n)+O_{C^1}(n^{-2})$ and $p_n'(m)=p'(m)+J[2m(1-p(m))+(1-m^2)p'(m)]/(2n)+O(n^{-2})$, uniformly over $m\in[-1,1]$. At $m=0$, $t(0)=\log\cosh y$, $\Lambda_{p_\rho}'(0)=p_\rho$, $\sup_s|\Lambda_{p_\rho}''(s)|\le1/4$ and $0\le\log\cosh y\le y^2/2$, giving $|p(0)-p_\rho|\le y^2/8$ and $p_n(0)=p_\rho-J(1-p_\rho)/(2n)+O(n^{-2}+y^2)$. Furthermore, $\partial_mb_n(p,0)=0$, $\partial_ma_n(p,0)=1-e_n(p)$ and $\partial_ms_n(p,0)=J(1-e_n(p))\tanh y$ imply $|\partial_mT_n(p,0)|\le J|\tanh y|/4$. Hence $|p_n'(0)|=|\partial_mT_n(p_n(0),0)|/|1-\partial_pT_n(p_n(0),0)|\le J|\tanh y|/2\le J|y|/2$. Taylor's formula at zero gives $|p_n(m)-p_n(0)|\le|m||p_n'(0)|+\tfrac12m^2\sup_{|v|\le1}|p_n''(v)|\le C(|ym|+m^2)$. Finally, define $\mathcal J_n(m)=\operatorname{arctanh}m-Jm+Jm e_n(p_n(m))-y$ for $m\in(-1,1)$. Since $\mathcal J_n\in C((-1,1))$, $\lim_{m\downarrow-1}\mathcal J_n(m)=-\infty$ and $\lim_{m\uparrow1}\mathcal J_n(m)=+\infty$, the intermediate value theorem yields $\mathcal M_n^{\rm ind}=\{m\in(-1,1):\mathcal J_n(m)=0\}\ne\varnothing$. By Lemma~\ref{lem:Ebest}, $\mathcal J_n(m)=0$ is equivalent to $\operatorname{arctanh}m=y+J(1-e_n(p_n(m)))m$, and each such $m$ determines the equilibrium law $Q[a_n(p_n(m),m),b_n(p_n(m),m)]$. Conversely, every equilibrium satisfies these identities. For $m\in\mathcal M_n^{\rm ind}$, $|\operatorname{arctanh}m|\le|y|+J$ implies $|m|\le\tanh(|y|+J)<1$, so $\mathcal M_n^{\rm ind}$ is a nonempty compact subset of $(-1,1)$. For rational $-1<a<b<1$, continuity gives $\{\mathcal M_n^{\rm ind}\cap[a,b]\ne\varnothing\}=\{\inf_{m\in[a,b]\cap\mathbb Q}|\mathcal J_n(m)|=0\}$, a measurable event by joint measurability of $p_n$. Countable unions over rational closed subintervals establish measurability of $\mathcal M_n^{\rm ind}$ as a random compact set and of its extreme selections $\min\mathcal M_n^{\rm ind}$ and $\max\mathcal M_n^{\rm ind}$.
\end{proof}

\begin{proposition}
In either regime of Theorem~\ref{thm:cusp}, suppose $n\to\infty$ and $\Theta_n\to\theta_0\in[0,\infty)$. Then the distance in the Hausdorff metric between
$\delta^{-1}\mathcal M_n^{\rm ind}$ and
$\mathcal X_{c-e^{1/2}\theta_0}(H)$
tends to zero in probability, with equal cardinalities and simple roots with probability tending to one. If $\Theta_n\to\infty$, there is just one equilibrium with probability tending to one. Its mean $m_n$ satisfies
$(1-\bar p_\rho)^n m_n/r\to e^{-1/2}H$ in probability.
For $\theta_0=0$ and $n/|\log r|\to\infty$, the independent equilibrium means can be paired with the continuum means with maximum distance $O_\P(\delta^{-1} e^{-bn})$ for some $b>0$.
\end{proposition}

\begin{proof}
	Let $r=\delta^3$, $J=1+c\delta^2$, $h_\rho=y/r$, $\overline b_\rho=2\beta_\rho$, $\bar p_\rho=\overline b_\rho/(q+\overline b_\rho)$ and $\Theta_n=(1-\bar p_\rho)^n/\delta^2$. Theorems~\ref{thm:ew} and~\ref{thm:wick} yield $r^{-1}(B_\pm-\overline b_\rho/2)\xrightarrow{L^2(\P)}\mathcal Z(\varphi_\pm)$, whence $B_\pm-\overline b_\rho/2=O_{\P}(r)$. For $\mathfrak p(x_1,x_2)=2\sqrt{x_1x_2}/(q+2\sqrt{x_1x_2})$, $p_\rho=\mathfrak p(B_+,B_-)$ and $\bar p_\rho=\mathfrak p(\overline b_\rho/2,\overline b_\rho/2)$. Since $\sup_{(x_1,x_2)\in K}|\nabla\mathfrak p(x_1,x_2)|<\infty$ on $K=[(1-q)\inf f/2,(1-q)\sup f/2]^2\subset(0,\infty)^2$, the mean value theorem gives $|p_\rho-\bar p_\rho|\le C\sum_{\varepsilon\in\{+,-\}}|B_\varepsilon-\overline b_\rho/2|=O_{\P}(r)$. By Lemma~\ref{lem:odds}, $h_\rho\xrightarrow{L^2(\P)}H$ and $\mathcal L(H)\ll\operatorname{Leb}$. For every sequence $\rho_j\downarrow0$, $n_j\to\infty$, there exists a further subsequence along which $(h_\rho,r^{-1}(B_+-\beta_\rho),r^{-1}(B_--\beta_\rho))\to(H,\mathcal Z(\varphi_+),\mathcal Z(\varphi_-))$ almost surely. For $\theta_0<\infty$, write $c_{\theta_0}=c-e^{1/2}\theta_0$ and $\mathcal E_{c,\theta_0}=\mathcal B_c\cup\mathcal B_{c_{\theta_0}}\cup\{0\}$. Since $\P(H\in\mathcal E_{c,\theta_0})=0$, consider a realization satisfying $h_\rho\to h_0=H(\omega)$, $|y|=O(r)$, $|p_\rho-\bar p_\rho|=O(r)$ and $h_0\notin\mathcal E_{c,\theta_0}$ whenever $\theta_0<\infty$. Define $E_n(m)=e_n(p_n(m))=(1-p_n(m))^n$ and $e_n^0=(1-\bar p_\rho)^n$. By Lemma~\ref{lem:Efixed}, $\mathcal M_n^{\rm ind}=\{m\in(-1,1):\mathcal J_n(m)=0\}\ne\varnothing$, where $\mathcal J_n(m)=\operatorname{arctanh}m-m-c\delta^2m+JmE_n(m)-y$. For every $m\in\mathcal M_n^{\rm ind}$, $\operatorname{arctanh}m-m+JmE_n(m)=y+c\delta^2m$. Since $\sgn(\operatorname{arctanh}m-m)=\sgn(m)$, $J\ge0$ and $E_n(m)\ge0$, we obtain $|m|^3/3\le|\operatorname{arctanh}m-m|\le|y|+|c|\delta^2|m|$. Writing $x=m/\delta$ gives $|x|^3/3\le|h_\rho|+|c||x|$, whence $\sup_{m\in\mathcal M_n^{\rm ind}}|m|/\delta\le C(\sqrt{|c|}+|h_\rho|^{1/3})\le C'<\infty$. Extracting a further subsequence, either $n/|\log r|=O(1)$ or $n/|\log r|\to\infty$. Suppose first that $n=O(|\log r|)$. For every $M<\infty$ and $|x|\le M$, Lemma~\ref{lem:Efixed} gives $|p_n(\delta x)-p_n(0)|\le C(|y|\delta|x|+\delta^2x^2)=O_M(\delta^2)$ and $p_n(0)=p_\rho-J(1-p_\rho)/(2n)+O(n^{-2}+y^2)$. Since $\bar p_\rho\to p_*\in(0,1)$, $\inf_{\rho\text{ small}}(1-\bar p_\rho)>0$, and $p_\rho-\bar p_\rho=O(r)$, Taylor's formula yields
	\begin{align*}
		p_n(\delta x)-\bar p_\rho
		&=-\frac{J(1-\bar p_\rho)}{2n}
		+O_M(n^{-2}+\delta^2+r),\\
		\log\frac{E_n(\delta x)}{e_n^0}
		&=n\log\left(1-\frac{p_n(\delta x)-\bar p_\rho}{1-\bar p_\rho}\right)
		=\frac J2+O_M(n^{-1}+n\delta^2).
	\end{align*}
	Moreover, $|p_n'(0)|\le J|\tanh y|/2\le C|y|$ and $\sup_{|m|\le1}|p_n''(m)|\le C$ imply $\sup_{|x|\le M}|p_n'(\delta x)|\le C_M(|y|+\delta)$. Using $\epsilon_0\le p_n(m)\le1-\epsilon_0$, we obtain $\sup_{|x|\le M}|\partial_x\log E_n(\delta x)|=\sup_{|x|\le M}n\delta|p_n'(\delta x)|/(1-p_n(\delta x))\le C_Mn\delta(|y|+\delta)=O_M(n\delta^2)=o(1)$, since $n\delta^2=O(r^{2/3}|\log r|)\to0$. Consequently, $\|\log(E_n(\delta\,\cdot)/e_n^0)-1/2\|_{C^1([-M,M])}\le C_M(\delta^2+n^{-1}+n\delta^2)\to0$, and $\|E_n(\delta\,\cdot)/e_n^0-e^{1/2}\|_{C^1([-M,M])}\to0$. Suppose next that $n/|\log r|\to\infty$. Writing $\kappa_\rho=-\log(1-\bar p_\rho)\to\kappa_*=-\log(1-p_*)>0$, we have $\log\Theta_n=-n\kappa_\rho+\tfrac23|\log r|\to-\infty$, implying $\Theta_n=e_n^0/\delta^2\to0$. The exponential estimates of Lemma~\ref{lem:Efixed} give $\sup_{|x|\le M}\delta^{-2}\{|E_n(\delta x)|+|\partial_xE_n(\delta x)|\}\le C\delta^{-2}(1+n\delta)e^{-bn}\to0$ for some $b>0$. Hence, in either regime with $\Theta_n\to\theta_0<\infty$, $\|\delta^{-2}E_n(\delta\,\cdot)-e^{1/2}\theta_0\|_{C^1([-M,M])}\to0$. Furthermore, $\delta^{-3}[\operatorname{arctanh}(\delta x)-\delta x]=\int_0^xv^2/(1-\delta^2v^2)\,dv=x^3/3+O_M(\delta^2)$ and $\partial_x\{\delta^{-3}[\operatorname{arctanh}(\delta x)-\delta x]\}=x^2/(1-\delta^2x^2)=x^2+O_M(\delta^2)$. Therefore,
	\begin{align*}
		\delta^{-3}\mathcal J_n(\delta x)
		&=\frac{\operatorname{arctanh}(\delta x)-\delta x}{\delta^3}
		-cx+\frac{JxE_n(\delta x)}{\delta^2}-h_\rho\longrightarrow \frac{x^3}{3}-(c-e^{1/2}\theta_0)x-h_0
	\end{align*}
	in $C^1([-M,M])$ for every $M<\infty$. Let $F_{n,\rho}(x)=\delta^{-3}\mathcal J_n(\delta x)$, $F_{\theta_0}(x)=x^3/3-c_{\theta_0}x-h_0$ and $\mathcal X_{c_{\theta_0}}(h_0)=\{x_1<\cdots<x_k\}$, where $k\in\{1,3\}$. Since $h_0\notin\mathcal B_{c_{\theta_0}}$, $\min_{1\le i\le k}|F_{\theta_0}'(x_i)|=\min_{1\le i\le k}|x_i^2-c_{\theta_0}|>0$. Choose $M>\max\{C',\max_i|x_i|\}+1$ and $\epsilon>0$ sufficiently small such that $I_i=[x_i-\epsilon,x_i+\epsilon]\subset(-M,M)$, $I_i\cap I_j=\varnothing$ for $i\ne j$, $a=\min_i\inf_{x\in I_i}|F_{\theta_0}'(x)|>0$ and $F_{\theta_0}(x_i-\epsilon)F_{\theta_0}(x_i+\epsilon)<0$. Compactness gives $\inf_{x\in[-M,M]\setminus\bigcup_i I_i^\circ}|F_{\theta_0}(x)|>0$. The convergence $\|F_{n,\rho}-F_{\theta_0}\|_{C^1([-M,M])}\to0$ implies $\inf_{x\in I_i}|F_{n,\rho}'(x)|\ge a/2$ and $F_{n,\rho}(x_i-\epsilon)F_{n,\rho}(x_i+\epsilon)<0$ eventually, with no zeros outside $\bigcup_i I_i^\circ$. Consequently, each $I_i$ contains exactly one simple zero $x_{n,i}=m_{n,i}/\delta$ and $\max_{1\le i\le k}|x_{n,i}-x_i|\le2a^{-1}\|F_{n,\rho}-F_{\theta_0}\|_{\infty,[-M,M]}\to0$. Hence $|\mathcal M_n^{\rm ind}|=|\mathcal X_{c_{\theta_0}}(h_0)|$ eventually and $d_{\rm H}(\delta^{-1}\mathcal M_n^{\rm ind},\mathcal X_{c_{\theta_0}}(h_0))\le\max_{1\le i\le k}|m_{n,i}/\delta-x_i|\to0$. For $\theta_0=0$ and $n/|\log r|\to\infty$, define $\mathcal J_\infty(m)=\operatorname{arctanh}m-Jm-y$. The uniform convergence $\delta^{-3}\mathcal J_\infty(\delta\,\cdot)\to F_0$ in $C^1([-M,M])$ gives exactly one continuum root $m_i\in\delta I_i$ and $\inf_{m\in\delta I_i}|\mathcal J_\infty'(m)|=\inf_{m\in\delta I_i}|(1-m^2)^{-1}-J|\ge a\delta^2/2$ eventually. Since $\mathcal J_\infty(m_i)=0$ and $\mathcal J_\infty(m_{n,i})=-Jm_{n,i}E_n(m_{n,i})$, the mean value theorem yields $\max_{1\le i\le k}|m_{n,i}-m_i|\le2(a\delta^2)^{-1}\max_iJ|m_{n,i}|E_n(m_{n,i})\le C\delta^{-1}e^{-bn}$. Consider now $\Theta_n\to\infty$. Since $\log\Theta_n=\tfrac23|\log r|-n\kappa_\rho$ and $\kappa_\rho\to\kappa_*>0$, necessarily $n=O(|\log r|)$ and $\delta^2/e_n^0=\Theta_n^{-1}\to0$. The preceding $C^1$ convergence gives $\sup_{|m|\le C'\delta}|E_n(m)/e_n^0-e^{1/2}|\to0$ and $\sup_{|m|\le C'\delta}|mE_n'(m)|/e_n^0\le C'\sup_{|x|\le C'}|\partial_x[E_n(\delta x)/e_n^0]|\to0$. Differentiating $\mathcal J_n$ yields $\mathcal J_n'(m)=m^2/(1-m^2)-c\delta^2+J\{E_n(m)+mE_n'(m)\}$, whence $\inf_{|m|\le C'\delta}\mathcal J_n'(m)\ge e_n^0\{Je^{1/2}-|c|/\Theta_n-o(1)\}\ge e_n^0e^{1/2}/2$ eventually. Since $\mathcal M_n^{\rm ind}\ne\varnothing$ and $\mathcal M_n^{\rm ind}\subset[-C'\delta,C'\delta]$, strict monotonicity implies $\mathcal M_n^{\rm ind}=\{m_n\}$. Using $\mathcal J_n(0)=-y$, $\mathcal J_n(m_n)=0$ and $|y|=r|h_\rho|$, we obtain $|m_n|\le2e^{-1/2}|y|/e_n^0\le C'r/e_n^0=C'\delta/\Theta_n=o(\delta)$. Consequently, $r^{-1}|\operatorname{arctanh}m_n-m_n|\le C|m_n/\delta|^3=o(1)$ and $r^{-1}|c|\delta^2|m_n|=|c||m_n|/\delta=o(1)$. Returning to $\mathcal J_n(m_n)=0$ gives
	\begin{align*}
		\frac{e_n^0m_n}{r}
		&=\frac{e_n^0}{JE_n(m_n)}
		\left(h_\rho-\frac{\operatorname{arctanh}m_n-m_n}{r}
		+\frac{c\delta^2m_n}{r}\right)\longrightarrow e^{-1/2}h_0 ,
	\end{align*}
	since $JE_n(m_n)/e_n^0\to e^{1/2}$. Every initial sequence admits the almost surely convergent further subsequences used above. The subsequence criterion therefore yields $d_{\rm H}(\delta^{-1}\mathcal M_n^{\rm ind},\mathcal X_{c-e^{1/2}\theta_0}(H))\xrightarrow{\P}0$ for $\theta_0<\infty$, with equal cardinalities and simple roots with probability tending to one. For $\Theta_n\to\infty$, $\P(|\mathcal M_n^{\rm ind}|=1)\to1$ and $(1-\bar p_\rho)^nm_n/r\xrightarrow{\P}e^{-1/2}H$. Finally, the almost sure boundedness of $\delta e^{bn}\max_i|m_{n,i}-m_i|$ along the extracted subsequences gives $\max_i|m_{n,i}-m_i|=O_{\P}(\delta^{-1}e^{-bn})$ whenever $n/|\log r|\to\infty$.
\end{proof}

\begin{example}
Let $a_*=-\log(1-p_*)$ and $n/|\log r|\to\alpha$. Then
$\log\Theta_n/|\log r|\to2/3-\alpha a_*$ for finite $\alpha$. If $0<\alpha<2/(3a_*)$, the unique equilibrium has size $o_\P(\delta)$, and if $\alpha>2/(3a_*)$ the full limiting cubic of Theorem~\ref{thm:cusp} is recovered. At equality, the precise parameter $\Theta_n$ matters, including the effect of rounding $n$ to an integer. In the joint potential problem the same logarithmic population sizes instead give $N\delta^4\to0$ and a symmetric quartic limit for $N^{1/4}m_N$. In the first spatial regime the two boundaries for $n$ are of orders $\log L$ and $L^{2/3}$. In the second they are of orders $\log L$ and $L^{4/3}$.
\end{example}

\singlespacing
\setlength{\bibsep}{3.5pt plus .3pt minus .2pt}
\phantomsection
\addcontentsline{toc}{section}{References}
\bibliographystyle{abbrvnat}
\bibliography{ref}
\end{document}